\PassOptionsToPackage{hyphens}{url}
\documentclass[11pt,letterpaper]{article}
\usepackage[margin=1in]{geometry}
\usepackage[T1]{fontenc}
\usepackage[utf8]{inputenc}
\usepackage{amsmath,mathtools,amsthm}
\usepackage{newtxtext}
\usepackage{newtxmath}
\usepackage{indentfirst}
\usepackage{microtype,graphicx,booktabs,array,float,enumitem,longtable,multirow}
\usepackage{placeins,xurl,xcolor}
\usepackage[authoryear,round]{natbib}
\definecolor{linkblue}{RGB}{24,66,110}
\usepackage[unicode,colorlinks,allcolors=linkblue]{hyperref}
\usepackage{bookmark}
\hypersetup{pdftitle={Cross-validation inference for comparing procedures with similar predictive performance},
  pdfauthor={Xiaoyang Xu; Deqi Zheng; Yuhong Yang}}
\allowdisplaybreaks[2]
\newtheorem{theorem}{Theorem}
\newtheorem{corollary}{Corollary}
\newtheorem{proposition}{Proposition}
\newtheorem{stheorem}{Theorem}[section]
\newtheorem{scorollary}[stheorem]{Corollary}
\newtheorem{sproposition}[stheorem]{Proposition}
\newtheorem{slemma}[stheorem]{Lemma}
\newtheorem{assumption}{Assumption}

\newcommand{\mainresultheading}{}
\newtheorem*{restatedresult}{\mainresultheading}
\newenvironment{restatement}[2]{%
  \renewcommand{\mainresultheading}{#1}%
  \begin{restatedresult}[#2]}{\end{restatedresult}}
\newcommand{\statementbody}{\leavevmode\par\nobreak\noindent}
\theoremstyle{remark}
\newtheorem{sremark}[stheorem]{Remark}
\newcounter{proofanchor}
\AddToHook{env/proof/begin}{\refstepcounter{proofanchor}}

\newcommand{\E}{\mathbb E}
\newcommand{\R}{\mathbb R}
\newcommand{\ind}{\mathbf 1}
\newcommand{\norm}[1]{\left\lVert #1\right\rVert}
\newcommand{\abs}[1]{\left\lvert #1\right\rvert}

\newcommand{\That}{\widehat\Delta_N}
\newcommand{\Ttar}{\Delta_N}

\newcommand{\Var}{\operatorname{Var}}
\newcommand{\Cov}{\operatorname{Cov}}
\newcommand{\tr}{\operatorname{tr}}

\newcommand{\BL}{\operatorname{BL}}
\newcommand{\argmin}{\operatorname*{arg\,min}}
\newcommand{\sign}{\operatorname{sign}}
\newcommand{\dotell}{\dot\ell}
\newcommand{\Pn}{\mathbb P_N}
\newcommand{\Pva}[1]{\mathbb P^{\mathrm{va}}_{#1,N}}
\newcommand{\Ptr}[1]{\mathbb P^{\mathrm{tr}}_{#1,N}}
\newcommand{\Gva}[1]{\mathbb G^{\mathrm{va}}_{#1,N}}

\newcommand{\Iva}[1]{\mathcal I^{\mathrm{va}}_{#1,N}}
\newcommand{\Itr}[1]{\mathcal I^{\mathrm{tr}}_{#1,N}}
\newcommand{\assref}[1]{Assumption~\ref{ass:#1}}
\newcommand{\simnum}[1]{\csname simnum@#1\endcsname}
\expandafter\def\csname simnum@e1_nested_ols_100_oracle_coverage\endcsname{0.924}
\expandafter\def\csname simnum@e1_nested_ols_100_oracle_coverage_mcse\endcsname{0.005}
\expandafter\def\csname simnum@e1_nested_ols_100_oracle_lower_tail_miss\endcsname{0.0417}
\expandafter\def\csname simnum@e1_nested_ols_100_oracle_upper_tail_miss\endcsname{0.0347}
\expandafter\def\csname simnum@e1_nested_ols_100_oracle_average_length\endcsname{0.18}
\expandafter\def\csname simnum@e1_nested_ols_100_oracle_median_length\endcsname{0.18}
\expandafter\def\csname simnum@e1_nested_ols_100_oracle_length_mcse\endcsname{\ensuremath{2.524\times10^{-19}}}
\expandafter\def\csname simnum@e1_nested_ols_100_oracle_failure_rate\endcsname{0.000}
\expandafter\def\csname simnum@e1_nested_ols_100_oracle_coverage_given_valid\endcsname{0.924}
\expandafter\def\csname simnum@e1_nested_ols_100_naive_coverage\endcsname{0.832}
\expandafter\def\csname simnum@e1_nested_ols_100_naive_coverage_mcse\endcsname{0.007}
\expandafter\def\csname simnum@e1_nested_ols_100_naive_lower_tail_miss\endcsname{0.1203}
\expandafter\def\csname simnum@e1_nested_ols_100_naive_upper_tail_miss\endcsname{0.0480}
\expandafter\def\csname simnum@e1_nested_ols_100_naive_average_length\endcsname{0.1267}
\expandafter\def\csname simnum@e1_nested_ols_100_naive_median_length\endcsname{0.1185}
\expandafter\def\csname simnum@e1_nested_ols_100_naive_length_mcse\endcsname{0.0009526}
\expandafter\def\csname simnum@e1_nested_ols_100_naive_failure_rate\endcsname{0.000}
\expandafter\def\csname simnum@e1_nested_ols_100_naive_coverage_given_valid\endcsname{0.832}
\expandafter\def\csname simnum@e1_nested_ols_100_plugin_coverage\endcsname{0.917}
\expandafter\def\csname simnum@e1_nested_ols_100_plugin_coverage_mcse\endcsname{0.005}
\expandafter\def\csname simnum@e1_nested_ols_100_plugin_lower_tail_miss\endcsname{0.0400}
\expandafter\def\csname simnum@e1_nested_ols_100_plugin_upper_tail_miss\endcsname{0.0433}
\expandafter\def\csname simnum@e1_nested_ols_100_plugin_average_length\endcsname{0.1743}
\expandafter\def\csname simnum@e1_nested_ols_100_plugin_median_length\endcsname{0.1705}
\expandafter\def\csname simnum@e1_nested_ols_100_plugin_length_mcse\endcsname{0.0006527}
\expandafter\def\csname simnum@e1_nested_ols_100_plugin_failure_rate\endcsname{0.000}
\expandafter\def\csname simnum@e1_nested_ols_100_plugin_coverage_given_valid\endcsname{0.917}
\expandafter\def\csname simnum@e1_nested_ols_200_oracle_coverage\endcsname{0.935}
\expandafter\def\csname simnum@e1_nested_ols_200_oracle_coverage_mcse\endcsname{0.005}
\expandafter\def\csname simnum@e1_nested_ols_200_oracle_lower_tail_miss\endcsname{0.0377}
\expandafter\def\csname simnum@e1_nested_ols_200_oracle_upper_tail_miss\endcsname{0.0277}
\expandafter\def\csname simnum@e1_nested_ols_200_oracle_average_length\endcsname{0.09002}
\expandafter\def\csname simnum@e1_nested_ols_200_oracle_median_length\endcsname{0.09002}
\expandafter\def\csname simnum@e1_nested_ols_200_oracle_length_mcse\endcsname{\ensuremath{1.221\times10^{-19}}}
\expandafter\def\csname simnum@e1_nested_ols_200_oracle_failure_rate\endcsname{0.000}
\expandafter\def\csname simnum@e1_nested_ols_200_oracle_coverage_given_valid\endcsname{0.935}
\expandafter\def\csname simnum@e1_nested_ols_200_naive_coverage\endcsname{0.822}
\expandafter\def\csname simnum@e1_nested_ols_200_naive_coverage_mcse\endcsname{0.007}
\expandafter\def\csname simnum@e1_nested_ols_200_naive_lower_tail_miss\endcsname{0.1423}
\expandafter\def\csname simnum@e1_nested_ols_200_naive_upper_tail_miss\endcsname{0.0360}
\expandafter\def\csname simnum@e1_nested_ols_200_naive_average_length\endcsname{0.05947}
\expandafter\def\csname simnum@e1_nested_ols_200_naive_median_length\endcsname{0.05499}
\expandafter\def\csname simnum@e1_nested_ols_200_naive_length_mcse\endcsname{0.0004462}
\expandafter\def\csname simnum@e1_nested_ols_200_naive_failure_rate\endcsname{0.000}
\expandafter\def\csname simnum@e1_nested_ols_200_naive_coverage_given_valid\endcsname{0.822}
\expandafter\def\csname simnum@e1_nested_ols_200_plugin_coverage\endcsname{0.933}
\expandafter\def\csname simnum@e1_nested_ols_200_plugin_coverage_mcse\endcsname{0.005}
\expandafter\def\csname simnum@e1_nested_ols_200_plugin_lower_tail_miss\endcsname{0.0357}
\expandafter\def\csname simnum@e1_nested_ols_200_plugin_upper_tail_miss\endcsname{0.0313}
\expandafter\def\csname simnum@e1_nested_ols_200_plugin_average_length\endcsname{0.08869}
\expandafter\def\csname simnum@e1_nested_ols_200_plugin_median_length\endcsname{0.08785}
\expandafter\def\csname simnum@e1_nested_ols_200_plugin_length_mcse\endcsname{0.0002317}
\expandafter\def\csname simnum@e1_nested_ols_200_plugin_failure_rate\endcsname{0.000}
\expandafter\def\csname simnum@e1_nested_ols_200_plugin_coverage_given_valid\endcsname{0.933}
\expandafter\def\csname simnum@e1_nested_ols_500_oracle_coverage\endcsname{0.942}
\expandafter\def\csname simnum@e1_nested_ols_500_oracle_coverage_mcse\endcsname{0.004}
\expandafter\def\csname simnum@e1_nested_ols_500_oracle_lower_tail_miss\endcsname{0.0327}
\expandafter\def\csname simnum@e1_nested_ols_500_oracle_upper_tail_miss\endcsname{0.0253}
\expandafter\def\csname simnum@e1_nested_ols_500_oracle_average_length\endcsname{0.03601}
\expandafter\def\csname simnum@e1_nested_ols_500_oracle_median_length\endcsname{0.03601}
\expandafter\def\csname simnum@e1_nested_ols_500_oracle_length_mcse\endcsname{\ensuremath{1.334\times10^{-19}}}
\expandafter\def\csname simnum@e1_nested_ols_500_oracle_failure_rate\endcsname{0.000}
\expandafter\def\csname simnum@e1_nested_ols_500_oracle_coverage_given_valid\endcsname{0.942}
\expandafter\def\csname simnum@e1_nested_ols_500_naive_coverage\endcsname{0.825}
\expandafter\def\csname simnum@e1_nested_ols_500_naive_coverage_mcse\endcsname{0.007}
\expandafter\def\csname simnum@e1_nested_ols_500_naive_lower_tail_miss\endcsname{0.1417}
\expandafter\def\csname simnum@e1_nested_ols_500_naive_upper_tail_miss\endcsname{0.0330}
\expandafter\def\csname simnum@e1_nested_ols_500_naive_average_length\endcsname{0.02362}
\expandafter\def\csname simnum@e1_nested_ols_500_naive_median_length\endcsname{0.022}
\expandafter\def\csname simnum@e1_nested_ols_500_naive_length_mcse\endcsname{0.0001655}
\expandafter\def\csname simnum@e1_nested_ols_500_naive_failure_rate\endcsname{0.000}
\expandafter\def\csname simnum@e1_nested_ols_500_naive_coverage_given_valid\endcsname{0.825}
\expandafter\def\csname simnum@e1_nested_ols_500_plugin_coverage\endcsname{0.942}
\expandafter\def\csname simnum@e1_nested_ols_500_plugin_coverage_mcse\endcsname{0.004}
\expandafter\def\csname simnum@e1_nested_ols_500_plugin_lower_tail_miss\endcsname{0.0303}
\expandafter\def\csname simnum@e1_nested_ols_500_plugin_upper_tail_miss\endcsname{0.0273}
\expandafter\def\csname simnum@e1_nested_ols_500_plugin_average_length\endcsname{0.03578}
\expandafter\def\csname simnum@e1_nested_ols_500_plugin_median_length\endcsname{0.03563}
\expandafter\def\csname simnum@e1_nested_ols_500_plugin_length_mcse\endcsname{\ensuremath{5.85\times10^{-5}}}
\expandafter\def\csname simnum@e1_nested_ols_500_plugin_failure_rate\endcsname{0.000}
\expandafter\def\csname simnum@e1_nested_ols_500_plugin_coverage_given_valid\endcsname{0.942}
\expandafter\def\csname simnum@e1_nested_ols_1000_oracle_coverage\endcsname{0.953}
\expandafter\def\csname simnum@e1_nested_ols_1000_oracle_coverage_mcse\endcsname{0.004}
\expandafter\def\csname simnum@e1_nested_ols_1000_oracle_lower_tail_miss\endcsname{0.0250}
\expandafter\def\csname simnum@e1_nested_ols_1000_oracle_upper_tail_miss\endcsname{0.0217}
\expandafter\def\csname simnum@e1_nested_ols_1000_oracle_average_length\endcsname{0.018}
\expandafter\def\csname simnum@e1_nested_ols_1000_oracle_median_length\endcsname{0.018}
\expandafter\def\csname simnum@e1_nested_ols_1000_oracle_length_mcse\endcsname{\ensuremath{6.531\times10^{-20}}}
\expandafter\def\csname simnum@e1_nested_ols_1000_oracle_failure_rate\endcsname{0.000}
\expandafter\def\csname simnum@e1_nested_ols_1000_oracle_coverage_given_valid\endcsname{0.953}
\expandafter\def\csname simnum@e1_nested_ols_1000_naive_coverage\endcsname{0.835}
\expandafter\def\csname simnum@e1_nested_ols_1000_naive_coverage_mcse\endcsname{0.007}
\expandafter\def\csname simnum@e1_nested_ols_1000_naive_lower_tail_miss\endcsname{0.1350}
\expandafter\def\csname simnum@e1_nested_ols_1000_naive_upper_tail_miss\endcsname{0.0300}
\expandafter\def\csname simnum@e1_nested_ols_1000_naive_average_length\endcsname{0.01157}
\expandafter\def\csname simnum@e1_nested_ols_1000_naive_median_length\endcsname{0.01085}
\expandafter\def\csname simnum@e1_nested_ols_1000_naive_length_mcse\endcsname{\ensuremath{8.256\times10^{-5}}}
\expandafter\def\csname simnum@e1_nested_ols_1000_naive_failure_rate\endcsname{0.000}
\expandafter\def\csname simnum@e1_nested_ols_1000_naive_coverage_given_valid\endcsname{0.835}
\expandafter\def\csname simnum@e1_nested_ols_1000_plugin_coverage\endcsname{0.953}
\expandafter\def\csname simnum@e1_nested_ols_1000_plugin_coverage_mcse\endcsname{0.004}
\expandafter\def\csname simnum@e1_nested_ols_1000_plugin_lower_tail_miss\endcsname{0.0233}
\expandafter\def\csname simnum@e1_nested_ols_1000_plugin_upper_tail_miss\endcsname{0.0237}
\expandafter\def\csname simnum@e1_nested_ols_1000_plugin_average_length\endcsname{0.0179}
\expandafter\def\csname simnum@e1_nested_ols_1000_plugin_median_length\endcsname{0.01787}
\expandafter\def\csname simnum@e1_nested_ols_1000_plugin_length_mcse\endcsname{\ensuremath{2.111\times10^{-5}}}
\expandafter\def\csname simnum@e1_nested_ols_1000_plugin_failure_rate\endcsname{0.000}
\expandafter\def\csname simnum@e1_nested_ols_1000_plugin_coverage_given_valid\endcsname{0.953}
\expandafter\def\csname simnum@e1_nested_ols_2000_oracle_coverage\endcsname{0.955}
\expandafter\def\csname simnum@e1_nested_ols_2000_oracle_coverage_mcse\endcsname{0.004}
\expandafter\def\csname simnum@e1_nested_ols_2000_oracle_lower_tail_miss\endcsname{0.0207}
\expandafter\def\csname simnum@e1_nested_ols_2000_oracle_upper_tail_miss\endcsname{0.0243}
\expandafter\def\csname simnum@e1_nested_ols_2000_oracle_average_length\endcsname{0.009002}
\expandafter\def\csname simnum@e1_nested_ols_2000_oracle_median_length\endcsname{0.009002}
\expandafter\def\csname simnum@e1_nested_ols_2000_oracle_length_mcse\endcsname{\ensuremath{3.284\times10^{-20}}}
\expandafter\def\csname simnum@e1_nested_ols_2000_oracle_failure_rate\endcsname{0.000}
\expandafter\def\csname simnum@e1_nested_ols_2000_oracle_coverage_given_valid\endcsname{0.955}
\expandafter\def\csname simnum@e1_nested_ols_2000_naive_coverage\endcsname{0.845}
\expandafter\def\csname simnum@e1_nested_ols_2000_naive_coverage_mcse\endcsname{0.007}
\expandafter\def\csname simnum@e1_nested_ols_2000_naive_lower_tail_miss\endcsname{0.1227}
\expandafter\def\csname simnum@e1_nested_ols_2000_naive_upper_tail_miss\endcsname{0.0323}
\expandafter\def\csname simnum@e1_nested_ols_2000_naive_average_length\endcsname{0.005874}
\expandafter\def\csname simnum@e1_nested_ols_2000_naive_median_length\endcsname{0.005476}
\expandafter\def\csname simnum@e1_nested_ols_2000_naive_length_mcse\endcsname{\ensuremath{4.124\times10^{-5}}}
\expandafter\def\csname simnum@e1_nested_ols_2000_naive_failure_rate\endcsname{0.000}
\expandafter\def\csname simnum@e1_nested_ols_2000_naive_coverage_given_valid\endcsname{0.845}
\expandafter\def\csname simnum@e1_nested_ols_2000_plugin_coverage\endcsname{0.952}
\expandafter\def\csname simnum@e1_nested_ols_2000_plugin_coverage_mcse\endcsname{0.004}
\expandafter\def\csname simnum@e1_nested_ols_2000_plugin_lower_tail_miss\endcsname{0.0213}
\expandafter\def\csname simnum@e1_nested_ols_2000_plugin_upper_tail_miss\endcsname{0.0270}
\expandafter\def\csname simnum@e1_nested_ols_2000_plugin_average_length\endcsname{0.00899}
\expandafter\def\csname simnum@e1_nested_ols_2000_plugin_median_length\endcsname{0.008996}
\expandafter\def\csname simnum@e1_nested_ols_2000_plugin_length_mcse\endcsname{\ensuremath{7.667\times10^{-6}}}
\expandafter\def\csname simnum@e1_nested_ols_2000_plugin_failure_rate\endcsname{0.000}
\expandafter\def\csname simnum@e1_nested_ols_2000_plugin_coverage_given_valid\endcsname{0.952}
\expandafter\def\csname simnum@e1_nested_ols_5000_oracle_coverage\endcsname{0.944}
\expandafter\def\csname simnum@e1_nested_ols_5000_oracle_coverage_mcse\endcsname{0.004}
\expandafter\def\csname simnum@e1_nested_ols_5000_oracle_lower_tail_miss\endcsname{0.0307}
\expandafter\def\csname simnum@e1_nested_ols_5000_oracle_upper_tail_miss\endcsname{0.0253}
\expandafter\def\csname simnum@e1_nested_ols_5000_oracle_average_length\endcsname{0.003601}
\expandafter\def\csname simnum@e1_nested_ols_5000_oracle_median_length\endcsname{0.003601}
\expandafter\def\csname simnum@e1_nested_ols_5000_oracle_length_mcse\endcsname{\ensuremath{4.57\times10^{-21}}}
\expandafter\def\csname simnum@e1_nested_ols_5000_oracle_failure_rate\endcsname{0.000}
\expandafter\def\csname simnum@e1_nested_ols_5000_oracle_coverage_given_valid\endcsname{0.944}
\expandafter\def\csname simnum@e1_nested_ols_5000_naive_coverage\endcsname{0.827}
\expandafter\def\csname simnum@e1_nested_ols_5000_naive_coverage_mcse\endcsname{0.007}
\expandafter\def\csname simnum@e1_nested_ols_5000_naive_lower_tail_miss\endcsname{0.1450}
\expandafter\def\csname simnum@e1_nested_ols_5000_naive_upper_tail_miss\endcsname{0.0283}
\expandafter\def\csname simnum@e1_nested_ols_5000_naive_average_length\endcsname{0.00232}
\expandafter\def\csname simnum@e1_nested_ols_5000_naive_median_length\endcsname{0.002166}
\expandafter\def\csname simnum@e1_nested_ols_5000_naive_length_mcse\endcsname{\ensuremath{1.606\times10^{-5}}}
\expandafter\def\csname simnum@e1_nested_ols_5000_naive_failure_rate\endcsname{0.000}
\expandafter\def\csname simnum@e1_nested_ols_5000_naive_coverage_given_valid\endcsname{0.827}
\expandafter\def\csname simnum@e1_nested_ols_5000_plugin_coverage\endcsname{0.942}
\expandafter\def\csname simnum@e1_nested_ols_5000_plugin_coverage_mcse\endcsname{0.004}
\expandafter\def\csname simnum@e1_nested_ols_5000_plugin_lower_tail_miss\endcsname{0.0333}
\expandafter\def\csname simnum@e1_nested_ols_5000_plugin_upper_tail_miss\endcsname{0.0250}
\expandafter\def\csname simnum@e1_nested_ols_5000_plugin_average_length\endcsname{0.003599}
\expandafter\def\csname simnum@e1_nested_ols_5000_plugin_median_length\endcsname{0.003597}
\expandafter\def\csname simnum@e1_nested_ols_5000_plugin_length_mcse\endcsname{\ensuremath{2.085\times10^{-6}}}
\expandafter\def\csname simnum@e1_nested_ols_5000_plugin_failure_rate\endcsname{0.000}
\expandafter\def\csname simnum@e1_nested_ols_5000_plugin_coverage_given_valid\endcsname{0.942}
\expandafter\def\csname simnum@e4_rho0_100_oracle_coverage\endcsname{0.959}
\expandafter\def\csname simnum@e4_rho0_100_oracle_coverage_mcse\endcsname{0.004}
\expandafter\def\csname simnum@e4_rho0_100_oracle_lower_tail_miss\endcsname{0.0220}
\expandafter\def\csname simnum@e4_rho0_100_oracle_upper_tail_miss\endcsname{0.0193}
\expandafter\def\csname simnum@e4_rho0_100_oracle_average_length\endcsname{0.1506}
\expandafter\def\csname simnum@e4_rho0_100_oracle_median_length\endcsname{0.1506}
\expandafter\def\csname simnum@e4_rho0_100_oracle_length_mcse\endcsname{\ensuremath{3.01\times10^{-19}}}
\expandafter\def\csname simnum@e4_rho0_100_oracle_failure_rate\endcsname{0.000}
\expandafter\def\csname simnum@e4_rho0_100_oracle_coverage_given_valid\endcsname{0.959}
\expandafter\def\csname simnum@e4_rho0_100_mixed_coverage\endcsname{0.961}
\expandafter\def\csname simnum@e4_rho0_100_mixed_coverage_mcse\endcsname{0.004}
\expandafter\def\csname simnum@e4_rho0_100_mixed_lower_tail_miss\endcsname{0.0193}
\expandafter\def\csname simnum@e4_rho0_100_mixed_upper_tail_miss\endcsname{0.0197}
\expandafter\def\csname simnum@e4_rho0_100_mixed_average_length\endcsname{0.1498}
\expandafter\def\csname simnum@e4_rho0_100_mixed_median_length\endcsname{0.1491}
\expandafter\def\csname simnum@e4_rho0_100_mixed_length_mcse\endcsname{0.0003477}
\expandafter\def\csname simnum@e4_rho0_100_mixed_failure_rate\endcsname{0.000}
\expandafter\def\csname simnum@e4_rho0_100_mixed_coverage_given_valid\endcsname{0.961}
\expandafter\def\csname simnum@e4_rho0_100_within_coverage\endcsname{0.914}
\expandafter\def\csname simnum@e4_rho0_100_within_coverage_mcse\endcsname{0.005}
\expandafter\def\csname simnum@e4_rho0_100_within_lower_tail_miss\endcsname{0.0443}
\expandafter\def\csname simnum@e4_rho0_100_within_upper_tail_miss\endcsname{0.0413}
\expandafter\def\csname simnum@e4_rho0_100_within_average_length\endcsname{0.1077}
\expandafter\def\csname simnum@e4_rho0_100_within_median_length\endcsname{0.101}
\expandafter\def\csname simnum@e4_rho0_100_within_length_mcse\endcsname{0.0005998}
\expandafter\def\csname simnum@e4_rho0_100_within_failure_rate\endcsname{0.000}
\expandafter\def\csname simnum@e4_rho0_100_within_coverage_given_valid\endcsname{0.914}
\expandafter\def\csname simnum@e4_rho0_100_gaussian_reference_coverage\endcsname{0.959}
\expandafter\def\csname simnum@e4_rho0_100_gaussian_reference_coverage_mcse\endcsname{0.004}
\expandafter\def\csname simnum@e4_rho0_100_gaussian_reference_lower_tail_miss\endcsname{0.0093}
\expandafter\def\csname simnum@e4_rho0_100_gaussian_reference_upper_tail_miss\endcsname{0.0317}
\expandafter\def\csname simnum@e4_rho0_100_gaussian_reference_average_length\endcsname{0.1467}
\expandafter\def\csname simnum@e4_rho0_100_gaussian_reference_median_length\endcsname{0.1467}
\expandafter\def\csname simnum@e4_rho0_100_gaussian_reference_length_mcse\endcsname{0}
\expandafter\def\csname simnum@e4_rho0_100_gaussian_reference_failure_rate\endcsname{0.000}
\expandafter\def\csname simnum@e4_rho0_100_gaussian_reference_coverage_given_valid\endcsname{0.959}
\expandafter\def\csname simnum@e4_rho0_200_oracle_coverage\endcsname{0.950}
\expandafter\def\csname simnum@e4_rho0_200_oracle_coverage_mcse\endcsname{0.004}
\expandafter\def\csname simnum@e4_rho0_200_oracle_lower_tail_miss\endcsname{0.0300}
\expandafter\def\csname simnum@e4_rho0_200_oracle_upper_tail_miss\endcsname{0.0203}
\expandafter\def\csname simnum@e4_rho0_200_oracle_average_length\endcsname{0.07532}
\expandafter\def\csname simnum@e4_rho0_200_oracle_median_length\endcsname{0.07532}
\expandafter\def\csname simnum@e4_rho0_200_oracle_length_mcse\endcsname{\ensuremath{1.496\times10^{-19}}}
\expandafter\def\csname simnum@e4_rho0_200_oracle_failure_rate\endcsname{0.000}
\expandafter\def\csname simnum@e4_rho0_200_oracle_coverage_given_valid\endcsname{0.950}
\expandafter\def\csname simnum@e4_rho0_200_mixed_coverage\endcsname{0.953}
\expandafter\def\csname simnum@e4_rho0_200_mixed_coverage_mcse\endcsname{0.004}
\expandafter\def\csname simnum@e4_rho0_200_mixed_lower_tail_miss\endcsname{0.0253}
\expandafter\def\csname simnum@e4_rho0_200_mixed_upper_tail_miss\endcsname{0.0220}
\expandafter\def\csname simnum@e4_rho0_200_mixed_average_length\endcsname{0.07532}
\expandafter\def\csname simnum@e4_rho0_200_mixed_median_length\endcsname{0.07496}
\expandafter\def\csname simnum@e4_rho0_200_mixed_length_mcse\endcsname{0.0001244}
\expandafter\def\csname simnum@e4_rho0_200_mixed_failure_rate\endcsname{0.000}
\expandafter\def\csname simnum@e4_rho0_200_mixed_coverage_given_valid\endcsname{0.953}
\expandafter\def\csname simnum@e4_rho0_200_within_coverage\endcsname{0.909}
\expandafter\def\csname simnum@e4_rho0_200_within_coverage_mcse\endcsname{0.005}
\expandafter\def\csname simnum@e4_rho0_200_within_lower_tail_miss\endcsname{0.0597}
\expandafter\def\csname simnum@e4_rho0_200_within_upper_tail_miss\endcsname{0.0317}
\expandafter\def\csname simnum@e4_rho0_200_within_average_length\endcsname{0.05403}
\expandafter\def\csname simnum@e4_rho0_200_within_median_length\endcsname{0.05021}
\expandafter\def\csname simnum@e4_rho0_200_within_length_mcse\endcsname{0.0002829}
\expandafter\def\csname simnum@e4_rho0_200_within_failure_rate\endcsname{0.000}
\expandafter\def\csname simnum@e4_rho0_200_within_coverage_given_valid\endcsname{0.909}
\expandafter\def\csname simnum@e4_rho0_200_gaussian_reference_coverage\endcsname{0.943}
\expandafter\def\csname simnum@e4_rho0_200_gaussian_reference_coverage_mcse\endcsname{0.004}
\expandafter\def\csname simnum@e4_rho0_200_gaussian_reference_lower_tail_miss\endcsname{0.0157}
\expandafter\def\csname simnum@e4_rho0_200_gaussian_reference_upper_tail_miss\endcsname{0.0417}
\expandafter\def\csname simnum@e4_rho0_200_gaussian_reference_average_length\endcsname{0.07334}
\expandafter\def\csname simnum@e4_rho0_200_gaussian_reference_median_length\endcsname{0.07334}
\expandafter\def\csname simnum@e4_rho0_200_gaussian_reference_length_mcse\endcsname{0}
\expandafter\def\csname simnum@e4_rho0_200_gaussian_reference_failure_rate\endcsname{0.000}
\expandafter\def\csname simnum@e4_rho0_200_gaussian_reference_coverage_given_valid\endcsname{0.943}
\expandafter\def\csname simnum@e4_rho0_500_oracle_coverage\endcsname{0.954}
\expandafter\def\csname simnum@e4_rho0_500_oracle_coverage_mcse\endcsname{0.004}
\expandafter\def\csname simnum@e4_rho0_500_oracle_lower_tail_miss\endcsname{0.0250}
\expandafter\def\csname simnum@e4_rho0_500_oracle_upper_tail_miss\endcsname{0.0210}
\expandafter\def\csname simnum@e4_rho0_500_oracle_average_length\endcsname{0.03013}
\expandafter\def\csname simnum@e4_rho0_500_oracle_median_length\endcsname{0.03013}
\expandafter\def\csname simnum@e4_rho0_500_oracle_length_mcse\endcsname{\ensuremath{5.425\times10^{-21}}}
\expandafter\def\csname simnum@e4_rho0_500_oracle_failure_rate\endcsname{0.000}
\expandafter\def\csname simnum@e4_rho0_500_oracle_coverage_given_valid\endcsname{0.954}
\expandafter\def\csname simnum@e4_rho0_500_mixed_coverage\endcsname{0.955}
\expandafter\def\csname simnum@e4_rho0_500_mixed_coverage_mcse\endcsname{0.004}
\expandafter\def\csname simnum@e4_rho0_500_mixed_lower_tail_miss\endcsname{0.0240}
\expandafter\def\csname simnum@e4_rho0_500_mixed_upper_tail_miss\endcsname{0.0210}
\expandafter\def\csname simnum@e4_rho0_500_mixed_average_length\endcsname{0.03011}
\expandafter\def\csname simnum@e4_rho0_500_mixed_median_length\endcsname{0.03004}
\expandafter\def\csname simnum@e4_rho0_500_mixed_length_mcse\endcsname{\ensuremath{3.233\times10^{-5}}}
\expandafter\def\csname simnum@e4_rho0_500_mixed_failure_rate\endcsname{0.000}
\expandafter\def\csname simnum@e4_rho0_500_mixed_coverage_given_valid\endcsname{0.955}
\expandafter\def\csname simnum@e4_rho0_500_within_coverage\endcsname{0.915}
\expandafter\def\csname simnum@e4_rho0_500_within_coverage_mcse\endcsname{0.005}
\expandafter\def\csname simnum@e4_rho0_500_within_lower_tail_miss\endcsname{0.0563}
\expandafter\def\csname simnum@e4_rho0_500_within_upper_tail_miss\endcsname{0.0283}
\expandafter\def\csname simnum@e4_rho0_500_within_average_length\endcsname{0.02191}
\expandafter\def\csname simnum@e4_rho0_500_within_median_length\endcsname{0.02018}
\expandafter\def\csname simnum@e4_rho0_500_within_length_mcse\endcsname{0.00011}
\expandafter\def\csname simnum@e4_rho0_500_within_failure_rate\endcsname{0.000}
\expandafter\def\csname simnum@e4_rho0_500_within_coverage_given_valid\endcsname{0.915}
\expandafter\def\csname simnum@e4_rho0_500_gaussian_reference_coverage\endcsname{0.950}
\expandafter\def\csname simnum@e4_rho0_500_gaussian_reference_coverage_mcse\endcsname{0.004}
\expandafter\def\csname simnum@e4_rho0_500_gaussian_reference_lower_tail_miss\endcsname{0.0153}
\expandafter\def\csname simnum@e4_rho0_500_gaussian_reference_upper_tail_miss\endcsname{0.0350}
\expandafter\def\csname simnum@e4_rho0_500_gaussian_reference_average_length\endcsname{0.02933}
\expandafter\def\csname simnum@e4_rho0_500_gaussian_reference_median_length\endcsname{0.02933}
\expandafter\def\csname simnum@e4_rho0_500_gaussian_reference_length_mcse\endcsname{\ensuremath{7.434\times10^{-20}}}
\expandafter\def\csname simnum@e4_rho0_500_gaussian_reference_failure_rate\endcsname{0.000}
\expandafter\def\csname simnum@e4_rho0_500_gaussian_reference_coverage_given_valid\endcsname{0.950}
\expandafter\def\csname simnum@e4_rho0_1000_oracle_coverage\endcsname{0.953}
\expandafter\def\csname simnum@e4_rho0_1000_oracle_coverage_mcse\endcsname{0.004}
\expandafter\def\csname simnum@e4_rho0_1000_oracle_lower_tail_miss\endcsname{0.0227}
\expandafter\def\csname simnum@e4_rho0_1000_oracle_upper_tail_miss\endcsname{0.0243}
\expandafter\def\csname simnum@e4_rho0_1000_oracle_average_length\endcsname{0.01506}
\expandafter\def\csname simnum@e4_rho0_1000_oracle_median_length\endcsname{0.01506}
\expandafter\def\csname simnum@e4_rho0_1000_oracle_length_mcse\endcsname{\ensuremath{2.774\times10^{-21}}}
\expandafter\def\csname simnum@e4_rho0_1000_oracle_failure_rate\endcsname{0.000}
\expandafter\def\csname simnum@e4_rho0_1000_oracle_coverage_given_valid\endcsname{0.953}
\expandafter\def\csname simnum@e4_rho0_1000_mixed_coverage\endcsname{0.956}
\expandafter\def\csname simnum@e4_rho0_1000_mixed_coverage_mcse\endcsname{0.004}
\expandafter\def\csname simnum@e4_rho0_1000_mixed_lower_tail_miss\endcsname{0.0187}
\expandafter\def\csname simnum@e4_rho0_1000_mixed_upper_tail_miss\endcsname{0.0253}
\expandafter\def\csname simnum@e4_rho0_1000_mixed_average_length\endcsname{0.01506}
\expandafter\def\csname simnum@e4_rho0_1000_mixed_median_length\endcsname{0.01504}
\expandafter\def\csname simnum@e4_rho0_1000_mixed_length_mcse\endcsname{\ensuremath{1.173\times10^{-5}}}
\expandafter\def\csname simnum@e4_rho0_1000_mixed_failure_rate\endcsname{0.000}
\expandafter\def\csname simnum@e4_rho0_1000_mixed_coverage_given_valid\endcsname{0.956}
\expandafter\def\csname simnum@e4_rho0_1000_within_coverage\endcsname{0.913}
\expandafter\def\csname simnum@e4_rho0_1000_within_coverage_mcse\endcsname{0.005}
\expandafter\def\csname simnum@e4_rho0_1000_within_lower_tail_miss\endcsname{0.0577}
\expandafter\def\csname simnum@e4_rho0_1000_within_upper_tail_miss\endcsname{0.0297}
\expandafter\def\csname simnum@e4_rho0_1000_within_average_length\endcsname{0.01104}
\expandafter\def\csname simnum@e4_rho0_1000_within_median_length\endcsname{0.01006}
\expandafter\def\csname simnum@e4_rho0_1000_within_length_mcse\endcsname{\ensuremath{5.693\times10^{-5}}}
\expandafter\def\csname simnum@e4_rho0_1000_within_failure_rate\endcsname{0.000}
\expandafter\def\csname simnum@e4_rho0_1000_within_coverage_given_valid\endcsname{0.913}
\expandafter\def\csname simnum@e4_rho0_1000_gaussian_reference_coverage\endcsname{0.952}
\expandafter\def\csname simnum@e4_rho0_1000_gaussian_reference_coverage_mcse\endcsname{0.004}
\expandafter\def\csname simnum@e4_rho0_1000_gaussian_reference_lower_tail_miss\endcsname{0.0097}
\expandafter\def\csname simnum@e4_rho0_1000_gaussian_reference_upper_tail_miss\endcsname{0.0383}
\expandafter\def\csname simnum@e4_rho0_1000_gaussian_reference_average_length\endcsname{0.01467}
\expandafter\def\csname simnum@e4_rho0_1000_gaussian_reference_median_length\endcsname{0.01467}
\expandafter\def\csname simnum@e4_rho0_1000_gaussian_reference_length_mcse\endcsname{\ensuremath{3.673\times10^{-20}}}
\expandafter\def\csname simnum@e4_rho0_1000_gaussian_reference_failure_rate\endcsname{0.000}
\expandafter\def\csname simnum@e4_rho0_1000_gaussian_reference_coverage_given_valid\endcsname{0.952}
\expandafter\def\csname simnum@e4_rho0_2000_oracle_coverage\endcsname{0.957}
\expandafter\def\csname simnum@e4_rho0_2000_oracle_coverage_mcse\endcsname{0.004}
\expandafter\def\csname simnum@e4_rho0_2000_oracle_lower_tail_miss\endcsname{0.0217}
\expandafter\def\csname simnum@e4_rho0_2000_oracle_upper_tail_miss\endcsname{0.0213}
\expandafter\def\csname simnum@e4_rho0_2000_oracle_average_length\endcsname{0.007532}
\expandafter\def\csname simnum@e4_rho0_2000_oracle_median_length\endcsname{0.007532}
\expandafter\def\csname simnum@e4_rho0_2000_oracle_length_mcse\endcsname{\ensuremath{1.227\times10^{-21}}}
\expandafter\def\csname simnum@e4_rho0_2000_oracle_failure_rate\endcsname{0.000}
\expandafter\def\csname simnum@e4_rho0_2000_oracle_coverage_given_valid\endcsname{0.957}
\expandafter\def\csname simnum@e4_rho0_2000_mixed_coverage\endcsname{0.956}
\expandafter\def\csname simnum@e4_rho0_2000_mixed_coverage_mcse\endcsname{0.004}
\expandafter\def\csname simnum@e4_rho0_2000_mixed_lower_tail_miss\endcsname{0.0210}
\expandafter\def\csname simnum@e4_rho0_2000_mixed_upper_tail_miss\endcsname{0.0227}
\expandafter\def\csname simnum@e4_rho0_2000_mixed_average_length\endcsname{0.007531}
\expandafter\def\csname simnum@e4_rho0_2000_mixed_median_length\endcsname{0.00753}
\expandafter\def\csname simnum@e4_rho0_2000_mixed_length_mcse\endcsname{\ensuremath{4.346\times10^{-6}}}
\expandafter\def\csname simnum@e4_rho0_2000_mixed_failure_rate\endcsname{0.000}
\expandafter\def\csname simnum@e4_rho0_2000_mixed_coverage_given_valid\endcsname{0.956}
\expandafter\def\csname simnum@e4_rho0_2000_within_coverage\endcsname{0.922}
\expandafter\def\csname simnum@e4_rho0_2000_within_coverage_mcse\endcsname{0.005}
\expandafter\def\csname simnum@e4_rho0_2000_within_lower_tail_miss\endcsname{0.0520}
\expandafter\def\csname simnum@e4_rho0_2000_within_upper_tail_miss\endcsname{0.0263}
\expandafter\def\csname simnum@e4_rho0_2000_within_average_length\endcsname{0.005562}
\expandafter\def\csname simnum@e4_rho0_2000_within_median_length\endcsname{0.005061}
\expandafter\def\csname simnum@e4_rho0_2000_within_length_mcse\endcsname{\ensuremath{2.794\times10^{-5}}}
\expandafter\def\csname simnum@e4_rho0_2000_within_failure_rate\endcsname{0.000}
\expandafter\def\csname simnum@e4_rho0_2000_within_coverage_given_valid\endcsname{0.922}
\expandafter\def\csname simnum@e4_rho0_2000_gaussian_reference_coverage\endcsname{0.954}
\expandafter\def\csname simnum@e4_rho0_2000_gaussian_reference_coverage_mcse\endcsname{0.004}
\expandafter\def\csname simnum@e4_rho0_2000_gaussian_reference_lower_tail_miss\endcsname{0.0087}
\expandafter\def\csname simnum@e4_rho0_2000_gaussian_reference_upper_tail_miss\endcsname{0.0377}
\expandafter\def\csname simnum@e4_rho0_2000_gaussian_reference_average_length\endcsname{0.007334}
\expandafter\def\csname simnum@e4_rho0_2000_gaussian_reference_median_length\endcsname{0.007334}
\expandafter\def\csname simnum@e4_rho0_2000_gaussian_reference_length_mcse\endcsname{\ensuremath{1.834\times10^{-20}}}
\expandafter\def\csname simnum@e4_rho0_2000_gaussian_reference_failure_rate\endcsname{0.000}
\expandafter\def\csname simnum@e4_rho0_2000_gaussian_reference_coverage_given_valid\endcsname{0.954}
\expandafter\def\csname simnum@e4_rho0_5000_oracle_coverage\endcsname{0.952}
\expandafter\def\csname simnum@e4_rho0_5000_oracle_coverage_mcse\endcsname{0.004}
\expandafter\def\csname simnum@e4_rho0_5000_oracle_lower_tail_miss\endcsname{0.0247}
\expandafter\def\csname simnum@e4_rho0_5000_oracle_upper_tail_miss\endcsname{0.0237}
\expandafter\def\csname simnum@e4_rho0_5000_oracle_average_length\endcsname{0.003013}
\expandafter\def\csname simnum@e4_rho0_5000_oracle_median_length\endcsname{0.003013}
\expandafter\def\csname simnum@e4_rho0_5000_oracle_length_mcse\endcsname{\ensuremath{1.08\times10^{-20}}}
\expandafter\def\csname simnum@e4_rho0_5000_oracle_failure_rate\endcsname{0.000}
\expandafter\def\csname simnum@e4_rho0_5000_oracle_coverage_given_valid\endcsname{0.952}
\expandafter\def\csname simnum@e4_rho0_5000_mixed_coverage\endcsname{0.951}
\expandafter\def\csname simnum@e4_rho0_5000_mixed_coverage_mcse\endcsname{0.004}
\expandafter\def\csname simnum@e4_rho0_5000_mixed_lower_tail_miss\endcsname{0.0240}
\expandafter\def\csname simnum@e4_rho0_5000_mixed_upper_tail_miss\endcsname{0.0247}
\expandafter\def\csname simnum@e4_rho0_5000_mixed_average_length\endcsname{0.003012}
\expandafter\def\csname simnum@e4_rho0_5000_mixed_median_length\endcsname{0.003012}
\expandafter\def\csname simnum@e4_rho0_5000_mixed_length_mcse\endcsname{\ensuremath{1.287\times10^{-6}}}
\expandafter\def\csname simnum@e4_rho0_5000_mixed_failure_rate\endcsname{0.000}
\expandafter\def\csname simnum@e4_rho0_5000_mixed_coverage_given_valid\endcsname{0.951}
\expandafter\def\csname simnum@e4_rho0_5000_within_coverage\endcsname{0.916}
\expandafter\def\csname simnum@e4_rho0_5000_within_coverage_mcse\endcsname{0.005}
\expandafter\def\csname simnum@e4_rho0_5000_within_lower_tail_miss\endcsname{0.0587}
\expandafter\def\csname simnum@e4_rho0_5000_within_upper_tail_miss\endcsname{0.0257}
\expandafter\def\csname simnum@e4_rho0_5000_within_average_length\endcsname{0.002249}
\expandafter\def\csname simnum@e4_rho0_5000_within_median_length\endcsname{0.002042}
\expandafter\def\csname simnum@e4_rho0_5000_within_length_mcse\endcsname{\ensuremath{1.132\times10^{-5}}}
\expandafter\def\csname simnum@e4_rho0_5000_within_failure_rate\endcsname{0.000}
\expandafter\def\csname simnum@e4_rho0_5000_within_coverage_given_valid\endcsname{0.916}
\expandafter\def\csname simnum@e4_rho0_5000_gaussian_reference_coverage\endcsname{0.947}
\expandafter\def\csname simnum@e4_rho0_5000_gaussian_reference_coverage_mcse\endcsname{0.004}
\expandafter\def\csname simnum@e4_rho0_5000_gaussian_reference_lower_tail_miss\endcsname{0.0133}
\expandafter\def\csname simnum@e4_rho0_5000_gaussian_reference_upper_tail_miss\endcsname{0.0393}
\expandafter\def\csname simnum@e4_rho0_5000_gaussian_reference_average_length\endcsname{0.002933}
\expandafter\def\csname simnum@e4_rho0_5000_gaussian_reference_median_length\endcsname{0.002933}
\expandafter\def\csname simnum@e4_rho0_5000_gaussian_reference_length_mcse\endcsname{\ensuremath{7.919\times10^{-21}}}
\expandafter\def\csname simnum@e4_rho0_5000_gaussian_reference_failure_rate\endcsname{0.000}
\expandafter\def\csname simnum@e4_rho0_5000_gaussian_reference_coverage_given_valid\endcsname{0.947}
\expandafter\def\csname simnum@e4_rho06_100_oracle_coverage\endcsname{0.961}
\expandafter\def\csname simnum@e4_rho06_100_oracle_coverage_mcse\endcsname{0.004}
\expandafter\def\csname simnum@e4_rho06_100_oracle_lower_tail_miss\endcsname{0.0200}
\expandafter\def\csname simnum@e4_rho06_100_oracle_upper_tail_miss\endcsname{0.0193}
\expandafter\def\csname simnum@e4_rho06_100_oracle_average_length\endcsname{0.1625}
\expandafter\def\csname simnum@e4_rho06_100_oracle_median_length\endcsname{0.1625}
\expandafter\def\csname simnum@e4_rho06_100_oracle_length_mcse\endcsname{\ensuremath{1.634\times10^{-19}}}
\expandafter\def\csname simnum@e4_rho06_100_oracle_failure_rate\endcsname{0.000}
\expandafter\def\csname simnum@e4_rho06_100_oracle_coverage_given_valid\endcsname{0.961}
\expandafter\def\csname simnum@e4_rho06_100_mixed_coverage\endcsname{0.965}
\expandafter\def\csname simnum@e4_rho06_100_mixed_coverage_mcse\endcsname{0.003}
\expandafter\def\csname simnum@e4_rho06_100_mixed_lower_tail_miss\endcsname{0.0160}
\expandafter\def\csname simnum@e4_rho06_100_mixed_upper_tail_miss\endcsname{0.0190}
\expandafter\def\csname simnum@e4_rho06_100_mixed_average_length\endcsname{0.1624}
\expandafter\def\csname simnum@e4_rho06_100_mixed_median_length\endcsname{0.1618}
\expandafter\def\csname simnum@e4_rho06_100_mixed_length_mcse\endcsname{0.0003725}
\expandafter\def\csname simnum@e4_rho06_100_mixed_failure_rate\endcsname{0.000}
\expandafter\def\csname simnum@e4_rho06_100_mixed_coverage_given_valid\endcsname{0.965}
\expandafter\def\csname simnum@e4_rho06_100_within_coverage\endcsname{0.920}
\expandafter\def\csname simnum@e4_rho06_100_within_coverage_mcse\endcsname{0.005}
\expandafter\def\csname simnum@e4_rho06_100_within_lower_tail_miss\endcsname{0.0453}
\expandafter\def\csname simnum@e4_rho06_100_within_upper_tail_miss\endcsname{0.0343}
\expandafter\def\csname simnum@e4_rho06_100_within_average_length\endcsname{0.1098}
\expandafter\def\csname simnum@e4_rho06_100_within_median_length\endcsname{0.1016}
\expandafter\def\csname simnum@e4_rho06_100_within_length_mcse\endcsname{0.0006466}
\expandafter\def\csname simnum@e4_rho06_100_within_failure_rate\endcsname{0.000}
\expandafter\def\csname simnum@e4_rho06_100_within_coverage_given_valid\endcsname{0.920}
\expandafter\def\csname simnum@e4_rho06_100_gaussian_reference_coverage\endcsname{0.961}
\expandafter\def\csname simnum@e4_rho06_100_gaussian_reference_coverage_mcse\endcsname{0.004}
\expandafter\def\csname simnum@e4_rho06_100_gaussian_reference_lower_tail_miss\endcsname{0.0100}
\expandafter\def\csname simnum@e4_rho06_100_gaussian_reference_upper_tail_miss\endcsname{0.0290}
\expandafter\def\csname simnum@e4_rho06_100_gaussian_reference_average_length\endcsname{0.158}
\expandafter\def\csname simnum@e4_rho06_100_gaussian_reference_median_length\endcsname{0.158}
\expandafter\def\csname simnum@e4_rho06_100_gaussian_reference_length_mcse\endcsname{\ensuremath{9.114\times10^{-20}}}
\expandafter\def\csname simnum@e4_rho06_100_gaussian_reference_failure_rate\endcsname{0.000}
\expandafter\def\csname simnum@e4_rho06_100_gaussian_reference_coverage_given_valid\endcsname{0.961}
\expandafter\def\csname simnum@e4_rho06_200_oracle_coverage\endcsname{0.962}
\expandafter\def\csname simnum@e4_rho06_200_oracle_coverage_mcse\endcsname{0.004}
\expandafter\def\csname simnum@e4_rho06_200_oracle_lower_tail_miss\endcsname{0.0207}
\expandafter\def\csname simnum@e4_rho06_200_oracle_upper_tail_miss\endcsname{0.0177}
\expandafter\def\csname simnum@e4_rho06_200_oracle_average_length\endcsname{0.08127}
\expandafter\def\csname simnum@e4_rho06_200_oracle_median_length\endcsname{0.08127}
\expandafter\def\csname simnum@e4_rho06_200_oracle_length_mcse\endcsname{\ensuremath{8.643\times10^{-20}}}
\expandafter\def\csname simnum@e4_rho06_200_oracle_failure_rate\endcsname{0.000}
\expandafter\def\csname simnum@e4_rho06_200_oracle_coverage_given_valid\endcsname{0.962}
\expandafter\def\csname simnum@e4_rho06_200_mixed_coverage\endcsname{0.964}
\expandafter\def\csname simnum@e4_rho06_200_mixed_coverage_mcse\endcsname{0.003}
\expandafter\def\csname simnum@e4_rho06_200_mixed_lower_tail_miss\endcsname{0.0163}
\expandafter\def\csname simnum@e4_rho06_200_mixed_upper_tail_miss\endcsname{0.0193}
\expandafter\def\csname simnum@e4_rho06_200_mixed_average_length\endcsname{0.08088}
\expandafter\def\csname simnum@e4_rho06_200_mixed_median_length\endcsname{0.08066}
\expandafter\def\csname simnum@e4_rho06_200_mixed_length_mcse\endcsname{0.0001333}
\expandafter\def\csname simnum@e4_rho06_200_mixed_failure_rate\endcsname{0.000}
\expandafter\def\csname simnum@e4_rho06_200_mixed_coverage_given_valid\endcsname{0.964}
\expandafter\def\csname simnum@e4_rho06_200_within_coverage\endcsname{0.921}
\expandafter\def\csname simnum@e4_rho06_200_within_coverage_mcse\endcsname{0.005}
\expandafter\def\csname simnum@e4_rho06_200_within_lower_tail_miss\endcsname{0.0503}
\expandafter\def\csname simnum@e4_rho06_200_within_upper_tail_miss\endcsname{0.0287}
\expandafter\def\csname simnum@e4_rho06_200_within_average_length\endcsname{0.05658}
\expandafter\def\csname simnum@e4_rho06_200_within_median_length\endcsname{0.05196}
\expandafter\def\csname simnum@e4_rho06_200_within_length_mcse\endcsname{0.000323}
\expandafter\def\csname simnum@e4_rho06_200_within_failure_rate\endcsname{0.000}
\expandafter\def\csname simnum@e4_rho06_200_within_coverage_given_valid\endcsname{0.921}
\expandafter\def\csname simnum@e4_rho06_200_gaussian_reference_coverage\endcsname{0.958}
\expandafter\def\csname simnum@e4_rho06_200_gaussian_reference_coverage_mcse\endcsname{0.004}
\expandafter\def\csname simnum@e4_rho06_200_gaussian_reference_lower_tail_miss\endcsname{0.0067}
\expandafter\def\csname simnum@e4_rho06_200_gaussian_reference_upper_tail_miss\endcsname{0.0353}
\expandafter\def\csname simnum@e4_rho06_200_gaussian_reference_average_length\endcsname{0.07901}
\expandafter\def\csname simnum@e4_rho06_200_gaussian_reference_median_length\endcsname{0.07901}
\expandafter\def\csname simnum@e4_rho06_200_gaussian_reference_length_mcse\endcsname{\ensuremath{4.83\times10^{-20}}}
\expandafter\def\csname simnum@e4_rho06_200_gaussian_reference_failure_rate\endcsname{0.000}
\expandafter\def\csname simnum@e4_rho06_200_gaussian_reference_coverage_given_valid\endcsname{0.958}
\expandafter\def\csname simnum@e4_rho06_500_oracle_coverage\endcsname{0.964}
\expandafter\def\csname simnum@e4_rho06_500_oracle_coverage_mcse\endcsname{0.003}
\expandafter\def\csname simnum@e4_rho06_500_oracle_lower_tail_miss\endcsname{0.0197}
\expandafter\def\csname simnum@e4_rho06_500_oracle_upper_tail_miss\endcsname{0.0160}
\expandafter\def\csname simnum@e4_rho06_500_oracle_average_length\endcsname{0.03251}
\expandafter\def\csname simnum@e4_rho06_500_oracle_median_length\endcsname{0.03251}
\expandafter\def\csname simnum@e4_rho06_500_oracle_length_mcse\endcsname{\ensuremath{1.115\times10^{-19}}}
\expandafter\def\csname simnum@e4_rho06_500_oracle_failure_rate\endcsname{0.000}
\expandafter\def\csname simnum@e4_rho06_500_oracle_coverage_given_valid\endcsname{0.964}
\expandafter\def\csname simnum@e4_rho06_500_mixed_coverage\endcsname{0.966}
\expandafter\def\csname simnum@e4_rho06_500_mixed_coverage_mcse\endcsname{0.003}
\expandafter\def\csname simnum@e4_rho06_500_mixed_lower_tail_miss\endcsname{0.0177}
\expandafter\def\csname simnum@e4_rho06_500_mixed_upper_tail_miss\endcsname{0.0163}
\expandafter\def\csname simnum@e4_rho06_500_mixed_average_length\endcsname{0.03244}
\expandafter\def\csname simnum@e4_rho06_500_mixed_median_length\endcsname{0.03234}
\expandafter\def\csname simnum@e4_rho06_500_mixed_length_mcse\endcsname{\ensuremath{3.403\times10^{-5}}}
\expandafter\def\csname simnum@e4_rho06_500_mixed_failure_rate\endcsname{0.000}
\expandafter\def\csname simnum@e4_rho06_500_mixed_coverage_given_valid\endcsname{0.966}
\expandafter\def\csname simnum@e4_rho06_500_within_coverage\endcsname{0.924}
\expandafter\def\csname simnum@e4_rho06_500_within_coverage_mcse\endcsname{0.005}
\expandafter\def\csname simnum@e4_rho06_500_within_lower_tail_miss\endcsname{0.0550}
\expandafter\def\csname simnum@e4_rho06_500_within_upper_tail_miss\endcsname{0.0213}
\expandafter\def\csname simnum@e4_rho06_500_within_average_length\endcsname{0.02317}
\expandafter\def\csname simnum@e4_rho06_500_within_median_length\endcsname{0.02099}
\expandafter\def\csname simnum@e4_rho06_500_within_length_mcse\endcsname{0.0001306}
\expandafter\def\csname simnum@e4_rho06_500_within_failure_rate\endcsname{0.000}
\expandafter\def\csname simnum@e4_rho06_500_within_coverage_given_valid\endcsname{0.924}
\expandafter\def\csname simnum@e4_rho06_500_gaussian_reference_coverage\endcsname{0.964}
\expandafter\def\csname simnum@e4_rho06_500_gaussian_reference_coverage_mcse\endcsname{0.003}
\expandafter\def\csname simnum@e4_rho06_500_gaussian_reference_lower_tail_miss\endcsname{0.0060}
\expandafter\def\csname simnum@e4_rho06_500_gaussian_reference_upper_tail_miss\endcsname{0.0303}
\expandafter\def\csname simnum@e4_rho06_500_gaussian_reference_average_length\endcsname{0.0316}
\expandafter\def\csname simnum@e4_rho06_500_gaussian_reference_median_length\endcsname{0.0316}
\expandafter\def\csname simnum@e4_rho06_500_gaussian_reference_length_mcse\endcsname{\ensuremath{1.267\times10^{-19}}}
\expandafter\def\csname simnum@e4_rho06_500_gaussian_reference_failure_rate\endcsname{0.000}
\expandafter\def\csname simnum@e4_rho06_500_gaussian_reference_coverage_given_valid\endcsname{0.964}
\expandafter\def\csname simnum@e4_rho06_1000_oracle_coverage\endcsname{0.959}
\expandafter\def\csname simnum@e4_rho06_1000_oracle_coverage_mcse\endcsname{0.004}
\expandafter\def\csname simnum@e4_rho06_1000_oracle_lower_tail_miss\endcsname{0.0197}
\expandafter\def\csname simnum@e4_rho06_1000_oracle_upper_tail_miss\endcsname{0.0217}
\expandafter\def\csname simnum@e4_rho06_1000_oracle_average_length\endcsname{0.01625}
\expandafter\def\csname simnum@e4_rho06_1000_oracle_median_length\endcsname{0.01625}
\expandafter\def\csname simnum@e4_rho06_1000_oracle_length_mcse\endcsname{\ensuremath{5.582\times10^{-20}}}
\expandafter\def\csname simnum@e4_rho06_1000_oracle_failure_rate\endcsname{0.000}
\expandafter\def\csname simnum@e4_rho06_1000_oracle_coverage_given_valid\endcsname{0.959}
\expandafter\def\csname simnum@e4_rho06_1000_mixed_coverage\endcsname{0.959}
\expandafter\def\csname simnum@e4_rho06_1000_mixed_coverage_mcse\endcsname{0.004}
\expandafter\def\csname simnum@e4_rho06_1000_mixed_lower_tail_miss\endcsname{0.0193}
\expandafter\def\csname simnum@e4_rho06_1000_mixed_upper_tail_miss\endcsname{0.0213}
\expandafter\def\csname simnum@e4_rho06_1000_mixed_average_length\endcsname{0.01623}
\expandafter\def\csname simnum@e4_rho06_1000_mixed_median_length\endcsname{0.01624}
\expandafter\def\csname simnum@e4_rho06_1000_mixed_length_mcse\endcsname{\ensuremath{1.241\times10^{-5}}}
\expandafter\def\csname simnum@e4_rho06_1000_mixed_failure_rate\endcsname{0.000}
\expandafter\def\csname simnum@e4_rho06_1000_mixed_coverage_given_valid\endcsname{0.959}
\expandafter\def\csname simnum@e4_rho06_1000_within_coverage\endcsname{0.918}
\expandafter\def\csname simnum@e4_rho06_1000_within_coverage_mcse\endcsname{0.005}
\expandafter\def\csname simnum@e4_rho06_1000_within_lower_tail_miss\endcsname{0.0560}
\expandafter\def\csname simnum@e4_rho06_1000_within_upper_tail_miss\endcsname{0.0257}
\expandafter\def\csname simnum@e4_rho06_1000_within_average_length\endcsname{0.01173}
\expandafter\def\csname simnum@e4_rho06_1000_within_median_length\endcsname{0.0106}
\expandafter\def\csname simnum@e4_rho06_1000_within_length_mcse\endcsname{\ensuremath{6.68\times10^{-5}}}
\expandafter\def\csname simnum@e4_rho06_1000_within_failure_rate\endcsname{0.000}
\expandafter\def\csname simnum@e4_rho06_1000_within_coverage_given_valid\endcsname{0.918}
\expandafter\def\csname simnum@e4_rho06_1000_gaussian_reference_coverage\endcsname{0.960}
\expandafter\def\csname simnum@e4_rho06_1000_gaussian_reference_coverage_mcse\endcsname{0.004}
\expandafter\def\csname simnum@e4_rho06_1000_gaussian_reference_lower_tail_miss\endcsname{0.0070}
\expandafter\def\csname simnum@e4_rho06_1000_gaussian_reference_upper_tail_miss\endcsname{0.0330}
\expandafter\def\csname simnum@e4_rho06_1000_gaussian_reference_average_length\endcsname{0.0158}
\expandafter\def\csname simnum@e4_rho06_1000_gaussian_reference_median_length\endcsname{0.0158}
\expandafter\def\csname simnum@e4_rho06_1000_gaussian_reference_length_mcse\endcsname{\ensuremath{6.335\times10^{-20}}}
\expandafter\def\csname simnum@e4_rho06_1000_gaussian_reference_failure_rate\endcsname{0.000}
\expandafter\def\csname simnum@e4_rho06_1000_gaussian_reference_coverage_given_valid\endcsname{0.960}
\expandafter\def\csname simnum@e4_rho06_2000_oracle_coverage\endcsname{0.955}
\expandafter\def\csname simnum@e4_rho06_2000_oracle_coverage_mcse\endcsname{0.004}
\expandafter\def\csname simnum@e4_rho06_2000_oracle_lower_tail_miss\endcsname{0.0230}
\expandafter\def\csname simnum@e4_rho06_2000_oracle_upper_tail_miss\endcsname{0.0217}
\expandafter\def\csname simnum@e4_rho06_2000_oracle_average_length\endcsname{0.008127}
\expandafter\def\csname simnum@e4_rho06_2000_oracle_median_length\endcsname{0.008127}
\expandafter\def\csname simnum@e4_rho06_2000_oracle_length_mcse\endcsname{\ensuremath{2.764\times10^{-20}}}
\expandafter\def\csname simnum@e4_rho06_2000_oracle_failure_rate\endcsname{0.000}
\expandafter\def\csname simnum@e4_rho06_2000_oracle_coverage_given_valid\endcsname{0.955}
\expandafter\def\csname simnum@e4_rho06_2000_mixed_coverage\endcsname{0.957}
\expandafter\def\csname simnum@e4_rho06_2000_mixed_coverage_mcse\endcsname{0.004}
\expandafter\def\csname simnum@e4_rho06_2000_mixed_lower_tail_miss\endcsname{0.0207}
\expandafter\def\csname simnum@e4_rho06_2000_mixed_upper_tail_miss\endcsname{0.0220}
\expandafter\def\csname simnum@e4_rho06_2000_mixed_average_length\endcsname{0.008114}
\expandafter\def\csname simnum@e4_rho06_2000_mixed_median_length\endcsname{0.008114}
\expandafter\def\csname simnum@e4_rho06_2000_mixed_length_mcse\endcsname{\ensuremath{4.738\times10^{-6}}}
\expandafter\def\csname simnum@e4_rho06_2000_mixed_failure_rate\endcsname{0.000}
\expandafter\def\csname simnum@e4_rho06_2000_mixed_coverage_given_valid\endcsname{0.957}
\expandafter\def\csname simnum@e4_rho06_2000_within_coverage\endcsname{0.918}
\expandafter\def\csname simnum@e4_rho06_2000_within_coverage_mcse\endcsname{0.005}
\expandafter\def\csname simnum@e4_rho06_2000_within_lower_tail_miss\endcsname{0.0590}
\expandafter\def\csname simnum@e4_rho06_2000_within_upper_tail_miss\endcsname{0.0233}
\expandafter\def\csname simnum@e4_rho06_2000_within_average_length\endcsname{0.005982}
\expandafter\def\csname simnum@e4_rho06_2000_within_median_length\endcsname{0.005408}
\expandafter\def\csname simnum@e4_rho06_2000_within_length_mcse\endcsname{\ensuremath{3.416\times10^{-5}}}
\expandafter\def\csname simnum@e4_rho06_2000_within_failure_rate\endcsname{0.000}
\expandafter\def\csname simnum@e4_rho06_2000_within_coverage_given_valid\endcsname{0.918}
\expandafter\def\csname simnum@e4_rho06_2000_gaussian_reference_coverage\endcsname{0.957}
\expandafter\def\csname simnum@e4_rho06_2000_gaussian_reference_coverage_mcse\endcsname{0.004}
\expandafter\def\csname simnum@e4_rho06_2000_gaussian_reference_lower_tail_miss\endcsname{0.0063}
\expandafter\def\csname simnum@e4_rho06_2000_gaussian_reference_upper_tail_miss\endcsname{0.0363}
\expandafter\def\csname simnum@e4_rho06_2000_gaussian_reference_average_length\endcsname{0.007901}
\expandafter\def\csname simnum@e4_rho06_2000_gaussian_reference_median_length\endcsname{0.007901}
\expandafter\def\csname simnum@e4_rho06_2000_gaussian_reference_length_mcse\endcsname{\ensuremath{3.168\times10^{-20}}}
\expandafter\def\csname simnum@e4_rho06_2000_gaussian_reference_failure_rate\endcsname{0.000}
\expandafter\def\csname simnum@e4_rho06_2000_gaussian_reference_coverage_given_valid\endcsname{0.957}
\expandafter\def\csname simnum@e4_rho06_5000_oracle_coverage\endcsname{0.949}
\expandafter\def\csname simnum@e4_rho06_5000_oracle_coverage_mcse\endcsname{0.004}
\expandafter\def\csname simnum@e4_rho06_5000_oracle_lower_tail_miss\endcsname{0.0290}
\expandafter\def\csname simnum@e4_rho06_5000_oracle_upper_tail_miss\endcsname{0.0217}
\expandafter\def\csname simnum@e4_rho06_5000_oracle_average_length\endcsname{0.003251}
\expandafter\def\csname simnum@e4_rho06_5000_oracle_median_length\endcsname{0.003251}
\expandafter\def\csname simnum@e4_rho06_5000_oracle_length_mcse\endcsname{\ensuremath{3.168\times10^{-20}}}
\expandafter\def\csname simnum@e4_rho06_5000_oracle_failure_rate\endcsname{0.000}
\expandafter\def\csname simnum@e4_rho06_5000_oracle_coverage_given_valid\endcsname{0.949}
\expandafter\def\csname simnum@e4_rho06_5000_mixed_coverage\endcsname{0.949}
\expandafter\def\csname simnum@e4_rho06_5000_mixed_coverage_mcse\endcsname{0.004}
\expandafter\def\csname simnum@e4_rho06_5000_mixed_lower_tail_miss\endcsname{0.0287}
\expandafter\def\csname simnum@e4_rho06_5000_mixed_upper_tail_miss\endcsname{0.0223}
\expandafter\def\csname simnum@e4_rho06_5000_mixed_average_length\endcsname{0.00325}
\expandafter\def\csname simnum@e4_rho06_5000_mixed_median_length\endcsname{0.00325}
\expandafter\def\csname simnum@e4_rho06_5000_mixed_length_mcse\endcsname{\ensuremath{1.393\times10^{-6}}}
\expandafter\def\csname simnum@e4_rho06_5000_mixed_failure_rate\endcsname{0.000}
\expandafter\def\csname simnum@e4_rho06_5000_mixed_coverage_given_valid\endcsname{0.949}
\expandafter\def\csname simnum@e4_rho06_5000_within_coverage\endcsname{0.914}
\expandafter\def\csname simnum@e4_rho06_5000_within_coverage_mcse\endcsname{0.005}
\expandafter\def\csname simnum@e4_rho06_5000_within_lower_tail_miss\endcsname{0.0660}
\expandafter\def\csname simnum@e4_rho06_5000_within_upper_tail_miss\endcsname{0.0203}
\expandafter\def\csname simnum@e4_rho06_5000_within_average_length\endcsname{0.002431}
\expandafter\def\csname simnum@e4_rho06_5000_within_median_length\endcsname{0.002186}
\expandafter\def\csname simnum@e4_rho06_5000_within_length_mcse\endcsname{\ensuremath{1.401\times10^{-5}}}
\expandafter\def\csname simnum@e4_rho06_5000_within_failure_rate\endcsname{0.000}
\expandafter\def\csname simnum@e4_rho06_5000_within_coverage_given_valid\endcsname{0.914}
\expandafter\def\csname simnum@e4_rho06_5000_gaussian_reference_coverage\endcsname{0.955}
\expandafter\def\csname simnum@e4_rho06_5000_gaussian_reference_coverage_mcse\endcsname{0.004}
\expandafter\def\csname simnum@e4_rho06_5000_gaussian_reference_lower_tail_miss\endcsname{0.0080}
\expandafter\def\csname simnum@e4_rho06_5000_gaussian_reference_upper_tail_miss\endcsname{0.0367}
\expandafter\def\csname simnum@e4_rho06_5000_gaussian_reference_average_length\endcsname{0.00316}
\expandafter\def\csname simnum@e4_rho06_5000_gaussian_reference_median_length\endcsname{0.00316}
\expandafter\def\csname simnum@e4_rho06_5000_gaussian_reference_length_mcse\endcsname{\ensuremath{8.745\times10^{-21}}}
\expandafter\def\csname simnum@e4_rho06_5000_gaussian_reference_failure_rate\endcsname{0.000}
\expandafter\def\csname simnum@e4_rho06_5000_gaussian_reference_coverage_given_valid\endcsname{0.955}
\expandafter\def\csname simnum@e2_alpha025_c1_100_oracle_coverage\endcsname{0.966}
\expandafter\def\csname simnum@e2_alpha025_c1_100_oracle_coverage_mcse\endcsname{0.003}
\expandafter\def\csname simnum@e2_alpha025_c1_100_oracle_lower_tail_miss\endcsname{0.0140}
\expandafter\def\csname simnum@e2_alpha025_c1_100_oracle_upper_tail_miss\endcsname{0.0203}
\expandafter\def\csname simnum@e2_alpha025_c1_100_oracle_average_length\endcsname{0.1369}
\expandafter\def\csname simnum@e2_alpha025_c1_100_oracle_median_length\endcsname{0.1369}
\expandafter\def\csname simnum@e2_alpha025_c1_100_oracle_length_mcse\endcsname{\ensuremath{5.322\times10^{-19}}}
\expandafter\def\csname simnum@e2_alpha025_c1_100_oracle_failure_rate\endcsname{0.000}
\expandafter\def\csname simnum@e2_alpha025_c1_100_oracle_coverage_given_valid\endcsname{0.966}
\expandafter\def\csname simnum@e2_alpha025_c1_100_ridge_coverage\endcsname{0.947}
\expandafter\def\csname simnum@e2_alpha025_c1_100_ridge_coverage_mcse\endcsname{0.004}
\expandafter\def\csname simnum@e2_alpha025_c1_100_ridge_lower_tail_miss\endcsname{0.0420}
\expandafter\def\csname simnum@e2_alpha025_c1_100_ridge_upper_tail_miss\endcsname{0.0113}
\expandafter\def\csname simnum@e2_alpha025_c1_100_ridge_average_length\endcsname{0.1318}
\expandafter\def\csname simnum@e2_alpha025_c1_100_ridge_median_length\endcsname{0.1301}
\expandafter\def\csname simnum@e2_alpha025_c1_100_ridge_length_mcse\endcsname{0.0003601}
\expandafter\def\csname simnum@e2_alpha025_c1_100_ridge_failure_rate\endcsname{0.000}
\expandafter\def\csname simnum@e2_alpha025_c1_100_ridge_coverage_given_valid\endcsname{0.947}
\expandafter\def\csname simnum@e2_alpha025_c1_100_within_coverage\endcsname{0.931}
\expandafter\def\csname simnum@e2_alpha025_c1_100_within_coverage_mcse\endcsname{0.005}
\expandafter\def\csname simnum@e2_alpha025_c1_100_within_lower_tail_miss\endcsname{0.0567}
\expandafter\def\csname simnum@e2_alpha025_c1_100_within_upper_tail_miss\endcsname{0.0127}
\expandafter\def\csname simnum@e2_alpha025_c1_100_within_average_length\endcsname{0.1257}
\expandafter\def\csname simnum@e2_alpha025_c1_100_within_median_length\endcsname{0.1242}
\expandafter\def\csname simnum@e2_alpha025_c1_100_within_length_mcse\endcsname{0.0003624}
\expandafter\def\csname simnum@e2_alpha025_c1_100_within_failure_rate\endcsname{0.000}
\expandafter\def\csname simnum@e2_alpha025_c1_100_within_coverage_given_valid\endcsname{0.931}
\expandafter\def\csname simnum@e2_alpha025_c1_200_oracle_coverage\endcsname{0.965}
\expandafter\def\csname simnum@e2_alpha025_c1_200_oracle_coverage_mcse\endcsname{0.003}
\expandafter\def\csname simnum@e2_alpha025_c1_200_oracle_lower_tail_miss\endcsname{0.0187}
\expandafter\def\csname simnum@e2_alpha025_c1_200_oracle_upper_tail_miss\endcsname{0.0163}
\expandafter\def\csname simnum@e2_alpha025_c1_200_oracle_average_length\endcsname{0.08141}
\expandafter\def\csname simnum@e2_alpha025_c1_200_oracle_median_length\endcsname{0.08141}
\expandafter\def\csname simnum@e2_alpha025_c1_200_oracle_length_mcse\endcsname{\ensuremath{2.614\times10^{-19}}}
\expandafter\def\csname simnum@e2_alpha025_c1_200_oracle_failure_rate\endcsname{0.000}
\expandafter\def\csname simnum@e2_alpha025_c1_200_oracle_coverage_given_valid\endcsname{0.965}
\expandafter\def\csname simnum@e2_alpha025_c1_200_ridge_coverage\endcsname{0.955}
\expandafter\def\csname simnum@e2_alpha025_c1_200_ridge_coverage_mcse\endcsname{0.004}
\expandafter\def\csname simnum@e2_alpha025_c1_200_ridge_lower_tail_miss\endcsname{0.0347}
\expandafter\def\csname simnum@e2_alpha025_c1_200_ridge_upper_tail_miss\endcsname{0.0103}
\expandafter\def\csname simnum@e2_alpha025_c1_200_ridge_average_length\endcsname{0.07997}
\expandafter\def\csname simnum@e2_alpha025_c1_200_ridge_median_length\endcsname{0.07946}
\expandafter\def\csname simnum@e2_alpha025_c1_200_ridge_length_mcse\endcsname{0.0001579}
\expandafter\def\csname simnum@e2_alpha025_c1_200_ridge_failure_rate\endcsname{0.000}
\expandafter\def\csname simnum@e2_alpha025_c1_200_ridge_coverage_given_valid\endcsname{0.955}
\expandafter\def\csname simnum@e2_alpha025_c1_200_within_coverage\endcsname{0.943}
\expandafter\def\csname simnum@e2_alpha025_c1_200_within_coverage_mcse\endcsname{0.004}
\expandafter\def\csname simnum@e2_alpha025_c1_200_within_lower_tail_miss\endcsname{0.0440}
\expandafter\def\csname simnum@e2_alpha025_c1_200_within_upper_tail_miss\endcsname{0.0127}
\expandafter\def\csname simnum@e2_alpha025_c1_200_within_average_length\endcsname{0.0762}
\expandafter\def\csname simnum@e2_alpha025_c1_200_within_median_length\endcsname{0.07564}
\expandafter\def\csname simnum@e2_alpha025_c1_200_within_length_mcse\endcsname{0.0001566}
\expandafter\def\csname simnum@e2_alpha025_c1_200_within_failure_rate\endcsname{0.000}
\expandafter\def\csname simnum@e2_alpha025_c1_200_within_coverage_given_valid\endcsname{0.943}
\expandafter\def\csname simnum@e2_alpha025_c1_500_oracle_coverage\endcsname{0.963}
\expandafter\def\csname simnum@e2_alpha025_c1_500_oracle_coverage_mcse\endcsname{0.003}
\expandafter\def\csname simnum@e2_alpha025_c1_500_oracle_lower_tail_miss\endcsname{0.0167}
\expandafter\def\csname simnum@e2_alpha025_c1_500_oracle_upper_tail_miss\endcsname{0.0203}
\expandafter\def\csname simnum@e2_alpha025_c1_500_oracle_average_length\endcsname{0.04095}
\expandafter\def\csname simnum@e2_alpha025_c1_500_oracle_median_length\endcsname{0.04095}
\expandafter\def\csname simnum@e2_alpha025_c1_500_oracle_length_mcse\endcsname{\ensuremath{1.311\times10^{-19}}}
\expandafter\def\csname simnum@e2_alpha025_c1_500_oracle_failure_rate\endcsname{0.000}
\expandafter\def\csname simnum@e2_alpha025_c1_500_oracle_coverage_given_valid\endcsname{0.963}
\expandafter\def\csname simnum@e2_alpha025_c1_500_ridge_coverage\endcsname{0.962}
\expandafter\def\csname simnum@e2_alpha025_c1_500_ridge_coverage_mcse\endcsname{0.003}
\expandafter\def\csname simnum@e2_alpha025_c1_500_ridge_lower_tail_miss\endcsname{0.0240}
\expandafter\def\csname simnum@e2_alpha025_c1_500_ridge_upper_tail_miss\endcsname{0.0140}
\expandafter\def\csname simnum@e2_alpha025_c1_500_ridge_average_length\endcsname{0.04069}
\expandafter\def\csname simnum@e2_alpha025_c1_500_ridge_median_length\endcsname{0.04053}
\expandafter\def\csname simnum@e2_alpha025_c1_500_ridge_length_mcse\endcsname{\ensuremath{4.891\times10^{-5}}}
\expandafter\def\csname simnum@e2_alpha025_c1_500_ridge_failure_rate\endcsname{0.000}
\expandafter\def\csname simnum@e2_alpha025_c1_500_ridge_coverage_given_valid\endcsname{0.962}
\expandafter\def\csname simnum@e2_alpha025_c1_500_within_coverage\endcsname{0.952}
\expandafter\def\csname simnum@e2_alpha025_c1_500_within_coverage_mcse\endcsname{0.004}
\expandafter\def\csname simnum@e2_alpha025_c1_500_within_lower_tail_miss\endcsname{0.0307}
\expandafter\def\csname simnum@e2_alpha025_c1_500_within_upper_tail_miss\endcsname{0.0177}
\expandafter\def\csname simnum@e2_alpha025_c1_500_within_average_length\endcsname{0.03891}
\expandafter\def\csname simnum@e2_alpha025_c1_500_within_median_length\endcsname{0.03879}
\expandafter\def\csname simnum@e2_alpha025_c1_500_within_length_mcse\endcsname{\ensuremath{4.803\times10^{-5}}}
\expandafter\def\csname simnum@e2_alpha025_c1_500_within_failure_rate\endcsname{0.000}
\expandafter\def\csname simnum@e2_alpha025_c1_500_within_coverage_given_valid\endcsname{0.952}
\expandafter\def\csname simnum@e2_alpha025_c1_1000_oracle_coverage\endcsname{0.957}
\expandafter\def\csname simnum@e2_alpha025_c1_1000_oracle_coverage_mcse\endcsname{0.004}
\expandafter\def\csname simnum@e2_alpha025_c1_1000_oracle_lower_tail_miss\endcsname{0.0200}
\expandafter\def\csname simnum@e2_alpha025_c1_1000_oracle_upper_tail_miss\endcsname{0.0227}
\expandafter\def\csname simnum@e2_alpha025_c1_1000_oracle_average_length\endcsname{0.02435}
\expandafter\def\csname simnum@e2_alpha025_c1_1000_oracle_median_length\endcsname{0.02435}
\expandafter\def\csname simnum@e2_alpha025_c1_1000_oracle_length_mcse\endcsname{\ensuremath{2.428\times10^{-19}}}
\expandafter\def\csname simnum@e2_alpha025_c1_1000_oracle_failure_rate\endcsname{0.000}
\expandafter\def\csname simnum@e2_alpha025_c1_1000_oracle_coverage_given_valid\endcsname{0.957}
\expandafter\def\csname simnum@e2_alpha025_c1_1000_ridge_coverage\endcsname{0.959}
\expandafter\def\csname simnum@e2_alpha025_c1_1000_ridge_coverage_mcse\endcsname{0.004}
\expandafter\def\csname simnum@e2_alpha025_c1_1000_ridge_lower_tail_miss\endcsname{0.0247}
\expandafter\def\csname simnum@e2_alpha025_c1_1000_ridge_upper_tail_miss\endcsname{0.0160}
\expandafter\def\csname simnum@e2_alpha025_c1_1000_ridge_average_length\endcsname{0.0243}
\expandafter\def\csname simnum@e2_alpha025_c1_1000_ridge_median_length\endcsname{0.02427}
\expandafter\def\csname simnum@e2_alpha025_c1_1000_ridge_length_mcse\endcsname{\ensuremath{2.15\times10^{-5}}}
\expandafter\def\csname simnum@e2_alpha025_c1_1000_ridge_failure_rate\endcsname{0.000}
\expandafter\def\csname simnum@e2_alpha025_c1_1000_ridge_coverage_given_valid\endcsname{0.959}
\expandafter\def\csname simnum@e2_alpha025_c1_1000_within_coverage\endcsname{0.950}
\expandafter\def\csname simnum@e2_alpha025_c1_1000_within_coverage_mcse\endcsname{0.004}
\expandafter\def\csname simnum@e2_alpha025_c1_1000_within_lower_tail_miss\endcsname{0.0287}
\expandafter\def\csname simnum@e2_alpha025_c1_1000_within_upper_tail_miss\endcsname{0.0217}
\expandafter\def\csname simnum@e2_alpha025_c1_1000_within_average_length\endcsname{0.02335}
\expandafter\def\csname simnum@e2_alpha025_c1_1000_within_median_length\endcsname{0.02332}
\expandafter\def\csname simnum@e2_alpha025_c1_1000_within_length_mcse\endcsname{\ensuremath{2.107\times10^{-5}}}
\expandafter\def\csname simnum@e2_alpha025_c1_1000_within_failure_rate\endcsname{0.000}
\expandafter\def\csname simnum@e2_alpha025_c1_1000_within_coverage_given_valid\endcsname{0.950}
\expandafter\def\csname simnum@e2_alpha025_c1_2000_oracle_coverage\endcsname{0.958}
\expandafter\def\csname simnum@e2_alpha025_c1_2000_oracle_coverage_mcse\endcsname{0.004}
\expandafter\def\csname simnum@e2_alpha025_c1_2000_oracle_lower_tail_miss\endcsname{0.0240}
\expandafter\def\csname simnum@e2_alpha025_c1_2000_oracle_upper_tail_miss\endcsname{0.0183}
\expandafter\def\csname simnum@e2_alpha025_c1_2000_oracle_average_length\endcsname{0.01448}
\expandafter\def\csname simnum@e2_alpha025_c1_2000_oracle_median_length\endcsname{0.01448}
\expandafter\def\csname simnum@e2_alpha025_c1_2000_oracle_length_mcse\endcsname{\ensuremath{6.335\times10^{-20}}}
\expandafter\def\csname simnum@e2_alpha025_c1_2000_oracle_failure_rate\endcsname{0.000}
\expandafter\def\csname simnum@e2_alpha025_c1_2000_oracle_coverage_given_valid\endcsname{0.958}
\expandafter\def\csname simnum@e2_alpha025_c1_2000_ridge_coverage\endcsname{0.957}
\expandafter\def\csname simnum@e2_alpha025_c1_2000_ridge_coverage_mcse\endcsname{0.004}
\expandafter\def\csname simnum@e2_alpha025_c1_2000_ridge_lower_tail_miss\endcsname{0.0277}
\expandafter\def\csname simnum@e2_alpha025_c1_2000_ridge_upper_tail_miss\endcsname{0.0157}
\expandafter\def\csname simnum@e2_alpha025_c1_2000_ridge_average_length\endcsname{0.01445}
\expandafter\def\csname simnum@e2_alpha025_c1_2000_ridge_median_length\endcsname{0.01443}
\expandafter\def\csname simnum@e2_alpha025_c1_2000_ridge_length_mcse\endcsname{\ensuremath{9.032\times10^{-6}}}
\expandafter\def\csname simnum@e2_alpha025_c1_2000_ridge_failure_rate\endcsname{0.000}
\expandafter\def\csname simnum@e2_alpha025_c1_2000_ridge_coverage_given_valid\endcsname{0.957}
\expandafter\def\csname simnum@e2_alpha025_c1_2000_within_coverage\endcsname{0.950}
\expandafter\def\csname simnum@e2_alpha025_c1_2000_within_coverage_mcse\endcsname{0.004}
\expandafter\def\csname simnum@e2_alpha025_c1_2000_within_lower_tail_miss\endcsname{0.0317}
\expandafter\def\csname simnum@e2_alpha025_c1_2000_within_upper_tail_miss\endcsname{0.0180}
\expandafter\def\csname simnum@e2_alpha025_c1_2000_within_average_length\endcsname{0.01396}
\expandafter\def\csname simnum@e2_alpha025_c1_2000_within_median_length\endcsname{0.01393}
\expandafter\def\csname simnum@e2_alpha025_c1_2000_within_length_mcse\endcsname{\ensuremath{8.85\times10^{-6}}}
\expandafter\def\csname simnum@e2_alpha025_c1_2000_within_failure_rate\endcsname{0.000}
\expandafter\def\csname simnum@e2_alpha025_c1_2000_within_coverage_given_valid\endcsname{0.950}
\expandafter\def\csname simnum@e2_alpha025_c1_5000_oracle_coverage\endcsname{0.957}
\expandafter\def\csname simnum@e2_alpha025_c1_5000_oracle_coverage_mcse\endcsname{0.004}
\expandafter\def\csname simnum@e2_alpha025_c1_5000_oracle_lower_tail_miss\endcsname{0.0213}
\expandafter\def\csname simnum@e2_alpha025_c1_5000_oracle_upper_tail_miss\endcsname{0.0213}
\expandafter\def\csname simnum@e2_alpha025_c1_5000_oracle_average_length\endcsname{0.007282}
\expandafter\def\csname simnum@e2_alpha025_c1_5000_oracle_median_length\endcsname{0.007282}
\expandafter\def\csname simnum@e2_alpha025_c1_5000_oracle_length_mcse\endcsname{\ensuremath{5.439\times10^{-20}}}
\expandafter\def\csname simnum@e2_alpha025_c1_5000_oracle_failure_rate\endcsname{0.000}
\expandafter\def\csname simnum@e2_alpha025_c1_5000_oracle_coverage_given_valid\endcsname{0.957}
\expandafter\def\csname simnum@e2_alpha025_c1_5000_ridge_coverage\endcsname{0.954}
\expandafter\def\csname simnum@e2_alpha025_c1_5000_ridge_coverage_mcse\endcsname{0.004}
\expandafter\def\csname simnum@e2_alpha025_c1_5000_ridge_lower_tail_miss\endcsname{0.0257}
\expandafter\def\csname simnum@e2_alpha025_c1_5000_ridge_upper_tail_miss\endcsname{0.0207}
\expandafter\def\csname simnum@e2_alpha025_c1_5000_ridge_average_length\endcsname{0.007274}
\expandafter\def\csname simnum@e2_alpha025_c1_5000_ridge_median_length\endcsname{0.007272}
\expandafter\def\csname simnum@e2_alpha025_c1_5000_ridge_length_mcse\endcsname{\ensuremath{2.926\times10^{-6}}}
\expandafter\def\csname simnum@e2_alpha025_c1_5000_ridge_failure_rate\endcsname{0.000}
\expandafter\def\csname simnum@e2_alpha025_c1_5000_ridge_coverage_given_valid\endcsname{0.954}
\expandafter\def\csname simnum@e2_alpha025_c1_5000_within_coverage\endcsname{0.947}
\expandafter\def\csname simnum@e2_alpha025_c1_5000_within_coverage_mcse\endcsname{0.004}
\expandafter\def\csname simnum@e2_alpha025_c1_5000_within_lower_tail_miss\endcsname{0.0303}
\expandafter\def\csname simnum@e2_alpha025_c1_5000_within_upper_tail_miss\endcsname{0.0227}
\expandafter\def\csname simnum@e2_alpha025_c1_5000_within_average_length\endcsname{0.007071}
\expandafter\def\csname simnum@e2_alpha025_c1_5000_within_median_length\endcsname{0.007068}
\expandafter\def\csname simnum@e2_alpha025_c1_5000_within_length_mcse\endcsname{\ensuremath{2.877\times10^{-6}}}
\expandafter\def\csname simnum@e2_alpha025_c1_5000_within_failure_rate\endcsname{0.000}
\expandafter\def\csname simnum@e2_alpha025_c1_5000_within_coverage_given_valid\endcsname{0.947}
\expandafter\def\csname simnum@e2_alpha050_c05_100_oracle_coverage\endcsname{0.944}
\expandafter\def\csname simnum@e2_alpha050_c05_100_oracle_coverage_mcse\endcsname{0.004}
\expandafter\def\csname simnum@e2_alpha050_c05_100_oracle_lower_tail_miss\endcsname{0.0290}
\expandafter\def\csname simnum@e2_alpha050_c05_100_oracle_upper_tail_miss\endcsname{0.0267}
\expandafter\def\csname simnum@e2_alpha050_c05_100_oracle_average_length\endcsname{0.02165}
\expandafter\def\csname simnum@e2_alpha050_c05_100_oracle_median_length\endcsname{0.02165}
\expandafter\def\csname simnum@e2_alpha050_c05_100_oracle_length_mcse\endcsname{\ensuremath{7.435\times10^{-20}}}
\expandafter\def\csname simnum@e2_alpha050_c05_100_oracle_failure_rate\endcsname{0.000}
\expandafter\def\csname simnum@e2_alpha050_c05_100_oracle_coverage_given_valid\endcsname{0.944}
\expandafter\def\csname simnum@e2_alpha050_c05_100_ridge_coverage\endcsname{0.922}
\expandafter\def\csname simnum@e2_alpha050_c05_100_ridge_coverage_mcse\endcsname{0.005}
\expandafter\def\csname simnum@e2_alpha050_c05_100_ridge_lower_tail_miss\endcsname{0.0590}
\expandafter\def\csname simnum@e2_alpha050_c05_100_ridge_upper_tail_miss\endcsname{0.0187}
\expandafter\def\csname simnum@e2_alpha050_c05_100_ridge_average_length\endcsname{0.02086}
\expandafter\def\csname simnum@e2_alpha050_c05_100_ridge_median_length\endcsname{0.02061}
\expandafter\def\csname simnum@e2_alpha050_c05_100_ridge_length_mcse\endcsname{\ensuremath{5.748\times10^{-5}}}
\expandafter\def\csname simnum@e2_alpha050_c05_100_ridge_failure_rate\endcsname{0.000}
\expandafter\def\csname simnum@e2_alpha050_c05_100_ridge_coverage_given_valid\endcsname{0.922}
\expandafter\def\csname simnum@e2_alpha050_c05_100_within_coverage\endcsname{0.927}
\expandafter\def\csname simnum@e2_alpha050_c05_100_within_coverage_mcse\endcsname{0.005}
\expandafter\def\csname simnum@e2_alpha050_c05_100_within_lower_tail_miss\endcsname{0.0577}
\expandafter\def\csname simnum@e2_alpha050_c05_100_within_upper_tail_miss\endcsname{0.0150}
\expandafter\def\csname simnum@e2_alpha050_c05_100_within_average_length\endcsname{0.02133}
\expandafter\def\csname simnum@e2_alpha050_c05_100_within_median_length\endcsname{0.02107}
\expandafter\def\csname simnum@e2_alpha050_c05_100_within_length_mcse\endcsname{\ensuremath{6.118\times10^{-5}}}
\expandafter\def\csname simnum@e2_alpha050_c05_100_within_failure_rate\endcsname{0.000}
\expandafter\def\csname simnum@e2_alpha050_c05_100_within_coverage_given_valid\endcsname{0.927}
\expandafter\def\csname simnum@e2_alpha050_c05_100_gp_coverage\endcsname{0.923}
\expandafter\def\csname simnum@e2_alpha050_c05_100_gp_coverage_mcse\endcsname{0.005}
\expandafter\def\csname simnum@e2_alpha050_c05_100_gp_lower_tail_miss\endcsname{0.0517}
\expandafter\def\csname simnum@e2_alpha050_c05_100_gp_upper_tail_miss\endcsname{0.0257}
\expandafter\def\csname simnum@e2_alpha050_c05_100_gp_average_length\endcsname{0.02143}
\expandafter\def\csname simnum@e2_alpha050_c05_100_gp_median_length\endcsname{0.02115}
\expandafter\def\csname simnum@e2_alpha050_c05_100_gp_length_mcse\endcsname{\ensuremath{5.808\times10^{-5}}}
\expandafter\def\csname simnum@e2_alpha050_c05_100_gp_failure_rate\endcsname{0.000}
\expandafter\def\csname simnum@e2_alpha050_c05_100_gp_coverage_given_valid\endcsname{0.923}
\expandafter\def\csname simnum@e2_alpha050_c05_200_oracle_coverage\endcsname{0.947}
\expandafter\def\csname simnum@e2_alpha050_c05_200_oracle_coverage_mcse\endcsname{0.004}
\expandafter\def\csname simnum@e2_alpha050_c05_200_oracle_lower_tail_miss\endcsname{0.0247}
\expandafter\def\csname simnum@e2_alpha050_c05_200_oracle_upper_tail_miss\endcsname{0.0280}
\expandafter\def\csname simnum@e2_alpha050_c05_200_oracle_average_length\endcsname{0.01082}
\expandafter\def\csname simnum@e2_alpha050_c05_200_oracle_median_length\endcsname{0.01082}
\expandafter\def\csname simnum@e2_alpha050_c05_200_oracle_length_mcse\endcsname{\ensuremath{6.745\times10^{-21}}}
\expandafter\def\csname simnum@e2_alpha050_c05_200_oracle_failure_rate\endcsname{0.000}
\expandafter\def\csname simnum@e2_alpha050_c05_200_oracle_coverage_given_valid\endcsname{0.947}
\expandafter\def\csname simnum@e2_alpha050_c05_200_ridge_coverage\endcsname{0.939}
\expandafter\def\csname simnum@e2_alpha050_c05_200_ridge_coverage_mcse\endcsname{0.004}
\expandafter\def\csname simnum@e2_alpha050_c05_200_ridge_lower_tail_miss\endcsname{0.0430}
\expandafter\def\csname simnum@e2_alpha050_c05_200_ridge_upper_tail_miss\endcsname{0.0183}
\expandafter\def\csname simnum@e2_alpha050_c05_200_ridge_average_length\endcsname{0.01061}
\expandafter\def\csname simnum@e2_alpha050_c05_200_ridge_median_length\endcsname{0.01055}
\expandafter\def\csname simnum@e2_alpha050_c05_200_ridge_length_mcse\endcsname{\ensuremath{2.071\times10^{-5}}}
\expandafter\def\csname simnum@e2_alpha050_c05_200_ridge_failure_rate\endcsname{0.000}
\expandafter\def\csname simnum@e2_alpha050_c05_200_ridge_coverage_given_valid\endcsname{0.939}
\expandafter\def\csname simnum@e2_alpha050_c05_200_within_coverage\endcsname{0.941}
\expandafter\def\csname simnum@e2_alpha050_c05_200_within_coverage_mcse\endcsname{0.004}
\expandafter\def\csname simnum@e2_alpha050_c05_200_within_lower_tail_miss\endcsname{0.0427}
\expandafter\def\csname simnum@e2_alpha050_c05_200_within_upper_tail_miss\endcsname{0.0167}
\expandafter\def\csname simnum@e2_alpha050_c05_200_within_average_length\endcsname{0.0107}
\expandafter\def\csname simnum@e2_alpha050_c05_200_within_median_length\endcsname{0.01065}
\expandafter\def\csname simnum@e2_alpha050_c05_200_within_length_mcse\endcsname{\ensuremath{2.135\times10^{-5}}}
\expandafter\def\csname simnum@e2_alpha050_c05_200_within_failure_rate\endcsname{0.000}
\expandafter\def\csname simnum@e2_alpha050_c05_200_within_coverage_given_valid\endcsname{0.941}
\expandafter\def\csname simnum@e2_alpha050_c05_200_gp_coverage\endcsname{0.939}
\expandafter\def\csname simnum@e2_alpha050_c05_200_gp_coverage_mcse\endcsname{0.004}
\expandafter\def\csname simnum@e2_alpha050_c05_200_gp_lower_tail_miss\endcsname{0.0390}
\expandafter\def\csname simnum@e2_alpha050_c05_200_gp_upper_tail_miss\endcsname{0.0220}
\expandafter\def\csname simnum@e2_alpha050_c05_200_gp_average_length\endcsname{0.01075}
\expandafter\def\csname simnum@e2_alpha050_c05_200_gp_median_length\endcsname{0.01068}
\expandafter\def\csname simnum@e2_alpha050_c05_200_gp_length_mcse\endcsname{\ensuremath{2.086\times10^{-5}}}
\expandafter\def\csname simnum@e2_alpha050_c05_200_gp_failure_rate\endcsname{0.000}
\expandafter\def\csname simnum@e2_alpha050_c05_200_gp_coverage_given_valid\endcsname{0.939}
\expandafter\def\csname simnum@e2_alpha050_c05_500_oracle_coverage\endcsname{0.949}
\expandafter\def\csname simnum@e2_alpha050_c05_500_oracle_coverage_mcse\endcsname{0.004}
\expandafter\def\csname simnum@e2_alpha050_c05_500_oracle_lower_tail_miss\endcsname{0.0253}
\expandafter\def\csname simnum@e2_alpha050_c05_500_oracle_upper_tail_miss\endcsname{0.0257}
\expandafter\def\csname simnum@e2_alpha050_c05_500_oracle_average_length\endcsname{0.00433}
\expandafter\def\csname simnum@e2_alpha050_c05_500_oracle_median_length\endcsname{0.00433}
\expandafter\def\csname simnum@e2_alpha050_c05_500_oracle_length_mcse\endcsname{\ensuremath{1.157\times10^{-21}}}
\expandafter\def\csname simnum@e2_alpha050_c05_500_oracle_failure_rate\endcsname{0.000}
\expandafter\def\csname simnum@e2_alpha050_c05_500_oracle_coverage_given_valid\endcsname{0.949}
\expandafter\def\csname simnum@e2_alpha050_c05_500_ridge_coverage\endcsname{0.947}
\expandafter\def\csname simnum@e2_alpha050_c05_500_ridge_coverage_mcse\endcsname{0.004}
\expandafter\def\csname simnum@e2_alpha050_c05_500_ridge_lower_tail_miss\endcsname{0.0343}
\expandafter\def\csname simnum@e2_alpha050_c05_500_ridge_upper_tail_miss\endcsname{0.0187}
\expandafter\def\csname simnum@e2_alpha050_c05_500_ridge_average_length\endcsname{0.004304}
\expandafter\def\csname simnum@e2_alpha050_c05_500_ridge_median_length\endcsname{0.004299}
\expandafter\def\csname simnum@e2_alpha050_c05_500_ridge_length_mcse\endcsname{\ensuremath{5.339\times10^{-6}}}
\expandafter\def\csname simnum@e2_alpha050_c05_500_ridge_failure_rate\endcsname{0.000}
\expandafter\def\csname simnum@e2_alpha050_c05_500_ridge_coverage_given_valid\endcsname{0.947}
\expandafter\def\csname simnum@e2_alpha050_c05_500_within_coverage\endcsname{0.947}
\expandafter\def\csname simnum@e2_alpha050_c05_500_within_coverage_mcse\endcsname{0.004}
\expandafter\def\csname simnum@e2_alpha050_c05_500_within_lower_tail_miss\endcsname{0.0340}
\expandafter\def\csname simnum@e2_alpha050_c05_500_within_upper_tail_miss\endcsname{0.0187}
\expandafter\def\csname simnum@e2_alpha050_c05_500_within_average_length\endcsname{0.004312}
\expandafter\def\csname simnum@e2_alpha050_c05_500_within_median_length\endcsname{0.004308}
\expandafter\def\csname simnum@e2_alpha050_c05_500_within_length_mcse\endcsname{\ensuremath{5.406\times10^{-6}}}
\expandafter\def\csname simnum@e2_alpha050_c05_500_within_failure_rate\endcsname{0.000}
\expandafter\def\csname simnum@e2_alpha050_c05_500_within_coverage_given_valid\endcsname{0.947}
\expandafter\def\csname simnum@e2_alpha050_c05_500_gp_coverage\endcsname{0.946}
\expandafter\def\csname simnum@e2_alpha050_c05_500_gp_coverage_mcse\endcsname{0.004}
\expandafter\def\csname simnum@e2_alpha050_c05_500_gp_lower_tail_miss\endcsname{0.0327}
\expandafter\def\csname simnum@e2_alpha050_c05_500_gp_upper_tail_miss\endcsname{0.0210}
\expandafter\def\csname simnum@e2_alpha050_c05_500_gp_average_length\endcsname{0.004326}
\expandafter\def\csname simnum@e2_alpha050_c05_500_gp_median_length\endcsname{0.004325}
\expandafter\def\csname simnum@e2_alpha050_c05_500_gp_length_mcse\endcsname{\ensuremath{5.406\times10^{-6}}}
\expandafter\def\csname simnum@e2_alpha050_c05_500_gp_failure_rate\endcsname{0.000}
\expandafter\def\csname simnum@e2_alpha050_c05_500_gp_coverage_given_valid\endcsname{0.946}
\expandafter\def\csname simnum@e2_alpha050_c05_1000_oracle_coverage\endcsname{0.948}
\expandafter\def\csname simnum@e2_alpha050_c05_1000_oracle_coverage_mcse\endcsname{0.004}
\expandafter\def\csname simnum@e2_alpha050_c05_1000_oracle_lower_tail_miss\endcsname{0.0237}
\expandafter\def\csname simnum@e2_alpha050_c05_1000_oracle_upper_tail_miss\endcsname{0.0280}
\expandafter\def\csname simnum@e2_alpha050_c05_1000_oracle_average_length\endcsname{0.002165}
\expandafter\def\csname simnum@e2_alpha050_c05_1000_oracle_median_length\endcsname{0.002165}
\expandafter\def\csname simnum@e2_alpha050_c05_1000_oracle_length_mcse\endcsname{\ensuremath{3.168\times10^{-21}}}
\expandafter\def\csname simnum@e2_alpha050_c05_1000_oracle_failure_rate\endcsname{0.000}
\expandafter\def\csname simnum@e2_alpha050_c05_1000_oracle_coverage_given_valid\endcsname{0.948}
\expandafter\def\csname simnum@e2_alpha050_c05_1000_ridge_coverage\endcsname{0.946}
\expandafter\def\csname simnum@e2_alpha050_c05_1000_ridge_coverage_mcse\endcsname{0.004}
\expandafter\def\csname simnum@e2_alpha050_c05_1000_ridge_lower_tail_miss\endcsname{0.0307}
\expandafter\def\csname simnum@e2_alpha050_c05_1000_ridge_upper_tail_miss\endcsname{0.0230}
\expandafter\def\csname simnum@e2_alpha050_c05_1000_ridge_average_length\endcsname{0.002155}
\expandafter\def\csname simnum@e2_alpha050_c05_1000_ridge_median_length\endcsname{0.002154}
\expandafter\def\csname simnum@e2_alpha050_c05_1000_ridge_length_mcse\endcsname{\ensuremath{1.879\times10^{-6}}}
\expandafter\def\csname simnum@e2_alpha050_c05_1000_ridge_failure_rate\endcsname{0.000}
\expandafter\def\csname simnum@e2_alpha050_c05_1000_ridge_coverage_given_valid\endcsname{0.946}
\expandafter\def\csname simnum@e2_alpha050_c05_1000_within_coverage\endcsname{0.947}
\expandafter\def\csname simnum@e2_alpha050_c05_1000_within_coverage_mcse\endcsname{0.004}
\expandafter\def\csname simnum@e2_alpha050_c05_1000_within_lower_tail_miss\endcsname{0.0303}
\expandafter\def\csname simnum@e2_alpha050_c05_1000_within_upper_tail_miss\endcsname{0.0230}
\expandafter\def\csname simnum@e2_alpha050_c05_1000_within_average_length\endcsname{0.002155}
\expandafter\def\csname simnum@e2_alpha050_c05_1000_within_median_length\endcsname{0.002153}
\expandafter\def\csname simnum@e2_alpha050_c05_1000_within_length_mcse\endcsname{\ensuremath{1.888\times10^{-6}}}
\expandafter\def\csname simnum@e2_alpha050_c05_1000_within_failure_rate\endcsname{0.000}
\expandafter\def\csname simnum@e2_alpha050_c05_1000_within_coverage_given_valid\endcsname{0.947}
\expandafter\def\csname simnum@e2_alpha050_c05_1000_gp_coverage\endcsname{0.945}
\expandafter\def\csname simnum@e2_alpha050_c05_1000_gp_coverage_mcse\endcsname{0.004}
\expandafter\def\csname simnum@e2_alpha050_c05_1000_gp_lower_tail_miss\endcsname{0.0293}
\expandafter\def\csname simnum@e2_alpha050_c05_1000_gp_upper_tail_miss\endcsname{0.0253}
\expandafter\def\csname simnum@e2_alpha050_c05_1000_gp_average_length\endcsname{0.002161}
\expandafter\def\csname simnum@e2_alpha050_c05_1000_gp_median_length\endcsname{0.002162}
\expandafter\def\csname simnum@e2_alpha050_c05_1000_gp_length_mcse\endcsname{\ensuremath{1.916\times10^{-6}}}
\expandafter\def\csname simnum@e2_alpha050_c05_1000_gp_failure_rate\endcsname{0.000}
\expandafter\def\csname simnum@e2_alpha050_c05_1000_gp_coverage_given_valid\endcsname{0.945}
\expandafter\def\csname simnum@e2_alpha050_c05_2000_oracle_coverage\endcsname{0.947}
\expandafter\def\csname simnum@e2_alpha050_c05_2000_oracle_coverage_mcse\endcsname{0.004}
\expandafter\def\csname simnum@e2_alpha050_c05_2000_oracle_lower_tail_miss\endcsname{0.0290}
\expandafter\def\csname simnum@e2_alpha050_c05_2000_oracle_upper_tail_miss\endcsname{0.0237}
\expandafter\def\csname simnum@e2_alpha050_c05_2000_oracle_average_length\endcsname{0.001082}
\expandafter\def\csname simnum@e2_alpha050_c05_2000_oracle_median_length\endcsname{0.001082}
\expandafter\def\csname simnum@e2_alpha050_c05_2000_oracle_length_mcse\endcsname{0}
\expandafter\def\csname simnum@e2_alpha050_c05_2000_oracle_failure_rate\endcsname{0.000}
\expandafter\def\csname simnum@e2_alpha050_c05_2000_oracle_coverage_given_valid\endcsname{0.947}
\expandafter\def\csname simnum@e2_alpha050_c05_2000_ridge_coverage\endcsname{0.947}
\expandafter\def\csname simnum@e2_alpha050_c05_2000_ridge_coverage_mcse\endcsname{0.004}
\expandafter\def\csname simnum@e2_alpha050_c05_2000_ridge_lower_tail_miss\endcsname{0.0330}
\expandafter\def\csname simnum@e2_alpha050_c05_2000_ridge_upper_tail_miss\endcsname{0.0197}
\expandafter\def\csname simnum@e2_alpha050_c05_2000_ridge_average_length\endcsname{0.00108}
\expandafter\def\csname simnum@e2_alpha050_c05_2000_ridge_median_length\endcsname{0.001079}
\expandafter\def\csname simnum@e2_alpha050_c05_2000_ridge_length_mcse\endcsname{\ensuremath{6.698\times10^{-7}}}
\expandafter\def\csname simnum@e2_alpha050_c05_2000_ridge_failure_rate\endcsname{0.000}
\expandafter\def\csname simnum@e2_alpha050_c05_2000_ridge_coverage_given_valid\endcsname{0.947}
\expandafter\def\csname simnum@e2_alpha050_c05_2000_within_coverage\endcsname{0.947}
\expandafter\def\csname simnum@e2_alpha050_c05_2000_within_coverage_mcse\endcsname{0.004}
\expandafter\def\csname simnum@e2_alpha050_c05_2000_within_lower_tail_miss\endcsname{0.0330}
\expandafter\def\csname simnum@e2_alpha050_c05_2000_within_upper_tail_miss\endcsname{0.0200}
\expandafter\def\csname simnum@e2_alpha050_c05_2000_within_average_length\endcsname{0.001079}
\expandafter\def\csname simnum@e2_alpha050_c05_2000_within_median_length\endcsname{0.001078}
\expandafter\def\csname simnum@e2_alpha050_c05_2000_within_length_mcse\endcsname{\ensuremath{6.711\times10^{-7}}}
\expandafter\def\csname simnum@e2_alpha050_c05_2000_within_failure_rate\endcsname{0.000}
\expandafter\def\csname simnum@e2_alpha050_c05_2000_within_coverage_given_valid\endcsname{0.947}
\expandafter\def\csname simnum@e2_alpha050_c05_2000_gp_coverage\endcsname{0.948}
\expandafter\def\csname simnum@e2_alpha050_c05_2000_gp_coverage_mcse\endcsname{0.004}
\expandafter\def\csname simnum@e2_alpha050_c05_2000_gp_lower_tail_miss\endcsname{0.0313}
\expandafter\def\csname simnum@e2_alpha050_c05_2000_gp_upper_tail_miss\endcsname{0.0210}
\expandafter\def\csname simnum@e2_alpha050_c05_2000_gp_average_length\endcsname{0.001081}
\expandafter\def\csname simnum@e2_alpha050_c05_2000_gp_median_length\endcsname{0.00108}
\expandafter\def\csname simnum@e2_alpha050_c05_2000_gp_length_mcse\endcsname{\ensuremath{6.93\times10^{-7}}}
\expandafter\def\csname simnum@e2_alpha050_c05_2000_gp_failure_rate\endcsname{0.000}
\expandafter\def\csname simnum@e2_alpha050_c05_2000_gp_coverage_given_valid\endcsname{0.948}
\expandafter\def\csname simnum@e2_alpha050_c05_5000_oracle_coverage\endcsname{0.951}
\expandafter\def\csname simnum@e2_alpha050_c05_5000_oracle_coverage_mcse\endcsname{0.004}
\expandafter\def\csname simnum@e2_alpha050_c05_5000_oracle_lower_tail_miss\endcsname{0.0240}
\expandafter\def\csname simnum@e2_alpha050_c05_5000_oracle_upper_tail_miss\endcsname{0.0247}
\expandafter\def\csname simnum@e2_alpha050_c05_5000_oracle_average_length\endcsname{0.000433}
\expandafter\def\csname simnum@e2_alpha050_c05_5000_oracle_median_length\endcsname{0.000433}
\expandafter\def\csname simnum@e2_alpha050_c05_5000_oracle_length_mcse\endcsname{\ensuremath{3.628\times10^{-21}}}
\expandafter\def\csname simnum@e2_alpha050_c05_5000_oracle_failure_rate\endcsname{0.000}
\expandafter\def\csname simnum@e2_alpha050_c05_5000_oracle_coverage_given_valid\endcsname{0.951}
\expandafter\def\csname simnum@e2_alpha050_c05_5000_ridge_coverage\endcsname{0.950}
\expandafter\def\csname simnum@e2_alpha050_c05_5000_ridge_coverage_mcse\endcsname{0.004}
\expandafter\def\csname simnum@e2_alpha050_c05_5000_ridge_lower_tail_miss\endcsname{0.0273}
\expandafter\def\csname simnum@e2_alpha050_c05_5000_ridge_upper_tail_miss\endcsname{0.0223}
\expandafter\def\csname simnum@e2_alpha050_c05_5000_ridge_average_length\endcsname{0.0004328}
\expandafter\def\csname simnum@e2_alpha050_c05_5000_ridge_median_length\endcsname{0.0004328}
\expandafter\def\csname simnum@e2_alpha050_c05_5000_ridge_length_mcse\endcsname{\ensuremath{1.715\times10^{-7}}}
\expandafter\def\csname simnum@e2_alpha050_c05_5000_ridge_failure_rate\endcsname{0.000}
\expandafter\def\csname simnum@e2_alpha050_c05_5000_ridge_coverage_given_valid\endcsname{0.950}
\expandafter\def\csname simnum@e2_alpha050_c05_5000_within_coverage\endcsname{0.950}
\expandafter\def\csname simnum@e2_alpha050_c05_5000_within_coverage_mcse\endcsname{0.004}
\expandafter\def\csname simnum@e2_alpha050_c05_5000_within_lower_tail_miss\endcsname{0.0280}
\expandafter\def\csname simnum@e2_alpha050_c05_5000_within_upper_tail_miss\endcsname{0.0223}
\expandafter\def\csname simnum@e2_alpha050_c05_5000_within_average_length\endcsname{0.0004324}
\expandafter\def\csname simnum@e2_alpha050_c05_5000_within_median_length\endcsname{0.0004324}
\expandafter\def\csname simnum@e2_alpha050_c05_5000_within_length_mcse\endcsname{\ensuremath{1.715\times10^{-7}}}
\expandafter\def\csname simnum@e2_alpha050_c05_5000_within_failure_rate\endcsname{0.000}
\expandafter\def\csname simnum@e2_alpha050_c05_5000_within_coverage_given_valid\endcsname{0.950}
\expandafter\def\csname simnum@e2_alpha050_c05_5000_gp_coverage\endcsname{0.949}
\expandafter\def\csname simnum@e2_alpha050_c05_5000_gp_coverage_mcse\endcsname{0.004}
\expandafter\def\csname simnum@e2_alpha050_c05_5000_gp_lower_tail_miss\endcsname{0.0277}
\expandafter\def\csname simnum@e2_alpha050_c05_5000_gp_upper_tail_miss\endcsname{0.0233}
\expandafter\def\csname simnum@e2_alpha050_c05_5000_gp_average_length\endcsname{0.0004327}
\expandafter\def\csname simnum@e2_alpha050_c05_5000_gp_median_length\endcsname{0.0004326}
\expandafter\def\csname simnum@e2_alpha050_c05_5000_gp_length_mcse\endcsname{\ensuremath{1.876\times10^{-7}}}
\expandafter\def\csname simnum@e2_alpha050_c05_5000_gp_failure_rate\endcsname{0.000}
\expandafter\def\csname simnum@e2_alpha050_c05_5000_gp_coverage_given_valid\endcsname{0.949}
\expandafter\def\csname simnum@e2_alpha050_c1_100_oracle_coverage\endcsname{0.956}
\expandafter\def\csname simnum@e2_alpha050_c1_100_oracle_coverage_mcse\endcsname{0.004}
\expandafter\def\csname simnum@e2_alpha050_c1_100_oracle_lower_tail_miss\endcsname{0.0193}
\expandafter\def\csname simnum@e2_alpha050_c1_100_oracle_upper_tail_miss\endcsname{0.0247}
\expandafter\def\csname simnum@e2_alpha050_c1_100_oracle_average_length\endcsname{0.0433}
\expandafter\def\csname simnum@e2_alpha050_c1_100_oracle_median_length\endcsname{0.0433}
\expandafter\def\csname simnum@e2_alpha050_c1_100_oracle_length_mcse\endcsname{\ensuremath{1.471\times10^{-19}}}
\expandafter\def\csname simnum@e2_alpha050_c1_100_oracle_failure_rate\endcsname{0.000}
\expandafter\def\csname simnum@e2_alpha050_c1_100_oracle_coverage_given_valid\endcsname{0.956}
\expandafter\def\csname simnum@e2_alpha050_c1_100_ridge_coverage\endcsname{0.935}
\expandafter\def\csname simnum@e2_alpha050_c1_100_ridge_coverage_mcse\endcsname{0.004}
\expandafter\def\csname simnum@e2_alpha050_c1_100_ridge_lower_tail_miss\endcsname{0.0480}
\expandafter\def\csname simnum@e2_alpha050_c1_100_ridge_upper_tail_miss\endcsname{0.0167}
\expandafter\def\csname simnum@e2_alpha050_c1_100_ridge_average_length\endcsname{0.04185}
\expandafter\def\csname simnum@e2_alpha050_c1_100_ridge_median_length\endcsname{0.04128}
\expandafter\def\csname simnum@e2_alpha050_c1_100_ridge_length_mcse\endcsname{0.000115}
\expandafter\def\csname simnum@e2_alpha050_c1_100_ridge_failure_rate\endcsname{0.000}
\expandafter\def\csname simnum@e2_alpha050_c1_100_ridge_coverage_given_valid\endcsname{0.935}
\expandafter\def\csname simnum@e2_alpha050_c1_100_within_coverage\endcsname{0.938}
\expandafter\def\csname simnum@e2_alpha050_c1_100_within_coverage_mcse\endcsname{0.004}
\expandafter\def\csname simnum@e2_alpha050_c1_100_within_lower_tail_miss\endcsname{0.0470}
\expandafter\def\csname simnum@e2_alpha050_c1_100_within_upper_tail_miss\endcsname{0.0150}
\expandafter\def\csname simnum@e2_alpha050_c1_100_within_average_length\endcsname{0.04222}
\expandafter\def\csname simnum@e2_alpha050_c1_100_within_median_length\endcsname{0.0415}
\expandafter\def\csname simnum@e2_alpha050_c1_100_within_length_mcse\endcsname{0.0001204}
\expandafter\def\csname simnum@e2_alpha050_c1_100_within_failure_rate\endcsname{0.000}
\expandafter\def\csname simnum@e2_alpha050_c1_100_within_coverage_given_valid\endcsname{0.938}
\expandafter\def\csname simnum@e2_alpha050_c1_100_gp_coverage\endcsname{0.937}
\expandafter\def\csname simnum@e2_alpha050_c1_100_gp_coverage_mcse\endcsname{0.004}
\expandafter\def\csname simnum@e2_alpha050_c1_100_gp_lower_tail_miss\endcsname{0.0430}
\expandafter\def\csname simnum@e2_alpha050_c1_100_gp_upper_tail_miss\endcsname{0.0197}
\expandafter\def\csname simnum@e2_alpha050_c1_100_gp_average_length\endcsname{0.04289}
\expandafter\def\csname simnum@e2_alpha050_c1_100_gp_median_length\endcsname{0.04232}
\expandafter\def\csname simnum@e2_alpha050_c1_100_gp_length_mcse\endcsname{0.0001159}
\expandafter\def\csname simnum@e2_alpha050_c1_100_gp_failure_rate\endcsname{0.000}
\expandafter\def\csname simnum@e2_alpha050_c1_100_gp_coverage_given_valid\endcsname{0.937}
\expandafter\def\csname simnum@e2_alpha050_c1_200_oracle_coverage\endcsname{0.952}
\expandafter\def\csname simnum@e2_alpha050_c1_200_oracle_coverage_mcse\endcsname{0.004}
\expandafter\def\csname simnum@e2_alpha050_c1_200_oracle_lower_tail_miss\endcsname{0.0267}
\expandafter\def\csname simnum@e2_alpha050_c1_200_oracle_upper_tail_miss\endcsname{0.0217}
\expandafter\def\csname simnum@e2_alpha050_c1_200_oracle_average_length\endcsname{0.02165}
\expandafter\def\csname simnum@e2_alpha050_c1_200_oracle_median_length\endcsname{0.02165}
\expandafter\def\csname simnum@e2_alpha050_c1_200_oracle_length_mcse\endcsname{\ensuremath{1.407\times10^{-20}}}
\expandafter\def\csname simnum@e2_alpha050_c1_200_oracle_failure_rate\endcsname{0.000}
\expandafter\def\csname simnum@e2_alpha050_c1_200_oracle_coverage_given_valid\endcsname{0.952}
\expandafter\def\csname simnum@e2_alpha050_c1_200_ridge_coverage\endcsname{0.934}
\expandafter\def\csname simnum@e2_alpha050_c1_200_ridge_coverage_mcse\endcsname{0.005}
\expandafter\def\csname simnum@e2_alpha050_c1_200_ridge_lower_tail_miss\endcsname{0.0500}
\expandafter\def\csname simnum@e2_alpha050_c1_200_ridge_upper_tail_miss\endcsname{0.0157}
\expandafter\def\csname simnum@e2_alpha050_c1_200_ridge_average_length\endcsname{0.02122}
\expandafter\def\csname simnum@e2_alpha050_c1_200_ridge_median_length\endcsname{0.02111}
\expandafter\def\csname simnum@e2_alpha050_c1_200_ridge_length_mcse\endcsname{\ensuremath{4.171\times10^{-5}}}
\expandafter\def\csname simnum@e2_alpha050_c1_200_ridge_failure_rate\endcsname{0.000}
\expandafter\def\csname simnum@e2_alpha050_c1_200_ridge_coverage_given_valid\endcsname{0.934}
\expandafter\def\csname simnum@e2_alpha050_c1_200_within_coverage\endcsname{0.934}
\expandafter\def\csname simnum@e2_alpha050_c1_200_within_coverage_mcse\endcsname{0.005}
\expandafter\def\csname simnum@e2_alpha050_c1_200_within_lower_tail_miss\endcsname{0.0507}
\expandafter\def\csname simnum@e2_alpha050_c1_200_within_upper_tail_miss\endcsname{0.0150}
\expandafter\def\csname simnum@e2_alpha050_c1_200_within_average_length\endcsname{0.02122}
\expandafter\def\csname simnum@e2_alpha050_c1_200_within_median_length\endcsname{0.02112}
\expandafter\def\csname simnum@e2_alpha050_c1_200_within_length_mcse\endcsname{\ensuremath{4.265\times10^{-5}}}
\expandafter\def\csname simnum@e2_alpha050_c1_200_within_failure_rate\endcsname{0.000}
\expandafter\def\csname simnum@e2_alpha050_c1_200_within_coverage_given_valid\endcsname{0.934}
\expandafter\def\csname simnum@e2_alpha050_c1_200_gp_coverage\endcsname{0.934}
\expandafter\def\csname simnum@e2_alpha050_c1_200_gp_coverage_mcse\endcsname{0.005}
\expandafter\def\csname simnum@e2_alpha050_c1_200_gp_lower_tail_miss\endcsname{0.0463}
\expandafter\def\csname simnum@e2_alpha050_c1_200_gp_upper_tail_miss\endcsname{0.0193}
\expandafter\def\csname simnum@e2_alpha050_c1_200_gp_average_length\endcsname{0.0215}
\expandafter\def\csname simnum@e2_alpha050_c1_200_gp_median_length\endcsname{0.02138}
\expandafter\def\csname simnum@e2_alpha050_c1_200_gp_length_mcse\endcsname{\ensuremath{4.205\times10^{-5}}}
\expandafter\def\csname simnum@e2_alpha050_c1_200_gp_failure_rate\endcsname{0.000}
\expandafter\def\csname simnum@e2_alpha050_c1_200_gp_coverage_given_valid\endcsname{0.934}
\expandafter\def\csname simnum@e2_alpha050_c1_500_oracle_coverage\endcsname{0.947}
\expandafter\def\csname simnum@e2_alpha050_c1_500_oracle_coverage_mcse\endcsname{0.004}
\expandafter\def\csname simnum@e2_alpha050_c1_500_oracle_lower_tail_miss\endcsname{0.0280}
\expandafter\def\csname simnum@e2_alpha050_c1_500_oracle_upper_tail_miss\endcsname{0.0250}
\expandafter\def\csname simnum@e2_alpha050_c1_500_oracle_average_length\endcsname{0.008659}
\expandafter\def\csname simnum@e2_alpha050_c1_500_oracle_median_length\endcsname{0.008659}
\expandafter\def\csname simnum@e2_alpha050_c1_500_oracle_length_mcse\endcsname{\ensuremath{3.272\times10^{-21}}}
\expandafter\def\csname simnum@e2_alpha050_c1_500_oracle_failure_rate\endcsname{0.000}
\expandafter\def\csname simnum@e2_alpha050_c1_500_oracle_coverage_given_valid\endcsname{0.947}
\expandafter\def\csname simnum@e2_alpha050_c1_500_ridge_coverage\endcsname{0.943}
\expandafter\def\csname simnum@e2_alpha050_c1_500_ridge_coverage_mcse\endcsname{0.004}
\expandafter\def\csname simnum@e2_alpha050_c1_500_ridge_lower_tail_miss\endcsname{0.0380}
\expandafter\def\csname simnum@e2_alpha050_c1_500_ridge_upper_tail_miss\endcsname{0.0187}
\expandafter\def\csname simnum@e2_alpha050_c1_500_ridge_average_length\endcsname{0.008608}
\expandafter\def\csname simnum@e2_alpha050_c1_500_ridge_median_length\endcsname{0.008572}
\expandafter\def\csname simnum@e2_alpha050_c1_500_ridge_length_mcse\endcsname{\ensuremath{1.084\times10^{-5}}}
\expandafter\def\csname simnum@e2_alpha050_c1_500_ridge_failure_rate\endcsname{0.000}
\expandafter\def\csname simnum@e2_alpha050_c1_500_ridge_coverage_given_valid\endcsname{0.943}
\expandafter\def\csname simnum@e2_alpha050_c1_500_within_coverage\endcsname{0.942}
\expandafter\def\csname simnum@e2_alpha050_c1_500_within_coverage_mcse\endcsname{0.004}
\expandafter\def\csname simnum@e2_alpha050_c1_500_within_lower_tail_miss\endcsname{0.0393}
\expandafter\def\csname simnum@e2_alpha050_c1_500_within_upper_tail_miss\endcsname{0.0190}
\expandafter\def\csname simnum@e2_alpha050_c1_500_within_average_length\endcsname{0.008577}
\expandafter\def\csname simnum@e2_alpha050_c1_500_within_median_length\endcsname{0.008541}
\expandafter\def\csname simnum@e2_alpha050_c1_500_within_length_mcse\endcsname{\ensuremath{1.094\times10^{-5}}}
\expandafter\def\csname simnum@e2_alpha050_c1_500_within_failure_rate\endcsname{0.000}
\expandafter\def\csname simnum@e2_alpha050_c1_500_within_coverage_given_valid\endcsname{0.942}
\expandafter\def\csname simnum@e2_alpha050_c1_500_gp_coverage\endcsname{0.942}
\expandafter\def\csname simnum@e2_alpha050_c1_500_gp_coverage_mcse\endcsname{0.004}
\expandafter\def\csname simnum@e2_alpha050_c1_500_gp_lower_tail_miss\endcsname{0.0373}
\expandafter\def\csname simnum@e2_alpha050_c1_500_gp_upper_tail_miss\endcsname{0.0203}
\expandafter\def\csname simnum@e2_alpha050_c1_500_gp_average_length\endcsname{0.008649}
\expandafter\def\csname simnum@e2_alpha050_c1_500_gp_median_length\endcsname{0.008625}
\expandafter\def\csname simnum@e2_alpha050_c1_500_gp_length_mcse\endcsname{\ensuremath{1.097\times10^{-5}}}
\expandafter\def\csname simnum@e2_alpha050_c1_500_gp_failure_rate\endcsname{0.000}
\expandafter\def\csname simnum@e2_alpha050_c1_500_gp_coverage_given_valid\endcsname{0.942}
\expandafter\def\csname simnum@e2_alpha050_c1_1000_oracle_coverage\endcsname{0.951}
\expandafter\def\csname simnum@e2_alpha050_c1_1000_oracle_coverage_mcse\endcsname{0.004}
\expandafter\def\csname simnum@e2_alpha050_c1_1000_oracle_lower_tail_miss\endcsname{0.0253}
\expandafter\def\csname simnum@e2_alpha050_c1_1000_oracle_upper_tail_miss\endcsname{0.0240}
\expandafter\def\csname simnum@e2_alpha050_c1_1000_oracle_average_length\endcsname{0.00433}
\expandafter\def\csname simnum@e2_alpha050_c1_1000_oracle_median_length\endcsname{0.00433}
\expandafter\def\csname simnum@e2_alpha050_c1_1000_oracle_length_mcse\endcsname{\ensuremath{6.543\times10^{-21}}}
\expandafter\def\csname simnum@e2_alpha050_c1_1000_oracle_failure_rate\endcsname{0.000}
\expandafter\def\csname simnum@e2_alpha050_c1_1000_oracle_coverage_given_valid\endcsname{0.951}
\expandafter\def\csname simnum@e2_alpha050_c1_1000_ridge_coverage\endcsname{0.950}
\expandafter\def\csname simnum@e2_alpha050_c1_1000_ridge_coverage_mcse\endcsname{0.004}
\expandafter\def\csname simnum@e2_alpha050_c1_1000_ridge_lower_tail_miss\endcsname{0.0320}
\expandafter\def\csname simnum@e2_alpha050_c1_1000_ridge_upper_tail_miss\endcsname{0.0177}
\expandafter\def\csname simnum@e2_alpha050_c1_1000_ridge_average_length\endcsname{0.004307}
\expandafter\def\csname simnum@e2_alpha050_c1_1000_ridge_median_length\endcsname{0.004303}
\expandafter\def\csname simnum@e2_alpha050_c1_1000_ridge_length_mcse\endcsname{\ensuremath{3.731\times10^{-6}}}
\expandafter\def\csname simnum@e2_alpha050_c1_1000_ridge_failure_rate\endcsname{0.000}
\expandafter\def\csname simnum@e2_alpha050_c1_1000_ridge_coverage_given_valid\endcsname{0.950}
\expandafter\def\csname simnum@e2_alpha050_c1_1000_within_coverage\endcsname{0.949}
\expandafter\def\csname simnum@e2_alpha050_c1_1000_within_coverage_mcse\endcsname{0.004}
\expandafter\def\csname simnum@e2_alpha050_c1_1000_within_lower_tail_miss\endcsname{0.0323}
\expandafter\def\csname simnum@e2_alpha050_c1_1000_within_upper_tail_miss\endcsname{0.0183}
\expandafter\def\csname simnum@e2_alpha050_c1_1000_within_average_length\endcsname{0.004289}
\expandafter\def\csname simnum@e2_alpha050_c1_1000_within_median_length\endcsname{0.004284}
\expandafter\def\csname simnum@e2_alpha050_c1_1000_within_length_mcse\endcsname{\ensuremath{3.741\times10^{-6}}}
\expandafter\def\csname simnum@e2_alpha050_c1_1000_within_failure_rate\endcsname{0.000}
\expandafter\def\csname simnum@e2_alpha050_c1_1000_within_coverage_given_valid\endcsname{0.949}
\expandafter\def\csname simnum@e2_alpha050_c1_1000_gp_coverage\endcsname{0.951}
\expandafter\def\csname simnum@e2_alpha050_c1_1000_gp_coverage_mcse\endcsname{0.004}
\expandafter\def\csname simnum@e2_alpha050_c1_1000_gp_lower_tail_miss\endcsname{0.0297}
\expandafter\def\csname simnum@e2_alpha050_c1_1000_gp_upper_tail_miss\endcsname{0.0197}
\expandafter\def\csname simnum@e2_alpha050_c1_1000_gp_average_length\endcsname{0.004317}
\expandafter\def\csname simnum@e2_alpha050_c1_1000_gp_median_length\endcsname{0.004318}
\expandafter\def\csname simnum@e2_alpha050_c1_1000_gp_length_mcse\endcsname{\ensuremath{3.816\times10^{-6}}}
\expandafter\def\csname simnum@e2_alpha050_c1_1000_gp_failure_rate\endcsname{0.000}
\expandafter\def\csname simnum@e2_alpha050_c1_1000_gp_coverage_given_valid\endcsname{0.951}
\expandafter\def\csname simnum@e2_alpha050_c1_2000_oracle_coverage\endcsname{0.949}
\expandafter\def\csname simnum@e2_alpha050_c1_2000_oracle_coverage_mcse\endcsname{0.004}
\expandafter\def\csname simnum@e2_alpha050_c1_2000_oracle_lower_tail_miss\endcsname{0.0260}
\expandafter\def\csname simnum@e2_alpha050_c1_2000_oracle_upper_tail_miss\endcsname{0.0253}
\expandafter\def\csname simnum@e2_alpha050_c1_2000_oracle_average_length\endcsname{0.002165}
\expandafter\def\csname simnum@e2_alpha050_c1_2000_oracle_median_length\endcsname{0.002165}
\expandafter\def\csname simnum@e2_alpha050_c1_2000_oracle_length_mcse\endcsname{0}
\expandafter\def\csname simnum@e2_alpha050_c1_2000_oracle_failure_rate\endcsname{0.000}
\expandafter\def\csname simnum@e2_alpha050_c1_2000_oracle_coverage_given_valid\endcsname{0.949}
\expandafter\def\csname simnum@e2_alpha050_c1_2000_ridge_coverage\endcsname{0.947}
\expandafter\def\csname simnum@e2_alpha050_c1_2000_ridge_coverage_mcse\endcsname{0.004}
\expandafter\def\csname simnum@e2_alpha050_c1_2000_ridge_lower_tail_miss\endcsname{0.0317}
\expandafter\def\csname simnum@e2_alpha050_c1_2000_ridge_upper_tail_miss\endcsname{0.0210}
\expandafter\def\csname simnum@e2_alpha050_c1_2000_ridge_average_length\endcsname{0.002162}
\expandafter\def\csname simnum@e2_alpha050_c1_2000_ridge_median_length\endcsname{0.002158}
\expandafter\def\csname simnum@e2_alpha050_c1_2000_ridge_length_mcse\endcsname{\ensuremath{1.367\times10^{-6}}}
\expandafter\def\csname simnum@e2_alpha050_c1_2000_ridge_failure_rate\endcsname{0.000}
\expandafter\def\csname simnum@e2_alpha050_c1_2000_ridge_coverage_given_valid\endcsname{0.947}
\expandafter\def\csname simnum@e2_alpha050_c1_2000_within_coverage\endcsname{0.947}
\expandafter\def\csname simnum@e2_alpha050_c1_2000_within_coverage_mcse\endcsname{0.004}
\expandafter\def\csname simnum@e2_alpha050_c1_2000_within_lower_tail_miss\endcsname{0.0317}
\expandafter\def\csname simnum@e2_alpha050_c1_2000_within_upper_tail_miss\endcsname{0.0213}
\expandafter\def\csname simnum@e2_alpha050_c1_2000_within_average_length\endcsname{0.002154}
\expandafter\def\csname simnum@e2_alpha050_c1_2000_within_median_length\endcsname{0.00215}
\expandafter\def\csname simnum@e2_alpha050_c1_2000_within_length_mcse\endcsname{\ensuremath{1.367\times10^{-6}}}
\expandafter\def\csname simnum@e2_alpha050_c1_2000_within_failure_rate\endcsname{0.000}
\expandafter\def\csname simnum@e2_alpha050_c1_2000_within_coverage_given_valid\endcsname{0.947}
\expandafter\def\csname simnum@e2_alpha050_c1_2000_gp_coverage\endcsname{0.946}
\expandafter\def\csname simnum@e2_alpha050_c1_2000_gp_coverage_mcse\endcsname{0.004}
\expandafter\def\csname simnum@e2_alpha050_c1_2000_gp_lower_tail_miss\endcsname{0.0313}
\expandafter\def\csname simnum@e2_alpha050_c1_2000_gp_upper_tail_miss\endcsname{0.0227}
\expandafter\def\csname simnum@e2_alpha050_c1_2000_gp_average_length\endcsname{0.002164}
\expandafter\def\csname simnum@e2_alpha050_c1_2000_gp_median_length\endcsname{0.002162}
\expandafter\def\csname simnum@e2_alpha050_c1_2000_gp_length_mcse\endcsname{\ensuremath{1.417\times10^{-6}}}
\expandafter\def\csname simnum@e2_alpha050_c1_2000_gp_failure_rate\endcsname{0.000}
\expandafter\def\csname simnum@e2_alpha050_c1_2000_gp_coverage_given_valid\endcsname{0.946}
\expandafter\def\csname simnum@e2_alpha050_c1_5000_oracle_coverage\endcsname{0.953}
\expandafter\def\csname simnum@e2_alpha050_c1_5000_oracle_coverage_mcse\endcsname{0.004}
\expandafter\def\csname simnum@e2_alpha050_c1_5000_oracle_lower_tail_miss\endcsname{0.0253}
\expandafter\def\csname simnum@e2_alpha050_c1_5000_oracle_upper_tail_miss\endcsname{0.0213}
\expandafter\def\csname simnum@e2_alpha050_c1_5000_oracle_average_length\endcsname{0.0008659}
\expandafter\def\csname simnum@e2_alpha050_c1_5000_oracle_median_length\endcsname{0.0008659}
\expandafter\def\csname simnum@e2_alpha050_c1_5000_oracle_length_mcse\endcsname{\ensuremath{7.246\times10^{-21}}}
\expandafter\def\csname simnum@e2_alpha050_c1_5000_oracle_failure_rate\endcsname{0.000}
\expandafter\def\csname simnum@e2_alpha050_c1_5000_oracle_coverage_given_valid\endcsname{0.953}
\expandafter\def\csname simnum@e2_alpha050_c1_5000_ridge_coverage\endcsname{0.954}
\expandafter\def\csname simnum@e2_alpha050_c1_5000_ridge_coverage_mcse\endcsname{0.004}
\expandafter\def\csname simnum@e2_alpha050_c1_5000_ridge_lower_tail_miss\endcsname{0.0267}
\expandafter\def\csname simnum@e2_alpha050_c1_5000_ridge_upper_tail_miss\endcsname{0.0197}
\expandafter\def\csname simnum@e2_alpha050_c1_5000_ridge_average_length\endcsname{0.000865}
\expandafter\def\csname simnum@e2_alpha050_c1_5000_ridge_median_length\endcsname{0.0008646}
\expandafter\def\csname simnum@e2_alpha050_c1_5000_ridge_length_mcse\endcsname{\ensuremath{3.444\times10^{-7}}}
\expandafter\def\csname simnum@e2_alpha050_c1_5000_ridge_failure_rate\endcsname{0.000}
\expandafter\def\csname simnum@e2_alpha050_c1_5000_ridge_coverage_given_valid\endcsname{0.954}
\expandafter\def\csname simnum@e2_alpha050_c1_5000_within_coverage\endcsname{0.953}
\expandafter\def\csname simnum@e2_alpha050_c1_5000_within_coverage_mcse\endcsname{0.004}
\expandafter\def\csname simnum@e2_alpha050_c1_5000_within_lower_tail_miss\endcsname{0.0270}
\expandafter\def\csname simnum@e2_alpha050_c1_5000_within_upper_tail_miss\endcsname{0.0200}
\expandafter\def\csname simnum@e2_alpha050_c1_5000_within_average_length\endcsname{0.0008627}
\expandafter\def\csname simnum@e2_alpha050_c1_5000_within_median_length\endcsname{0.0008622}
\expandafter\def\csname simnum@e2_alpha050_c1_5000_within_length_mcse\endcsname{\ensuremath{3.442\times10^{-7}}}
\expandafter\def\csname simnum@e2_alpha050_c1_5000_within_failure_rate\endcsname{0.000}
\expandafter\def\csname simnum@e2_alpha050_c1_5000_within_coverage_given_valid\endcsname{0.953}
\expandafter\def\csname simnum@e2_alpha050_c1_5000_gp_coverage\endcsname{0.954}
\expandafter\def\csname simnum@e2_alpha050_c1_5000_gp_coverage_mcse\endcsname{0.004}
\expandafter\def\csname simnum@e2_alpha050_c1_5000_gp_lower_tail_miss\endcsname{0.0260}
\expandafter\def\csname simnum@e2_alpha050_c1_5000_gp_upper_tail_miss\endcsname{0.0203}
\expandafter\def\csname simnum@e2_alpha050_c1_5000_gp_average_length\endcsname{0.000865}
\expandafter\def\csname simnum@e2_alpha050_c1_5000_gp_median_length\endcsname{0.0008645}
\expandafter\def\csname simnum@e2_alpha050_c1_5000_gp_length_mcse\endcsname{\ensuremath{3.762\times10^{-7}}}
\expandafter\def\csname simnum@e2_alpha050_c1_5000_gp_failure_rate\endcsname{0.000}
\expandafter\def\csname simnum@e2_alpha050_c1_5000_gp_coverage_given_valid\endcsname{0.954}
\expandafter\def\csname simnum@e2_alpha050_c2_100_oracle_coverage\endcsname{0.951}
\expandafter\def\csname simnum@e2_alpha050_c2_100_oracle_coverage_mcse\endcsname{0.004}
\expandafter\def\csname simnum@e2_alpha050_c2_100_oracle_lower_tail_miss\endcsname{0.0200}
\expandafter\def\csname simnum@e2_alpha050_c2_100_oracle_upper_tail_miss\endcsname{0.0290}
\expandafter\def\csname simnum@e2_alpha050_c2_100_oracle_average_length\endcsname{0.08659}
\expandafter\def\csname simnum@e2_alpha050_c2_100_oracle_median_length\endcsname{0.08659}
\expandafter\def\csname simnum@e2_alpha050_c2_100_oracle_length_mcse\endcsname{\ensuremath{2.985\times10^{-19}}}
\expandafter\def\csname simnum@e2_alpha050_c2_100_oracle_failure_rate\endcsname{0.000}
\expandafter\def\csname simnum@e2_alpha050_c2_100_oracle_coverage_given_valid\endcsname{0.951}
\expandafter\def\csname simnum@e2_alpha050_c2_100_ridge_coverage\endcsname{0.930}
\expandafter\def\csname simnum@e2_alpha050_c2_100_ridge_coverage_mcse\endcsname{0.005}
\expandafter\def\csname simnum@e2_alpha050_c2_100_ridge_lower_tail_miss\endcsname{0.0490}
\expandafter\def\csname simnum@e2_alpha050_c2_100_ridge_upper_tail_miss\endcsname{0.0207}
\expandafter\def\csname simnum@e2_alpha050_c2_100_ridge_average_length\endcsname{0.08336}
\expandafter\def\csname simnum@e2_alpha050_c2_100_ridge_median_length\endcsname{0.08246}
\expandafter\def\csname simnum@e2_alpha050_c2_100_ridge_length_mcse\endcsname{0.0002286}
\expandafter\def\csname simnum@e2_alpha050_c2_100_ridge_failure_rate\endcsname{0.000}
\expandafter\def\csname simnum@e2_alpha050_c2_100_ridge_coverage_given_valid\endcsname{0.930}
\expandafter\def\csname simnum@e2_alpha050_c2_100_within_coverage\endcsname{0.926}
\expandafter\def\csname simnum@e2_alpha050_c2_100_within_coverage_mcse\endcsname{0.005}
\expandafter\def\csname simnum@e2_alpha050_c2_100_within_lower_tail_miss\endcsname{0.0543}
\expandafter\def\csname simnum@e2_alpha050_c2_100_within_upper_tail_miss\endcsname{0.0193}
\expandafter\def\csname simnum@e2_alpha050_c2_100_within_average_length\endcsname{0.08198}
\expandafter\def\csname simnum@e2_alpha050_c2_100_within_median_length\endcsname{0.08112}
\expandafter\def\csname simnum@e2_alpha050_c2_100_within_length_mcse\endcsname{0.0002363}
\expandafter\def\csname simnum@e2_alpha050_c2_100_within_failure_rate\endcsname{0.000}
\expandafter\def\csname simnum@e2_alpha050_c2_100_within_coverage_given_valid\endcsname{0.926}
\expandafter\def\csname simnum@e2_alpha050_c2_100_gp_coverage\endcsname{0.933}
\expandafter\def\csname simnum@e2_alpha050_c2_100_gp_coverage_mcse\endcsname{0.005}
\expandafter\def\csname simnum@e2_alpha050_c2_100_gp_lower_tail_miss\endcsname{0.0417}
\expandafter\def\csname simnum@e2_alpha050_c2_100_gp_upper_tail_miss\endcsname{0.0250}
\expandafter\def\csname simnum@e2_alpha050_c2_100_gp_average_length\endcsname{0.08522}
\expandafter\def\csname simnum@e2_alpha050_c2_100_gp_median_length\endcsname{0.08447}
\expandafter\def\csname simnum@e2_alpha050_c2_100_gp_length_mcse\endcsname{0.0002301}
\expandafter\def\csname simnum@e2_alpha050_c2_100_gp_failure_rate\endcsname{0.000}
\expandafter\def\csname simnum@e2_alpha050_c2_100_gp_coverage_given_valid\endcsname{0.933}
\expandafter\def\csname simnum@e2_alpha050_c2_200_oracle_coverage\endcsname{0.960}
\expandafter\def\csname simnum@e2_alpha050_c2_200_oracle_coverage_mcse\endcsname{0.004}
\expandafter\def\csname simnum@e2_alpha050_c2_200_oracle_lower_tail_miss\endcsname{0.0210}
\expandafter\def\csname simnum@e2_alpha050_c2_200_oracle_upper_tail_miss\endcsname{0.0190}
\expandafter\def\csname simnum@e2_alpha050_c2_200_oracle_average_length\endcsname{0.0433}
\expandafter\def\csname simnum@e2_alpha050_c2_200_oracle_median_length\endcsname{0.0433}
\expandafter\def\csname simnum@e2_alpha050_c2_200_oracle_length_mcse\endcsname{\ensuremath{3.172\times10^{-20}}}
\expandafter\def\csname simnum@e2_alpha050_c2_200_oracle_failure_rate\endcsname{0.000}
\expandafter\def\csname simnum@e2_alpha050_c2_200_oracle_coverage_given_valid\endcsname{0.960}
\expandafter\def\csname simnum@e2_alpha050_c2_200_ridge_coverage\endcsname{0.946}
\expandafter\def\csname simnum@e2_alpha050_c2_200_ridge_coverage_mcse\endcsname{0.004}
\expandafter\def\csname simnum@e2_alpha050_c2_200_ridge_lower_tail_miss\endcsname{0.0420}
\expandafter\def\csname simnum@e2_alpha050_c2_200_ridge_upper_tail_miss\endcsname{0.0120}
\expandafter\def\csname simnum@e2_alpha050_c2_200_ridge_average_length\endcsname{0.04251}
\expandafter\def\csname simnum@e2_alpha050_c2_200_ridge_median_length\endcsname{0.04226}
\expandafter\def\csname simnum@e2_alpha050_c2_200_ridge_length_mcse\endcsname{\ensuremath{8.261\times10^{-5}}}
\expandafter\def\csname simnum@e2_alpha050_c2_200_ridge_failure_rate\endcsname{0.000}
\expandafter\def\csname simnum@e2_alpha050_c2_200_ridge_coverage_given_valid\endcsname{0.946}
\expandafter\def\csname simnum@e2_alpha050_c2_200_within_coverage\endcsname{0.941}
\expandafter\def\csname simnum@e2_alpha050_c2_200_within_coverage_mcse\endcsname{0.004}
\expandafter\def\csname simnum@e2_alpha050_c2_200_within_lower_tail_miss\endcsname{0.0467}
\expandafter\def\csname simnum@e2_alpha050_c2_200_within_upper_tail_miss\endcsname{0.0127}
\expandafter\def\csname simnum@e2_alpha050_c2_200_within_average_length\endcsname{0.04177}
\expandafter\def\csname simnum@e2_alpha050_c2_200_within_median_length\endcsname{0.04151}
\expandafter\def\csname simnum@e2_alpha050_c2_200_within_length_mcse\endcsname{\ensuremath{8.374\times10^{-5}}}
\expandafter\def\csname simnum@e2_alpha050_c2_200_within_failure_rate\endcsname{0.000}
\expandafter\def\csname simnum@e2_alpha050_c2_200_within_coverage_given_valid\endcsname{0.941}
\expandafter\def\csname simnum@e2_alpha050_c2_200_gp_coverage\endcsname{0.946}
\expandafter\def\csname simnum@e2_alpha050_c2_200_gp_coverage_mcse\endcsname{0.004}
\expandafter\def\csname simnum@e2_alpha050_c2_200_gp_lower_tail_miss\endcsname{0.0390}
\expandafter\def\csname simnum@e2_alpha050_c2_200_gp_upper_tail_miss\endcsname{0.0150}
\expandafter\def\csname simnum@e2_alpha050_c2_200_gp_average_length\endcsname{0.04299}
\expandafter\def\csname simnum@e2_alpha050_c2_200_gp_median_length\endcsname{0.04269}
\expandafter\def\csname simnum@e2_alpha050_c2_200_gp_length_mcse\endcsname{\ensuremath{8.331\times10^{-5}}}
\expandafter\def\csname simnum@e2_alpha050_c2_200_gp_failure_rate\endcsname{0.000}
\expandafter\def\csname simnum@e2_alpha050_c2_200_gp_coverage_given_valid\endcsname{0.946}
\expandafter\def\csname simnum@e2_alpha050_c2_500_oracle_coverage\endcsname{0.952}
\expandafter\def\csname simnum@e2_alpha050_c2_500_oracle_coverage_mcse\endcsname{0.004}
\expandafter\def\csname simnum@e2_alpha050_c2_500_oracle_lower_tail_miss\endcsname{0.0193}
\expandafter\def\csname simnum@e2_alpha050_c2_500_oracle_upper_tail_miss\endcsname{0.0290}
\expandafter\def\csname simnum@e2_alpha050_c2_500_oracle_average_length\endcsname{0.01732}
\expandafter\def\csname simnum@e2_alpha050_c2_500_oracle_median_length\endcsname{0.01732}
\expandafter\def\csname simnum@e2_alpha050_c2_500_oracle_length_mcse\endcsname{\ensuremath{6.94\times10^{-21}}}
\expandafter\def\csname simnum@e2_alpha050_c2_500_oracle_failure_rate\endcsname{0.000}
\expandafter\def\csname simnum@e2_alpha050_c2_500_oracle_coverage_given_valid\endcsname{0.952}
\expandafter\def\csname simnum@e2_alpha050_c2_500_ridge_coverage\endcsname{0.951}
\expandafter\def\csname simnum@e2_alpha050_c2_500_ridge_coverage_mcse\endcsname{0.004}
\expandafter\def\csname simnum@e2_alpha050_c2_500_ridge_lower_tail_miss\endcsname{0.0280}
\expandafter\def\csname simnum@e2_alpha050_c2_500_ridge_upper_tail_miss\endcsname{0.0207}
\expandafter\def\csname simnum@e2_alpha050_c2_500_ridge_average_length\endcsname{0.0172}
\expandafter\def\csname simnum@e2_alpha050_c2_500_ridge_median_length\endcsname{0.01714}
\expandafter\def\csname simnum@e2_alpha050_c2_500_ridge_length_mcse\endcsname{\ensuremath{2.124\times10^{-5}}}
\expandafter\def\csname simnum@e2_alpha050_c2_500_ridge_failure_rate\endcsname{0.000}
\expandafter\def\csname simnum@e2_alpha050_c2_500_ridge_coverage_given_valid\endcsname{0.951}
\expandafter\def\csname simnum@e2_alpha050_c2_500_within_coverage\endcsname{0.948}
\expandafter\def\csname simnum@e2_alpha050_c2_500_within_coverage_mcse\endcsname{0.004}
\expandafter\def\csname simnum@e2_alpha050_c2_500_within_lower_tail_miss\endcsname{0.0290}
\expandafter\def\csname simnum@e2_alpha050_c2_500_within_upper_tail_miss\endcsname{0.0233}
\expandafter\def\csname simnum@e2_alpha050_c2_500_within_average_length\endcsname{0.01695}
\expandafter\def\csname simnum@e2_alpha050_c2_500_within_median_length\endcsname{0.01689}
\expandafter\def\csname simnum@e2_alpha050_c2_500_within_length_mcse\endcsname{\ensuremath{2.124\times10^{-5}}}
\expandafter\def\csname simnum@e2_alpha050_c2_500_within_failure_rate\endcsname{0.000}
\expandafter\def\csname simnum@e2_alpha050_c2_500_within_coverage_given_valid\endcsname{0.948}
\expandafter\def\csname simnum@e2_alpha050_c2_500_gp_coverage\endcsname{0.949}
\expandafter\def\csname simnum@e2_alpha050_c2_500_gp_coverage_mcse\endcsname{0.004}
\expandafter\def\csname simnum@e2_alpha050_c2_500_gp_lower_tail_miss\endcsname{0.0260}
\expandafter\def\csname simnum@e2_alpha050_c2_500_gp_upper_tail_miss\endcsname{0.0253}
\expandafter\def\csname simnum@e2_alpha050_c2_500_gp_average_length\endcsname{0.01728}
\expandafter\def\csname simnum@e2_alpha050_c2_500_gp_median_length\endcsname{0.01722}
\expandafter\def\csname simnum@e2_alpha050_c2_500_gp_length_mcse\endcsname{\ensuremath{2.145\times10^{-5}}}
\expandafter\def\csname simnum@e2_alpha050_c2_500_gp_failure_rate\endcsname{0.000}
\expandafter\def\csname simnum@e2_alpha050_c2_500_gp_coverage_given_valid\endcsname{0.949}
\expandafter\def\csname simnum@e2_alpha050_c2_1000_oracle_coverage\endcsname{0.956}
\expandafter\def\csname simnum@e2_alpha050_c2_1000_oracle_coverage_mcse\endcsname{0.004}
\expandafter\def\csname simnum@e2_alpha050_c2_1000_oracle_lower_tail_miss\endcsname{0.0223}
\expandafter\def\csname simnum@e2_alpha050_c2_1000_oracle_upper_tail_miss\endcsname{0.0220}
\expandafter\def\csname simnum@e2_alpha050_c2_1000_oracle_average_length\endcsname{0.008659}
\expandafter\def\csname simnum@e2_alpha050_c2_1000_oracle_median_length\endcsname{0.008659}
\expandafter\def\csname simnum@e2_alpha050_c2_1000_oracle_length_mcse\endcsname{\ensuremath{1.463\times10^{-20}}}
\expandafter\def\csname simnum@e2_alpha050_c2_1000_oracle_failure_rate\endcsname{0.000}
\expandafter\def\csname simnum@e2_alpha050_c2_1000_oracle_coverage_given_valid\endcsname{0.956}
\expandafter\def\csname simnum@e2_alpha050_c2_1000_ridge_coverage\endcsname{0.955}
\expandafter\def\csname simnum@e2_alpha050_c2_1000_ridge_coverage_mcse\endcsname{0.004}
\expandafter\def\csname simnum@e2_alpha050_c2_1000_ridge_lower_tail_miss\endcsname{0.0270}
\expandafter\def\csname simnum@e2_alpha050_c2_1000_ridge_upper_tail_miss\endcsname{0.0177}
\expandafter\def\csname simnum@e2_alpha050_c2_1000_ridge_average_length\endcsname{0.008642}
\expandafter\def\csname simnum@e2_alpha050_c2_1000_ridge_median_length\endcsname{0.008635}
\expandafter\def\csname simnum@e2_alpha050_c2_1000_ridge_length_mcse\endcsname{\ensuremath{7.677\times10^{-6}}}
\expandafter\def\csname simnum@e2_alpha050_c2_1000_ridge_failure_rate\endcsname{0.000}
\expandafter\def\csname simnum@e2_alpha050_c2_1000_ridge_coverage_given_valid\endcsname{0.955}
\expandafter\def\csname simnum@e2_alpha050_c2_1000_within_coverage\endcsname{0.954}
\expandafter\def\csname simnum@e2_alpha050_c2_1000_within_coverage_mcse\endcsname{0.004}
\expandafter\def\csname simnum@e2_alpha050_c2_1000_within_lower_tail_miss\endcsname{0.0277}
\expandafter\def\csname simnum@e2_alpha050_c2_1000_within_upper_tail_miss\endcsname{0.0183}
\expandafter\def\csname simnum@e2_alpha050_c2_1000_within_average_length\endcsname{0.00854}
\expandafter\def\csname simnum@e2_alpha050_c2_1000_within_median_length\endcsname{0.008532}
\expandafter\def\csname simnum@e2_alpha050_c2_1000_within_length_mcse\endcsname{\ensuremath{7.653\times10^{-6}}}
\expandafter\def\csname simnum@e2_alpha050_c2_1000_within_failure_rate\endcsname{0.000}
\expandafter\def\csname simnum@e2_alpha050_c2_1000_within_coverage_given_valid\endcsname{0.954}
\expandafter\def\csname simnum@e2_alpha050_c2_1000_gp_coverage\endcsname{0.955}
\expandafter\def\csname simnum@e2_alpha050_c2_1000_gp_coverage_mcse\endcsname{0.004}
\expandafter\def\csname simnum@e2_alpha050_c2_1000_gp_lower_tail_miss\endcsname{0.0257}
\expandafter\def\csname simnum@e2_alpha050_c2_1000_gp_upper_tail_miss\endcsname{0.0190}
\expandafter\def\csname simnum@e2_alpha050_c2_1000_gp_average_length\endcsname{0.008659}
\expandafter\def\csname simnum@e2_alpha050_c2_1000_gp_median_length\endcsname{0.008653}
\expandafter\def\csname simnum@e2_alpha050_c2_1000_gp_length_mcse\endcsname{\ensuremath{7.83\times10^{-6}}}
\expandafter\def\csname simnum@e2_alpha050_c2_1000_gp_failure_rate\endcsname{0.000}
\expandafter\def\csname simnum@e2_alpha050_c2_1000_gp_coverage_given_valid\endcsname{0.955}
\expandafter\def\csname simnum@e2_alpha050_c2_2000_oracle_coverage\endcsname{0.956}
\expandafter\def\csname simnum@e2_alpha050_c2_2000_oracle_coverage_mcse\endcsname{0.004}
\expandafter\def\csname simnum@e2_alpha050_c2_2000_oracle_lower_tail_miss\endcsname{0.0223}
\expandafter\def\csname simnum@e2_alpha050_c2_2000_oracle_upper_tail_miss\endcsname{0.0217}
\expandafter\def\csname simnum@e2_alpha050_c2_2000_oracle_average_length\endcsname{0.00433}
\expandafter\def\csname simnum@e2_alpha050_c2_2000_oracle_median_length\endcsname{0.00433}
\expandafter\def\csname simnum@e2_alpha050_c2_2000_oracle_length_mcse\endcsname{0}
\expandafter\def\csname simnum@e2_alpha050_c2_2000_oracle_failure_rate\endcsname{0.000}
\expandafter\def\csname simnum@e2_alpha050_c2_2000_oracle_coverage_given_valid\endcsname{0.956}
\expandafter\def\csname simnum@e2_alpha050_c2_2000_ridge_coverage\endcsname{0.953}
\expandafter\def\csname simnum@e2_alpha050_c2_2000_ridge_coverage_mcse\endcsname{0.004}
\expandafter\def\csname simnum@e2_alpha050_c2_2000_ridge_lower_tail_miss\endcsname{0.0290}
\expandafter\def\csname simnum@e2_alpha050_c2_2000_ridge_upper_tail_miss\endcsname{0.0177}
\expandafter\def\csname simnum@e2_alpha050_c2_2000_ridge_average_length\endcsname{0.004321}
\expandafter\def\csname simnum@e2_alpha050_c2_2000_ridge_median_length\endcsname{0.004315}
\expandafter\def\csname simnum@e2_alpha050_c2_2000_ridge_length_mcse\endcsname{\ensuremath{2.757\times10^{-6}}}
\expandafter\def\csname simnum@e2_alpha050_c2_2000_ridge_failure_rate\endcsname{0.000}
\expandafter\def\csname simnum@e2_alpha050_c2_2000_ridge_coverage_given_valid\endcsname{0.953}
\expandafter\def\csname simnum@e2_alpha050_c2_2000_within_coverage\endcsname{0.952}
\expandafter\def\csname simnum@e2_alpha050_c2_2000_within_coverage_mcse\endcsname{0.004}
\expandafter\def\csname simnum@e2_alpha050_c2_2000_within_lower_tail_miss\endcsname{0.0297}
\expandafter\def\csname simnum@e2_alpha050_c2_2000_within_upper_tail_miss\endcsname{0.0180}
\expandafter\def\csname simnum@e2_alpha050_c2_2000_within_average_length\endcsname{0.004282}
\expandafter\def\csname simnum@e2_alpha050_c2_2000_within_median_length\endcsname{0.004276}
\expandafter\def\csname simnum@e2_alpha050_c2_2000_within_length_mcse\endcsname{\ensuremath{2.747\times10^{-6}}}
\expandafter\def\csname simnum@e2_alpha050_c2_2000_within_failure_rate\endcsname{0.000}
\expandafter\def\csname simnum@e2_alpha050_c2_2000_within_coverage_given_valid\endcsname{0.952}
\expandafter\def\csname simnum@e2_alpha050_c2_2000_gp_coverage\endcsname{0.954}
\expandafter\def\csname simnum@e2_alpha050_c2_2000_gp_coverage_mcse\endcsname{0.004}
\expandafter\def\csname simnum@e2_alpha050_c2_2000_gp_lower_tail_miss\endcsname{0.0273}
\expandafter\def\csname simnum@e2_alpha050_c2_2000_gp_upper_tail_miss\endcsname{0.0183}
\expandafter\def\csname simnum@e2_alpha050_c2_2000_gp_average_length\endcsname{0.004325}
\expandafter\def\csname simnum@e2_alpha050_c2_2000_gp_median_length\endcsname{0.004316}
\expandafter\def\csname simnum@e2_alpha050_c2_2000_gp_length_mcse\endcsname{\ensuremath{2.875\times10^{-6}}}
\expandafter\def\csname simnum@e2_alpha050_c2_2000_gp_failure_rate\endcsname{0.000}
\expandafter\def\csname simnum@e2_alpha050_c2_2000_gp_coverage_given_valid\endcsname{0.954}
\expandafter\def\csname simnum@e2_alpha050_c2_5000_oracle_coverage\endcsname{0.957}
\expandafter\def\csname simnum@e2_alpha050_c2_5000_oracle_coverage_mcse\endcsname{0.004}
\expandafter\def\csname simnum@e2_alpha050_c2_5000_oracle_lower_tail_miss\endcsname{0.0213}
\expandafter\def\csname simnum@e2_alpha050_c2_5000_oracle_upper_tail_miss\endcsname{0.0217}
\expandafter\def\csname simnum@e2_alpha050_c2_5000_oracle_average_length\endcsname{0.001732}
\expandafter\def\csname simnum@e2_alpha050_c2_5000_oracle_median_length\endcsname{0.001732}
\expandafter\def\csname simnum@e2_alpha050_c2_5000_oracle_length_mcse\endcsname{\ensuremath{1.442\times10^{-20}}}
\expandafter\def\csname simnum@e2_alpha050_c2_5000_oracle_failure_rate\endcsname{0.000}
\expandafter\def\csname simnum@e2_alpha050_c2_5000_oracle_coverage_given_valid\endcsname{0.957}
\expandafter\def\csname simnum@e2_alpha050_c2_5000_ridge_coverage\endcsname{0.956}
\expandafter\def\csname simnum@e2_alpha050_c2_5000_ridge_coverage_mcse\endcsname{0.004}
\expandafter\def\csname simnum@e2_alpha050_c2_5000_ridge_lower_tail_miss\endcsname{0.0247}
\expandafter\def\csname simnum@e2_alpha050_c2_5000_ridge_upper_tail_miss\endcsname{0.0193}
\expandafter\def\csname simnum@e2_alpha050_c2_5000_ridge_average_length\endcsname{0.001731}
\expandafter\def\csname simnum@e2_alpha050_c2_5000_ridge_median_length\endcsname{0.001731}
\expandafter\def\csname simnum@e2_alpha050_c2_5000_ridge_length_mcse\endcsname{\ensuremath{6.841\times10^{-7}}}
\expandafter\def\csname simnum@e2_alpha050_c2_5000_ridge_failure_rate\endcsname{0.000}
\expandafter\def\csname simnum@e2_alpha050_c2_5000_ridge_coverage_given_valid\endcsname{0.956}
\expandafter\def\csname simnum@e2_alpha050_c2_5000_within_coverage\endcsname{0.955}
\expandafter\def\csname simnum@e2_alpha050_c2_5000_within_coverage_mcse\endcsname{0.004}
\expandafter\def\csname simnum@e2_alpha050_c2_5000_within_lower_tail_miss\endcsname{0.0250}
\expandafter\def\csname simnum@e2_alpha050_c2_5000_within_upper_tail_miss\endcsname{0.0197}
\expandafter\def\csname simnum@e2_alpha050_c2_5000_within_average_length\endcsname{0.001721}
\expandafter\def\csname simnum@e2_alpha050_c2_5000_within_median_length\endcsname{0.00172}
\expandafter\def\csname simnum@e2_alpha050_c2_5000_within_length_mcse\endcsname{\ensuremath{6.819\times10^{-7}}}
\expandafter\def\csname simnum@e2_alpha050_c2_5000_within_failure_rate\endcsname{0.000}
\expandafter\def\csname simnum@e2_alpha050_c2_5000_within_coverage_given_valid\endcsname{0.955}
\expandafter\def\csname simnum@e2_alpha050_c2_5000_gp_coverage\endcsname{0.957}
\expandafter\def\csname simnum@e2_alpha050_c2_5000_gp_coverage_mcse\endcsname{0.004}
\expandafter\def\csname simnum@e2_alpha050_c2_5000_gp_lower_tail_miss\endcsname{0.0240}
\expandafter\def\csname simnum@e2_alpha050_c2_5000_gp_upper_tail_miss\endcsname{0.0193}
\expandafter\def\csname simnum@e2_alpha050_c2_5000_gp_average_length\endcsname{0.001731}
\expandafter\def\csname simnum@e2_alpha050_c2_5000_gp_median_length\endcsname{0.001732}
\expandafter\def\csname simnum@e2_alpha050_c2_5000_gp_length_mcse\endcsname{\ensuremath{7.47\times10^{-7}}}
\expandafter\def\csname simnum@e2_alpha050_c2_5000_gp_failure_rate\endcsname{0.000}
\expandafter\def\csname simnum@e2_alpha050_c2_5000_gp_coverage_given_valid\endcsname{0.957}
\expandafter\def\csname simnum@e2_alpha075_c1_100_oracle_coverage\endcsname{0.940}
\expandafter\def\csname simnum@e2_alpha075_c1_100_oracle_coverage_mcse\endcsname{0.004}
\expandafter\def\csname simnum@e2_alpha075_c1_100_oracle_lower_tail_miss\endcsname{0.0257}
\expandafter\def\csname simnum@e2_alpha075_c1_100_oracle_upper_tail_miss\endcsname{0.0343}
\expandafter\def\csname simnum@e2_alpha075_c1_100_oracle_average_length\endcsname{0.01369}
\expandafter\def\csname simnum@e2_alpha075_c1_100_oracle_median_length\endcsname{0.01369}
\expandafter\def\csname simnum@e2_alpha075_c1_100_oracle_length_mcse\endcsname{\ensuremath{1.208\times10^{-19}}}
\expandafter\def\csname simnum@e2_alpha075_c1_100_oracle_failure_rate\endcsname{0.000}
\expandafter\def\csname simnum@e2_alpha075_c1_100_oracle_coverage_given_valid\endcsname{0.940}
\expandafter\def\csname simnum@e2_alpha075_c1_100_ridge_coverage\endcsname{0.919}
\expandafter\def\csname simnum@e2_alpha075_c1_100_ridge_coverage_mcse\endcsname{0.005}
\expandafter\def\csname simnum@e2_alpha075_c1_100_ridge_lower_tail_miss\endcsname{0.0613}
\expandafter\def\csname simnum@e2_alpha075_c1_100_ridge_upper_tail_miss\endcsname{0.0200}
\expandafter\def\csname simnum@e2_alpha075_c1_100_ridge_average_length\endcsname{0.01321}
\expandafter\def\csname simnum@e2_alpha075_c1_100_ridge_median_length\endcsname{0.01309}
\expandafter\def\csname simnum@e2_alpha075_c1_100_ridge_length_mcse\endcsname{\ensuremath{3.664\times10^{-5}}}
\expandafter\def\csname simnum@e2_alpha075_c1_100_ridge_failure_rate\endcsname{0.000}
\expandafter\def\csname simnum@e2_alpha075_c1_100_ridge_coverage_given_valid\endcsname{0.919}
\expandafter\def\csname simnum@e2_alpha075_c1_100_within_coverage\endcsname{0.923}
\expandafter\def\csname simnum@e2_alpha075_c1_100_within_coverage_mcse\endcsname{0.005}
\expandafter\def\csname simnum@e2_alpha075_c1_100_within_lower_tail_miss\endcsname{0.0593}
\expandafter\def\csname simnum@e2_alpha075_c1_100_within_upper_tail_miss\endcsname{0.0180}
\expandafter\def\csname simnum@e2_alpha075_c1_100_within_average_length\endcsname{0.01357}
\expandafter\def\csname simnum@e2_alpha075_c1_100_within_median_length\endcsname{0.01341}
\expandafter\def\csname simnum@e2_alpha075_c1_100_within_length_mcse\endcsname{\ensuremath{3.894\times10^{-5}}}
\expandafter\def\csname simnum@e2_alpha075_c1_100_within_failure_rate\endcsname{0.000}
\expandafter\def\csname simnum@e2_alpha075_c1_100_within_coverage_given_valid\endcsname{0.923}
\expandafter\def\csname simnum@e2_alpha075_c1_200_oracle_coverage\endcsname{0.938}
\expandafter\def\csname simnum@e2_alpha075_c1_200_oracle_coverage_mcse\endcsname{0.004}
\expandafter\def\csname simnum@e2_alpha075_c1_200_oracle_lower_tail_miss\endcsname{0.0300}
\expandafter\def\csname simnum@e2_alpha075_c1_200_oracle_upper_tail_miss\endcsname{0.0323}
\expandafter\def\csname simnum@e2_alpha075_c1_200_oracle_average_length\endcsname{0.005757}
\expandafter\def\csname simnum@e2_alpha075_c1_200_oracle_median_length\endcsname{0.005757}
\expandafter\def\csname simnum@e2_alpha075_c1_200_oracle_length_mcse\endcsname{\ensuremath{1.607\times10^{-20}}}
\expandafter\def\csname simnum@e2_alpha075_c1_200_oracle_failure_rate\endcsname{0.000}
\expandafter\def\csname simnum@e2_alpha075_c1_200_oracle_coverage_given_valid\endcsname{0.938}
\expandafter\def\csname simnum@e2_alpha075_c1_200_ridge_coverage\endcsname{0.935}
\expandafter\def\csname simnum@e2_alpha075_c1_200_ridge_coverage_mcse\endcsname{0.004}
\expandafter\def\csname simnum@e2_alpha075_c1_200_ridge_lower_tail_miss\endcsname{0.0453}
\expandafter\def\csname simnum@e2_alpha075_c1_200_ridge_upper_tail_miss\endcsname{0.0193}
\expandafter\def\csname simnum@e2_alpha075_c1_200_ridge_average_length\endcsname{0.005665}
\expandafter\def\csname simnum@e2_alpha075_c1_200_ridge_median_length\endcsname{0.005637}
\expandafter\def\csname simnum@e2_alpha075_c1_200_ridge_length_mcse\endcsname{\ensuremath{1.1\times10^{-5}}}
\expandafter\def\csname simnum@e2_alpha075_c1_200_ridge_failure_rate\endcsname{0.000}
\expandafter\def\csname simnum@e2_alpha075_c1_200_ridge_coverage_given_valid\endcsname{0.935}
\expandafter\def\csname simnum@e2_alpha075_c1_200_within_coverage\endcsname{0.937}
\expandafter\def\csname simnum@e2_alpha075_c1_200_within_coverage_mcse\endcsname{0.004}
\expandafter\def\csname simnum@e2_alpha075_c1_200_within_lower_tail_miss\endcsname{0.0447}
\expandafter\def\csname simnum@e2_alpha075_c1_200_within_upper_tail_miss\endcsname{0.0183}
\expandafter\def\csname simnum@e2_alpha075_c1_200_within_average_length\endcsname{0.005742}
\expandafter\def\csname simnum@e2_alpha075_c1_200_within_median_length\endcsname{0.005714}
\expandafter\def\csname simnum@e2_alpha075_c1_200_within_length_mcse\endcsname{\ensuremath{1.139\times10^{-5}}}
\expandafter\def\csname simnum@e2_alpha075_c1_200_within_failure_rate\endcsname{0.000}
\expandafter\def\csname simnum@e2_alpha075_c1_200_within_coverage_given_valid\endcsname{0.937}
\expandafter\def\csname simnum@e2_alpha075_c1_500_oracle_coverage\endcsname{0.953}
\expandafter\def\csname simnum@e2_alpha075_c1_500_oracle_coverage_mcse\endcsname{0.004}
\expandafter\def\csname simnum@e2_alpha075_c1_500_oracle_lower_tail_miss\endcsname{0.0230}
\expandafter\def\csname simnum@e2_alpha075_c1_500_oracle_upper_tail_miss\endcsname{0.0237}
\expandafter\def\csname simnum@e2_alpha075_c1_500_oracle_average_length\endcsname{0.001831}
\expandafter\def\csname simnum@e2_alpha075_c1_500_oracle_median_length\endcsname{0.001831}
\expandafter\def\csname simnum@e2_alpha075_c1_500_oracle_length_mcse\endcsname{\ensuremath{1.188\times10^{-20}}}
\expandafter\def\csname simnum@e2_alpha075_c1_500_oracle_failure_rate\endcsname{0.000}
\expandafter\def\csname simnum@e2_alpha075_c1_500_oracle_coverage_given_valid\endcsname{0.953}
\expandafter\def\csname simnum@e2_alpha075_c1_500_ridge_coverage\endcsname{0.947}
\expandafter\def\csname simnum@e2_alpha075_c1_500_ridge_coverage_mcse\endcsname{0.004}
\expandafter\def\csname simnum@e2_alpha075_c1_500_ridge_lower_tail_miss\endcsname{0.0370}
\expandafter\def\csname simnum@e2_alpha075_c1_500_ridge_upper_tail_miss\endcsname{0.0163}
\expandafter\def\csname simnum@e2_alpha075_c1_500_ridge_average_length\endcsname{0.001817}
\expandafter\def\csname simnum@e2_alpha075_c1_500_ridge_median_length\endcsname{0.00181}
\expandafter\def\csname simnum@e2_alpha075_c1_500_ridge_length_mcse\endcsname{\ensuremath{2.262\times10^{-6}}}
\expandafter\def\csname simnum@e2_alpha075_c1_500_ridge_failure_rate\endcsname{0.000}
\expandafter\def\csname simnum@e2_alpha075_c1_500_ridge_coverage_given_valid\endcsname{0.947}
\expandafter\def\csname simnum@e2_alpha075_c1_500_within_coverage\endcsname{0.948}
\expandafter\def\csname simnum@e2_alpha075_c1_500_within_coverage_mcse\endcsname{0.004}
\expandafter\def\csname simnum@e2_alpha075_c1_500_within_lower_tail_miss\endcsname{0.0367}
\expandafter\def\csname simnum@e2_alpha075_c1_500_within_upper_tail_miss\endcsname{0.0153}
\expandafter\def\csname simnum@e2_alpha075_c1_500_within_average_length\endcsname{0.001826}
\expandafter\def\csname simnum@e2_alpha075_c1_500_within_median_length\endcsname{0.001818}
\expandafter\def\csname simnum@e2_alpha075_c1_500_within_length_mcse\endcsname{\ensuremath{2.293\times10^{-6}}}
\expandafter\def\csname simnum@e2_alpha075_c1_500_within_failure_rate\endcsname{0.000}
\expandafter\def\csname simnum@e2_alpha075_c1_500_within_coverage_given_valid\endcsname{0.948}
\expandafter\def\csname simnum@e2_alpha075_c1_1000_oracle_coverage\endcsname{0.944}
\expandafter\def\csname simnum@e2_alpha075_c1_1000_oracle_coverage_mcse\endcsname{0.004}
\expandafter\def\csname simnum@e2_alpha075_c1_1000_oracle_lower_tail_miss\endcsname{0.0253}
\expandafter\def\csname simnum@e2_alpha075_c1_1000_oracle_upper_tail_miss\endcsname{0.0303}
\expandafter\def\csname simnum@e2_alpha075_c1_1000_oracle_average_length\endcsname{0.0007699}
\expandafter\def\csname simnum@e2_alpha075_c1_1000_oracle_median_length\endcsname{0.0007699}
\expandafter\def\csname simnum@e2_alpha075_c1_1000_oracle_length_mcse\endcsname{0}
\expandafter\def\csname simnum@e2_alpha075_c1_1000_oracle_failure_rate\endcsname{0.000}
\expandafter\def\csname simnum@e2_alpha075_c1_1000_oracle_coverage_given_valid\endcsname{0.944}
\expandafter\def\csname simnum@e2_alpha075_c1_1000_ridge_coverage\endcsname{0.946}
\expandafter\def\csname simnum@e2_alpha075_c1_1000_ridge_coverage_mcse\endcsname{0.004}
\expandafter\def\csname simnum@e2_alpha075_c1_1000_ridge_lower_tail_miss\endcsname{0.0297}
\expandafter\def\csname simnum@e2_alpha075_c1_1000_ridge_upper_tail_miss\endcsname{0.0240}
\expandafter\def\csname simnum@e2_alpha075_c1_1000_ridge_average_length\endcsname{0.0007674}
\expandafter\def\csname simnum@e2_alpha075_c1_1000_ridge_median_length\endcsname{0.0007653}
\expandafter\def\csname simnum@e2_alpha075_c1_1000_ridge_length_mcse\endcsname{\ensuremath{6.831\times10^{-7}}}
\expandafter\def\csname simnum@e2_alpha075_c1_1000_ridge_failure_rate\endcsname{0.000}
\expandafter\def\csname simnum@e2_alpha075_c1_1000_ridge_coverage_given_valid\endcsname{0.946}
\expandafter\def\csname simnum@e2_alpha075_c1_1000_within_coverage\endcsname{0.947}
\expandafter\def\csname simnum@e2_alpha075_c1_1000_within_coverage_mcse\endcsname{0.004}
\expandafter\def\csname simnum@e2_alpha075_c1_1000_within_lower_tail_miss\endcsname{0.0297}
\expandafter\def\csname simnum@e2_alpha075_c1_1000_within_upper_tail_miss\endcsname{0.0233}
\expandafter\def\csname simnum@e2_alpha075_c1_1000_within_average_length\endcsname{0.0007692}
\expandafter\def\csname simnum@e2_alpha075_c1_1000_within_median_length\endcsname{0.000767}
\expandafter\def\csname simnum@e2_alpha075_c1_1000_within_length_mcse\endcsname{\ensuremath{6.881\times10^{-7}}}
\expandafter\def\csname simnum@e2_alpha075_c1_1000_within_failure_rate\endcsname{0.000}
\expandafter\def\csname simnum@e2_alpha075_c1_1000_within_coverage_given_valid\endcsname{0.947}
\expandafter\def\csname simnum@e2_alpha075_c1_2000_oracle_coverage\endcsname{0.955}
\expandafter\def\csname simnum@e2_alpha075_c1_2000_oracle_coverage_mcse\endcsname{0.004}
\expandafter\def\csname simnum@e2_alpha075_c1_2000_oracle_lower_tail_miss\endcsname{0.0167}
\expandafter\def\csname simnum@e2_alpha075_c1_2000_oracle_upper_tail_miss\endcsname{0.0283}
\expandafter\def\csname simnum@e2_alpha075_c1_2000_oracle_average_length\endcsname{0.0003237}
\expandafter\def\csname simnum@e2_alpha075_c1_2000_oracle_median_length\endcsname{0.0003237}
\expandafter\def\csname simnum@e2_alpha075_c1_2000_oracle_length_mcse\endcsname{\ensuremath{1.796\times10^{-21}}}
\expandafter\def\csname simnum@e2_alpha075_c1_2000_oracle_failure_rate\endcsname{0.000}
\expandafter\def\csname simnum@e2_alpha075_c1_2000_oracle_coverage_given_valid\endcsname{0.955}
\expandafter\def\csname simnum@e2_alpha075_c1_2000_ridge_coverage\endcsname{0.955}
\expandafter\def\csname simnum@e2_alpha075_c1_2000_ridge_coverage_mcse\endcsname{0.004}
\expandafter\def\csname simnum@e2_alpha075_c1_2000_ridge_lower_tail_miss\endcsname{0.0213}
\expandafter\def\csname simnum@e2_alpha075_c1_2000_ridge_upper_tail_miss\endcsname{0.0237}
\expandafter\def\csname simnum@e2_alpha075_c1_2000_ridge_average_length\endcsname{0.0003231}
\expandafter\def\csname simnum@e2_alpha075_c1_2000_ridge_median_length\endcsname{0.0003228}
\expandafter\def\csname simnum@e2_alpha075_c1_2000_ridge_length_mcse\endcsname{\ensuremath{1.971\times10^{-7}}}
\expandafter\def\csname simnum@e2_alpha075_c1_2000_ridge_failure_rate\endcsname{0.000}
\expandafter\def\csname simnum@e2_alpha075_c1_2000_ridge_coverage_given_valid\endcsname{0.955}
\expandafter\def\csname simnum@e2_alpha075_c1_2000_within_coverage\endcsname{0.955}
\expandafter\def\csname simnum@e2_alpha075_c1_2000_within_coverage_mcse\endcsname{0.004}
\expandafter\def\csname simnum@e2_alpha075_c1_2000_within_lower_tail_miss\endcsname{0.0213}
\expandafter\def\csname simnum@e2_alpha075_c1_2000_within_upper_tail_miss\endcsname{0.0237}
\expandafter\def\csname simnum@e2_alpha075_c1_2000_within_average_length\endcsname{0.0003235}
\expandafter\def\csname simnum@e2_alpha075_c1_2000_within_median_length\endcsname{0.0003232}
\expandafter\def\csname simnum@e2_alpha075_c1_2000_within_length_mcse\endcsname{\ensuremath{1.979\times10^{-7}}}
\expandafter\def\csname simnum@e2_alpha075_c1_2000_within_failure_rate\endcsname{0.000}
\expandafter\def\csname simnum@e2_alpha075_c1_2000_within_coverage_given_valid\endcsname{0.955}
\expandafter\def\csname simnum@e2_alpha075_c1_5000_oracle_coverage\endcsname{0.946}
\expandafter\def\csname simnum@e2_alpha075_c1_5000_oracle_coverage_mcse\endcsname{0.004}
\expandafter\def\csname simnum@e2_alpha075_c1_5000_oracle_lower_tail_miss\endcsname{0.0263}
\expandafter\def\csname simnum@e2_alpha075_c1_5000_oracle_upper_tail_miss\endcsname{0.0277}
\expandafter\def\csname simnum@e2_alpha075_c1_5000_oracle_average_length\endcsname{0.000103}
\expandafter\def\csname simnum@e2_alpha075_c1_5000_oracle_median_length\endcsname{0.000103}
\expandafter\def\csname simnum@e2_alpha075_c1_5000_oracle_length_mcse\endcsname{\ensuremath{3.548\times10^{-22}}}
\expandafter\def\csname simnum@e2_alpha075_c1_5000_oracle_failure_rate\endcsname{0.000}
\expandafter\def\csname simnum@e2_alpha075_c1_5000_oracle_coverage_given_valid\endcsname{0.946}
\expandafter\def\csname simnum@e2_alpha075_c1_5000_ridge_coverage\endcsname{0.946}
\expandafter\def\csname simnum@e2_alpha075_c1_5000_ridge_coverage_mcse\endcsname{0.004}
\expandafter\def\csname simnum@e2_alpha075_c1_5000_ridge_lower_tail_miss\endcsname{0.0287}
\expandafter\def\csname simnum@e2_alpha075_c1_5000_ridge_upper_tail_miss\endcsname{0.0253}
\expandafter\def\csname simnum@e2_alpha075_c1_5000_ridge_average_length\endcsname{0.0001029}
\expandafter\def\csname simnum@e2_alpha075_c1_5000_ridge_median_length\endcsname{0.0001028}
\expandafter\def\csname simnum@e2_alpha075_c1_5000_ridge_length_mcse\endcsname{\ensuremath{4.191\times10^{-8}}}
\expandafter\def\csname simnum@e2_alpha075_c1_5000_ridge_failure_rate\endcsname{0.000}
\expandafter\def\csname simnum@e2_alpha075_c1_5000_ridge_coverage_given_valid\endcsname{0.946}
\expandafter\def\csname simnum@e2_alpha075_c1_5000_within_coverage\endcsname{0.946}
\expandafter\def\csname simnum@e2_alpha075_c1_5000_within_coverage_mcse\endcsname{0.004}
\expandafter\def\csname simnum@e2_alpha075_c1_5000_within_lower_tail_miss\endcsname{0.0287}
\expandafter\def\csname simnum@e2_alpha075_c1_5000_within_upper_tail_miss\endcsname{0.0253}
\expandafter\def\csname simnum@e2_alpha075_c1_5000_within_average_length\endcsname{0.0001029}
\expandafter\def\csname simnum@e2_alpha075_c1_5000_within_median_length\endcsname{0.0001028}
\expandafter\def\csname simnum@e2_alpha075_c1_5000_within_length_mcse\endcsname{\ensuremath{4.195\times10^{-8}}}
\expandafter\def\csname simnum@e2_alpha075_c1_5000_within_failure_rate\endcsname{0.000}
\expandafter\def\csname simnum@e2_alpha075_c1_5000_within_coverage_given_valid\endcsname{0.946}
\expandafter\def\csname simnum@e2_alpha100_c1_100_oracle_coverage\endcsname{0.950}
\expandafter\def\csname simnum@e2_alpha100_c1_100_oracle_coverage_mcse\endcsname{0.004}
\expandafter\def\csname simnum@e2_alpha100_c1_100_oracle_lower_tail_miss\endcsname{0.0230}
\expandafter\def\csname simnum@e2_alpha100_c1_100_oracle_upper_tail_miss\endcsname{0.0267}
\expandafter\def\csname simnum@e2_alpha100_c1_100_oracle_average_length\endcsname{0.00433}
\expandafter\def\csname simnum@e2_alpha100_c1_100_oracle_median_length\endcsname{0.00433}
\expandafter\def\csname simnum@e2_alpha100_c1_100_oracle_length_mcse\endcsname{\ensuremath{1.724\times10^{-20}}}
\expandafter\def\csname simnum@e2_alpha100_c1_100_oracle_failure_rate\endcsname{0.000}
\expandafter\def\csname simnum@e2_alpha100_c1_100_oracle_coverage_given_valid\endcsname{0.950}
\expandafter\def\csname simnum@e2_alpha100_c1_100_ridge_coverage\endcsname{0.928}
\expandafter\def\csname simnum@e2_alpha100_c1_100_ridge_coverage_mcse\endcsname{0.005}
\expandafter\def\csname simnum@e2_alpha100_c1_100_ridge_lower_tail_miss\endcsname{0.0543}
\expandafter\def\csname simnum@e2_alpha100_c1_100_ridge_upper_tail_miss\endcsname{0.0180}
\expandafter\def\csname simnum@e2_alpha100_c1_100_ridge_average_length\endcsname{0.00417}
\expandafter\def\csname simnum@e2_alpha100_c1_100_ridge_median_length\endcsname{0.004115}
\expandafter\def\csname simnum@e2_alpha100_c1_100_ridge_length_mcse\endcsname{\ensuremath{1.136\times10^{-5}}}
\expandafter\def\csname simnum@e2_alpha100_c1_100_ridge_failure_rate\endcsname{0.000}
\expandafter\def\csname simnum@e2_alpha100_c1_100_ridge_coverage_given_valid\endcsname{0.928}
\expandafter\def\csname simnum@e2_alpha100_c1_100_within_coverage\endcsname{0.936}
\expandafter\def\csname simnum@e2_alpha100_c1_100_within_coverage_mcse\endcsname{0.004}
\expandafter\def\csname simnum@e2_alpha100_c1_100_within_lower_tail_miss\endcsname{0.0500}
\expandafter\def\csname simnum@e2_alpha100_c1_100_within_upper_tail_miss\endcsname{0.0140}
\expandafter\def\csname simnum@e2_alpha100_c1_100_within_average_length\endcsname{0.004311}
\expandafter\def\csname simnum@e2_alpha100_c1_100_within_median_length\endcsname{0.004255}
\expandafter\def\csname simnum@e2_alpha100_c1_100_within_length_mcse\endcsname{\ensuremath{1.214\times10^{-5}}}
\expandafter\def\csname simnum@e2_alpha100_c1_100_within_failure_rate\endcsname{0.000}
\expandafter\def\csname simnum@e2_alpha100_c1_100_within_coverage_given_valid\endcsname{0.936}
\expandafter\def\csname simnum@e2_alpha100_c1_200_oracle_coverage\endcsname{0.956}
\expandafter\def\csname simnum@e2_alpha100_c1_200_oracle_coverage_mcse\endcsname{0.004}
\expandafter\def\csname simnum@e2_alpha100_c1_200_oracle_lower_tail_miss\endcsname{0.0260}
\expandafter\def\csname simnum@e2_alpha100_c1_200_oracle_upper_tail_miss\endcsname{0.0180}
\expandafter\def\csname simnum@e2_alpha100_c1_200_oracle_average_length\endcsname{0.001531}
\expandafter\def\csname simnum@e2_alpha100_c1_200_oracle_median_length\endcsname{0.001531}
\expandafter\def\csname simnum@e2_alpha100_c1_200_oracle_length_mcse\endcsname{\ensuremath{8.766\times10^{-21}}}
\expandafter\def\csname simnum@e2_alpha100_c1_200_oracle_failure_rate\endcsname{0.000}
\expandafter\def\csname simnum@e2_alpha100_c1_200_oracle_coverage_given_valid\endcsname{0.956}
\expandafter\def\csname simnum@e2_alpha100_c1_200_ridge_coverage\endcsname{0.939}
\expandafter\def\csname simnum@e2_alpha100_c1_200_ridge_coverage_mcse\endcsname{0.004}
\expandafter\def\csname simnum@e2_alpha100_c1_200_ridge_lower_tail_miss\endcsname{0.0480}
\expandafter\def\csname simnum@e2_alpha100_c1_200_ridge_upper_tail_miss\endcsname{0.0130}
\expandafter\def\csname simnum@e2_alpha100_c1_200_ridge_average_length\endcsname{0.001503}
\expandafter\def\csname simnum@e2_alpha100_c1_200_ridge_median_length\endcsname{0.001494}
\expandafter\def\csname simnum@e2_alpha100_c1_200_ridge_length_mcse\endcsname{\ensuremath{2.913\times10^{-6}}}
\expandafter\def\csname simnum@e2_alpha100_c1_200_ridge_failure_rate\endcsname{0.000}
\expandafter\def\csname simnum@e2_alpha100_c1_200_ridge_coverage_given_valid\endcsname{0.939}
\expandafter\def\csname simnum@e2_alpha100_c1_200_within_coverage\endcsname{0.944}
\expandafter\def\csname simnum@e2_alpha100_c1_200_within_coverage_mcse\endcsname{0.004}
\expandafter\def\csname simnum@e2_alpha100_c1_200_within_lower_tail_miss\endcsname{0.0457}
\expandafter\def\csname simnum@e2_alpha100_c1_200_within_upper_tail_miss\endcsname{0.0107}
\expandafter\def\csname simnum@e2_alpha100_c1_200_within_average_length\endcsname{0.001529}
\expandafter\def\csname simnum@e2_alpha100_c1_200_within_median_length\endcsname{0.001519}
\expandafter\def\csname simnum@e2_alpha100_c1_200_within_length_mcse\endcsname{\ensuremath{3.012\times10^{-6}}}
\expandafter\def\csname simnum@e2_alpha100_c1_200_within_failure_rate\endcsname{0.000}
\expandafter\def\csname simnum@e2_alpha100_c1_200_within_coverage_given_valid\endcsname{0.944}
\expandafter\def\csname simnum@e2_alpha100_c1_500_oracle_coverage\endcsname{0.945}
\expandafter\def\csname simnum@e2_alpha100_c1_500_oracle_coverage_mcse\endcsname{0.004}
\expandafter\def\csname simnum@e2_alpha100_c1_500_oracle_lower_tail_miss\endcsname{0.0243}
\expandafter\def\csname simnum@e2_alpha100_c1_500_oracle_upper_tail_miss\endcsname{0.0307}
\expandafter\def\csname simnum@e2_alpha100_c1_500_oracle_average_length\endcsname{0.0003873}
\expandafter\def\csname simnum@e2_alpha100_c1_500_oracle_median_length\endcsname{0.0003873}
\expandafter\def\csname simnum@e2_alpha100_c1_500_oracle_length_mcse\endcsname{\ensuremath{2.003\times10^{-21}}}
\expandafter\def\csname simnum@e2_alpha100_c1_500_oracle_failure_rate\endcsname{0.000}
\expandafter\def\csname simnum@e2_alpha100_c1_500_oracle_coverage_given_valid\endcsname{0.945}
\expandafter\def\csname simnum@e2_alpha100_c1_500_ridge_coverage\endcsname{0.946}
\expandafter\def\csname simnum@e2_alpha100_c1_500_ridge_coverage_mcse\endcsname{0.004}
\expandafter\def\csname simnum@e2_alpha100_c1_500_ridge_lower_tail_miss\endcsname{0.0323}
\expandafter\def\csname simnum@e2_alpha100_c1_500_ridge_upper_tail_miss\endcsname{0.0220}
\expandafter\def\csname simnum@e2_alpha100_c1_500_ridge_average_length\endcsname{0.0003848}
\expandafter\def\csname simnum@e2_alpha100_c1_500_ridge_median_length\endcsname{0.0003838}
\expandafter\def\csname simnum@e2_alpha100_c1_500_ridge_length_mcse\endcsname{\ensuremath{4.774\times10^{-7}}}
\expandafter\def\csname simnum@e2_alpha100_c1_500_ridge_failure_rate\endcsname{0.000}
\expandafter\def\csname simnum@e2_alpha100_c1_500_ridge_coverage_given_valid\endcsname{0.946}
\expandafter\def\csname simnum@e2_alpha100_c1_500_within_coverage\endcsname{0.947}
\expandafter\def\csname simnum@e2_alpha100_c1_500_within_coverage_mcse\endcsname{0.004}
\expandafter\def\csname simnum@e2_alpha100_c1_500_within_lower_tail_miss\endcsname{0.0320}
\expandafter\def\csname simnum@e2_alpha100_c1_500_within_upper_tail_miss\endcsname{0.0213}
\expandafter\def\csname simnum@e2_alpha100_c1_500_within_average_length\endcsname{0.0003876}
\expandafter\def\csname simnum@e2_alpha100_c1_500_within_median_length\endcsname{0.0003869}
\expandafter\def\csname simnum@e2_alpha100_c1_500_within_length_mcse\endcsname{\ensuremath{4.857\times10^{-7}}}
\expandafter\def\csname simnum@e2_alpha100_c1_500_within_failure_rate\endcsname{0.000}
\expandafter\def\csname simnum@e2_alpha100_c1_500_within_coverage_given_valid\endcsname{0.947}
\expandafter\def\csname simnum@e2_alpha100_c1_1000_oracle_coverage\endcsname{0.949}
\expandafter\def\csname simnum@e2_alpha100_c1_1000_oracle_coverage_mcse\endcsname{0.004}
\expandafter\def\csname simnum@e2_alpha100_c1_1000_oracle_lower_tail_miss\endcsname{0.0213}
\expandafter\def\csname simnum@e2_alpha100_c1_1000_oracle_upper_tail_miss\endcsname{0.0300}
\expandafter\def\csname simnum@e2_alpha100_c1_1000_oracle_average_length\endcsname{0.0001369}
\expandafter\def\csname simnum@e2_alpha100_c1_1000_oracle_median_length\endcsname{0.0001369}
\expandafter\def\csname simnum@e2_alpha100_c1_1000_oracle_length_mcse\endcsname{\ensuremath{5.028\times10^{-22}}}
\expandafter\def\csname simnum@e2_alpha100_c1_1000_oracle_failure_rate\endcsname{0.000}
\expandafter\def\csname simnum@e2_alpha100_c1_1000_oracle_coverage_given_valid\endcsname{0.949}
\expandafter\def\csname simnum@e2_alpha100_c1_1000_ridge_coverage\endcsname{0.948}
\expandafter\def\csname simnum@e2_alpha100_c1_1000_ridge_coverage_mcse\endcsname{0.004}
\expandafter\def\csname simnum@e2_alpha100_c1_1000_ridge_lower_tail_miss\endcsname{0.0283}
\expandafter\def\csname simnum@e2_alpha100_c1_1000_ridge_upper_tail_miss\endcsname{0.0233}
\expandafter\def\csname simnum@e2_alpha100_c1_1000_ridge_average_length\endcsname{0.0001366}
\expandafter\def\csname simnum@e2_alpha100_c1_1000_ridge_median_length\endcsname{0.0001366}
\expandafter\def\csname simnum@e2_alpha100_c1_1000_ridge_length_mcse\endcsname{\ensuremath{1.204\times10^{-7}}}
\expandafter\def\csname simnum@e2_alpha100_c1_1000_ridge_failure_rate\endcsname{0.000}
\expandafter\def\csname simnum@e2_alpha100_c1_1000_ridge_coverage_given_valid\endcsname{0.948}
\expandafter\def\csname simnum@e2_alpha100_c1_1000_within_coverage\endcsname{0.949}
\expandafter\def\csname simnum@e2_alpha100_c1_1000_within_coverage_mcse\endcsname{0.004}
\expandafter\def\csname simnum@e2_alpha100_c1_1000_within_lower_tail_miss\endcsname{0.0277}
\expandafter\def\csname simnum@e2_alpha100_c1_1000_within_upper_tail_miss\endcsname{0.0230}
\expandafter\def\csname simnum@e2_alpha100_c1_1000_within_average_length\endcsname{0.0001371}
\expandafter\def\csname simnum@e2_alpha100_c1_1000_within_median_length\endcsname{0.0001371}
\expandafter\def\csname simnum@e2_alpha100_c1_1000_within_length_mcse\endcsname{\ensuremath{1.213\times10^{-7}}}
\expandafter\def\csname simnum@e2_alpha100_c1_1000_within_failure_rate\endcsname{0.000}
\expandafter\def\csname simnum@e2_alpha100_c1_1000_within_coverage_given_valid\endcsname{0.949}
\expandafter\def\csname simnum@e2_alpha100_c1_2000_oracle_coverage\endcsname{0.942}
\expandafter\def\csname simnum@e2_alpha100_c1_2000_oracle_coverage_mcse\endcsname{0.004}
\expandafter\def\csname simnum@e2_alpha100_c1_2000_oracle_lower_tail_miss\endcsname{0.0267}
\expandafter\def\csname simnum@e2_alpha100_c1_2000_oracle_upper_tail_miss\endcsname{0.0317}
\expandafter\def\csname simnum@e2_alpha100_c1_2000_oracle_average_length\endcsname{\ensuremath{4.841\times10^{-5}}}
\expandafter\def\csname simnum@e2_alpha100_c1_2000_oracle_median_length\endcsname{\ensuremath{4.841\times10^{-5}}}
\expandafter\def\csname simnum@e2_alpha100_c1_2000_oracle_length_mcse\endcsname{\ensuremath{9.037\times10^{-24}}}
\expandafter\def\csname simnum@e2_alpha100_c1_2000_oracle_failure_rate\endcsname{0.000}
\expandafter\def\csname simnum@e2_alpha100_c1_2000_oracle_coverage_given_valid\endcsname{0.942}
\expandafter\def\csname simnum@e2_alpha100_c1_2000_ridge_coverage\endcsname{0.945}
\expandafter\def\csname simnum@e2_alpha100_c1_2000_ridge_coverage_mcse\endcsname{0.004}
\expandafter\def\csname simnum@e2_alpha100_c1_2000_ridge_lower_tail_miss\endcsname{0.0303}
\expandafter\def\csname simnum@e2_alpha100_c1_2000_ridge_upper_tail_miss\endcsname{0.0250}
\expandafter\def\csname simnum@e2_alpha100_c1_2000_ridge_average_length\endcsname{\ensuremath{4.833\times10^{-5}}}
\expandafter\def\csname simnum@e2_alpha100_c1_2000_ridge_median_length\endcsname{\ensuremath{4.827\times10^{-5}}}
\expandafter\def\csname simnum@e2_alpha100_c1_2000_ridge_length_mcse\endcsname{\ensuremath{3.092\times10^{-8}}}
\expandafter\def\csname simnum@e2_alpha100_c1_2000_ridge_failure_rate\endcsname{0.000}
\expandafter\def\csname simnum@e2_alpha100_c1_2000_ridge_coverage_given_valid\endcsname{0.945}
\expandafter\def\csname simnum@e2_alpha100_c1_2000_within_coverage\endcsname{0.945}
\expandafter\def\csname simnum@e2_alpha100_c1_2000_within_coverage_mcse\endcsname{0.004}
\expandafter\def\csname simnum@e2_alpha100_c1_2000_within_lower_tail_miss\endcsname{0.0303}
\expandafter\def\csname simnum@e2_alpha100_c1_2000_within_upper_tail_miss\endcsname{0.0247}
\expandafter\def\csname simnum@e2_alpha100_c1_2000_within_average_length\endcsname{\ensuremath{4.842\times10^{-5}}}
\expandafter\def\csname simnum@e2_alpha100_c1_2000_within_median_length\endcsname{\ensuremath{4.836\times10^{-5}}}
\expandafter\def\csname simnum@e2_alpha100_c1_2000_within_length_mcse\endcsname{\ensuremath{3.105\times10^{-8}}}
\expandafter\def\csname simnum@e2_alpha100_c1_2000_within_failure_rate\endcsname{0.000}
\expandafter\def\csname simnum@e2_alpha100_c1_2000_within_coverage_given_valid\endcsname{0.945}
\expandafter\def\csname simnum@e2_alpha100_c1_5000_oracle_coverage\endcsname{0.946}
\expandafter\def\csname simnum@e2_alpha100_c1_5000_oracle_coverage_mcse\endcsname{0.004}
\expandafter\def\csname simnum@e2_alpha100_c1_5000_oracle_lower_tail_miss\endcsname{0.0240}
\expandafter\def\csname simnum@e2_alpha100_c1_5000_oracle_upper_tail_miss\endcsname{0.0303}
\expandafter\def\csname simnum@e2_alpha100_c1_5000_oracle_average_length\endcsname{\ensuremath{1.225\times10^{-5}}}
\expandafter\def\csname simnum@e2_alpha100_c1_5000_oracle_median_length\endcsname{\ensuremath{1.225\times10^{-5}}}
\expandafter\def\csname simnum@e2_alpha100_c1_5000_oracle_length_mcse\endcsname{\ensuremath{3.093\times10^{-23}}}
\expandafter\def\csname simnum@e2_alpha100_c1_5000_oracle_failure_rate\endcsname{0.000}
\expandafter\def\csname simnum@e2_alpha100_c1_5000_oracle_coverage_given_valid\endcsname{0.946}
\expandafter\def\csname simnum@e2_alpha100_c1_5000_ridge_coverage\endcsname{0.944}
\expandafter\def\csname simnum@e2_alpha100_c1_5000_ridge_coverage_mcse\endcsname{0.004}
\expandafter\def\csname simnum@e2_alpha100_c1_5000_ridge_lower_tail_miss\endcsname{0.0283}
\expandafter\def\csname simnum@e2_alpha100_c1_5000_ridge_upper_tail_miss\endcsname{0.0273}
\expandafter\def\csname simnum@e2_alpha100_c1_5000_ridge_average_length\endcsname{\ensuremath{1.225\times10^{-5}}}
\expandafter\def\csname simnum@e2_alpha100_c1_5000_ridge_median_length\endcsname{\ensuremath{1.225\times10^{-5}}}
\expandafter\def\csname simnum@e2_alpha100_c1_5000_ridge_length_mcse\endcsname{\ensuremath{4.882\times10^{-9}}}
\expandafter\def\csname simnum@e2_alpha100_c1_5000_ridge_failure_rate\endcsname{0.000}
\expandafter\def\csname simnum@e2_alpha100_c1_5000_ridge_coverage_given_valid\endcsname{0.944}
\expandafter\def\csname simnum@e2_alpha100_c1_5000_within_coverage\endcsname{0.944}
\expandafter\def\csname simnum@e2_alpha100_c1_5000_within_coverage_mcse\endcsname{0.004}
\expandafter\def\csname simnum@e2_alpha100_c1_5000_within_lower_tail_miss\endcsname{0.0283}
\expandafter\def\csname simnum@e2_alpha100_c1_5000_within_upper_tail_miss\endcsname{0.0273}
\expandafter\def\csname simnum@e2_alpha100_c1_5000_within_average_length\endcsname{\ensuremath{1.226\times10^{-5}}}
\expandafter\def\csname simnum@e2_alpha100_c1_5000_within_median_length\endcsname{\ensuremath{1.226\times10^{-5}}}
\expandafter\def\csname simnum@e2_alpha100_c1_5000_within_length_mcse\endcsname{\ensuremath{4.889\times10^{-9}}}
\expandafter\def\csname simnum@e2_alpha100_c1_5000_within_failure_rate\endcsname{0.000}
\expandafter\def\csname simnum@e2_alpha100_c1_5000_within_coverage_given_valid\endcsname{0.944}
\expandafter\def\csname simnum@e3_sparse_lasso_c1_100_conventional_coverage\endcsname{0.834}
\expandafter\def\csname simnum@e3_sparse_lasso_c1_100_conventional_coverage_mcse\endcsname{0.008}
\expandafter\def\csname simnum@e3_sparse_lasso_c1_100_conventional_lower_tail_miss\endcsname{0.0755}
\expandafter\def\csname simnum@e3_sparse_lasso_c1_100_conventional_upper_tail_miss\endcsname{0.0910}
\expandafter\def\csname simnum@e3_sparse_lasso_c1_100_conventional_average_length\endcsname{0.347}
\expandafter\def\csname simnum@e3_sparse_lasso_c1_100_conventional_median_length\endcsname{0.3414}
\expandafter\def\csname simnum@e3_sparse_lasso_c1_100_conventional_length_mcse\endcsname{0.001293}
\expandafter\def\csname simnum@e3_sparse_lasso_c1_100_conventional_failure_rate\endcsname{0.000}
\expandafter\def\csname simnum@e3_sparse_lasso_c1_100_conventional_coverage_given_valid\endcsname{0.834}
\expandafter\def\csname simnum@e3_sparse_lasso_c1_100_oracle_path_coverage\endcsname{0.851}
\expandafter\def\csname simnum@e3_sparse_lasso_c1_100_oracle_path_coverage_mcse\endcsname{0.008}
\expandafter\def\csname simnum@e3_sparse_lasso_c1_100_oracle_path_lower_tail_miss\endcsname{0.0630}
\expandafter\def\csname simnum@e3_sparse_lasso_c1_100_oracle_path_upper_tail_miss\endcsname{0.0860}
\expandafter\def\csname simnum@e3_sparse_lasso_c1_100_oracle_path_average_length\endcsname{0.3626}
\expandafter\def\csname simnum@e3_sparse_lasso_c1_100_oracle_path_median_length\endcsname{0.3626}
\expandafter\def\csname simnum@e3_sparse_lasso_c1_100_oracle_path_length_mcse\endcsname{\ensuremath{2.484\times10^{-18}}}
\expandafter\def\csname simnum@e3_sparse_lasso_c1_100_oracle_path_failure_rate\endcsname{0.000}
\expandafter\def\csname simnum@e3_sparse_lasso_c1_100_oracle_path_coverage_given_valid\endcsname{0.851}
\expandafter\def\csname simnum@e3_sparse_lasso_c1_100_feasible_path_coverage\endcsname{0.871}
\expandafter\def\csname simnum@e3_sparse_lasso_c1_100_feasible_path_coverage_mcse\endcsname{0.008}
\expandafter\def\csname simnum@e3_sparse_lasso_c1_100_feasible_path_lower_tail_miss\endcsname{0.0495}
\expandafter\def\csname simnum@e3_sparse_lasso_c1_100_feasible_path_upper_tail_miss\endcsname{0.0800}
\expandafter\def\csname simnum@e3_sparse_lasso_c1_100_feasible_path_average_length\endcsname{0.3843}
\expandafter\def\csname simnum@e3_sparse_lasso_c1_100_feasible_path_median_length\endcsname{0.3826}
\expandafter\def\csname simnum@e3_sparse_lasso_c1_100_feasible_path_length_mcse\endcsname{0.0009282}
\expandafter\def\csname simnum@e3_sparse_lasso_c1_100_feasible_path_failure_rate\endcsname{0.000}
\expandafter\def\csname simnum@e3_sparse_lasso_c1_100_feasible_path_coverage_given_valid\endcsname{0.871}
\expandafter\def\csname simnum@e3_sparse_lasso_c1_100_pathvar_gaussian_coverage\endcsname{0.874}
\expandafter\def\csname simnum@e3_sparse_lasso_c1_100_pathvar_gaussian_coverage_mcse\endcsname{0.007}
\expandafter\def\csname simnum@e3_sparse_lasso_c1_100_pathvar_gaussian_lower_tail_miss\endcsname{0.0515}
\expandafter\def\csname simnum@e3_sparse_lasso_c1_100_pathvar_gaussian_upper_tail_miss\endcsname{0.0745}
\expandafter\def\csname simnum@e3_sparse_lasso_c1_100_pathvar_gaussian_average_length\endcsname{0.3859}
\expandafter\def\csname simnum@e3_sparse_lasso_c1_100_pathvar_gaussian_median_length\endcsname{0.3843}
\expandafter\def\csname simnum@e3_sparse_lasso_c1_100_pathvar_gaussian_length_mcse\endcsname{0.0009295}
\expandafter\def\csname simnum@e3_sparse_lasso_c1_100_pathvar_gaussian_failure_rate\endcsname{0.000}
\expandafter\def\csname simnum@e3_sparse_lasso_c1_100_pathvar_gaussian_coverage_given_valid\endcsname{0.874}
\expandafter\def\csname simnum@e3_sparse_lasso_c1_100_wf_pathshape_coverage\endcsname{0.832}
\expandafter\def\csname simnum@e3_sparse_lasso_c1_100_wf_pathshape_coverage_mcse\endcsname{0.008}
\expandafter\def\csname simnum@e3_sparse_lasso_c1_100_wf_pathshape_lower_tail_miss\endcsname{0.0715}
\expandafter\def\csname simnum@e3_sparse_lasso_c1_100_wf_pathshape_upper_tail_miss\endcsname{0.0970}
\expandafter\def\csname simnum@e3_sparse_lasso_c1_100_wf_pathshape_average_length\endcsname{0.3455}
\expandafter\def\csname simnum@e3_sparse_lasso_c1_100_wf_pathshape_median_length\endcsname{0.3396}
\expandafter\def\csname simnum@e3_sparse_lasso_c1_100_wf_pathshape_length_mcse\endcsname{0.001291}
\expandafter\def\csname simnum@e3_sparse_lasso_c1_100_wf_pathshape_failure_rate\endcsname{0.000}
\expandafter\def\csname simnum@e3_sparse_lasso_c1_100_wf_pathshape_coverage_given_valid\endcsname{0.832}
\expandafter\def\csname simnum@e3_sparse_lasso_c1_100_oracle_gaussian_coverage\endcsname{0.851}
\expandafter\def\csname simnum@e3_sparse_lasso_c1_100_oracle_gaussian_coverage_mcse\endcsname{0.008}
\expandafter\def\csname simnum@e3_sparse_lasso_c1_100_oracle_gaussian_lower_tail_miss\endcsname{0.0710}
\expandafter\def\csname simnum@e3_sparse_lasso_c1_100_oracle_gaussian_upper_tail_miss\endcsname{0.0785}
\expandafter\def\csname simnum@e3_sparse_lasso_c1_100_oracle_gaussian_average_length\endcsname{0.3641}
\expandafter\def\csname simnum@e3_sparse_lasso_c1_100_oracle_gaussian_median_length\endcsname{0.3641}
\expandafter\def\csname simnum@e3_sparse_lasso_c1_100_oracle_gaussian_length_mcse\endcsname{\ensuremath{7.848\times10^{-19}}}
\expandafter\def\csname simnum@e3_sparse_lasso_c1_100_oracle_gaussian_failure_rate\endcsname{0.000}
\expandafter\def\csname simnum@e3_sparse_lasso_c1_100_oracle_gaussian_coverage_given_valid\endcsname{0.851}
\expandafter\def\csname simnum@e3_sparse_lasso_c1_100_bonferroni_coverage\endcsname{1.000}
\expandafter\def\csname simnum@e3_sparse_lasso_c1_100_bonferroni_coverage_mcse\endcsname{0.000}
\expandafter\def\csname simnum@e3_sparse_lasso_c1_100_bonferroni_lower_tail_miss\endcsname{0.0000}
\expandafter\def\csname simnum@e3_sparse_lasso_c1_100_bonferroni_upper_tail_miss\endcsname{0.0000}
\expandafter\def\csname simnum@e3_sparse_lasso_c1_100_bonferroni_average_length\endcsname{139.1}
\expandafter\def\csname simnum@e3_sparse_lasso_c1_100_bonferroni_median_length\endcsname{135.1}
\expandafter\def\csname simnum@e3_sparse_lasso_c1_100_bonferroni_length_mcse\endcsname{0.6046}
\expandafter\def\csname simnum@e3_sparse_lasso_c1_100_bonferroni_failure_rate\endcsname{0.000}
\expandafter\def\csname simnum@e3_sparse_lasso_c1_100_bonferroni_coverage_given_valid\endcsname{1.000}
\expandafter\def\csname simnum@e3_sparse_lasso_c1_100_single1_coverage\endcsname{0.947}
\expandafter\def\csname simnum@e3_sparse_lasso_c1_100_single1_coverage_mcse\endcsname{0.005}
\expandafter\def\csname simnum@e3_sparse_lasso_c1_100_single1_lower_tail_miss\endcsname{0.0035}
\expandafter\def\csname simnum@e3_sparse_lasso_c1_100_single1_upper_tail_miss\endcsname{0.0500}
\expandafter\def\csname simnum@e3_sparse_lasso_c1_100_single1_average_length\endcsname{69.58}
\expandafter\def\csname simnum@e3_sparse_lasso_c1_100_single1_median_length\endcsname{67.57}
\expandafter\def\csname simnum@e3_sparse_lasso_c1_100_single1_length_mcse\endcsname{0.3025}
\expandafter\def\csname simnum@e3_sparse_lasso_c1_100_single1_failure_rate\endcsname{0.000}
\expandafter\def\csname simnum@e3_sparse_lasso_c1_100_single1_coverage_given_valid\endcsname{0.947}
\expandafter\def\csname simnum@e3_sparse_lasso_c1_100_single2_coverage\endcsname{0.947}
\expandafter\def\csname simnum@e3_sparse_lasso_c1_100_single2_coverage_mcse\endcsname{0.005}
\expandafter\def\csname simnum@e3_sparse_lasso_c1_100_single2_lower_tail_miss\endcsname{0.0035}
\expandafter\def\csname simnum@e3_sparse_lasso_c1_100_single2_upper_tail_miss\endcsname{0.0500}
\expandafter\def\csname simnum@e3_sparse_lasso_c1_100_single2_average_length\endcsname{69.49}
\expandafter\def\csname simnum@e3_sparse_lasso_c1_100_single2_median_length\endcsname{67.49}
\expandafter\def\csname simnum@e3_sparse_lasso_c1_100_single2_length_mcse\endcsname{0.3021}
\expandafter\def\csname simnum@e3_sparse_lasso_c1_100_single2_failure_rate\endcsname{0.000}
\expandafter\def\csname simnum@e3_sparse_lasso_c1_100_single2_coverage_given_valid\endcsname{0.947}
\expandafter\def\csname simnum@e3_sparse_lasso_c1_1000_conventional_coverage\endcsname{0.853}
\expandafter\def\csname simnum@e3_sparse_lasso_c1_1000_conventional_coverage_mcse\endcsname{0.008}
\expandafter\def\csname simnum@e3_sparse_lasso_c1_1000_conventional_lower_tail_miss\endcsname{0.0795}
\expandafter\def\csname simnum@e3_sparse_lasso_c1_1000_conventional_upper_tail_miss\endcsname{0.0680}
\expandafter\def\csname simnum@e3_sparse_lasso_c1_1000_conventional_average_length\endcsname{0.008705}
\expandafter\def\csname simnum@e3_sparse_lasso_c1_1000_conventional_median_length\endcsname{0.008691}
\expandafter\def\csname simnum@e3_sparse_lasso_c1_1000_conventional_length_mcse\endcsname{\ensuremath{9.241\times10^{-6}}}
\expandafter\def\csname simnum@e3_sparse_lasso_c1_1000_conventional_failure_rate\endcsname{0.000}
\expandafter\def\csname simnum@e3_sparse_lasso_c1_1000_conventional_coverage_given_valid\endcsname{0.853}
\expandafter\def\csname simnum@e3_sparse_lasso_c1_1000_oracle_path_coverage\endcsname{0.952}
\expandafter\def\csname simnum@e3_sparse_lasso_c1_1000_oracle_path_coverage_mcse\endcsname{0.005}
\expandafter\def\csname simnum@e3_sparse_lasso_c1_1000_oracle_path_lower_tail_miss\endcsname{0.0225}
\expandafter\def\csname simnum@e3_sparse_lasso_c1_1000_oracle_path_upper_tail_miss\endcsname{0.0255}
\expandafter\def\csname simnum@e3_sparse_lasso_c1_1000_oracle_path_average_length\endcsname{0.01147}
\expandafter\def\csname simnum@e3_sparse_lasso_c1_1000_oracle_path_median_length\endcsname{0.01147}
\expandafter\def\csname simnum@e3_sparse_lasso_c1_1000_oracle_path_length_mcse\endcsname{\ensuremath{5.119\times10^{-20}}}
\expandafter\def\csname simnum@e3_sparse_lasso_c1_1000_oracle_path_failure_rate\endcsname{0.000}
\expandafter\def\csname simnum@e3_sparse_lasso_c1_1000_oracle_path_coverage_given_valid\endcsname{0.952}
\expandafter\def\csname simnum@e3_sparse_lasso_c1_1000_feasible_path_coverage\endcsname{0.950}
\expandafter\def\csname simnum@e3_sparse_lasso_c1_1000_feasible_path_coverage_mcse\endcsname{0.005}
\expandafter\def\csname simnum@e3_sparse_lasso_c1_1000_feasible_path_lower_tail_miss\endcsname{0.0225}
\expandafter\def\csname simnum@e3_sparse_lasso_c1_1000_feasible_path_upper_tail_miss\endcsname{0.0280}
\expandafter\def\csname simnum@e3_sparse_lasso_c1_1000_feasible_path_average_length\endcsname{0.01157}
\expandafter\def\csname simnum@e3_sparse_lasso_c1_1000_feasible_path_median_length\endcsname{0.01155}
\expandafter\def\csname simnum@e3_sparse_lasso_c1_1000_feasible_path_length_mcse\endcsname{\ensuremath{9.418\times10^{-6}}}
\expandafter\def\csname simnum@e3_sparse_lasso_c1_1000_feasible_path_failure_rate\endcsname{0.000}
\expandafter\def\csname simnum@e3_sparse_lasso_c1_1000_feasible_path_coverage_given_valid\endcsname{0.950}
\expandafter\def\csname simnum@e3_sparse_lasso_c1_1000_pathvar_gaussian_coverage\endcsname{0.953}
\expandafter\def\csname simnum@e3_sparse_lasso_c1_1000_pathvar_gaussian_coverage_mcse\endcsname{0.005}
\expandafter\def\csname simnum@e3_sparse_lasso_c1_1000_pathvar_gaussian_lower_tail_miss\endcsname{0.0255}
\expandafter\def\csname simnum@e3_sparse_lasso_c1_1000_pathvar_gaussian_upper_tail_miss\endcsname{0.0220}
\expandafter\def\csname simnum@e3_sparse_lasso_c1_1000_pathvar_gaussian_average_length\endcsname{0.01163}
\expandafter\def\csname simnum@e3_sparse_lasso_c1_1000_pathvar_gaussian_median_length\endcsname{0.01162}
\expandafter\def\csname simnum@e3_sparse_lasso_c1_1000_pathvar_gaussian_length_mcse\endcsname{\ensuremath{9.225\times10^{-6}}}
\expandafter\def\csname simnum@e3_sparse_lasso_c1_1000_pathvar_gaussian_failure_rate\endcsname{0.000}
\expandafter\def\csname simnum@e3_sparse_lasso_c1_1000_pathvar_gaussian_coverage_given_valid\endcsname{0.953}
\expandafter\def\csname simnum@e3_sparse_lasso_c1_1000_wf_pathshape_coverage\endcsname{0.850}
\expandafter\def\csname simnum@e3_sparse_lasso_c1_1000_wf_pathshape_coverage_mcse\endcsname{0.008}
\expandafter\def\csname simnum@e3_sparse_lasso_c1_1000_wf_pathshape_lower_tail_miss\endcsname{0.0765}
\expandafter\def\csname simnum@e3_sparse_lasso_c1_1000_wf_pathshape_upper_tail_miss\endcsname{0.0740}
\expandafter\def\csname simnum@e3_sparse_lasso_c1_1000_wf_pathshape_average_length\endcsname{0.008659}
\expandafter\def\csname simnum@e3_sparse_lasso_c1_1000_wf_pathshape_median_length\endcsname{0.008651}
\expandafter\def\csname simnum@e3_sparse_lasso_c1_1000_wf_pathshape_length_mcse\endcsname{\ensuremath{9.355\times10^{-6}}}
\expandafter\def\csname simnum@e3_sparse_lasso_c1_1000_wf_pathshape_failure_rate\endcsname{0.000}
\expandafter\def\csname simnum@e3_sparse_lasso_c1_1000_wf_pathshape_coverage_given_valid\endcsname{0.850}
\expandafter\def\csname simnum@e3_sparse_lasso_c1_1000_oracle_gaussian_coverage\endcsname{0.952}
\expandafter\def\csname simnum@e3_sparse_lasso_c1_1000_oracle_gaussian_coverage_mcse\endcsname{0.005}
\expandafter\def\csname simnum@e3_sparse_lasso_c1_1000_oracle_gaussian_lower_tail_miss\endcsname{0.0275}
\expandafter\def\csname simnum@e3_sparse_lasso_c1_1000_oracle_gaussian_upper_tail_miss\endcsname{0.0210}
\expandafter\def\csname simnum@e3_sparse_lasso_c1_1000_oracle_gaussian_average_length\endcsname{0.01151}
\expandafter\def\csname simnum@e3_sparse_lasso_c1_1000_oracle_gaussian_median_length\endcsname{0.01151}
\expandafter\def\csname simnum@e3_sparse_lasso_c1_1000_oracle_gaussian_length_mcse\endcsname{\ensuremath{2.031\times10^{-20}}}
\expandafter\def\csname simnum@e3_sparse_lasso_c1_1000_oracle_gaussian_failure_rate\endcsname{0.000}
\expandafter\def\csname simnum@e3_sparse_lasso_c1_1000_oracle_gaussian_coverage_given_valid\endcsname{0.952}
\expandafter\def\csname simnum@e3_sparse_lasso_c1_1000_bonferroni_coverage\endcsname{1.000}
\expandafter\def\csname simnum@e3_sparse_lasso_c1_1000_bonferroni_coverage_mcse\endcsname{0.000}
\expandafter\def\csname simnum@e3_sparse_lasso_c1_1000_bonferroni_lower_tail_miss\endcsname{0.0000}
\expandafter\def\csname simnum@e3_sparse_lasso_c1_1000_bonferroni_upper_tail_miss\endcsname{0.0000}
\expandafter\def\csname simnum@e3_sparse_lasso_c1_1000_bonferroni_average_length\endcsname{40.46}
\expandafter\def\csname simnum@e3_sparse_lasso_c1_1000_bonferroni_median_length\endcsname{40.37}
\expandafter\def\csname simnum@e3_sparse_lasso_c1_1000_bonferroni_length_mcse\endcsname{0.05404}
\expandafter\def\csname simnum@e3_sparse_lasso_c1_1000_bonferroni_failure_rate\endcsname{0.000}
\expandafter\def\csname simnum@e3_sparse_lasso_c1_1000_bonferroni_coverage_given_valid\endcsname{1.000}
\expandafter\def\csname simnum@e3_sparse_lasso_c1_1000_single1_coverage\endcsname{0.972}
\expandafter\def\csname simnum@e3_sparse_lasso_c1_1000_single1_coverage_mcse\endcsname{0.004}
\expandafter\def\csname simnum@e3_sparse_lasso_c1_1000_single1_lower_tail_miss\endcsname{0.0085}
\expandafter\def\csname simnum@e3_sparse_lasso_c1_1000_single1_upper_tail_miss\endcsname{0.0195}
\expandafter\def\csname simnum@e3_sparse_lasso_c1_1000_single1_average_length\endcsname{20.23}
\expandafter\def\csname simnum@e3_sparse_lasso_c1_1000_single1_median_length\endcsname{20.18}
\expandafter\def\csname simnum@e3_sparse_lasso_c1_1000_single1_length_mcse\endcsname{0.02702}
\expandafter\def\csname simnum@e3_sparse_lasso_c1_1000_single1_failure_rate\endcsname{0.000}
\expandafter\def\csname simnum@e3_sparse_lasso_c1_1000_single1_coverage_given_valid\endcsname{0.972}
\expandafter\def\csname simnum@e3_sparse_lasso_c1_1000_single2_coverage\endcsname{0.972}
\expandafter\def\csname simnum@e3_sparse_lasso_c1_1000_single2_coverage_mcse\endcsname{0.004}
\expandafter\def\csname simnum@e3_sparse_lasso_c1_1000_single2_lower_tail_miss\endcsname{0.0085}
\expandafter\def\csname simnum@e3_sparse_lasso_c1_1000_single2_upper_tail_miss\endcsname{0.0195}
\expandafter\def\csname simnum@e3_sparse_lasso_c1_1000_single2_average_length\endcsname{20.23}
\expandafter\def\csname simnum@e3_sparse_lasso_c1_1000_single2_median_length\endcsname{20.18}
\expandafter\def\csname simnum@e3_sparse_lasso_c1_1000_single2_length_mcse\endcsname{0.02702}
\expandafter\def\csname simnum@e3_sparse_lasso_c1_1000_single2_failure_rate\endcsname{0.000}
\expandafter\def\csname simnum@e3_sparse_lasso_c1_1000_single2_coverage_given_valid\endcsname{0.972}
\expandafter\def\csname simnum@e3_sparse_lasso_c1_10000_conventional_coverage\endcsname{0.846}
\expandafter\def\csname simnum@e3_sparse_lasso_c1_10000_conventional_coverage_mcse\endcsname{0.008}
\expandafter\def\csname simnum@e3_sparse_lasso_c1_10000_conventional_lower_tail_miss\endcsname{0.0815}
\expandafter\def\csname simnum@e3_sparse_lasso_c1_10000_conventional_upper_tail_miss\endcsname{0.0730}
\expandafter\def\csname simnum@e3_sparse_lasso_c1_10000_conventional_average_length\endcsname{0.0002694}
\expandafter\def\csname simnum@e3_sparse_lasso_c1_10000_conventional_median_length\endcsname{0.0002696}
\expandafter\def\csname simnum@e3_sparse_lasso_c1_10000_conventional_length_mcse\endcsname{\ensuremath{1.251\times10^{-7}}}
\expandafter\def\csname simnum@e3_sparse_lasso_c1_10000_conventional_failure_rate\endcsname{0.000}
\expandafter\def\csname simnum@e3_sparse_lasso_c1_10000_conventional_coverage_given_valid\endcsname{0.846}
\expandafter\def\csname simnum@e3_sparse_lasso_c1_10000_oracle_path_coverage\endcsname{0.949}
\expandafter\def\csname simnum@e3_sparse_lasso_c1_10000_oracle_path_coverage_mcse\endcsname{0.005}
\expandafter\def\csname simnum@e3_sparse_lasso_c1_10000_oracle_path_lower_tail_miss\endcsname{0.0295}
\expandafter\def\csname simnum@e3_sparse_lasso_c1_10000_oracle_path_upper_tail_miss\endcsname{0.0220}
\expandafter\def\csname simnum@e3_sparse_lasso_c1_10000_oracle_path_average_length\endcsname{0.0003626}
\expandafter\def\csname simnum@e3_sparse_lasso_c1_10000_oracle_path_median_length\endcsname{0.0003626}
\expandafter\def\csname simnum@e3_sparse_lasso_c1_10000_oracle_path_length_mcse\endcsname{\ensuremath{1.075\times10^{-21}}}
\expandafter\def\csname simnum@e3_sparse_lasso_c1_10000_oracle_path_failure_rate\endcsname{0.000}
\expandafter\def\csname simnum@e3_sparse_lasso_c1_10000_oracle_path_coverage_given_valid\endcsname{0.949}
\expandafter\def\csname simnum@e3_sparse_lasso_c1_10000_feasible_path_coverage\endcsname{0.947}
\expandafter\def\csname simnum@e3_sparse_lasso_c1_10000_feasible_path_coverage_mcse\endcsname{0.005}
\expandafter\def\csname simnum@e3_sparse_lasso_c1_10000_feasible_path_lower_tail_miss\endcsname{0.0295}
\expandafter\def\csname simnum@e3_sparse_lasso_c1_10000_feasible_path_upper_tail_miss\endcsname{0.0235}
\expandafter\def\csname simnum@e3_sparse_lasso_c1_10000_feasible_path_average_length\endcsname{0.0003621}
\expandafter\def\csname simnum@e3_sparse_lasso_c1_10000_feasible_path_median_length\endcsname{0.0003622}
\expandafter\def\csname simnum@e3_sparse_lasso_c1_10000_feasible_path_length_mcse\endcsname{\ensuremath{1.334\times10^{-7}}}
\expandafter\def\csname simnum@e3_sparse_lasso_c1_10000_feasible_path_failure_rate\endcsname{0.000}
\expandafter\def\csname simnum@e3_sparse_lasso_c1_10000_feasible_path_coverage_given_valid\endcsname{0.947}
\expandafter\def\csname simnum@e3_sparse_lasso_c1_10000_pathvar_gaussian_coverage\endcsname{0.950}
\expandafter\def\csname simnum@e3_sparse_lasso_c1_10000_pathvar_gaussian_coverage_mcse\endcsname{0.005}
\expandafter\def\csname simnum@e3_sparse_lasso_c1_10000_pathvar_gaussian_lower_tail_miss\endcsname{0.0305}
\expandafter\def\csname simnum@e3_sparse_lasso_c1_10000_pathvar_gaussian_upper_tail_miss\endcsname{0.0200}
\expandafter\def\csname simnum@e3_sparse_lasso_c1_10000_pathvar_gaussian_average_length\endcsname{0.0003641}
\expandafter\def\csname simnum@e3_sparse_lasso_c1_10000_pathvar_gaussian_median_length\endcsname{0.0003643}
\expandafter\def\csname simnum@e3_sparse_lasso_c1_10000_pathvar_gaussian_length_mcse\endcsname{\ensuremath{1.134\times10^{-7}}}
\expandafter\def\csname simnum@e3_sparse_lasso_c1_10000_pathvar_gaussian_failure_rate\endcsname{0.000}
\expandafter\def\csname simnum@e3_sparse_lasso_c1_10000_pathvar_gaussian_coverage_given_valid\endcsname{0.950}
\expandafter\def\csname simnum@e3_sparse_lasso_c1_10000_wf_pathshape_coverage\endcsname{0.845}
\expandafter\def\csname simnum@e3_sparse_lasso_c1_10000_wf_pathshape_coverage_mcse\endcsname{0.008}
\expandafter\def\csname simnum@e3_sparse_lasso_c1_10000_wf_pathshape_lower_tail_miss\endcsname{0.0745}
\expandafter\def\csname simnum@e3_sparse_lasso_c1_10000_wf_pathshape_upper_tail_miss\endcsname{0.0810}
\expandafter\def\csname simnum@e3_sparse_lasso_c1_10000_wf_pathshape_average_length\endcsname{0.0002679}
\expandafter\def\csname simnum@e3_sparse_lasso_c1_10000_wf_pathshape_median_length\endcsname{0.0002681}
\expandafter\def\csname simnum@e3_sparse_lasso_c1_10000_wf_pathshape_length_mcse\endcsname{\ensuremath{1.368\times10^{-7}}}
\expandafter\def\csname simnum@e3_sparse_lasso_c1_10000_wf_pathshape_failure_rate\endcsname{0.000}
\expandafter\def\csname simnum@e3_sparse_lasso_c1_10000_wf_pathshape_coverage_given_valid\endcsname{0.845}
\expandafter\def\csname simnum@e3_sparse_lasso_c1_10000_oracle_gaussian_coverage\endcsname{0.949}
\expandafter\def\csname simnum@e3_sparse_lasso_c1_10000_oracle_gaussian_coverage_mcse\endcsname{0.005}
\expandafter\def\csname simnum@e3_sparse_lasso_c1_10000_oracle_gaussian_lower_tail_miss\endcsname{0.0315}
\expandafter\def\csname simnum@e3_sparse_lasso_c1_10000_oracle_gaussian_upper_tail_miss\endcsname{0.0195}
\expandafter\def\csname simnum@e3_sparse_lasso_c1_10000_oracle_gaussian_average_length\endcsname{0.0003641}
\expandafter\def\csname simnum@e3_sparse_lasso_c1_10000_oracle_gaussian_median_length\endcsname{0.0003641}
\expandafter\def\csname simnum@e3_sparse_lasso_c1_10000_oracle_gaussian_length_mcse\endcsname{\ensuremath{2.425\times10^{-21}}}
\expandafter\def\csname simnum@e3_sparse_lasso_c1_10000_oracle_gaussian_failure_rate\endcsname{0.000}
\expandafter\def\csname simnum@e3_sparse_lasso_c1_10000_oracle_gaussian_coverage_given_valid\endcsname{0.949}
\expandafter\def\csname simnum@e3_sparse_lasso_c1_10000_bonferroni_coverage\endcsname{1.000}
\expandafter\def\csname simnum@e3_sparse_lasso_c1_10000_bonferroni_coverage_mcse\endcsname{0.000}
\expandafter\def\csname simnum@e3_sparse_lasso_c1_10000_bonferroni_lower_tail_miss\endcsname{0.0000}
\expandafter\def\csname simnum@e3_sparse_lasso_c1_10000_bonferroni_upper_tail_miss\endcsname{0.0000}
\expandafter\def\csname simnum@e3_sparse_lasso_c1_10000_bonferroni_average_length\endcsname{12.69}
\expandafter\def\csname simnum@e3_sparse_lasso_c1_10000_bonferroni_median_length\endcsname{12.68}
\expandafter\def\csname simnum@e3_sparse_lasso_c1_10000_bonferroni_length_mcse\endcsname{0.005458}
\expandafter\def\csname simnum@e3_sparse_lasso_c1_10000_bonferroni_failure_rate\endcsname{0.000}
\expandafter\def\csname simnum@e3_sparse_lasso_c1_10000_bonferroni_coverage_given_valid\endcsname{1.000}
\expandafter\def\csname simnum@e3_sparse_lasso_c1_10000_single1_coverage\endcsname{0.979}
\expandafter\def\csname simnum@e3_sparse_lasso_c1_10000_single1_coverage_mcse\endcsname{0.003}
\expandafter\def\csname simnum@e3_sparse_lasso_c1_10000_single1_lower_tail_miss\endcsname{0.0075}
\expandafter\def\csname simnum@e3_sparse_lasso_c1_10000_single1_upper_tail_miss\endcsname{0.0135}
\expandafter\def\csname simnum@e3_sparse_lasso_c1_10000_single1_average_length\endcsname{6.345}
\expandafter\def\csname simnum@e3_sparse_lasso_c1_10000_single1_median_length\endcsname{6.342}
\expandafter\def\csname simnum@e3_sparse_lasso_c1_10000_single1_length_mcse\endcsname{0.002729}
\expandafter\def\csname simnum@e3_sparse_lasso_c1_10000_single1_failure_rate\endcsname{0.000}
\expandafter\def\csname simnum@e3_sparse_lasso_c1_10000_single1_coverage_given_valid\endcsname{0.979}
\expandafter\def\csname simnum@e3_sparse_lasso_c1_10000_single2_coverage\endcsname{0.979}
\expandafter\def\csname simnum@e3_sparse_lasso_c1_10000_single2_coverage_mcse\endcsname{0.003}
\expandafter\def\csname simnum@e3_sparse_lasso_c1_10000_single2_lower_tail_miss\endcsname{0.0075}
\expandafter\def\csname simnum@e3_sparse_lasso_c1_10000_single2_upper_tail_miss\endcsname{0.0135}
\expandafter\def\csname simnum@e3_sparse_lasso_c1_10000_single2_average_length\endcsname{6.345}
\expandafter\def\csname simnum@e3_sparse_lasso_c1_10000_single2_median_length\endcsname{6.342}
\expandafter\def\csname simnum@e3_sparse_lasso_c1_10000_single2_length_mcse\endcsname{0.002729}
\expandafter\def\csname simnum@e3_sparse_lasso_c1_10000_single2_failure_rate\endcsname{0.000}
\expandafter\def\csname simnum@e3_sparse_lasso_c1_10000_single2_coverage_given_valid\endcsname{0.979}
\expandafter\def\csname simnum@e3_sparse_lasso_c1_100000_conventional_coverage\endcsname{0.852}
\expandafter\def\csname simnum@e3_sparse_lasso_c1_100000_conventional_coverage_mcse\endcsname{0.009}
\expandafter\def\csname simnum@e3_sparse_lasso_c1_100000_conventional_lower_tail_miss\endcsname{0.0767}
\expandafter\def\csname simnum@e3_sparse_lasso_c1_100000_conventional_upper_tail_miss\endcsname{0.0713}
\expandafter\def\csname simnum@e3_sparse_lasso_c1_100000_conventional_average_length\endcsname{\ensuremath{8.505\times10^{-6}}}
\expandafter\def\csname simnum@e3_sparse_lasso_c1_100000_conventional_median_length\endcsname{\ensuremath{8.519\times10^{-6}}}
\expandafter\def\csname simnum@e3_sparse_lasso_c1_100000_conventional_length_mcse\endcsname{\ensuremath{3.475\times10^{-9}}}
\expandafter\def\csname simnum@e3_sparse_lasso_c1_100000_conventional_failure_rate\endcsname{0.000}
\expandafter\def\csname simnum@e3_sparse_lasso_c1_100000_conventional_coverage_given_valid\endcsname{0.852}
\expandafter\def\csname simnum@e3_sparse_lasso_c1_100000_oracle_path_coverage\endcsname{0.952}
\expandafter\def\csname simnum@e3_sparse_lasso_c1_100000_oracle_path_coverage_mcse\endcsname{0.006}
\expandafter\def\csname simnum@e3_sparse_lasso_c1_100000_oracle_path_lower_tail_miss\endcsname{0.0227}
\expandafter\def\csname simnum@e3_sparse_lasso_c1_100000_oracle_path_upper_tail_miss\endcsname{0.0253}
\expandafter\def\csname simnum@e3_sparse_lasso_c1_100000_oracle_path_average_length\endcsname{\ensuremath{1.147\times10^{-5}}}
\expandafter\def\csname simnum@e3_sparse_lasso_c1_100000_oracle_path_median_length\endcsname{\ensuremath{1.147\times10^{-5}}}
\expandafter\def\csname simnum@e3_sparse_lasso_c1_100000_oracle_path_length_mcse\endcsname{\ensuremath{8.751\times10^{-23}}}
\expandafter\def\csname simnum@e3_sparse_lasso_c1_100000_oracle_path_failure_rate\endcsname{0.000}
\expandafter\def\csname simnum@e3_sparse_lasso_c1_100000_oracle_path_coverage_given_valid\endcsname{0.952}
\expandafter\def\csname simnum@e3_sparse_lasso_c1_100000_feasible_path_coverage\endcsname{0.953}
\expandafter\def\csname simnum@e3_sparse_lasso_c1_100000_feasible_path_coverage_mcse\endcsname{0.005}
\expandafter\def\csname simnum@e3_sparse_lasso_c1_100000_feasible_path_lower_tail_miss\endcsname{0.0227}
\expandafter\def\csname simnum@e3_sparse_lasso_c1_100000_feasible_path_upper_tail_miss\endcsname{0.0240}
\expandafter\def\csname simnum@e3_sparse_lasso_c1_100000_feasible_path_average_length\endcsname{\ensuremath{1.145\times10^{-5}}}
\expandafter\def\csname simnum@e3_sparse_lasso_c1_100000_feasible_path_median_length\endcsname{\ensuremath{1.145\times10^{-5}}}
\expandafter\def\csname simnum@e3_sparse_lasso_c1_100000_feasible_path_length_mcse\endcsname{\ensuremath{4.007\times10^{-9}}}
\expandafter\def\csname simnum@e3_sparse_lasso_c1_100000_feasible_path_failure_rate\endcsname{0.000}
\expandafter\def\csname simnum@e3_sparse_lasso_c1_100000_feasible_path_coverage_given_valid\endcsname{0.953}
\expandafter\def\csname simnum@e3_sparse_lasso_c1_100000_pathvar_gaussian_coverage\endcsname{0.952}
\expandafter\def\csname simnum@e3_sparse_lasso_c1_100000_pathvar_gaussian_coverage_mcse\endcsname{0.006}
\expandafter\def\csname simnum@e3_sparse_lasso_c1_100000_pathvar_gaussian_lower_tail_miss\endcsname{0.0267}
\expandafter\def\csname simnum@e3_sparse_lasso_c1_100000_pathvar_gaussian_upper_tail_miss\endcsname{0.0213}
\expandafter\def\csname simnum@e3_sparse_lasso_c1_100000_pathvar_gaussian_average_length\endcsname{\ensuremath{1.151\times10^{-5}}}
\expandafter\def\csname simnum@e3_sparse_lasso_c1_100000_pathvar_gaussian_median_length\endcsname{\ensuremath{1.151\times10^{-5}}}
\expandafter\def\csname simnum@e3_sparse_lasso_c1_100000_pathvar_gaussian_length_mcse\endcsname{\ensuremath{3.128\times10^{-9}}}
\expandafter\def\csname simnum@e3_sparse_lasso_c1_100000_pathvar_gaussian_failure_rate\endcsname{0.000}
\expandafter\def\csname simnum@e3_sparse_lasso_c1_100000_pathvar_gaussian_coverage_given_valid\endcsname{0.952}
\expandafter\def\csname simnum@e3_sparse_lasso_c1_100000_wf_pathshape_coverage\endcsname{0.845}
\expandafter\def\csname simnum@e3_sparse_lasso_c1_100000_wf_pathshape_coverage_mcse\endcsname{0.009}
\expandafter\def\csname simnum@e3_sparse_lasso_c1_100000_wf_pathshape_lower_tail_miss\endcsname{0.0720}
\expandafter\def\csname simnum@e3_sparse_lasso_c1_100000_wf_pathshape_upper_tail_miss\endcsname{0.0827}
\expandafter\def\csname simnum@e3_sparse_lasso_c1_100000_wf_pathshape_average_length\endcsname{\ensuremath{8.46\times10^{-6}}}
\expandafter\def\csname simnum@e3_sparse_lasso_c1_100000_wf_pathshape_median_length\endcsname{\ensuremath{8.472\times10^{-6}}}
\expandafter\def\csname simnum@e3_sparse_lasso_c1_100000_wf_pathshape_length_mcse\endcsname{\ensuremath{3.939\times10^{-9}}}
\expandafter\def\csname simnum@e3_sparse_lasso_c1_100000_wf_pathshape_failure_rate\endcsname{0.000}
\expandafter\def\csname simnum@e3_sparse_lasso_c1_100000_wf_pathshape_coverage_given_valid\endcsname{0.845}
\expandafter\def\csname simnum@e3_sparse_lasso_c1_100000_oracle_gaussian_coverage\endcsname{0.952}
\expandafter\def\csname simnum@e3_sparse_lasso_c1_100000_oracle_gaussian_coverage_mcse\endcsname{0.006}
\expandafter\def\csname simnum@e3_sparse_lasso_c1_100000_oracle_gaussian_lower_tail_miss\endcsname{0.0267}
\expandafter\def\csname simnum@e3_sparse_lasso_c1_100000_oracle_gaussian_upper_tail_miss\endcsname{0.0213}
\expandafter\def\csname simnum@e3_sparse_lasso_c1_100000_oracle_gaussian_average_length\endcsname{\ensuremath{1.151\times10^{-5}}}
\expandafter\def\csname simnum@e3_sparse_lasso_c1_100000_oracle_gaussian_median_length\endcsname{\ensuremath{1.151\times10^{-5}}}
\expandafter\def\csname simnum@e3_sparse_lasso_c1_100000_oracle_gaussian_length_mcse\endcsname{0}
\expandafter\def\csname simnum@e3_sparse_lasso_c1_100000_oracle_gaussian_failure_rate\endcsname{0.000}
\expandafter\def\csname simnum@e3_sparse_lasso_c1_100000_oracle_gaussian_coverage_given_valid\endcsname{0.952}
\expandafter\def\csname simnum@e3_sparse_lasso_c1_100000_bonferroni_coverage\endcsname{1.000}
\expandafter\def\csname simnum@e3_sparse_lasso_c1_100000_bonferroni_coverage_mcse\endcsname{0.000}
\expandafter\def\csname simnum@e3_sparse_lasso_c1_100000_bonferroni_lower_tail_miss\endcsname{0.0000}
\expandafter\def\csname simnum@e3_sparse_lasso_c1_100000_bonferroni_upper_tail_miss\endcsname{0.0000}
\expandafter\def\csname simnum@e3_sparse_lasso_c1_100000_bonferroni_average_length\endcsname{4.01}
\expandafter\def\csname simnum@e3_sparse_lasso_c1_100000_bonferroni_median_length\endcsname{4.01}
\expandafter\def\csname simnum@e3_sparse_lasso_c1_100000_bonferroni_length_mcse\endcsname{0.0006013}
\expandafter\def\csname simnum@e3_sparse_lasso_c1_100000_bonferroni_failure_rate\endcsname{0.000}
\expandafter\def\csname simnum@e3_sparse_lasso_c1_100000_bonferroni_coverage_given_valid\endcsname{1.000}
\expandafter\def\csname simnum@e3_sparse_lasso_c1_100000_single1_coverage\endcsname{0.977}
\expandafter\def\csname simnum@e3_sparse_lasso_c1_100000_single1_coverage_mcse\endcsname{0.004}
\expandafter\def\csname simnum@e3_sparse_lasso_c1_100000_single1_lower_tail_miss\endcsname{0.0133}
\expandafter\def\csname simnum@e3_sparse_lasso_c1_100000_single1_upper_tail_miss\endcsname{0.0093}
\expandafter\def\csname simnum@e3_sparse_lasso_c1_100000_single1_average_length\endcsname{2.005}
\expandafter\def\csname simnum@e3_sparse_lasso_c1_100000_single1_median_length\endcsname{2.005}
\expandafter\def\csname simnum@e3_sparse_lasso_c1_100000_single1_length_mcse\endcsname{0.0003006}
\expandafter\def\csname simnum@e3_sparse_lasso_c1_100000_single1_failure_rate\endcsname{0.000}
\expandafter\def\csname simnum@e3_sparse_lasso_c1_100000_single1_coverage_given_valid\endcsname{0.977}
\expandafter\def\csname simnum@e3_sparse_lasso_c1_100000_single2_coverage\endcsname{0.977}
\expandafter\def\csname simnum@e3_sparse_lasso_c1_100000_single2_coverage_mcse\endcsname{0.004}
\expandafter\def\csname simnum@e3_sparse_lasso_c1_100000_single2_lower_tail_miss\endcsname{0.0133}
\expandafter\def\csname simnum@e3_sparse_lasso_c1_100000_single2_upper_tail_miss\endcsname{0.0093}
\expandafter\def\csname simnum@e3_sparse_lasso_c1_100000_single2_average_length\endcsname{2.005}
\expandafter\def\csname simnum@e3_sparse_lasso_c1_100000_single2_median_length\endcsname{2.005}
\expandafter\def\csname simnum@e3_sparse_lasso_c1_100000_single2_length_mcse\endcsname{0.0003006}
\expandafter\def\csname simnum@e3_sparse_lasso_c1_100000_single2_failure_rate\endcsname{0.000}
\expandafter\def\csname simnum@e3_sparse_lasso_c1_100000_single2_coverage_given_valid\endcsname{0.977}
\expandafter\def\csname simnum@e3_sparse_lasso_toeplitz_rho050_c1_100_conventional_coverage\endcsname{0.841}
\expandafter\def\csname simnum@e3_sparse_lasso_toeplitz_rho050_c1_100_conventional_coverage_mcse\endcsname{0.008}
\expandafter\def\csname simnum@e3_sparse_lasso_toeplitz_rho050_c1_100_conventional_lower_tail_miss\endcsname{0.0715}
\expandafter\def\csname simnum@e3_sparse_lasso_toeplitz_rho050_c1_100_conventional_upper_tail_miss\endcsname{0.0880}
\expandafter\def\csname simnum@e3_sparse_lasso_toeplitz_rho050_c1_100_conventional_average_length\endcsname{0.4608}
\expandafter\def\csname simnum@e3_sparse_lasso_toeplitz_rho050_c1_100_conventional_median_length\endcsname{0.4528}
\expandafter\def\csname simnum@e3_sparse_lasso_toeplitz_rho050_c1_100_conventional_length_mcse\endcsname{0.001874}
\expandafter\def\csname simnum@e3_sparse_lasso_toeplitz_rho050_c1_100_conventional_failure_rate\endcsname{0.000}
\expandafter\def\csname simnum@e3_sparse_lasso_toeplitz_rho050_c1_100_conventional_coverage_given_valid\endcsname{0.841}
\expandafter\def\csname simnum@e3_sparse_lasso_toeplitz_rho050_c1_100_oracle_path_coverage\endcsname{0.862}
\expandafter\def\csname simnum@e3_sparse_lasso_toeplitz_rho050_c1_100_oracle_path_coverage_mcse\endcsname{0.008}
\expandafter\def\csname simnum@e3_sparse_lasso_toeplitz_rho050_c1_100_oracle_path_lower_tail_miss\endcsname{0.0550}
\expandafter\def\csname simnum@e3_sparse_lasso_toeplitz_rho050_c1_100_oracle_path_upper_tail_miss\endcsname{0.0830}
\expandafter\def\csname simnum@e3_sparse_lasso_toeplitz_rho050_c1_100_oracle_path_average_length\endcsname{0.4794}
\expandafter\def\csname simnum@e3_sparse_lasso_toeplitz_rho050_c1_100_oracle_path_median_length\endcsname{0.4794}
\expandafter\def\csname simnum@e3_sparse_lasso_toeplitz_rho050_c1_100_oracle_path_length_mcse\endcsname{\ensuremath{3.116\times10^{-19}}}
\expandafter\def\csname simnum@e3_sparse_lasso_toeplitz_rho050_c1_100_oracle_path_failure_rate\endcsname{0.000}
\expandafter\def\csname simnum@e3_sparse_lasso_toeplitz_rho050_c1_100_oracle_path_coverage_given_valid\endcsname{0.862}
\expandafter\def\csname simnum@e3_sparse_lasso_toeplitz_rho050_c1_100_feasible_path_coverage\endcsname{0.874}
\expandafter\def\csname simnum@e3_sparse_lasso_toeplitz_rho050_c1_100_feasible_path_coverage_mcse\endcsname{0.007}
\expandafter\def\csname simnum@e3_sparse_lasso_toeplitz_rho050_c1_100_feasible_path_lower_tail_miss\endcsname{0.0415}
\expandafter\def\csname simnum@e3_sparse_lasso_toeplitz_rho050_c1_100_feasible_path_upper_tail_miss\endcsname{0.0845}
\expandafter\def\csname simnum@e3_sparse_lasso_toeplitz_rho050_c1_100_feasible_path_average_length\endcsname{0.5076}
\expandafter\def\csname simnum@e3_sparse_lasso_toeplitz_rho050_c1_100_feasible_path_median_length\endcsname{0.5048}
\expandafter\def\csname simnum@e3_sparse_lasso_toeplitz_rho050_c1_100_feasible_path_length_mcse\endcsname{0.001305}
\expandafter\def\csname simnum@e3_sparse_lasso_toeplitz_rho050_c1_100_feasible_path_failure_rate\endcsname{0.000}
\expandafter\def\csname simnum@e3_sparse_lasso_toeplitz_rho050_c1_100_feasible_path_coverage_given_valid\endcsname{0.874}
\expandafter\def\csname simnum@e3_sparse_lasso_toeplitz_rho050_c1_100_pathvar_gaussian_coverage\endcsname{0.875}
\expandafter\def\csname simnum@e3_sparse_lasso_toeplitz_rho050_c1_100_pathvar_gaussian_coverage_mcse\endcsname{0.007}
\expandafter\def\csname simnum@e3_sparse_lasso_toeplitz_rho050_c1_100_pathvar_gaussian_lower_tail_miss\endcsname{0.0410}
\expandafter\def\csname simnum@e3_sparse_lasso_toeplitz_rho050_c1_100_pathvar_gaussian_upper_tail_miss\endcsname{0.0835}
\expandafter\def\csname simnum@e3_sparse_lasso_toeplitz_rho050_c1_100_pathvar_gaussian_average_length\endcsname{0.5091}
\expandafter\def\csname simnum@e3_sparse_lasso_toeplitz_rho050_c1_100_pathvar_gaussian_median_length\endcsname{0.5061}
\expandafter\def\csname simnum@e3_sparse_lasso_toeplitz_rho050_c1_100_pathvar_gaussian_length_mcse\endcsname{0.001302}
\expandafter\def\csname simnum@e3_sparse_lasso_toeplitz_rho050_c1_100_pathvar_gaussian_failure_rate\endcsname{0.000}
\expandafter\def\csname simnum@e3_sparse_lasso_toeplitz_rho050_c1_100_pathvar_gaussian_coverage_given_valid\endcsname{0.875}
\expandafter\def\csname simnum@e3_sparse_lasso_toeplitz_rho050_c1_100_wf_pathshape_coverage\endcsname{0.841}
\expandafter\def\csname simnum@e3_sparse_lasso_toeplitz_rho050_c1_100_wf_pathshape_coverage_mcse\endcsname{0.008}
\expandafter\def\csname simnum@e3_sparse_lasso_toeplitz_rho050_c1_100_wf_pathshape_lower_tail_miss\endcsname{0.0745}
\expandafter\def\csname simnum@e3_sparse_lasso_toeplitz_rho050_c1_100_wf_pathshape_upper_tail_miss\endcsname{0.0850}
\expandafter\def\csname simnum@e3_sparse_lasso_toeplitz_rho050_c1_100_wf_pathshape_average_length\endcsname{0.4595}
\expandafter\def\csname simnum@e3_sparse_lasso_toeplitz_rho050_c1_100_wf_pathshape_median_length\endcsname{0.4519}
\expandafter\def\csname simnum@e3_sparse_lasso_toeplitz_rho050_c1_100_wf_pathshape_length_mcse\endcsname{0.001874}
\expandafter\def\csname simnum@e3_sparse_lasso_toeplitz_rho050_c1_100_wf_pathshape_failure_rate\endcsname{0.000}
\expandafter\def\csname simnum@e3_sparse_lasso_toeplitz_rho050_c1_100_wf_pathshape_coverage_given_valid\endcsname{0.841}
\expandafter\def\csname simnum@e3_sparse_lasso_toeplitz_rho050_c1_100_oracle_gaussian_coverage\endcsname{0.864}
\expandafter\def\csname simnum@e3_sparse_lasso_toeplitz_rho050_c1_100_oracle_gaussian_coverage_mcse\endcsname{0.008}
\expandafter\def\csname simnum@e3_sparse_lasso_toeplitz_rho050_c1_100_oracle_gaussian_lower_tail_miss\endcsname{0.0550}
\expandafter\def\csname simnum@e3_sparse_lasso_toeplitz_rho050_c1_100_oracle_gaussian_upper_tail_miss\endcsname{0.0815}
\expandafter\def\csname simnum@e3_sparse_lasso_toeplitz_rho050_c1_100_oracle_gaussian_average_length\endcsname{0.4808}
\expandafter\def\csname simnum@e3_sparse_lasso_toeplitz_rho050_c1_100_oracle_gaussian_median_length\endcsname{0.4808}
\expandafter\def\csname simnum@e3_sparse_lasso_toeplitz_rho050_c1_100_oracle_gaussian_length_mcse\endcsname{\ensuremath{2.64\times10^{-18}}}
\expandafter\def\csname simnum@e3_sparse_lasso_toeplitz_rho050_c1_100_oracle_gaussian_failure_rate\endcsname{0.000}
\expandafter\def\csname simnum@e3_sparse_lasso_toeplitz_rho050_c1_100_oracle_gaussian_coverage_given_valid\endcsname{0.864}
\expandafter\def\csname simnum@e3_sparse_lasso_toeplitz_rho050_c1_100_bonferroni_coverage\endcsname{1.000}
\expandafter\def\csname simnum@e3_sparse_lasso_toeplitz_rho050_c1_100_bonferroni_coverage_mcse\endcsname{0.000}
\expandafter\def\csname simnum@e3_sparse_lasso_toeplitz_rho050_c1_100_bonferroni_lower_tail_miss\endcsname{0.0000}
\expandafter\def\csname simnum@e3_sparse_lasso_toeplitz_rho050_c1_100_bonferroni_upper_tail_miss\endcsname{0.0000}
\expandafter\def\csname simnum@e3_sparse_lasso_toeplitz_rho050_c1_100_bonferroni_average_length\endcsname{138.5}
\expandafter\def\csname simnum@e3_sparse_lasso_toeplitz_rho050_c1_100_bonferroni_median_length\endcsname{135.4}
\expandafter\def\csname simnum@e3_sparse_lasso_toeplitz_rho050_c1_100_bonferroni_length_mcse\endcsname{0.5924}
\expandafter\def\csname simnum@e3_sparse_lasso_toeplitz_rho050_c1_100_bonferroni_failure_rate\endcsname{0.000}
\expandafter\def\csname simnum@e3_sparse_lasso_toeplitz_rho050_c1_100_bonferroni_coverage_given_valid\endcsname{1.000}
\expandafter\def\csname simnum@e3_sparse_lasso_toeplitz_rho050_c1_100_single1_coverage\endcsname{0.947}
\expandafter\def\csname simnum@e3_sparse_lasso_toeplitz_rho050_c1_100_single1_coverage_mcse\endcsname{0.005}
\expandafter\def\csname simnum@e3_sparse_lasso_toeplitz_rho050_c1_100_single1_lower_tail_miss\endcsname{0.0055}
\expandafter\def\csname simnum@e3_sparse_lasso_toeplitz_rho050_c1_100_single1_upper_tail_miss\endcsname{0.0480}
\expandafter\def\csname simnum@e3_sparse_lasso_toeplitz_rho050_c1_100_single1_average_length\endcsname{69.29}
\expandafter\def\csname simnum@e3_sparse_lasso_toeplitz_rho050_c1_100_single1_median_length\endcsname{67.8}
\expandafter\def\csname simnum@e3_sparse_lasso_toeplitz_rho050_c1_100_single1_length_mcse\endcsname{0.2965}
\expandafter\def\csname simnum@e3_sparse_lasso_toeplitz_rho050_c1_100_single1_failure_rate\endcsname{0.000}
\expandafter\def\csname simnum@e3_sparse_lasso_toeplitz_rho050_c1_100_single1_coverage_given_valid\endcsname{0.947}
\expandafter\def\csname simnum@e3_sparse_lasso_toeplitz_rho050_c1_100_single2_coverage\endcsname{0.946}
\expandafter\def\csname simnum@e3_sparse_lasso_toeplitz_rho050_c1_100_single2_coverage_mcse\endcsname{0.005}
\expandafter\def\csname simnum@e3_sparse_lasso_toeplitz_rho050_c1_100_single2_lower_tail_miss\endcsname{0.0060}
\expandafter\def\csname simnum@e3_sparse_lasso_toeplitz_rho050_c1_100_single2_upper_tail_miss\endcsname{0.0485}
\expandafter\def\csname simnum@e3_sparse_lasso_toeplitz_rho050_c1_100_single2_average_length\endcsname{69.19}
\expandafter\def\csname simnum@e3_sparse_lasso_toeplitz_rho050_c1_100_single2_median_length\endcsname{67.63}
\expandafter\def\csname simnum@e3_sparse_lasso_toeplitz_rho050_c1_100_single2_length_mcse\endcsname{0.2959}
\expandafter\def\csname simnum@e3_sparse_lasso_toeplitz_rho050_c1_100_single2_failure_rate\endcsname{0.000}
\expandafter\def\csname simnum@e3_sparse_lasso_toeplitz_rho050_c1_100_single2_coverage_given_valid\endcsname{0.946}
\expandafter\def\csname simnum@e3_sparse_lasso_toeplitz_rho050_c1_1000_conventional_coverage\endcsname{0.860}
\expandafter\def\csname simnum@e3_sparse_lasso_toeplitz_rho050_c1_1000_conventional_coverage_mcse\endcsname{0.008}
\expandafter\def\csname simnum@e3_sparse_lasso_toeplitz_rho050_c1_1000_conventional_lower_tail_miss\endcsname{0.0710}
\expandafter\def\csname simnum@e3_sparse_lasso_toeplitz_rho050_c1_1000_conventional_upper_tail_miss\endcsname{0.0695}
\expandafter\def\csname simnum@e3_sparse_lasso_toeplitz_rho050_c1_1000_conventional_average_length\endcsname{0.01169}
\expandafter\def\csname simnum@e3_sparse_lasso_toeplitz_rho050_c1_1000_conventional_median_length\endcsname{0.01165}
\expandafter\def\csname simnum@e3_sparse_lasso_toeplitz_rho050_c1_1000_conventional_length_mcse\endcsname{\ensuremath{2.252\times10^{-5}}}
\expandafter\def\csname simnum@e3_sparse_lasso_toeplitz_rho050_c1_1000_conventional_failure_rate\endcsname{0.000}
\expandafter\def\csname simnum@e3_sparse_lasso_toeplitz_rho050_c1_1000_conventional_coverage_given_valid\endcsname{0.860}
\expandafter\def\csname simnum@e3_sparse_lasso_toeplitz_rho050_c1_1000_oracle_path_coverage\endcsname{0.933}
\expandafter\def\csname simnum@e3_sparse_lasso_toeplitz_rho050_c1_1000_oracle_path_coverage_mcse\endcsname{0.006}
\expandafter\def\csname simnum@e3_sparse_lasso_toeplitz_rho050_c1_1000_oracle_path_lower_tail_miss\endcsname{0.0315}
\expandafter\def\csname simnum@e3_sparse_lasso_toeplitz_rho050_c1_1000_oracle_path_upper_tail_miss\endcsname{0.0350}
\expandafter\def\csname simnum@e3_sparse_lasso_toeplitz_rho050_c1_1000_oracle_path_average_length\endcsname{0.01516}
\expandafter\def\csname simnum@e3_sparse_lasso_toeplitz_rho050_c1_1000_oracle_path_median_length\endcsname{0.01516}
\expandafter\def\csname simnum@e3_sparse_lasso_toeplitz_rho050_c1_1000_oracle_path_length_mcse\endcsname{\ensuremath{3.924\times10^{-20}}}
\expandafter\def\csname simnum@e3_sparse_lasso_toeplitz_rho050_c1_1000_oracle_path_failure_rate\endcsname{0.000}
\expandafter\def\csname simnum@e3_sparse_lasso_toeplitz_rho050_c1_1000_oracle_path_coverage_given_valid\endcsname{0.933}
\expandafter\def\csname simnum@e3_sparse_lasso_toeplitz_rho050_c1_1000_feasible_path_coverage\endcsname{0.936}
\expandafter\def\csname simnum@e3_sparse_lasso_toeplitz_rho050_c1_1000_feasible_path_coverage_mcse\endcsname{0.005}
\expandafter\def\csname simnum@e3_sparse_lasso_toeplitz_rho050_c1_1000_feasible_path_lower_tail_miss\endcsname{0.0295}
\expandafter\def\csname simnum@e3_sparse_lasso_toeplitz_rho050_c1_1000_feasible_path_upper_tail_miss\endcsname{0.0340}
\expandafter\def\csname simnum@e3_sparse_lasso_toeplitz_rho050_c1_1000_feasible_path_average_length\endcsname{0.01537}
\expandafter\def\csname simnum@e3_sparse_lasso_toeplitz_rho050_c1_1000_feasible_path_median_length\endcsname{0.01537}
\expandafter\def\csname simnum@e3_sparse_lasso_toeplitz_rho050_c1_1000_feasible_path_length_mcse\endcsname{\ensuremath{1.336\times10^{-5}}}
\expandafter\def\csname simnum@e3_sparse_lasso_toeplitz_rho050_c1_1000_feasible_path_failure_rate\endcsname{0.000}
\expandafter\def\csname simnum@e3_sparse_lasso_toeplitz_rho050_c1_1000_feasible_path_coverage_given_valid\endcsname{0.936}
\expandafter\def\csname simnum@e3_sparse_lasso_toeplitz_rho050_c1_1000_pathvar_gaussian_coverage\endcsname{0.940}
\expandafter\def\csname simnum@e3_sparse_lasso_toeplitz_rho050_c1_1000_pathvar_gaussian_coverage_mcse\endcsname{0.005}
\expandafter\def\csname simnum@e3_sparse_lasso_toeplitz_rho050_c1_1000_pathvar_gaussian_lower_tail_miss\endcsname{0.0290}
\expandafter\def\csname simnum@e3_sparse_lasso_toeplitz_rho050_c1_1000_pathvar_gaussian_upper_tail_miss\endcsname{0.0315}
\expandafter\def\csname simnum@e3_sparse_lasso_toeplitz_rho050_c1_1000_pathvar_gaussian_average_length\endcsname{0.01544}
\expandafter\def\csname simnum@e3_sparse_lasso_toeplitz_rho050_c1_1000_pathvar_gaussian_median_length\endcsname{0.01546}
\expandafter\def\csname simnum@e3_sparse_lasso_toeplitz_rho050_c1_1000_pathvar_gaussian_length_mcse\endcsname{\ensuremath{1.301\times10^{-5}}}
\expandafter\def\csname simnum@e3_sparse_lasso_toeplitz_rho050_c1_1000_pathvar_gaussian_failure_rate\endcsname{0.000}
\expandafter\def\csname simnum@e3_sparse_lasso_toeplitz_rho050_c1_1000_pathvar_gaussian_coverage_given_valid\endcsname{0.940}
\expandafter\def\csname simnum@e3_sparse_lasso_toeplitz_rho050_c1_1000_wf_pathshape_coverage\endcsname{0.861}
\expandafter\def\csname simnum@e3_sparse_lasso_toeplitz_rho050_c1_1000_wf_pathshape_coverage_mcse\endcsname{0.008}
\expandafter\def\csname simnum@e3_sparse_lasso_toeplitz_rho050_c1_1000_wf_pathshape_lower_tail_miss\endcsname{0.0695}
\expandafter\def\csname simnum@e3_sparse_lasso_toeplitz_rho050_c1_1000_wf_pathshape_upper_tail_miss\endcsname{0.0700}
\expandafter\def\csname simnum@e3_sparse_lasso_toeplitz_rho050_c1_1000_wf_pathshape_average_length\endcsname{0.01163}
\expandafter\def\csname simnum@e3_sparse_lasso_toeplitz_rho050_c1_1000_wf_pathshape_median_length\endcsname{0.0116}
\expandafter\def\csname simnum@e3_sparse_lasso_toeplitz_rho050_c1_1000_wf_pathshape_length_mcse\endcsname{\ensuremath{2.256\times10^{-5}}}
\expandafter\def\csname simnum@e3_sparse_lasso_toeplitz_rho050_c1_1000_wf_pathshape_failure_rate\endcsname{0.000}
\expandafter\def\csname simnum@e3_sparse_lasso_toeplitz_rho050_c1_1000_wf_pathshape_coverage_given_valid\endcsname{0.861}
\expandafter\def\csname simnum@e3_sparse_lasso_toeplitz_rho050_c1_1000_oracle_gaussian_coverage\endcsname{0.937}
\expandafter\def\csname simnum@e3_sparse_lasso_toeplitz_rho050_c1_1000_oracle_gaussian_coverage_mcse\endcsname{0.005}
\expandafter\def\csname simnum@e3_sparse_lasso_toeplitz_rho050_c1_1000_oracle_gaussian_lower_tail_miss\endcsname{0.0315}
\expandafter\def\csname simnum@e3_sparse_lasso_toeplitz_rho050_c1_1000_oracle_gaussian_upper_tail_miss\endcsname{0.0315}
\expandafter\def\csname simnum@e3_sparse_lasso_toeplitz_rho050_c1_1000_oracle_gaussian_average_length\endcsname{0.0152}
\expandafter\def\csname simnum@e3_sparse_lasso_toeplitz_rho050_c1_1000_oracle_gaussian_median_length\endcsname{0.0152}
\expandafter\def\csname simnum@e3_sparse_lasso_toeplitz_rho050_c1_1000_oracle_gaussian_length_mcse\endcsname{\ensuremath{8.16\times10^{-20}}}
\expandafter\def\csname simnum@e3_sparse_lasso_toeplitz_rho050_c1_1000_oracle_gaussian_failure_rate\endcsname{0.000}
\expandafter\def\csname simnum@e3_sparse_lasso_toeplitz_rho050_c1_1000_oracle_gaussian_coverage_given_valid\endcsname{0.937}
\expandafter\def\csname simnum@e3_sparse_lasso_toeplitz_rho050_c1_1000_bonferroni_coverage\endcsname{1.000}
\expandafter\def\csname simnum@e3_sparse_lasso_toeplitz_rho050_c1_1000_bonferroni_coverage_mcse\endcsname{0.000}
\expandafter\def\csname simnum@e3_sparse_lasso_toeplitz_rho050_c1_1000_bonferroni_lower_tail_miss\endcsname{0.0000}
\expandafter\def\csname simnum@e3_sparse_lasso_toeplitz_rho050_c1_1000_bonferroni_upper_tail_miss\endcsname{0.0000}
\expandafter\def\csname simnum@e3_sparse_lasso_toeplitz_rho050_c1_1000_bonferroni_average_length\endcsname{40.36}
\expandafter\def\csname simnum@e3_sparse_lasso_toeplitz_rho050_c1_1000_bonferroni_median_length\endcsname{40.3}
\expandafter\def\csname simnum@e3_sparse_lasso_toeplitz_rho050_c1_1000_bonferroni_length_mcse\endcsname{0.05325}
\expandafter\def\csname simnum@e3_sparse_lasso_toeplitz_rho050_c1_1000_bonferroni_failure_rate\endcsname{0.000}
\expandafter\def\csname simnum@e3_sparse_lasso_toeplitz_rho050_c1_1000_bonferroni_coverage_given_valid\endcsname{1.000}
\expandafter\def\csname simnum@e3_sparse_lasso_toeplitz_rho050_c1_1000_single1_coverage\endcsname{0.970}
\expandafter\def\csname simnum@e3_sparse_lasso_toeplitz_rho050_c1_1000_single1_coverage_mcse\endcsname{0.004}
\expandafter\def\csname simnum@e3_sparse_lasso_toeplitz_rho050_c1_1000_single1_lower_tail_miss\endcsname{0.0100}
\expandafter\def\csname simnum@e3_sparse_lasso_toeplitz_rho050_c1_1000_single1_upper_tail_miss\endcsname{0.0205}
\expandafter\def\csname simnum@e3_sparse_lasso_toeplitz_rho050_c1_1000_single1_average_length\endcsname{20.18}
\expandafter\def\csname simnum@e3_sparse_lasso_toeplitz_rho050_c1_1000_single1_median_length\endcsname{20.15}
\expandafter\def\csname simnum@e3_sparse_lasso_toeplitz_rho050_c1_1000_single1_length_mcse\endcsname{0.02662}
\expandafter\def\csname simnum@e3_sparse_lasso_toeplitz_rho050_c1_1000_single1_failure_rate\endcsname{0.000}
\expandafter\def\csname simnum@e3_sparse_lasso_toeplitz_rho050_c1_1000_single1_coverage_given_valid\endcsname{0.970}
\expandafter\def\csname simnum@e3_sparse_lasso_toeplitz_rho050_c1_1000_single2_coverage\endcsname{0.970}
\expandafter\def\csname simnum@e3_sparse_lasso_toeplitz_rho050_c1_1000_single2_coverage_mcse\endcsname{0.004}
\expandafter\def\csname simnum@e3_sparse_lasso_toeplitz_rho050_c1_1000_single2_lower_tail_miss\endcsname{0.0100}
\expandafter\def\csname simnum@e3_sparse_lasso_toeplitz_rho050_c1_1000_single2_upper_tail_miss\endcsname{0.0205}
\expandafter\def\csname simnum@e3_sparse_lasso_toeplitz_rho050_c1_1000_single2_average_length\endcsname{20.18}
\expandafter\def\csname simnum@e3_sparse_lasso_toeplitz_rho050_c1_1000_single2_median_length\endcsname{20.15}
\expandafter\def\csname simnum@e3_sparse_lasso_toeplitz_rho050_c1_1000_single2_length_mcse\endcsname{0.02662}
\expandafter\def\csname simnum@e3_sparse_lasso_toeplitz_rho050_c1_1000_single2_failure_rate\endcsname{0.000}
\expandafter\def\csname simnum@e3_sparse_lasso_toeplitz_rho050_c1_1000_single2_coverage_given_valid\endcsname{0.970}
\expandafter\def\csname simnum@e3_sparse_lasso_toeplitz_rho050_c1_10000_conventional_coverage\endcsname{0.857}
\expandafter\def\csname simnum@e3_sparse_lasso_toeplitz_rho050_c1_10000_conventional_coverage_mcse\endcsname{0.008}
\expandafter\def\csname simnum@e3_sparse_lasso_toeplitz_rho050_c1_10000_conventional_lower_tail_miss\endcsname{0.0775}
\expandafter\def\csname simnum@e3_sparse_lasso_toeplitz_rho050_c1_10000_conventional_upper_tail_miss\endcsname{0.0660}
\expandafter\def\csname simnum@e3_sparse_lasso_toeplitz_rho050_c1_10000_conventional_average_length\endcsname{0.0003624}
\expandafter\def\csname simnum@e3_sparse_lasso_toeplitz_rho050_c1_10000_conventional_median_length\endcsname{0.0003612}
\expandafter\def\csname simnum@e3_sparse_lasso_toeplitz_rho050_c1_10000_conventional_length_mcse\endcsname{\ensuremath{5.815\times10^{-7}}}
\expandafter\def\csname simnum@e3_sparse_lasso_toeplitz_rho050_c1_10000_conventional_failure_rate\endcsname{0.000}
\expandafter\def\csname simnum@e3_sparse_lasso_toeplitz_rho050_c1_10000_conventional_coverage_given_valid\endcsname{0.857}
\expandafter\def\csname simnum@e3_sparse_lasso_toeplitz_rho050_c1_10000_oracle_path_coverage\endcsname{0.953}
\expandafter\def\csname simnum@e3_sparse_lasso_toeplitz_rho050_c1_10000_oracle_path_coverage_mcse\endcsname{0.005}
\expandafter\def\csname simnum@e3_sparse_lasso_toeplitz_rho050_c1_10000_oracle_path_lower_tail_miss\endcsname{0.0275}
\expandafter\def\csname simnum@e3_sparse_lasso_toeplitz_rho050_c1_10000_oracle_path_upper_tail_miss\endcsname{0.0195}
\expandafter\def\csname simnum@e3_sparse_lasso_toeplitz_rho050_c1_10000_oracle_path_average_length\endcsname{0.0004794}
\expandafter\def\csname simnum@e3_sparse_lasso_toeplitz_rho050_c1_10000_oracle_path_median_length\endcsname{0.0004794}
\expandafter\def\csname simnum@e3_sparse_lasso_toeplitz_rho050_c1_10000_oracle_path_length_mcse\endcsname{\ensuremath{2.82\times10^{-21}}}
\expandafter\def\csname simnum@e3_sparse_lasso_toeplitz_rho050_c1_10000_oracle_path_failure_rate\endcsname{0.000}
\expandafter\def\csname simnum@e3_sparse_lasso_toeplitz_rho050_c1_10000_oracle_path_coverage_given_valid\endcsname{0.953}
\expandafter\def\csname simnum@e3_sparse_lasso_toeplitz_rho050_c1_10000_feasible_path_coverage\endcsname{0.953}
\expandafter\def\csname simnum@e3_sparse_lasso_toeplitz_rho050_c1_10000_feasible_path_coverage_mcse\endcsname{0.005}
\expandafter\def\csname simnum@e3_sparse_lasso_toeplitz_rho050_c1_10000_feasible_path_lower_tail_miss\endcsname{0.0285}
\expandafter\def\csname simnum@e3_sparse_lasso_toeplitz_rho050_c1_10000_feasible_path_upper_tail_miss\endcsname{0.0185}
\expandafter\def\csname simnum@e3_sparse_lasso_toeplitz_rho050_c1_10000_feasible_path_average_length\endcsname{0.0004782}
\expandafter\def\csname simnum@e3_sparse_lasso_toeplitz_rho050_c1_10000_feasible_path_median_length\endcsname{0.0004781}
\expandafter\def\csname simnum@e3_sparse_lasso_toeplitz_rho050_c1_10000_feasible_path_length_mcse\endcsname{\ensuremath{1.826\times10^{-7}}}
\expandafter\def\csname simnum@e3_sparse_lasso_toeplitz_rho050_c1_10000_feasible_path_failure_rate\endcsname{0.000}
\expandafter\def\csname simnum@e3_sparse_lasso_toeplitz_rho050_c1_10000_feasible_path_coverage_given_valid\endcsname{0.953}
\expandafter\def\csname simnum@e3_sparse_lasso_toeplitz_rho050_c1_10000_pathvar_gaussian_coverage\endcsname{0.954}
\expandafter\def\csname simnum@e3_sparse_lasso_toeplitz_rho050_c1_10000_pathvar_gaussian_coverage_mcse\endcsname{0.005}
\expandafter\def\csname simnum@e3_sparse_lasso_toeplitz_rho050_c1_10000_pathvar_gaussian_lower_tail_miss\endcsname{0.0285}
\expandafter\def\csname simnum@e3_sparse_lasso_toeplitz_rho050_c1_10000_pathvar_gaussian_upper_tail_miss\endcsname{0.0175}
\expandafter\def\csname simnum@e3_sparse_lasso_toeplitz_rho050_c1_10000_pathvar_gaussian_average_length\endcsname{0.0004803}
\expandafter\def\csname simnum@e3_sparse_lasso_toeplitz_rho050_c1_10000_pathvar_gaussian_median_length\endcsname{0.0004803}
\expandafter\def\csname simnum@e3_sparse_lasso_toeplitz_rho050_c1_10000_pathvar_gaussian_length_mcse\endcsname{\ensuremath{1.559\times10^{-7}}}
\expandafter\def\csname simnum@e3_sparse_lasso_toeplitz_rho050_c1_10000_pathvar_gaussian_failure_rate\endcsname{0.000}
\expandafter\def\csname simnum@e3_sparse_lasso_toeplitz_rho050_c1_10000_pathvar_gaussian_coverage_given_valid\endcsname{0.954}
\expandafter\def\csname simnum@e3_sparse_lasso_toeplitz_rho050_c1_10000_wf_pathshape_coverage\endcsname{0.854}
\expandafter\def\csname simnum@e3_sparse_lasso_toeplitz_rho050_c1_10000_wf_pathshape_coverage_mcse\endcsname{0.008}
\expandafter\def\csname simnum@e3_sparse_lasso_toeplitz_rho050_c1_10000_wf_pathshape_lower_tail_miss\endcsname{0.0770}
\expandafter\def\csname simnum@e3_sparse_lasso_toeplitz_rho050_c1_10000_wf_pathshape_upper_tail_miss\endcsname{0.0695}
\expandafter\def\csname simnum@e3_sparse_lasso_toeplitz_rho050_c1_10000_wf_pathshape_average_length\endcsname{0.0003608}
\expandafter\def\csname simnum@e3_sparse_lasso_toeplitz_rho050_c1_10000_wf_pathshape_median_length\endcsname{0.0003599}
\expandafter\def\csname simnum@e3_sparse_lasso_toeplitz_rho050_c1_10000_wf_pathshape_length_mcse\endcsname{\ensuremath{5.842\times10^{-7}}}
\expandafter\def\csname simnum@e3_sparse_lasso_toeplitz_rho050_c1_10000_wf_pathshape_failure_rate\endcsname{0.000}
\expandafter\def\csname simnum@e3_sparse_lasso_toeplitz_rho050_c1_10000_wf_pathshape_coverage_given_valid\endcsname{0.854}
\expandafter\def\csname simnum@e3_sparse_lasso_toeplitz_rho050_c1_10000_oracle_gaussian_coverage\endcsname{0.954}
\expandafter\def\csname simnum@e3_sparse_lasso_toeplitz_rho050_c1_10000_oracle_gaussian_coverage_mcse\endcsname{0.005}
\expandafter\def\csname simnum@e3_sparse_lasso_toeplitz_rho050_c1_10000_oracle_gaussian_lower_tail_miss\endcsname{0.0280}
\expandafter\def\csname simnum@e3_sparse_lasso_toeplitz_rho050_c1_10000_oracle_gaussian_upper_tail_miss\endcsname{0.0180}
\expandafter\def\csname simnum@e3_sparse_lasso_toeplitz_rho050_c1_10000_oracle_gaussian_average_length\endcsname{0.0004808}
\expandafter\def\csname simnum@e3_sparse_lasso_toeplitz_rho050_c1_10000_oracle_gaussian_median_length\endcsname{0.0004808}
\expandafter\def\csname simnum@e3_sparse_lasso_toeplitz_rho050_c1_10000_oracle_gaussian_length_mcse\endcsname{\ensuremath{1.671\times10^{-22}}}
\expandafter\def\csname simnum@e3_sparse_lasso_toeplitz_rho050_c1_10000_oracle_gaussian_failure_rate\endcsname{0.000}
\expandafter\def\csname simnum@e3_sparse_lasso_toeplitz_rho050_c1_10000_oracle_gaussian_coverage_given_valid\endcsname{0.954}
\expandafter\def\csname simnum@e3_sparse_lasso_toeplitz_rho050_c1_10000_bonferroni_coverage\endcsname{1.000}
\expandafter\def\csname simnum@e3_sparse_lasso_toeplitz_rho050_c1_10000_bonferroni_coverage_mcse\endcsname{0.000}
\expandafter\def\csname simnum@e3_sparse_lasso_toeplitz_rho050_c1_10000_bonferroni_lower_tail_miss\endcsname{0.0000}
\expandafter\def\csname simnum@e3_sparse_lasso_toeplitz_rho050_c1_10000_bonferroni_upper_tail_miss\endcsname{0.0000}
\expandafter\def\csname simnum@e3_sparse_lasso_toeplitz_rho050_c1_10000_bonferroni_average_length\endcsname{12.69}
\expandafter\def\csname simnum@e3_sparse_lasso_toeplitz_rho050_c1_10000_bonferroni_median_length\endcsname{12.68}
\expandafter\def\csname simnum@e3_sparse_lasso_toeplitz_rho050_c1_10000_bonferroni_length_mcse\endcsname{0.005318}
\expandafter\def\csname simnum@e3_sparse_lasso_toeplitz_rho050_c1_10000_bonferroni_failure_rate\endcsname{0.000}
\expandafter\def\csname simnum@e3_sparse_lasso_toeplitz_rho050_c1_10000_bonferroni_coverage_given_valid\endcsname{1.000}
\expandafter\def\csname simnum@e3_sparse_lasso_toeplitz_rho050_c1_10000_single1_coverage\endcsname{0.975}
\expandafter\def\csname simnum@e3_sparse_lasso_toeplitz_rho050_c1_10000_single1_coverage_mcse\endcsname{0.004}
\expandafter\def\csname simnum@e3_sparse_lasso_toeplitz_rho050_c1_10000_single1_lower_tail_miss\endcsname{0.0125}
\expandafter\def\csname simnum@e3_sparse_lasso_toeplitz_rho050_c1_10000_single1_upper_tail_miss\endcsname{0.0130}
\expandafter\def\csname simnum@e3_sparse_lasso_toeplitz_rho050_c1_10000_single1_average_length\endcsname{6.343}
\expandafter\def\csname simnum@e3_sparse_lasso_toeplitz_rho050_c1_10000_single1_median_length\endcsname{6.34}
\expandafter\def\csname simnum@e3_sparse_lasso_toeplitz_rho050_c1_10000_single1_length_mcse\endcsname{0.002659}
\expandafter\def\csname simnum@e3_sparse_lasso_toeplitz_rho050_c1_10000_single1_failure_rate\endcsname{0.000}
\expandafter\def\csname simnum@e3_sparse_lasso_toeplitz_rho050_c1_10000_single1_coverage_given_valid\endcsname{0.975}
\expandafter\def\csname simnum@e3_sparse_lasso_toeplitz_rho050_c1_10000_single2_coverage\endcsname{0.975}
\expandafter\def\csname simnum@e3_sparse_lasso_toeplitz_rho050_c1_10000_single2_coverage_mcse\endcsname{0.004}
\expandafter\def\csname simnum@e3_sparse_lasso_toeplitz_rho050_c1_10000_single2_lower_tail_miss\endcsname{0.0125}
\expandafter\def\csname simnum@e3_sparse_lasso_toeplitz_rho050_c1_10000_single2_upper_tail_miss\endcsname{0.0130}
\expandafter\def\csname simnum@e3_sparse_lasso_toeplitz_rho050_c1_10000_single2_average_length\endcsname{6.343}
\expandafter\def\csname simnum@e3_sparse_lasso_toeplitz_rho050_c1_10000_single2_median_length\endcsname{6.34}
\expandafter\def\csname simnum@e3_sparse_lasso_toeplitz_rho050_c1_10000_single2_length_mcse\endcsname{0.002659}
\expandafter\def\csname simnum@e3_sparse_lasso_toeplitz_rho050_c1_10000_single2_failure_rate\endcsname{0.000}
\expandafter\def\csname simnum@e3_sparse_lasso_toeplitz_rho050_c1_10000_single2_coverage_given_valid\endcsname{0.975}
\expandafter\def\csname simnum@e3_sparse_lasso_toeplitz_rho050_c1_100000_conventional_coverage\endcsname{0.865}
\expandafter\def\csname simnum@e3_sparse_lasso_toeplitz_rho050_c1_100000_conventional_coverage_mcse\endcsname{0.009}
\expandafter\def\csname simnum@e3_sparse_lasso_toeplitz_rho050_c1_100000_conventional_lower_tail_miss\endcsname{0.0767}
\expandafter\def\csname simnum@e3_sparse_lasso_toeplitz_rho050_c1_100000_conventional_upper_tail_miss\endcsname{0.0587}
\expandafter\def\csname simnum@e3_sparse_lasso_toeplitz_rho050_c1_100000_conventional_average_length\endcsname{\ensuremath{1.143\times10^{-5}}}
\expandafter\def\csname simnum@e3_sparse_lasso_toeplitz_rho050_c1_100000_conventional_median_length\endcsname{\ensuremath{1.141\times10^{-5}}}
\expandafter\def\csname simnum@e3_sparse_lasso_toeplitz_rho050_c1_100000_conventional_length_mcse\endcsname{\ensuremath{2.075\times10^{-8}}}
\expandafter\def\csname simnum@e3_sparse_lasso_toeplitz_rho050_c1_100000_conventional_failure_rate\endcsname{0.000}
\expandafter\def\csname simnum@e3_sparse_lasso_toeplitz_rho050_c1_100000_conventional_coverage_given_valid\endcsname{0.865}
\expandafter\def\csname simnum@e3_sparse_lasso_toeplitz_rho050_c1_100000_oracle_path_coverage\endcsname{0.962}
\expandafter\def\csname simnum@e3_sparse_lasso_toeplitz_rho050_c1_100000_oracle_path_coverage_mcse\endcsname{0.005}
\expandafter\def\csname simnum@e3_sparse_lasso_toeplitz_rho050_c1_100000_oracle_path_lower_tail_miss\endcsname{0.0167}
\expandafter\def\csname simnum@e3_sparse_lasso_toeplitz_rho050_c1_100000_oracle_path_upper_tail_miss\endcsname{0.0213}
\expandafter\def\csname simnum@e3_sparse_lasso_toeplitz_rho050_c1_100000_oracle_path_average_length\endcsname{\ensuremath{1.516\times10^{-5}}}
\expandafter\def\csname simnum@e3_sparse_lasso_toeplitz_rho050_c1_100000_oracle_path_median_length\endcsname{\ensuremath{1.516\times10^{-5}}}
\expandafter\def\csname simnum@e3_sparse_lasso_toeplitz_rho050_c1_100000_oracle_path_length_mcse\endcsname{\ensuremath{5.761\times10^{-24}}}
\expandafter\def\csname simnum@e3_sparse_lasso_toeplitz_rho050_c1_100000_oracle_path_failure_rate\endcsname{0.000}
\expandafter\def\csname simnum@e3_sparse_lasso_toeplitz_rho050_c1_100000_oracle_path_coverage_given_valid\endcsname{0.962}
\expandafter\def\csname simnum@e3_sparse_lasso_toeplitz_rho050_c1_100000_feasible_path_coverage\endcsname{0.960}
\expandafter\def\csname simnum@e3_sparse_lasso_toeplitz_rho050_c1_100000_feasible_path_coverage_mcse\endcsname{0.005}
\expandafter\def\csname simnum@e3_sparse_lasso_toeplitz_rho050_c1_100000_feasible_path_lower_tail_miss\endcsname{0.0173}
\expandafter\def\csname simnum@e3_sparse_lasso_toeplitz_rho050_c1_100000_feasible_path_upper_tail_miss\endcsname{0.0227}
\expandafter\def\csname simnum@e3_sparse_lasso_toeplitz_rho050_c1_100000_feasible_path_average_length\endcsname{\ensuremath{1.512\times10^{-5}}}
\expandafter\def\csname simnum@e3_sparse_lasso_toeplitz_rho050_c1_100000_feasible_path_median_length\endcsname{\ensuremath{1.512\times10^{-5}}}
\expandafter\def\csname simnum@e3_sparse_lasso_toeplitz_rho050_c1_100000_feasible_path_length_mcse\endcsname{\ensuremath{5.447\times10^{-9}}}
\expandafter\def\csname simnum@e3_sparse_lasso_toeplitz_rho050_c1_100000_feasible_path_failure_rate\endcsname{0.000}
\expandafter\def\csname simnum@e3_sparse_lasso_toeplitz_rho050_c1_100000_feasible_path_coverage_given_valid\endcsname{0.960}
\expandafter\def\csname simnum@e3_sparse_lasso_toeplitz_rho050_c1_100000_pathvar_gaussian_coverage\endcsname{0.961}
\expandafter\def\csname simnum@e3_sparse_lasso_toeplitz_rho050_c1_100000_pathvar_gaussian_coverage_mcse\endcsname{0.005}
\expandafter\def\csname simnum@e3_sparse_lasso_toeplitz_rho050_c1_100000_pathvar_gaussian_lower_tail_miss\endcsname{0.0180}
\expandafter\def\csname simnum@e3_sparse_lasso_toeplitz_rho050_c1_100000_pathvar_gaussian_upper_tail_miss\endcsname{0.0207}
\expandafter\def\csname simnum@e3_sparse_lasso_toeplitz_rho050_c1_100000_pathvar_gaussian_average_length\endcsname{\ensuremath{1.519\times10^{-5}}}
\expandafter\def\csname simnum@e3_sparse_lasso_toeplitz_rho050_c1_100000_pathvar_gaussian_median_length\endcsname{\ensuremath{1.519\times10^{-5}}}
\expandafter\def\csname simnum@e3_sparse_lasso_toeplitz_rho050_c1_100000_pathvar_gaussian_length_mcse\endcsname{\ensuremath{4.319\times10^{-9}}}
\expandafter\def\csname simnum@e3_sparse_lasso_toeplitz_rho050_c1_100000_pathvar_gaussian_failure_rate\endcsname{0.000}
\expandafter\def\csname simnum@e3_sparse_lasso_toeplitz_rho050_c1_100000_pathvar_gaussian_coverage_given_valid\endcsname{0.961}
\expandafter\def\csname simnum@e3_sparse_lasso_toeplitz_rho050_c1_100000_wf_pathshape_coverage\endcsname{0.862}
\expandafter\def\csname simnum@e3_sparse_lasso_toeplitz_rho050_c1_100000_wf_pathshape_coverage_mcse\endcsname{0.009}
\expandafter\def\csname simnum@e3_sparse_lasso_toeplitz_rho050_c1_100000_wf_pathshape_lower_tail_miss\endcsname{0.0760}
\expandafter\def\csname simnum@e3_sparse_lasso_toeplitz_rho050_c1_100000_wf_pathshape_upper_tail_miss\endcsname{0.0620}
\expandafter\def\csname simnum@e3_sparse_lasso_toeplitz_rho050_c1_100000_wf_pathshape_average_length\endcsname{\ensuremath{1.138\times10^{-5}}}
\expandafter\def\csname simnum@e3_sparse_lasso_toeplitz_rho050_c1_100000_wf_pathshape_median_length\endcsname{\ensuremath{1.136\times10^{-5}}}
\expandafter\def\csname simnum@e3_sparse_lasso_toeplitz_rho050_c1_100000_wf_pathshape_length_mcse\endcsname{\ensuremath{2.093\times10^{-8}}}
\expandafter\def\csname simnum@e3_sparse_lasso_toeplitz_rho050_c1_100000_wf_pathshape_failure_rate\endcsname{0.000}
\expandafter\def\csname simnum@e3_sparse_lasso_toeplitz_rho050_c1_100000_wf_pathshape_coverage_given_valid\endcsname{0.862}
\expandafter\def\csname simnum@e3_sparse_lasso_toeplitz_rho050_c1_100000_oracle_gaussian_coverage\endcsname{0.961}
\expandafter\def\csname simnum@e3_sparse_lasso_toeplitz_rho050_c1_100000_oracle_gaussian_coverage_mcse\endcsname{0.005}
\expandafter\def\csname simnum@e3_sparse_lasso_toeplitz_rho050_c1_100000_oracle_gaussian_lower_tail_miss\endcsname{0.0180}
\expandafter\def\csname simnum@e3_sparse_lasso_toeplitz_rho050_c1_100000_oracle_gaussian_upper_tail_miss\endcsname{0.0207}
\expandafter\def\csname simnum@e3_sparse_lasso_toeplitz_rho050_c1_100000_oracle_gaussian_average_length\endcsname{\ensuremath{1.52\times10^{-5}}}
\expandafter\def\csname simnum@e3_sparse_lasso_toeplitz_rho050_c1_100000_oracle_gaussian_median_length\endcsname{\ensuremath{1.52\times10^{-5}}}
\expandafter\def\csname simnum@e3_sparse_lasso_toeplitz_rho050_c1_100000_oracle_gaussian_length_mcse\endcsname{\ensuremath{9.332\times10^{-23}}}
\expandafter\def\csname simnum@e3_sparse_lasso_toeplitz_rho050_c1_100000_oracle_gaussian_failure_rate\endcsname{0.000}
\expandafter\def\csname simnum@e3_sparse_lasso_toeplitz_rho050_c1_100000_oracle_gaussian_coverage_given_valid\endcsname{0.961}
\expandafter\def\csname simnum@e3_sparse_lasso_toeplitz_rho050_c1_100000_bonferroni_coverage\endcsname{1.000}
\expandafter\def\csname simnum@e3_sparse_lasso_toeplitz_rho050_c1_100000_bonferroni_coverage_mcse\endcsname{0.000}
\expandafter\def\csname simnum@e3_sparse_lasso_toeplitz_rho050_c1_100000_bonferroni_lower_tail_miss\endcsname{0.0000}
\expandafter\def\csname simnum@e3_sparse_lasso_toeplitz_rho050_c1_100000_bonferroni_upper_tail_miss\endcsname{0.0000}
\expandafter\def\csname simnum@e3_sparse_lasso_toeplitz_rho050_c1_100000_bonferroni_average_length\endcsname{4.01}
\expandafter\def\csname simnum@e3_sparse_lasso_toeplitz_rho050_c1_100000_bonferroni_median_length\endcsname{4.01}
\expandafter\def\csname simnum@e3_sparse_lasso_toeplitz_rho050_c1_100000_bonferroni_length_mcse\endcsname{0.0005977}
\expandafter\def\csname simnum@e3_sparse_lasso_toeplitz_rho050_c1_100000_bonferroni_failure_rate\endcsname{0.000}
\expandafter\def\csname simnum@e3_sparse_lasso_toeplitz_rho050_c1_100000_bonferroni_coverage_given_valid\endcsname{1.000}
\expandafter\def\csname simnum@e3_sparse_lasso_toeplitz_rho050_c1_100000_single1_coverage\endcsname{0.969}
\expandafter\def\csname simnum@e3_sparse_lasso_toeplitz_rho050_c1_100000_single1_coverage_mcse\endcsname{0.004}
\expandafter\def\csname simnum@e3_sparse_lasso_toeplitz_rho050_c1_100000_single1_lower_tail_miss\endcsname{0.0140}
\expandafter\def\csname simnum@e3_sparse_lasso_toeplitz_rho050_c1_100000_single1_upper_tail_miss\endcsname{0.0167}
\expandafter\def\csname simnum@e3_sparse_lasso_toeplitz_rho050_c1_100000_single1_average_length\endcsname{2.005}
\expandafter\def\csname simnum@e3_sparse_lasso_toeplitz_rho050_c1_100000_single1_median_length\endcsname{2.005}
\expandafter\def\csname simnum@e3_sparse_lasso_toeplitz_rho050_c1_100000_single1_length_mcse\endcsname{0.0002989}
\expandafter\def\csname simnum@e3_sparse_lasso_toeplitz_rho050_c1_100000_single1_failure_rate\endcsname{0.000}
\expandafter\def\csname simnum@e3_sparse_lasso_toeplitz_rho050_c1_100000_single1_coverage_given_valid\endcsname{0.969}
\expandafter\def\csname simnum@e3_sparse_lasso_toeplitz_rho050_c1_100000_single2_coverage\endcsname{0.969}
\expandafter\def\csname simnum@e3_sparse_lasso_toeplitz_rho050_c1_100000_single2_coverage_mcse\endcsname{0.004}
\expandafter\def\csname simnum@e3_sparse_lasso_toeplitz_rho050_c1_100000_single2_lower_tail_miss\endcsname{0.0140}
\expandafter\def\csname simnum@e3_sparse_lasso_toeplitz_rho050_c1_100000_single2_upper_tail_miss\endcsname{0.0167}
\expandafter\def\csname simnum@e3_sparse_lasso_toeplitz_rho050_c1_100000_single2_average_length\endcsname{2.005}
\expandafter\def\csname simnum@e3_sparse_lasso_toeplitz_rho050_c1_100000_single2_median_length\endcsname{2.005}
\expandafter\def\csname simnum@e3_sparse_lasso_toeplitz_rho050_c1_100000_single2_length_mcse\endcsname{0.0002989}
\expandafter\def\csname simnum@e3_sparse_lasso_toeplitz_rho050_c1_100000_single2_failure_rate\endcsname{0.000}
\expandafter\def\csname simnum@e3_sparse_lasso_toeplitz_rho050_c1_100000_single2_coverage_given_valid\endcsname{0.969}
\expandafter\def\csname simnum@e3_sparse_st_c1_100_conventional_coverage\endcsname{0.847}
\expandafter\def\csname simnum@e3_sparse_st_c1_100_conventional_coverage_mcse\endcsname{0.007}
\expandafter\def\csname simnum@e3_sparse_st_c1_100_conventional_lower_tail_miss\endcsname{0.0740}
\expandafter\def\csname simnum@e3_sparse_st_c1_100_conventional_upper_tail_miss\endcsname{0.0787}
\expandafter\def\csname simnum@e3_sparse_st_c1_100_conventional_average_length\endcsname{0.2848}
\expandafter\def\csname simnum@e3_sparse_st_c1_100_conventional_median_length\endcsname{0.2817}
\expandafter\def\csname simnum@e3_sparse_st_c1_100_conventional_length_mcse\endcsname{0.0007846}
\expandafter\def\csname simnum@e3_sparse_st_c1_100_conventional_failure_rate\endcsname{0.000}
\expandafter\def\csname simnum@e3_sparse_st_c1_100_conventional_coverage_given_valid\endcsname{0.847}
\expandafter\def\csname simnum@e3_sparse_st_c1_100_oracle_path_coverage\endcsname{0.935}
\expandafter\def\csname simnum@e3_sparse_st_c1_100_oracle_path_coverage_mcse\endcsname{0.005}
\expandafter\def\csname simnum@e3_sparse_st_c1_100_oracle_path_lower_tail_miss\endcsname{0.0297}
\expandafter\def\csname simnum@e3_sparse_st_c1_100_oracle_path_upper_tail_miss\endcsname{0.0353}
\expandafter\def\csname simnum@e3_sparse_st_c1_100_oracle_path_average_length\endcsname{0.3626}
\expandafter\def\csname simnum@e3_sparse_st_c1_100_oracle_path_median_length\endcsname{0.3626}
\expandafter\def\csname simnum@e3_sparse_st_c1_100_oracle_path_length_mcse\endcsname{\ensuremath{1.014\times10^{-18}}}
\expandafter\def\csname simnum@e3_sparse_st_c1_100_oracle_path_failure_rate\endcsname{0.000}
\expandafter\def\csname simnum@e3_sparse_st_c1_100_oracle_path_coverage_given_valid\endcsname{0.935}
\expandafter\def\csname simnum@e3_sparse_st_c1_100_feasible_path_coverage\endcsname{0.925}
\expandafter\def\csname simnum@e3_sparse_st_c1_100_feasible_path_coverage_mcse\endcsname{0.005}
\expandafter\def\csname simnum@e3_sparse_st_c1_100_feasible_path_lower_tail_miss\endcsname{0.0290}
\expandafter\def\csname simnum@e3_sparse_st_c1_100_feasible_path_upper_tail_miss\endcsname{0.0463}
\expandafter\def\csname simnum@e3_sparse_st_c1_100_feasible_path_average_length\endcsname{0.3511}
\expandafter\def\csname simnum@e3_sparse_st_c1_100_feasible_path_median_length\endcsname{0.3498}
\expandafter\def\csname simnum@e3_sparse_st_c1_100_feasible_path_length_mcse\endcsname{0.0006649}
\expandafter\def\csname simnum@e3_sparse_st_c1_100_feasible_path_failure_rate\endcsname{0.000}
\expandafter\def\csname simnum@e3_sparse_st_c1_100_feasible_path_coverage_given_valid\endcsname{0.925}
\expandafter\def\csname simnum@e3_sparse_st_c1_100_pathvar_gaussian_coverage\endcsname{0.925}
\expandafter\def\csname simnum@e3_sparse_st_c1_100_pathvar_gaussian_coverage_mcse\endcsname{0.005}
\expandafter\def\csname simnum@e3_sparse_st_c1_100_pathvar_gaussian_lower_tail_miss\endcsname{0.0327}
\expandafter\def\csname simnum@e3_sparse_st_c1_100_pathvar_gaussian_upper_tail_miss\endcsname{0.0427}
\expandafter\def\csname simnum@e3_sparse_st_c1_100_pathvar_gaussian_average_length\endcsname{0.3525}
\expandafter\def\csname simnum@e3_sparse_st_c1_100_pathvar_gaussian_median_length\endcsname{0.3515}
\expandafter\def\csname simnum@e3_sparse_st_c1_100_pathvar_gaussian_length_mcse\endcsname{0.0006676}
\expandafter\def\csname simnum@e3_sparse_st_c1_100_pathvar_gaussian_failure_rate\endcsname{0.000}
\expandafter\def\csname simnum@e3_sparse_st_c1_100_pathvar_gaussian_coverage_given_valid\endcsname{0.925}
\expandafter\def\csname simnum@e3_sparse_st_c1_100_wf_pathshape_coverage\endcsname{0.845}
\expandafter\def\csname simnum@e3_sparse_st_c1_100_wf_pathshape_coverage_mcse\endcsname{0.007}
\expandafter\def\csname simnum@e3_sparse_st_c1_100_wf_pathshape_lower_tail_miss\endcsname{0.0707}
\expandafter\def\csname simnum@e3_sparse_st_c1_100_wf_pathshape_upper_tail_miss\endcsname{0.0843}
\expandafter\def\csname simnum@e3_sparse_st_c1_100_wf_pathshape_average_length\endcsname{0.2836}
\expandafter\def\csname simnum@e3_sparse_st_c1_100_wf_pathshape_median_length\endcsname{0.2803}
\expandafter\def\csname simnum@e3_sparse_st_c1_100_wf_pathshape_length_mcse\endcsname{0.0007827}
\expandafter\def\csname simnum@e3_sparse_st_c1_100_wf_pathshape_failure_rate\endcsname{0.000}
\expandafter\def\csname simnum@e3_sparse_st_c1_100_wf_pathshape_coverage_given_valid\endcsname{0.845}
\expandafter\def\csname simnum@e3_sparse_st_c1_100_oracle_gaussian_coverage\endcsname{0.939}
\expandafter\def\csname simnum@e3_sparse_st_c1_100_oracle_gaussian_coverage_mcse\endcsname{0.004}
\expandafter\def\csname simnum@e3_sparse_st_c1_100_oracle_gaussian_lower_tail_miss\endcsname{0.0317}
\expandafter\def\csname simnum@e3_sparse_st_c1_100_oracle_gaussian_upper_tail_miss\endcsname{0.0290}
\expandafter\def\csname simnum@e3_sparse_st_c1_100_oracle_gaussian_average_length\endcsname{0.3641}
\expandafter\def\csname simnum@e3_sparse_st_c1_100_oracle_gaussian_median_length\endcsname{0.3641}
\expandafter\def\csname simnum@e3_sparse_st_c1_100_oracle_gaussian_length_mcse\endcsname{\ensuremath{1.173\times10^{-18}}}
\expandafter\def\csname simnum@e3_sparse_st_c1_100_oracle_gaussian_failure_rate\endcsname{0.000}
\expandafter\def\csname simnum@e3_sparse_st_c1_100_oracle_gaussian_coverage_given_valid\endcsname{0.939}
\expandafter\def\csname simnum@e3_sparse_st_c1_100_bonferroni_coverage\endcsname{1.000}
\expandafter\def\csname simnum@e3_sparse_st_c1_100_bonferroni_coverage_mcse\endcsname{0.000}
\expandafter\def\csname simnum@e3_sparse_st_c1_100_bonferroni_lower_tail_miss\endcsname{0.0000}
\expandafter\def\csname simnum@e3_sparse_st_c1_100_bonferroni_upper_tail_miss\endcsname{0.0000}
\expandafter\def\csname simnum@e3_sparse_st_c1_100_bonferroni_average_length\endcsname{138.9}
\expandafter\def\csname simnum@e3_sparse_st_c1_100_bonferroni_median_length\endcsname{136.6}
\expandafter\def\csname simnum@e3_sparse_st_c1_100_bonferroni_length_mcse\endcsname{0.4946}
\expandafter\def\csname simnum@e3_sparse_st_c1_100_bonferroni_failure_rate\endcsname{0.000}
\expandafter\def\csname simnum@e3_sparse_st_c1_100_bonferroni_coverage_given_valid\endcsname{1.000}
\expandafter\def\csname simnum@e3_sparse_st_c1_100_single1_coverage\endcsname{0.932}
\expandafter\def\csname simnum@e3_sparse_st_c1_100_single1_coverage_mcse\endcsname{0.005}
\expandafter\def\csname simnum@e3_sparse_st_c1_100_single1_lower_tail_miss\endcsname{0.0090}
\expandafter\def\csname simnum@e3_sparse_st_c1_100_single1_upper_tail_miss\endcsname{0.0593}
\expandafter\def\csname simnum@e3_sparse_st_c1_100_single1_average_length\endcsname{69.49}
\expandafter\def\csname simnum@e3_sparse_st_c1_100_single1_median_length\endcsname{68.33}
\expandafter\def\csname simnum@e3_sparse_st_c1_100_single1_length_mcse\endcsname{0.2475}
\expandafter\def\csname simnum@e3_sparse_st_c1_100_single1_failure_rate\endcsname{0.000}
\expandafter\def\csname simnum@e3_sparse_st_c1_100_single1_coverage_given_valid\endcsname{0.932}
\expandafter\def\csname simnum@e3_sparse_st_c1_100_single2_coverage\endcsname{0.931}
\expandafter\def\csname simnum@e3_sparse_st_c1_100_single2_coverage_mcse\endcsname{0.005}
\expandafter\def\csname simnum@e3_sparse_st_c1_100_single2_lower_tail_miss\endcsname{0.0090}
\expandafter\def\csname simnum@e3_sparse_st_c1_100_single2_upper_tail_miss\endcsname{0.0597}
\expandafter\def\csname simnum@e3_sparse_st_c1_100_single2_average_length\endcsname{69.42}
\expandafter\def\csname simnum@e3_sparse_st_c1_100_single2_median_length\endcsname{68.26}
\expandafter\def\csname simnum@e3_sparse_st_c1_100_single2_length_mcse\endcsname{0.2472}
\expandafter\def\csname simnum@e3_sparse_st_c1_100_single2_failure_rate\endcsname{0.000}
\expandafter\def\csname simnum@e3_sparse_st_c1_100_single2_coverage_given_valid\endcsname{0.931}
\expandafter\def\csname simnum@e3_sparse_st_c1_1000_conventional_coverage\endcsname{0.857}
\expandafter\def\csname simnum@e3_sparse_st_c1_1000_conventional_coverage_mcse\endcsname{0.006}
\expandafter\def\csname simnum@e3_sparse_st_c1_1000_conventional_lower_tail_miss\endcsname{0.0767}
\expandafter\def\csname simnum@e3_sparse_st_c1_1000_conventional_upper_tail_miss\endcsname{0.0667}
\expandafter\def\csname simnum@e3_sparse_st_c1_1000_conventional_average_length\endcsname{0.008544}
\expandafter\def\csname simnum@e3_sparse_st_c1_1000_conventional_median_length\endcsname{0.008532}
\expandafter\def\csname simnum@e3_sparse_st_c1_1000_conventional_length_mcse\endcsname{\ensuremath{7.352\times10^{-6}}}
\expandafter\def\csname simnum@e3_sparse_st_c1_1000_conventional_failure_rate\endcsname{0.000}
\expandafter\def\csname simnum@e3_sparse_st_c1_1000_conventional_coverage_given_valid\endcsname{0.857}
\expandafter\def\csname simnum@e3_sparse_st_c1_1000_oracle_path_coverage\endcsname{0.949}
\expandafter\def\csname simnum@e3_sparse_st_c1_1000_oracle_path_coverage_mcse\endcsname{0.004}
\expandafter\def\csname simnum@e3_sparse_st_c1_1000_oracle_path_lower_tail_miss\endcsname{0.0257}
\expandafter\def\csname simnum@e3_sparse_st_c1_1000_oracle_path_upper_tail_miss\endcsname{0.0257}
\expandafter\def\csname simnum@e3_sparse_st_c1_1000_oracle_path_average_length\endcsname{0.01147}
\expandafter\def\csname simnum@e3_sparse_st_c1_1000_oracle_path_median_length\endcsname{0.01147}
\expandafter\def\csname simnum@e3_sparse_st_c1_1000_oracle_path_length_mcse\endcsname{\ensuremath{4.192\times10^{-20}}}
\expandafter\def\csname simnum@e3_sparse_st_c1_1000_oracle_path_failure_rate\endcsname{0.000}
\expandafter\def\csname simnum@e3_sparse_st_c1_1000_oracle_path_coverage_given_valid\endcsname{0.949}
\expandafter\def\csname simnum@e3_sparse_st_c1_1000_feasible_path_coverage\endcsname{0.950}
\expandafter\def\csname simnum@e3_sparse_st_c1_1000_feasible_path_coverage_mcse\endcsname{0.004}
\expandafter\def\csname simnum@e3_sparse_st_c1_1000_feasible_path_lower_tail_miss\endcsname{0.0243}
\expandafter\def\csname simnum@e3_sparse_st_c1_1000_feasible_path_upper_tail_miss\endcsname{0.0260}
\expandafter\def\csname simnum@e3_sparse_st_c1_1000_feasible_path_average_length\endcsname{0.01148}
\expandafter\def\csname simnum@e3_sparse_st_c1_1000_feasible_path_median_length\endcsname{0.01147}
\expandafter\def\csname simnum@e3_sparse_st_c1_1000_feasible_path_length_mcse\endcsname{\ensuremath{7.605\times10^{-6}}}
\expandafter\def\csname simnum@e3_sparse_st_c1_1000_feasible_path_failure_rate\endcsname{0.000}
\expandafter\def\csname simnum@e3_sparse_st_c1_1000_feasible_path_coverage_given_valid\endcsname{0.950}
\expandafter\def\csname simnum@e3_sparse_st_c1_1000_pathvar_gaussian_coverage\endcsname{0.950}
\expandafter\def\csname simnum@e3_sparse_st_c1_1000_pathvar_gaussian_coverage_mcse\endcsname{0.004}
\expandafter\def\csname simnum@e3_sparse_st_c1_1000_pathvar_gaussian_lower_tail_miss\endcsname{0.0283}
\expandafter\def\csname simnum@e3_sparse_st_c1_1000_pathvar_gaussian_upper_tail_miss\endcsname{0.0217}
\expandafter\def\csname simnum@e3_sparse_st_c1_1000_pathvar_gaussian_average_length\endcsname{0.01154}
\expandafter\def\csname simnum@e3_sparse_st_c1_1000_pathvar_gaussian_median_length\endcsname{0.01153}
\expandafter\def\csname simnum@e3_sparse_st_c1_1000_pathvar_gaussian_length_mcse\endcsname{\ensuremath{7.44\times10^{-6}}}
\expandafter\def\csname simnum@e3_sparse_st_c1_1000_pathvar_gaussian_failure_rate\endcsname{0.000}
\expandafter\def\csname simnum@e3_sparse_st_c1_1000_pathvar_gaussian_coverage_given_valid\endcsname{0.950}
\expandafter\def\csname simnum@e3_sparse_st_c1_1000_wf_pathshape_coverage\endcsname{0.854}
\expandafter\def\csname simnum@e3_sparse_st_c1_1000_wf_pathshape_coverage_mcse\endcsname{0.006}
\expandafter\def\csname simnum@e3_sparse_st_c1_1000_wf_pathshape_lower_tail_miss\endcsname{0.0720}
\expandafter\def\csname simnum@e3_sparse_st_c1_1000_wf_pathshape_upper_tail_miss\endcsname{0.0740}
\expandafter\def\csname simnum@e3_sparse_st_c1_1000_wf_pathshape_average_length\endcsname{0.008498}
\expandafter\def\csname simnum@e3_sparse_st_c1_1000_wf_pathshape_median_length\endcsname{0.008485}
\expandafter\def\csname simnum@e3_sparse_st_c1_1000_wf_pathshape_length_mcse\endcsname{\ensuremath{7.438\times10^{-6}}}
\expandafter\def\csname simnum@e3_sparse_st_c1_1000_wf_pathshape_failure_rate\endcsname{0.000}
\expandafter\def\csname simnum@e3_sparse_st_c1_1000_wf_pathshape_coverage_given_valid\endcsname{0.854}
\expandafter\def\csname simnum@e3_sparse_st_c1_1000_oracle_gaussian_coverage\endcsname{0.952}
\expandafter\def\csname simnum@e3_sparse_st_c1_1000_oracle_gaussian_coverage_mcse\endcsname{0.004}
\expandafter\def\csname simnum@e3_sparse_st_c1_1000_oracle_gaussian_lower_tail_miss\endcsname{0.0290}
\expandafter\def\csname simnum@e3_sparse_st_c1_1000_oracle_gaussian_upper_tail_miss\endcsname{0.0193}
\expandafter\def\csname simnum@e3_sparse_st_c1_1000_oracle_gaussian_average_length\endcsname{0.01151}
\expandafter\def\csname simnum@e3_sparse_st_c1_1000_oracle_gaussian_median_length\endcsname{0.01151}
\expandafter\def\csname simnum@e3_sparse_st_c1_1000_oracle_gaussian_length_mcse\endcsname{\ensuremath{3.583\times10^{-20}}}
\expandafter\def\csname simnum@e3_sparse_st_c1_1000_oracle_gaussian_failure_rate\endcsname{0.000}
\expandafter\def\csname simnum@e3_sparse_st_c1_1000_oracle_gaussian_coverage_given_valid\endcsname{0.952}
\expandafter\def\csname simnum@e3_sparse_st_c1_1000_bonferroni_coverage\endcsname{1.000}
\expandafter\def\csname simnum@e3_sparse_st_c1_1000_bonferroni_coverage_mcse\endcsname{0.000}
\expandafter\def\csname simnum@e3_sparse_st_c1_1000_bonferroni_lower_tail_miss\endcsname{0.0000}
\expandafter\def\csname simnum@e3_sparse_st_c1_1000_bonferroni_upper_tail_miss\endcsname{0.0000}
\expandafter\def\csname simnum@e3_sparse_st_c1_1000_bonferroni_average_length\endcsname{40.44}
\expandafter\def\csname simnum@e3_sparse_st_c1_1000_bonferroni_median_length\endcsname{40.35}
\expandafter\def\csname simnum@e3_sparse_st_c1_1000_bonferroni_length_mcse\endcsname{0.04323}
\expandafter\def\csname simnum@e3_sparse_st_c1_1000_bonferroni_failure_rate\endcsname{0.000}
\expandafter\def\csname simnum@e3_sparse_st_c1_1000_bonferroni_coverage_given_valid\endcsname{1.000}
\expandafter\def\csname simnum@e3_sparse_st_c1_1000_single1_coverage\endcsname{0.971}
\expandafter\def\csname simnum@e3_sparse_st_c1_1000_single1_coverage_mcse\endcsname{0.003}
\expandafter\def\csname simnum@e3_sparse_st_c1_1000_single1_lower_tail_miss\endcsname{0.0113}
\expandafter\def\csname simnum@e3_sparse_st_c1_1000_single1_upper_tail_miss\endcsname{0.0177}
\expandafter\def\csname simnum@e3_sparse_st_c1_1000_single1_average_length\endcsname{20.22}
\expandafter\def\csname simnum@e3_sparse_st_c1_1000_single1_median_length\endcsname{20.17}
\expandafter\def\csname simnum@e3_sparse_st_c1_1000_single1_length_mcse\endcsname{0.02162}
\expandafter\def\csname simnum@e3_sparse_st_c1_1000_single1_failure_rate\endcsname{0.000}
\expandafter\def\csname simnum@e3_sparse_st_c1_1000_single1_coverage_given_valid\endcsname{0.971}
\expandafter\def\csname simnum@e3_sparse_st_c1_1000_single2_coverage\endcsname{0.971}
\expandafter\def\csname simnum@e3_sparse_st_c1_1000_single2_coverage_mcse\endcsname{0.003}
\expandafter\def\csname simnum@e3_sparse_st_c1_1000_single2_lower_tail_miss\endcsname{0.0117}
\expandafter\def\csname simnum@e3_sparse_st_c1_1000_single2_upper_tail_miss\endcsname{0.0177}
\expandafter\def\csname simnum@e3_sparse_st_c1_1000_single2_average_length\endcsname{20.22}
\expandafter\def\csname simnum@e3_sparse_st_c1_1000_single2_median_length\endcsname{20.18}
\expandafter\def\csname simnum@e3_sparse_st_c1_1000_single2_length_mcse\endcsname{0.02161}
\expandafter\def\csname simnum@e3_sparse_st_c1_1000_single2_failure_rate\endcsname{0.000}
\expandafter\def\csname simnum@e3_sparse_st_c1_1000_single2_coverage_given_valid\endcsname{0.971}
\expandafter\def\csname simnum@e3_sparse_st_c1_10000_conventional_coverage\endcsname{0.850}
\expandafter\def\csname simnum@e3_sparse_st_c1_10000_conventional_coverage_mcse\endcsname{0.007}
\expandafter\def\csname simnum@e3_sparse_st_c1_10000_conventional_lower_tail_miss\endcsname{0.0823}
\expandafter\def\csname simnum@e3_sparse_st_c1_10000_conventional_upper_tail_miss\endcsname{0.0677}
\expandafter\def\csname simnum@e3_sparse_st_c1_10000_conventional_average_length\endcsname{0.0002689}
\expandafter\def\csname simnum@e3_sparse_st_c1_10000_conventional_median_length\endcsname{0.0002691}
\expandafter\def\csname simnum@e3_sparse_st_c1_10000_conventional_length_mcse\endcsname{\ensuremath{9.964\times10^{-8}}}
\expandafter\def\csname simnum@e3_sparse_st_c1_10000_conventional_failure_rate\endcsname{0.000}
\expandafter\def\csname simnum@e3_sparse_st_c1_10000_conventional_coverage_given_valid\endcsname{0.850}
\expandafter\def\csname simnum@e3_sparse_st_c1_10000_oracle_path_coverage\endcsname{0.953}
\expandafter\def\csname simnum@e3_sparse_st_c1_10000_oracle_path_coverage_mcse\endcsname{0.004}
\expandafter\def\csname simnum@e3_sparse_st_c1_10000_oracle_path_lower_tail_miss\endcsname{0.0247}
\expandafter\def\csname simnum@e3_sparse_st_c1_10000_oracle_path_upper_tail_miss\endcsname{0.0227}
\expandafter\def\csname simnum@e3_sparse_st_c1_10000_oracle_path_average_length\endcsname{0.0003626}
\expandafter\def\csname simnum@e3_sparse_st_c1_10000_oracle_path_median_length\endcsname{0.0003626}
\expandafter\def\csname simnum@e3_sparse_st_c1_10000_oracle_path_length_mcse\endcsname{\ensuremath{8.771\times10^{-22}}}
\expandafter\def\csname simnum@e3_sparse_st_c1_10000_oracle_path_failure_rate\endcsname{0.000}
\expandafter\def\csname simnum@e3_sparse_st_c1_10000_oracle_path_coverage_given_valid\endcsname{0.953}
\expandafter\def\csname simnum@e3_sparse_st_c1_10000_feasible_path_coverage\endcsname{0.952}
\expandafter\def\csname simnum@e3_sparse_st_c1_10000_feasible_path_coverage_mcse\endcsname{0.004}
\expandafter\def\csname simnum@e3_sparse_st_c1_10000_feasible_path_lower_tail_miss\endcsname{0.0247}
\expandafter\def\csname simnum@e3_sparse_st_c1_10000_feasible_path_upper_tail_miss\endcsname{0.0230}
\expandafter\def\csname simnum@e3_sparse_st_c1_10000_feasible_path_average_length\endcsname{0.0003616}
\expandafter\def\csname simnum@e3_sparse_st_c1_10000_feasible_path_median_length\endcsname{0.0003616}
\expandafter\def\csname simnum@e3_sparse_st_c1_10000_feasible_path_length_mcse\endcsname{\ensuremath{1.069\times10^{-7}}}
\expandafter\def\csname simnum@e3_sparse_st_c1_10000_feasible_path_failure_rate\endcsname{0.000}
\expandafter\def\csname simnum@e3_sparse_st_c1_10000_feasible_path_coverage_given_valid\endcsname{0.952}
\expandafter\def\csname simnum@e3_sparse_st_c1_10000_pathvar_gaussian_coverage\endcsname{0.953}
\expandafter\def\csname simnum@e3_sparse_st_c1_10000_pathvar_gaussian_coverage_mcse\endcsname{0.004}
\expandafter\def\csname simnum@e3_sparse_st_c1_10000_pathvar_gaussian_lower_tail_miss\endcsname{0.0273}
\expandafter\def\csname simnum@e3_sparse_st_c1_10000_pathvar_gaussian_upper_tail_miss\endcsname{0.0200}
\expandafter\def\csname simnum@e3_sparse_st_c1_10000_pathvar_gaussian_average_length\endcsname{0.0003638}
\expandafter\def\csname simnum@e3_sparse_st_c1_10000_pathvar_gaussian_median_length\endcsname{0.0003639}
\expandafter\def\csname simnum@e3_sparse_st_c1_10000_pathvar_gaussian_length_mcse\endcsname{\ensuremath{9.253\times10^{-8}}}
\expandafter\def\csname simnum@e3_sparse_st_c1_10000_pathvar_gaussian_failure_rate\endcsname{0.000}
\expandafter\def\csname simnum@e3_sparse_st_c1_10000_pathvar_gaussian_coverage_given_valid\endcsname{0.953}
\expandafter\def\csname simnum@e3_sparse_st_c1_10000_wf_pathshape_coverage\endcsname{0.848}
\expandafter\def\csname simnum@e3_sparse_st_c1_10000_wf_pathshape_coverage_mcse\endcsname{0.007}
\expandafter\def\csname simnum@e3_sparse_st_c1_10000_wf_pathshape_lower_tail_miss\endcsname{0.0770}
\expandafter\def\csname simnum@e3_sparse_st_c1_10000_wf_pathshape_upper_tail_miss\endcsname{0.0753}
\expandafter\def\csname simnum@e3_sparse_st_c1_10000_wf_pathshape_average_length\endcsname{0.0002673}
\expandafter\def\csname simnum@e3_sparse_st_c1_10000_wf_pathshape_median_length\endcsname{0.0002674}
\expandafter\def\csname simnum@e3_sparse_st_c1_10000_wf_pathshape_length_mcse\endcsname{\ensuremath{1.07\times10^{-7}}}
\expandafter\def\csname simnum@e3_sparse_st_c1_10000_wf_pathshape_failure_rate\endcsname{0.000}
\expandafter\def\csname simnum@e3_sparse_st_c1_10000_wf_pathshape_coverage_given_valid\endcsname{0.848}
\expandafter\def\csname simnum@e3_sparse_st_c1_10000_oracle_gaussian_coverage\endcsname{0.954}
\expandafter\def\csname simnum@e3_sparse_st_c1_10000_oracle_gaussian_coverage_mcse\endcsname{0.004}
\expandafter\def\csname simnum@e3_sparse_st_c1_10000_oracle_gaussian_lower_tail_miss\endcsname{0.0273}
\expandafter\def\csname simnum@e3_sparse_st_c1_10000_oracle_gaussian_upper_tail_miss\endcsname{0.0187}
\expandafter\def\csname simnum@e3_sparse_st_c1_10000_oracle_gaussian_average_length\endcsname{0.0003641}
\expandafter\def\csname simnum@e3_sparse_st_c1_10000_oracle_gaussian_median_length\endcsname{0.0003641}
\expandafter\def\csname simnum@e3_sparse_st_c1_10000_oracle_gaussian_length_mcse\endcsname{\ensuremath{2.97\times10^{-21}}}
\expandafter\def\csname simnum@e3_sparse_st_c1_10000_oracle_gaussian_failure_rate\endcsname{0.000}
\expandafter\def\csname simnum@e3_sparse_st_c1_10000_oracle_gaussian_coverage_given_valid\endcsname{0.954}
\expandafter\def\csname simnum@e3_sparse_st_c1_10000_bonferroni_coverage\endcsname{1.000}
\expandafter\def\csname simnum@e3_sparse_st_c1_10000_bonferroni_coverage_mcse\endcsname{0.000}
\expandafter\def\csname simnum@e3_sparse_st_c1_10000_bonferroni_lower_tail_miss\endcsname{0.0000}
\expandafter\def\csname simnum@e3_sparse_st_c1_10000_bonferroni_upper_tail_miss\endcsname{0.0000}
\expandafter\def\csname simnum@e3_sparse_st_c1_10000_bonferroni_average_length\endcsname{12.69}
\expandafter\def\csname simnum@e3_sparse_st_c1_10000_bonferroni_median_length\endcsname{12.69}
\expandafter\def\csname simnum@e3_sparse_st_c1_10000_bonferroni_length_mcse\endcsname{0.004297}
\expandafter\def\csname simnum@e3_sparse_st_c1_10000_bonferroni_failure_rate\endcsname{0.000}
\expandafter\def\csname simnum@e3_sparse_st_c1_10000_bonferroni_coverage_given_valid\endcsname{1.000}
\expandafter\def\csname simnum@e3_sparse_st_c1_10000_single1_coverage\endcsname{0.976}
\expandafter\def\csname simnum@e3_sparse_st_c1_10000_single1_coverage_mcse\endcsname{0.003}
\expandafter\def\csname simnum@e3_sparse_st_c1_10000_single1_lower_tail_miss\endcsname{0.0107}
\expandafter\def\csname simnum@e3_sparse_st_c1_10000_single1_upper_tail_miss\endcsname{0.0137}
\expandafter\def\csname simnum@e3_sparse_st_c1_10000_single1_average_length\endcsname{6.345}
\expandafter\def\csname simnum@e3_sparse_st_c1_10000_single1_median_length\endcsname{6.343}
\expandafter\def\csname simnum@e3_sparse_st_c1_10000_single1_length_mcse\endcsname{0.002149}
\expandafter\def\csname simnum@e3_sparse_st_c1_10000_single1_failure_rate\endcsname{0.000}
\expandafter\def\csname simnum@e3_sparse_st_c1_10000_single1_coverage_given_valid\endcsname{0.976}
\expandafter\def\csname simnum@e3_sparse_st_c1_10000_single2_coverage\endcsname{0.976}
\expandafter\def\csname simnum@e3_sparse_st_c1_10000_single2_coverage_mcse\endcsname{0.003}
\expandafter\def\csname simnum@e3_sparse_st_c1_10000_single2_lower_tail_miss\endcsname{0.0107}
\expandafter\def\csname simnum@e3_sparse_st_c1_10000_single2_upper_tail_miss\endcsname{0.0137}
\expandafter\def\csname simnum@e3_sparse_st_c1_10000_single2_average_length\endcsname{6.345}
\expandafter\def\csname simnum@e3_sparse_st_c1_10000_single2_median_length\endcsname{6.343}
\expandafter\def\csname simnum@e3_sparse_st_c1_10000_single2_length_mcse\endcsname{0.002149}
\expandafter\def\csname simnum@e3_sparse_st_c1_10000_single2_failure_rate\endcsname{0.000}
\expandafter\def\csname simnum@e3_sparse_st_c1_10000_single2_coverage_given_valid\endcsname{0.976}
\expandafter\def\csname simnum@e3_sparse_st_c1_100000_conventional_coverage\endcsname{0.849}
\expandafter\def\csname simnum@e3_sparse_st_c1_100000_conventional_coverage_mcse\endcsname{0.008}
\expandafter\def\csname simnum@e3_sparse_st_c1_100000_conventional_lower_tail_miss\endcsname{0.0850}
\expandafter\def\csname simnum@e3_sparse_st_c1_100000_conventional_upper_tail_miss\endcsname{0.0660}
\expandafter\def\csname simnum@e3_sparse_st_c1_100000_conventional_average_length\endcsname{\ensuremath{8.498\times10^{-6}}}
\expandafter\def\csname simnum@e3_sparse_st_c1_100000_conventional_median_length\endcsname{\ensuremath{8.513\times10^{-6}}}
\expandafter\def\csname simnum@e3_sparse_st_c1_100000_conventional_length_mcse\endcsname{\ensuremath{3.065\times10^{-9}}}
\expandafter\def\csname simnum@e3_sparse_st_c1_100000_conventional_failure_rate\endcsname{0.000}
\expandafter\def\csname simnum@e3_sparse_st_c1_100000_conventional_coverage_given_valid\endcsname{0.849}
\expandafter\def\csname simnum@e3_sparse_st_c1_100000_oracle_path_coverage\endcsname{0.957}
\expandafter\def\csname simnum@e3_sparse_st_c1_100000_oracle_path_coverage_mcse\endcsname{0.005}
\expandafter\def\csname simnum@e3_sparse_st_c1_100000_oracle_path_lower_tail_miss\endcsname{0.0205}
\expandafter\def\csname simnum@e3_sparse_st_c1_100000_oracle_path_upper_tail_miss\endcsname{0.0230}
\expandafter\def\csname simnum@e3_sparse_st_c1_100000_oracle_path_average_length\endcsname{\ensuremath{1.147\times10^{-5}}}
\expandafter\def\csname simnum@e3_sparse_st_c1_100000_oracle_path_median_length\endcsname{\ensuremath{1.147\times10^{-5}}}
\expandafter\def\csname simnum@e3_sparse_st_c1_100000_oracle_path_length_mcse\endcsname{0}
\expandafter\def\csname simnum@e3_sparse_st_c1_100000_oracle_path_failure_rate\endcsname{0.000}
\expandafter\def\csname simnum@e3_sparse_st_c1_100000_oracle_path_coverage_given_valid\endcsname{0.957}
\expandafter\def\csname simnum@e3_sparse_st_c1_100000_feasible_path_coverage\endcsname{0.954}
\expandafter\def\csname simnum@e3_sparse_st_c1_100000_feasible_path_coverage_mcse\endcsname{0.005}
\expandafter\def\csname simnum@e3_sparse_st_c1_100000_feasible_path_lower_tail_miss\endcsname{0.0215}
\expandafter\def\csname simnum@e3_sparse_st_c1_100000_feasible_path_upper_tail_miss\endcsname{0.0250}
\expandafter\def\csname simnum@e3_sparse_st_c1_100000_feasible_path_average_length\endcsname{\ensuremath{1.144\times10^{-5}}}
\expandafter\def\csname simnum@e3_sparse_st_c1_100000_feasible_path_median_length\endcsname{\ensuremath{1.145\times10^{-5}}}
\expandafter\def\csname simnum@e3_sparse_st_c1_100000_feasible_path_length_mcse\endcsname{\ensuremath{3.536\times10^{-9}}}
\expandafter\def\csname simnum@e3_sparse_st_c1_100000_feasible_path_failure_rate\endcsname{0.000}
\expandafter\def\csname simnum@e3_sparse_st_c1_100000_feasible_path_coverage_given_valid\endcsname{0.954}
\expandafter\def\csname simnum@e3_sparse_st_c1_100000_pathvar_gaussian_coverage\endcsname{0.955}
\expandafter\def\csname simnum@e3_sparse_st_c1_100000_pathvar_gaussian_coverage_mcse\endcsname{0.005}
\expandafter\def\csname simnum@e3_sparse_st_c1_100000_pathvar_gaussian_lower_tail_miss\endcsname{0.0260}
\expandafter\def\csname simnum@e3_sparse_st_c1_100000_pathvar_gaussian_upper_tail_miss\endcsname{0.0195}
\expandafter\def\csname simnum@e3_sparse_st_c1_100000_pathvar_gaussian_average_length\endcsname{\ensuremath{1.151\times10^{-5}}}
\expandafter\def\csname simnum@e3_sparse_st_c1_100000_pathvar_gaussian_median_length\endcsname{\ensuremath{1.151\times10^{-5}}}
\expandafter\def\csname simnum@e3_sparse_st_c1_100000_pathvar_gaussian_length_mcse\endcsname{\ensuremath{2.76\times10^{-9}}}
\expandafter\def\csname simnum@e3_sparse_st_c1_100000_pathvar_gaussian_failure_rate\endcsname{0.000}
\expandafter\def\csname simnum@e3_sparse_st_c1_100000_pathvar_gaussian_coverage_given_valid\endcsname{0.955}
\expandafter\def\csname simnum@e3_sparse_st_c1_100000_wf_pathshape_coverage\endcsname{0.848}
\expandafter\def\csname simnum@e3_sparse_st_c1_100000_wf_pathshape_coverage_mcse\endcsname{0.008}
\expandafter\def\csname simnum@e3_sparse_st_c1_100000_wf_pathshape_lower_tail_miss\endcsname{0.0775}
\expandafter\def\csname simnum@e3_sparse_st_c1_100000_wf_pathshape_upper_tail_miss\endcsname{0.0745}
\expandafter\def\csname simnum@e3_sparse_st_c1_100000_wf_pathshape_average_length\endcsname{\ensuremath{8.449\times10^{-6}}}
\expandafter\def\csname simnum@e3_sparse_st_c1_100000_wf_pathshape_median_length\endcsname{\ensuremath{8.461\times10^{-6}}}
\expandafter\def\csname simnum@e3_sparse_st_c1_100000_wf_pathshape_length_mcse\endcsname{\ensuremath{3.447\times10^{-9}}}
\expandafter\def\csname simnum@e3_sparse_st_c1_100000_wf_pathshape_failure_rate\endcsname{0.000}
\expandafter\def\csname simnum@e3_sparse_st_c1_100000_wf_pathshape_coverage_given_valid\endcsname{0.848}
\expandafter\def\csname simnum@e3_sparse_st_c1_100000_oracle_gaussian_coverage\endcsname{0.953}
\expandafter\def\csname simnum@e3_sparse_st_c1_100000_oracle_gaussian_coverage_mcse\endcsname{0.005}
\expandafter\def\csname simnum@e3_sparse_st_c1_100000_oracle_gaussian_lower_tail_miss\endcsname{0.0270}
\expandafter\def\csname simnum@e3_sparse_st_c1_100000_oracle_gaussian_upper_tail_miss\endcsname{0.0200}
\expandafter\def\csname simnum@e3_sparse_st_c1_100000_oracle_gaussian_average_length\endcsname{\ensuremath{1.151\times10^{-5}}}
\expandafter\def\csname simnum@e3_sparse_st_c1_100000_oracle_gaussian_median_length\endcsname{\ensuremath{1.151\times10^{-5}}}
\expandafter\def\csname simnum@e3_sparse_st_c1_100000_oracle_gaussian_length_mcse\endcsname{0}
\expandafter\def\csname simnum@e3_sparse_st_c1_100000_oracle_gaussian_failure_rate\endcsname{0.000}
\expandafter\def\csname simnum@e3_sparse_st_c1_100000_oracle_gaussian_coverage_given_valid\endcsname{0.953}
\expandafter\def\csname simnum@e3_sparse_st_c1_100000_bonferroni_coverage\endcsname{1.000}
\expandafter\def\csname simnum@e3_sparse_st_c1_100000_bonferroni_coverage_mcse\endcsname{0.000}
\expandafter\def\csname simnum@e3_sparse_st_c1_100000_bonferroni_lower_tail_miss\endcsname{0.0000}
\expandafter\def\csname simnum@e3_sparse_st_c1_100000_bonferroni_upper_tail_miss\endcsname{0.0000}
\expandafter\def\csname simnum@e3_sparse_st_c1_100000_bonferroni_average_length\endcsname{4.01}
\expandafter\def\csname simnum@e3_sparse_st_c1_100000_bonferroni_median_length\endcsname{4.009}
\expandafter\def\csname simnum@e3_sparse_st_c1_100000_bonferroni_length_mcse\endcsname{0.0005346}
\expandafter\def\csname simnum@e3_sparse_st_c1_100000_bonferroni_failure_rate\endcsname{0.000}
\expandafter\def\csname simnum@e3_sparse_st_c1_100000_bonferroni_coverage_given_valid\endcsname{1.000}
\expandafter\def\csname simnum@e3_sparse_st_c1_100000_single1_coverage\endcsname{0.979}
\expandafter\def\csname simnum@e3_sparse_st_c1_100000_single1_coverage_mcse\endcsname{0.003}
\expandafter\def\csname simnum@e3_sparse_st_c1_100000_single1_lower_tail_miss\endcsname{0.0070}
\expandafter\def\csname simnum@e3_sparse_st_c1_100000_single1_upper_tail_miss\endcsname{0.0140}
\expandafter\def\csname simnum@e3_sparse_st_c1_100000_single1_average_length\endcsname{2.005}
\expandafter\def\csname simnum@e3_sparse_st_c1_100000_single1_median_length\endcsname{2.005}
\expandafter\def\csname simnum@e3_sparse_st_c1_100000_single1_length_mcse\endcsname{0.0002673}
\expandafter\def\csname simnum@e3_sparse_st_c1_100000_single1_failure_rate\endcsname{0.000}
\expandafter\def\csname simnum@e3_sparse_st_c1_100000_single1_coverage_given_valid\endcsname{0.979}
\expandafter\def\csname simnum@e3_sparse_st_c1_100000_single2_coverage\endcsname{0.979}
\expandafter\def\csname simnum@e3_sparse_st_c1_100000_single2_coverage_mcse\endcsname{0.003}
\expandafter\def\csname simnum@e3_sparse_st_c1_100000_single2_lower_tail_miss\endcsname{0.0070}
\expandafter\def\csname simnum@e3_sparse_st_c1_100000_single2_upper_tail_miss\endcsname{0.0140}
\expandafter\def\csname simnum@e3_sparse_st_c1_100000_single2_average_length\endcsname{2.005}
\expandafter\def\csname simnum@e3_sparse_st_c1_100000_single2_median_length\endcsname{2.005}
\expandafter\def\csname simnum@e3_sparse_st_c1_100000_single2_length_mcse\endcsname{0.0002673}
\expandafter\def\csname simnum@e3_sparse_st_c1_100000_single2_failure_rate\endcsname{0.000}
\expandafter\def\csname simnum@e3_sparse_st_c1_100000_single2_coverage_given_valid\endcsname{0.979}

\newcommand{\simaudit}[1]{\csname simaudit@#1\endcsname}
\expandafter\def\csname simaudit@e1_elapsed_seconds\endcsname{96.41}
\expandafter\def\csname simaudit@e1_reference_seconds\endcsname{1.345}
\expandafter\def\csname simaudit@e1_regeneration_seconds\endcsname{2.86}
\expandafter\def\csname simaudit@e4_elapsed_seconds\endcsname{77.45}
\expandafter\def\csname simaudit@e4_reference_seconds\endcsname{3.93}
\expandafter\def\csname simaudit@e4_regeneration_seconds\endcsname{8.908}
\expandafter\def\csname simaudit@e4_rho0_100_oracle-minus-gaussian_reference_covered_difference\endcsname{-0.0003333}
\expandafter\def\csname simaudit@e4_rho0_100_oracle-minus-gaussian_reference_covered_paired_mcse\endcsname{0.002887}
\expandafter\def\csname simaudit@e4_rho0_100_oracle-minus-gaussian_reference_lower_miss_difference\endcsname{0.01267}
\expandafter\def\csname simaudit@e4_rho0_100_oracle-minus-gaussian_reference_lower_miss_paired_mcse\endcsname{0.002042}
\expandafter\def\csname simaudit@e4_rho0_100_oracle-minus-gaussian_reference_upper_miss_difference\endcsname{-0.01233}
\expandafter\def\csname simaudit@e4_rho0_100_oracle-minus-gaussian_reference_upper_miss_paired_mcse\endcsname{0.002015}
\expandafter\def\csname simaudit@e4_rho0_100_oracle-minus-gaussian_reference_length_difference\endcsname{0.003971}
\expandafter\def\csname simaudit@e4_rho0_100_oracle-minus-gaussian_reference_length_paired_mcse\endcsname{\ensuremath{2.422\times10^{-19}}}
\expandafter\def\csname simaudit@e4_rho0_100_oracle-over-gaussian_reference_length_ratio_difference\endcsname{1.027}
\expandafter\def\csname simaudit@e4_rho0_100_oracle-over-gaussian_reference_length_ratio_paired_mcse\endcsname{\ensuremath{2.408\times10^{-18}}}
\expandafter\def\csname simaudit@e4_rho0_200_oracle-minus-gaussian_reference_covered_difference\endcsname{0.007}
\expandafter\def\csname simaudit@e4_rho0_200_oracle-minus-gaussian_reference_covered_paired_mcse\endcsname{0.003446}
\expandafter\def\csname simaudit@e4_rho0_200_oracle-minus-gaussian_reference_lower_miss_difference\endcsname{0.01433}
\expandafter\def\csname simaudit@e4_rho0_200_oracle-minus-gaussian_reference_lower_miss_paired_mcse\endcsname{0.00217}
\expandafter\def\csname simaudit@e4_rho0_200_oracle-minus-gaussian_reference_upper_miss_difference\endcsname{-0.02133}
\expandafter\def\csname simaudit@e4_rho0_200_oracle-minus-gaussian_reference_upper_miss_paired_mcse\endcsname{0.002639}
\expandafter\def\csname simaudit@e4_rho0_200_oracle-minus-gaussian_reference_length_difference\endcsname{0.001986}
\expandafter\def\csname simaudit@e4_rho0_200_oracle-minus-gaussian_reference_length_paired_mcse\endcsname{\ensuremath{1.207\times10^{-19}}}
\expandafter\def\csname simaudit@e4_rho0_200_oracle-over-gaussian_reference_length_ratio_difference\endcsname{1.027}
\expandafter\def\csname simaudit@e4_rho0_200_oracle-over-gaussian_reference_length_ratio_paired_mcse\endcsname{\ensuremath{2.393\times10^{-18}}}
\expandafter\def\csname simaudit@e4_rho0_500_oracle-minus-gaussian_reference_covered_difference\endcsname{0.004333}
\expandafter\def\csname simaudit@e4_rho0_500_oracle-minus-gaussian_reference_covered_paired_mcse\endcsname{0.002808}
\expandafter\def\csname simaudit@e4_rho0_500_oracle-minus-gaussian_reference_lower_miss_difference\endcsname{0.009667}
\expandafter\def\csname simaudit@e4_rho0_500_oracle-minus-gaussian_reference_lower_miss_paired_mcse\endcsname{0.001787}
\expandafter\def\csname simaudit@e4_rho0_500_oracle-minus-gaussian_reference_upper_miss_difference\endcsname{-0.014}
\expandafter\def\csname simaudit@e4_rho0_500_oracle-minus-gaussian_reference_upper_miss_paired_mcse\endcsname{0.002145}
\expandafter\def\csname simaudit@e4_rho0_500_oracle-minus-gaussian_reference_length_difference\endcsname{0.0007942}
\expandafter\def\csname simaudit@e4_rho0_500_oracle-minus-gaussian_reference_length_paired_mcse\endcsname{\ensuremath{3.89\times10^{-20}}}
\expandafter\def\csname simaudit@e4_rho0_500_oracle-over-gaussian_reference_length_ratio_difference\endcsname{1.027}
\expandafter\def\csname simaudit@e4_rho0_500_oracle-over-gaussian_reference_length_ratio_paired_mcse\endcsname{\ensuremath{3.689\times10^{-18}}}
\expandafter\def\csname simaudit@e4_rho0_1000_oracle-minus-gaussian_reference_covered_difference\endcsname{0.001}
\expandafter\def\csname simaudit@e4_rho0_1000_oracle-minus-gaussian_reference_covered_paired_mcse\endcsname{0.003}
\expandafter\def\csname simaudit@e4_rho0_1000_oracle-minus-gaussian_reference_lower_miss_difference\endcsname{0.013}
\expandafter\def\csname simaudit@e4_rho0_1000_oracle-minus-gaussian_reference_lower_miss_paired_mcse\endcsname{0.002068}
\expandafter\def\csname simaudit@e4_rho0_1000_oracle-minus-gaussian_reference_upper_miss_difference\endcsname{-0.014}
\expandafter\def\csname simaudit@e4_rho0_1000_oracle-minus-gaussian_reference_upper_miss_paired_mcse\endcsname{0.002145}
\expandafter\def\csname simaudit@e4_rho0_1000_oracle-minus-gaussian_reference_length_difference\endcsname{0.0003971}
\expandafter\def\csname simaudit@e4_rho0_1000_oracle-minus-gaussian_reference_length_paired_mcse\endcsname{\ensuremath{1.882\times10^{-20}}}
\expandafter\def\csname simaudit@e4_rho0_1000_oracle-over-gaussian_reference_length_ratio_difference\endcsname{1.027}
\expandafter\def\csname simaudit@e4_rho0_1000_oracle-over-gaussian_reference_length_ratio_paired_mcse\endcsname{\ensuremath{3.698\times10^{-18}}}
\expandafter\def\csname simaudit@e4_rho0_2000_oracle-minus-gaussian_reference_covered_difference\endcsname{0.003333}
\expandafter\def\csname simaudit@e4_rho0_2000_oracle-minus-gaussian_reference_covered_paired_mcse\endcsname{0.003127}
\expandafter\def\csname simaudit@e4_rho0_2000_oracle-minus-gaussian_reference_lower_miss_difference\endcsname{0.013}
\expandafter\def\csname simaudit@e4_rho0_2000_oracle-minus-gaussian_reference_lower_miss_paired_mcse\endcsname{0.002068}
\expandafter\def\csname simaudit@e4_rho0_2000_oracle-minus-gaussian_reference_upper_miss_difference\endcsname{-0.01633}
\expandafter\def\csname simaudit@e4_rho0_2000_oracle-minus-gaussian_reference_upper_miss_paired_mcse\endcsname{0.002315}
\expandafter\def\csname simaudit@e4_rho0_2000_oracle-minus-gaussian_reference_length_difference\endcsname{0.0001986}
\expandafter\def\csname simaudit@e4_rho0_2000_oracle-minus-gaussian_reference_length_paired_mcse\endcsname{\ensuremath{9.485\times10^{-21}}}
\expandafter\def\csname simaudit@e4_rho0_2000_oracle-over-gaussian_reference_length_ratio_difference\endcsname{1.027}
\expandafter\def\csname simaudit@e4_rho0_2000_oracle-over-gaussian_reference_length_ratio_paired_mcse\endcsname{\ensuremath{3.711\times10^{-18}}}
\expandafter\def\csname simaudit@e4_rho0_5000_oracle-minus-gaussian_reference_covered_difference\endcsname{0.004333}
\expandafter\def\csname simaudit@e4_rho0_5000_oracle-minus-gaussian_reference_covered_paired_mcse\endcsname{0.002999}
\expandafter\def\csname simaudit@e4_rho0_5000_oracle-minus-gaussian_reference_lower_miss_difference\endcsname{0.01133}
\expandafter\def\csname simaudit@e4_rho0_5000_oracle-minus-gaussian_reference_lower_miss_paired_mcse\endcsname{0.001933}
\expandafter\def\csname simaudit@e4_rho0_5000_oracle-minus-gaussian_reference_upper_miss_difference\endcsname{-0.01567}
\expandafter\def\csname simaudit@e4_rho0_5000_oracle-minus-gaussian_reference_upper_miss_paired_mcse\endcsname{0.002268}
\expandafter\def\csname simaudit@e4_rho0_5000_oracle-minus-gaussian_reference_length_difference\endcsname{\ensuremath{7.942\times10^{-5}}}
\expandafter\def\csname simaudit@e4_rho0_5000_oracle-minus-gaussian_reference_length_paired_mcse\endcsname{\ensuremath{3.586\times10^{-21}}}
\expandafter\def\csname simaudit@e4_rho0_5000_oracle-over-gaussian_reference_length_ratio_difference\endcsname{1.027}
\expandafter\def\csname simaudit@e4_rho0_5000_oracle-over-gaussian_reference_length_ratio_paired_mcse\endcsname{\ensuremath{3.425\times10^{-18}}}
\expandafter\def\csname simaudit@e4_rho06_100_oracle-minus-gaussian_reference_covered_difference\endcsname{-0.0003333}
\expandafter\def\csname simaudit@e4_rho06_100_oracle-minus-gaussian_reference_covered_paired_mcse\endcsname{0.002561}
\expandafter\def\csname simaudit@e4_rho06_100_oracle-minus-gaussian_reference_lower_miss_difference\endcsname{0.01}
\expandafter\def\csname simaudit@e4_rho06_100_oracle-minus-gaussian_reference_lower_miss_paired_mcse\endcsname{0.001817}
\expandafter\def\csname simaudit@e4_rho06_100_oracle-minus-gaussian_reference_upper_miss_difference\endcsname{-0.009667}
\expandafter\def\csname simaudit@e4_rho06_100_oracle-minus-gaussian_reference_upper_miss_paired_mcse\endcsname{0.001787}
\expandafter\def\csname simaudit@e4_rho06_100_oracle-minus-gaussian_reference_length_difference\endcsname{0.004528}
\expandafter\def\csname simaudit@e4_rho06_100_oracle-minus-gaussian_reference_length_paired_mcse\endcsname{\ensuremath{2.253\times10^{-19}}}
\expandafter\def\csname simaudit@e4_rho06_100_oracle-over-gaussian_reference_length_ratio_difference\endcsname{1.029}
\expandafter\def\csname simaudit@e4_rho06_100_oracle-over-gaussian_reference_length_ratio_paired_mcse\endcsname{\ensuremath{4.468\times10^{-18}}}
\expandafter\def\csname simaudit@e4_rho06_200_oracle-minus-gaussian_reference_covered_difference\endcsname{0.003667}
\expandafter\def\csname simaudit@e4_rho06_200_oracle-minus-gaussian_reference_covered_paired_mcse\endcsname{0.003249}
\expandafter\def\csname simaudit@e4_rho06_200_oracle-minus-gaussian_reference_lower_miss_difference\endcsname{0.014}
\expandafter\def\csname simaudit@e4_rho06_200_oracle-minus-gaussian_reference_lower_miss_paired_mcse\endcsname{0.002145}
\expandafter\def\csname simaudit@e4_rho06_200_oracle-minus-gaussian_reference_upper_miss_difference\endcsname{-0.01767}
\expandafter\def\csname simaudit@e4_rho06_200_oracle-minus-gaussian_reference_upper_miss_paired_mcse\endcsname{0.002406}
\expandafter\def\csname simaudit@e4_rho06_200_oracle-minus-gaussian_reference_length_difference\endcsname{0.002264}
\expandafter\def\csname simaudit@e4_rho06_200_oracle-minus-gaussian_reference_length_paired_mcse\endcsname{\ensuremath{1.192\times10^{-19}}}
\expandafter\def\csname simaudit@e4_rho06_200_oracle-over-gaussian_reference_length_ratio_difference\endcsname{1.029}
\expandafter\def\csname simaudit@e4_rho06_200_oracle-over-gaussian_reference_length_ratio_paired_mcse\endcsname{\ensuremath{4.525\times10^{-18}}}
\expandafter\def\csname simaudit@e4_rho06_500_oracle-minus-gaussian_reference_covered_difference\endcsname{0.0006667}
\expandafter\def\csname simaudit@e4_rho06_500_oracle-minus-gaussian_reference_covered_paired_mcse\endcsname{0.003056}
\expandafter\def\csname simaudit@e4_rho06_500_oracle-minus-gaussian_reference_lower_miss_difference\endcsname{0.01367}
\expandafter\def\csname simaudit@e4_rho06_500_oracle-minus-gaussian_reference_lower_miss_paired_mcse\endcsname{0.00212}
\expandafter\def\csname simaudit@e4_rho06_500_oracle-minus-gaussian_reference_upper_miss_difference\endcsname{-0.01433}
\expandafter\def\csname simaudit@e4_rho06_500_oracle-minus-gaussian_reference_upper_miss_paired_mcse\endcsname{0.00217}
\expandafter\def\csname simaudit@e4_rho06_500_oracle-minus-gaussian_reference_length_difference\endcsname{0.0009056}
\expandafter\def\csname simaudit@e4_rho06_500_oracle-minus-gaussian_reference_length_paired_mcse\endcsname{\ensuremath{5.3\times10^{-20}}}
\expandafter\def\csname simaudit@e4_rho06_500_oracle-over-gaussian_reference_length_ratio_difference\endcsname{1.029}
\expandafter\def\csname simaudit@e4_rho06_500_oracle-over-gaussian_reference_length_ratio_paired_mcse\endcsname{\ensuremath{1.928\times10^{-18}}}
\expandafter\def\csname simaudit@e4_rho06_1000_oracle-minus-gaussian_reference_covered_difference\endcsname{-0.001333}
\expandafter\def\csname simaudit@e4_rho06_1000_oracle-minus-gaussian_reference_covered_paired_mcse\endcsname{0.002829}
\expandafter\def\csname simaudit@e4_rho06_1000_oracle-minus-gaussian_reference_lower_miss_difference\endcsname{0.01267}
\expandafter\def\csname simaudit@e4_rho06_1000_oracle-minus-gaussian_reference_lower_miss_paired_mcse\endcsname{0.002042}
\expandafter\def\csname simaudit@e4_rho06_1000_oracle-minus-gaussian_reference_upper_miss_difference\endcsname{-0.01133}
\expandafter\def\csname simaudit@e4_rho06_1000_oracle-minus-gaussian_reference_upper_miss_paired_mcse\endcsname{0.001933}
\expandafter\def\csname simaudit@e4_rho06_1000_oracle-minus-gaussian_reference_length_difference\endcsname{0.0004528}
\expandafter\def\csname simaudit@e4_rho06_1000_oracle-minus-gaussian_reference_length_paired_mcse\endcsname{\ensuremath{2.641\times10^{-20}}}
\expandafter\def\csname simaudit@e4_rho06_1000_oracle-over-gaussian_reference_length_ratio_difference\endcsname{1.029}
\expandafter\def\csname simaudit@e4_rho06_1000_oracle-over-gaussian_reference_length_ratio_paired_mcse\endcsname{\ensuremath{1.918\times10^{-18}}}
\expandafter\def\csname simaudit@e4_rho06_2000_oracle-minus-gaussian_reference_covered_difference\endcsname{-0.002}
\expandafter\def\csname simaudit@e4_rho06_2000_oracle-minus-gaussian_reference_covered_paired_mcse\endcsname{0.003232}
\expandafter\def\csname simaudit@e4_rho06_2000_oracle-minus-gaussian_reference_lower_miss_difference\endcsname{0.01667}
\expandafter\def\csname simaudit@e4_rho06_2000_oracle-minus-gaussian_reference_lower_miss_paired_mcse\endcsname{0.002338}
\expandafter\def\csname simaudit@e4_rho06_2000_oracle-minus-gaussian_reference_upper_miss_difference\endcsname{-0.01467}
\expandafter\def\csname simaudit@e4_rho06_2000_oracle-minus-gaussian_reference_upper_miss_paired_mcse\endcsname{0.002195}
\expandafter\def\csname simaudit@e4_rho06_2000_oracle-minus-gaussian_reference_length_difference\endcsname{0.0002264}
\expandafter\def\csname simaudit@e4_rho06_2000_oracle-minus-gaussian_reference_length_paired_mcse\endcsname{\ensuremath{1.35\times10^{-20}}}
\expandafter\def\csname simaudit@e4_rho06_2000_oracle-over-gaussian_reference_length_ratio_difference\endcsname{1.029}
\expandafter\def\csname simaudit@e4_rho06_2000_oracle-over-gaussian_reference_length_ratio_paired_mcse\endcsname{\ensuremath{1.981\times10^{-18}}}
\expandafter\def\csname simaudit@e4_rho06_5000_oracle-minus-gaussian_reference_covered_difference\endcsname{-0.006}
\expandafter\def\csname simaudit@e4_rho06_5000_oracle-minus-gaussian_reference_covered_paired_mcse\endcsname{0.003463}
\expandafter\def\csname simaudit@e4_rho06_5000_oracle-minus-gaussian_reference_lower_miss_difference\endcsname{0.021}
\expandafter\def\csname simaudit@e4_rho06_5000_oracle-minus-gaussian_reference_lower_miss_paired_mcse\endcsname{0.002618}
\expandafter\def\csname simaudit@e4_rho06_5000_oracle-minus-gaussian_reference_upper_miss_difference\endcsname{-0.015}
\expandafter\def\csname simaudit@e4_rho06_5000_oracle-minus-gaussian_reference_upper_miss_paired_mcse\endcsname{0.00222}
\expandafter\def\csname simaudit@e4_rho06_5000_oracle-minus-gaussian_reference_length_difference\endcsname{\ensuremath{9.056\times10^{-5}}}
\expandafter\def\csname simaudit@e4_rho06_5000_oracle-minus-gaussian_reference_length_paired_mcse\endcsname{\ensuremath{4.133\times10^{-21}}}
\expandafter\def\csname simaudit@e4_rho06_5000_oracle-over-gaussian_reference_length_ratio_difference\endcsname{1.029}
\expandafter\def\csname simaudit@e4_rho06_5000_oracle-over-gaussian_reference_length_ratio_paired_mcse\endcsname{\ensuremath{2.108\times10^{-18}}}
\expandafter\def\csname simaudit@e2_elapsed_seconds\endcsname{602.6}
\expandafter\def\csname simaudit@e2_reference_seconds\endcsname{\ensuremath{7.917\times10^{-6}}}
\expandafter\def\csname simaudit@e2_regeneration_seconds\endcsname{16.3}
\expandafter\def\csname simaudit@e2_alpha025_c1_100_sd_z_gap_feasible\endcsname{1.013}
\expandafter\def\csname simaudit@e2_alpha025_c1_100_sd_N_error\endcsname{3.284}
\expandafter\def\csname simaudit@e2_alpha025_c1_200_sd_z_gap_feasible\endcsname{0.9885}
\expandafter\def\csname simaudit@e2_alpha025_c1_200_sd_N_error\endcsname{3.927}
\expandafter\def\csname simaudit@e2_alpha025_c1_500_sd_z_gap_feasible\endcsname{0.9598}
\expandafter\def\csname simaudit@e2_alpha025_c1_500_sd_N_error\endcsname{4.928}
\expandafter\def\csname simaudit@e2_alpha025_c1_1000_sd_z_gap_feasible\endcsname{0.961}
\expandafter\def\csname simaudit@e2_alpha025_c1_1000_sd_N_error\endcsname{5.93}
\expandafter\def\csname simaudit@e2_alpha025_c1_2000_sd_z_gap_feasible\endcsname{0.9715}
\expandafter\def\csname simaudit@e2_alpha025_c1_2000_sd_N_error\endcsname{7.138}
\expandafter\def\csname simaudit@e2_alpha025_c1_5000_sd_z_gap_feasible\endcsname{0.9811}
\expandafter\def\csname simaudit@e2_alpha025_c1_5000_sd_N_error\endcsname{9.092}
\expandafter\def\csname simaudit@e2_alpha050_c05_100_sd_z_gap_feasible\endcsname{1.113}
\expandafter\def\csname simaudit@e2_alpha050_c05_100_sd_N_error\endcsname{0.5632}
\expandafter\def\csname simaudit@e2_alpha050_c05_200_sd_z_gap_feasible\endcsname{1.053}
\expandafter\def\csname simaudit@e2_alpha050_c05_200_sd_N_error\endcsname{0.5563}
\expandafter\def\csname simaudit@e2_alpha050_c05_500_sd_z_gap_feasible\endcsname{1.019}
\expandafter\def\csname simaudit@e2_alpha050_c05_500_sd_N_error\endcsname{0.5521}
\expandafter\def\csname simaudit@e2_alpha050_c05_1000_sd_z_gap_feasible\endcsname{1.007}
\expandafter\def\csname simaudit@e2_alpha050_c05_1000_sd_N_error\endcsname{0.5503}
\expandafter\def\csname simaudit@e2_alpha050_c05_2000_sd_z_gap_feasible\endcsname{0.9967}
\expandafter\def\csname simaudit@e2_alpha050_c05_2000_sd_N_error\endcsname{0.5482}
\expandafter\def\csname simaudit@e2_alpha050_c05_5000_sd_z_gap_feasible\endcsname{1}
\expandafter\def\csname simaudit@e2_alpha050_c05_5000_sd_N_error\endcsname{0.5515}
\expandafter\def\csname simaudit@e2_alpha050_c1_100_sd_z_gap_feasible\endcsname{1.077}
\expandafter\def\csname simaudit@e2_alpha050_c1_100_sd_N_error\endcsname{1.094}
\expandafter\def\csname simaudit@e2_alpha050_c1_200_sd_z_gap_feasible\endcsname{1.035}
\expandafter\def\csname simaudit@e2_alpha050_c1_200_sd_N_error\endcsname{1.096}
\expandafter\def\csname simaudit@e2_alpha050_c1_500_sd_z_gap_feasible\endcsname{1.012}
\expandafter\def\csname simaudit@e2_alpha050_c1_500_sd_N_error\endcsname{1.097}
\expandafter\def\csname simaudit@e2_alpha050_c1_1000_sd_z_gap_feasible\endcsname{1.01}
\expandafter\def\csname simaudit@e2_alpha050_c1_1000_sd_N_error\endcsname{1.103}
\expandafter\def\csname simaudit@e2_alpha050_c1_2000_sd_z_gap_feasible\endcsname{1.001}
\expandafter\def\csname simaudit@e2_alpha050_c1_2000_sd_N_error\endcsname{1.103}
\expandafter\def\csname simaudit@e2_alpha050_c1_5000_sd_z_gap_feasible\endcsname{0.9943}
\expandafter\def\csname simaudit@e2_alpha050_c1_5000_sd_N_error\endcsname{1.096}
\expandafter\def\csname simaudit@e2_alpha050_c2_100_sd_z_gap_feasible\endcsname{1.071}
\expandafter\def\csname simaudit@e2_alpha050_c2_100_sd_N_error\endcsname{2.172}
\expandafter\def\csname simaudit@e2_alpha050_c2_200_sd_z_gap_feasible\endcsname{1.009}
\expandafter\def\csname simaudit@e2_alpha050_c2_200_sd_N_error\endcsname{2.134}
\expandafter\def\csname simaudit@e2_alpha050_c2_500_sd_z_gap_feasible\endcsname{1.01}
\expandafter\def\csname simaudit@e2_alpha050_c2_500_sd_N_error\endcsname{2.194}
\expandafter\def\csname simaudit@e2_alpha050_c2_1000_sd_z_gap_feasible\endcsname{0.9877}
\expandafter\def\csname simaudit@e2_alpha050_c2_1000_sd_N_error\endcsname{2.165}
\expandafter\def\csname simaudit@e2_alpha050_c2_2000_sd_z_gap_feasible\endcsname{0.9979}
\expandafter\def\csname simaudit@e2_alpha050_c2_2000_sd_N_error\endcsname{2.194}
\expandafter\def\csname simaudit@e2_alpha050_c2_5000_sd_z_gap_feasible\endcsname{0.99}
\expandafter\def\csname simaudit@e2_alpha050_c2_5000_sd_N_error\endcsname{2.184}
\expandafter\def\csname simaudit@e2_alpha075_c1_100_sd_z_gap_feasible\endcsname{1.112}
\expandafter\def\csname simaudit@e2_alpha075_c1_100_sd_N_error\endcsname{0.3571}
\expandafter\def\csname simaudit@e2_alpha075_c1_200_sd_z_gap_feasible\endcsname{1.064}
\expandafter\def\csname simaudit@e2_alpha075_c1_200_sd_N_error\endcsname{0.2998}
\expandafter\def\csname simaudit@e2_alpha075_c1_500_sd_z_gap_feasible\endcsname{1.02}
\expandafter\def\csname simaudit@e2_alpha075_c1_500_sd_N_error\endcsname{0.2341}
\expandafter\def\csname simaudit@e2_alpha075_c1_1000_sd_z_gap_feasible\endcsname{1.009}
\expandafter\def\csname simaudit@e2_alpha075_c1_1000_sd_N_error\endcsname{0.1964}
\expandafter\def\csname simaudit@e2_alpha075_c1_2000_sd_z_gap_feasible\endcsname{0.9964}
\expandafter\def\csname simaudit@e2_alpha075_c1_2000_sd_N_error\endcsname{0.164}
\expandafter\def\csname simaudit@e2_alpha075_c1_5000_sd_z_gap_feasible\endcsname{1.013}
\expandafter\def\csname simaudit@e2_alpha075_c1_5000_sd_N_error\endcsname{0.1329}
\expandafter\def\csname simaudit@e2_alpha100_c1_100_sd_z_gap_feasible\endcsname{1.108}
\expandafter\def\csname simaudit@e2_alpha100_c1_100_sd_N_error\endcsname{0.1129}
\expandafter\def\csname simaudit@e2_alpha100_c1_200_sd_z_gap_feasible\endcsname{1.061}
\expandafter\def\csname simaudit@e2_alpha100_c1_200_sd_N_error\endcsname{0.07908}
\expandafter\def\csname simaudit@e2_alpha100_c1_500_sd_z_gap_feasible\endcsname{1.022}
\expandafter\def\csname simaudit@e2_alpha100_c1_500_sd_N_error\endcsname{0.04958}
\expandafter\def\csname simaudit@e2_alpha100_c1_1000_sd_z_gap_feasible\endcsname{1.017}
\expandafter\def\csname simaudit@e2_alpha100_c1_1000_sd_N_error\endcsname{0.03526}
\expandafter\def\csname simaudit@e2_alpha100_c1_2000_sd_z_gap_feasible\endcsname{1.017}
\expandafter\def\csname simaudit@e2_alpha100_c1_2000_sd_N_error\endcsname{0.02503}
\expandafter\def\csname simaudit@e2_alpha100_c1_5000_sd_z_gap_feasible\endcsname{0.9974}
\expandafter\def\csname simaudit@e2_alpha100_c1_5000_sd_N_error\endcsname{0.01556}
\expandafter\def\csname simaudit@e2_alpha025_c1_100_ridge-minus-within_covered_difference\endcsname{0.016}
\expandafter\def\csname simaudit@e2_alpha025_c1_100_ridge-minus-within_covered_paired_mcse\endcsname{0.002386}
\expandafter\def\csname simaudit@e2_alpha025_c1_100_ridge-minus-within_lower_miss_difference\endcsname{-0.01467}
\expandafter\def\csname simaudit@e2_alpha025_c1_100_ridge-minus-within_lower_miss_paired_mcse\endcsname{0.002195}
\expandafter\def\csname simaudit@e2_alpha025_c1_100_ridge-minus-within_upper_miss_difference\endcsname{-0.001333}
\expandafter\def\csname simaudit@e2_alpha025_c1_100_ridge-minus-within_upper_miss_paired_mcse\endcsname{0.0009427}
\expandafter\def\csname simaudit@e2_alpha025_c1_100_ridge-minus-within_length_difference\endcsname{0.006042}
\expandafter\def\csname simaudit@e2_alpha025_c1_100_ridge-minus-within_length_paired_mcse\endcsname{\ensuremath{6.935\times10^{-5}}}
\expandafter\def\csname simaudit@e2_alpha025_c1_100_ridge-over-within_length_ratio_difference\endcsname{1.05}
\expandafter\def\csname simaudit@e2_alpha025_c1_100_ridge-over-within_length_ratio_paired_mcse\endcsname{0.0005683}
\expandafter\def\csname simaudit@e2_alpha025_c1_200_ridge-minus-within_covered_difference\endcsname{0.01167}
\expandafter\def\csname simaudit@e2_alpha025_c1_200_ridge-minus-within_covered_paired_mcse\endcsname{0.001961}
\expandafter\def\csname simaudit@e2_alpha025_c1_200_ridge-minus-within_lower_miss_difference\endcsname{-0.009333}
\expandafter\def\csname simaudit@e2_alpha025_c1_200_ridge-minus-within_lower_miss_paired_mcse\endcsname{0.001756}
\expandafter\def\csname simaudit@e2_alpha025_c1_200_ridge-minus-within_upper_miss_difference\endcsname{-0.002333}
\expandafter\def\csname simaudit@e2_alpha025_c1_200_ridge-minus-within_upper_miss_paired_mcse\endcsname{0.000881}
\expandafter\def\csname simaudit@e2_alpha025_c1_200_ridge-minus-within_length_difference\endcsname{0.003773}
\expandafter\def\csname simaudit@e2_alpha025_c1_200_ridge-minus-within_length_paired_mcse\endcsname{\ensuremath{2.029\times10^{-5}}}
\expandafter\def\csname simaudit@e2_alpha025_c1_200_ridge-over-within_length_ratio_difference\endcsname{1.05}
\expandafter\def\csname simaudit@e2_alpha025_c1_200_ridge-over-within_length_ratio_paired_mcse\endcsname{0.0002811}
\expandafter\def\csname simaudit@e2_alpha025_c1_500_ridge-minus-within_covered_difference\endcsname{0.01033}
\expandafter\def\csname simaudit@e2_alpha025_c1_500_ridge-minus-within_covered_paired_mcse\endcsname{0.001847}
\expandafter\def\csname simaudit@e2_alpha025_c1_500_ridge-minus-within_lower_miss_difference\endcsname{-0.006667}
\expandafter\def\csname simaudit@e2_alpha025_c1_500_ridge-minus-within_lower_miss_paired_mcse\endcsname{0.001486}
\expandafter\def\csname simaudit@e2_alpha025_c1_500_ridge-minus-within_upper_miss_difference\endcsname{-0.003667}
\expandafter\def\csname simaudit@e2_alpha025_c1_500_ridge-minus-within_upper_miss_paired_mcse\endcsname{0.001104}
\expandafter\def\csname simaudit@e2_alpha025_c1_500_ridge-minus-within_length_difference\endcsname{0.001773}
\expandafter\def\csname simaudit@e2_alpha025_c1_500_ridge-minus-within_length_paired_mcse\endcsname{\ensuremath{4.576\times10^{-6}}}
\expandafter\def\csname simaudit@e2_alpha025_c1_500_ridge-over-within_length_ratio_difference\endcsname{1.046}
\expandafter\def\csname simaudit@e2_alpha025_c1_500_ridge-over-within_length_ratio_paired_mcse\endcsname{0.0001219}
\expandafter\def\csname simaudit@e2_alpha025_c1_1000_ridge-minus-within_covered_difference\endcsname{0.009667}
\expandafter\def\csname simaudit@e2_alpha025_c1_1000_ridge-minus-within_covered_paired_mcse\endcsname{0.001787}
\expandafter\def\csname simaudit@e2_alpha025_c1_1000_ridge-minus-within_lower_miss_difference\endcsname{-0.004}
\expandafter\def\csname simaudit@e2_alpha025_c1_1000_ridge-minus-within_lower_miss_paired_mcse\endcsname{0.001153}
\expandafter\def\csname simaudit@e2_alpha025_c1_1000_ridge-minus-within_upper_miss_difference\endcsname{-0.005667}
\expandafter\def\csname simaudit@e2_alpha025_c1_1000_ridge-minus-within_upper_miss_paired_mcse\endcsname{0.001371}
\expandafter\def\csname simaudit@e2_alpha025_c1_1000_ridge-minus-within_length_difference\endcsname{0.000948}
\expandafter\def\csname simaudit@e2_alpha025_c1_1000_ridge-minus-within_length_paired_mcse\endcsname{\ensuremath{1.542\times10^{-6}}}
\expandafter\def\csname simaudit@e2_alpha025_c1_1000_ridge-over-within_length_ratio_difference\endcsname{1.041}
\expandafter\def\csname simaudit@e2_alpha025_c1_1000_ridge-over-within_length_ratio_paired_mcse\endcsname{\ensuremath{6.696\times10^{-5}}}
\expandafter\def\csname simaudit@e2_alpha025_c1_2000_ridge-minus-within_covered_difference\endcsname{0.006333}
\expandafter\def\csname simaudit@e2_alpha025_c1_2000_ridge-minus-within_covered_paired_mcse\endcsname{0.001449}
\expandafter\def\csname simaudit@e2_alpha025_c1_2000_ridge-minus-within_lower_miss_difference\endcsname{-0.004}
\expandafter\def\csname simaudit@e2_alpha025_c1_2000_ridge-minus-within_lower_miss_paired_mcse\endcsname{0.001153}
\expandafter\def\csname simaudit@e2_alpha025_c1_2000_ridge-minus-within_upper_miss_difference\endcsname{-0.002333}
\expandafter\def\csname simaudit@e2_alpha025_c1_2000_ridge-minus-within_upper_miss_paired_mcse\endcsname{0.000881}
\expandafter\def\csname simaudit@e2_alpha025_c1_2000_ridge-minus-within_length_difference\endcsname{0.0004923}
\expandafter\def\csname simaudit@e2_alpha025_c1_2000_ridge-minus-within_length_paired_mcse\endcsname{\ensuremath{5.089\times10^{-7}}}
\expandafter\def\csname simaudit@e2_alpha025_c1_2000_ridge-over-within_length_ratio_difference\endcsname{1.035}
\expandafter\def\csname simaudit@e2_alpha025_c1_2000_ridge-over-within_length_ratio_paired_mcse\endcsname{\ensuremath{3.59\times10^{-5}}}
\expandafter\def\csname simaudit@e2_alpha025_c1_5000_ridge-minus-within_covered_difference\endcsname{0.006667}
\expandafter\def\csname simaudit@e2_alpha025_c1_5000_ridge-minus-within_covered_paired_mcse\endcsname{0.001486}
\expandafter\def\csname simaudit@e2_alpha025_c1_5000_ridge-minus-within_lower_miss_difference\endcsname{-0.004667}
\expandafter\def\csname simaudit@e2_alpha025_c1_5000_ridge-minus-within_lower_miss_paired_mcse\endcsname{0.001245}
\expandafter\def\csname simaudit@e2_alpha025_c1_5000_ridge-minus-within_upper_miss_difference\endcsname{-0.002}
\expandafter\def\csname simaudit@e2_alpha025_c1_5000_ridge-minus-within_upper_miss_paired_mcse\endcsname{0.0008158}
\expandafter\def\csname simaudit@e2_alpha025_c1_5000_ridge-minus-within_length_difference\endcsname{0.0002035}
\expandafter\def\csname simaudit@e2_alpha025_c1_5000_ridge-minus-within_length_paired_mcse\endcsname{\ensuremath{1.223\times10^{-7}}}
\expandafter\def\csname simaudit@e2_alpha025_c1_5000_ridge-over-within_length_ratio_difference\endcsname{1.029}
\expandafter\def\csname simaudit@e2_alpha025_c1_5000_ridge-over-within_length_ratio_paired_mcse\endcsname{\ensuremath{1.676\times10^{-5}}}
\expandafter\def\csname simaudit@e2_alpha050_c05_100_ridge-minus-within_covered_difference\endcsname{-0.005}
\expandafter\def\csname simaudit@e2_alpha050_c05_100_ridge-minus-within_covered_paired_mcse\endcsname{0.001664}
\expandafter\def\csname simaudit@e2_alpha050_c05_100_ridge-minus-within_lower_miss_difference\endcsname{0.001333}
\expandafter\def\csname simaudit@e2_alpha050_c05_100_ridge-minus-within_lower_miss_paired_mcse\endcsname{0.001247}
\expandafter\def\csname simaudit@e2_alpha050_c05_100_ridge-minus-within_upper_miss_difference\endcsname{0.003667}
\expandafter\def\csname simaudit@e2_alpha050_c05_100_ridge-minus-within_upper_miss_paired_mcse\endcsname{0.001104}
\expandafter\def\csname simaudit@e2_alpha050_c05_100_ridge-minus-within_length_difference\endcsname{-0.0004682}
\expandafter\def\csname simaudit@e2_alpha050_c05_100_ridge-minus-within_length_paired_mcse\endcsname{\ensuremath{9.846\times10^{-6}}}
\expandafter\def\csname simaudit@e2_alpha050_c05_100_ridge-over-within_length_ratio_difference\endcsname{0.9792}
\expandafter\def\csname simaudit@e2_alpha050_c05_100_ridge-over-within_length_ratio_paired_mcse\endcsname{0.0004237}
\expandafter\def\csname simaudit@e2_alpha050_c05_200_ridge-minus-within_covered_difference\endcsname{-0.002}
\expandafter\def\csname simaudit@e2_alpha050_c05_200_ridge-minus-within_covered_paired_mcse\endcsname{0.0009423}
\expandafter\def\csname simaudit@e2_alpha050_c05_200_ridge-minus-within_lower_miss_difference\endcsname{0.0003333}
\expandafter\def\csname simaudit@e2_alpha050_c05_200_ridge-minus-within_lower_miss_paired_mcse\endcsname{0.0005774}
\expandafter\def\csname simaudit@e2_alpha050_c05_200_ridge-minus-within_upper_miss_difference\endcsname{0.001667}
\expandafter\def\csname simaudit@e2_alpha050_c05_200_ridge-minus-within_upper_miss_paired_mcse\endcsname{0.0007449}
\expandafter\def\csname simaudit@e2_alpha050_c05_200_ridge-minus-within_length_difference\endcsname{\ensuremath{-9.806\times10^{-5}}}
\expandafter\def\csname simaudit@e2_alpha050_c05_200_ridge-minus-within_length_paired_mcse\endcsname{\ensuremath{2.292\times10^{-6}}}
\expandafter\def\csname simaudit@e2_alpha050_c05_200_ridge-over-within_length_ratio_difference\endcsname{0.9911}
\expandafter\def\csname simaudit@e2_alpha050_c05_200_ridge-over-within_length_ratio_paired_mcse\endcsname{0.0002034}
\expandafter\def\csname simaudit@e2_alpha050_c05_500_ridge-minus-within_covered_difference\endcsname{-0.0003333}
\expandafter\def\csname simaudit@e2_alpha050_c05_500_ridge-minus-within_covered_paired_mcse\endcsname{0.0005774}
\expandafter\def\csname simaudit@e2_alpha050_c05_500_ridge-minus-within_lower_miss_difference\endcsname{0.0003333}
\expandafter\def\csname simaudit@e2_alpha050_c05_500_ridge-minus-within_lower_miss_paired_mcse\endcsname{0.0005774}
\expandafter\def\csname simaudit@e2_alpha050_c05_500_ridge-minus-within_upper_miss_difference\endcsname{0}
\expandafter\def\csname simaudit@e2_alpha050_c05_500_ridge-minus-within_upper_miss_paired_mcse\endcsname{0}
\expandafter\def\csname simaudit@e2_alpha050_c05_500_ridge-minus-within_length_difference\endcsname{\ensuremath{-8.346\times10^{-6}}}
\expandafter\def\csname simaudit@e2_alpha050_c05_500_ridge-minus-within_length_paired_mcse\endcsname{\ensuremath{3.392\times10^{-7}}}
\expandafter\def\csname simaudit@e2_alpha050_c05_500_ridge-over-within_length_ratio_difference\endcsname{0.9981}
\expandafter\def\csname simaudit@e2_alpha050_c05_500_ridge-over-within_length_ratio_paired_mcse\endcsname{\ensuremath{7.724\times10^{-5}}}
\expandafter\def\csname simaudit@e2_alpha050_c05_1000_ridge-minus-within_covered_difference\endcsname{-0.0003333}
\expandafter\def\csname simaudit@e2_alpha050_c05_1000_ridge-minus-within_covered_paired_mcse\endcsname{0.0003333}
\expandafter\def\csname simaudit@e2_alpha050_c05_1000_ridge-minus-within_lower_miss_difference\endcsname{0.0003333}
\expandafter\def\csname simaudit@e2_alpha050_c05_1000_ridge-minus-within_lower_miss_paired_mcse\endcsname{0.0003333}
\expandafter\def\csname simaudit@e2_alpha050_c05_1000_ridge-minus-within_upper_miss_difference\endcsname{0}
\expandafter\def\csname simaudit@e2_alpha050_c05_1000_ridge-minus-within_upper_miss_paired_mcse\endcsname{0}
\expandafter\def\csname simaudit@e2_alpha050_c05_1000_ridge-minus-within_length_difference\endcsname{\ensuremath{2.77\times10^{-7}}}
\expandafter\def\csname simaudit@e2_alpha050_c05_1000_ridge-minus-within_length_paired_mcse\endcsname{\ensuremath{8.254\times10^{-8}}}
\expandafter\def\csname simaudit@e2_alpha050_c05_1000_ridge-over-within_length_ratio_difference\endcsname{1}
\expandafter\def\csname simaudit@e2_alpha050_c05_1000_ridge-over-within_length_ratio_paired_mcse\endcsname{\ensuremath{3.811\times10^{-5}}}
\expandafter\def\csname simaudit@e2_alpha050_c05_2000_ridge-minus-within_covered_difference\endcsname{0.0003333}
\expandafter\def\csname simaudit@e2_alpha050_c05_2000_ridge-minus-within_covered_paired_mcse\endcsname{0.0003333}
\expandafter\def\csname simaudit@e2_alpha050_c05_2000_ridge-minus-within_lower_miss_difference\endcsname{0}
\expandafter\def\csname simaudit@e2_alpha050_c05_2000_ridge-minus-within_lower_miss_paired_mcse\endcsname{0}
\expandafter\def\csname simaudit@e2_alpha050_c05_2000_ridge-minus-within_upper_miss_difference\endcsname{-0.0003333}
\expandafter\def\csname simaudit@e2_alpha050_c05_2000_ridge-minus-within_upper_miss_paired_mcse\endcsname{0.0003333}
\expandafter\def\csname simaudit@e2_alpha050_c05_2000_ridge-minus-within_length_difference\endcsname{\ensuremath{9.464\times10^{-7}}}
\expandafter\def\csname simaudit@e2_alpha050_c05_2000_ridge-minus-within_length_paired_mcse\endcsname{\ensuremath{1.965\times10^{-8}}}
\expandafter\def\csname simaudit@e2_alpha050_c05_2000_ridge-over-within_length_ratio_difference\endcsname{1.001}
\expandafter\def\csname simaudit@e2_alpha050_c05_2000_ridge-over-within_length_ratio_paired_mcse\endcsname{\ensuremath{1.821\times10^{-5}}}
\expandafter\def\csname simaudit@e2_alpha050_c05_5000_ridge-minus-within_covered_difference\endcsname{0.0006667}
\expandafter\def\csname simaudit@e2_alpha050_c05_5000_ridge-minus-within_covered_paired_mcse\endcsname{0.0004713}
\expandafter\def\csname simaudit@e2_alpha050_c05_5000_ridge-minus-within_lower_miss_difference\endcsname{-0.0006667}
\expandafter\def\csname simaudit@e2_alpha050_c05_5000_ridge-minus-within_lower_miss_paired_mcse\endcsname{0.0004713}
\expandafter\def\csname simaudit@e2_alpha050_c05_5000_ridge-minus-within_upper_miss_difference\endcsname{0}
\expandafter\def\csname simaudit@e2_alpha050_c05_5000_ridge-minus-within_upper_miss_paired_mcse\endcsname{0}
\expandafter\def\csname simaudit@e2_alpha050_c05_5000_ridge-minus-within_length_difference\endcsname{\ensuremath{4.26\times10^{-7}}}
\expandafter\def\csname simaudit@e2_alpha050_c05_5000_ridge-minus-within_length_paired_mcse\endcsname{\ensuremath{3.116\times10^{-9}}}
\expandafter\def\csname simaudit@e2_alpha050_c05_5000_ridge-over-within_length_ratio_difference\endcsname{1.001}
\expandafter\def\csname simaudit@e2_alpha050_c05_5000_ridge-over-within_length_ratio_paired_mcse\endcsname{\ensuremath{7.221\times10^{-6}}}
\expandafter\def\csname simaudit@e2_alpha050_c1_100_ridge-minus-within_covered_difference\endcsname{-0.002667}
\expandafter\def\csname simaudit@e2_alpha050_c1_100_ridge-minus-within_covered_paired_mcse\endcsname{0.001246}
\expandafter\def\csname simaudit@e2_alpha050_c1_100_ridge-minus-within_lower_miss_difference\endcsname{0.001}
\expandafter\def\csname simaudit@e2_alpha050_c1_100_ridge-minus-within_lower_miss_paired_mcse\endcsname{0.0007453}
\expandafter\def\csname simaudit@e2_alpha050_c1_100_ridge-minus-within_upper_miss_difference\endcsname{0.001667}
\expandafter\def\csname simaudit@e2_alpha050_c1_100_ridge-minus-within_upper_miss_paired_mcse\endcsname{0.0009997}
\expandafter\def\csname simaudit@e2_alpha050_c1_100_ridge-minus-within_length_difference\endcsname{-0.0003736}
\expandafter\def\csname simaudit@e2_alpha050_c1_100_ridge-minus-within_length_paired_mcse\endcsname{\ensuremath{1.928\times10^{-5}}}
\expandafter\def\csname simaudit@e2_alpha050_c1_100_ridge-over-within_length_ratio_difference\endcsname{0.9923}
\expandafter\def\csname simaudit@e2_alpha050_c1_100_ridge-over-within_length_ratio_paired_mcse\endcsname{0.000436}
\expandafter\def\csname simaudit@e2_alpha050_c1_200_ridge-minus-within_covered_difference\endcsname{0}
\expandafter\def\csname simaudit@e2_alpha050_c1_200_ridge-minus-within_covered_paired_mcse\endcsname{0.0006668}
\expandafter\def\csname simaudit@e2_alpha050_c1_200_ridge-minus-within_lower_miss_difference\endcsname{-0.0006667}
\expandafter\def\csname simaudit@e2_alpha050_c1_200_ridge-minus-within_lower_miss_paired_mcse\endcsname{0.0004713}
\expandafter\def\csname simaudit@e2_alpha050_c1_200_ridge-minus-within_upper_miss_difference\endcsname{0.0006667}
\expandafter\def\csname simaudit@e2_alpha050_c1_200_ridge-minus-within_upper_miss_paired_mcse\endcsname{0.0004713}
\expandafter\def\csname simaudit@e2_alpha050_c1_200_ridge-minus-within_length_difference\endcsname{\ensuremath{-4.376\times10^{-7}}}
\expandafter\def\csname simaudit@e2_alpha050_c1_200_ridge-minus-within_length_paired_mcse\endcsname{\ensuremath{4.576\times10^{-6}}}
\expandafter\def\csname simaudit@e2_alpha050_c1_200_ridge-over-within_length_ratio_difference\endcsname{1}
\expandafter\def\csname simaudit@e2_alpha050_c1_200_ridge-over-within_length_ratio_paired_mcse\endcsname{0.0002096}
\expandafter\def\csname simaudit@e2_alpha050_c1_500_ridge-minus-within_covered_difference\endcsname{0.001667}
\expandafter\def\csname simaudit@e2_alpha050_c1_500_ridge-minus-within_covered_paired_mcse\endcsname{0.0007449}
\expandafter\def\csname simaudit@e2_alpha050_c1_500_ridge-minus-within_lower_miss_difference\endcsname{-0.001333}
\expandafter\def\csname simaudit@e2_alpha050_c1_500_ridge-minus-within_lower_miss_paired_mcse\endcsname{0.0006663}
\expandafter\def\csname simaudit@e2_alpha050_c1_500_ridge-minus-within_upper_miss_difference\endcsname{-0.0003333}
\expandafter\def\csname simaudit@e2_alpha050_c1_500_ridge-minus-within_upper_miss_paired_mcse\endcsname{0.0003333}
\expandafter\def\csname simaudit@e2_alpha050_c1_500_ridge-minus-within_length_difference\endcsname{\ensuremath{3.076\times10^{-5}}}
\expandafter\def\csname simaudit@e2_alpha050_c1_500_ridge-minus-within_length_paired_mcse\endcsname{\ensuremath{7.028\times10^{-7}}}
\expandafter\def\csname simaudit@e2_alpha050_c1_500_ridge-over-within_length_ratio_difference\endcsname{1.004}
\expandafter\def\csname simaudit@e2_alpha050_c1_500_ridge-over-within_length_ratio_paired_mcse\endcsname{\ensuremath{8.169\times10^{-5}}}
\expandafter\def\csname simaudit@e2_alpha050_c1_1000_ridge-minus-within_covered_difference\endcsname{0.001}
\expandafter\def\csname simaudit@e2_alpha050_c1_1000_ridge-minus-within_covered_paired_mcse\endcsname{0.0005772}
\expandafter\def\csname simaudit@e2_alpha050_c1_1000_ridge-minus-within_lower_miss_difference\endcsname{-0.0003333}
\expandafter\def\csname simaudit@e2_alpha050_c1_1000_ridge-minus-within_lower_miss_paired_mcse\endcsname{0.0003333}
\expandafter\def\csname simaudit@e2_alpha050_c1_1000_ridge-minus-within_upper_miss_difference\endcsname{-0.0006667}
\expandafter\def\csname simaudit@e2_alpha050_c1_1000_ridge-minus-within_upper_miss_paired_mcse\endcsname{0.0004713}
\expandafter\def\csname simaudit@e2_alpha050_c1_1000_ridge-minus-within_length_difference\endcsname{\ensuremath{1.779\times10^{-5}}}
\expandafter\def\csname simaudit@e2_alpha050_c1_1000_ridge-minus-within_length_paired_mcse\endcsname{\ensuremath{1.635\times10^{-7}}}
\expandafter\def\csname simaudit@e2_alpha050_c1_1000_ridge-over-within_length_ratio_difference\endcsname{1.004}
\expandafter\def\csname simaudit@e2_alpha050_c1_1000_ridge-over-within_length_ratio_paired_mcse\endcsname{\ensuremath{3.833\times10^{-5}}}
\expandafter\def\csname simaudit@e2_alpha050_c1_2000_ridge-minus-within_covered_difference\endcsname{0.0003333}
\expandafter\def\csname simaudit@e2_alpha050_c1_2000_ridge-minus-within_covered_paired_mcse\endcsname{0.0003333}
\expandafter\def\csname simaudit@e2_alpha050_c1_2000_ridge-minus-within_lower_miss_difference\endcsname{0}
\expandafter\def\csname simaudit@e2_alpha050_c1_2000_ridge-minus-within_lower_miss_paired_mcse\endcsname{0}
\expandafter\def\csname simaudit@e2_alpha050_c1_2000_ridge-minus-within_upper_miss_difference\endcsname{-0.0003333}
\expandafter\def\csname simaudit@e2_alpha050_c1_2000_ridge-minus-within_upper_miss_paired_mcse\endcsname{0.0003333}
\expandafter\def\csname simaudit@e2_alpha050_c1_2000_ridge-minus-within_length_difference\endcsname{\ensuremath{7.892\times10^{-6}}}
\expandafter\def\csname simaudit@e2_alpha050_c1_2000_ridge-minus-within_length_paired_mcse\endcsname{\ensuremath{4.111\times10^{-8}}}
\expandafter\def\csname simaudit@e2_alpha050_c1_2000_ridge-over-within_length_ratio_difference\endcsname{1.004}
\expandafter\def\csname simaudit@e2_alpha050_c1_2000_ridge-over-within_length_ratio_paired_mcse\endcsname{\ensuremath{1.918\times10^{-5}}}
\expandafter\def\csname simaudit@e2_alpha050_c1_5000_ridge-minus-within_covered_difference\endcsname{0.0006667}
\expandafter\def\csname simaudit@e2_alpha050_c1_5000_ridge-minus-within_covered_paired_mcse\endcsname{0.0004713}
\expandafter\def\csname simaudit@e2_alpha050_c1_5000_ridge-minus-within_lower_miss_difference\endcsname{-0.0003333}
\expandafter\def\csname simaudit@e2_alpha050_c1_5000_ridge-minus-within_lower_miss_paired_mcse\endcsname{0.0003333}
\expandafter\def\csname simaudit@e2_alpha050_c1_5000_ridge-minus-within_upper_miss_difference\endcsname{-0.0003333}
\expandafter\def\csname simaudit@e2_alpha050_c1_5000_ridge-minus-within_upper_miss_paired_mcse\endcsname{0.0003333}
\expandafter\def\csname simaudit@e2_alpha050_c1_5000_ridge-minus-within_length_difference\endcsname{\ensuremath{2.362\times10^{-6}}}
\expandafter\def\csname simaudit@e2_alpha050_c1_5000_ridge-minus-within_length_paired_mcse\endcsname{\ensuremath{6.16\times10^{-9}}}
\expandafter\def\csname simaudit@e2_alpha050_c1_5000_ridge-over-within_length_ratio_difference\endcsname{1.003}
\expandafter\def\csname simaudit@e2_alpha050_c1_5000_ridge-over-within_length_ratio_paired_mcse\endcsname{\ensuremath{7.198\times10^{-6}}}
\expandafter\def\csname simaudit@e2_alpha050_c2_100_ridge-minus-within_covered_difference\endcsname{0.004}
\expandafter\def\csname simaudit@e2_alpha050_c2_100_ridge-minus-within_covered_paired_mcse\endcsname{0.001632}
\expandafter\def\csname simaudit@e2_alpha050_c2_100_ridge-minus-within_lower_miss_difference\endcsname{-0.005333}
\expandafter\def\csname simaudit@e2_alpha050_c2_100_ridge-minus-within_lower_miss_paired_mcse\endcsname{0.001411}
\expandafter\def\csname simaudit@e2_alpha050_c2_100_ridge-minus-within_upper_miss_difference\endcsname{0.001333}
\expandafter\def\csname simaudit@e2_alpha050_c2_100_ridge-minus-within_upper_miss_paired_mcse\endcsname{0.0008163}
\expandafter\def\csname simaudit@e2_alpha050_c2_100_ridge-minus-within_length_difference\endcsname{0.001376}
\expandafter\def\csname simaudit@e2_alpha050_c2_100_ridge-minus-within_length_paired_mcse\endcsname{\ensuremath{4.188\times10^{-5}}}
\expandafter\def\csname simaudit@e2_alpha050_c2_100_ridge-over-within_length_ratio_difference\endcsname{1.018}
\expandafter\def\csname simaudit@e2_alpha050_c2_100_ridge-over-within_length_ratio_paired_mcse\endcsname{0.0005097}
\expandafter\def\csname simaudit@e2_alpha050_c2_200_ridge-minus-within_covered_difference\endcsname{0.005333}
\expandafter\def\csname simaudit@e2_alpha050_c2_200_ridge-minus-within_covered_paired_mcse\endcsname{0.00133}
\expandafter\def\csname simaudit@e2_alpha050_c2_200_ridge-minus-within_lower_miss_difference\endcsname{-0.004667}
\expandafter\def\csname simaudit@e2_alpha050_c2_200_ridge-minus-within_lower_miss_paired_mcse\endcsname{0.001245}
\expandafter\def\csname simaudit@e2_alpha050_c2_200_ridge-minus-within_upper_miss_difference\endcsname{-0.0006667}
\expandafter\def\csname simaudit@e2_alpha050_c2_200_ridge-minus-within_upper_miss_paired_mcse\endcsname{0.0004713}
\expandafter\def\csname simaudit@e2_alpha050_c2_200_ridge-minus-within_length_difference\endcsname{0.0007358}
\expandafter\def\csname simaudit@e2_alpha050_c2_200_ridge-minus-within_length_paired_mcse\endcsname{\ensuremath{9.751\times10^{-6}}}
\expandafter\def\csname simaudit@e2_alpha050_c2_200_ridge-over-within_length_ratio_difference\endcsname{1.018}
\expandafter\def\csname simaudit@e2_alpha050_c2_200_ridge-over-within_length_ratio_paired_mcse\endcsname{0.0002367}
\expandafter\def\csname simaudit@e2_alpha050_c2_500_ridge-minus-within_covered_difference\endcsname{0.003667}
\expandafter\def\csname simaudit@e2_alpha050_c2_500_ridge-minus-within_covered_paired_mcse\endcsname{0.001104}
\expandafter\def\csname simaudit@e2_alpha050_c2_500_ridge-minus-within_lower_miss_difference\endcsname{-0.001}
\expandafter\def\csname simaudit@e2_alpha050_c2_500_ridge-minus-within_lower_miss_paired_mcse\endcsname{0.0005772}
\expandafter\def\csname simaudit@e2_alpha050_c2_500_ridge-minus-within_upper_miss_difference\endcsname{-0.002667}
\expandafter\def\csname simaudit@e2_alpha050_c2_500_ridge-minus-within_upper_miss_paired_mcse\endcsname{0.0009417}
\expandafter\def\csname simaudit@e2_alpha050_c2_500_ridge-minus-within_length_difference\endcsname{0.0002507}
\expandafter\def\csname simaudit@e2_alpha050_c2_500_ridge-minus-within_length_paired_mcse\endcsname{\ensuremath{1.472\times10^{-6}}}
\expandafter\def\csname simaudit@e2_alpha050_c2_500_ridge-over-within_length_ratio_difference\endcsname{1.015}
\expandafter\def\csname simaudit@e2_alpha050_c2_500_ridge-over-within_length_ratio_paired_mcse\endcsname{\ensuremath{8.801\times10^{-5}}}
\expandafter\def\csname simaudit@e2_alpha050_c2_1000_ridge-minus-within_covered_difference\endcsname{0.001333}
\expandafter\def\csname simaudit@e2_alpha050_c2_1000_ridge-minus-within_covered_paired_mcse\endcsname{0.0006663}
\expandafter\def\csname simaudit@e2_alpha050_c2_1000_ridge-minus-within_lower_miss_difference\endcsname{-0.0006667}
\expandafter\def\csname simaudit@e2_alpha050_c2_1000_ridge-minus-within_lower_miss_paired_mcse\endcsname{0.0004713}
\expandafter\def\csname simaudit@e2_alpha050_c2_1000_ridge-minus-within_upper_miss_difference\endcsname{-0.0006667}
\expandafter\def\csname simaudit@e2_alpha050_c2_1000_ridge-minus-within_upper_miss_paired_mcse\endcsname{0.0004713}
\expandafter\def\csname simaudit@e2_alpha050_c2_1000_ridge-minus-within_length_difference\endcsname{0.0001022}
\expandafter\def\csname simaudit@e2_alpha050_c2_1000_ridge-minus-within_length_paired_mcse\endcsname{\ensuremath{3.62\times10^{-7}}}
\expandafter\def\csname simaudit@e2_alpha050_c2_1000_ridge-over-within_length_ratio_difference\endcsname{1.012}
\expandafter\def\csname simaudit@e2_alpha050_c2_1000_ridge-over-within_length_ratio_paired_mcse\endcsname{\ensuremath{4.31\times10^{-5}}}
\expandafter\def\csname simaudit@e2_alpha050_c2_2000_ridge-minus-within_covered_difference\endcsname{0.001}
\expandafter\def\csname simaudit@e2_alpha050_c2_2000_ridge-minus-within_covered_paired_mcse\endcsname{0.0005772}
\expandafter\def\csname simaudit@e2_alpha050_c2_2000_ridge-minus-within_lower_miss_difference\endcsname{-0.0006667}
\expandafter\def\csname simaudit@e2_alpha050_c2_2000_ridge-minus-within_lower_miss_paired_mcse\endcsname{0.0004713}
\expandafter\def\csname simaudit@e2_alpha050_c2_2000_ridge-minus-within_upper_miss_difference\endcsname{-0.0003333}
\expandafter\def\csname simaudit@e2_alpha050_c2_2000_ridge-minus-within_upper_miss_paired_mcse\endcsname{0.0003333}
\expandafter\def\csname simaudit@e2_alpha050_c2_2000_ridge-minus-within_length_difference\endcsname{\ensuremath{3.932\times10^{-5}}}
\expandafter\def\csname simaudit@e2_alpha050_c2_2000_ridge-minus-within_length_paired_mcse\endcsname{\ensuremath{8.775\times10^{-8}}}
\expandafter\def\csname simaudit@e2_alpha050_c2_2000_ridge-over-within_length_ratio_difference\endcsname{1.009}
\expandafter\def\csname simaudit@e2_alpha050_c2_2000_ridge-over-within_length_ratio_paired_mcse\endcsname{\ensuremath{2.071\times10^{-5}}}
\expandafter\def\csname simaudit@e2_alpha050_c2_5000_ridge-minus-within_covered_difference\endcsname{0.0006667}
\expandafter\def\csname simaudit@e2_alpha050_c2_5000_ridge-minus-within_covered_paired_mcse\endcsname{0.0004713}
\expandafter\def\csname simaudit@e2_alpha050_c2_5000_ridge-minus-within_lower_miss_difference\endcsname{-0.0003333}
\expandafter\def\csname simaudit@e2_alpha050_c2_5000_ridge-minus-within_lower_miss_paired_mcse\endcsname{0.0003333}
\expandafter\def\csname simaudit@e2_alpha050_c2_5000_ridge-minus-within_upper_miss_difference\endcsname{-0.0003333}
\expandafter\def\csname simaudit@e2_alpha050_c2_5000_ridge-minus-within_upper_miss_paired_mcse\endcsname{0.0003333}
\expandafter\def\csname simaudit@e2_alpha050_c2_5000_ridge-minus-within_length_difference\endcsname{\ensuremath{1.073\times10^{-5}}}
\expandafter\def\csname simaudit@e2_alpha050_c2_5000_ridge-minus-within_length_paired_mcse\endcsname{\ensuremath{1.404\times10^{-8}}}
\expandafter\def\csname simaudit@e2_alpha050_c2_5000_ridge-over-within_length_ratio_difference\endcsname{1.006}
\expandafter\def\csname simaudit@e2_alpha050_c2_5000_ridge-over-within_length_ratio_paired_mcse\endcsname{\ensuremath{8.161\times10^{-6}}}
\expandafter\def\csname simaudit@e2_alpha075_c1_100_ridge-minus-within_covered_difference\endcsname{-0.004}
\expandafter\def\csname simaudit@e2_alpha075_c1_100_ridge-minus-within_covered_paired_mcse\endcsname{0.001332}
\expandafter\def\csname simaudit@e2_alpha075_c1_100_ridge-minus-within_lower_miss_difference\endcsname{0.002}
\expandafter\def\csname simaudit@e2_alpha075_c1_100_ridge-minus-within_lower_miss_paired_mcse\endcsname{0.001054}
\expandafter\def\csname simaudit@e2_alpha075_c1_100_ridge-minus-within_upper_miss_difference\endcsname{0.002}
\expandafter\def\csname simaudit@e2_alpha075_c1_100_ridge-minus-within_upper_miss_paired_mcse\endcsname{0.0008158}
\expandafter\def\csname simaudit@e2_alpha075_c1_100_ridge-minus-within_length_difference\endcsname{-0.0003599}
\expandafter\def\csname simaudit@e2_alpha075_c1_100_ridge-minus-within_length_paired_mcse\endcsname{\ensuremath{6.138\times10^{-6}}}
\expandafter\def\csname simaudit@e2_alpha075_c1_100_ridge-over-within_length_ratio_difference\endcsname{0.9744}
\expandafter\def\csname simaudit@e2_alpha075_c1_100_ridge-over-within_length_ratio_paired_mcse\endcsname{0.000411}
\expandafter\def\csname simaudit@e2_alpha075_c1_200_ridge-minus-within_covered_difference\endcsname{-0.001667}
\expandafter\def\csname simaudit@e2_alpha075_c1_200_ridge-minus-within_covered_paired_mcse\endcsname{0.0008815}
\expandafter\def\csname simaudit@e2_alpha075_c1_200_ridge-minus-within_lower_miss_difference\endcsname{0.0006667}
\expandafter\def\csname simaudit@e2_alpha075_c1_200_ridge-minus-within_lower_miss_paired_mcse\endcsname{0.0006667}
\expandafter\def\csname simaudit@e2_alpha075_c1_200_ridge-minus-within_upper_miss_difference\endcsname{0.001}
\expandafter\def\csname simaudit@e2_alpha075_c1_200_ridge-minus-within_upper_miss_paired_mcse\endcsname{0.0005772}
\expandafter\def\csname simaudit@e2_alpha075_c1_200_ridge-minus-within_length_difference\endcsname{\ensuremath{-7.773\times10^{-5}}}
\expandafter\def\csname simaudit@e2_alpha075_c1_200_ridge-minus-within_length_paired_mcse\endcsname{\ensuremath{1.226\times10^{-6}}}
\expandafter\def\csname simaudit@e2_alpha075_c1_200_ridge-over-within_length_ratio_difference\endcsname{0.9867}
\expandafter\def\csname simaudit@e2_alpha075_c1_200_ridge-over-within_length_ratio_paired_mcse\endcsname{0.0002007}
\expandafter\def\csname simaudit@e2_alpha075_c1_500_ridge-minus-within_covered_difference\endcsname{-0.001333}
\expandafter\def\csname simaudit@e2_alpha075_c1_500_ridge-minus-within_covered_paired_mcse\endcsname{0.0006663}
\expandafter\def\csname simaudit@e2_alpha075_c1_500_ridge-minus-within_lower_miss_difference\endcsname{0.0003333}
\expandafter\def\csname simaudit@e2_alpha075_c1_500_ridge-minus-within_lower_miss_paired_mcse\endcsname{0.0003333}
\expandafter\def\csname simaudit@e2_alpha075_c1_500_ridge-minus-within_upper_miss_difference\endcsname{0.001}
\expandafter\def\csname simaudit@e2_alpha075_c1_500_ridge-minus-within_upper_miss_paired_mcse\endcsname{0.0005772}
\expandafter\def\csname simaudit@e2_alpha075_c1_500_ridge-minus-within_length_difference\endcsname{\ensuremath{-9.404\times10^{-6}}}
\expandafter\def\csname simaudit@e2_alpha075_c1_500_ridge-minus-within_length_paired_mcse\endcsname{\ensuremath{1.396\times10^{-7}}}
\expandafter\def\csname simaudit@e2_alpha075_c1_500_ridge-over-within_length_ratio_difference\endcsname{0.9949}
\expandafter\def\csname simaudit@e2_alpha075_c1_500_ridge-over-within_length_ratio_paired_mcse\endcsname{\ensuremath{7.438\times10^{-5}}}
\expandafter\def\csname simaudit@e2_alpha075_c1_1000_ridge-minus-within_covered_difference\endcsname{-0.0006667}
\expandafter\def\csname simaudit@e2_alpha075_c1_1000_ridge-minus-within_covered_paired_mcse\endcsname{0.0004713}
\expandafter\def\csname simaudit@e2_alpha075_c1_1000_ridge-minus-within_lower_miss_difference\endcsname{0}
\expandafter\def\csname simaudit@e2_alpha075_c1_1000_ridge-minus-within_lower_miss_paired_mcse\endcsname{0}
\expandafter\def\csname simaudit@e2_alpha075_c1_1000_ridge-minus-within_upper_miss_difference\endcsname{0.0006667}
\expandafter\def\csname simaudit@e2_alpha075_c1_1000_ridge-minus-within_upper_miss_paired_mcse\endcsname{0.0004713}
\expandafter\def\csname simaudit@e2_alpha075_c1_1000_ridge-minus-within_length_difference\endcsname{\ensuremath{-1.852\times10^{-6}}}
\expandafter\def\csname simaudit@e2_alpha075_c1_1000_ridge-minus-within_length_paired_mcse\endcsname{\ensuremath{2.779\times10^{-8}}}
\expandafter\def\csname simaudit@e2_alpha075_c1_1000_ridge-over-within_length_ratio_difference\endcsname{0.9976}
\expandafter\def\csname simaudit@e2_alpha075_c1_1000_ridge-over-within_length_ratio_paired_mcse\endcsname{\ensuremath{3.561\times10^{-5}}}
\expandafter\def\csname simaudit@e2_alpha075_c1_2000_ridge-minus-within_covered_difference\endcsname{0}
\expandafter\def\csname simaudit@e2_alpha075_c1_2000_ridge-minus-within_covered_paired_mcse\endcsname{0}
\expandafter\def\csname simaudit@e2_alpha075_c1_2000_ridge-minus-within_lower_miss_difference\endcsname{0}
\expandafter\def\csname simaudit@e2_alpha075_c1_2000_ridge-minus-within_lower_miss_paired_mcse\endcsname{0}
\expandafter\def\csname simaudit@e2_alpha075_c1_2000_ridge-minus-within_upper_miss_difference\endcsname{0}
\expandafter\def\csname simaudit@e2_alpha075_c1_2000_ridge-minus-within_upper_miss_paired_mcse\endcsname{0}
\expandafter\def\csname simaudit@e2_alpha075_c1_2000_ridge-minus-within_length_difference\endcsname{\ensuremath{-3.56\times10^{-7}}}
\expandafter\def\csname simaudit@e2_alpha075_c1_2000_ridge-minus-within_length_paired_mcse\endcsname{\ensuremath{5.722\times10^{-9}}}
\expandafter\def\csname simaudit@e2_alpha075_c1_2000_ridge-over-within_length_ratio_difference\endcsname{0.9989}
\expandafter\def\csname simaudit@e2_alpha075_c1_2000_ridge-over-within_length_ratio_paired_mcse\endcsname{\ensuremath{1.754\times10^{-5}}}
\expandafter\def\csname simaudit@e2_alpha075_c1_5000_ridge-minus-within_covered_difference\endcsname{0}
\expandafter\def\csname simaudit@e2_alpha075_c1_5000_ridge-minus-within_covered_paired_mcse\endcsname{0}
\expandafter\def\csname simaudit@e2_alpha075_c1_5000_ridge-minus-within_lower_miss_difference\endcsname{0}
\expandafter\def\csname simaudit@e2_alpha075_c1_5000_ridge-minus-within_lower_miss_paired_mcse\endcsname{0}
\expandafter\def\csname simaudit@e2_alpha075_c1_5000_ridge-minus-within_upper_miss_difference\endcsname{0}
\expandafter\def\csname simaudit@e2_alpha075_c1_5000_ridge-minus-within_upper_miss_paired_mcse\endcsname{0}
\expandafter\def\csname simaudit@e2_alpha075_c1_5000_ridge-minus-within_length_difference\endcsname{\ensuremath{-3.638\times10^{-8}}}
\expandafter\def\csname simaudit@e2_alpha075_c1_5000_ridge-minus-within_length_paired_mcse\endcsname{\ensuremath{7.418\times10^{-10}}}
\expandafter\def\csname simaudit@e2_alpha075_c1_5000_ridge-over-within_length_ratio_difference\endcsname{0.9996}
\expandafter\def\csname simaudit@e2_alpha075_c1_5000_ridge-over-within_length_ratio_paired_mcse\endcsname{\ensuremath{7.191\times10^{-6}}}
\expandafter\def\csname simaudit@e2_alpha100_c1_100_ridge-minus-within_covered_difference\endcsname{-0.008333}
\expandafter\def\csname simaudit@e2_alpha100_c1_100_ridge-minus-within_covered_paired_mcse\endcsname{0.001726}
\expandafter\def\csname simaudit@e2_alpha100_c1_100_ridge-minus-within_lower_miss_difference\endcsname{0.004333}
\expandafter\def\csname simaudit@e2_alpha100_c1_100_ridge-minus-within_lower_miss_paired_mcse\endcsname{0.001289}
\expandafter\def\csname simaudit@e2_alpha100_c1_100_ridge-minus-within_upper_miss_difference\endcsname{0.004}
\expandafter\def\csname simaudit@e2_alpha100_c1_100_ridge-minus-within_upper_miss_paired_mcse\endcsname{0.001153}
\expandafter\def\csname simaudit@e2_alpha100_c1_100_ridge-minus-within_length_difference\endcsname{-0.0001408}
\expandafter\def\csname simaudit@e2_alpha100_c1_100_ridge-minus-within_length_paired_mcse\endcsname{\ensuremath{1.953\times10^{-6}}}
\expandafter\def\csname simaudit@e2_alpha100_c1_100_ridge-over-within_length_ratio_difference\endcsname{0.9683}
\expandafter\def\csname simaudit@e2_alpha100_c1_100_ridge-over-within_length_ratio_paired_mcse\endcsname{0.0004045}
\expandafter\def\csname simaudit@e2_alpha100_c1_200_ridge-minus-within_covered_difference\endcsname{-0.004667}
\expandafter\def\csname simaudit@e2_alpha100_c1_200_ridge-minus-within_covered_paired_mcse\endcsname{0.001245}
\expandafter\def\csname simaudit@e2_alpha100_c1_200_ridge-minus-within_lower_miss_difference\endcsname{0.002333}
\expandafter\def\csname simaudit@e2_alpha100_c1_200_ridge-minus-within_lower_miss_paired_mcse\endcsname{0.000881}
\expandafter\def\csname simaudit@e2_alpha100_c1_200_ridge-minus-within_upper_miss_difference\endcsname{0.002333}
\expandafter\def\csname simaudit@e2_alpha100_c1_200_ridge-minus-within_upper_miss_paired_mcse\endcsname{0.000881}
\expandafter\def\csname simaudit@e2_alpha100_c1_200_ridge-minus-within_length_difference\endcsname{\ensuremath{-2.628\times10^{-5}}}
\expandafter\def\csname simaudit@e2_alpha100_c1_200_ridge-minus-within_length_paired_mcse\endcsname{\ensuremath{3.16\times10^{-7}}}
\expandafter\def\csname simaudit@e2_alpha100_c1_200_ridge-over-within_length_ratio_difference\endcsname{0.983}
\expandafter\def\csname simaudit@e2_alpha100_c1_200_ridge-over-within_length_ratio_paired_mcse\endcsname{0.0001935}
\expandafter\def\csname simaudit@e2_alpha100_c1_500_ridge-minus-within_covered_difference\endcsname{-0.001}
\expandafter\def\csname simaudit@e2_alpha100_c1_500_ridge-minus-within_covered_paired_mcse\endcsname{0.0005772}
\expandafter\def\csname simaudit@e2_alpha100_c1_500_ridge-minus-within_lower_miss_difference\endcsname{0.0003333}
\expandafter\def\csname simaudit@e2_alpha100_c1_500_ridge-minus-within_lower_miss_paired_mcse\endcsname{0.0003333}
\expandafter\def\csname simaudit@e2_alpha100_c1_500_ridge-minus-within_upper_miss_difference\endcsname{0.0006667}
\expandafter\def\csname simaudit@e2_alpha100_c1_500_ridge-minus-within_upper_miss_paired_mcse\endcsname{0.0004713}
\expandafter\def\csname simaudit@e2_alpha100_c1_500_ridge-minus-within_length_difference\endcsname{\ensuremath{-2.805\times10^{-6}}}
\expandafter\def\csname simaudit@e2_alpha100_c1_500_ridge-minus-within_length_paired_mcse\endcsname{\ensuremath{2.987\times10^{-8}}}
\expandafter\def\csname simaudit@e2_alpha100_c1_500_ridge-over-within_length_ratio_difference\endcsname{0.9928}
\expandafter\def\csname simaudit@e2_alpha100_c1_500_ridge-over-within_length_ratio_paired_mcse\endcsname{\ensuremath{7.365\times10^{-5}}}
\expandafter\def\csname simaudit@e2_alpha100_c1_1000_ridge-minus-within_covered_difference\endcsname{-0.001}
\expandafter\def\csname simaudit@e2_alpha100_c1_1000_ridge-minus-within_covered_paired_mcse\endcsname{0.0005772}
\expandafter\def\csname simaudit@e2_alpha100_c1_1000_ridge-minus-within_lower_miss_difference\endcsname{0.0006667}
\expandafter\def\csname simaudit@e2_alpha100_c1_1000_ridge-minus-within_lower_miss_paired_mcse\endcsname{0.0004713}
\expandafter\def\csname simaudit@e2_alpha100_c1_1000_ridge-minus-within_upper_miss_difference\endcsname{0.0003333}
\expandafter\def\csname simaudit@e2_alpha100_c1_1000_ridge-minus-within_upper_miss_paired_mcse\endcsname{0.0003333}
\expandafter\def\csname simaudit@e2_alpha100_c1_1000_ridge-minus-within_length_difference\endcsname{\ensuremath{-4.825\times10^{-7}}}
\expandafter\def\csname simaudit@e2_alpha100_c1_1000_ridge-minus-within_length_paired_mcse\endcsname{\ensuremath{5.012\times10^{-9}}}
\expandafter\def\csname simaudit@e2_alpha100_c1_1000_ridge-over-within_length_ratio_difference\endcsname{0.9965}
\expandafter\def\csname simaudit@e2_alpha100_c1_1000_ridge-over-within_length_ratio_paired_mcse\endcsname{\ensuremath{3.591\times10^{-5}}}
\expandafter\def\csname simaudit@e2_alpha100_c1_2000_ridge-minus-within_covered_difference\endcsname{-0.0003333}
\expandafter\def\csname simaudit@e2_alpha100_c1_2000_ridge-minus-within_covered_paired_mcse\endcsname{0.0003333}
\expandafter\def\csname simaudit@e2_alpha100_c1_2000_ridge-minus-within_lower_miss_difference\endcsname{0}
\expandafter\def\csname simaudit@e2_alpha100_c1_2000_ridge-minus-within_lower_miss_paired_mcse\endcsname{0}
\expandafter\def\csname simaudit@e2_alpha100_c1_2000_ridge-minus-within_upper_miss_difference\endcsname{0.0003333}
\expandafter\def\csname simaudit@e2_alpha100_c1_2000_ridge-minus-within_upper_miss_paired_mcse\endcsname{0.0003333}
\expandafter\def\csname simaudit@e2_alpha100_c1_2000_ridge-minus-within_length_difference\endcsname{\ensuremath{-8.75\times10^{-8}}}
\expandafter\def\csname simaudit@e2_alpha100_c1_2000_ridge-minus-within_length_paired_mcse\endcsname{\ensuremath{8.708\times10^{-10}}}
\expandafter\def\csname simaudit@e2_alpha100_c1_2000_ridge-over-within_length_ratio_difference\endcsname{0.9982}
\expandafter\def\csname simaudit@e2_alpha100_c1_2000_ridge-over-within_length_ratio_paired_mcse\endcsname{\ensuremath{1.779\times10^{-5}}}
\expandafter\def\csname simaudit@e2_alpha100_c1_5000_ridge-minus-within_covered_difference\endcsname{0}
\expandafter\def\csname simaudit@e2_alpha100_c1_5000_ridge-minus-within_covered_paired_mcse\endcsname{0}
\expandafter\def\csname simaudit@e2_alpha100_c1_5000_ridge-minus-within_lower_miss_difference\endcsname{0}
\expandafter\def\csname simaudit@e2_alpha100_c1_5000_ridge-minus-within_lower_miss_paired_mcse\endcsname{0}
\expandafter\def\csname simaudit@e2_alpha100_c1_5000_ridge-minus-within_upper_miss_difference\endcsname{0}
\expandafter\def\csname simaudit@e2_alpha100_c1_5000_ridge-minus-within_upper_miss_paired_mcse\endcsname{0}
\expandafter\def\csname simaudit@e2_alpha100_c1_5000_ridge-minus-within_length_difference\endcsname{\ensuremath{-8.938\times10^{-9}}}
\expandafter\def\csname simaudit@e2_alpha100_c1_5000_ridge-minus-within_length_paired_mcse\endcsname{\ensuremath{8.616\times10^{-11}}}
\expandafter\def\csname simaudit@e2_alpha100_c1_5000_ridge-over-within_length_ratio_difference\endcsname{0.9993}
\expandafter\def\csname simaudit@e2_alpha100_c1_5000_ridge-over-within_length_ratio_paired_mcse\endcsname{\ensuremath{7\times10^{-6}}}
\expandafter\def\csname simaudit@e3_elapsed_seconds\endcsname{2157}
\expandafter\def\csname simaudit@e3_reference_seconds\endcsname{120.6}
\expandafter\def\csname simaudit@e3_regeneration_seconds\endcsname{11.25}
\expandafter\def\csname simaudit@e3_sparse_lasso_c1_100_support_recovery_rate\endcsname{0.0574}
\expandafter\def\csname simaudit@e3_sparse_lasso_c1_100_sign_recovery_rate\endcsname{0.0574}
\expandafter\def\csname simaudit@e3_sparse_lasso_c1_100_fold_switching_rate\endcsname{0.9862}
\expandafter\def\csname simaudit@e3_sparse_lasso_c1_100_optimizer_convergence_rate\endcsname{1}
\expandafter\def\csname simaudit@e3_sparse_lasso_c1_100_maximum_kkt_residual\endcsname{\ensuremath{3.338\times10^{-11}}}
\expandafter\def\csname simaudit@e3_sparse_lasso_c1_100_ks_path_to_oracle\endcsname{0.08591}
\expandafter\def\csname simaudit@e3_sparse_lasso_c1_1000_support_recovery_rate\endcsname{0.6564}
\expandafter\def\csname simaudit@e3_sparse_lasso_c1_1000_sign_recovery_rate\endcsname{0.6564}
\expandafter\def\csname simaudit@e3_sparse_lasso_c1_1000_fold_switching_rate\endcsname{0.9798}
\expandafter\def\csname simaudit@e3_sparse_lasso_c1_1000_optimizer_convergence_rate\endcsname{1}
\expandafter\def\csname simaudit@e3_sparse_lasso_c1_1000_maximum_kkt_residual\endcsname{\ensuremath{9.111\times10^{-12}}}
\expandafter\def\csname simaudit@e3_sparse_lasso_c1_1000_ks_path_to_oracle\endcsname{0.01364}
\expandafter\def\csname simaudit@e3_sparse_lasso_c1_10000_support_recovery_rate\endcsname{0.9838}
\expandafter\def\csname simaudit@e3_sparse_lasso_c1_10000_sign_recovery_rate\endcsname{0.9838}
\expandafter\def\csname simaudit@e3_sparse_lasso_c1_10000_fold_switching_rate\endcsname{0.9796}
\expandafter\def\csname simaudit@e3_sparse_lasso_c1_10000_optimizer_convergence_rate\endcsname{1}
\expandafter\def\csname simaudit@e3_sparse_lasso_c1_10000_maximum_kkt_residual\endcsname{\ensuremath{2.972\times10^{-12}}}
\expandafter\def\csname simaudit@e3_sparse_lasso_c1_10000_ks_path_to_oracle\endcsname{0.008467}
\expandafter\def\csname simaudit@e3_sparse_lasso_c1_100000_support_recovery_rate\endcsname{0.994}
\expandafter\def\csname simaudit@e3_sparse_lasso_c1_100000_sign_recovery_rate\endcsname{0.994}
\expandafter\def\csname simaudit@e3_sparse_lasso_c1_100000_fold_switching_rate\endcsname{0.9793}
\expandafter\def\csname simaudit@e3_sparse_lasso_c1_100000_optimizer_convergence_rate\endcsname{1}
\expandafter\def\csname simaudit@e3_sparse_lasso_c1_100000_maximum_kkt_residual\endcsname{\ensuremath{7.322\times10^{-13}}}
\expandafter\def\csname simaudit@e3_sparse_lasso_c1_100000_ks_path_to_oracle\endcsname{0.0274}
\expandafter\def\csname simaudit@e3_sparse_lasso_toeplitz_rho050_c1_100_support_recovery_rate\endcsname{0.0142}
\expandafter\def\csname simaudit@e3_sparse_lasso_toeplitz_rho050_c1_100_sign_recovery_rate\endcsname{0.0134}
\expandafter\def\csname simaudit@e3_sparse_lasso_toeplitz_rho050_c1_100_fold_switching_rate\endcsname{0.984}
\expandafter\def\csname simaudit@e3_sparse_lasso_toeplitz_rho050_c1_100_optimizer_convergence_rate\endcsname{1}
\expandafter\def\csname simaudit@e3_sparse_lasso_toeplitz_rho050_c1_100_maximum_kkt_residual\endcsname{\ensuremath{7.522\times10^{-11}}}
\expandafter\def\csname simaudit@e3_sparse_lasso_toeplitz_rho050_c1_100_ks_path_to_oracle\endcsname{0.07529}
\expandafter\def\csname simaudit@e3_sparse_lasso_toeplitz_rho050_c1_1000_support_recovery_rate\endcsname{0.4038}
\expandafter\def\csname simaudit@e3_sparse_lasso_toeplitz_rho050_c1_1000_sign_recovery_rate\endcsname{0.4038}
\expandafter\def\csname simaudit@e3_sparse_lasso_toeplitz_rho050_c1_1000_fold_switching_rate\endcsname{0.9808}
\expandafter\def\csname simaudit@e3_sparse_lasso_toeplitz_rho050_c1_1000_optimizer_convergence_rate\endcsname{1}
\expandafter\def\csname simaudit@e3_sparse_lasso_toeplitz_rho050_c1_1000_maximum_kkt_residual\endcsname{\ensuremath{3.836\times10^{-11}}}
\expandafter\def\csname simaudit@e3_sparse_lasso_toeplitz_rho050_c1_1000_ks_path_to_oracle\endcsname{0.01349}
\expandafter\def\csname simaudit@e3_sparse_lasso_toeplitz_rho050_c1_10000_support_recovery_rate\endcsname{0.9884}
\expandafter\def\csname simaudit@e3_sparse_lasso_toeplitz_rho050_c1_10000_sign_recovery_rate\endcsname{0.9884}
\expandafter\def\csname simaudit@e3_sparse_lasso_toeplitz_rho050_c1_10000_fold_switching_rate\endcsname{0.9808}
\expandafter\def\csname simaudit@e3_sparse_lasso_toeplitz_rho050_c1_10000_optimizer_convergence_rate\endcsname{1}
\expandafter\def\csname simaudit@e3_sparse_lasso_toeplitz_rho050_c1_10000_maximum_kkt_residual\endcsname{\ensuremath{2.824\times10^{-11}}}
\expandafter\def\csname simaudit@e3_sparse_lasso_toeplitz_rho050_c1_10000_ks_path_to_oracle\endcsname{0.01194}
\expandafter\def\csname simaudit@e3_sparse_lasso_toeplitz_rho050_c1_100000_support_recovery_rate\endcsname{0.9927}
\expandafter\def\csname simaudit@e3_sparse_lasso_toeplitz_rho050_c1_100000_sign_recovery_rate\endcsname{0.9927}
\expandafter\def\csname simaudit@e3_sparse_lasso_toeplitz_rho050_c1_100000_fold_switching_rate\endcsname{0.9813}
\expandafter\def\csname simaudit@e3_sparse_lasso_toeplitz_rho050_c1_100000_optimizer_convergence_rate\endcsname{1}
\expandafter\def\csname simaudit@e3_sparse_lasso_toeplitz_rho050_c1_100000_maximum_kkt_residual\endcsname{\ensuremath{2.96\times10^{-11}}}
\expandafter\def\csname simaudit@e3_sparse_lasso_toeplitz_rho050_c1_100000_ks_path_to_oracle\endcsname{0.01514}
\expandafter\def\csname simaudit@e3_sparse_st_c1_100_support_recovery_rate\endcsname{0.06055}
\expandafter\def\csname simaudit@e3_sparse_st_c1_100_sign_recovery_rate\endcsname{0.0597}
\expandafter\def\csname simaudit@e3_sparse_st_c1_100_fold_switching_rate\endcsname{0.983}
\expandafter\def\csname simaudit@e3_sparse_st_c1_100_optimizer_convergence_rate\endcsname{1}
\expandafter\def\csname simaudit@e3_sparse_st_c1_100_maximum_kkt_residual\endcsname{0}
\expandafter\def\csname simaudit@e3_sparse_st_c1_100_ks_path_to_oracle\endcsname{0.01628}
\expandafter\def\csname simaudit@e3_sparse_st_c1_1000_support_recovery_rate\endcsname{0.6607}
\expandafter\def\csname simaudit@e3_sparse_st_c1_1000_sign_recovery_rate\endcsname{0.6607}
\expandafter\def\csname simaudit@e3_sparse_st_c1_1000_fold_switching_rate\endcsname{0.979}
\expandafter\def\csname simaudit@e3_sparse_st_c1_1000_optimizer_convergence_rate\endcsname{1}
\expandafter\def\csname simaudit@e3_sparse_st_c1_1000_maximum_kkt_residual\endcsname{0}
\expandafter\def\csname simaudit@e3_sparse_st_c1_1000_ks_path_to_oracle\endcsname{0.004998}
\expandafter\def\csname simaudit@e3_sparse_st_c1_10000_support_recovery_rate\endcsname{0.9843}
\expandafter\def\csname simaudit@e3_sparse_st_c1_10000_sign_recovery_rate\endcsname{0.9843}
\expandafter\def\csname simaudit@e3_sparse_st_c1_10000_fold_switching_rate\endcsname{0.978}
\expandafter\def\csname simaudit@e3_sparse_st_c1_10000_optimizer_convergence_rate\endcsname{1}
\expandafter\def\csname simaudit@e3_sparse_st_c1_10000_maximum_kkt_residual\endcsname{0}
\expandafter\def\csname simaudit@e3_sparse_st_c1_10000_ks_path_to_oracle\endcsname{0.006198}
\expandafter\def\csname simaudit@e3_sparse_st_c1_100000_support_recovery_rate\endcsname{0.997}
\expandafter\def\csname simaudit@e3_sparse_st_c1_100000_sign_recovery_rate\endcsname{0.997}
\expandafter\def\csname simaudit@e3_sparse_st_c1_100000_fold_switching_rate\endcsname{0.9734}
\expandafter\def\csname simaudit@e3_sparse_st_c1_100000_optimizer_convergence_rate\endcsname{1}
\expandafter\def\csname simaudit@e3_sparse_st_c1_100000_maximum_kkt_residual\endcsname{0}
\expandafter\def\csname simaudit@e3_sparse_st_c1_100000_ks_path_to_oracle\endcsname{0.01035}
\expandafter\def\csname simaudit@e3_sparse_lasso_c1_100_pathvar_gaussian-minus-conventional_covered_difference\endcsname{0.0405}
\expandafter\def\csname simaudit@e3_sparse_lasso_c1_100_pathvar_gaussian-minus-conventional_covered_paired_mcse\endcsname{0.005093}
\expandafter\def\csname simaudit@e3_sparse_lasso_c1_100_pathvar_gaussian-minus-conventional_lower_miss_difference\endcsname{-0.024}
\expandafter\def\csname simaudit@e3_sparse_lasso_c1_100_pathvar_gaussian-minus-conventional_lower_miss_paired_mcse\endcsname{0.003771}
\expandafter\def\csname simaudit@e3_sparse_lasso_c1_100_pathvar_gaussian-minus-conventional_upper_miss_difference\endcsname{-0.0165}
\expandafter\def\csname simaudit@e3_sparse_lasso_c1_100_pathvar_gaussian-minus-conventional_upper_miss_paired_mcse\endcsname{0.003481}
\expandafter\def\csname simaudit@e3_sparse_lasso_c1_100_pathvar_gaussian-minus-conventional_length_difference\endcsname{0.03894}
\expandafter\def\csname simaudit@e3_sparse_lasso_c1_100_pathvar_gaussian-minus-conventional_length_paired_mcse\endcsname{0.001089}
\expandafter\def\csname simaudit@e3_sparse_lasso_c1_100_pathvar_gaussian-over-conventional_length_ratio_difference\endcsname{1.131}
\expandafter\def\csname simaudit@e3_sparse_lasso_c1_100_pathvar_gaussian-over-conventional_length_ratio_paired_mcse\endcsname{0.003468}
\expandafter\def\csname simaudit@e3_sparse_lasso_c1_100_feasible_path-minus-pathvar_gaussian_covered_difference\endcsname{-0.0035}
\expandafter\def\csname simaudit@e3_sparse_lasso_c1_100_feasible_path-minus-pathvar_gaussian_covered_paired_mcse\endcsname{0.002179}
\expandafter\def\csname simaudit@e3_sparse_lasso_c1_100_feasible_path-minus-pathvar_gaussian_lower_miss_difference\endcsname{-0.002}
\expandafter\def\csname simaudit@e3_sparse_lasso_c1_100_feasible_path-minus-pathvar_gaussian_lower_miss_paired_mcse\endcsname{0.001414}
\expandafter\def\csname simaudit@e3_sparse_lasso_c1_100_feasible_path-minus-pathvar_gaussian_upper_miss_difference\endcsname{0.0055}
\expandafter\def\csname simaudit@e3_sparse_lasso_c1_100_feasible_path-minus-pathvar_gaussian_upper_miss_paired_mcse\endcsname{0.001654}
\expandafter\def\csname simaudit@e3_sparse_lasso_c1_100_feasible_path-minus-pathvar_gaussian_length_difference\endcsname{-0.001659}
\expandafter\def\csname simaudit@e3_sparse_lasso_c1_100_feasible_path-minus-pathvar_gaussian_length_paired_mcse\endcsname{\ensuremath{7.674\times10^{-5}}}
\expandafter\def\csname simaudit@e3_sparse_lasso_c1_100_feasible_path-over-pathvar_gaussian_length_ratio_difference\endcsname{0.9957}
\expandafter\def\csname simaudit@e3_sparse_lasso_c1_100_feasible_path-over-pathvar_gaussian_length_ratio_paired_mcse\endcsname{0.0001972}
\expandafter\def\csname simaudit@e3_sparse_lasso_c1_100_wf_pathshape-minus-conventional_covered_difference\endcsname{-0.002}
\expandafter\def\csname simaudit@e3_sparse_lasso_c1_100_wf_pathshape-minus-conventional_covered_paired_mcse\endcsname{0.002345}
\expandafter\def\csname simaudit@e3_sparse_lasso_c1_100_wf_pathshape-minus-conventional_lower_miss_difference\endcsname{-0.004}
\expandafter\def\csname simaudit@e3_sparse_lasso_c1_100_wf_pathshape-minus-conventional_lower_miss_paired_mcse\endcsname{0.001412}
\expandafter\def\csname simaudit@e3_sparse_lasso_c1_100_wf_pathshape-minus-conventional_upper_miss_difference\endcsname{0.006}
\expandafter\def\csname simaudit@e3_sparse_lasso_c1_100_wf_pathshape-minus-conventional_upper_miss_paired_mcse\endcsname{0.001866}
\expandafter\def\csname simaudit@e3_sparse_lasso_c1_100_wf_pathshape-minus-conventional_length_difference\endcsname{-0.001477}
\expandafter\def\csname simaudit@e3_sparse_lasso_c1_100_wf_pathshape-minus-conventional_length_paired_mcse\endcsname{\ensuremath{6.966\times10^{-5}}}
\expandafter\def\csname simaudit@e3_sparse_lasso_c1_100_wf_pathshape-over-conventional_length_ratio_difference\endcsname{0.9957}
\expandafter\def\csname simaudit@e3_sparse_lasso_c1_100_wf_pathshape-over-conventional_length_ratio_paired_mcse\endcsname{0.0001972}
\expandafter\def\csname simaudit@e3_sparse_lasso_c1_100_oracle_path-minus-oracle_gaussian_covered_difference\endcsname{0.0005}
\expandafter\def\csname simaudit@e3_sparse_lasso_c1_100_oracle_path-minus-oracle_gaussian_covered_paired_mcse\endcsname{0.002785}
\expandafter\def\csname simaudit@e3_sparse_lasso_c1_100_oracle_path-minus-oracle_gaussian_lower_miss_difference\endcsname{-0.008}
\expandafter\def\csname simaudit@e3_sparse_lasso_c1_100_oracle_path-minus-oracle_gaussian_lower_miss_paired_mcse\endcsname{0.001992}
\expandafter\def\csname simaudit@e3_sparse_lasso_c1_100_oracle_path-minus-oracle_gaussian_upper_miss_difference\endcsname{0.0075}
\expandafter\def\csname simaudit@e3_sparse_lasso_c1_100_oracle_path-minus-oracle_gaussian_upper_miss_paired_mcse\endcsname{0.00193}
\expandafter\def\csname simaudit@e3_sparse_lasso_c1_100_oracle_path-minus-oracle_gaussian_length_difference\endcsname{-0.001535}
\expandafter\def\csname simaudit@e3_sparse_lasso_c1_100_oracle_path-minus-oracle_gaussian_length_paired_mcse\endcsname{\ensuremath{8.015\times10^{-19}}}
\expandafter\def\csname simaudit@e3_sparse_lasso_c1_100_oracle_path-over-oracle_gaussian_length_ratio_difference\endcsname{0.9958}
\expandafter\def\csname simaudit@e3_sparse_lasso_c1_100_oracle_path-over-oracle_gaussian_length_ratio_paired_mcse\endcsname{\ensuremath{3.907\times10^{-18}}}
\expandafter\def\csname simaudit@e3_sparse_lasso_c1_100_feasible_path-minus-bonferroni_covered_difference\endcsname{-0.1295}
\expandafter\def\csname simaudit@e3_sparse_lasso_c1_100_feasible_path-minus-bonferroni_covered_paired_mcse\endcsname{0.00751}
\expandafter\def\csname simaudit@e3_sparse_lasso_c1_100_feasible_path-minus-bonferroni_lower_miss_difference\endcsname{0.0495}
\expandafter\def\csname simaudit@e3_sparse_lasso_c1_100_feasible_path-minus-bonferroni_lower_miss_paired_mcse\endcsname{0.004851}
\expandafter\def\csname simaudit@e3_sparse_lasso_c1_100_feasible_path-minus-bonferroni_upper_miss_difference\endcsname{0.08}
\expandafter\def\csname simaudit@e3_sparse_lasso_c1_100_feasible_path-minus-bonferroni_upper_miss_paired_mcse\endcsname{0.006068}
\expandafter\def\csname simaudit@e3_sparse_lasso_c1_100_feasible_path-minus-bonferroni_length_difference\endcsname{-138.7}
\expandafter\def\csname simaudit@e3_sparse_lasso_c1_100_feasible_path-minus-bonferroni_length_paired_mcse\endcsname{0.6039}
\expandafter\def\csname simaudit@e3_sparse_lasso_c1_100_feasible_path-over-bonferroni_length_ratio_difference\endcsname{0.002824}
\expandafter\def\csname simaudit@e3_sparse_lasso_c1_100_feasible_path-over-bonferroni_length_ratio_paired_mcse\endcsname{\ensuremath{8.654\times10^{-6}}}
\expandafter\def\csname simaudit@e3_sparse_lasso_c1_1000_pathvar_gaussian-minus-conventional_covered_difference\endcsname{0.1}
\expandafter\def\csname simaudit@e3_sparse_lasso_c1_1000_pathvar_gaussian-minus-conventional_covered_paired_mcse\endcsname{0.00671}
\expandafter\def\csname simaudit@e3_sparse_lasso_c1_1000_pathvar_gaussian-minus-conventional_lower_miss_difference\endcsname{-0.054}
\expandafter\def\csname simaudit@e3_sparse_lasso_c1_1000_pathvar_gaussian-minus-conventional_lower_miss_paired_mcse\endcsname{0.005055}
\expandafter\def\csname simaudit@e3_sparse_lasso_c1_1000_pathvar_gaussian-minus-conventional_upper_miss_difference\endcsname{-0.046}
\expandafter\def\csname simaudit@e3_sparse_lasso_c1_1000_pathvar_gaussian-minus-conventional_upper_miss_paired_mcse\endcsname{0.004685}
\expandafter\def\csname simaudit@e3_sparse_lasso_c1_1000_pathvar_gaussian-minus-conventional_length_difference\endcsname{0.002925}
\expandafter\def\csname simaudit@e3_sparse_lasso_c1_1000_pathvar_gaussian-minus-conventional_length_paired_mcse\endcsname{\ensuremath{9.544\times10^{-6}}}
\expandafter\def\csname simaudit@e3_sparse_lasso_c1_1000_pathvar_gaussian-over-conventional_length_ratio_difference\endcsname{1.338}
\expandafter\def\csname simaudit@e3_sparse_lasso_c1_1000_pathvar_gaussian-over-conventional_length_ratio_paired_mcse\endcsname{0.001317}
\expandafter\def\csname simaudit@e3_sparse_lasso_c1_1000_feasible_path-minus-pathvar_gaussian_covered_difference\endcsname{-0.003}
\expandafter\def\csname simaudit@e3_sparse_lasso_c1_1000_feasible_path-minus-pathvar_gaussian_covered_paired_mcse\endcsname{0.002121}
\expandafter\def\csname simaudit@e3_sparse_lasso_c1_1000_feasible_path-minus-pathvar_gaussian_lower_miss_difference\endcsname{-0.003}
\expandafter\def\csname simaudit@e3_sparse_lasso_c1_1000_feasible_path-minus-pathvar_gaussian_lower_miss_paired_mcse\endcsname{0.001223}
\expandafter\def\csname simaudit@e3_sparse_lasso_c1_1000_feasible_path-minus-pathvar_gaussian_upper_miss_difference\endcsname{0.006}
\expandafter\def\csname simaudit@e3_sparse_lasso_c1_1000_feasible_path-minus-pathvar_gaussian_upper_miss_paired_mcse\endcsname{0.001727}
\expandafter\def\csname simaudit@e3_sparse_lasso_c1_1000_feasible_path-minus-pathvar_gaussian_length_difference\endcsname{\ensuremath{-6.161\times10^{-5}}}
\expandafter\def\csname simaudit@e3_sparse_lasso_c1_1000_feasible_path-minus-pathvar_gaussian_length_paired_mcse\endcsname{\ensuremath{2.266\times10^{-6}}}
\expandafter\def\csname simaudit@e3_sparse_lasso_c1_1000_feasible_path-over-pathvar_gaussian_length_ratio_difference\endcsname{0.9947}
\expandafter\def\csname simaudit@e3_sparse_lasso_c1_1000_feasible_path-over-pathvar_gaussian_length_ratio_paired_mcse\endcsname{0.0001946}
\expandafter\def\csname simaudit@e3_sparse_lasso_c1_1000_wf_pathshape-minus-conventional_covered_difference\endcsname{-0.003}
\expandafter\def\csname simaudit@e3_sparse_lasso_c1_1000_wf_pathshape-minus-conventional_covered_paired_mcse\endcsname{0.002121}
\expandafter\def\csname simaudit@e3_sparse_lasso_c1_1000_wf_pathshape-minus-conventional_lower_miss_difference\endcsname{-0.003}
\expandafter\def\csname simaudit@e3_sparse_lasso_c1_1000_wf_pathshape-minus-conventional_lower_miss_paired_mcse\endcsname{0.001223}
\expandafter\def\csname simaudit@e3_sparse_lasso_c1_1000_wf_pathshape-minus-conventional_upper_miss_difference\endcsname{0.006}
\expandafter\def\csname simaudit@e3_sparse_lasso_c1_1000_wf_pathshape-minus-conventional_upper_miss_paired_mcse\endcsname{0.001727}
\expandafter\def\csname simaudit@e3_sparse_lasso_c1_1000_wf_pathshape-minus-conventional_length_difference\endcsname{\ensuremath{-4.606\times10^{-5}}}
\expandafter\def\csname simaudit@e3_sparse_lasso_c1_1000_wf_pathshape-minus-conventional_length_paired_mcse\endcsname{\ensuremath{1.694\times10^{-6}}}
\expandafter\def\csname simaudit@e3_sparse_lasso_c1_1000_wf_pathshape-over-conventional_length_ratio_difference\endcsname{0.9947}
\expandafter\def\csname simaudit@e3_sparse_lasso_c1_1000_wf_pathshape-over-conventional_length_ratio_paired_mcse\endcsname{0.0001946}
\expandafter\def\csname simaudit@e3_sparse_lasso_c1_1000_oracle_path-minus-oracle_gaussian_covered_difference\endcsname{0.0005}
\expandafter\def\csname simaudit@e3_sparse_lasso_c1_1000_oracle_path-minus-oracle_gaussian_covered_paired_mcse\endcsname{0.00218}
\expandafter\def\csname simaudit@e3_sparse_lasso_c1_1000_oracle_path-minus-oracle_gaussian_lower_miss_difference\endcsname{-0.005}
\expandafter\def\csname simaudit@e3_sparse_lasso_c1_1000_oracle_path-minus-oracle_gaussian_lower_miss_paired_mcse\endcsname{0.001578}
\expandafter\def\csname simaudit@e3_sparse_lasso_c1_1000_oracle_path-minus-oracle_gaussian_upper_miss_difference\endcsname{0.0045}
\expandafter\def\csname simaudit@e3_sparse_lasso_c1_1000_oracle_path-minus-oracle_gaussian_upper_miss_paired_mcse\endcsname{0.001497}
\expandafter\def\csname simaudit@e3_sparse_lasso_c1_1000_oracle_path-minus-oracle_gaussian_length_difference\endcsname{\ensuremath{-4.854\times10^{-5}}}
\expandafter\def\csname simaudit@e3_sparse_lasso_c1_1000_oracle_path-minus-oracle_gaussian_length_paired_mcse\endcsname{\ensuremath{1.733\times10^{-20}}}
\expandafter\def\csname simaudit@e3_sparse_lasso_c1_1000_oracle_path-over-oracle_gaussian_length_ratio_difference\endcsname{0.9958}
\expandafter\def\csname simaudit@e3_sparse_lasso_c1_1000_oracle_path-over-oracle_gaussian_length_ratio_paired_mcse\endcsname{\ensuremath{4.336\times10^{-18}}}
\expandafter\def\csname simaudit@e3_sparse_lasso_c1_1000_feasible_path-minus-bonferroni_covered_difference\endcsname{-0.0505}
\expandafter\def\csname simaudit@e3_sparse_lasso_c1_1000_feasible_path-minus-bonferroni_covered_paired_mcse\endcsname{0.004898}
\expandafter\def\csname simaudit@e3_sparse_lasso_c1_1000_feasible_path-minus-bonferroni_lower_miss_difference\endcsname{0.0225}
\expandafter\def\csname simaudit@e3_sparse_lasso_c1_1000_feasible_path-minus-bonferroni_lower_miss_paired_mcse\endcsname{0.003317}
\expandafter\def\csname simaudit@e3_sparse_lasso_c1_1000_feasible_path-minus-bonferroni_upper_miss_difference\endcsname{0.028}
\expandafter\def\csname simaudit@e3_sparse_lasso_c1_1000_feasible_path-minus-bonferroni_upper_miss_paired_mcse\endcsname{0.00369}
\expandafter\def\csname simaudit@e3_sparse_lasso_c1_1000_feasible_path-minus-bonferroni_length_difference\endcsname{-40.44}
\expandafter\def\csname simaudit@e3_sparse_lasso_c1_1000_feasible_path-minus-bonferroni_length_paired_mcse\endcsname{0.05404}
\expandafter\def\csname simaudit@e3_sparse_lasso_c1_1000_feasible_path-over-bonferroni_length_ratio_difference\endcsname{0.0002866}
\expandafter\def\csname simaudit@e3_sparse_lasso_c1_1000_feasible_path-over-bonferroni_length_ratio_paired_mcse\endcsname{\ensuremath{3.28\times10^{-7}}}
\expandafter\def\csname simaudit@e3_sparse_lasso_c1_10000_pathvar_gaussian-minus-conventional_covered_difference\endcsname{0.104}
\expandafter\def\csname simaudit@e3_sparse_lasso_c1_10000_pathvar_gaussian-minus-conventional_covered_paired_mcse\endcsname{0.006828}
\expandafter\def\csname simaudit@e3_sparse_lasso_c1_10000_pathvar_gaussian-minus-conventional_lower_miss_difference\endcsname{-0.051}
\expandafter\def\csname simaudit@e3_sparse_lasso_c1_10000_pathvar_gaussian-minus-conventional_lower_miss_paired_mcse\endcsname{0.004921}
\expandafter\def\csname simaudit@e3_sparse_lasso_c1_10000_pathvar_gaussian-minus-conventional_upper_miss_difference\endcsname{-0.053}
\expandafter\def\csname simaudit@e3_sparse_lasso_c1_10000_pathvar_gaussian-minus-conventional_upper_miss_paired_mcse\endcsname{0.005011}
\expandafter\def\csname simaudit@e3_sparse_lasso_c1_10000_pathvar_gaussian-minus-conventional_length_difference\endcsname{\ensuremath{9.477\times10^{-5}}}
\expandafter\def\csname simaudit@e3_sparse_lasso_c1_10000_pathvar_gaussian-minus-conventional_length_paired_mcse\endcsname{\ensuremath{1.412\times10^{-7}}}
\expandafter\def\csname simaudit@e3_sparse_lasso_c1_10000_pathvar_gaussian-over-conventional_length_ratio_difference\endcsname{1.352}
\expandafter\def\csname simaudit@e3_sparse_lasso_c1_10000_pathvar_gaussian-over-conventional_length_ratio_paired_mcse\endcsname{0.0006456}
\expandafter\def\csname simaudit@e3_sparse_lasso_c1_10000_feasible_path-minus-pathvar_gaussian_covered_difference\endcsname{-0.0025}
\expandafter\def\csname simaudit@e3_sparse_lasso_c1_10000_feasible_path-minus-pathvar_gaussian_covered_paired_mcse\endcsname{0.001499}
\expandafter\def\csname simaudit@e3_sparse_lasso_c1_10000_feasible_path-minus-pathvar_gaussian_lower_miss_difference\endcsname{-0.001}
\expandafter\def\csname simaudit@e3_sparse_lasso_c1_10000_feasible_path-minus-pathvar_gaussian_lower_miss_paired_mcse\endcsname{0.0007069}
\expandafter\def\csname simaudit@e3_sparse_lasso_c1_10000_feasible_path-minus-pathvar_gaussian_upper_miss_difference\endcsname{0.0035}
\expandafter\def\csname simaudit@e3_sparse_lasso_c1_10000_feasible_path-minus-pathvar_gaussian_upper_miss_paired_mcse\endcsname{0.001321}
\expandafter\def\csname simaudit@e3_sparse_lasso_c1_10000_feasible_path-minus-pathvar_gaussian_length_difference\endcsname{\ensuremath{-2.048\times10^{-6}}}
\expandafter\def\csname simaudit@e3_sparse_lasso_c1_10000_feasible_path-minus-pathvar_gaussian_length_paired_mcse\endcsname{\ensuremath{7.121\times10^{-8}}}
\expandafter\def\csname simaudit@e3_sparse_lasso_c1_10000_feasible_path-over-pathvar_gaussian_length_ratio_difference\endcsname{0.9944}
\expandafter\def\csname simaudit@e3_sparse_lasso_c1_10000_feasible_path-over-pathvar_gaussian_length_ratio_paired_mcse\endcsname{0.0001956}
\expandafter\def\csname simaudit@e3_sparse_lasso_c1_10000_wf_pathshape-minus-conventional_covered_difference\endcsname{-0.001}
\expandafter\def\csname simaudit@e3_sparse_lasso_c1_10000_wf_pathshape-minus-conventional_covered_paired_mcse\endcsname{0.002739}
\expandafter\def\csname simaudit@e3_sparse_lasso_c1_10000_wf_pathshape-minus-conventional_lower_miss_difference\endcsname{-0.007}
\expandafter\def\csname simaudit@e3_sparse_lasso_c1_10000_wf_pathshape-minus-conventional_lower_miss_paired_mcse\endcsname{0.001865}
\expandafter\def\csname simaudit@e3_sparse_lasso_c1_10000_wf_pathshape-minus-conventional_upper_miss_difference\endcsname{0.008}
\expandafter\def\csname simaudit@e3_sparse_lasso_c1_10000_wf_pathshape-minus-conventional_upper_miss_paired_mcse\endcsname{0.001992}
\expandafter\def\csname simaudit@e3_sparse_lasso_c1_10000_wf_pathshape-minus-conventional_length_difference\endcsname{\ensuremath{-1.513\times10^{-6}}}
\expandafter\def\csname simaudit@e3_sparse_lasso_c1_10000_wf_pathshape-minus-conventional_length_paired_mcse\endcsname{\ensuremath{5.273\times10^{-8}}}
\expandafter\def\csname simaudit@e3_sparse_lasso_c1_10000_wf_pathshape-over-conventional_length_ratio_difference\endcsname{0.9944}
\expandafter\def\csname simaudit@e3_sparse_lasso_c1_10000_wf_pathshape-over-conventional_length_ratio_paired_mcse\endcsname{0.0001956}
\expandafter\def\csname simaudit@e3_sparse_lasso_c1_10000_oracle_path-minus-oracle_gaussian_covered_difference\endcsname{-0.0005}
\expandafter\def\csname simaudit@e3_sparse_lasso_c1_10000_oracle_path-minus-oracle_gaussian_covered_paired_mcse\endcsname{0.0015}
\expandafter\def\csname simaudit@e3_sparse_lasso_c1_10000_oracle_path-minus-oracle_gaussian_lower_miss_difference\endcsname{-0.002}
\expandafter\def\csname simaudit@e3_sparse_lasso_c1_10000_oracle_path-minus-oracle_gaussian_lower_miss_paired_mcse\endcsname{0.0009992}
\expandafter\def\csname simaudit@e3_sparse_lasso_c1_10000_oracle_path-minus-oracle_gaussian_upper_miss_difference\endcsname{0.0025}
\expandafter\def\csname simaudit@e3_sparse_lasso_c1_10000_oracle_path-minus-oracle_gaussian_upper_miss_paired_mcse\endcsname{0.001117}
\expandafter\def\csname simaudit@e3_sparse_lasso_c1_10000_oracle_path-minus-oracle_gaussian_length_difference\endcsname{\ensuremath{-1.535\times10^{-6}}}
\expandafter\def\csname simaudit@e3_sparse_lasso_c1_10000_oracle_path-minus-oracle_gaussian_length_paired_mcse\endcsname{\ensuremath{4.968\times10^{-22}}}
\expandafter\def\csname simaudit@e3_sparse_lasso_c1_10000_oracle_path-over-oracle_gaussian_length_ratio_difference\endcsname{0.9958}
\expandafter\def\csname simaudit@e3_sparse_lasso_c1_10000_oracle_path-over-oracle_gaussian_length_ratio_paired_mcse\endcsname{\ensuremath{4.086\times10^{-18}}}
\expandafter\def\csname simaudit@e3_sparse_lasso_c1_10000_feasible_path-minus-bonferroni_covered_difference\endcsname{-0.053}
\expandafter\def\csname simaudit@e3_sparse_lasso_c1_10000_feasible_path-minus-bonferroni_covered_paired_mcse\endcsname{0.005011}
\expandafter\def\csname simaudit@e3_sparse_lasso_c1_10000_feasible_path-minus-bonferroni_lower_miss_difference\endcsname{0.0295}
\expandafter\def\csname simaudit@e3_sparse_lasso_c1_10000_feasible_path-minus-bonferroni_lower_miss_paired_mcse\endcsname{0.003784}
\expandafter\def\csname simaudit@e3_sparse_lasso_c1_10000_feasible_path-minus-bonferroni_upper_miss_difference\endcsname{0.0235}
\expandafter\def\csname simaudit@e3_sparse_lasso_c1_10000_feasible_path-minus-bonferroni_upper_miss_paired_mcse\endcsname{0.003388}
\expandafter\def\csname simaudit@e3_sparse_lasso_c1_10000_feasible_path-minus-bonferroni_length_difference\endcsname{-12.69}
\expandafter\def\csname simaudit@e3_sparse_lasso_c1_10000_feasible_path-minus-bonferroni_length_paired_mcse\endcsname{0.005457}
\expandafter\def\csname simaudit@e3_sparse_lasso_c1_10000_feasible_path-over-bonferroni_length_ratio_difference\endcsname{\ensuremath{2.854\times10^{-5}}}
\expandafter\def\csname simaudit@e3_sparse_lasso_c1_10000_feasible_path-over-bonferroni_length_ratio_paired_mcse\endcsname{\ensuremath{1.308\times10^{-8}}}
\expandafter\def\csname simaudit@e3_sparse_lasso_c1_100000_pathvar_gaussian-minus-conventional_covered_difference\endcsname{0.1}
\expandafter\def\csname simaudit@e3_sparse_lasso_c1_100000_pathvar_gaussian-minus-conventional_covered_paired_mcse\endcsname{0.007749}
\expandafter\def\csname simaudit@e3_sparse_lasso_c1_100000_pathvar_gaussian-minus-conventional_lower_miss_difference\endcsname{-0.05}
\expandafter\def\csname simaudit@e3_sparse_lasso_c1_100000_pathvar_gaussian-minus-conventional_lower_miss_paired_mcse\endcsname{0.005629}
\expandafter\def\csname simaudit@e3_sparse_lasso_c1_100000_pathvar_gaussian-minus-conventional_upper_miss_difference\endcsname{-0.05}
\expandafter\def\csname simaudit@e3_sparse_lasso_c1_100000_pathvar_gaussian-minus-conventional_upper_miss_paired_mcse\endcsname{0.005629}
\expandafter\def\csname simaudit@e3_sparse_lasso_c1_100000_pathvar_gaussian-minus-conventional_length_difference\endcsname{\ensuremath{3.007\times10^{-6}}}
\expandafter\def\csname simaudit@e3_sparse_lasso_c1_100000_pathvar_gaussian-minus-conventional_length_paired_mcse\endcsname{\ensuremath{4.514\times10^{-9}}}
\expandafter\def\csname simaudit@e3_sparse_lasso_c1_100000_pathvar_gaussian-over-conventional_length_ratio_difference\endcsname{1.354}
\expandafter\def\csname simaudit@e3_sparse_lasso_c1_100000_pathvar_gaussian-over-conventional_length_ratio_paired_mcse\endcsname{0.0006486}
\expandafter\def\csname simaudit@e3_sparse_lasso_c1_100000_feasible_path-minus-pathvar_gaussian_covered_difference\endcsname{0.001333}
\expandafter\def\csname simaudit@e3_sparse_lasso_c1_100000_feasible_path-minus-pathvar_gaussian_covered_paired_mcse\endcsname{0.002109}
\expandafter\def\csname simaudit@e3_sparse_lasso_c1_100000_feasible_path-minus-pathvar_gaussian_lower_miss_difference\endcsname{-0.004}
\expandafter\def\csname simaudit@e3_sparse_lasso_c1_100000_feasible_path-minus-pathvar_gaussian_lower_miss_paired_mcse\endcsname{0.00163}
\expandafter\def\csname simaudit@e3_sparse_lasso_c1_100000_feasible_path-minus-pathvar_gaussian_upper_miss_difference\endcsname{0.002667}
\expandafter\def\csname simaudit@e3_sparse_lasso_c1_100000_feasible_path-minus-pathvar_gaussian_upper_miss_paired_mcse\endcsname{0.001332}
\expandafter\def\csname simaudit@e3_sparse_lasso_c1_100000_feasible_path-minus-pathvar_gaussian_length_difference\endcsname{\ensuremath{-6.031\times10^{-8}}}
\expandafter\def\csname simaudit@e3_sparse_lasso_c1_100000_feasible_path-minus-pathvar_gaussian_length_paired_mcse\endcsname{\ensuremath{2.555\times10^{-9}}}
\expandafter\def\csname simaudit@e3_sparse_lasso_c1_100000_feasible_path-over-pathvar_gaussian_length_ratio_difference\endcsname{0.9948}
\expandafter\def\csname simaudit@e3_sparse_lasso_c1_100000_feasible_path-over-pathvar_gaussian_length_ratio_paired_mcse\endcsname{0.000222}
\expandafter\def\csname simaudit@e3_sparse_lasso_c1_100000_wf_pathshape-minus-conventional_covered_difference\endcsname{-0.006667}
\expandafter\def\csname simaudit@e3_sparse_lasso_c1_100000_wf_pathshape-minus-conventional_covered_paired_mcse\endcsname{0.003263}
\expandafter\def\csname simaudit@e3_sparse_lasso_c1_100000_wf_pathshape-minus-conventional_lower_miss_difference\endcsname{-0.004667}
\expandafter\def\csname simaudit@e3_sparse_lasso_c1_100000_wf_pathshape-minus-conventional_lower_miss_paired_mcse\endcsname{0.00176}
\expandafter\def\csname simaudit@e3_sparse_lasso_c1_100000_wf_pathshape-minus-conventional_upper_miss_difference\endcsname{0.01133}
\expandafter\def\csname simaudit@e3_sparse_lasso_c1_100000_wf_pathshape-minus-conventional_upper_miss_paired_mcse\endcsname{0.002734}
\expandafter\def\csname simaudit@e3_sparse_lasso_c1_100000_wf_pathshape-minus-conventional_length_difference\endcsname{\ensuremath{-4.455\times10^{-8}}}
\expandafter\def\csname simaudit@e3_sparse_lasso_c1_100000_wf_pathshape-minus-conventional_length_paired_mcse\endcsname{\ensuremath{1.888\times10^{-9}}}
\expandafter\def\csname simaudit@e3_sparse_lasso_c1_100000_wf_pathshape-over-conventional_length_ratio_difference\endcsname{0.9948}
\expandafter\def\csname simaudit@e3_sparse_lasso_c1_100000_wf_pathshape-over-conventional_length_ratio_paired_mcse\endcsname{0.000222}
\expandafter\def\csname simaudit@e3_sparse_lasso_c1_100000_oracle_path-minus-oracle_gaussian_covered_difference\endcsname{0}
\expandafter\def\csname simaudit@e3_sparse_lasso_c1_100000_oracle_path-minus-oracle_gaussian_covered_paired_mcse\endcsname{0.00231}
\expandafter\def\csname simaudit@e3_sparse_lasso_c1_100000_oracle_path-minus-oracle_gaussian_lower_miss_difference\endcsname{-0.004}
\expandafter\def\csname simaudit@e3_sparse_lasso_c1_100000_oracle_path-minus-oracle_gaussian_lower_miss_paired_mcse\endcsname{0.00163}
\expandafter\def\csname simaudit@e3_sparse_lasso_c1_100000_oracle_path-minus-oracle_gaussian_upper_miss_difference\endcsname{0.004}
\expandafter\def\csname simaudit@e3_sparse_lasso_c1_100000_oracle_path-minus-oracle_gaussian_upper_miss_paired_mcse\endcsname{0.00163}
\expandafter\def\csname simaudit@e3_sparse_lasso_c1_100000_oracle_path-minus-oracle_gaussian_length_difference\endcsname{\ensuremath{-4.854\times10^{-8}}}
\expandafter\def\csname simaudit@e3_sparse_lasso_c1_100000_oracle_path-minus-oracle_gaussian_length_paired_mcse\endcsname{0}
\expandafter\def\csname simaudit@e3_sparse_lasso_c1_100000_oracle_path-over-oracle_gaussian_length_ratio_difference\endcsname{0.9958}
\expandafter\def\csname simaudit@e3_sparse_lasso_c1_100000_oracle_path-over-oracle_gaussian_length_ratio_paired_mcse\endcsname{\ensuremath{2.868\times10^{-18}}}
\expandafter\def\csname simaudit@e3_sparse_lasso_c1_100000_feasible_path-minus-bonferroni_covered_difference\endcsname{-0.04667}
\expandafter\def\csname simaudit@e3_sparse_lasso_c1_100000_feasible_path-minus-bonferroni_covered_paired_mcse\endcsname{0.005448}
\expandafter\def\csname simaudit@e3_sparse_lasso_c1_100000_feasible_path-minus-bonferroni_lower_miss_difference\endcsname{0.02267}
\expandafter\def\csname simaudit@e3_sparse_lasso_c1_100000_feasible_path-minus-bonferroni_lower_miss_paired_mcse\endcsname{0.003844}
\expandafter\def\csname simaudit@e3_sparse_lasso_c1_100000_feasible_path-minus-bonferroni_upper_miss_difference\endcsname{0.024}
\expandafter\def\csname simaudit@e3_sparse_lasso_c1_100000_feasible_path-minus-bonferroni_upper_miss_paired_mcse\endcsname{0.003953}
\expandafter\def\csname simaudit@e3_sparse_lasso_c1_100000_feasible_path-minus-bonferroni_length_difference\endcsname{-4.01}
\expandafter\def\csname simaudit@e3_sparse_lasso_c1_100000_feasible_path-minus-bonferroni_length_paired_mcse\endcsname{0.0006013}
\expandafter\def\csname simaudit@e3_sparse_lasso_c1_100000_feasible_path-over-bonferroni_length_ratio_difference\endcsname{\ensuremath{2.856\times10^{-6}}}
\expandafter\def\csname simaudit@e3_sparse_lasso_c1_100000_feasible_path-over-bonferroni_length_ratio_paired_mcse\endcsname{\ensuremath{1.025\times10^{-9}}}
\expandafter\def\csname simaudit@e3_sparse_lasso_toeplitz_rho050_c1_100_pathvar_gaussian-minus-conventional_covered_difference\endcsname{0.035}
\expandafter\def\csname simaudit@e3_sparse_lasso_toeplitz_rho050_c1_100_pathvar_gaussian-minus-conventional_covered_paired_mcse\endcsname{0.005187}
\expandafter\def\csname simaudit@e3_sparse_lasso_toeplitz_rho050_c1_100_pathvar_gaussian-minus-conventional_lower_miss_difference\endcsname{-0.0305}
\expandafter\def\csname simaudit@e3_sparse_lasso_toeplitz_rho050_c1_100_pathvar_gaussian-minus-conventional_lower_miss_paired_mcse\endcsname{0.004036}
\expandafter\def\csname simaudit@e3_sparse_lasso_toeplitz_rho050_c1_100_pathvar_gaussian-minus-conventional_upper_miss_difference\endcsname{-0.0045}
\expandafter\def\csname simaudit@e3_sparse_lasso_toeplitz_rho050_c1_100_pathvar_gaussian-minus-conventional_upper_miss_paired_mcse\endcsname{0.003278}
\expandafter\def\csname simaudit@e3_sparse_lasso_toeplitz_rho050_c1_100_pathvar_gaussian-minus-conventional_length_difference\endcsname{0.04828}
\expandafter\def\csname simaudit@e3_sparse_lasso_toeplitz_rho050_c1_100_pathvar_gaussian-minus-conventional_length_paired_mcse\endcsname{0.00165}
\expandafter\def\csname simaudit@e3_sparse_lasso_toeplitz_rho050_c1_100_pathvar_gaussian-over-conventional_length_ratio_difference\endcsname{1.129}
\expandafter\def\csname simaudit@e3_sparse_lasso_toeplitz_rho050_c1_100_pathvar_gaussian-over-conventional_length_ratio_paired_mcse\endcsname{0.00401}
\expandafter\def\csname simaudit@e3_sparse_lasso_toeplitz_rho050_c1_100_feasible_path-minus-pathvar_gaussian_covered_difference\endcsname{-0.0015}
\expandafter\def\csname simaudit@e3_sparse_lasso_toeplitz_rho050_c1_100_feasible_path-minus-pathvar_gaussian_covered_paired_mcse\endcsname{0.001803}
\expandafter\def\csname simaudit@e3_sparse_lasso_toeplitz_rho050_c1_100_feasible_path-minus-pathvar_gaussian_lower_miss_difference\endcsname{0.0005}
\expandafter\def\csname simaudit@e3_sparse_lasso_toeplitz_rho050_c1_100_feasible_path-minus-pathvar_gaussian_lower_miss_paired_mcse\endcsname{0.001323}
\expandafter\def\csname simaudit@e3_sparse_lasso_toeplitz_rho050_c1_100_feasible_path-minus-pathvar_gaussian_upper_miss_difference\endcsname{0.001}
\expandafter\def\csname simaudit@e3_sparse_lasso_toeplitz_rho050_c1_100_feasible_path-minus-pathvar_gaussian_upper_miss_paired_mcse\endcsname{0.001225}
\expandafter\def\csname simaudit@e3_sparse_lasso_toeplitz_rho050_c1_100_feasible_path-minus-pathvar_gaussian_length_difference\endcsname{-0.001459}
\expandafter\def\csname simaudit@e3_sparse_lasso_toeplitz_rho050_c1_100_feasible_path-minus-pathvar_gaussian_length_paired_mcse\endcsname{0.0001063}
\expandafter\def\csname simaudit@e3_sparse_lasso_toeplitz_rho050_c1_100_feasible_path-over-pathvar_gaussian_length_ratio_difference\endcsname{0.9971}
\expandafter\def\csname simaudit@e3_sparse_lasso_toeplitz_rho050_c1_100_feasible_path-over-pathvar_gaussian_length_ratio_paired_mcse\endcsname{0.0002059}
\expandafter\def\csname simaudit@e3_sparse_lasso_toeplitz_rho050_c1_100_wf_pathshape-minus-conventional_covered_difference\endcsname{0}
\expandafter\def\csname simaudit@e3_sparse_lasso_toeplitz_rho050_c1_100_wf_pathshape-minus-conventional_covered_paired_mcse\endcsname{0.002001}
\expandafter\def\csname simaudit@e3_sparse_lasso_toeplitz_rho050_c1_100_wf_pathshape-minus-conventional_lower_miss_difference\endcsname{0.003}
\expandafter\def\csname simaudit@e3_sparse_lasso_toeplitz_rho050_c1_100_wf_pathshape-minus-conventional_lower_miss_paired_mcse\endcsname{0.001223}
\expandafter\def\csname simaudit@e3_sparse_lasso_toeplitz_rho050_c1_100_wf_pathshape-minus-conventional_upper_miss_difference\endcsname{-0.003}
\expandafter\def\csname simaudit@e3_sparse_lasso_toeplitz_rho050_c1_100_wf_pathshape-minus-conventional_upper_miss_paired_mcse\endcsname{0.00158}
\expandafter\def\csname simaudit@e3_sparse_lasso_toeplitz_rho050_c1_100_wf_pathshape-minus-conventional_length_difference\endcsname{-0.00131}
\expandafter\def\csname simaudit@e3_sparse_lasso_toeplitz_rho050_c1_100_wf_pathshape-minus-conventional_length_paired_mcse\endcsname{\ensuremath{9.738\times10^{-5}}}
\expandafter\def\csname simaudit@e3_sparse_lasso_toeplitz_rho050_c1_100_wf_pathshape-over-conventional_length_ratio_difference\endcsname{0.9971}
\expandafter\def\csname simaudit@e3_sparse_lasso_toeplitz_rho050_c1_100_wf_pathshape-over-conventional_length_ratio_paired_mcse\endcsname{0.0002059}
\expandafter\def\csname simaudit@e3_sparse_lasso_toeplitz_rho050_c1_100_oracle_path-minus-oracle_gaussian_covered_difference\endcsname{-0.0015}
\expandafter\def\csname simaudit@e3_sparse_lasso_toeplitz_rho050_c1_100_oracle_path-minus-oracle_gaussian_covered_paired_mcse\endcsname{0.0008656}
\expandafter\def\csname simaudit@e3_sparse_lasso_toeplitz_rho050_c1_100_oracle_path-minus-oracle_gaussian_lower_miss_difference\endcsname{0}
\expandafter\def\csname simaudit@e3_sparse_lasso_toeplitz_rho050_c1_100_oracle_path-minus-oracle_gaussian_lower_miss_paired_mcse\endcsname{0}
\expandafter\def\csname simaudit@e3_sparse_lasso_toeplitz_rho050_c1_100_oracle_path-minus-oracle_gaussian_upper_miss_difference\endcsname{0.0015}
\expandafter\def\csname simaudit@e3_sparse_lasso_toeplitz_rho050_c1_100_oracle_path-minus-oracle_gaussian_upper_miss_paired_mcse\endcsname{0.0008656}
\expandafter\def\csname simaudit@e3_sparse_lasso_toeplitz_rho050_c1_100_oracle_path-minus-oracle_gaussian_length_difference\endcsname{-0.001384}
\expandafter\def\csname simaudit@e3_sparse_lasso_toeplitz_rho050_c1_100_oracle_path-minus-oracle_gaussian_length_paired_mcse\endcsname{\ensuremath{9.835\times10^{-19}}}
\expandafter\def\csname simaudit@e3_sparse_lasso_toeplitz_rho050_c1_100_oracle_path-over-oracle_gaussian_length_ratio_difference\endcsname{0.9971}
\expandafter\def\csname simaudit@e3_sparse_lasso_toeplitz_rho050_c1_100_oracle_path-over-oracle_gaussian_length_ratio_paired_mcse\endcsname{\ensuremath{5.35\times10^{-18}}}
\expandafter\def\csname simaudit@e3_sparse_lasso_toeplitz_rho050_c1_100_feasible_path-minus-bonferroni_covered_difference\endcsname{-0.126}
\expandafter\def\csname simaudit@e3_sparse_lasso_toeplitz_rho050_c1_100_feasible_path-minus-bonferroni_covered_paired_mcse\endcsname{0.007422}
\expandafter\def\csname simaudit@e3_sparse_lasso_toeplitz_rho050_c1_100_feasible_path-minus-bonferroni_lower_miss_difference\endcsname{0.0415}
\expandafter\def\csname simaudit@e3_sparse_lasso_toeplitz_rho050_c1_100_feasible_path-minus-bonferroni_lower_miss_paired_mcse\endcsname{0.004461}
\expandafter\def\csname simaudit@e3_sparse_lasso_toeplitz_rho050_c1_100_feasible_path-minus-bonferroni_upper_miss_difference\endcsname{0.0845}
\expandafter\def\csname simaudit@e3_sparse_lasso_toeplitz_rho050_c1_100_feasible_path-minus-bonferroni_upper_miss_paired_mcse\endcsname{0.006221}
\expandafter\def\csname simaudit@e3_sparse_lasso_toeplitz_rho050_c1_100_feasible_path-minus-bonferroni_length_difference\endcsname{-138}
\expandafter\def\csname simaudit@e3_sparse_lasso_toeplitz_rho050_c1_100_feasible_path-minus-bonferroni_length_paired_mcse\endcsname{0.5915}
\expandafter\def\csname simaudit@e3_sparse_lasso_toeplitz_rho050_c1_100_feasible_path-over-bonferroni_length_ratio_difference\endcsname{0.003741}
\expandafter\def\csname simaudit@e3_sparse_lasso_toeplitz_rho050_c1_100_feasible_path-over-bonferroni_length_ratio_paired_mcse\endcsname{\ensuremath{1.127\times10^{-5}}}
\expandafter\def\csname simaudit@e3_sparse_lasso_toeplitz_rho050_c1_1000_pathvar_gaussian-minus-conventional_covered_difference\endcsname{0.08}
\expandafter\def\csname simaudit@e3_sparse_lasso_toeplitz_rho050_c1_1000_pathvar_gaussian-minus-conventional_covered_paired_mcse\endcsname{0.006068}
\expandafter\def\csname simaudit@e3_sparse_lasso_toeplitz_rho050_c1_1000_pathvar_gaussian-minus-conventional_lower_miss_difference\endcsname{-0.042}
\expandafter\def\csname simaudit@e3_sparse_lasso_toeplitz_rho050_c1_1000_pathvar_gaussian-minus-conventional_lower_miss_paired_mcse\endcsname{0.004486}
\expandafter\def\csname simaudit@e3_sparse_lasso_toeplitz_rho050_c1_1000_pathvar_gaussian-minus-conventional_upper_miss_difference\endcsname{-0.038}
\expandafter\def\csname simaudit@e3_sparse_lasso_toeplitz_rho050_c1_1000_pathvar_gaussian-minus-conventional_upper_miss_paired_mcse\endcsname{0.004276}
\expandafter\def\csname simaudit@e3_sparse_lasso_toeplitz_rho050_c1_1000_pathvar_gaussian-minus-conventional_length_difference\endcsname{0.003753}
\expandafter\def\csname simaudit@e3_sparse_lasso_toeplitz_rho050_c1_1000_pathvar_gaussian-minus-conventional_length_paired_mcse\endcsname{\ensuremath{2.249\times10^{-5}}}
\expandafter\def\csname simaudit@e3_sparse_lasso_toeplitz_rho050_c1_1000_pathvar_gaussian-over-conventional_length_ratio_difference\endcsname{1.33}
\expandafter\def\csname simaudit@e3_sparse_lasso_toeplitz_rho050_c1_1000_pathvar_gaussian-over-conventional_length_ratio_paired_mcse\endcsname{0.002503}
\expandafter\def\csname simaudit@e3_sparse_lasso_toeplitz_rho050_c1_1000_feasible_path-minus-pathvar_gaussian_covered_difference\endcsname{-0.003}
\expandafter\def\csname simaudit@e3_sparse_lasso_toeplitz_rho050_c1_1000_feasible_path-minus-pathvar_gaussian_covered_paired_mcse\endcsname{0.00158}
\expandafter\def\csname simaudit@e3_sparse_lasso_toeplitz_rho050_c1_1000_feasible_path-minus-pathvar_gaussian_lower_miss_difference\endcsname{0.0005}
\expandafter\def\csname simaudit@e3_sparse_lasso_toeplitz_rho050_c1_1000_feasible_path-minus-pathvar_gaussian_lower_miss_paired_mcse\endcsname{0.0008662}
\expandafter\def\csname simaudit@e3_sparse_lasso_toeplitz_rho050_c1_1000_feasible_path-minus-pathvar_gaussian_upper_miss_difference\endcsname{0.0025}
\expandafter\def\csname simaudit@e3_sparse_lasso_toeplitz_rho050_c1_1000_feasible_path-minus-pathvar_gaussian_upper_miss_paired_mcse\endcsname{0.001322}
\expandafter\def\csname simaudit@e3_sparse_lasso_toeplitz_rho050_c1_1000_feasible_path-minus-pathvar_gaussian_length_difference\endcsname{\ensuremath{-7.287\times10^{-5}}}
\expandafter\def\csname simaudit@e3_sparse_lasso_toeplitz_rho050_c1_1000_feasible_path-minus-pathvar_gaussian_length_paired_mcse\endcsname{\ensuremath{3.074\times10^{-6}}}
\expandafter\def\csname simaudit@e3_sparse_lasso_toeplitz_rho050_c1_1000_feasible_path-over-pathvar_gaussian_length_ratio_difference\endcsname{0.9953}
\expandafter\def\csname simaudit@e3_sparse_lasso_toeplitz_rho050_c1_1000_feasible_path-over-pathvar_gaussian_length_ratio_paired_mcse\endcsname{0.0001991}
\expandafter\def\csname simaudit@e3_sparse_lasso_toeplitz_rho050_c1_1000_wf_pathshape-minus-conventional_covered_difference\endcsname{0.001}
\expandafter\def\csname simaudit@e3_sparse_lasso_toeplitz_rho050_c1_1000_wf_pathshape-minus-conventional_covered_paired_mcse\endcsname{0.001871}
\expandafter\def\csname simaudit@e3_sparse_lasso_toeplitz_rho050_c1_1000_wf_pathshape-minus-conventional_lower_miss_difference\endcsname{-0.0015}
\expandafter\def\csname simaudit@e3_sparse_lasso_toeplitz_rho050_c1_1000_wf_pathshape-minus-conventional_lower_miss_paired_mcse\endcsname{0.001323}
\expandafter\def\csname simaudit@e3_sparse_lasso_toeplitz_rho050_c1_1000_wf_pathshape-minus-conventional_upper_miss_difference\endcsname{0.0005}
\expandafter\def\csname simaudit@e3_sparse_lasso_toeplitz_rho050_c1_1000_wf_pathshape-minus-conventional_upper_miss_paired_mcse\endcsname{0.001323}
\expandafter\def\csname simaudit@e3_sparse_lasso_toeplitz_rho050_c1_1000_wf_pathshape-minus-conventional_length_difference\endcsname{\ensuremath{-5.515\times10^{-5}}}
\expandafter\def\csname simaudit@e3_sparse_lasso_toeplitz_rho050_c1_1000_wf_pathshape-minus-conventional_length_paired_mcse\endcsname{\ensuremath{2.341\times10^{-6}}}
\expandafter\def\csname simaudit@e3_sparse_lasso_toeplitz_rho050_c1_1000_wf_pathshape-over-conventional_length_ratio_difference\endcsname{0.9953}
\expandafter\def\csname simaudit@e3_sparse_lasso_toeplitz_rho050_c1_1000_wf_pathshape-over-conventional_length_ratio_paired_mcse\endcsname{0.0001991}
\expandafter\def\csname simaudit@e3_sparse_lasso_toeplitz_rho050_c1_1000_oracle_path-minus-oracle_gaussian_covered_difference\endcsname{-0.0035}
\expandafter\def\csname simaudit@e3_sparse_lasso_toeplitz_rho050_c1_1000_oracle_path-minus-oracle_gaussian_covered_paired_mcse\endcsname{0.001321}
\expandafter\def\csname simaudit@e3_sparse_lasso_toeplitz_rho050_c1_1000_oracle_path-minus-oracle_gaussian_lower_miss_difference\endcsname{0}
\expandafter\def\csname simaudit@e3_sparse_lasso_toeplitz_rho050_c1_1000_oracle_path-minus-oracle_gaussian_lower_miss_paired_mcse\endcsname{0}
\expandafter\def\csname simaudit@e3_sparse_lasso_toeplitz_rho050_c1_1000_oracle_path-minus-oracle_gaussian_upper_miss_difference\endcsname{0.0035}
\expandafter\def\csname simaudit@e3_sparse_lasso_toeplitz_rho050_c1_1000_oracle_path-minus-oracle_gaussian_upper_miss_paired_mcse\endcsname{0.001321}
\expandafter\def\csname simaudit@e3_sparse_lasso_toeplitz_rho050_c1_1000_oracle_path-minus-oracle_gaussian_length_difference\endcsname{\ensuremath{-4.377\times10^{-5}}}
\expandafter\def\csname simaudit@e3_sparse_lasso_toeplitz_rho050_c1_1000_oracle_path-minus-oracle_gaussian_length_paired_mcse\endcsname{\ensuremath{2.603\times10^{-20}}}
\expandafter\def\csname simaudit@e3_sparse_lasso_toeplitz_rho050_c1_1000_oracle_path-over-oracle_gaussian_length_ratio_difference\endcsname{0.9971}
\expandafter\def\csname simaudit@e3_sparse_lasso_toeplitz_rho050_c1_1000_oracle_path-over-oracle_gaussian_length_ratio_paired_mcse\endcsname{\ensuremath{5.259\times10^{-18}}}
\expandafter\def\csname simaudit@e3_sparse_lasso_toeplitz_rho050_c1_1000_feasible_path-minus-bonferroni_covered_difference\endcsname{-0.0635}
\expandafter\def\csname simaudit@e3_sparse_lasso_toeplitz_rho050_c1_1000_feasible_path-minus-bonferroni_covered_paired_mcse\endcsname{0.005454}
\expandafter\def\csname simaudit@e3_sparse_lasso_toeplitz_rho050_c1_1000_feasible_path-minus-bonferroni_lower_miss_difference\endcsname{0.0295}
\expandafter\def\csname simaudit@e3_sparse_lasso_toeplitz_rho050_c1_1000_feasible_path-minus-bonferroni_lower_miss_paired_mcse\endcsname{0.003784}
\expandafter\def\csname simaudit@e3_sparse_lasso_toeplitz_rho050_c1_1000_feasible_path-minus-bonferroni_upper_miss_difference\endcsname{0.034}
\expandafter\def\csname simaudit@e3_sparse_lasso_toeplitz_rho050_c1_1000_feasible_path-minus-bonferroni_upper_miss_paired_mcse\endcsname{0.004053}
\expandafter\def\csname simaudit@e3_sparse_lasso_toeplitz_rho050_c1_1000_feasible_path-minus-bonferroni_length_difference\endcsname{-40.34}
\expandafter\def\csname simaudit@e3_sparse_lasso_toeplitz_rho050_c1_1000_feasible_path-minus-bonferroni_length_paired_mcse\endcsname{0.05324}
\expandafter\def\csname simaudit@e3_sparse_lasso_toeplitz_rho050_c1_1000_feasible_path-over-bonferroni_length_ratio_difference\endcsname{0.0003817}
\expandafter\def\csname simaudit@e3_sparse_lasso_toeplitz_rho050_c1_1000_feasible_path-over-bonferroni_length_ratio_paired_mcse\endcsname{\ensuremath{4.471\times10^{-7}}}
\expandafter\def\csname simaudit@e3_sparse_lasso_toeplitz_rho050_c1_10000_pathvar_gaussian-minus-conventional_covered_difference\endcsname{0.0975}
\expandafter\def\csname simaudit@e3_sparse_lasso_toeplitz_rho050_c1_10000_pathvar_gaussian-minus-conventional_covered_paired_mcse\endcsname{0.006635}
\expandafter\def\csname simaudit@e3_sparse_lasso_toeplitz_rho050_c1_10000_pathvar_gaussian-minus-conventional_lower_miss_difference\endcsname{-0.049}
\expandafter\def\csname simaudit@e3_sparse_lasso_toeplitz_rho050_c1_10000_pathvar_gaussian-minus-conventional_lower_miss_paired_mcse\endcsname{0.004828}
\expandafter\def\csname simaudit@e3_sparse_lasso_toeplitz_rho050_c1_10000_pathvar_gaussian-minus-conventional_upper_miss_difference\endcsname{-0.0485}
\expandafter\def\csname simaudit@e3_sparse_lasso_toeplitz_rho050_c1_10000_pathvar_gaussian-minus-conventional_upper_miss_paired_mcse\endcsname{0.004805}
\expandafter\def\csname simaudit@e3_sparse_lasso_toeplitz_rho050_c1_10000_pathvar_gaussian-minus-conventional_length_difference\endcsname{0.0001179}
\expandafter\def\csname simaudit@e3_sparse_lasso_toeplitz_rho050_c1_10000_pathvar_gaussian-minus-conventional_length_paired_mcse\endcsname{\ensuremath{5.961\times10^{-7}}}
\expandafter\def\csname simaudit@e3_sparse_lasso_toeplitz_rho050_c1_10000_pathvar_gaussian-over-conventional_length_ratio_difference\endcsname{1.332}
\expandafter\def\csname simaudit@e3_sparse_lasso_toeplitz_rho050_c1_10000_pathvar_gaussian-over-conventional_length_ratio_paired_mcse\endcsname{0.002188}
\expandafter\def\csname simaudit@e3_sparse_lasso_toeplitz_rho050_c1_10000_feasible_path-minus-pathvar_gaussian_covered_difference\endcsname{-0.001}
\expandafter\def\csname simaudit@e3_sparse_lasso_toeplitz_rho050_c1_10000_feasible_path-minus-pathvar_gaussian_covered_paired_mcse\endcsname{0.001225}
\expandafter\def\csname simaudit@e3_sparse_lasso_toeplitz_rho050_c1_10000_feasible_path-minus-pathvar_gaussian_lower_miss_difference\endcsname{0}
\expandafter\def\csname simaudit@e3_sparse_lasso_toeplitz_rho050_c1_10000_feasible_path-minus-pathvar_gaussian_lower_miss_paired_mcse\endcsname{0.0007073}
\expandafter\def\csname simaudit@e3_sparse_lasso_toeplitz_rho050_c1_10000_feasible_path-minus-pathvar_gaussian_upper_miss_difference\endcsname{0.001}
\expandafter\def\csname simaudit@e3_sparse_lasso_toeplitz_rho050_c1_10000_feasible_path-minus-pathvar_gaussian_upper_miss_paired_mcse\endcsname{0.001}
\expandafter\def\csname simaudit@e3_sparse_lasso_toeplitz_rho050_c1_10000_feasible_path-minus-pathvar_gaussian_length_difference\endcsname{\ensuremath{-2.035\times10^{-6}}}
\expandafter\def\csname simaudit@e3_sparse_lasso_toeplitz_rho050_c1_10000_feasible_path-minus-pathvar_gaussian_length_paired_mcse\endcsname{\ensuremath{9.378\times10^{-8}}}
\expandafter\def\csname simaudit@e3_sparse_lasso_toeplitz_rho050_c1_10000_feasible_path-over-pathvar_gaussian_length_ratio_difference\endcsname{0.9958}
\expandafter\def\csname simaudit@e3_sparse_lasso_toeplitz_rho050_c1_10000_feasible_path-over-pathvar_gaussian_length_ratio_paired_mcse\endcsname{0.0001951}
\expandafter\def\csname simaudit@e3_sparse_lasso_toeplitz_rho050_c1_10000_wf_pathshape-minus-conventional_covered_difference\endcsname{-0.003}
\expandafter\def\csname simaudit@e3_sparse_lasso_toeplitz_rho050_c1_10000_wf_pathshape-minus-conventional_covered_paired_mcse\endcsname{0.00187}
\expandafter\def\csname simaudit@e3_sparse_lasso_toeplitz_rho050_c1_10000_wf_pathshape-minus-conventional_lower_miss_difference\endcsname{-0.0005}
\expandafter\def\csname simaudit@e3_sparse_lasso_toeplitz_rho050_c1_10000_wf_pathshape-minus-conventional_lower_miss_paired_mcse\endcsname{0.001323}
\expandafter\def\csname simaudit@e3_sparse_lasso_toeplitz_rho050_c1_10000_wf_pathshape-minus-conventional_upper_miss_difference\endcsname{0.0035}
\expandafter\def\csname simaudit@e3_sparse_lasso_toeplitz_rho050_c1_10000_wf_pathshape-minus-conventional_upper_miss_paired_mcse\endcsname{0.001321}
\expandafter\def\csname simaudit@e3_sparse_lasso_toeplitz_rho050_c1_10000_wf_pathshape-minus-conventional_length_difference\endcsname{\ensuremath{-1.533\times10^{-6}}}
\expandafter\def\csname simaudit@e3_sparse_lasso_toeplitz_rho050_c1_10000_wf_pathshape-minus-conventional_length_paired_mcse\endcsname{\ensuremath{7.064\times10^{-8}}}
\expandafter\def\csname simaudit@e3_sparse_lasso_toeplitz_rho050_c1_10000_wf_pathshape-over-conventional_length_ratio_difference\endcsname{0.9958}
\expandafter\def\csname simaudit@e3_sparse_lasso_toeplitz_rho050_c1_10000_wf_pathshape-over-conventional_length_ratio_paired_mcse\endcsname{0.0001951}
\expandafter\def\csname simaudit@e3_sparse_lasso_toeplitz_rho050_c1_10000_oracle_path-minus-oracle_gaussian_covered_difference\endcsname{-0.001}
\expandafter\def\csname simaudit@e3_sparse_lasso_toeplitz_rho050_c1_10000_oracle_path-minus-oracle_gaussian_covered_paired_mcse\endcsname{0.001}
\expandafter\def\csname simaudit@e3_sparse_lasso_toeplitz_rho050_c1_10000_oracle_path-minus-oracle_gaussian_lower_miss_difference\endcsname{-0.0005}
\expandafter\def\csname simaudit@e3_sparse_lasso_toeplitz_rho050_c1_10000_oracle_path-minus-oracle_gaussian_lower_miss_paired_mcse\endcsname{0.0005}
\expandafter\def\csname simaudit@e3_sparse_lasso_toeplitz_rho050_c1_10000_oracle_path-minus-oracle_gaussian_upper_miss_difference\endcsname{0.0015}
\expandafter\def\csname simaudit@e3_sparse_lasso_toeplitz_rho050_c1_10000_oracle_path-minus-oracle_gaussian_upper_miss_paired_mcse\endcsname{0.0008656}
\expandafter\def\csname simaudit@e3_sparse_lasso_toeplitz_rho050_c1_10000_oracle_path-minus-oracle_gaussian_length_difference\endcsname{\ensuremath{-1.384\times10^{-6}}}
\expandafter\def\csname simaudit@e3_sparse_lasso_toeplitz_rho050_c1_10000_oracle_path-minus-oracle_gaussian_length_paired_mcse\endcsname{\ensuremath{5.894\times10^{-22}}}
\expandafter\def\csname simaudit@e3_sparse_lasso_toeplitz_rho050_c1_10000_oracle_path-over-oracle_gaussian_length_ratio_difference\endcsname{0.9971}
\expandafter\def\csname simaudit@e3_sparse_lasso_toeplitz_rho050_c1_10000_oracle_path-over-oracle_gaussian_length_ratio_paired_mcse\endcsname{\ensuremath{1.389\times10^{-18}}}
\expandafter\def\csname simaudit@e3_sparse_lasso_toeplitz_rho050_c1_10000_feasible_path-minus-bonferroni_covered_difference\endcsname{-0.047}
\expandafter\def\csname simaudit@e3_sparse_lasso_toeplitz_rho050_c1_10000_feasible_path-minus-bonferroni_covered_paired_mcse\endcsname{0.004734}
\expandafter\def\csname simaudit@e3_sparse_lasso_toeplitz_rho050_c1_10000_feasible_path-minus-bonferroni_lower_miss_difference\endcsname{0.0285}
\expandafter\def\csname simaudit@e3_sparse_lasso_toeplitz_rho050_c1_10000_feasible_path-minus-bonferroni_lower_miss_paired_mcse\endcsname{0.003722}
\expandafter\def\csname simaudit@e3_sparse_lasso_toeplitz_rho050_c1_10000_feasible_path-minus-bonferroni_upper_miss_difference\endcsname{0.0185}
\expandafter\def\csname simaudit@e3_sparse_lasso_toeplitz_rho050_c1_10000_feasible_path-minus-bonferroni_upper_miss_paired_mcse\endcsname{0.003014}
\expandafter\def\csname simaudit@e3_sparse_lasso_toeplitz_rho050_c1_10000_feasible_path-minus-bonferroni_length_difference\endcsname{-12.68}
\expandafter\def\csname simaudit@e3_sparse_lasso_toeplitz_rho050_c1_10000_feasible_path-minus-bonferroni_length_paired_mcse\endcsname{0.005318}
\expandafter\def\csname simaudit@e3_sparse_lasso_toeplitz_rho050_c1_10000_feasible_path-over-bonferroni_length_ratio_difference\endcsname{\ensuremath{3.771\times10^{-5}}}
\expandafter\def\csname simaudit@e3_sparse_lasso_toeplitz_rho050_c1_10000_feasible_path-over-bonferroni_length_ratio_paired_mcse\endcsname{\ensuremath{1.754\times10^{-8}}}
\expandafter\def\csname simaudit@e3_sparse_lasso_toeplitz_rho050_c1_100000_pathvar_gaussian-minus-conventional_covered_difference\endcsname{0.09667}
\expandafter\def\csname simaudit@e3_sparse_lasso_toeplitz_rho050_c1_100000_pathvar_gaussian-minus-conventional_covered_paired_mcse\endcsname{0.007632}
\expandafter\def\csname simaudit@e3_sparse_lasso_toeplitz_rho050_c1_100000_pathvar_gaussian-minus-conventional_lower_miss_difference\endcsname{-0.05867}
\expandafter\def\csname simaudit@e3_sparse_lasso_toeplitz_rho050_c1_100000_pathvar_gaussian-minus-conventional_lower_miss_paired_mcse\endcsname{0.00607}
\expandafter\def\csname simaudit@e3_sparse_lasso_toeplitz_rho050_c1_100000_pathvar_gaussian-minus-conventional_upper_miss_difference\endcsname{-0.038}
\expandafter\def\csname simaudit@e3_sparse_lasso_toeplitz_rho050_c1_100000_pathvar_gaussian-minus-conventional_upper_miss_paired_mcse\endcsname{0.004938}
\expandafter\def\csname simaudit@e3_sparse_lasso_toeplitz_rho050_c1_100000_pathvar_gaussian-minus-conventional_length_difference\endcsname{\ensuremath{3.757\times10^{-6}}}
\expandafter\def\csname simaudit@e3_sparse_lasso_toeplitz_rho050_c1_100000_pathvar_gaussian-minus-conventional_length_paired_mcse\endcsname{\ensuremath{2.098\times10^{-8}}}
\expandafter\def\csname simaudit@e3_sparse_lasso_toeplitz_rho050_c1_100000_pathvar_gaussian-over-conventional_length_ratio_difference\endcsname{1.335}
\expandafter\def\csname simaudit@e3_sparse_lasso_toeplitz_rho050_c1_100000_pathvar_gaussian-over-conventional_length_ratio_paired_mcse\endcsname{0.002476}
\expandafter\def\csname simaudit@e3_sparse_lasso_toeplitz_rho050_c1_100000_feasible_path-minus-pathvar_gaussian_covered_difference\endcsname{-0.001333}
\expandafter\def\csname simaudit@e3_sparse_lasso_toeplitz_rho050_c1_100000_feasible_path-minus-pathvar_gaussian_covered_paired_mcse\endcsname{0.001633}
\expandafter\def\csname simaudit@e3_sparse_lasso_toeplitz_rho050_c1_100000_feasible_path-minus-pathvar_gaussian_lower_miss_difference\endcsname{-0.0006667}
\expandafter\def\csname simaudit@e3_sparse_lasso_toeplitz_rho050_c1_100000_feasible_path-minus-pathvar_gaussian_lower_miss_paired_mcse\endcsname{0.001155}
\expandafter\def\csname simaudit@e3_sparse_lasso_toeplitz_rho050_c1_100000_feasible_path-minus-pathvar_gaussian_upper_miss_difference\endcsname{0.002}
\expandafter\def\csname simaudit@e3_sparse_lasso_toeplitz_rho050_c1_100000_feasible_path-minus-pathvar_gaussian_upper_miss_paired_mcse\endcsname{0.001154}
\expandafter\def\csname simaudit@e3_sparse_lasso_toeplitz_rho050_c1_100000_feasible_path-minus-pathvar_gaussian_length_difference\endcsname{\ensuremath{-6.634\times10^{-8}}}
\expandafter\def\csname simaudit@e3_sparse_lasso_toeplitz_rho050_c1_100000_feasible_path-minus-pathvar_gaussian_length_paired_mcse\endcsname{\ensuremath{3.343\times10^{-9}}}
\expandafter\def\csname simaudit@e3_sparse_lasso_toeplitz_rho050_c1_100000_feasible_path-over-pathvar_gaussian_length_ratio_difference\endcsname{0.9956}
\expandafter\def\csname simaudit@e3_sparse_lasso_toeplitz_rho050_c1_100000_feasible_path-over-pathvar_gaussian_length_ratio_paired_mcse\endcsname{0.0002201}
\expandafter\def\csname simaudit@e3_sparse_lasso_toeplitz_rho050_c1_100000_wf_pathshape-minus-conventional_covered_difference\endcsname{-0.002667}
\expandafter\def\csname simaudit@e3_sparse_lasso_toeplitz_rho050_c1_100000_wf_pathshape-minus-conventional_covered_paired_mcse\endcsname{0.002494}
\expandafter\def\csname simaudit@e3_sparse_lasso_toeplitz_rho050_c1_100000_wf_pathshape-minus-conventional_lower_miss_difference\endcsname{-0.0006667}
\expandafter\def\csname simaudit@e3_sparse_lasso_toeplitz_rho050_c1_100000_wf_pathshape-minus-conventional_lower_miss_paired_mcse\endcsname{0.002001}
\expandafter\def\csname simaudit@e3_sparse_lasso_toeplitz_rho050_c1_100000_wf_pathshape-minus-conventional_upper_miss_difference\endcsname{0.003333}
\expandafter\def\csname simaudit@e3_sparse_lasso_toeplitz_rho050_c1_100000_wf_pathshape-minus-conventional_upper_miss_paired_mcse\endcsname{0.001489}
\expandafter\def\csname simaudit@e3_sparse_lasso_toeplitz_rho050_c1_100000_wf_pathshape-minus-conventional_length_difference\endcsname{\ensuremath{-4.962\times10^{-8}}}
\expandafter\def\csname simaudit@e3_sparse_lasso_toeplitz_rho050_c1_100000_wf_pathshape-minus-conventional_length_paired_mcse\endcsname{\ensuremath{2.516\times10^{-9}}}
\expandafter\def\csname simaudit@e3_sparse_lasso_toeplitz_rho050_c1_100000_wf_pathshape-over-conventional_length_ratio_difference\endcsname{0.9956}
\expandafter\def\csname simaudit@e3_sparse_lasso_toeplitz_rho050_c1_100000_wf_pathshape-over-conventional_length_ratio_paired_mcse\endcsname{0.0002201}
\expandafter\def\csname simaudit@e3_sparse_lasso_toeplitz_rho050_c1_100000_oracle_path-minus-oracle_gaussian_covered_difference\endcsname{0.0006667}
\expandafter\def\csname simaudit@e3_sparse_lasso_toeplitz_rho050_c1_100000_oracle_path-minus-oracle_gaussian_covered_paired_mcse\endcsname{0.001155}
\expandafter\def\csname simaudit@e3_sparse_lasso_toeplitz_rho050_c1_100000_oracle_path-minus-oracle_gaussian_lower_miss_difference\endcsname{-0.001333}
\expandafter\def\csname simaudit@e3_sparse_lasso_toeplitz_rho050_c1_100000_oracle_path-minus-oracle_gaussian_lower_miss_paired_mcse\endcsname{0.0009425}
\expandafter\def\csname simaudit@e3_sparse_lasso_toeplitz_rho050_c1_100000_oracle_path-minus-oracle_gaussian_upper_miss_difference\endcsname{0.0006667}
\expandafter\def\csname simaudit@e3_sparse_lasso_toeplitz_rho050_c1_100000_oracle_path-minus-oracle_gaussian_upper_miss_paired_mcse\endcsname{0.0006667}
\expandafter\def\csname simaudit@e3_sparse_lasso_toeplitz_rho050_c1_100000_oracle_path-minus-oracle_gaussian_length_difference\endcsname{\ensuremath{-4.377\times10^{-8}}}
\expandafter\def\csname simaudit@e3_sparse_lasso_toeplitz_rho050_c1_100000_oracle_path-minus-oracle_gaussian_length_paired_mcse\endcsname{\ensuremath{3.014\times10^{-23}}}
\expandafter\def\csname simaudit@e3_sparse_lasso_toeplitz_rho050_c1_100000_oracle_path-over-oracle_gaussian_length_ratio_difference\endcsname{0.9971}
\expandafter\def\csname simaudit@e3_sparse_lasso_toeplitz_rho050_c1_100000_oracle_path-over-oracle_gaussian_length_ratio_paired_mcse\endcsname{\ensuremath{3.415\times10^{-18}}}
\expandafter\def\csname simaudit@e3_sparse_lasso_toeplitz_rho050_c1_100000_feasible_path-minus-bonferroni_covered_difference\endcsname{-0.04}
\expandafter\def\csname simaudit@e3_sparse_lasso_toeplitz_rho050_c1_100000_feasible_path-minus-bonferroni_covered_paired_mcse\endcsname{0.005061}
\expandafter\def\csname simaudit@e3_sparse_lasso_toeplitz_rho050_c1_100000_feasible_path-minus-bonferroni_lower_miss_difference\endcsname{0.01733}
\expandafter\def\csname simaudit@e3_sparse_lasso_toeplitz_rho050_c1_100000_feasible_path-minus-bonferroni_lower_miss_paired_mcse\endcsname{0.003371}
\expandafter\def\csname simaudit@e3_sparse_lasso_toeplitz_rho050_c1_100000_feasible_path-minus-bonferroni_upper_miss_difference\endcsname{0.02267}
\expandafter\def\csname simaudit@e3_sparse_lasso_toeplitz_rho050_c1_100000_feasible_path-minus-bonferroni_upper_miss_paired_mcse\endcsname{0.003844}
\expandafter\def\csname simaudit@e3_sparse_lasso_toeplitz_rho050_c1_100000_feasible_path-minus-bonferroni_length_difference\endcsname{-4.01}
\expandafter\def\csname simaudit@e3_sparse_lasso_toeplitz_rho050_c1_100000_feasible_path-minus-bonferroni_length_paired_mcse\endcsname{0.0005977}
\expandafter\def\csname simaudit@e3_sparse_lasso_toeplitz_rho050_c1_100000_feasible_path-over-bonferroni_length_ratio_difference\endcsname{\ensuremath{3.772\times10^{-6}}}
\expandafter\def\csname simaudit@e3_sparse_lasso_toeplitz_rho050_c1_100000_feasible_path-over-bonferroni_length_ratio_paired_mcse\endcsname{\ensuremath{1.391\times10^{-9}}}
\expandafter\def\csname simaudit@e3_sparse_st_c1_100_pathvar_gaussian-minus-conventional_covered_difference\endcsname{0.07733}
\expandafter\def\csname simaudit@e3_sparse_st_c1_100_pathvar_gaussian-minus-conventional_covered_paired_mcse\endcsname{0.004878}
\expandafter\def\csname simaudit@e3_sparse_st_c1_100_pathvar_gaussian-minus-conventional_lower_miss_difference\endcsname{-0.04133}
\expandafter\def\csname simaudit@e3_sparse_st_c1_100_pathvar_gaussian-minus-conventional_lower_miss_paired_mcse\endcsname{0.003635}
\expandafter\def\csname simaudit@e3_sparse_st_c1_100_pathvar_gaussian-minus-conventional_upper_miss_difference\endcsname{-0.036}
\expandafter\def\csname simaudit@e3_sparse_st_c1_100_pathvar_gaussian-minus-conventional_upper_miss_paired_mcse\endcsname{0.003402}
\expandafter\def\csname simaudit@e3_sparse_st_c1_100_pathvar_gaussian-minus-conventional_length_difference\endcsname{0.06778}
\expandafter\def\csname simaudit@e3_sparse_st_c1_100_pathvar_gaussian-minus-conventional_length_paired_mcse\endcsname{0.0006509}
\expandafter\def\csname simaudit@e3_sparse_st_c1_100_pathvar_gaussian-over-conventional_length_ratio_difference\endcsname{1.254}
\expandafter\def\csname simaudit@e3_sparse_st_c1_100_pathvar_gaussian-over-conventional_length_ratio_paired_mcse\endcsname{0.002764}
\expandafter\def\csname simaudit@e3_sparse_st_c1_100_feasible_path-minus-pathvar_gaussian_covered_difference\endcsname{0}
\expandafter\def\csname simaudit@e3_sparse_st_c1_100_feasible_path-minus-pathvar_gaussian_covered_paired_mcse\endcsname{0.001633}
\expandafter\def\csname simaudit@e3_sparse_st_c1_100_feasible_path-minus-pathvar_gaussian_lower_miss_difference\endcsname{-0.003667}
\expandafter\def\csname simaudit@e3_sparse_st_c1_100_feasible_path-minus-pathvar_gaussian_lower_miss_paired_mcse\endcsname{0.001104}
\expandafter\def\csname simaudit@e3_sparse_st_c1_100_feasible_path-minus-pathvar_gaussian_upper_miss_difference\endcsname{0.003667}
\expandafter\def\csname simaudit@e3_sparse_st_c1_100_feasible_path-minus-pathvar_gaussian_upper_miss_paired_mcse\endcsname{0.0012}
\expandafter\def\csname simaudit@e3_sparse_st_c1_100_feasible_path-minus-pathvar_gaussian_length_difference\endcsname{-0.001468}
\expandafter\def\csname simaudit@e3_sparse_st_c1_100_feasible_path-minus-pathvar_gaussian_length_paired_mcse\endcsname{\ensuremath{5.696\times10^{-5}}}
\expandafter\def\csname simaudit@e3_sparse_st_c1_100_feasible_path-over-pathvar_gaussian_length_ratio_difference\endcsname{0.9959}
\expandafter\def\csname simaudit@e3_sparse_st_c1_100_feasible_path-over-pathvar_gaussian_length_ratio_paired_mcse\endcsname{0.0001602}
\expandafter\def\csname simaudit@e3_sparse_st_c1_100_wf_pathshape-minus-conventional_covered_difference\endcsname{-0.002333}
\expandafter\def\csname simaudit@e3_sparse_st_c1_100_wf_pathshape-minus-conventional_covered_paired_mcse\endcsname{0.001732}
\expandafter\def\csname simaudit@e3_sparse_st_c1_100_wf_pathshape-minus-conventional_lower_miss_difference\endcsname{-0.003333}
\expandafter\def\csname simaudit@e3_sparse_st_c1_100_wf_pathshape-minus-conventional_lower_miss_paired_mcse\endcsname{0.001053}
\expandafter\def\csname simaudit@e3_sparse_st_c1_100_wf_pathshape-minus-conventional_upper_miss_difference\endcsname{0.005667}
\expandafter\def\csname simaudit@e3_sparse_st_c1_100_wf_pathshape-minus-conventional_upper_miss_paired_mcse\endcsname{0.001371}
\expandafter\def\csname simaudit@e3_sparse_st_c1_100_wf_pathshape-minus-conventional_length_difference\endcsname{-0.001177}
\expandafter\def\csname simaudit@e3_sparse_st_c1_100_wf_pathshape-minus-conventional_length_paired_mcse\endcsname{\ensuremath{4.624\times10^{-5}}}
\expandafter\def\csname simaudit@e3_sparse_st_c1_100_wf_pathshape-over-conventional_length_ratio_difference\endcsname{0.9959}
\expandafter\def\csname simaudit@e3_sparse_st_c1_100_wf_pathshape-over-conventional_length_ratio_paired_mcse\endcsname{0.0001602}
\expandafter\def\csname simaudit@e3_sparse_st_c1_100_oracle_path-minus-oracle_gaussian_covered_difference\endcsname{-0.004333}
\expandafter\def\csname simaudit@e3_sparse_st_c1_100_oracle_path-minus-oracle_gaussian_covered_paired_mcse\endcsname{0.001665}
\expandafter\def\csname simaudit@e3_sparse_st_c1_100_oracle_path-minus-oracle_gaussian_lower_miss_difference\endcsname{-0.002}
\expandafter\def\csname simaudit@e3_sparse_st_c1_100_oracle_path-minus-oracle_gaussian_lower_miss_paired_mcse\endcsname{0.0008158}
\expandafter\def\csname simaudit@e3_sparse_st_c1_100_oracle_path-minus-oracle_gaussian_upper_miss_difference\endcsname{0.006333}
\expandafter\def\csname simaudit@e3_sparse_st_c1_100_oracle_path-minus-oracle_gaussian_upper_miss_paired_mcse\endcsname{0.001449}
\expandafter\def\csname simaudit@e3_sparse_st_c1_100_oracle_path-minus-oracle_gaussian_length_difference\endcsname{-0.001535}
\expandafter\def\csname simaudit@e3_sparse_st_c1_100_oracle_path-minus-oracle_gaussian_length_paired_mcse\endcsname{\ensuremath{5.873\times10^{-19}}}
\expandafter\def\csname simaudit@e3_sparse_st_c1_100_oracle_path-over-oracle_gaussian_length_ratio_difference\endcsname{0.9958}
\expandafter\def\csname simaudit@e3_sparse_st_c1_100_oracle_path-over-oracle_gaussian_length_ratio_paired_mcse\endcsname{\ensuremath{2.993\times10^{-18}}}
\expandafter\def\csname simaudit@e3_sparse_st_c1_100_feasible_path-minus-bonferroni_covered_difference\endcsname{-0.07533}
\expandafter\def\csname simaudit@e3_sparse_st_c1_100_feasible_path-minus-bonferroni_covered_paired_mcse\endcsname{0.004819}
\expandafter\def\csname simaudit@e3_sparse_st_c1_100_feasible_path-minus-bonferroni_lower_miss_difference\endcsname{0.029}
\expandafter\def\csname simaudit@e3_sparse_st_c1_100_feasible_path-minus-bonferroni_lower_miss_paired_mcse\endcsname{0.003064}
\expandafter\def\csname simaudit@e3_sparse_st_c1_100_feasible_path-minus-bonferroni_upper_miss_difference\endcsname{0.04633}
\expandafter\def\csname simaudit@e3_sparse_st_c1_100_feasible_path-minus-bonferroni_upper_miss_paired_mcse\endcsname{0.003838}
\expandafter\def\csname simaudit@e3_sparse_st_c1_100_feasible_path-minus-bonferroni_length_difference\endcsname{-138.6}
\expandafter\def\csname simaudit@e3_sparse_st_c1_100_feasible_path-minus-bonferroni_length_paired_mcse\endcsname{0.4942}
\expandafter\def\csname simaudit@e3_sparse_st_c1_100_feasible_path-over-bonferroni_length_ratio_difference\endcsname{0.002585}
\expandafter\def\csname simaudit@e3_sparse_st_c1_100_feasible_path-over-bonferroni_length_ratio_paired_mcse\endcsname{\ensuremath{6.45\times10^{-6}}}
\expandafter\def\csname simaudit@e3_sparse_st_c1_1000_pathvar_gaussian-minus-conventional_covered_difference\endcsname{0.09333}
\expandafter\def\csname simaudit@e3_sparse_st_c1_1000_pathvar_gaussian-minus-conventional_covered_paired_mcse\endcsname{0.005312}
\expandafter\def\csname simaudit@e3_sparse_st_c1_1000_pathvar_gaussian-minus-conventional_lower_miss_difference\endcsname{-0.04833}
\expandafter\def\csname simaudit@e3_sparse_st_c1_1000_pathvar_gaussian-minus-conventional_lower_miss_paired_mcse\endcsname{0.003916}
\expandafter\def\csname simaudit@e3_sparse_st_c1_1000_pathvar_gaussian-minus-conventional_upper_miss_difference\endcsname{-0.045}
\expandafter\def\csname simaudit@e3_sparse_st_c1_1000_pathvar_gaussian-minus-conventional_upper_miss_paired_mcse\endcsname{0.003785}
\expandafter\def\csname simaudit@e3_sparse_st_c1_1000_pathvar_gaussian-minus-conventional_length_difference\endcsname{0.003001}
\expandafter\def\csname simaudit@e3_sparse_st_c1_1000_pathvar_gaussian-minus-conventional_length_paired_mcse\endcsname{\ensuremath{7.587\times10^{-6}}}
\expandafter\def\csname simaudit@e3_sparse_st_c1_1000_pathvar_gaussian-over-conventional_length_ratio_difference\endcsname{1.353}
\expandafter\def\csname simaudit@e3_sparse_st_c1_1000_pathvar_gaussian-over-conventional_length_ratio_paired_mcse\endcsname{0.001073}
\expandafter\def\csname simaudit@e3_sparse_st_c1_1000_feasible_path-minus-pathvar_gaussian_covered_difference\endcsname{-0.0003333}
\expandafter\def\csname simaudit@e3_sparse_st_c1_1000_feasible_path-minus-pathvar_gaussian_covered_paired_mcse\endcsname{0.001667}
\expandafter\def\csname simaudit@e3_sparse_st_c1_1000_feasible_path-minus-pathvar_gaussian_lower_miss_difference\endcsname{-0.004}
\expandafter\def\csname simaudit@e3_sparse_st_c1_1000_feasible_path-minus-pathvar_gaussian_lower_miss_paired_mcse\endcsname{0.001153}
\expandafter\def\csname simaudit@e3_sparse_st_c1_1000_feasible_path-minus-pathvar_gaussian_upper_miss_difference\endcsname{0.004333}
\expandafter\def\csname simaudit@e3_sparse_st_c1_1000_feasible_path-minus-pathvar_gaussian_upper_miss_paired_mcse\endcsname{0.001199}
\expandafter\def\csname simaudit@e3_sparse_st_c1_1000_feasible_path-minus-pathvar_gaussian_length_difference\endcsname{\ensuremath{-6.232\times10^{-5}}}
\expandafter\def\csname simaudit@e3_sparse_st_c1_1000_feasible_path-minus-pathvar_gaussian_length_paired_mcse\endcsname{\ensuremath{1.84\times10^{-6}}}
\expandafter\def\csname simaudit@e3_sparse_st_c1_1000_feasible_path-over-pathvar_gaussian_length_ratio_difference\endcsname{0.9946}
\expandafter\def\csname simaudit@e3_sparse_st_c1_1000_feasible_path-over-pathvar_gaussian_length_ratio_paired_mcse\endcsname{0.0001594}
\expandafter\def\csname simaudit@e3_sparse_st_c1_1000_wf_pathshape-minus-conventional_covered_difference\endcsname{-0.002667}
\expandafter\def\csname simaudit@e3_sparse_st_c1_1000_wf_pathshape-minus-conventional_covered_paired_mcse\endcsname{0.002}
\expandafter\def\csname simaudit@e3_sparse_st_c1_1000_wf_pathshape-minus-conventional_lower_miss_difference\endcsname{-0.004667}
\expandafter\def\csname simaudit@e3_sparse_st_c1_1000_wf_pathshape-minus-conventional_lower_miss_paired_mcse\endcsname{0.001245}
\expandafter\def\csname simaudit@e3_sparse_st_c1_1000_wf_pathshape-minus-conventional_upper_miss_difference\endcsname{0.007333}
\expandafter\def\csname simaudit@e3_sparse_st_c1_1000_wf_pathshape-minus-conventional_upper_miss_paired_mcse\endcsname{0.001558}
\expandafter\def\csname simaudit@e3_sparse_st_c1_1000_wf_pathshape-minus-conventional_length_difference\endcsname{\ensuremath{-4.609\times10^{-5}}}
\expandafter\def\csname simaudit@e3_sparse_st_c1_1000_wf_pathshape-minus-conventional_length_paired_mcse\endcsname{\ensuremath{1.362\times10^{-6}}}
\expandafter\def\csname simaudit@e3_sparse_st_c1_1000_wf_pathshape-over-conventional_length_ratio_difference\endcsname{0.9946}
\expandafter\def\csname simaudit@e3_sparse_st_c1_1000_wf_pathshape-over-conventional_length_ratio_paired_mcse\endcsname{0.0001594}
\expandafter\def\csname simaudit@e3_sparse_st_c1_1000_oracle_path-minus-oracle_gaussian_covered_difference\endcsname{-0.003}
\expandafter\def\csname simaudit@e3_sparse_st_c1_1000_oracle_path-minus-oracle_gaussian_covered_paired_mcse\endcsname{0.001795}
\expandafter\def\csname simaudit@e3_sparse_st_c1_1000_oracle_path-minus-oracle_gaussian_lower_miss_difference\endcsname{-0.003333}
\expandafter\def\csname simaudit@e3_sparse_st_c1_1000_oracle_path-minus-oracle_gaussian_lower_miss_paired_mcse\endcsname{0.001053}
\expandafter\def\csname simaudit@e3_sparse_st_c1_1000_oracle_path-minus-oracle_gaussian_upper_miss_difference\endcsname{0.006333}
\expandafter\def\csname simaudit@e3_sparse_st_c1_1000_oracle_path-minus-oracle_gaussian_upper_miss_paired_mcse\endcsname{0.001449}
\expandafter\def\csname simaudit@e3_sparse_st_c1_1000_oracle_path-minus-oracle_gaussian_length_difference\endcsname{\ensuremath{-4.854\times10^{-5}}}
\expandafter\def\csname simaudit@e3_sparse_st_c1_1000_oracle_path-minus-oracle_gaussian_length_paired_mcse\endcsname{\ensuremath{1.42\times10^{-20}}}
\expandafter\def\csname simaudit@e3_sparse_st_c1_1000_oracle_path-over-oracle_gaussian_length_ratio_difference\endcsname{0.9958}
\expandafter\def\csname simaudit@e3_sparse_st_c1_1000_oracle_path-over-oracle_gaussian_length_ratio_paired_mcse\endcsname{\ensuremath{3.505\times10^{-18}}}
\expandafter\def\csname simaudit@e3_sparse_st_c1_1000_feasible_path-minus-bonferroni_covered_difference\endcsname{-0.05033}
\expandafter\def\csname simaudit@e3_sparse_st_c1_1000_feasible_path-minus-bonferroni_covered_paired_mcse\endcsname{0.003992}
\expandafter\def\csname simaudit@e3_sparse_st_c1_1000_feasible_path-minus-bonferroni_lower_miss_difference\endcsname{0.02433}
\expandafter\def\csname simaudit@e3_sparse_st_c1_1000_feasible_path-minus-bonferroni_lower_miss_paired_mcse\endcsname{0.002814}
\expandafter\def\csname simaudit@e3_sparse_st_c1_1000_feasible_path-minus-bonferroni_upper_miss_difference\endcsname{0.026}
\expandafter\def\csname simaudit@e3_sparse_st_c1_1000_feasible_path-minus-bonferroni_upper_miss_paired_mcse\endcsname{0.002906}
\expandafter\def\csname simaudit@e3_sparse_st_c1_1000_feasible_path-minus-bonferroni_length_difference\endcsname{-40.43}
\expandafter\def\csname simaudit@e3_sparse_st_c1_1000_feasible_path-minus-bonferroni_length_paired_mcse\endcsname{0.04323}
\expandafter\def\csname simaudit@e3_sparse_st_c1_1000_feasible_path-over-bonferroni_length_ratio_difference\endcsname{0.0002846}
\expandafter\def\csname simaudit@e3_sparse_st_c1_1000_feasible_path-over-bonferroni_length_ratio_paired_mcse\endcsname{\ensuremath{2.628\times10^{-7}}}
\expandafter\def\csname simaudit@e3_sparse_st_c1_10000_pathvar_gaussian-minus-conventional_covered_difference\endcsname{0.1027}
\expandafter\def\csname simaudit@e3_sparse_st_c1_10000_pathvar_gaussian-minus-conventional_covered_paired_mcse\endcsname{0.005542}
\expandafter\def\csname simaudit@e3_sparse_st_c1_10000_pathvar_gaussian-minus-conventional_lower_miss_difference\endcsname{-0.055}
\expandafter\def\csname simaudit@e3_sparse_st_c1_10000_pathvar_gaussian-minus-conventional_lower_miss_paired_mcse\endcsname{0.004163}
\expandafter\def\csname simaudit@e3_sparse_st_c1_10000_pathvar_gaussian-minus-conventional_upper_miss_difference\endcsname{-0.04767}
\expandafter\def\csname simaudit@e3_sparse_st_c1_10000_pathvar_gaussian-minus-conventional_upper_miss_paired_mcse\endcsname{0.003891}
\expandafter\def\csname simaudit@e3_sparse_st_c1_10000_pathvar_gaussian-minus-conventional_length_difference\endcsname{\ensuremath{9.484\times10^{-5}}}
\expandafter\def\csname simaudit@e3_sparse_st_c1_10000_pathvar_gaussian-minus-conventional_length_paired_mcse\endcsname{\ensuremath{1.173\times10^{-7}}}
\expandafter\def\csname simaudit@e3_sparse_st_c1_10000_pathvar_gaussian-over-conventional_length_ratio_difference\endcsname{1.353}
\expandafter\def\csname simaudit@e3_sparse_st_c1_10000_pathvar_gaussian-over-conventional_length_ratio_paired_mcse\endcsname{0.000533}
\expandafter\def\csname simaudit@e3_sparse_st_c1_10000_feasible_path-minus-pathvar_gaussian_covered_difference\endcsname{-0.0003333}
\expandafter\def\csname simaudit@e3_sparse_st_c1_10000_feasible_path-minus-pathvar_gaussian_covered_paired_mcse\endcsname{0.001453}
\expandafter\def\csname simaudit@e3_sparse_st_c1_10000_feasible_path-minus-pathvar_gaussian_lower_miss_difference\endcsname{-0.002667}
\expandafter\def\csname simaudit@e3_sparse_st_c1_10000_feasible_path-minus-pathvar_gaussian_lower_miss_paired_mcse\endcsname{0.001053}
\expandafter\def\csname simaudit@e3_sparse_st_c1_10000_feasible_path-minus-pathvar_gaussian_upper_miss_difference\endcsname{0.003}
\expandafter\def\csname simaudit@e3_sparse_st_c1_10000_feasible_path-minus-pathvar_gaussian_upper_miss_paired_mcse\endcsname{0.0009987}
\expandafter\def\csname simaudit@e3_sparse_st_c1_10000_feasible_path-minus-pathvar_gaussian_length_difference\endcsname{\ensuremath{-2.159\times10^{-6}}}
\expandafter\def\csname simaudit@e3_sparse_st_c1_10000_feasible_path-minus-pathvar_gaussian_length_paired_mcse\endcsname{\ensuremath{5.797\times10^{-8}}}
\expandafter\def\csname simaudit@e3_sparse_st_c1_10000_feasible_path-over-pathvar_gaussian_length_ratio_difference\endcsname{0.9941}
\expandafter\def\csname simaudit@e3_sparse_st_c1_10000_feasible_path-over-pathvar_gaussian_length_ratio_paired_mcse\endcsname{0.0001591}
\expandafter\def\csname simaudit@e3_sparse_st_c1_10000_wf_pathshape-minus-conventional_covered_difference\endcsname{-0.002333}
\expandafter\def\csname simaudit@e3_sparse_st_c1_10000_wf_pathshape-minus-conventional_covered_paired_mcse\endcsname{0.002082}
\expandafter\def\csname simaudit@e3_sparse_st_c1_10000_wf_pathshape-minus-conventional_lower_miss_difference\endcsname{-0.005333}
\expandafter\def\csname simaudit@e3_sparse_st_c1_10000_wf_pathshape-minus-conventional_lower_miss_paired_mcse\endcsname{0.00133}
\expandafter\def\csname simaudit@e3_sparse_st_c1_10000_wf_pathshape-minus-conventional_upper_miss_difference\endcsname{0.007667}
\expandafter\def\csname simaudit@e3_sparse_st_c1_10000_wf_pathshape-minus-conventional_upper_miss_paired_mcse\endcsname{0.001593}
\expandafter\def\csname simaudit@e3_sparse_st_c1_10000_wf_pathshape-minus-conventional_length_difference\endcsname{\ensuremath{-1.596\times10^{-6}}}
\expandafter\def\csname simaudit@e3_sparse_st_c1_10000_wf_pathshape-minus-conventional_length_paired_mcse\endcsname{\ensuremath{4.285\times10^{-8}}}
\expandafter\def\csname simaudit@e3_sparse_st_c1_10000_wf_pathshape-over-conventional_length_ratio_difference\endcsname{0.9941}
\expandafter\def\csname simaudit@e3_sparse_st_c1_10000_wf_pathshape-over-conventional_length_ratio_paired_mcse\endcsname{0.0001591}
\expandafter\def\csname simaudit@e3_sparse_st_c1_10000_oracle_path-minus-oracle_gaussian_covered_difference\endcsname{-0.001333}
\expandafter\def\csname simaudit@e3_sparse_st_c1_10000_oracle_path-minus-oracle_gaussian_covered_paired_mcse\endcsname{0.001491}
\expandafter\def\csname simaudit@e3_sparse_st_c1_10000_oracle_path-minus-oracle_gaussian_lower_miss_difference\endcsname{-0.002667}
\expandafter\def\csname simaudit@e3_sparse_st_c1_10000_oracle_path-minus-oracle_gaussian_lower_miss_paired_mcse\endcsname{0.0009417}
\expandafter\def\csname simaudit@e3_sparse_st_c1_10000_oracle_path-minus-oracle_gaussian_upper_miss_difference\endcsname{0.004}
\expandafter\def\csname simaudit@e3_sparse_st_c1_10000_oracle_path-minus-oracle_gaussian_upper_miss_paired_mcse\endcsname{0.001153}
\expandafter\def\csname simaudit@e3_sparse_st_c1_10000_oracle_path-minus-oracle_gaussian_length_difference\endcsname{\ensuremath{-1.535\times10^{-6}}}
\expandafter\def\csname simaudit@e3_sparse_st_c1_10000_oracle_path-minus-oracle_gaussian_length_paired_mcse\endcsname{\ensuremath{4.067\times10^{-22}}}
\expandafter\def\csname simaudit@e3_sparse_st_c1_10000_oracle_path-over-oracle_gaussian_length_ratio_difference\endcsname{0.9958}
\expandafter\def\csname simaudit@e3_sparse_st_c1_10000_oracle_path-over-oracle_gaussian_length_ratio_paired_mcse\endcsname{\ensuremath{3.344\times10^{-18}}}
\expandafter\def\csname simaudit@e3_sparse_st_c1_10000_feasible_path-minus-bonferroni_covered_difference\endcsname{-0.04767}
\expandafter\def\csname simaudit@e3_sparse_st_c1_10000_feasible_path-minus-bonferroni_covered_paired_mcse\endcsname{0.003891}
\expandafter\def\csname simaudit@e3_sparse_st_c1_10000_feasible_path-minus-bonferroni_lower_miss_difference\endcsname{0.02467}
\expandafter\def\csname simaudit@e3_sparse_st_c1_10000_feasible_path-minus-bonferroni_lower_miss_paired_mcse\endcsname{0.002832}
\expandafter\def\csname simaudit@e3_sparse_st_c1_10000_feasible_path-minus-bonferroni_upper_miss_difference\endcsname{0.023}
\expandafter\def\csname simaudit@e3_sparse_st_c1_10000_feasible_path-minus-bonferroni_upper_miss_paired_mcse\endcsname{0.002737}
\expandafter\def\csname simaudit@e3_sparse_st_c1_10000_feasible_path-minus-bonferroni_length_difference\endcsname{-12.69}
\expandafter\def\csname simaudit@e3_sparse_st_c1_10000_feasible_path-minus-bonferroni_length_paired_mcse\endcsname{0.004297}
\expandafter\def\csname simaudit@e3_sparse_st_c1_10000_feasible_path-over-bonferroni_length_ratio_difference\endcsname{\ensuremath{2.851\times10^{-5}}}
\expandafter\def\csname simaudit@e3_sparse_st_c1_10000_feasible_path-over-bonferroni_length_ratio_paired_mcse\endcsname{\ensuremath{1.047\times10^{-8}}}
\expandafter\def\csname simaudit@e3_sparse_st_c1_100000_pathvar_gaussian-minus-conventional_covered_difference\endcsname{0.1055}
\expandafter\def\csname simaudit@e3_sparse_st_c1_100000_pathvar_gaussian-minus-conventional_covered_paired_mcse\endcsname{0.006871}
\expandafter\def\csname simaudit@e3_sparse_st_c1_100000_pathvar_gaussian-minus-conventional_lower_miss_difference\endcsname{-0.059}
\expandafter\def\csname simaudit@e3_sparse_st_c1_100000_pathvar_gaussian-minus-conventional_lower_miss_paired_mcse\endcsname{0.00527}
\expandafter\def\csname simaudit@e3_sparse_st_c1_100000_pathvar_gaussian-minus-conventional_upper_miss_difference\endcsname{-0.0465}
\expandafter\def\csname simaudit@e3_sparse_st_c1_100000_pathvar_gaussian-minus-conventional_upper_miss_paired_mcse\endcsname{0.00471}
\expandafter\def\csname simaudit@e3_sparse_st_c1_100000_pathvar_gaussian-minus-conventional_length_difference\endcsname{\ensuremath{3.012\times10^{-6}}}
\expandafter\def\csname simaudit@e3_sparse_st_c1_100000_pathvar_gaussian-minus-conventional_length_paired_mcse\endcsname{\ensuremath{4.037\times10^{-9}}}
\expandafter\def\csname simaudit@e3_sparse_st_c1_100000_pathvar_gaussian-over-conventional_length_ratio_difference\endcsname{1.355}
\expandafter\def\csname simaudit@e3_sparse_st_c1_100000_pathvar_gaussian-over-conventional_length_ratio_paired_mcse\endcsname{0.0005793}
\expandafter\def\csname simaudit@e3_sparse_st_c1_100000_feasible_path-minus-pathvar_gaussian_covered_difference\endcsname{-0.001}
\expandafter\def\csname simaudit@e3_sparse_st_c1_100000_feasible_path-minus-pathvar_gaussian_covered_paired_mcse\endcsname{0.002237}
\expandafter\def\csname simaudit@e3_sparse_st_c1_100000_feasible_path-minus-pathvar_gaussian_lower_miss_difference\endcsname{-0.0045}
\expandafter\def\csname simaudit@e3_sparse_st_c1_100000_feasible_path-minus-pathvar_gaussian_lower_miss_paired_mcse\endcsname{0.001497}
\expandafter\def\csname simaudit@e3_sparse_st_c1_100000_feasible_path-minus-pathvar_gaussian_upper_miss_difference\endcsname{0.0055}
\expandafter\def\csname simaudit@e3_sparse_st_c1_100000_feasible_path-minus-pathvar_gaussian_upper_miss_paired_mcse\endcsname{0.001654}
\expandafter\def\csname simaudit@e3_sparse_st_c1_100000_feasible_path-minus-pathvar_gaussian_length_difference\endcsname{\ensuremath{-6.536\times10^{-8}}}
\expandafter\def\csname simaudit@e3_sparse_st_c1_100000_feasible_path-minus-pathvar_gaussian_length_paired_mcse\endcsname{\ensuremath{2.246\times10^{-9}}}
\expandafter\def\csname simaudit@e3_sparse_st_c1_100000_feasible_path-over-pathvar_gaussian_length_ratio_difference\endcsname{0.9943}
\expandafter\def\csname simaudit@e3_sparse_st_c1_100000_feasible_path-over-pathvar_gaussian_length_ratio_paired_mcse\endcsname{0.0001951}
\expandafter\def\csname simaudit@e3_sparse_st_c1_100000_wf_pathshape-minus-conventional_covered_difference\endcsname{-0.001}
\expandafter\def\csname simaudit@e3_sparse_st_c1_100000_wf_pathshape-minus-conventional_covered_paired_mcse\endcsname{0.002916}
\expandafter\def\csname simaudit@e3_sparse_st_c1_100000_wf_pathshape-minus-conventional_lower_miss_difference\endcsname{-0.0075}
\expandafter\def\csname simaudit@e3_sparse_st_c1_100000_wf_pathshape-minus-conventional_lower_miss_paired_mcse\endcsname{0.002055}
\expandafter\def\csname simaudit@e3_sparse_st_c1_100000_wf_pathshape-minus-conventional_upper_miss_difference\endcsname{0.0085}
\expandafter\def\csname simaudit@e3_sparse_st_c1_100000_wf_pathshape-minus-conventional_upper_miss_paired_mcse\endcsname{0.002053}
\expandafter\def\csname simaudit@e3_sparse_st_c1_100000_wf_pathshape-minus-conventional_length_difference\endcsname{\ensuremath{-4.827\times10^{-8}}}
\expandafter\def\csname simaudit@e3_sparse_st_c1_100000_wf_pathshape-minus-conventional_length_paired_mcse\endcsname{\ensuremath{1.659\times10^{-9}}}
\expandafter\def\csname simaudit@e3_sparse_st_c1_100000_wf_pathshape-over-conventional_length_ratio_difference\endcsname{0.9943}
\expandafter\def\csname simaudit@e3_sparse_st_c1_100000_wf_pathshape-over-conventional_length_ratio_paired_mcse\endcsname{0.0001951}
\expandafter\def\csname simaudit@e3_sparse_st_c1_100000_oracle_path-minus-oracle_gaussian_covered_difference\endcsname{0.0035}
\expandafter\def\csname simaudit@e3_sparse_st_c1_100000_oracle_path-minus-oracle_gaussian_covered_paired_mcse\endcsname{0.002179}
\expandafter\def\csname simaudit@e3_sparse_st_c1_100000_oracle_path-minus-oracle_gaussian_lower_miss_difference\endcsname{-0.0065}
\expandafter\def\csname simaudit@e3_sparse_st_c1_100000_oracle_path-minus-oracle_gaussian_lower_miss_paired_mcse\endcsname{0.001797}
\expandafter\def\csname simaudit@e3_sparse_st_c1_100000_oracle_path-minus-oracle_gaussian_upper_miss_difference\endcsname{0.003}
\expandafter\def\csname simaudit@e3_sparse_st_c1_100000_oracle_path-minus-oracle_gaussian_upper_miss_paired_mcse\endcsname{0.001223}
\expandafter\def\csname simaudit@e3_sparse_st_c1_100000_oracle_path-minus-oracle_gaussian_length_difference\endcsname{\ensuremath{-4.854\times10^{-8}}}
\expandafter\def\csname simaudit@e3_sparse_st_c1_100000_oracle_path-minus-oracle_gaussian_length_paired_mcse\endcsname{0}
\expandafter\def\csname simaudit@e3_sparse_st_c1_100000_oracle_path-over-oracle_gaussian_length_ratio_difference\endcsname{0.9958}
\expandafter\def\csname simaudit@e3_sparse_st_c1_100000_oracle_path-over-oracle_gaussian_length_ratio_paired_mcse\endcsname{\ensuremath{2.483\times10^{-18}}}
\expandafter\def\csname simaudit@e3_sparse_st_c1_100000_feasible_path-minus-bonferroni_covered_difference\endcsname{-0.0465}
\expandafter\def\csname simaudit@e3_sparse_st_c1_100000_feasible_path-minus-bonferroni_covered_paired_mcse\endcsname{0.00471}
\expandafter\def\csname simaudit@e3_sparse_st_c1_100000_feasible_path-minus-bonferroni_lower_miss_difference\endcsname{0.0215}
\expandafter\def\csname simaudit@e3_sparse_st_c1_100000_feasible_path-minus-bonferroni_lower_miss_paired_mcse\endcsname{0.003244}
\expandafter\def\csname simaudit@e3_sparse_st_c1_100000_feasible_path-minus-bonferroni_upper_miss_difference\endcsname{0.025}
\expandafter\def\csname simaudit@e3_sparse_st_c1_100000_feasible_path-minus-bonferroni_upper_miss_paired_mcse\endcsname{0.003492}
\expandafter\def\csname simaudit@e3_sparse_st_c1_100000_feasible_path-minus-bonferroni_length_difference\endcsname{-4.01}
\expandafter\def\csname simaudit@e3_sparse_st_c1_100000_feasible_path-minus-bonferroni_length_paired_mcse\endcsname{0.0005346}
\expandafter\def\csname simaudit@e3_sparse_st_c1_100000_feasible_path-over-bonferroni_length_ratio_difference\endcsname{\ensuremath{2.854\times10^{-6}}}
\expandafter\def\csname simaudit@e3_sparse_st_c1_100000_feasible_path-over-bonferroni_length_ratio_paired_mcse\endcsname{\ensuremath{9.042\times10^{-10}}}
\expandafter\def\csname simaudit@e1_nested_ols_100_median_endpoint_shift_over_length\endcsname{0.01064}
\expandafter\def\csname simaudit@e1_nested_ols_100_maximum_endpoint_shift_over_length\endcsname{0.03069}
\expandafter\def\csname simaudit@e1_nested_ols_5000_median_endpoint_shift_over_length\endcsname{0.01018}
\expandafter\def\csname simaudit@e1_nested_ols_5000_maximum_endpoint_shift_over_length\endcsname{0.02761}
\expandafter\def\csname simaudit@e4_rho0_100_median_endpoint_shift_over_length\endcsname{0.0104}
\expandafter\def\csname simaudit@e4_rho0_100_maximum_endpoint_shift_over_length\endcsname{0.05724}
\expandafter\def\csname simaudit@e4_rho0_5000_median_endpoint_shift_over_length\endcsname{0.01108}
\expandafter\def\csname simaudit@e4_rho0_5000_maximum_endpoint_shift_over_length\endcsname{0.03671}
\expandafter\def\csname simaudit@e4_rho06_100_median_endpoint_shift_over_length\endcsname{0.01122}
\expandafter\def\csname simaudit@e4_rho06_100_maximum_endpoint_shift_over_length\endcsname{0.0401}
\expandafter\def\csname simaudit@e4_rho06_5000_median_endpoint_shift_over_length\endcsname{0.01114}
\expandafter\def\csname simaudit@e4_rho06_5000_maximum_endpoint_shift_over_length\endcsname{0.02915}
\expandafter\def\csname simaudit@e2_alpha050_c05_100_median_endpoint_shift_over_length\endcsname{0.007326}
\expandafter\def\csname simaudit@e2_alpha050_c05_100_maximum_endpoint_shift_over_length\endcsname{0.02498}
\expandafter\def\csname simaudit@e2_alpha050_c05_5000_median_endpoint_shift_over_length\endcsname{0.009413}
\expandafter\def\csname simaudit@e2_alpha050_c05_5000_maximum_endpoint_shift_over_length\endcsname{0.01858}
\expandafter\def\csname simaudit@e2_alpha050_c1_100_median_endpoint_shift_over_length\endcsname{0.006816}
\expandafter\def\csname simaudit@e2_alpha050_c1_100_maximum_endpoint_shift_over_length\endcsname{0.02157}
\expandafter\def\csname simaudit@e2_alpha050_c1_5000_median_endpoint_shift_over_length\endcsname{0.007861}
\expandafter\def\csname simaudit@e2_alpha050_c1_5000_maximum_endpoint_shift_over_length\endcsname{0.02167}
\expandafter\def\csname simaudit@e2_alpha050_c2_100_median_endpoint_shift_over_length\endcsname{0.00791}
\expandafter\def\csname simaudit@e2_alpha050_c2_100_maximum_endpoint_shift_over_length\endcsname{0.02248}
\expandafter\def\csname simaudit@e2_alpha050_c2_5000_median_endpoint_shift_over_length\endcsname{0.007389}
\expandafter\def\csname simaudit@e2_alpha050_c2_5000_maximum_endpoint_shift_over_length\endcsname{0.02162}
\expandafter\def\csname simaudit@e3_sparse_lasso_c1_100_median_endpoint_shift_over_length\endcsname{0.01419}
\expandafter\def\csname simaudit@e3_sparse_lasso_c1_100_maximum_endpoint_shift_over_length\endcsname{0.03662}
\expandafter\def\csname simaudit@e3_sparse_lasso_c1_100_coverage_changes\endcsname{0}
\expandafter\def\csname simaudit@e3_sparse_lasso_c1_100_shape_increment_changes\endcsname{1}
\expandafter\def\csname simaudit@e3_sparse_lasso_c1_100_mean_shape_increment_change\endcsname{0.02}
\expandafter\def\csname simaudit@e3_sparse_lasso_c1_100000_median_endpoint_shift_over_length\endcsname{0.01047}
\expandafter\def\csname simaudit@e3_sparse_lasso_c1_100000_maximum_endpoint_shift_over_length\endcsname{0.02506}
\expandafter\def\csname simaudit@e3_sparse_lasso_c1_100000_coverage_changes\endcsname{0}
\expandafter\def\csname simaudit@e3_sparse_lasso_c1_100000_shape_increment_changes\endcsname{0}
\expandafter\def\csname simaudit@e3_sparse_lasso_c1_100000_mean_shape_increment_change\endcsname{0}
\expandafter\def\csname simaudit@e3_sparse_lasso_toeplitz_rho050_c1_100_median_endpoint_shift_over_length\endcsname{0.01173}
\expandafter\def\csname simaudit@e3_sparse_lasso_toeplitz_rho050_c1_100_maximum_endpoint_shift_over_length\endcsname{0.02149}
\expandafter\def\csname simaudit@e3_sparse_lasso_toeplitz_rho050_c1_100_coverage_changes\endcsname{0}
\expandafter\def\csname simaudit@e3_sparse_lasso_toeplitz_rho050_c1_100_shape_increment_changes\endcsname{1}
\expandafter\def\csname simaudit@e3_sparse_lasso_toeplitz_rho050_c1_100_mean_shape_increment_change\endcsname{0.02}
\expandafter\def\csname simaudit@e3_sparse_lasso_toeplitz_rho050_c1_100000_median_endpoint_shift_over_length\endcsname{0.01002}
\expandafter\def\csname simaudit@e3_sparse_lasso_toeplitz_rho050_c1_100000_maximum_endpoint_shift_over_length\endcsname{0.02294}
\expandafter\def\csname simaudit@e3_sparse_lasso_toeplitz_rho050_c1_100000_coverage_changes\endcsname{0}
\expandafter\def\csname simaudit@e3_sparse_lasso_toeplitz_rho050_c1_100000_shape_increment_changes\endcsname{0}
\expandafter\def\csname simaudit@e3_sparse_lasso_toeplitz_rho050_c1_100000_mean_shape_increment_change\endcsname{0}
\expandafter\def\csname simaudit@e3_sparse_st_c1_100_median_endpoint_shift_over_length\endcsname{0.01022}
\expandafter\def\csname simaudit@e3_sparse_st_c1_100_maximum_endpoint_shift_over_length\endcsname{0.03492}
\expandafter\def\csname simaudit@e3_sparse_st_c1_100_coverage_changes\endcsname{0}
\expandafter\def\csname simaudit@e3_sparse_st_c1_100_shape_increment_changes\endcsname{1}
\expandafter\def\csname simaudit@e3_sparse_st_c1_100_mean_shape_increment_change\endcsname{-0.02}
\expandafter\def\csname simaudit@e3_sparse_st_c1_100000_median_endpoint_shift_over_length\endcsname{0.01236}
\expandafter\def\csname simaudit@e3_sparse_st_c1_100000_maximum_endpoint_shift_over_length\endcsname{0.04459}
\expandafter\def\csname simaudit@e3_sparse_st_c1_100000_coverage_changes\endcsname{0}
\expandafter\def\csname simaudit@e3_sparse_st_c1_100000_shape_increment_changes\endcsname{0}
\expandafter\def\csname simaudit@e3_sparse_st_c1_100000_mean_shape_increment_change\endcsname{0}
\expandafter\def\csname simaudit@e3_sparse_lasso_c1_100_conditional_seconds_mean\endcsname{0.1856}
\expandafter\def\csname simaudit@e3_sparse_lasso_c1_100_local_solver_kkt_max\endcsname{\ensuremath{2.029\times10^{-9}}}
\expandafter\def\csname simaudit@e3_sparse_lasso_c1_100_conditional_fold_states\endcsname{\ensuremath{1\times10^{8}}}
\expandafter\def\csname simaudit@e3_sparse_lasso_c1_100_conditional_near_boundary_count\endcsname{12}
\expandafter\def\csname simaudit@e3_sparse_lasso_c1_100_conditional_boundary_margin_min\endcsname{\ensuremath{9.928\times10^{-9}}}
\expandafter\def\csname simaudit@e3_sparse_lasso_c1_1000_conditional_seconds_mean\endcsname{0.1087}
\expandafter\def\csname simaudit@e3_sparse_lasso_c1_1000_local_solver_kkt_max\endcsname{\ensuremath{3.559\times10^{-10}}}
\expandafter\def\csname simaudit@e3_sparse_lasso_c1_1000_conditional_fold_states\endcsname{\ensuremath{1\times10^{8}}}
\expandafter\def\csname simaudit@e3_sparse_lasso_c1_1000_conditional_near_boundary_count\endcsname{10}
\expandafter\def\csname simaudit@e3_sparse_lasso_c1_1000_conditional_boundary_margin_min\endcsname{\ensuremath{5.762\times10^{-9}}}
\expandafter\def\csname simaudit@e3_sparse_lasso_c1_10000_conditional_seconds_mean\endcsname{0.1001}
\expandafter\def\csname simaudit@e3_sparse_lasso_c1_10000_local_solver_kkt_max\endcsname{\ensuremath{7.171\times10^{-11}}}
\expandafter\def\csname simaudit@e3_sparse_lasso_c1_10000_conditional_fold_states\endcsname{\ensuremath{1\times10^{8}}}
\expandafter\def\csname simaudit@e3_sparse_lasso_c1_10000_conditional_near_boundary_count\endcsname{14}
\expandafter\def\csname simaudit@e3_sparse_lasso_c1_10000_conditional_boundary_margin_min\endcsname{\ensuremath{4.968\times10^{-9}}}
\expandafter\def\csname simaudit@e3_sparse_lasso_c1_100000_conditional_seconds_mean\endcsname{0.153}
\expandafter\def\csname simaudit@e3_sparse_lasso_c1_100000_local_solver_kkt_max\endcsname{\ensuremath{2.429\times10^{-11}}}
\expandafter\def\csname simaudit@e3_sparse_lasso_c1_100000_conditional_fold_states\endcsname{\ensuremath{7.5\times10^{7}}}
\expandafter\def\csname simaudit@e3_sparse_lasso_c1_100000_conditional_near_boundary_count\endcsname{3}
\expandafter\def\csname simaudit@e3_sparse_lasso_c1_100000_conditional_boundary_margin_min\endcsname{\ensuremath{4.035\times10^{-8}}}
\expandafter\def\csname simaudit@e3_sparse_lasso_toeplitz_rho050_c1_100_conditional_seconds_mean\endcsname{0.252}
\expandafter\def\csname simaudit@e3_sparse_lasso_toeplitz_rho050_c1_100_local_solver_kkt_max\endcsname{\ensuremath{5.073\times10^{-9}}}
\expandafter\def\csname simaudit@e3_sparse_lasso_toeplitz_rho050_c1_100_conditional_fold_states\endcsname{\ensuremath{1\times10^{8}}}
\expandafter\def\csname simaudit@e3_sparse_lasso_toeplitz_rho050_c1_100_conditional_near_boundary_count\endcsname{15}
\expandafter\def\csname simaudit@e3_sparse_lasso_toeplitz_rho050_c1_100_conditional_boundary_margin_min\endcsname{\ensuremath{1.456\times10^{-9}}}
\expandafter\def\csname simaudit@e3_sparse_lasso_toeplitz_rho050_c1_1000_conditional_seconds_mean\endcsname{0.1981}
\expandafter\def\csname simaudit@e3_sparse_lasso_toeplitz_rho050_c1_1000_local_solver_kkt_max\endcsname{\ensuremath{2.993\times10^{-9}}}
\expandafter\def\csname simaudit@e3_sparse_lasso_toeplitz_rho050_c1_1000_conditional_fold_states\endcsname{\ensuremath{1\times10^{8}}}
\expandafter\def\csname simaudit@e3_sparse_lasso_toeplitz_rho050_c1_1000_conditional_near_boundary_count\endcsname{9}
\expandafter\def\csname simaudit@e3_sparse_lasso_toeplitz_rho050_c1_1000_conditional_boundary_margin_min\endcsname{\ensuremath{2.23\times10^{-8}}}
\expandafter\def\csname simaudit@e3_sparse_lasso_toeplitz_rho050_c1_10000_conditional_seconds_mean\endcsname{0.1939}
\expandafter\def\csname simaudit@e3_sparse_lasso_toeplitz_rho050_c1_10000_local_solver_kkt_max\endcsname{\ensuremath{2.768\times10^{-9}}}
\expandafter\def\csname simaudit@e3_sparse_lasso_toeplitz_rho050_c1_10000_conditional_fold_states\endcsname{\ensuremath{1\times10^{8}}}
\expandafter\def\csname simaudit@e3_sparse_lasso_toeplitz_rho050_c1_10000_conditional_near_boundary_count\endcsname{12}
\expandafter\def\csname simaudit@e3_sparse_lasso_toeplitz_rho050_c1_10000_conditional_boundary_margin_min\endcsname{\ensuremath{1.168\times10^{-8}}}
\expandafter\def\csname simaudit@e3_sparse_lasso_toeplitz_rho050_c1_100000_conditional_seconds_mean\endcsname{0.1983}
\expandafter\def\csname simaudit@e3_sparse_lasso_toeplitz_rho050_c1_100000_local_solver_kkt_max\endcsname{\ensuremath{2.878\times10^{-9}}}
\expandafter\def\csname simaudit@e3_sparse_lasso_toeplitz_rho050_c1_100000_conditional_fold_states\endcsname{\ensuremath{7.5\times10^{7}}}
\expandafter\def\csname simaudit@e3_sparse_lasso_toeplitz_rho050_c1_100000_conditional_near_boundary_count\endcsname{5}
\expandafter\def\csname simaudit@e3_sparse_lasso_toeplitz_rho050_c1_100000_conditional_boundary_margin_min\endcsname{\ensuremath{1.295\times10^{-8}}}
\expandafter\def\csname simaudit@e3_sparse_st_c1_100_conditional_seconds_mean\endcsname{0.008222}
\expandafter\def\csname simaudit@e3_sparse_st_c1_100_local_solver_kkt_max\endcsname{0}
\expandafter\def\csname simaudit@e3_sparse_st_c1_100_conditional_fold_states\endcsname{\ensuremath{1.5\times10^{8}}}
\expandafter\def\csname simaudit@e3_sparse_st_c1_100_conditional_near_boundary_count\endcsname{17}
\expandafter\def\csname simaudit@e3_sparse_st_c1_100_conditional_boundary_margin_min\endcsname{\ensuremath{5.353\times10^{-9}}}
\expandafter\def\csname simaudit@e3_sparse_st_c1_1000_conditional_seconds_mean\endcsname{0.008097}
\expandafter\def\csname simaudit@e3_sparse_st_c1_1000_local_solver_kkt_max\endcsname{0}
\expandafter\def\csname simaudit@e3_sparse_st_c1_1000_conditional_fold_states\endcsname{\ensuremath{1.5\times10^{8}}}
\expandafter\def\csname simaudit@e3_sparse_st_c1_1000_conditional_near_boundary_count\endcsname{6}
\expandafter\def\csname simaudit@e3_sparse_st_c1_1000_conditional_boundary_margin_min\endcsname{\ensuremath{3.032\times10^{-9}}}
\expandafter\def\csname simaudit@e3_sparse_st_c1_10000_conditional_seconds_mean\endcsname{0.007681}
\expandafter\def\csname simaudit@e3_sparse_st_c1_10000_local_solver_kkt_max\endcsname{0}
\expandafter\def\csname simaudit@e3_sparse_st_c1_10000_conditional_fold_states\endcsname{\ensuremath{1.5\times10^{8}}}
\expandafter\def\csname simaudit@e3_sparse_st_c1_10000_conditional_near_boundary_count\endcsname{16}
\expandafter\def\csname simaudit@e3_sparse_st_c1_10000_conditional_boundary_margin_min\endcsname{\ensuremath{2.409\times10^{-9}}}
\expandafter\def\csname simaudit@e3_sparse_st_c1_100000_conditional_seconds_mean\endcsname{0.008482}
\expandafter\def\csname simaudit@e3_sparse_st_c1_100000_local_solver_kkt_max\endcsname{0}
\expandafter\def\csname simaudit@e3_sparse_st_c1_100000_conditional_fold_states\endcsname{\ensuremath{1\times10^{8}}}
\expandafter\def\csname simaudit@e3_sparse_st_c1_100000_conditional_near_boundary_count\endcsname{13}
\expandafter\def\csname simaudit@e3_sparse_st_c1_100000_conditional_boundary_margin_min\endcsname{\ensuremath{8.345\times10^{-9}}}
\expandafter\def\csname simaudit@maximum_maximum_kkt_residual\endcsname{\ensuremath{7.522\times10^{-11}}}
\expandafter\def\csname simaudit@maximum_local_solver_kkt_max\endcsname{\ensuremath{5.073\times10^{-9}}}
\expandafter\def\csname simaudit@maximum_endpoint_shift_percent\endcsname{5.724}
\expandafter\def\csname simaudit@max_median_endpoint_shift_percent\endcsname{1.419}
\expandafter\def\csname simaudit@e1_nested_ols_100_ks_to_quadratic\endcsname{0.03407}
\expandafter\def\csname simaudit@e1_nested_ols_200_ks_to_quadratic\endcsname{0.02309}
\expandafter\def\csname simaudit@e1_nested_ols_500_ks_to_quadratic\endcsname{0.01157}
\expandafter\def\csname simaudit@e1_nested_ols_1000_ks_to_quadratic\endcsname{0.008859}
\expandafter\def\csname simaudit@e1_nested_ols_2000_ks_to_quadratic\endcsname{0.01627}
\expandafter\def\csname simaudit@e1_nested_ols_5000_ks_to_quadratic\endcsname{0.009348}
\expandafter\def\csname simaudit@e4_rho0_100_ks\endcsname{0.01736}
\expandafter\def\csname simaudit@e4_rho0_200_ks\endcsname{0.01934}
\expandafter\def\csname simaudit@e4_rho0_500_ks\endcsname{0.02066}
\expandafter\def\csname simaudit@e4_rho0_1000_ks\endcsname{0.01897}
\expandafter\def\csname simaudit@e4_rho0_2000_ks\endcsname{0.01864}
\expandafter\def\csname simaudit@e4_rho0_5000_ks\endcsname{0.0142}
\expandafter\def\csname simaudit@e4_rho06_100_ks\endcsname{0.05542}
\expandafter\def\csname simaudit@e4_rho06_200_ks\endcsname{0.03737}
\expandafter\def\csname simaudit@e4_rho06_500_ks\endcsname{0.02383}
\expandafter\def\csname simaudit@e4_rho06_1000_ks\endcsname{0.01746}
\expandafter\def\csname simaudit@e4_rho06_2000_ks\endcsname{0.02487}
\expandafter\def\csname simaudit@e4_rho06_5000_ks\endcsname{0.009124}
\expandafter\def\csname simaudit@e2_alpha025_c1_100_ks_z_gap_feasible_to_normal\endcsname{0.02765}
\expandafter\def\csname simaudit@e2_alpha025_c1_200_ks_z_gap_feasible_to_normal\endcsname{0.0283}
\expandafter\def\csname simaudit@e2_alpha025_c1_500_ks_z_gap_feasible_to_normal\endcsname{0.02086}
\expandafter\def\csname simaudit@e2_alpha025_c1_1000_ks_z_gap_feasible_to_normal\endcsname{0.01885}
\expandafter\def\csname simaudit@e2_alpha025_c1_2000_ks_z_gap_feasible_to_normal\endcsname{0.02032}
\expandafter\def\csname simaudit@e2_alpha025_c1_5000_ks_z_gap_feasible_to_normal\endcsname{0.01363}
\expandafter\def\csname simaudit@e2_alpha050_c05_100_ks_z_gap_feasible_to_normal\endcsname{0.04131}
\expandafter\def\csname simaudit@e2_alpha050_c05_200_ks_z_gap_feasible_to_normal\endcsname{0.02698}
\expandafter\def\csname simaudit@e2_alpha050_c05_500_ks_z_gap_feasible_to_normal\endcsname{0.01608}
\expandafter\def\csname simaudit@e2_alpha050_c05_1000_ks_z_gap_feasible_to_normal\endcsname{0.01137}
\expandafter\def\csname simaudit@e2_alpha050_c05_2000_ks_z_gap_feasible_to_normal\endcsname{0.01706}
\expandafter\def\csname simaudit@e2_alpha050_c05_5000_ks_z_gap_feasible_to_normal\endcsname{0.00593}
\expandafter\def\csname simaudit@e2_alpha050_c1_100_ks_z_gap_feasible_to_normal\endcsname{0.03429}
\expandafter\def\csname simaudit@e2_alpha050_c1_200_ks_z_gap_feasible_to_normal\endcsname{0.02156}
\expandafter\def\csname simaudit@e2_alpha050_c1_500_ks_z_gap_feasible_to_normal\endcsname{0.01562}
\expandafter\def\csname simaudit@e2_alpha050_c1_1000_ks_z_gap_feasible_to_normal\endcsname{0.01514}
\expandafter\def\csname simaudit@e2_alpha050_c1_2000_ks_z_gap_feasible_to_normal\endcsname{0.008027}
\expandafter\def\csname simaudit@e2_alpha050_c1_5000_ks_z_gap_feasible_to_normal\endcsname{0.009543}
\expandafter\def\csname simaudit@e2_alpha050_c2_100_ks_z_gap_feasible_to_normal\endcsname{0.03249}
\expandafter\def\csname simaudit@e2_alpha050_c2_200_ks_z_gap_feasible_to_normal\endcsname{0.01968}
\expandafter\def\csname simaudit@e2_alpha050_c2_500_ks_z_gap_feasible_to_normal\endcsname{0.01806}
\expandafter\def\csname simaudit@e2_alpha050_c2_1000_ks_z_gap_feasible_to_normal\endcsname{0.01345}
\expandafter\def\csname simaudit@e2_alpha050_c2_2000_ks_z_gap_feasible_to_normal\endcsname{0.007416}
\expandafter\def\csname simaudit@e2_alpha050_c2_5000_ks_z_gap_feasible_to_normal\endcsname{0.005534}
\expandafter\def\csname simaudit@e2_alpha075_c1_100_ks_z_gap_feasible_to_normal\endcsname{0.0408}
\expandafter\def\csname simaudit@e2_alpha075_c1_200_ks_z_gap_feasible_to_normal\endcsname{0.02822}
\expandafter\def\csname simaudit@e2_alpha075_c1_500_ks_z_gap_feasible_to_normal\endcsname{0.01806}
\expandafter\def\csname simaudit@e2_alpha075_c1_1000_ks_z_gap_feasible_to_normal\endcsname{0.01087}
\expandafter\def\csname simaudit@e2_alpha075_c1_2000_ks_z_gap_feasible_to_normal\endcsname{0.008299}
\expandafter\def\csname simaudit@e2_alpha075_c1_5000_ks_z_gap_feasible_to_normal\endcsname{0.01125}
\expandafter\def\csname simaudit@e2_alpha100_c1_100_ks_z_gap_feasible_to_normal\endcsname{0.04338}
\expandafter\def\csname simaudit@e2_alpha100_c1_200_ks_z_gap_feasible_to_normal\endcsname{0.03075}
\expandafter\def\csname simaudit@e2_alpha100_c1_500_ks_z_gap_feasible_to_normal\endcsname{0.01756}
\expandafter\def\csname simaudit@e2_alpha100_c1_1000_ks_z_gap_feasible_to_normal\endcsname{0.01244}
\expandafter\def\csname simaudit@e2_alpha100_c1_2000_ks_z_gap_feasible_to_normal\endcsname{0.01392}
\expandafter\def\csname simaudit@e2_alpha100_c1_5000_ks_z_gap_feasible_to_normal\endcsname{0.0153}

\newcommand{\SimNestedRows}{%
\addlinespace[.65ex]
\multicolumn{6}{@{}l}{\itshape Nested OLS}\\
100 & Within-fold Wald & 0.832 (0.007) & 0.1203 & 0.0480 & 0.1267 (0.000953)\\
 & Plug-in quadratic & 0.917 (0.005) & 0.0400 & 0.0433 & 0.1743 (0.000653)\\
\addlinespace[.4ex]
5000 & Within-fold Wald & 0.827 (0.007) & 0.1450 & 0.0283 & 0.002320 (\ensuremath{1.61\times10^{-5}})\\
 & Plug-in quadratic & 0.942 (0.004) & 0.0333 & 0.0250 & 0.003599 (\ensuremath{2.09\times10^{-6}})\\
}
\newcommand{\SimMixedRows}{%
\addlinespace[.65ex]
\multicolumn{6}{@{}l}{\itshape Mixed ridge--OLS, $\rho=0$}\\
100 & Within-fold Wald & 0.914 (0.005) & 0.0443 & 0.0413 & 0.1077 (0.000600)\\
 & Plug-in mixed & 0.961 (0.004) & 0.0193 & 0.0197 & 0.1498 (0.000348)\\
 & Oracle mixed & 0.959 (0.004) & 0.0220 & 0.0193 & 0.1506\\
 & Oracle variance-matched Gaussian & 0.959 (0.004) & 0.0093 & 0.0317 & 0.1467\\
\addlinespace[.4ex]
5000 & Within-fold Wald & 0.916 (0.005) & 0.0587 & 0.0257 & 0.002249 (\ensuremath{1.13\times10^{-5}})\\
 & Plug-in mixed & 0.951 (0.004) & 0.0240 & 0.0247 & 0.003012 (\ensuremath{1.29\times10^{-6}})\\
 & Oracle mixed & 0.952 (0.004) & 0.0247 & 0.0237 & 0.003013\\
 & Oracle variance-matched Gaussian & 0.947 (0.004) & 0.0133 & 0.0393 & 0.002933\\
\addlinespace[.65ex]
\multicolumn{6}{@{}l}{\itshape Mixed ridge--OLS, $\rho=.6$}\\
100 & Within-fold Wald & 0.920 (0.005) & 0.0453 & 0.0343 & 0.1098 (0.000647)\\
 & Plug-in mixed & 0.965 (0.003) & 0.0160 & 0.0190 & 0.1624 (0.000373)\\
 & Oracle mixed & 0.961 (0.004) & 0.0200 & 0.0193 & 0.1625\\
 & Oracle variance-matched Gaussian & 0.961 (0.004) & 0.0100 & 0.0290 & 0.1580\\
\addlinespace[.4ex]
5000 & Within-fold Wald & 0.914 (0.005) & 0.0660 & 0.0203 & 0.002431 (\ensuremath{1.40\times10^{-5}})\\
 & Plug-in mixed & 0.949 (0.004) & 0.0287 & 0.0223 & 0.003250 (\ensuremath{1.39\times10^{-6}})\\
 & Oracle mixed & 0.949 (0.004) & 0.0290 & 0.0217 & 0.003251\\
 & Oracle variance-matched Gaussian & 0.955 (0.004) & 0.0080 & 0.0367 & 0.003160\\
}
\newcommand{\SimRidgeRows}{%
$1/4$ & $1$ & 0.931 (0.005) & 0.947 (0.004) & 0.950 (0.004) & 0.959 (0.004) & 0.947 (0.004) & 0.954 (0.004)\\
$1/2$ & $1$ & 0.938 (0.004) & 0.935 (0.004) & 0.949 (0.004) & 0.950 (0.004) & 0.953 (0.004) & 0.954 (0.004)\\
$3/4$ & $1$ & 0.923 (0.005) & 0.919 (0.005) & 0.947 (0.004) & 0.946 (0.004) & 0.946 (0.004) & 0.946 (0.004)\\
$1$ & $1$ & 0.936 (0.004) & 0.928 (0.005) & 0.949 (0.004) & 0.948 (0.004) & 0.944 (0.004) & 0.944 (0.004)\\
\addlinespace[.75ex]
$1/2$ & $.5$ & 0.927 (0.005) & 0.922 (0.005) & 0.947 (0.004) & 0.946 (0.004) & 0.950 (0.004) & 0.950 (0.004)\\
$1/2$ & $2$ & 0.926 (0.005) & 0.930 (0.005) & 0.954 (0.004) & 0.955 (0.004) & 0.955 (0.004) & 0.956 (0.004)\\
}
\newcommand{\SimPathRows}{%
\addlinespace[.65ex]
\multicolumn{5}{@{}l}{\itshape Lasso, independent predictors}\\
Within-fold Wald & 0.834 (0.008) & 0.853 (0.008) & 0.846 (0.008) & 0.852 (0.009)\\
Path-variance Wald & 0.874 (0.007) & 0.953 (0.005) & 0.950 (0.005) & 0.952 (0.006)\\
Plug-in path & 0.871 (0.008) & 0.950 (0.005) & 0.947 (0.005) & 0.953 (0.005)\\
Oracle path & 0.851 (0.008) & 0.952 (0.005) & 0.949 (0.005) & 0.952 (0.006)\\
\addlinespace[.65ex]
\multicolumn{5}{@{}l}{\itshape Lasso, Toeplitz covariance}\\
Within-fold Wald & 0.841 (0.008) & 0.860 (0.008) & 0.857 (0.008) & 0.865 (0.009)\\
Path-variance Wald & 0.875 (0.007) & 0.940 (0.005) & 0.954 (0.005) & 0.961 (0.005)\\
Plug-in path & 0.874 (0.007) & 0.936 (0.005) & 0.953 (0.005) & 0.960 (0.005)\\
Oracle path & 0.862 (0.008) & 0.933 (0.006) & 0.953 (0.005) & 0.962 (0.005)\\
\addlinespace[.65ex]
\multicolumn{5}{@{}l}{\itshape Soft-thresholded OLS, independent predictors}\\
Within-fold Wald & 0.847 (0.007) & 0.857 (0.006) & 0.850 (0.007) & 0.849 (0.008)\\
Path-variance Wald & 0.925 (0.005) & 0.950 (0.004) & 0.953 (0.004) & 0.955 (0.005)\\
Plug-in path & 0.925 (0.005) & 0.950 (0.004) & 0.952 (0.004) & 0.954 (0.005)\\
Oracle path & 0.935 (0.005) & 0.949 (0.004) & 0.953 (0.004) & 0.957 (0.005)\\
}

\title{\Large\bfseries Cross-validation inference for comparing procedures\\
with similar predictive performance}
\author{Xiaoyang Xu\thanks{The first two authors contributed equally to this work.}
\quad Deqi Zheng\footnotemark[1]\\
{\small Qiuzhen College, Tsinghua University, China}\\[.55em]
Yuhong Yang\thanks{Corresponding author. \texttt{yyangsc@mail.tsinghua.edu.cn}}\\
{\small Yau Mathematical Sciences Center, Tsinghua University, China}}
\date{}
\begin{document}
\maketitle
\addtocontents{toc}{\protect\setcounter{tocdepth}{-1}}
\begin{abstract}
Cross-validation is routinely used to compare prediction procedures. When
competing procedures have similar accuracy, as is common in clinical risk
prediction and financial forecasting, it is important to quantify uncertainty
in their estimated difference in prediction risk. If the two procedures
make similar predictions, their shared noise cancels on common validation
data, allowing interactions between training and validation fluctuations to
dominate the comparison error. Gaussian intervals developed in the literature can then
undercover and become invalid. For $K$-fold cross-validation, we establish a general limit theory that
yields the correct scale and limiting distribution of the comparison
error across smooth and nonsmooth procedures.
In explicit examples, least-squares and ridge comparisons yield finer error
scales and non-Gaussian limits, while Lasso comparisons with nearby penalties additionally reflect randomness in variable selection. From these limiting distributions
we construct confidence intervals that are pointwise asymptotically valid
under regularity conditions. In simulations where standard intervals
undercover, the proposed intervals restore coverage close to the nominal
level as sample size grows and, in the Lasso designs studied, reduce
mean length relative to conservative combinations of individual risk
intervals by factors ranging from over $200$ to over $10^5$.
\end{abstract}

\section{Introduction}\label{bio:intro}
Cross-validation (CV) has become a routine tool for assessing and comparing
prediction procedures since the pioneering work of \citet{Stone1974} and
\citet{Geisser1975}. It serves two related purposes: estimating prediction
error \citep{Efron1983} and selecting among competing procedures
\citep{Shao1993,Yang2007}. For model selection, consistency of
cross-validation has been established under appropriate data-splitting
ratios for linear models \citep{Shao1993} and for comparing general 
regression procedures \citep{Yang2007}, while \citet{ZhangYang2015} examine
how the splitting ratio and cross-validation scheme affect the selection of
model selection procedures.

The theoretical results in the literature show that consistency of CV depends critically on the data-splitting ratio and that no single choice works in general. In practice, therefore, the property of consistent model selection alone is
insufficient, because one does not know if the data-splitting ratio chosen is suitable for the model comparison task at hand. It is particularly challenging when competing procedures differ only slightly in predictive accuracy, yet this small difference may be important in medical, financial and many other applications. In clinical risk prediction comparisons at low risk of
bias, machine learning methods have shown no significant advantage over
logistic regression \citep{ChristodoulouEtAl2019}, and in equity premium
forecasting, predictive regressions have generally not outperformed the
historical mean out of sample \citep{WelchGoyal2008}. Linear and logistic
regression, with or without ridge \citep{HoerlKennard1970} or Lasso
\citep{Tibshirani1996} penalties, are standard tools in these areas
\citep{PavlouEtAl2015,GuKellyXiu2020}, where analysts routinely ask whether
adding predictors, applying shrinkage or adjusting a penalty improves
prediction slightly or moderately (if really lucky); in a simulation study of clinical risk models, shrinkage improved
calibration on average but often worked poorly in many individual data sets
\citep{VanCalsterEtAl2020}. In such settings, it is important to understand
the difference in predictive performance between two competing procedures
and to quantify its uncertainty by standard errors or confidence intervals of the performance difference,
distinguishing a genuine gain from estimation fluctuation.

Against this background, it is crucial to provide a valid confidence
interval for the difference in prediction errors of two procedures, and
this would provide inferential insight not available from the outcome of
CV itself. However, this is a daunting task because the prediction errors
obtained on different training/evaluation splits of the data are
dependent in very complex ways. Indeed, positive results on this problem
have appeared only in recent years. Under stability and moment
conditions, \citet{BayleBayleJansonMackey2020} establish central limit
theorems and consistent variance estimators for a single procedure and
apply the same first-order result directly to paired loss differences for
two-procedure comparisons, without examining the more intricate behavior
that can arise in the loss difference itself. \citet{AusternZhou2020}
obtain related central limit theorems and normal approximation bounds,
and \citet{Lei2025ModernCV} further develops stability-based Gaussian
cross-validation theory for pairwise comparisons and model confidence
sets; see also \citet{KisselLei2023}.

What about close competitors? When two procedures make similar
predictions on common validation data, their shared noise cancels and
interactions between training and validation fluctuations can dominate
the comparison error, so first-order Gaussian intervals can fail even
when each procedure is stable on its own. For both Lasso and
soft-thresholding, \citet{BayleJansonMackey2025} prove that relative
stability can fail when comparing fits with nearby penalties. They observe
undercoverage of standard Gaussian CV intervals in simulations and ask
whether individual stability alone suffices to construct tighter valid
comparison intervals. Likewise,
\citet{Lei2025ModernCV} cautions, using two nearby tuning values of the
same algorithm, that a vanishing difference variance challenges the
stability condition underlying Gaussian inference, without addressing
how to perform inference once that condition fails; related breakdowns
appear as fitted predictors approach each other
\citep{GoldsteinEtAl2016}, in nested linear comparisons under fixed-$K$
cross-validation \citep{Li2024}, and as persistent skewness in Bayesian
leave-one-out comparisons \citep{SivulaEtAl2025}. To ensure coverage without relative stability,
\citet{BayleJansonMackey2025} combine valid intervals for the two
individual risks, a conservative construction that ignores cancellation
of shared noise in its width and can be far wider than necessary.
Under a locality condition, \citet{Fava2026Locality} adjusts Gaussian
intervals for cross-fold correlation in two-fold CV. However, Fava
notes that asymptotic normality may fail in parametric models because
observations influence predictions through a few shared parameters.
This leaves open how to calibrate intervals in such cases.
For training-averaged expected risks, \citet{Li2024} identifies the
first-order degeneracy and its $N^{-1}$ scale, but notes that deriving
the limiting distribution of the sum of dependent degenerate
U-statistics is complicated, leaving it for future work and resorting to
subsampling. In a separate line of work on testing whether additional covariates
improve the best achievable population risk rather than comparing two
specific fitted procedures, \citet{WilliamsonEtAl2023} and
\citet{ChenEtAl2024Zipper} likewise encounter first-order cancellation
when the added covariates have no effect and avoid degeneracy by
altering the evaluation design via disjoint evaluation splits and
validation sets with fixed overlap proportion below one, respectively. Taken together, these studies leave
open a central problem for standard $K$-fold cross-validation of close
competitors: once first-order Gaussian approximations fail, the error
scale and limiting distribution after cancellation, together with direct
interval calibration based on them, remain uncharacterized.

In this paper, we directly address this open problem by developing a
unified asymptotic framework for $K$-fold cross-validation of close
competitors. Rather than relying on first-order Gaussian approximations
or changing the validation scheme, our framework identifies the
comparison error scale after cancellation, derives its limiting
distribution while preserving cross-fold dependence, and applies to both
smooth and nonsmooth procedures. Applied to four routine linear-model comparisons, the theory
reveals distinct regimes: adding null predictors to least squares yields
a smaller-scale non-Gaussian limit; comparing full ridge regression with
reduced least squares mixes shrinkage and estimation variation, altering
the tails; comparing ridge fits with nearby penalties restores a Gaussian
limit on a finer scale set by the penalty gap; and comparing Lasso fits
with nearby penalties---the setting of
\citet{BayleJansonMackey2025}---retains randomness in variable selection
at the finer penalty-gap scale.

From these limiting distributions, we construct confidence intervals for
the risk difference that are pointwise asymptotically valid under
regularity conditions. In simulations of nested least-squares,
ridge--least squares and Lasso comparisons, conventional Gaussian
cross-validation intervals persistently undercover, whereas the proposed
intervals restore coverage close to the nominal $95\%$ as sample size
grows and, in a variance-matched ridge--least squares comparison, capture
tail asymmetry missed by normal critical values. Moreover, in the Lasso
designs, exploiting cancellation directly reduces mean interval length
relative to the conservative single-model combination by factors ranging
from over $200$ to over $10^5$.

\section{Random retraining target and first-order benchmark}\label{bio:reduction}

\subsection{Cross-validation and the random retraining target}

Let $Z_i=(X_i,Y_i)$, $i=1,\ldots,N$, be independent and identically
distributed observations with distribution $P$, where $X_i$ is the
covariate vector and $Y_i$ the response.
We compare two prediction models using the same $K$-fold
cross-validation split. The number of folds $K\ge2$ is fixed as
$N\to\infty$, and $N$ is a multiple of $K$.
Independently of the observations, we randomly partition
the index set $\{1,\ldots,N\}$ into $K$ disjoint validation folds
$\Iva{1},\ldots,\Iva{K}$, each of size $n_N=N/K$.
We condition on this partition throughout.
In fold $j$, both models are fitted using the observations indexed by
$\Itr{j}=\bigcup_{\ell\ne j}\Iva{\ell}$ and evaluated on those
indexed by $\Iva{j}$. The training sample size is $m_N=N-n_N$.
Let $\mathcal F_{j,N}^{\mathrm{tr}}$ denote the sigma-field generated
by the fold-$j$ training sample.

For model $a\in\{1,2\}$, let $\theta_a\in\R^{p_a}$ denote the
parameter vector, with fixed dimension $p_a$, and let
$\widehat\theta_{a,j,N}$ denote its
$\mathcal F_{j,N}^{\mathrm{tr}}$-measurable estimator in fold $j$.
For a test observation $z$, let $\ell_{a,N}(z;\theta_a)$ be the
prediction loss incurred by model $a$ with parameter $\theta_a$.
Set $p=p_1+p_2$ and collect the parameter vectors and their estimators as
\[
 \widehat\vartheta_{j,N}
 =\bigl(\widehat\theta_{1,j,N}^{\top},
        \widehat\theta_{2,j,N}^{\top}\bigr)^{\top},
 \qquad
 \vartheta=(\theta_1^{\top},\theta_2^{\top})^{\top}\in\R^p.
\]
Define the loss contrast at $\vartheta$ and at the estimates from
fold $j$ by
\[
 d_N(z;\vartheta)
 =\ell_{1,N}(z;\theta_1)-\ell_{2,N}(z;\theta_2),
 \qquad
 d_{j,N}(z)=d_N(z;\widehat\vartheta_{j,N}).
\]

For a $P$-integrable real-valued function $f(z)$, write
$Pf=\int f(z)\,dP(z)$ and define the empirical averages over the full
sample, validation fold and training sample by
\[
 \Pn f=\frac1N\sum_{i=1}^N f(Z_i),\qquad
 \Pva{j}f=\frac1{n_N}\sum_{i\in\Iva{j}}f(Z_i),\qquad
 \Ptr{j}f=\frac1{m_N}\sum_{i\in\Itr{j}}f(Z_i).
\]

We define the $K$-fold cross-validation estimator of the risk difference
between the two models and its target by
\begin{equation*}
 \That=\frac1K\sum_{j=1}^K\Pva{j}d_{j,N},
 \qquad
 \Ttar=\frac1K\sum_{j=1}^K Pd_{j,N}.
\end{equation*}
The expectation $Pd_{j,N}$ is taken over a new observation with the
parameter estimates $\widehat\vartheta_{j,N}$ held fixed.
Since these estimates depend on the training samples, we refer to
$\Ttar$ as the \emph{random retraining target}.
This fold-averaged conditional risk difference follows
\citet{DudoitVanDerLaan2005} and \citet{BayleBayleJansonMackey2020}, in
contrast to the training-averaged risk target studied by
\citet{BatesHastieTibshirani2024}.
The CV estimation error satisfies the exact identity
\begin{equation}\label{bio:exact}
 \That-\Ttar
 =\frac1K\sum_{j=1}^K(\Pva{j}-P)d_{j,N}.
\end{equation}

\subsection{Population reference and the first-order benchmark}

To assess how parameter estimation affects the CV error in
\eqref{bio:exact}, we compare each estimate with the parameter vector
obtained by applying the same fitting rule to the population
distribution $P$.
Let $\mathsf T_{a,N}$ denote the fitting rule for model $a$, viewed
as a map from distributions to parameter vectors. The estimator and
its population reference are
\[
 \widehat\theta_{a,j,N}=\mathsf T_{a,N}(\Ptr{j}),
 \qquad
 \theta_{a,N}^\star=\mathsf T_{a,N}(P)\in\R^{p_a}.
\]
Collect the reference parameters in
\(
 \vartheta_N^\star
 =\bigl((\theta_{1,N}^\star)^\top,
        (\theta_{2,N}^\star)^\top\bigr)^\top.
\)
Write $\mathsf C f=f-Pf$. The loss contrast at the reference
parameters and its variance are
\[
 d_{0,N}=d_N(\cdot;\vartheta_N^\star),\qquad
 \sigma_N^2=P(\mathsf C d_{0,N})^2.
\]

Let $c_{d,N}$ be a deterministic $\R^p$-valued function and define
the remainder $r_{j,N}$ by
\begin{equation}\label{bio:loss-expansion}
 d_{j,N}(z)-d_{0,N}(z)
 =c_{d,N}(z)^\top
 (\widehat\vartheta_{j,N}-\vartheta_N^\star)+r_{j,N}(z).
\end{equation}
If \eqref{bio:loss-expansion} is obtained by a first-order
Taylor expansion of $d_N(z;\vartheta)$ in $\vartheta$ about
$\vartheta_N^\star$, then
$c_{d,N}(z)=\nabla_\vartheta d_N(z;\vartheta_N^\star)$.
Substitution into \eqref{bio:exact} gives
\begin{equation}\label{bio:cv-decomposition}
\begin{aligned}
 \That-\Ttar
 ={}&(\Pn-P)d_{0,N}
 +\frac1K\sum_j\{(\Pva{j}-P)c_{d,N}\}^\top
 (\widehat\vartheta_{j,N}-\vartheta_N^\star)\\
 &+\frac1K\sum_j(\Pva{j}-P)r_{j,N}.
\end{aligned}
\end{equation}
The first term in \eqref{bio:cv-decomposition} is a centered sample
average of the deterministic loss contrast $d_{0,N}$, with standard
deviation $\sigma_N/\sqrt N$. The remaining terms arise from parameter
estimation, and the next proposition states conditions under which
their sum is $O_p(N^{-1})$.

\begingroup
\setlength{\abovedisplayskip}{6pt plus 2pt minus 1pt}
\setlength{\belowdisplayskip}{6pt plus 2pt minus 1pt}
\setlength{\abovedisplayshortskip}{3pt plus 1pt}
\setlength{\belowdisplayshortskip}{4pt plus 1pt minus 1pt}

\begin{proposition}[First-order expansion]\label{bio:benchmark}
Suppose that $P\|c_{d,N}\|^2=O(1)$ and
\[
 \max_{1\le j\le K}\|\widehat\vartheta_{j,N}-\vartheta_N^\star\|=O_p(N^{-1/2}),\quad
 \sum_{j=1}^K\bigl|(\Pva{j}-P)r_{j,N}\bigr|=O_p(N^{-1}).
\]
Then
\begin{equation}\label{bio:first}
 \That-\Ttar
 =(\Pn-P)d_{0,N}+O_p(N^{-1}).
\end{equation}
Suppose further that $0<\sigma_N<\infty$ for all sufficiently large $N$
and $\sqrt N\,\sigma_N\to\infty$. If the Lindeberg condition
\[
 \sigma_N^{-2}
 P\!\left[
 (\mathsf C d_{0,N})^2
 \ind\{|\mathsf C d_{0,N}|>\epsilon\sqrt N\,\sigma_N\}
 \right]\to0
\]
holds for every $\epsilon>0$, then
\[
 \frac{\sqrt N(\That-\Ttar)}{\sigma_N}
 \rightsquigarrow N(0,1).
\]
\end{proposition}
\endgroup

\citet{GoldsteinEtAl2016} discuss Wald inference for risk differences
averaged across CV folds, where each risk is the expected loss on a new
observation with the fitted model held fixed.
When $\sqrt N\,\sigma_N\to\infty$, the expansion in
Proposition~\ref{bio:benchmark} establishes the asymptotic linearity
property characterized by \citet{BayleBayleJansonMackey2020}, with
$d_{0,N}$ as the deterministic reference function. The $O_p(N^{-1})$
remainder is then negligible relative to the standard deviation
$\sigma_N/\sqrt N$ of $(\Pn-P)d_{0,N}$, and the Lindeberg condition
yields the Gaussian limit. This provides the first-order benchmark for
examining when retraining affects the leading CV error.
The proof is given in Supplementary Section~\ref{supp:benchmark}.
Supplementary Proposition~\ref{prop:mest} gives sufficient conditions
for smooth losses.

Shared variation in the two reference losses can cancel, reducing the
standard deviation $\sigma_N$ of their difference across observations.
If $\sigma_N=O(N^{-1/2})$, the empirical reference term has standard
deviation $\sigma_N/\sqrt N=O(N^{-1})$. At this scale, the remainder
bound in Proposition~\ref{bio:benchmark} leaves the leading distribution
of the CV error undetermined.

\section{From local training fluctuations to CV limits}\label{bio:smooth}
\subsection{Local training coordinates and the CV limit}\label{bio:transfer}
To analyze the remainder when the reference losses nearly cancel,
we first examine how retraining changes the loss contrast.
We approximate the centered loss contrast $\mathsf C d_{j,N}$ by a
function of a finite-dimensional statistic of the training sample.
For example, consider scalar responses $Z_i$ with $E(Z)=0$ and
$E(Z^2)<\infty$. Under squared loss, compare prediction by the training
mean $\widehat\mu_{j,N}=m_N^{-1}\sum_{i\in\Itr{j}}Z_i$ with
prediction by zero.
At a new response $z$, the loss contrast and its centered version are
\begin{equation*}
 d_{j,N}(z)=(z-\widehat\mu_{j,N})^2-z^2,
 \qquad
 \mathsf C d_{j,N}(z)=-2z\widehat\mu_{j,N}.
\end{equation*}
The training mean is $O_p(N^{-1/2})$. With $a_N=N^{-1/2}$ and
$\Xi_{j,N}=\sqrt N\widehat\mu_{j,N}$, the centered loss contrast is
$\mathsf C d_{j,N}(z)=-2a_Nz\Xi_{j,N}$, where $\Xi_{j,N}=O_p(1)$.
Both population predictions are zero, so $d_{0,N}=0$. The CV error
then equals the remainder in Proposition~\ref{bio:benchmark}, which
we examine at scale $a_N/\sqrt N=N^{-1}$.
For $K=2$, the CV error equals $-2$ times the product of the two fold means.
\citet[Remark~F.1]{Fava2025MultipleSplits} illustrates first-order degeneracy
with a family of split-sample statistics that includes this product.

More generally, let $\Xi_{j,N}\in\R^r$, with fixed $r$, be a
$\mathcal F_{j,N}^{\mathrm{tr}}$-measurable statistic used to
approximate the centered loss contrast. We call $\Xi_{j,N}$ a
\emph{local training coordinate}. We approximate this statistic by a
deterministic drift $h_N$ plus a normalized sum of $\Psi(Z_i)$ over
the training observations, where $\Psi\in L_2(P;\R^r)$ is
deterministic and $P\Psi=0$. Write
\[
 \Gva{j}f=\frac1{\sqrt{n_N}}
 \sum_{i\in\Iva{j}}\{f(Z_i)-Pf\}.
\]
For $h_N\to h$ and a fixed normalization constant $\gamma_K$, suppose
\begin{equation}\label{bio:state}
\max_j\left\|\Xi_{j,N}-h_N-\gamma_K\sum_{\ell\ne j}
\Gva{\ell}\Psi\right\|=o_p(1).
\end{equation}
In this example, \eqref{bio:state} holds exactly with
$\Psi(z)=z$, $h_N=0$ and $\gamma_K=\sqrt K/(K-1)$.

We approximate the centered loss contrast by a linear combination of
fixed functions of $z$, with coefficients determined by $\Xi_{j,N}$:
\begin{equation*}
 a_N^{-1}\mathsf C d_{j,N}(z)
 \approx v(z)^\top b_\eta(\Xi_{j,N}).
\end{equation*}
Here $a_N>0$ is a deterministic scale, $s$ is fixed, and
$v\in L_2(P;\R^s)$ satisfies $Pv=0$.
The map $b_\eta:\R^r\to\R^s$ gives the
coefficient vector at each training coordinate $u$, and $\eta$
denotes its parameters. We call $v^\top b_\eta(u)$ the \emph{local loss
profile}. For prediction by the training mean, $v(z)=-2z$ and
$b_\eta(u)=u$.
To control the error introduced by this approximation, assume
\begin{equation}\label{bio:urem}
K^{-1/2}\sum_j\Gva{j}
\{a_N^{-1}\mathsf C d_{j,N}-v^\top b_\eta(\Xi_{j,N})\}=o_p(1).
\end{equation}
By \eqref{bio:exact}, condition~\eqref{bio:urem} makes the error in
this substitution $o_p(a_N/\sqrt N)$ in the CV comparison. Thus
$\sqrt N(\That-\Ttar)/a_N$ differs from
$K^{-1/2}\sum_j(\Gva{j}v)^\top b_\eta(\Xi_{j,N})$ by $o_p(1)$.
Together with \eqref{bio:state}, the joint central limit theorem for
$(\Gva{j}v,\Gva{j}\Psi)$ gives the following result.

\begin{theorem}[CV limit for a finite-dimensional loss profile]\label{bio:localmap}\label{bio:finitecor}
Suppose \eqref{bio:state} and \eqref{bio:urem} hold. Let
$(U_j,H_j)$, $j=1,\ldots,K$, be independent and identically distributed
centered Gaussian vectors with covariance
$\Omega=\Var\{(v^\top,\Psi^\top)^\top\}$, and set
$\Xi_j=h+\gamma_K\sum_{\ell\ne j}H_\ell$.
Assume that $v(z)^\top b_\eta(u)$ has a representative jointly
measurable in $(u,z)$, and that $u\mapsto v^\top b_\eta(u)$ is
continuous in $L_2(P)$ at each $\Xi_j$ almost surely. Then
\begin{equation}\label{bio:finiterank}
 \frac{\sqrt N}{a_N}(\That-\Ttar)
 \rightsquigarrow\mathcal T_K
 =K^{-1/2}\sum_j U_j^\top b_\eta
 \left(h+\gamma_K\sum_{\ell\ne j}H_\ell\right).
\end{equation}
\end{theorem}
Although $U_j$ and $\Xi_j$ are independent, the terms
$U_j^\top b_\eta(\Xi_j)$ in \eqref{bio:finiterank} are generally
dependent across folds. Indeed, $U_j$ may be correlated with $H_j$,
which enters $\Xi_\ell$ for every $\ell\ne j$.

When $\mathcal T_K$ is nondegenerate, the CV error has scale
$a_N/\sqrt N$: constant $b_\eta$ yields a Gaussian limit, affine $b_\eta$
yields linear--quadratic Gaussian forms (Section~\ref{bio:affine}), and
nonlinear $b_\eta$ accommodates nonsmooth Lasso paths
(Section~\ref{bio:nonsmooth}). The proof of Theorem~\ref{bio:localmap}
is given in Supplementary Section~\ref{supp:local-map}.

\subsection{Smooth loss expansions and retraining effects}\label{bio:affine}
For smooth loss contrasts, we construct an affine profile by combining
a Taylor expansion of the loss with an expansion of the parameter
estimates. We consider $\sigma_N=O(N^{-1/2})$, so that the reference
loss contrast contributes to the CV error at order $N^{-1}$ or smaller.

Suppose $d_N(z;\vartheta)$ is smooth in $\vartheta$ near
$\vartheta_N^\star$ for each $z$. In \eqref{bio:loss-expansion}, take
$c_{d,N}(z)=\nabla_\vartheta d_N(z;\vartheta_N^\star)$, so that
$r_{j,N}$ is the remainder in the first-order Taylor expansion.
Suppose the parameter estimation error has the representation
\begin{equation}\label{bio:local}
\widehat\vartheta_{j,N}-\vartheta_N^\star
=\Ptr{j}\Psi_N+\rho_{j,N},\quad
P\Psi_N=0,\quad P\|\Psi_N\|^2=O(1).
\end{equation}
Here $\Psi_N$ is the influence function and $\rho_{j,N}$ is the
remainder in the parameter expansion. For smooth M-estimators,
including ordinary least squares (OLS) and parametric maximum-likelihood estimators, expanding
the estimating equations about $\vartheta_N^\star$ yields this
representation with $\max_j\|\rho_{j,N}\|=o_p(N^{-1/2})$ under
regularity conditions; see Chapter~5 of \citet{vdV1998}.

The moment bound in \eqref{bio:local} implies
$\Ptr{j}\Psi_N=O_p(N^{-1/2})$, motivating the training coordinate
\[
 \Xi_{j,N}=\sqrt N\Ptr{j}\Psi_N
 =\frac{\sqrt K}{K-1}\sum_{\ell\ne j}\Gva{\ell}\Psi_N.
\]
Substituting \eqref{bio:local} into the Taylor expansion and applying
$\mathsf C$, we obtain
\[
\sqrt N\,\mathsf C d_{j,N}
=\sqrt N\,\mathsf C d_{0,N}
 +(\mathsf C c_{d,N})^\top\Xi_{j,N}
 +\sqrt N\,\mathsf C\{c_{d,N}^\top\rho_{j,N}+r_{j,N}\}.
\]
The first two terms form an affine function of $\Xi_{j,N}$ at loss
scale $a_N=N^{-1/2}$. To make the two remainders negligible in the
CV error at order $N^{-1}$, assume

\begin{equation}\label{bio:rem}
K^{-1}\sum_j\left[
\left|\{(\Pva{j}-P)c_{d,N}\}^\top\rho_{j,N}\right|
+|(\Pva{j}-P)r_{j,N}|\right]=o_p(N^{-1}).
\end{equation}
Substituting into \eqref{bio:exact} leads to
\begin{equation*}
N(\That-\Ttar)=N(\Pn-P)d_{0,N}
+\frac1{K-1}\sum_{j\ne\ell}
\{\Gva{j}c_{d,N}\}^\top\Gva{\ell}\Psi_N+o_p(1).
\end{equation*}
The second term pairs the fluctuation of the loss gradient in
validation fold $j$ with the parameter contribution from fold
$\ell\ne j$. To obtain their joint limit, write
\[
 q_N=\sqrt N\,\mathsf C d_{0,N},\qquad
 g_N=\mathsf C c_{d,N},\qquad
 F_N=(q_N,g_N^\top,\Psi_N^\top)^\top.
\]
Suppose $F_N\in L_2(P)$ and, for every $\epsilon>0$,
\begin{equation}\label{bio:joint-conv}
\Omega_N=P(F_NF_N^\top)\longrightarrow\Omega,\qquad
P\left[\|F_N\|^2\ind\{\|F_N\|>\epsilon\sqrt{n_N}\}\right]\longrightarrow0,
\end{equation}
where $\Omega$ is a finite nonnegative definite matrix.
These covariance and Lindeberg conditions imply that
$(\Gva{j}q_N,\Gva{j}g_N,\Gva{j}\Psi_N)$ converge jointly over
$j=1,\ldots,K$ to independent centered Gaussian vectors
$(L_j,G_j,H_j)$ with covariance $\Omega$. Within each vector,
$L_j$, $G_j$ and $H_j$ may be dependent.

\begin{samepage}
\begin{corollary}[Affine law under covariance convergence]\label{bio:smooththm}\label{bio:criterion}
Suppose \eqref{bio:local}, \eqref{bio:rem} and
\eqref{bio:joint-conv} hold, with $F_N\in L_2(P)$. Then
\begin{equation}\label{bio:poly}
N(\That-\Ttar)\rightsquigarrow
T_K=K^{-1/2}\sum_j L_j+
\underbrace{\frac1{K-1}\sum_{j\ne\ell}G_j^\top H_\ell}_{\mathcal Q_K}.
\end{equation}
\end{corollary}
\end{samepage}
The linear term comes from variation in the reference loss contrast.
If $d_{0,N}$ is constant in $z$, this term vanishes even when the two
reference risks differ. The quadratic term $\mathcal Q_K$ comes from
products of the $O_p(N^{-1/2})$ validation fluctuations of the loss
gradient and the $O_p(N^{-1/2})$ parameter fluctuations from the
other folds. This interaction is generated by the first-order Taylor
term of the loss. Write $\kappa^2=\Var(\mathcal Q_K)$.
In terms of the covariance blocks of $\Omega$,
\begin{equation}\label{bio:kappa}
\kappa^2=\frac K{K-1}
\{\tr(\Omega_{GG}\Omega_{HH})+\tr(\Omega_{GH}^2)\},\qquad
\Var(T_K)=\Var(L_1)+\kappa^2.
\end{equation}
The two components are
uncorrelated but need not be independent. Whenever $\kappa>0$, the
limit is non-Gaussian, reducing to a purely quadratic form if the
linear term vanishes; when $\kappa=0$, only the Gaussian linear term
remains. If both components vanish, then $N(\That-\Ttar)\to_p0$ and a
finer expansion is needed to determine the leading error.
Corollary~\ref{bio:smooththm} is proved in Supplementary
Section~\ref{supp:affine-law}, and the variance formula
\eqref{bio:kappa} is derived in Supplementary
Proposition~\ref{prop:interaction-variance}.

The examples in Section~\ref{bio:examples} satisfy a stronger
sufficient condition for \eqref{bio:joint-conv}: there exist fixed
functions $q$, $c_d$ and $\Psi$ such that
\begin{equation}\label{bio:conv}
\|\sqrt N \mathsf C d_{0,N}-q\|_2+\|c_{d,N}-c_d\|_2+\|\Psi_N-\Psi\|_2\to0.
\end{equation}
Then $F_N\to(q,(\mathsf C c_d)^\top,\Psi^\top)^\top$ in $L_2(P)$,
which gives covariance convergence and the Lindeberg condition, with
$\Var(L_1)=Pq^2$. The limiting profile is
$q+(\mathsf C c_d)^\top u$, the affine specialization of
Theorem~\ref{bio:localmap}. When $\sqrt N\sigma_N\to0$, the first
convergence in \eqref{bio:conv} holds with $q=0$. At the critical
scale, $\|q_N\|_2=\sqrt N\,\sigma_N\to c>0$ alone does not imply the
$L_2(P)$ convergence of $q_N$ required by \eqref{bio:conv}. The
covariance and Lindeberg conditions in \eqref{bio:joint-conv} can hold
even when $F_N$ has no $L_2(P)$ limit.

\section{Examples with affine loss profiles}\label{bio:examples}
We now apply Corollary~\ref{bio:smooththm} to three linear-model
comparisons that illustrate a purely quadratic limit, cancellation down
to a finer Gaussian scale, and a sum of linear and quadratic terms
that can be dependent.
\subsection{Nested OLS models}\label{bio:nested}
Let $W\in\R^{p_0}$ contain the regressors in the reduced model and
$V\in\R^{p_1}$ the additional regressors in the full model. Put
$X=(W^\top,V^\top)^\top$ and suppose that the population linear
projection of $Y$ on $X$ has zero coefficients on $V$:
\[
 Y=W^\top\gamma_0+\varepsilon,\qquad E(X\varepsilon)=0.
\]
We compare the full OLS model on $X$ with the
reduced OLS model on $W$, using squared prediction loss. Assume
$E(WV^\top)=0$, $\Sigma_W=E(WW^\top)\succ0$,
$\Sigma_V=E(VV^\top)\succ0$, $E(\|X\|^2)<\infty$, and
$E\{\varepsilon^2(1+\|X\|^2)\}<\infty$.

The reference parameters are
$\theta_{1,N}^\star=(\gamma_0^\top,0^\top)^\top$ for the full model
and $\theta_{2,N}^\star=\gamma_0$ for the reduced model. Both give the
prediction $W^\top\gamma_0$, so 
$d_{0,N}=0$ and $q=0$. At scale
$N^{-1}$, training errors in the additional coefficients interact with
fluctuations in the loss gradient on the validation fold.

For OLS, the orthogonality condition $E(WV^\top)=0$ holds without loss
of generality after replacing $V$ by its population residual orthogonal
to $W$, which preserves the column spaces of both models and leaves the
fitted predictions and loss contrast unchanged. This makes the
first-order contributions of the common coefficients cancel directly.
For the added
coefficients, the OLS normal equations yield
$\widehat\beta_{V,j}=\Sigma_V^{-1}\Ptr{j}(V\varepsilon)
+o_p(N^{-1/2})$, contributing $-2\varepsilon V^\top\widehat\beta_{V,j}$
to the first-order loss expansion. The corresponding
gradient, influence function and loss scale are
\[
 q=0,\qquad c_{d,\rm eff}=-2\varepsilon V,\qquad
 \Psi_{\rm eff}=\Sigma_V^{-1}V\varepsilon,\qquad a_N=N^{-1/2}.
\]
Applying Corollary~\ref{bio:smooththm} now yields a purely quadratic limit.
Let $U_1,\ldots,U_K$ be independent $N(0,\Omega_V)$ vectors, where
$\Omega_V=E(\varepsilon^2VV^\top)$. Then
\begin{equation}\label{bio:nestedlaw}
N(\That-\Ttar)\rightsquigarrow
-\frac2{K-1}\sum_{j\ne\ell}U_j^\top\Sigma_V^{-1}U_\ell,
\qquad
\kappa^2=\frac{8K}{K-1}\tr\{(\Sigma_V^{-1}\Omega_V)^2\}.
\end{equation}
If $\Omega_V\ne0$, the limit is nondegenerate and non-Gaussian;
when $\Omega_V=\sigma^2\Sigma_V$, it reduces to
\(
\frac{2\sigma^2}{K-1}\chi^2_{p_1(K-1)}-2\sigma^2\chi^2_{p_1},
\)
with independent chi-squared variables. Details are provided in
Supplementary Section~\ref{subsec-nested-null}.

\subsection{Ridge models with nearby penalties}\label{bio:ridge}

We compare two ridge models fitted by minimizing
\[
 \Ptr{j}(Y-X^\top b)^2+\lambda_{a,N}\|b\|^2,
 \qquad a=1,2,
\]
and evaluated using unpenalized squared prediction loss. Assume
$\lambda_{a,N}\to\lambda^\star\ge0$ and
$\sqrt N|\Delta\lambda_N|\to0$, where
$\Delta\lambda_N=\lambda_{2,N}-\lambda_{1,N}$.
Suppose also that
$E\{Y^2+\|X\|^4+\|X\|^2Y^2\}<\infty$ and
$\lambda_{\min}(\Sigma)+\lambda^\star>0$, where
$\Sigma=E(XX^\top)$. The reference parameters are
\(
 \beta_{\lambda_{a,N}}^\star
 =
 (\Sigma+\lambda_{a,N}I)^{-1}E(XY),
\)
and both converge to $\beta_{\lambda^\star}^\star$.

Write $L_\lambda(z)=\{y-x^\top\beta_\lambda^\star\}^2$.
The reference loss contrast is
\[
 d_{0,N}(z)=L_{\lambda_{1,N}}(z)-L_{\lambda_{2,N}}(z)
 =-\int_{\lambda_{1,N}}^{\lambda_{2,N}}
       \partial_\lambda L_\lambda(z)\,d\lambda.
\]
The moment condition bounds $\partial_\lambda L_\lambda$ in $L_2(P)$
near $\lambda^\star$, giving
$\|\mathsf C d_{0,N}\|_2=O(|\Delta\lambda_N|)$.
Thus $\sqrt N\,\mathsf C d_{0,N}\to0$ in $L_2(P)$ and $q=0$.

Write $s_\lambda(z)=-2x\{y-x^\top\beta_\lambda^\star\}$ for the
gradient of the validation loss at $\beta_\lambda^\star$, and let
$\psi_\lambda$ denote the influence function of the ridge estimator.
As both penalties approach $\lambda^\star$,
$c_{d,N}\to c_d=(s_\star^\top,-s_\star^\top)^\top$ and
$\Psi_N\to\Psi=(\psi_\star^\top,\psi_\star^\top)^\top$ in $L_2(P)$,
where $s_\star=s_{\lambda^\star}$ and
$\psi_\star=\psi_{\lambda^\star}$.
The two estimators have identical limiting influence functions, while
the two gradient blocks enter the loss difference with opposite signs.
Their contributions therefore cancel in every product
$G_j^\top H_\ell$, $j\ne\ell$. Since $q=0$ as well, both terms in
Corollary~\ref{bio:smooththm} vanish:
\[
 N(\That-\Ttar)\to_p0.
\]

To determine the error scale after this cancellation, we expand the
ridge coefficient estimates as functions of the penalty on their
common training sample, tightening the remainder bound to
\begin{equation}\label{bio:ridgeexp}
 \That-\Ttar
 =
 (\Pn-P)d_{0,N}
 +O_p(|\Delta\lambda_N|/N).
\end{equation}
If $\Delta\lambda_N\ne0$ for all sufficiently large $N$, the integral
representation above implies
$\mathsf C d_{0,N}/\Delta\lambda_N\to r-Pr$ in $L_2(P)$, where
$r(z)=-\left.\partial_\lambda L_\lambda(z)\right|_{\lambda=\lambda^\star}$.
When $\tau^2=\Var(r)>0$, the empirical term has scale
$|\Delta\lambda_N|/\sqrt N$ and dominates the remainder, so that
\begin{equation}\label{bio:ridgelaw}
 \frac{\sqrt N(\That-\Ttar)}
 {|\Delta\lambda_N|\tau}
 \rightsquigarrow N(0,1).
\end{equation}
See Supplementary Section~\ref{subsec-ridge-cancellation} for the
proof and extensions to other shrinking-gap rates.

\subsection{Full ridge versus reduced OLS}
\label{bio:mixed}

The first two comparisons have $q=0$. We now introduce a penalty of
order $N^{-1/2}$ in the full model, which produces a nonzero linear
term while preserving the quadratic interaction from estimating the
additional coefficient. To display the resulting linear--quadratic
dependence explicitly, we take a bivariate design; higher-dimensional
models follow the same Corollary~\ref{bio:smooththm} mechanism.
Let $X=(W,V)^\top$ have mean zero, unit marginal variances and correlation
$\rho$, $|\rho|<1$. Put $\Sigma=E(XX^\top)$ and assume
$E(\|X\|^4)<\infty$. Write $Y=\gamma W+\varepsilon$, with
$\gamma\ne0$, and suppose
\[
 E(X\varepsilon)=0,\qquad E(\varepsilon^2)=\sigma^2>0,\qquad
 E(\varepsilon^2XX^\top)=\sigma^2\Sigma.
\]
The full model uses ridge on $(W,V)$ with penalty
$\lambda_N=a/\sqrt N$, where $a>0$ is known; the reduced model uses
OLS on $W$. Both are evaluated using unpenalized squared prediction
loss. Write $s=1-\rho^2$.

The reference parameter of the full ridge model has the expansion
\[
\beta_N^\star
=
\beta_0-\frac{a}{\sqrt N}\Sigma^{-1}\beta_0+O(N^{-1}),
\qquad
\beta_0=(\gamma,0)^\top.
\]
The reduced OLS reference predicts $X^\top\beta_0=\gamma W$.
Substituting the ridge parameter expansion into the difference in
squared losses gives
\(
d_{0,N}(Z)
=
\frac{2a}{\sqrt N}\,
\varepsilon X^\top\Sigma^{-1}\beta_0+O_{L_2}(N^{-1})
\).
As $E(\varepsilon X)=0$ and
$X^\top\Sigma^{-1}\beta_0=\gamma(W-\rho V)/s$, it follows that
\[
\sqrt N\,\mathsf C d_{0,N}
\longrightarrow
q(Z)=\frac{2a\gamma}{s}\varepsilon(W-\rho V)
\quad\text{in }L_2(P).
\]
Thus $q\ne0$. Estimating the coefficient of $V$ also produces a
nonzero quadratic interaction, with
\(
\kappa^2=\frac{8K}{K-1}\sigma^4>0
\).

Let $Z_0,Z_1$ be independent standard normal variables and
$H\sim\chi^2_{K-1}$ be independent of both. Then
\begin{equation}
\label{bio:mixedlaw}
N(\That-\Ttar)
\rightsquigarrow
\underbrace{
2a\gamma\sigma
\left(
Z_0-\frac{\rho}{\sqrt s}Z_1
\right)
}_{L}
+
\underbrace{
\frac{2\sigma^2}{K-1}H-2\sigma^2Z_1^2
}_{Q}.
\end{equation}
The linear term $L$ comes from the shift in the reference parameter
caused by the penalty, and the quadratic term $Q$ comes from estimating
the additional coefficient. When $\rho\ne0$, both terms involve
$Z_1$. They are uncorrelated by Corollary~\ref{bio:smooththm}, but
their dependence is shown by
\[
E(L^2Q)
=
-\frac{16a^2\gamma^2\sigma^4\rho^2}{s}\ne0.
\]
For $\rho=0$, $L$ depends only on $Z_0$ and is independent of $Q$.
For $\rho\ne0$, simulating the limiting distribution requires the
same draw of $Z_1$ in both terms; drawing $L$ and $Q$ independently
would generally give incorrect quantiles. The proof is given in
Supplementary Section~\ref{subsec-mixed-ridge-ols}.

\section{Cross-validation with nonsmooth estimators}\label{bio:nonsmooth}
For Lasso fits trained at two penalties on the same fold, retraining can
change which zero-coefficient predictors enter the active set and their
signs, yielding a nonlinear local loss profile derived from the Lasso
regularization path.

\subsection{Lasso with nearby penalties}
Consider the linear regression model
$Y=X^\top\beta_0+\varepsilon$, with $X\in\R^p$ and fixed $p$
and $\beta_0$.
Assume $E(X\varepsilon)=0$ and $\Sigma=E(XX^\top)\succ0$.
For fold $j$, define the Lasso estimator at
penalty $\lambda\ge0$ by
\[
 \widehat\beta_j(\lambda)\in\argmin_{b\in\R^p}
 \left\{\Ptr{j}\tfrac12(Y-X^\top b)^2
       +(\lambda/m_N)\|b\|_1\right\}.
\]
We compare $\widehat\beta_j(\lambda_N)$ and
$\widehat\beta_j(\lambda_N+\delta_N)$ using the unpenalized squared
prediction loss $(y-x^\top b)^2$ on the validation observations.
The penalties are deterministic and satisfy
$\lambda_N\ge0$, $\lambda_N/\sqrt{m_N}\to c\ge0$, $\delta_N>0$ and
$\delta_N/\sqrt{m_N}\to0$.

The dependence on the training sample can be seen from the optimality
conditions. Write
$\mathbf X$ and $y$ for the design matrix and response vector in a training
sample of size $m$, and set $\widehat\Sigma=\mathbf X^\top\mathbf X/m$.
The Karush--Kuhn--Tucker (KKT) conditions for the Lasso fit $\widehat\beta$
at penalty $\lambda$ are
\[
 \frac{\mathbf X^\top y}{m}-\widehat\Sigma\widehat\beta
 =\frac{\lambda}{m}\zeta,\qquad
 \zeta_r=\begin{cases}
 \sign(\widehat\beta_r),&\widehat\beta_r\ne0,\\
 \text{a value in }[-1,1],&\widehat\beta_r=0.
 \end{cases}
\]
Let $B=\{r:\widehat\beta_r\ne0\}$ and let $s_B$ record the signs of
these coefficients. If $\widehat\Sigma_{BB}$ is nonsingular, the active
KKT equations give
\[
 \widehat\beta_B=\widehat\Sigma_{BB}^{-1}
 \left\{\frac{\mathbf X_B^\top y}{m}-\frac{\lambda}{m}s_B\right\},
 \qquad \widehat\beta_{B^c}=0.
\]
For fixed positive definite $\widehat\Sigma$, these conditions partition
the possible values of $(\mathbf X^\top y/m,\lambda)$ into finitely
many polyhedral regions, called KKT cells. Within each cell, the active
set $B$ and signs $s_B$ are fixed, and the coefficients are affine in
$\mathbf X^\top y/m$ and $\lambda$. Changing the training sample can
change the active set and signs, and hence the slope of the path as
$\lambda$ varies.

To study estimation error near $\beta_0$, return to the training sample
for fold $j$, with $m=m_N$, and write
$y=\mathbf X\beta_0+\boldsymbol\varepsilon$, where
$\boldsymbol\varepsilon$ is the vector of training errors. The KKT
conditions at penalty $\lambda_N$ then give
\[
 \widehat\Sigma\sqrt{m_N}\{\widehat\beta_j(\lambda_N)-\beta_0\}
 =\Xi_{j,N}-\frac{\lambda_N}{\sqrt{m_N}}\zeta,\qquad
 \Xi_{j,N}=\frac{\mathbf X^\top\boldsymbol\varepsilon}{\sqrt{m_N}}
 =\sqrt{m_N}\Ptr{j}(X\varepsilon).
\]
When $E(\|X\varepsilon\|^2)<\infty$, the normalized training score
$\Xi_{j,N}$ is $O_p(1)$, and $\widehat\Sigma$ converges in probability
to $\Sigma$. We use $\Xi_{j,N}$ as the local training coordinate and
construct a map $T_c(w)$ to approximate the scaled estimation error
for a given score value $w$.

To construct $T_c$, write $b=\beta_0+u/\sqrt{m_N}$ and compare the
training criterion at $b$ and $\beta_0$. Multiplying their difference by
$m_N$ gives
\[
 \tfrac12u^\top\widehat\Sigma u-\Xi_{j,N}^\top u
 +\lambda_N\{\|\beta_0+u/\sqrt{m_N}\|_1-\|\beta_0\|_1\}.
\]
Let $S=\{r:\beta_{0r}\ne0\}$ and
$s_S=\sign(\beta_{0,S})$. For fixed $u$ and $r\in S$, the perturbed
coefficient has the same sign as $\beta_{0r}$ for all sufficiently large
$m_N$, so its contribution to the penalty change is
$\lambda_Ns_ru_r/\sqrt{m_N}$. For
$r\in S^c$, the contribution is $\lambda_N|u_r|/\sqrt{m_N}$. Since
$\lambda_N/\sqrt{m_N}\to c$ and $\widehat\Sigma\to_p\Sigma$,
the corresponding local objective at score value $w$ has the unique
minimizer
\begin{equation}\label{bio:lassomap}
T_c(w)=\argmin_u\left\{\tfrac12u^\top\Sigma u-w^\top u
+c\sum_{r\in S}s_ru_r+c\sum_{r\in S^c}|u_r|\right\}.
\end{equation}
This objective has the form used in the Lasso limit of
\citet{KnightFu2000}. Evaluating the minimizer at the training score
approximates the scaled estimation error:
\[
 \sqrt{m_N}\{\widehat\beta_j(\lambda_N)-\beta_0\}
 =T_c(\Xi_{j,N})+o_p(1).
\]
A penalty increment of $\delta_N$ corresponds to an increment of
$\delta_N/\sqrt{m_N}$ in the local problem for $u$. Within a fixed KKT
cell, the path is affine, so converting from $u$ back to the original
coefficients gives a change of order $\delta_N/m_N$. The single-fit
remainder $o_p(m_N^{-1/2})$ need not be negligible on this finer scale,
so we hold the training score $w$ fixed and follow the common penalty
path. Let $\dot T_c(w)$
denote the right derivative of $T_c(w)$ with respect to $c$. Define
the local active set $A$ and its sign vector $s_A$ by
\[
 A=S\cup\{r\in S^c:\{T_c(w)\}_r\ne0\},\qquad
 (s_A)_r=\begin{cases}
 s_r,&r\in S,\\
 \sign\{T_c(w)_r\},&r\in A\setminus S.
 \end{cases}
\]
The Lasso path is piecewise linear in the penalty; see
\citet{RossetZhu2007}. If a small increase in $c$ leaves $A$ and $s_A$
unchanged, differentiating the local KKT equations gives
\[
 \{\dot T_c(w)\}_A=-\Sigma_{AA}^{-1}s_A,\qquad
 \{\dot T_c(w)\}_{A^c}=0.
\]
Under the moment and boundary conditions stated below, the coefficient
difference has the expansion
\[
 \widehat\beta_j(\lambda_N)-\widehat\beta_j(\lambda_N+\delta_N)
 =\frac{\delta_N}{m_N}\{-\dot T_c(\Xi_{j,N})+o_p(1)\}.
\]
The loss gradient at $\beta_0$ is $-2x\varepsilon$, where
$\varepsilon=y-x^\top\beta_0$ for a new observation $(x,y)$.
The linear term in the loss difference is therefore
$(\delta_N/m_N)(-2x\varepsilon)^\top\{-\dot T_c(\Xi_{j,N})\}$.
This term is centered because $E(X\varepsilon)=0$. It defines the
local loss profile in Theorem~\ref{bio:localmap}, with
\[
 a_N=\frac{\delta_N}{m_N},\qquad
 v=-2X\varepsilon,\qquad b_\eta(w)=-\dot T_c(w),
\]
leading to the CV error scale $\delta_N/(m_N\sqrt N)$ whenever the
limiting law is nondegenerate.

For fold $j$, the sums $\Gva{j}(-2X\varepsilon)$ and
$\Gva{j}(X\varepsilon)$ converge jointly to a centered Gaussian pair
$(U_j,H_j)$. These pairs are independent across folds and have the
covariance of $(-2X\varepsilon,X\varepsilon)$.
Since the training sample for fold $j$ comprises the other folds,
\[
 \Xi_{j,N}=(K-1)^{-1/2}\sum_{\ell\ne j}\Gva{\ell}(X\varepsilon)
 \ \rightsquigarrow\
 \Xi_j=(K-1)^{-1/2}\sum_{\ell\ne j}H_\ell.
\]
The map $b_\eta=-\dot T_c$ is constant within each KKT cell and can
jump at its boundary. The following condition ensures continuity at
the limiting training coordinates, as required by
Theorem~\ref{bio:localmap}.
\begin{samepage}
\begin{corollary}[CV limit for Lasso with nearby penalties]\label{bio:lasso}
Under the preceding model and tuning regime, assume
$E\{\|X\|^2+\varepsilon^2(1+\|X\|^2)\}<\infty$.
Let $\mathcal B_c$ denote the KKT boundary points of $T_c$, where the
active set or its signs can change. Suppose also that
$\Pr(\Xi_j\in\mathcal B_c)=0$ for each $j$. Then
\begin{equation}\label{bio:lassolaw}
\frac{m_N\sqrt N}{\delta_N}(\That^{\rm las}-\Ttar^{\rm las})
\rightsquigarrow T_K^{\rm las}(c)
=\frac1{\sqrt K}\sum_j U_j^\top\{-\dot T_c(\Xi_j)\}.
\end{equation}
\end{corollary}
\end{samepage}
In \eqref{bio:lassolaw}, $\Xi_j$ determines the active coordinates and
signs, and hence the derivative $\dot T_c(\Xi_j)$; $U_j$ gives the
fluctuation of the validation loss gradient. If all true coefficients
are nonzero ($S^c=\varnothing$), this derivative is fixed and the limit
is Gaussian. With zero true coefficients, the selected coordinates and
signs can remain random in the limit. The resulting random derivative
can yield a non-Gaussian limit. The proof of
Corollary~\ref{bio:lasso} is given in Supplementary Section~\ref{subsec-lasso-path}.

When $\Sigma=I_p$, applying soft thresholding to the OLS coefficients at
threshold $\lambda/m_N$ leads to the same local penalty derivative and
CV limit under the conditions and normalization of
Corollary~\ref{bio:lasso}; see Supplementary
Section~\ref{app:proofs-st-close} for the argument.

\subsection{Lasso with penalties separated on the local scale}
When the penalty gap widens from $o(\sqrt{m_N})$ to the local
$\sqrt{m_N}$ scale, a finite difference between the two limiting
minimizers replaces the path derivative of the previous subsection,
and the KKT boundary condition disappears.
Retain the linear model and moment assumptions above, and compare
deterministic penalties $\lambda_{a,N}\ge0$ satisfying
$\lambda_{a,N}/\sqrt{m_N}\to c_a\in[0,\infty)$, $a=1,2$, with
$c_1\ne c_2$. Applying the local approximation at each penalty yields
$\sqrt{m_N}\{\widehat\beta_j(\lambda_{1,N})-
\widehat\beta_j(\lambda_{2,N})\}
=T_{c_1}(\Xi_{j,N})-T_{c_2}(\Xi_{j,N})+o_p(1)$, so the coefficient
contrast is $O_p(m_N^{-1/2})$. The loss gradient $-2X\varepsilon$
then determines the local loss profile with
\[
 a_N=m_N^{-1/2},\qquad v=-2X\varepsilon,\qquad
 b_\eta(w)=T_{c_1}(w)-T_{c_2}(w).
\]
When the limit is nondegenerate, the corresponding CV error scale is $(Nm_N)^{-1/2}$.

Each $T_c$ is continuous
in the training score, including at changes in the active coordinates
or signs; in fact, strong convexity of the local objective implies
\[
 \|T_c(w)-T_c(w')\|\le
 \lambda_{\min}(\Sigma)^{-1}\|w-w'\|.
\]
The loss profile is therefore continuous across KKT boundaries, and
Theorem~\ref{bio:localmap} yields
\[
 \sqrt{Nm_N}(\That-\Ttar)
 \rightsquigarrow
 \frac1{\sqrt K}\sum_{j=1}^K
 U_j^\top\{T_{c_1}(\Xi_j)-T_{c_2}(\Xi_j)\}.
\]
No KKT boundary condition is needed for this limit, and the score covariance
may be singular; the proof is provided in
Supplementary Section~\ref{app:lasso-finite-difference}.

\section{Confidence intervals}\label{bio:inference}
We now form confidence intervals for $\Ttar$ by simulating the limiting
law in Theorem~\ref{bio:localmap} with plug-in parameter estimates.

\subsection{Construction from the limiting distribution}\label{bio:interval-construction}
For $y=((u_1,w_1),\ldots,(u_K,w_K))$, write the map in
\eqref{bio:finiterank} as
\[
 \Phi_{\eta,h}(y)=K^{-1/2}\sum_{j=1}^K u_j^\top
 b_\eta\!\left(h+\gamma_K\sum_{\ell\ne j}w_\ell\right),
\]
so that $\mathcal T_K=\Phi_{\eta,h}(Y)$ for
$Y=((U_1,H_1),\ldots,(U_K,H_K))$.
Let $\widehat\Omega_N$, $\widehat\eta_N$ and $\widehat h_N$ be
consistent estimates of the joint covariance $\Omega$, the parameters
$\eta$ of $b_\eta$ and the drift $h$, with $\widehat\Omega_N$
symmetric nonnegative definite. Conditional on the observations and
partition, draw $K$ independent centered Gaussian pairs
$Y_N^\sharp=((U_1^\sharp,H_1^\sharp),\ldots,(U_K^\sharp,H_K^\sharp))$
with covariance $\widehat\Omega_N$ and compute
\[
 \mathcal T_N^\sharp=\Phi_{\widehat\eta_N,\widehat h_N}(Y_N^\sharp)
 =K^{-1/2}\sum_j(U_j^\sharp)^\top
 b_{\widehat\eta_N}\left(\widehat h_N+
 \gamma_K\sum_{\ell\ne j}H_\ell^\sharp\right).
\]
Drawing $(U_j^\sharp,H_j^\sharp)$ jointly matches the estimated
covariance between $U_j$ and $H_j$, while reusing $H_j^\sharp$ in the
other folds' training terms reproduces the cross-fold dependence of the
simulated CV error. Let $c_{\beta,N}^\sharp$ be the empirical $\beta$
quantile of $B_N$ conditionally independent draws of $\mathcal T_N^\sharp$
given the observations and partition, where $B_N\to\infty$ and
$\beta\in\{\alpha/2,1-\alpha/2\}$.
Take $\widehat a_N=a_N$ when the loss scale is known; otherwise use
an estimate satisfying $\widehat a_N/a_N\to_p1$. The resulting nominal $1-\alpha$
interval is
\begin{equation}\label{bio:interval}
I_N(\alpha)=\left[\That-\frac{\widehat a_N}{\sqrt N}c_{1-\alpha/2,N}^{\sharp},\quad
\That-\frac{\widehat a_N}{\sqrt N}c_{\alpha/2,N}^{\sharp}\right].
\end{equation}

\begin{theorem}[Pointwise asymptotic coverage]\label{bio:plugin-coverage}
Under the conditions of Theorem~\ref{bio:localmap} and the construction
above, suppose that $(\eta',h',y')\mapsto\Phi_{\eta',h'}(y')$ is
continuous at $(\eta,h,Y)$ almost surely. Let $F$ be the distribution
function of $\mathcal T_K$ and $c_\beta=\inf\{t:F(t)\ge\beta\}$. If,
for $\beta\in\{\alpha/2,1-\alpha/2\}$, $F$ is continuous at $c_\beta$
and satisfies $F(c_\beta-\epsilon)<\beta<F(c_\beta+\epsilon)$ for every
$\epsilon>0$, then the conditional law of $\mathcal T_N^\sharp$ given
the observations and partition converges weakly in probability to that
of $\mathcal T_K$, and
\[
 \Pr\{\Ttar\in I_N(\alpha)\}\longrightarrow 1-\alpha.
\]
\end{theorem}
This guarantee holds pointwise for each fixed data-generating
distribution satisfying the hypotheses. The measurability requirements,
proof and affine specialization appear in Supplementary
Theorem~\ref{thm:local-plugin} and Corollary~\ref{thm:plugin}.

\subsection{Intervals used in the numerical comparisons}\label{bio:comparison-intervals}
The names in italics identify the intervals compared in
Section~\ref{bio:numerics}. As a Gaussian benchmark,
\emph{Within-fold Wald} applies the within-fold variance estimator
of \citet{BayleBayleJansonMackey2020} to the loss difference and uses
standard normal quantiles.
Writing $d_{ij}=d_{j,N}(Z_i)$ and $\bar d_j=\Pva{j}d_{j,N}$,
the variance estimate and nominal $1-\alpha$ interval are
\[
 \widehat\sigma_{\mathrm{fo},N}^2
 =\frac1K\sum_j\frac1{n_N-1}\sum_{i\in\Iva{j}}(d_{ij}-\bar d_j)^2,
 \qquad [\That\pm z_{1-\alpha/2}\widehat\sigma_{\mathrm{fo},N}/\sqrt N],
\]
where $z_\beta$ is the standard normal $\beta$-quantile.

For nested OLS under the null in Section~\ref{bio:nested}, the added
coefficients are zero in the population. If $\Omega_V\ne0$,
\emph{Plug-in quadratic} uses the nondegenerate quadratic limit at
CV error scale $1/N$. In the full-sample fits, add $N^{-1}I$ to each
empirical second-moment matrix. Use the resulting coefficients and
residuals to estimate the gradient $c_d$ of the loss difference and the
influence function $\Psi$ at each observation. Draw centered Gaussian pairs $(G_j,H_j)$
independently across folds using the joint sample covariance of these
estimates. Simulate $\mathcal Q_K$ in \eqref{bio:poly} and use its
quantiles in \eqref{bio:interval}.

For full ridge versus reduced OLS in Section~\ref{bio:mixed},
\emph{Plug-in mixed} estimates $(\gamma,\rho,\sigma)$ and uses the
same draw of $Z_1$ in the linear and quadratic terms of
\eqref{bio:mixedlaw}. Estimate $\gamma$ by full-sample OLS on $W$,
$\sigma$ by the root mean squared residual from this fit and $\rho$ by
$\Pn(WV)/\{\Pn(W^2)\Pn(V^2)\}^{1/2}$, truncated to
$[-1+N^{-1},1-N^{-1}]$. With these estimates and the known penalty
constant $a$, simulate the sum in \eqref{bio:mixedlaw} and use its
quantiles in \eqref{bio:interval} at CV error scale $1/N$.

When comparing nearby ridge penalties as in Section~\ref{bio:ridge},
\emph{Gap-based Wald} relies on the Gaussian limit \eqref{bio:ridgelaw},
assuming the penalty gap is eventually nonzero and the limiting loss
derivative has variance $\tau^2>0$. Along the full-sample ridge path,
differentiate each observation's unpenalized prediction loss with
respect to $\lambda$ at $\lambda_{1,N}$. Let $\widehat\tau_N^2$ be the
sample variance of these derivatives. The resulting interval is
\(
 \left[\That\pm z_{1-\alpha/2}
 \frac{|\Delta\lambda_N|\widehat\tau_N}{\sqrt N}\right].
\)

Under the close Lasso regime of Corollary~\ref{bio:lasso}, \emph{Plug-in
path} estimates the population support and signs by thresholding the
full-sample OLS fit $(\widehat\beta,\widehat\varepsilon_i)$: it forms
$\widehat S=\{r:\sqrt N|\widehat\beta_r|/\widehat\tau_r>v_N\}$ with
positive scales $\widehat\tau_r\to_p\tau_r>0$ and $v_N\to\infty$
satisfying $v_N/\sqrt N\to0$ ($v_N=\sqrt{\log N}$ in the simulations),
and keeps the signs of $\widehat\beta_{\widehat S}$. We estimate $\Sigma$
by $\widehat\Sigma=\Pn(XX^\top)$ and $\Omega$ by the sample covariance of
$(-2X_i\widehat\varepsilon_i,X_i\widehat\varepsilon_i)$, substitute
$(\widehat S,\sign(\widehat\beta_{\widehat S}),\widehat\Sigma)$ into
\eqref{bio:lassomap} to define $\widehat T_c$, and simulate the path law
with
\[
 b_{\widehat\eta_N}(w)=-\dot{\widehat T}_{\widehat c_N}(w),\qquad
 \widehat c_N=\lambda_N/\sqrt{m_N},\qquad
 a_N=\delta_N/m_N
\]
to calibrate \eqref{bio:interval} at CV error scale
$\delta_N/(m_N\sqrt N)$. In the Gaussian Lasso designs below, the
limiting path law has an everywhere positive, continuous density, so
Theorem~\ref{bio:plugin-coverage} yields pointwise asymptotic coverage
$1-\alpha$ (Supplementary Section~\ref{supp:path-intervals}).

To examine the effect of using normal critical values, we also form
a Gaussian interval from the variance of the same simulated law.
Let $\mathcal T_{N,1}^\sharp,\ldots,\mathcal T_{N,B_N}^\sharp$ be
the independent conditional draws from the Plug-in path simulation.
Their sample mean and variance are
\begin{equation}\label{bio:path-variance}
 \overline{\mathcal T}_N^\sharp=B_N^{-1}\sum_{b=1}^{B_N}\mathcal T_{N,b}^\sharp,
 \qquad
 \widehat v_N=\frac1{B_N-1}\sum_{b=1}^{B_N}
 (\mathcal T_{N,b}^\sharp-\overline{\mathcal T}_N^\sharp)^2.
\end{equation}
\emph{Path-variance Wald} uses the standard error
$\widehat s_{\mathrm{path},N}=\delta_N\sqrt{\widehat v_N}/(m_N\sqrt N)$
and interval $[\That\pm z_{1-\alpha/2}\widehat s_{\mathrm{path},N}]$.
Because the limiting path law can be non-Gaussian,
Corollary~\ref{bio:lasso} does not establish nominal coverage for this
interval.

The \emph{Bonferroni comparison} combines two single-model risk intervals,
following the conservative construction of \citet{BayleJansonMackey2025}. Let $\ell_{a,j}(z)$ be the unpenalized
prediction loss of model $a$ fitted on the training sample for fold
$j$, and set $R_{a,N}=K^{-1}\sum_jP\ell_{a,j}$
and $\widehat R_{a,N}=K^{-1}\sum_j\Pva{j}\ell_{a,j}$.
For the Gaussian Lasso designs below, let $\widehat V_{a,j}$ be the
sample variance of $\ell_{a,j}(Z_i)$ over validation fold $j$, with
divisor $n_N-1$, and form
\[
 \widehat s_{a,N}^{\,2}=\frac1{KN}\sum_j\widehat V_{a,j},\qquad
 [L_a,U_a]=[\widehat R_{a,N}\pm z_{1-\alpha/4}\widehat s_{a,N}].
\]
The comparison interval is $[L_1-U_2,U_1-L_2]$, with target
$\Ttar=R_{1,N}-R_{2,N}$. If each single-model interval has asymptotic
coverage $1-\alpha/2$, the union bound ensures asymptotic coverage at
least $1-\alpha$ for the comparison.

Supplementary Sections~\ref{sec-plugin}
and~\ref{supp:path-intervals} provide the detailed estimators and
validity conditions for each model, including the single-model coverage
argument for correlated Lasso.

\section{Numerical evidence}\label{bio:numerics}
\subsection{Designs and comparisons}
We assess coverage, tail noncoverage and length of nominal $95\%$
intervals for the random retraining target $\Ttar$. The OLS and ridge
experiments use $K=5$ folds with Gaussian predictors and independent
$N(0,1)$ errors in the three settings of Section~\ref{bio:examples}:
nested OLS with independent standard normal predictors ($p_0=3$ active
and $p_1=2$ null); six-dimensional ridge ($\Sigma_{rs}=0.35^{|r-s|}$)
comparing $\lambda_1=1$ with $\lambda_2=1+cN^{-\alpha}$; and bivariate
full ridge ($\lambda_N=N^{-1/2}$) versus reduced OLS with unit-variance
predictors, correlation $\rho=0.6$ and $Y=W+\varepsilon$, where
\eqref{bio:mixedlaw} gives limiting variance $16.25$ for $N(\That-\Ttar)$.
We also consider the Lasso and soft-thresholded OLS comparisons of
Section~\ref{bio:nonsmooth} with $K=10$ folds; exact coefficient vectors
and additional parameter settings are given in Supplementary
Section~\ref{supp:simulations}.

The baseline Lasso and soft-thresholded OLS designs have ten
independent standard normal predictors and independent Gaussian errors
with standard deviation ten.
The fixed regression coefficients follow \citet{BayleJansonMackey2025}.
For Lasso, we also consider a Toeplitz design with
$\Sigma_{rs}=0.5^{|r-s|}$, keeping the remaining settings unchanged.
The two penalties are $\sqrt{m_N}$ and $\sqrt{m_N}+1$ in both Lasso
designs and in soft-thresholded OLS. In each replication, we calculate the prediction
risks of the fitted models analytically, conditional on their training
samples, to obtain the realized target $\Ttar$.

We compare the intervals in Section~\ref{bio:comparison-intervals} using
the same data, folds and fitted models; all interval constructions succeed
in every replication.
For each sample size and setting, coverage is evaluated on 3000
replicated data sets for the OLS and ridge comparisons, 2000 for each
Lasso design at $N\le10^4$, and 1500 at $N=10^5$.
Near $0.95$ coverage, Monte Carlo standard errors are about $0.004$,
$0.005$ and $0.006$, respectively. For differences between methods,
Monte Carlo standard errors use the paired differences on the same
data sets.

\subsection{Coverage, tails and interval length}

\begin{figure}[!htb]\centering
\begin{minipage}{.49\textwidth}\centering
\includegraphics[width=\linewidth]{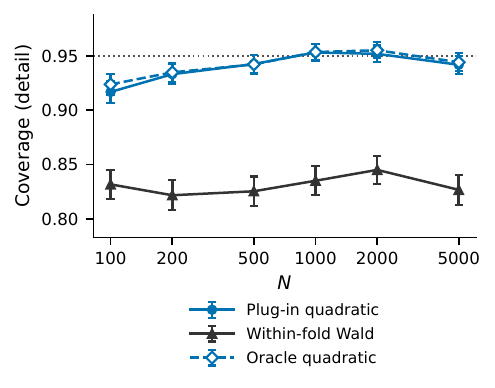}\\
\small (a) Nested OLS
\end{minipage}\hfill
\begin{minipage}{.49\textwidth}\centering
\includegraphics[width=\linewidth]{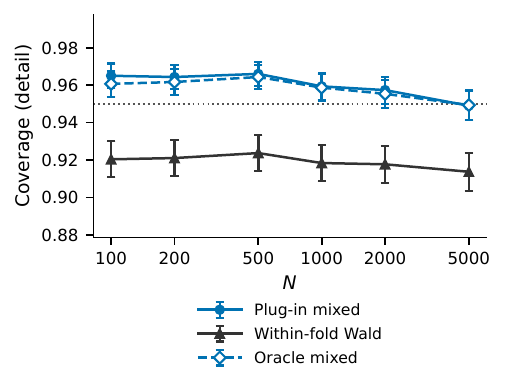}\\
\small (b) Full ridge versus reduced OLS
\end{minipage}
\par\medskip
\begin{minipage}{.49\textwidth}\centering
\includegraphics[width=\linewidth]{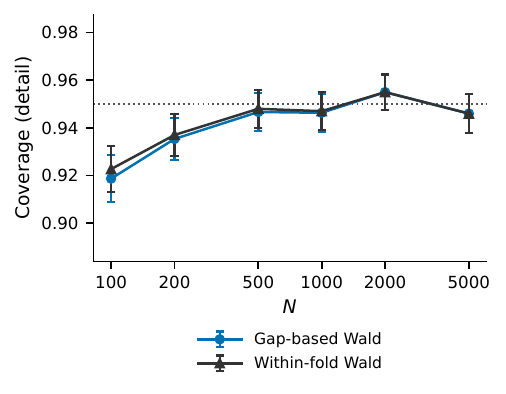}\\
\small (c) Ridge, gap $N^{-3/4}$
\end{minipage}\hfill
\begin{minipage}{.49\textwidth}\centering
\includegraphics[width=\linewidth]{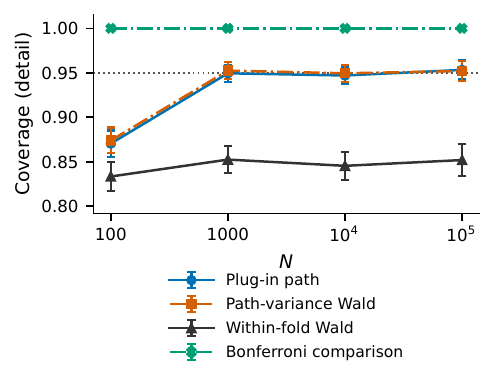}\\
\small (d) Independent-design Lasso
\end{minipage}
\caption[Interval coverage]{Coverage of nominal $95\%$ comparison intervals.
Bars are $\pm1.96$ Monte Carlo standard errors estimated across
replicated data sets. Oracle intervals use the true parameters of the
limiting laws. The Bonferroni comparison in (d)
uses two single-model $97.5\%$ intervals.}
\label{bio:figcoverage}
\end{figure}

Figure~\ref{bio:figcoverage}(a,b) compares Plug-in quadratic and
Plug-in mixed with Within-fold Wald. At the nested OLS null,
coverage at $N=100$ and $5000$ is
$\simnum{e1_nested_ols_100_plugin_coverage}$ and
$\simnum{e1_nested_ols_5000_plugin_coverage}$ for Plug-in quadratic,
compared with
$\simnum{e1_nested_ols_100_naive_coverage}$ and
$\simnum{e1_nested_ols_5000_naive_coverage}$ for Within-fold Wald.
Thus Plug-in quadratic improves coverage but still undercovers at
$N=100$. For mixed ridge--OLS with $\rho=0.6$, Plug-in mixed has coverage
$\simnum{e4_rho06_100_mixed_coverage}$ at $N=100$ and
$\simnum{e4_rho06_5000_mixed_coverage}$ at $N=5000$.
Within-fold Wald still undercovers at the latter sample size, with
coverage $\simnum{e4_rho06_5000_within_coverage}$.

For ridge models with a shrinking penalty gap,
Figure~\ref{bio:figcoverage}(c) shows that Gap-based Wald and
Within-fold Wald have coverage close to $0.95$ at the larger sample sizes;
at $N=5000$ and gap $N^{-3/4}$, both attain
$\simnum{e2_alpha075_c1_5000_ridge_coverage}$.
This agreement is consistent with
Supplementary Corollary~\ref{cor:ridge-within-fold}: both standard errors
estimate the scale $|\Delta\lambda_N|\tau/\sqrt N$ with vanishing
relative error. Similar coverage at the larger sample sizes is observed
for all six sequences of penalty gaps reported
in Supplementary Section~\ref{app:sim-ridge-results}.

For Lasso, Plug-in path undercovers at the smallest sample size in
both designs. At $N=100$, its coverage is
$\simnum{e3_sparse_lasso_c1_100_feasible_path_coverage}$ and
$\simnum{e3_sparse_lasso_toeplitz_rho050_c1_100_feasible_path_coverage}$
in the independent and Toeplitz designs, respectively; the independent
design is shown in Figure~\ref{bio:figcoverage}(d). At $N=1000$,
the corresponding coverages are
$\simnum{e3_sparse_lasso_c1_1000_feasible_path_coverage}$ and
$\simnum{e3_sparse_lasso_toeplitz_rho050_c1_1000_feasible_path_coverage}$.
For Toeplitz Lasso, coverage reaches
$\simnum{e3_sparse_lasso_toeplitz_rho050_c1_100000_feasible_path_coverage}$
at $N=10^5$. At $N=100$, Oracle path also undercovers in this design,
with coverage
$\simnum{e3_sparse_lasso_toeplitz_rho050_c1_100_oracle_path_coverage}$;
so estimation of the support and signs alone cannot explain the
small-sample coverage deficit.

In both Lasso designs, replacing the within-fold standard error with
$\widehat s_{\mathrm{path},N}$ from \eqref{bio:path-variance} accounts
for most of the gain in total coverage: at $N=1000$, coverage rises from
$\simnum{e3_sparse_lasso_c1_1000_conventional_coverage}$ to
$\simnum{e3_sparse_lasso_c1_1000_pathvar_gaussian_coverage}$ in the
independent design and from
$\simnum{e3_sparse_lasso_toeplitz_rho050_c1_1000_conventional_coverage}$
to $\simnum{e3_sparse_lasso_toeplitz_rho050_c1_1000_pathvar_gaussian_coverage}$
in the Toeplitz design. Comparing Plug-in path with Path-variance Wald
on the same conditional draws isolates the choice of critical values;
across all sample sizes in both designs, their total coverage difference
stays within two paired Monte Carlo standard errors of zero (subject
also to simulation error from each estimated law).

Table~\ref{bio:moderate} examines how critical values affect tail
noncoverage at a fixed variance within each pair. For mixed ridge--OLS,
Oracle mixed inverts \eqref{bio:mixedlaw} at the true
$(\gamma,\rho,\sigma)$, whereas \emph{Oracle variance-matched Gaussian}
uses normal critical values with the same limiting variance,
$[\That\pm z_{0.975}\sqrt{16.25}/N]$. At $N=5000$, both intervals have
total coverage near $0.95$. Gaussian critical values leave the two tail
probabilities strongly unbalanced, whereas mixed-law quantiles bring both
close to $0.025$. Similar total coverage can thus occur alongside
pronounced tail asymmetry.

\begin{table}[!htbp]\centering\small
\caption[Coverage and tail noncoverage]{Coverage and tail noncoverage.
For mixed ridge--OLS, the Gaussian reference matches the true limiting
variance $16.25$ of $N(\That-\Ttar)$. For each Lasso data set, Plug-in
path takes empirical quantiles of the simulated draws and Path-variance
Wald uses their sample standard deviation with normal critical values.
For an interval $[L_N,U_N]$, Below is $\Pr(\Ttar<L_N)$ and Above is
$\Pr(\Ttar>U_N)$, each with nominal probability $0.025$.}
\label{bio:moderate}
\begin{tabular*}{\textwidth}{@{\extracolsep{\fill}}lrrr@{}}\toprule
Interval & Coverage & Below & Above\\\midrule
\multicolumn{4}{@{}l}{\itshape Mixed ridge--OLS, $\rho=0.6$, $N=5000$}\\
\quad Oracle mixed & \simnum{e4_rho06_5000_oracle_coverage} & \simnum{e4_rho06_5000_oracle_lower_tail_miss} & \simnum{e4_rho06_5000_oracle_upper_tail_miss}\\
\quad Oracle variance-matched Gaussian & \simnum{e4_rho06_5000_gaussian_reference_coverage} & \simnum{e4_rho06_5000_gaussian_reference_lower_tail_miss} & \simnum{e4_rho06_5000_gaussian_reference_upper_tail_miss}\\
\addlinespace
\multicolumn{4}{@{}l}{\itshape Independent-design Lasso, $N=10^5$}\\
\quad Plug-in path & \simnum{e3_sparse_lasso_c1_100000_feasible_path_coverage} & \simnum{e3_sparse_lasso_c1_100000_feasible_path_lower_tail_miss} & \simnum{e3_sparse_lasso_c1_100000_feasible_path_upper_tail_miss}\\
\quad Path-variance Wald & \simnum{e3_sparse_lasso_c1_100000_pathvar_gaussian_coverage} & \simnum{e3_sparse_lasso_c1_100000_pathvar_gaussian_lower_tail_miss} & \simnum{e3_sparse_lasso_c1_100000_pathvar_gaussian_upper_tail_miss}\\
\addlinespace
\multicolumn{4}{@{}l}{\itshape Toeplitz Lasso, $\rho=0.5$, $N=10^5$}\\
\quad Plug-in path & \simnum{e3_sparse_lasso_toeplitz_rho050_c1_100000_feasible_path_coverage} & \simnum{e3_sparse_lasso_toeplitz_rho050_c1_100000_feasible_path_lower_tail_miss} & \simnum{e3_sparse_lasso_toeplitz_rho050_c1_100000_feasible_path_upper_tail_miss}\\
\quad Path-variance Wald & \simnum{e3_sparse_lasso_toeplitz_rho050_c1_100000_pathvar_gaussian_coverage} & \simnum{e3_sparse_lasso_toeplitz_rho050_c1_100000_pathvar_gaussian_lower_tail_miss} & \simnum{e3_sparse_lasso_toeplitz_rho050_c1_100000_pathvar_gaussian_upper_tail_miss}\\
\bottomrule\end{tabular*}
\end{table}

The Lasso intervals also differ in their tail probabilities. In the
independent design at $N=1000$, the probability that the target
exceeds the upper endpoint increases from
$\simnum{e3_sparse_lasso_c1_1000_pathvar_gaussian_upper_tail_miss}$ for
Path-variance Wald to
$\simnum{e3_sparse_lasso_c1_1000_feasible_path_upper_tail_miss}$ for
Plug-in path, a paired difference of
$\simaudit{e3_sparse_lasso_c1_1000_feasible_path-minus-pathvar_gaussian_upper_miss_difference}$
with paired Monte Carlo standard error
$\simaudit{e3_sparse_lasso_c1_1000_feasible_path-minus-pathvar_gaussian_upper_miss_paired_mcse}$.
At $N=10^5$, replacing normal critical values by path quantiles makes
the two tail probabilities more balanced in the independent design
and less balanced in the Toeplitz design (Table~\ref{bio:moderate}).
The changes do not consistently bring both probabilities closer
to $0.025$.

\FloatBarrier
The Bonferroni comparison covers the target in every replication of
both Lasso designs, but produces much wider intervals at all sample
sizes. At $N=100$, its mean length is
$\simnum{e3_sparse_lasso_c1_100_bonferroni_average_length}$ in the
independent design and
$\simnum{e3_sparse_lasso_toeplitz_rho050_c1_100_bonferroni_average_length}$
in the Toeplitz design, compared with
$\simnum{e3_sparse_lasso_c1_100_feasible_path_average_length}$ and
$\simnum{e3_sparse_lasso_toeplitz_rho050_c1_100_feasible_path_average_length}$
for Plug-in path, so the plug-in intervals are shorter by factors of
over $200$. At $N=10^5$, the Bonferroni mean length is approximately
$\simnum{e3_sparse_lasso_c1_100000_bonferroni_average_length}$ in both
designs, whereas Plug-in path has mean length
$\simnum{e3_sparse_lasso_c1_100000_feasible_path_average_length}$ and
$\simnum{e3_sparse_lasso_toeplitz_rho050_c1_100000_feasible_path_average_length}$
on the risk scale for independent and Toeplitz Lasso, respectively.
The reduction in mean length exceeds a factor of $10^5$ in each design.
Summing the two single-model half-widths ignores the cancellation of
shared fluctuations. At $N=100$, the constituent single-model intervals fall
short of their nominal $97.5\%$, even though the comparison interval
covers in every replication. Supplementary
Section~\ref{supp:simulations} reports the simulation designs,
results for soft-thresholded OLS and paired comparisons of the Lasso
intervals. See \texttt{anc/} in the arXiv source archive for code and
results.

\section{Discussion}\label{bio:discussion}
Theorem~\ref{bio:plugin-coverage} ensures pointwise coverage under a
known regime, so plug-in intervals should be used cautiously in small
samples or when the regime is uncertain. Uniform validity is difficult
for two reasons: an unknown local drift $h$ need not admit a consistent
estimator \citep{BeiNavjeevan2026}, and small nonzero coefficients can
prevent reliable support and sign recovery in Lasso calibration
\citep{PotscherLeeb2009}. Whether uniformly valid adaptive intervals can
be constructed without losing the precision gains from cancellation
remains open.

Although Sections~\ref{bio:examples}--\ref{bio:numerics} treat linear
models under squared loss, Theorem~\ref{bio:localmap} and
Corollary~\ref{bio:smooththm} apply to general smooth loss contrasts.
Nested or $L_2$-penalized generalized linear models, including logistic
regression under deviance or Brier loss, fall within the affine
framework through linear influence expansions. For $L_1$-penalized
fits with nonquadratic losses, the solution path need not be piecewise
linear. Local quadratic approximations may then help analyze nearby
penalties.

Our theory assumes fixed $p$ and $K$ and prespecified penalties that
may vary with $N$. Allowing $p$ to grow would require high-dimensional
Gaussian approximations and
sharper remainder bounds, whereas data-driven tuning would couple
selection variability with fitting and validation errors. Letting $K$
grow with $N$, as in leave-one-out cross-validation, also changes how
retraining interactions accumulate across folds; that regime and its
relation to training-averaged or full-sample risk targets
\citep{AusternZhou2020,BatesHastieTibshirani2024} are left for future
work.

\section*{Acknowledgements}
The authors used OpenAI Codex to assist with literature searches,
manuscript editing, and checks of mathematical derivations and
simulation code.

\pdfbookmark[1]{References}{references}
\bibliographystyle{plainnat}
\bibliography{references}

\clearpage
\setcounter{section}{0}
\setcounter{figure}{0}
\setcounter{table}{0}
\renewcommand{\thesection}{S\arabic{section}}
\renewcommand{\thefigure}{S\arabic{figure}}
\renewcommand{\thetable}{S\arabic{table}}
\renewcommand{\theHsection}{S.\arabic{section}}
\renewcommand{\theHfigure}{S.\arabic{figure}}
\renewcommand{\theHtable}{S.\arabic{table}}
\numberwithin{equation}{section}
\renewcommand{\theHequation}{\theHsection.\arabic{equation}}
\renewcommand{\theHstheorem}{\theHsection.\arabic{stheorem}}
\pdfbookmark[1]{Supplementary material}{supplement}
\section*{Supplementary material}
The supplementary material includes detailed assumptions and proofs,
model-specific inference constructions, and additional simulation results.

\bigskip
\noindent\emph{Proofs of results in the main paper}\par\nobreak
\medskip\noindent
\begin{tabular*}{\linewidth}{@{}l@{\extracolsep{\fill}}l@{}}
\hyperref[proof:benchmark]{Proposition~1. First-order expansion (p.~\pageref*{proof:benchmark})} &
\hyperref[proof:affine]{Corollary~1. Affine limit (p.~\pageref*{proof:affine})}\\[.45em]
\hyperref[proof:transfer]{Theorem~1. Finite-dimensional CV limit (p.~\pageref*{proof:transfer})} &
\hyperref[proof:lasso]{Corollary~2. Nearby Lasso penalties (p.~\pageref*{proof:lasso})}
\end{tabular*}\par
\addtocontents{toc}{\protect\setcounter{tocdepth}{2}}
\begingroup
\normalsize
\makeatletter
\renewcommand{\@pnumwidth}{2em}
\renewcommand*{\l@section}[2]{\addvspace{1.45em}\begingroup
  \bfseries\@dottedtocline{1}{0em}{2.7em}{#1}{#2}\endgroup}
\renewcommand*{\l@subsection}{\addvspace{.65em}
  \@dottedtocline{2}{1.25em}{3.0em}}
\makeatother
\tableofcontents
\endgroup
\clearpage

\section{First-order expansion and Gaussian limit (Proposition 1)}\label{supp:benchmark}\label{sec-first-order}\label{sec-framework}\label{sec-intro}\label{sec-discussion}

We use the loss expansion and notation of Section~2 of the main paper,
with $\sigma_N^2=\Var\{d_{0,N}(Z)\}$.

\begin{restatement}{Proposition~1}{Restated from the main paper}
Suppose that $P\|c_{d,N}\|^2=O(1)$ and
\[
 \max_{1\le j\le K}\|\widehat\vartheta_{j,N}-\vartheta_N^\star\|=O_p(N^{-1/2}),\quad
 \sum_{j=1}^K\bigl|(\Pva{j}-P)r_{j,N}\bigr|=O_p(N^{-1}).
\]
Then
\[
 \That-\Ttar
 =(\Pn-P)d_{0,N}+O_p(N^{-1}).
\]
Suppose further that $0<\sigma_N<\infty$ for all sufficiently large $N$
and $\sqrt N\,\sigma_N\to\infty$. If the Lindeberg condition
\[
 \sigma_N^{-2}
 P\!\left[
 (\mathsf C d_{0,N})^2
 \ind\{|\mathsf C d_{0,N}|>\epsilon\sqrt N\,\sigma_N\}
 \right]\to0
\]
holds for every $\epsilon>0$, then
\[
 \frac{\sqrt N(\That-\Ttar)}{\sigma_N}
 \rightsquigarrow N(0,1).
\]
\end{restatement}

\begin{proof}[Proof of Proposition~1 of the main paper]\phantomsection\label{app:first-order-proofs}\label{proof:benchmark}
Condition on the fold partition, which is fixed or chosen independently
of the observations.
Since the validation folds have equal size, adding and subtracting the
reference loss difference $d_{0,N}$ in the foldwise CV error gives
\begin{equation}\label{eq:first-decomp-proof}
  \That-\Ttar
  =(\Pn-P)d_{0,N}
  +\frac1K\sum_{j=1}^K(\Pva{j}-P)(d_{j,N}-d_{0,N}).
\end{equation}
In the second term, expand $d_{j,N}-d_{0,N}$ as in Section~2.2 of the
main paper. The linear term pairs the validation fluctuation of $c_{d,N}$
with the foldwise estimation error.

For deterministic $c_{d,N}$ with $\|c_{d,N}\|_2=O(1)$,
independence within each validation fold yields
\[
 E\|(\Pva{j}-P)c_{d,N}\|^2
 =\frac1{n_N}P\|c_{d,N}-Pc_{d,N}\|^2
 \le\frac{\|c_{d,N}\|_2^2}{n_N}=O(N^{-1}).
\]
Markov's inequality and fixed $K$ therefore give
$\max_j\|(\Pva{j}-P)c_{d,N}\|=O_p(N^{-1/2})$.
Together with $\max_j\|\widehat\vartheta_{j,N}-\vartheta_N^\star\|=O_p(N^{-1/2})$, this implies
\[
\begin{aligned}
 &\frac1K\sum_j
 \left|\{(\Pva{j}-P)c_{d,N}\}^{\top}(\widehat\vartheta_{j,N}-\vartheta_N^\star)\right|\\
 &\quad\le \max_j\|(\Pva{j}-P)c_{d,N}\|
       \max_j\|\widehat\vartheta_{j,N}-\vartheta_N^\star\|
 =O_p(N^{-1}).
\end{aligned}
\]
The remainder contribution is bounded by
\[
 \left|\frac1K\sum_j(\Pva{j}-P)r_{j,N}\right|
 \le\frac1K\sum_j|(\Pva{j}-P)r_{j,N}|=O_p(N^{-1}).
\]
This proves the expansion. If $\sqrt N\,\sigma_N\to\infty$, then
\[
 \frac{\sqrt N(\That-\Ttar)}{\sigma_N}
 =\frac1{\sqrt N\,\sigma_N}\sum_{i=1}^N
   (\mathsf C d_{0,N})(Z_i)
 +O_p\{(\sqrt N\,\sigma_N)^{-1}\}.
\]
The remainder tends to zero in probability. The independent summands
have total variance one, and the stated Lindeberg condition gives their
standard normal limit. Slutsky's theorem completes the proof.
\end{proof}

The smooth expansions in Section~\ref{supp:affine-law} use the following
bounds on the centered loss difference. Write $\mathcal Z$ for the
observation space and $d$ for $d_N$, with a fixed deterministic choice of
$\vartheta_N^\star$ if the population fitting problem has several solutions.
The loss differences and remainders are jointly measurable in the
training observations, partition and test observation.

\begin{assumption}[first-order validation linearization]
\label{ass:validation-linearization}
There exist a
deterministic measurable map $c_{d,N}:\mathcal Z\to\R^p$, random measurable
functions $r_{j,N}:\mathcal Z\to\R$, and events $\mathcal E_N$ with
$P(\mathcal E_N)\to1$ such that, on $\mathcal E_N$, for every
$j=1,\ldots,K$,
\begin{equation}\label{eq:B-expansion}
  d(\cdot;\widehat\vartheta_{j,N})-d(\cdot;\vartheta_N^\star)
  =c_{d,N}(\cdot)^\top(\widehat\vartheta_{j,N}-\vartheta_N^\star)+r_{j,N}(\cdot)
\end{equation}
$P$-almost surely and at the validation observations in $\Iva{j}$. The
linear and remainder terms satisfy
\begin{align}
  \frac1K\sum_{j=1}^K
  \abs{\{(\Pva{j}-P)c_{d,N}\}^\top(\widehat\vartheta_{j,N}-\vartheta_N^\star)}
  &=O_p(N^{-1}),\label{eq:B-prod}\\
  \frac1K\sum_{j=1}^K\abs{(\Pva{j}-P)r_{j,N}}
  &=O_p(N^{-1}).\label{eq:B-rem}
\end{align}
\end{assumption}

Condition~\eqref{eq:B-prod} controls the product of the validation
gradient fluctuation and the parameter estimation error.
In regular smooth models, each factor is typically $O_p(N^{-1/2})$.
Proposition~\ref{prop:mest} gives sufficient moment and Taylor remainder
conditions for both bounds and for the expansion at order $N^{-1}$.

Applying \assref{validation-linearization} to the second term in
\eqref{eq:first-decomp-proof} gives the following expansion.

\begin{sproposition}[First-order reduction]\label{prop:first-expansion}
Under \assref{validation-linearization},
\begin{equation}\label{eq:first-expansion}
  \That-\Ttar=(\Pn-P)d_{0,N}+O_p(N^{-1})
  =\frac1N\sum_{i=1}^N (\mathsf C d_{0,N})(Z_i)+O_p(N^{-1}).
\end{equation}
\end{sproposition}

The leading term is a sum of observation-level contributions, as in the
CV asymptotic linearity result of \citet{BayleBayleJansonMackey2020}.

Since $d_{0,N}$ may vary with $N$, the usual triangular-array Lindeberg
condition gives the following corollary whenever
$\sqrt N\sigma_N\to\infty$.

\begin{scorollary}[Regular Gaussian regime]\label{cor:first-clt}
Suppose \assref{validation-linearization} holds,
$0<\sigma_N<\infty$ eventually, and $\sigma_N\sqrt N\to\infty$. If, for
every $\epsilon>0$,
\begin{equation}\label{eq:first-order-lindeberg}
  \frac1{\sigma_N^2}
  P\left[(\mathsf C d_{0,N})^2\ind\{\abs{\mathsf C d_{0,N}}>\epsilon\sqrt N\sigma_N\}\right]\to0,
\end{equation}
then
\begin{equation}\label{eq:first-clt}
  \frac{\sqrt N(\That-\Ttar)}{\sigma_N}\rightsquigarrow N(0,1).
\end{equation}
\end{scorollary}

\begin{proof}[Proof of Proposition~\ref{prop:first-expansion}]\label{app:proof-first-expansion}
Let
\[
  R_N=\frac1K\sum_{j=1}^K(\Pva{j}-P)(d_{j,N}-d_{0,N})
\]
denote the second term in \eqref{eq:first-decomp-proof}. On the event
$\mathcal E_N$ from \assref{validation-linearization}, which has probability tending to one,
\[
  d_{j,N}(\cdot)-d_{0,N}(\cdot)
  =c_{d,N}(\cdot)^\top(\widehat\vartheta_{j,N}-\vartheta_N^\star)+r_{j,N}(\cdot),
  \qquad j=1,\ldots,K,
\]
both $P$-almost surely and at the validation observations. Since
the parameter estimation error is constant in the test argument $z$,
\begin{align*}
  R_N
  &=\frac1K\sum_{j=1}^K
    \{(\Pva{j}-P)c_{d,N}\}^\top(\widehat\vartheta_{j,N}-\vartheta_N^\star)
    +\frac1K\sum_{j=1}^K(\Pva{j}-P)r_{j,N}
    \qquad\text{on }\mathcal E_N .
\end{align*}
Hence, on $\mathcal E_N$,
\[
  |R_N|
  \le
  \frac1K\sum_{j=1}^K
  \abs{\{(\Pva{j}-P)c_{d,N}\}^\top(\widehat\vartheta_{j,N}-\vartheta_N^\star)}
  +
  \frac1K\sum_{j=1}^K\abs{(\Pva{j}-P)r_{j,N}} .
 \]
The two sums on the right are $O_p(N^{-1})$ by
\eqref{eq:B-prod} and \eqref{eq:B-rem}. Because $P(\mathcal E_N^c)\to0$,
this high-probability bound implies $R_N=O_p(N^{-1})$. Therefore
\[
  \That-\Ttar=(\Pn-P)d_{0,N}+O_p(N^{-1}).
\]

Finally,
\[
  (\Pn-P)d_{0,N}=(\Pn-P)\mathsf C d_{0,N}
  =\frac1N\sum_{i=1}^N (\mathsf C d_{0,N})(Z_i),
\]
since $\mathsf C d_{0,N}=d_{0,N}-Pd_{0,N}$. This proves \eqref{eq:first-expansion}.
\end{proof}

\begin{proof}[Proof of Corollary~\ref{cor:first-clt}]\label{app:proof-first-clt}
Proposition~\ref{prop:first-expansion} gives
\begin{equation}\label{eq:first-clt-decomp}
  \frac{\sqrt N(\That-\Ttar)}{\sigma_N}
  =\frac1{\sqrt N\sigma_N}\sum_{i=1}^N(\mathsf C d_{0,N})(Z_i)
  +O_p\{(\sigma_N\sqrt N)^{-1}\}.
\end{equation}
The remainder in \eqref{eq:first-clt-decomp} is $o_p(1)$ by $\sigma_N\sqrt N\to\infty$.

Define
\[
  X_{N,i}=\frac{(\mathsf C d_{0,N})(Z_i)}{\sqrt N\sigma_N},\qquad i=1,\ldots,N.
\]
Within each row, $X_{N,1},\ldots,X_{N,N}$ are independent and identically
distributed, with mean zero and total variance
\[
  \sum_{i=1}^N\Var(X_{N,i})
  =N\frac{P(\mathsf C d_{0,N})^2}{N\sigma_N^2}=1.
\]
Moreover, for every $\epsilon>0$,
\begin{align*}
  \sum_{i=1}^N \E\left[X_{N,i}^2\ind\{\abs{X_{N,i}}>\epsilon\}\right]
  &=N \E\left[
      \frac{\{(\mathsf C d_{0,N})(Z)\}^2}{N\sigma_N^2}
      \ind\{\abs{(\mathsf C d_{0,N})(Z)}>\epsilon\sqrt N\sigma_N\}
    \right]\\
  &=\frac1{\sigma_N^2}P\left[
      (\mathsf C d_{0,N})^2\ind\{\abs{\mathsf C d_{0,N}}>\epsilon\sqrt N\sigma_N\}
    \right]
    \to0
\end{align*}
by \eqref{eq:first-order-lindeberg}. The Lindeberg--Feller central limit theorem gives
\[
  \frac1{\sqrt N\sigma_N}\sum_{i=1}^N(\mathsf C d_{0,N})(Z_i)\rightsquigarrow N(0,1).
\]

Combining this convergence with the $o_p(1)$ remainder in \eqref{eq:first-clt-decomp} and applying Slutsky's theorem proves \eqref{eq:first-clt}.
\end{proof}

Wald inference for conditional risk differences was studied by
\citet{GoldsteinEtAl2016}. Here a ratio-consistent estimator of $\sigma_N$
gives the Wald interval in Corollary~\ref{cor:wald}. When $\sqrt N\sigma_N=O(1)$, the bound in
Proposition~\ref{prop:first-expansion} can be as large as the reference
fluctuation. Section~\ref{supp:affine-law} identifies the leading
retraining term in smooth models.

\section{CV limits from local training fluctuations}\label{supp:reductions}\label{sec-second-order}\label{app:second-order-proofs}

\subsection{Finite-dimensional loss profiles (Theorem 1)}\label{supp:local-map}\label{supp:finite-profile}

\begin{restatement}{Theorem~1}{Restated from the main paper}
For fixed $r$, $s$, $K$ and $\gamma_K$, let $\Xi_{j,N}\in\R^r$ be measurable with
respect to the fold-$j$ training sample and partition. Let $a_N>0$ be
deterministic, $h_N\to h$, and let $\Psi\in L_2(P;\R^r)$ and
$v\in L_2(P;\R^s)$ be centered. Let $b_\eta:\R^r\to\R^s$.
Suppose that
\[
 \max_j\left\|\Xi_{j,N}-h_N-\gamma_K\sum_{\ell\ne j}
 \Gva{\ell}\Psi\right\|=o_p(1)
\]
and
\[
 K^{-1/2}\sum_j\Gva{j}
 \{a_N^{-1}\mathsf C d_{j,N}-v^\top b_\eta(\Xi_{j,N})\}=o_p(1).
\]
Let $(U_j,H_j)$, $j=1,\ldots,K$, be independent and identically
distributed centered Gaussian vectors with covariance
$\Omega=\Var\{(v^\top,\Psi^\top)^\top\}$, and put
$\Xi_j=h+\gamma_K\sum_{\ell\ne j}H_\ell$.
Assume that $v(z)^\top b_\eta(u)$ has a representative jointly measurable
in $(u,z)$, and that $u\mapsto v^\top b_\eta(u)$ is continuous in
$L_2(P)$ at each $\Xi_j$ almost surely. Then
\[
 \frac{\sqrt N}{a_N}(\That-\Ttar)
 \rightsquigarrow\mathcal T_K
 =K^{-1/2}\sum_j U_j^\top b_\eta
 \left(h+\gamma_K\sum_{\ell\ne j}H_\ell\right).
\]
\end{restatement}

\begin{proof}[Proof of Theorem~1 of the main paper]\phantomsection\label{proof:transfer}
Use the notation of Section~3.1 of the main paper. Write
$\Gva{j}f=\sqrt{n_N}(\Pva{j}-P)f$ for the validation fluctuation and
$\mathcal F_{j,N}^{\mathrm{tr}}$ for the sigma-field generated by the
partition and the fold-$j$ training observations.
Let $\mathcal V$ be the span in $L_2^0(P)$ of the coordinates of
$v$ and $\Psi$. If its dimension $d$ is positive, choose an orthonormal
basis $e_1,\ldots,e_d$, and write $e=(e_1,\ldots,e_d)^\top$.
There are deterministic matrices $B$ and $D$ for which $v=Be$ and
$\Psi=De$ in $L_2(P)$. Put
\[
 c(u)=B^\top b_\eta(u).
\]
The entries of $c(u)$ are the inner products of the local loss profile
$v^\top b_\eta(u)$ with the basis functions $e_k$. In particular, $c$
is measurable by joint measurability of the profile representative, and
\[
 \|c(u)-c(u')\|
 =\|v^\top b_\eta(u)-v^\top b_\eta(u')\|_2.
\]
Hence $c$ is continuous at each $\Xi_j$ almost surely. Changes in
$b_\eta(u)$ that leave $v^\top b_\eta(u)$ unchanged also leave $c(u)$
unchanged.

For a fixed balanced partition, or conditional on an independently
generated balanced partition, the validation samples are independent.
Their joint law does not depend on the partition, so the joint central
limit theorem gives
\[
 (\Gva{j}e)_{j=1}^K\rightsquigarrow (\zeta_j)_{j=1}^K,
 \qquad \zeta_1,\ldots,\zeta_K\ \text{i.i.d. }N(0,I_d).
\]
Since $\Gva{j}\Psi=D\Gva{j}e$, the training-coordinate approximation
and $h_N\to h$ imply jointly over all folds that
\[
 \bigl(\Gva{j}e,\Xi_{j,N}\bigr)_{j=1}^K
 \rightsquigarrow
 \left(\zeta_j,\ h+\gamma_K\sum_{\ell\ne j}D\zeta_\ell\right)_{j=1}^K.
\]
To evaluate the $L_2(P)$ representation on the validation observations,
let $r(z,u)=v(z)^\top b_\eta(u)-e(z)^\top c(u)$, using the jointly
measurable profile representative. For each $u$, $P r(\cdot,u)^2=0$.
Since $\Xi_{j,N}$ is $\mathcal F_{j,N}^{\mathrm{tr}}$-measurable,
training--validation independence gives
\[
 E\left[\sum_{i\in\Iva{j}}
   \ind\{r(Z_i,\Xi_{j,N})\ne0\}
   \,\middle|\,\mathcal F_{j,N}^{\mathrm{tr}}\right]
 =n_N P\{r(\cdot,\Xi_{j,N})\ne0\}=0.
\]
Also $P r(\cdot,\Xi_{j,N})=0$. Consequently,
\[
 \Gva{j}\{v^\top b_\eta(\Xi_{j,N})\}
 =(\Gva{j}e)^\top c(\Xi_{j,N})
 \quad\text{almost surely}.
\]
The loss-profile approximation and the CV error identity in Section~2.1
of the main paper therefore give
\[
 \frac{\sqrt N}{a_N}(\That-\Ttar)
 =\frac1{\sqrt K}\sum_{j=1}^K
   (\Gva{j}e)^\top c(\Xi_{j,N})+o_p(1).
\]
The continuous mapping theorem, using the almost-sure continuity of $c$
at the limiting coordinates, yields the limit
\[
 \frac1{\sqrt K}\sum_{j=1}^K
 \zeta_j^\top c\!\left(h+\gamma_K\sum_{\ell\ne j}D\zeta_\ell\right).
\]
Set $U_j=B\zeta_j$ and $H_j=D\zeta_j$. These are independent copies of
centered jointly Gaussian vectors with covariance
$\Omega=\Var\{(v^\top,\Psi^\top)^\top\}$, and the displayed limit is
\[
 \frac1{\sqrt K}\sum_{j=1}^K
 U_j^\top b_\eta\!\left(h+\gamma_K\sum_{\ell\ne j}H_\ell\right).
\]
The argument allows singular $\Omega$ and imposes no moment condition on
$b_\eta(\Xi_j)$. If $d=0$, then $v$ and $\Psi$ vanish in $L_2(P)$;
the profile contribution and the limiting Gaussian vectors are zero,
and the same conclusion follows directly from the loss-profile
approximation.
\end{proof}

A sufficient condition for the loss-profile approximation is the existence
of training-measurable constants $b_{j,N}$ such that
\begin{equation}\label{eq:u-l2}
\max_j\|a_N^{-1}d_{j,N}-b_{j,N}-v^\top b_\eta(\Xi_{j,N})\|_2=o_p(1).
\end{equation}
Indeed, for any training-measurable $e_{j,N}\in L_2(P)$, conditional on
the training sample and partition, its validation observations are
independent draws from $P$. Consequently, for $t,\eta>0$,
\begin{equation}\label{eq:u-chebyshev}
\Pr\{|\Gva{j}e_{j,N}|>t\}
\le\Pr\{\|e_{j,N}\|_2>\eta\}+\eta^2/t^2.
\end{equation}
Apply this bound to the error in \eqref{eq:u-l2}, use that empirical
centering annihilates $b_{j,N}$, and then send $\eta\downarrow0$.
Since $K$ is fixed, the required validation-average error is $o_p(1)$.

\medskip\noindent\phantomsection\label{supp:contrast-route}\emph{Loss profiles from coefficient differences.}\enspace%
The following result converts an approximation of the coefficient
difference into a loss profile at the same scale. Its differentiability
condition concerns the loss as a function of the coefficients.
\begin{sproposition}[Contrast-relative loss approximation]\label{prop:contrast-route}
\statementbody
Let the two training-measurable fits use a common loss $\ell(z;\beta)$ and
satisfy, for $r_N\to0$,
\[
\max_{a,j}\|\widehat\beta_{a,j,N}-\beta_0\|=O_p(r_N),\qquad
\max_j\|a_N^{-1}(\widehat\beta_{1,j,N}-\widehat\beta_{2,j,N})
-V(\Xi_{j,N})\|=o_p(1),
\]
where $\max_j\|V(\Xi_{j,N})\|=O_p(1)$. Suppose $\dotell_0\in L_2(P)$,
the fundamental theorem of calculus holds on the connecting segments
with probability tending to one, and there
$\|\nabla_\beta\ell(z;\beta)-\dotell_0(z)\|
\le H(z)\|\beta-\beta_0\|$, with $PH^2<\infty$.
Then \eqref{eq:u-l2} holds for $v=\dotell_0-P\dotell_0$ and
$b_\eta=V$, with
$b_{j,N}=(P\dotell_0)^\top V(\Xi_{j,N})$.
\end{sproposition}
\begin{proof}
Put $\Delta_{j,N}=\widehat\beta_{1,j,N}-\widehat\beta_{2,j,N}$,
$V_{j,N}=V(\Xi_{j,N})$, and
$\beta_{j,N}(t)=\widehat\beta_{2,j,N}+t\Delta_{j,N}$.
On the event in the hypotheses, the fundamental theorem of calculus gives
\[
\begin{split}
a_N^{-1}d_{j,N}(z)
&=\dotell_0(z)^\top a_N^{-1}\Delta_{j,N}+R_{j,N}(z),\\
R_{j,N}(z)
&=\int_0^1
 \{\nabla_\beta\ell(z;\beta_{j,N}(t))-\dotell_0(z)\}^\top
 a_N^{-1}\Delta_{j,N}\,dt.
\end{split}
\]
Convexity of the norm and the gradient bound imply
\[
\|R_{j,N}\|_2
\le\|H\|_2\|a_N^{-1}\Delta_{j,N}\|
 \max_{a=1,2}\|\widehat\beta_{a,j,N}-\beta_0\|.
\]
The coefficient assumption and tightness of $V_{j,N}$ give
$\max_j\|a_N^{-1}\Delta_{j,N}\|=O_p(1)$. Put
$\mathcal M(u)=v^\top b_\eta(u)$. Since
$b_{j,N}+\mathcal M(\Xi_{j,N})=\dotell_0^\top V_{j,N}$,
\[
\begin{split}
&\max_j\|a_N^{-1}d_{j,N}-b_{j,N}-\mathcal M(\Xi_{j,N})\|_2\\
&\quad\le\|\dotell_0\|_2
 \max_j\|a_N^{-1}\Delta_{j,N}-V_{j,N}\|
 +\max_j\|R_{j,N}\|_2
 =o_p(1)+O_p(r_N)=o_p(1).
\end{split}
\]
The complement of the calculus event has probability tending to zero,
so this probability bound holds unconditionally. The constant $b_{j,N}$
is training measurable, as required by \eqref{eq:u-l2}.
\end{proof}
For squared loss one may take $H(z)=2\|x\|^2$, so this sufficient
condition requires a fourth design moment. The nested OLS proof in
Section~\ref{app:proofs-nested} and the Lasso proofs in
Section~\ref{supp:lasso} instead control the quadratic remainder after
validation centering and use only the stated second design moment.

\subsection{Affine loss profiles and retraining effects (Corollary 1)}\label{supp:affine-law}\label{supp:retraining-expansion}\label{app:proofs-smooth-general}

For Corollary~1 of the main paper, we expand the parameter estimates to
identify the interaction between the validation gradient and the training
fluctuation. Together with the reference loss difference, this interaction
determines the limit at order $N^{-1}$.

The following conditions control the parameter and loss remainders
after validation centering.

\begin{assumption}[second-order one-step structure]
\label{ass:second-order-one-step}
There exists a measurable $\Psi_N:\mathcal Z\to\R^p$ with $P\Psi_N=0$ and
$P\norm{\Psi_N}^2=O(1)$ such that
\begin{equation}\label{eq:D-onestep}
  \widehat\vartheta_{j,N}-\vartheta_N^\star=\Ptr{j}\Psi_N+\rho_{j,N},
  \qquad j=1,\ldots,K,
\end{equation}
where
\begin{equation}\label{eq:D-prod}
  \frac1K\sum_{j=1}^K
  \abs{\{(\Pva{j}-P)c_{d,N}\}^\top\rho_{j,N}}=o_p(N^{-1}).
\end{equation}
In addition, the remainder in
Assumption~\ref{ass:validation-linearization} satisfies
\begin{equation}\label{eq:D-rem}
  \frac1K\sum_{j=1}^K
  \abs{(\Pva{j}-P)r_{j,N}}=o_p(N^{-1}).
\end{equation}
\end{assumption}

Condition~\eqref{eq:D-prod} bounds the product of the parameter remainder
$\rho_{j,N}$ and the validation gradient fluctuation.
Condition~\eqref{eq:D-rem} controls the centered loss remainder.
Both contributions are $o_p(N^{-1})$, leaving the product of
$\Ptr{j}\Psi_N$ and $(\Pva{j}-P)c_{d,N}$ at order $N^{-1}$.
The population means of the loss remainders are already included in
the retraining target $\Ttar$.

\begin{sproposition}[Retraining-interaction expansion]\label{prop:master}
Under Assumptions~\ref{ass:validation-linearization} and~\ref{ass:second-order-one-step},
\begin{equation}\label{eq:master-general}
  N(\That-\Ttar)
  =N(\Pn-P)d_{0,N}
  +\frac1{K-1}\sum_{j\ne \ell}\{\Gva{j}c_{d,N}\}^\top\Gva{\ell}\Psi_N+o_p(1).
\end{equation}
\end{sproposition}

\begin{proof}[Proof of Proposition~\ref{prop:master}]
By the decomposition \eqref{eq:first-decomp-proof},
\[
  \That-\Ttar=(\Pn-P)d_{0,N}
  +\frac1K\sum_{j=1}^K(\Pva{j}-P)(d_{j,N}-d_{0,N}).
\]
Let
\[
  S_N=\frac1K\sum_{j=1}^K(\Pva{j}-P)(d_{j,N}-d_{0,N})
\]
denote the second term. On the event $\mathcal E_N$ in \assref{validation-linearization},
which has probability tending to one, \eqref{eq:B-expansion} holds for every
fold. Therefore
\begin{align}
  S_N
  &=\frac1K\sum_{j=1}^K\{(\Pva{j}-P)c_{d,N}\}^\top(\widehat\vartheta_{j,N}-\vartheta_N^\star)
    +R_{r,N},\label{eq:master-step1}
\end{align}
where
\[
  R_{r,N}=\frac1K\sum_{j=1}^K(\Pva{j}-P)r_{j,N}=o_p(N^{-1})
\]
by the strengthened remainder condition \eqref{eq:D-rem}. Inserting the
one-step expansion \eqref{eq:D-onestep} gives, on the same event,
\begin{align}
  \frac1K\sum_{j=1}^K\{(\Pva{j}-P)c_{d,N}\}^\top(\widehat\vartheta_{j,N}-\vartheta_N^\star)
  &=\frac1K\sum_{j=1}^K\{(\Pva{j}-P)c_{d,N}\}^\top\Ptr{j}\Psi_N
    +R_{\rho,N},\label{eq:master-step2}
\end{align}
where
\[
  |R_{\rho,N}|
  \le \frac1K\sum_{j=1}^K
       \abs{\{(\Pva{j}-P)c_{d,N}\}^\top\rho_{j,N}}
  =o_p(N^{-1})
\]
by \eqref{eq:D-prod}. Combining \eqref{eq:master-step1} and \eqref{eq:master-step2} gives
\begin{equation}\label{eq:pre-complement}
  \That-\Ttar=(\Pn-P)d_{0,N}
  +\frac1K\sum_{j=1}^K\{(\Pva{j}-P)c_{d,N}\}^\top\Ptr{j}\Psi_N
  +o_p(N^{-1}).
\end{equation}
The complement $\mathcal E_N^c$ is immaterial in \eqref{eq:pre-complement}
because $P(\mathcal E_N^c)\to0$.

It remains to rewrite the training empirical average through the
complementary validation folds. Since $\Itr{j}=\cup_{\ell\ne j}\Iva{\ell}$ is
a disjoint union,
\begin{align}
  \Ptr{j}\Psi_N
  &=\frac{1}{N-n_N}\sum_{\ell\ne j}\sum_{i\in\Iva{\ell}}\Psi_N(Z_i)
    =\frac1{K-1}\sum_{\ell\ne j}\Pva{\ell}\Psi_N.\label{eq:training-complement}
\end{align}
\assref{second-order-one-step} gives $P\Psi_N=0$, so
$\Pva{\ell}\Psi_N=(\Pva{\ell}-P)\Psi_N$. Substituting
\eqref{eq:training-complement} into \eqref{eq:pre-complement},
\[
\begin{aligned}
  \That-\Ttar
  &=(\Pn-P)d_{0,N}\\
  &\quad+\frac1{K(K-1)}\sum_{j\ne\ell}
      \{(\Pva{j}-P)c_{d,N}\}^\top
      \{(\Pva{\ell}-P)\Psi_N\}
      +o_p(N^{-1}).
\end{aligned}
\]

Multiplying by $N$ and using
\[
\begin{aligned}
  &\{(\Pva{j}-P)c_{d,N}\}^\top
    \{(\Pva{\ell}-P)\Psi_N\}\\
  &\qquad=\frac KN\{\Gva{j}c_{d,N}\}^\top\Gva{\ell}\Psi_N
\end{aligned}
\]
gives \eqref{eq:master-general}.
\end{proof}

For the joint limit, write
\[
 q_N=\sqrt N\,\mathsf C d_{0,N},\qquad g_N=\mathsf C c_{d,N},\qquad
 F_N=(q_N,g_N^\top,\Psi_N^\top)^\top\in\R^{1+2p}.
\]
\begin{assumption}[joint covariance convergence and Lindeberg condition]
\label{ass:affine-covariance}
The functions $F_N$ belong to $L_2(P;\R^{1+2p})$ and satisfy
\begin{equation}\label{eq:affine-covariance-convergence}
 \Omega_N=P(F_NF_N^\top)\longrightarrow\Omega,
\end{equation}
where $\Omega$ is a finite nonnegative definite matrix, possibly singular.
For every $\epsilon>0$,
\begin{equation}\label{eq:affine-vector-lindeberg}
 P\left[\|F_N\|^2
   \ind\{\|F_N\|>\epsilon\sqrt{n_N}\}\right]\longrightarrow0.
\end{equation}
\end{assumption}

Let $(L_j,G_j^\top,H_j^\top)^\top$, $j=1,\ldots,K$, be independent
centered Gaussian vectors with covariance $\Omega$, and define
\begin{equation}\label{eq:TK}
 T_K(\Omega)=\frac1{\sqrt K}\sum_{j=1}^K L_j
   +\frac1{K-1}\sum_{j\ne\ell}G_j^\top H_\ell.
\end{equation}

\begin{restatement}{Corollary~1}{Restated from the main paper}
Suppose the one-step representation \eqref{eq:D-onestep} holds, with
$P\Psi_N=0$ and $P\|\Psi_N\|^2=O(1)$, and that the remainder in the
loss expansion satisfies
\[
 \frac1K\sum_j\left[
 \left|\{(\Pva{j}-P)c_{d,N}\}^\top\rho_{j,N}\right|
 +|(\Pva{j}-P)r_{j,N}|\right]=o_p(N^{-1}).
\]
Suppose also that $F_N\in L_2(P)$ and that
Assumption~\ref{ass:affine-covariance} holds. Then
\[
 N(\That-\Ttar)\rightsquigarrow
 T_K=K^{-1/2}\sum_j L_j+
 \underbrace{\frac1{K-1}\sum_{j\ne\ell}G_j^\top H_\ell}_{\mathcal Q_K}.
\]
\end{restatement}

\begin{proof}[Proof of Corollary~1 of the main paper]\phantomsection\label{proof:affine}
We first verify the bounds required by Proposition~\ref{prop:master}.
Covariance convergence and the influence-function moment condition give
\[
 \begin{aligned}
 E\|\sqrt N(\Pva{j}-P)c_{d,N}\|^2
 &=K P\|g_N\|^2=O(1),\\
 E\|\sqrt N\Ptr{j}\Psi_N\|^2
 &=\frac{N}{m_N}P\|\Psi_N\|^2=O(1).
 \end{aligned}
\]
Since $K$ is fixed, both maxima over $j$ are $O_p(1)$.
The one-step representation and the product remainder condition now yield
\[
 \frac1K\sum_j
 \left|\{(\Pva{j}-P)c_{d,N}\}^\top
       (\widehat\vartheta_{j,N}-\vartheta_N^\star)\right|
 =O_p(N^{-1})+o_p(N^{-1}).
\]
The corollary's remainder condition also gives \eqref{eq:D-rem}.
Thus Assumptions~\ref{ass:validation-linearization} and
\ref{ass:second-order-one-step} hold.

Since $PF_N=0$,
\[
 \Gva{j}F_N=n_N^{-1/2}\sum_{i\in\Iva{j}}F_N(Z_i).
\]
For a fixed nonzero $t\in\R^{1+2p}$,
$P(t^\top F_N)^2\to t^\top\Omega t$. Moreover,
\[
\begin{split}
 &P\left[(t^\top F_N)^2
       \ind\{|t^\top F_N|>\epsilon\sqrt{n_N}\}\right]\\
 &\qquad\le\|t\|^2P\left[\|F_N\|^2
       \ind\{\|F_N\|>\epsilon\sqrt{n_N}/\|t\|\}\right]\to0.
\end{split}
\]
If $t^\top\Omega t>0$, the Lindeberg--Feller theorem, as stated in
Theorem~3.4.10 of \citet{Durrett2019}, gives
$\Gva{j}(t^\top F_N)\rightsquigarrow N(0,t^\top\Omega t)$.
If $t^\top\Omega t=0$, then
$E|\Gva{j}(t^\top F_N)|^2=P(t^\top F_N)^2\to0$, so Chebyshev's
inequality gives the same limit. Cram\'er--Wold therefore yields
$\Gva{j}F_N\rightsquigarrow N(0,\Omega)$, including singular $\Omega$.
The validation folds are disjoint, so these vectors are independent
across folds and converge jointly:
\begin{equation}\label{eq:joint-fold-clt}
 \bigl(\Gva{j}q_N,\Gva{j}g_N,\Gva{j}\Psi_N\bigr)_{j=1}^K
 \rightsquigarrow(L_j,G_j,H_j)_{j=1}^K.
\end{equation}
For a random split independent of the observations, the same argument
applies conditionally on the split.

The empirical component has the exact normalization
\begin{equation}\label{eq:empirical-term-q}
 N(\Pn-P)d_{0,N}=K^{-1/2}\sum_j\Gva{j}q_N.
\end{equation}
Since empirical processes annihilate constants,
$\Gva{j}c_{d,N}=\Gva{j}g_N$. Proposition~\ref{prop:master} therefore gives
\[
\begin{split}
 N(\That-\Ttar)
 &=\frac1{\sqrt K}\sum_j\Gva{j}q_N\\
 &\quad+\frac1{K-1}\sum_{j\ne\ell}
       (\Gva{j}g_N)^\top\Gva{\ell}\Psi_N+o_p(1).
\end{split}
\]
The right-hand side is a continuous polynomial of the joint fold
averages, up to $o_p(1)$. By \eqref{eq:joint-fold-clt}, the continuous
mapping theorem and Slutsky's lemma give
\begin{equation}\label{eq:affine-covariance-law}
 N(\That-\Ttar)\rightsquigarrow T_K(\Omega).
\end{equation}
\end{proof}

The reference loss difference enters through $L_j$, whose variance
satisfies $N\sigma_N^2\to\Omega_{LL}<\infty$ by
\eqref{eq:affine-covariance-convergence}. The interaction pairs each
validation gradient with the training contribution from another fold.
The within-fold covariance of $(L_j,G_j,H_j)$ can make the final
linear and quadratic terms dependent.

The following stronger condition gives a convenient way to verify
Assumption~\ref{ass:affine-covariance} in the smooth examples.
\begin{assumption}[sufficient $L_2$ convergence of the observation functions]
\label{ass:local-object-convergence}
Let $\Psi_N$ be the one-step function in
\assref{second-order-one-step}. There exist deterministic
$q\in L_2(P)$, $c_d\in L_2(P;\R^p)$, and
$\Psi\in L_2(P;\R^p)$ such that
\[
  \norm{\sqrt N \mathsf C d_{0,N}-q}_{L_2(P)}
  +\norm{c_{d,N}-c_d}_{L_2(P)}
  +\norm{\Psi_N-\Psi}_{L_2(P)}\to0.
\]
The functions $q$ and $\Psi$ are centered, and $q$ may be identically zero.
\end{assumption}

\begin{scorollary}[Affine law under $L_2$ convergence]\label{thm:unified}
Assumption~\ref{ass:local-object-convergence} implies
Assumption~\ref{ass:affine-covariance}, with
\[
 \Omega=\Var\{(q,(\mathsf C c_d)^\top,\Psi^\top)^\top\}.
\]
Under Assumptions~\ref{ass:validation-linearization} and
\ref{ass:second-order-one-step}, it therefore gives
\begin{equation}\label{eq:unified-limit}
 N(\That-\Ttar)\rightsquigarrow
 T_K(q,c_d,\Psi):=T_K(\Omega).
\end{equation}
\end{scorollary}

For example, at the critical scale, reference predictions $a/\sqrt N$
and zero in the squared-loss setting of Section~3.1 of the main
paper give $d_{0,N}(z)=-2az/\sqrt N+a^2/N$, so $q_N(z)=q(z)=-2az$.

\begin{proof}[Proof of Corollary~\ref{thm:unified}]
Centering is a contraction in $L_2(P)$, so
Assumption~\ref{ass:local-object-convergence} gives
\[
 F_N\to F=(q,(\mathsf C c_d)^\top,\Psi^\top)^\top
 \quad\text{in }L_2(P).
\]
Lemma~\ref{lem:ui} yields covariance convergence to
$\Omega=P(FF^\top)$ and uniform integrability of
$\{\|F_N\|^2\}$. Since $n_N\to\infty$, uniform integrability implies
\eqref{eq:affine-vector-lindeberg}, so \eqref{eq:affine-covariance-law}
gives \eqref{eq:unified-limit}.
\end{proof}

\medskip\noindent\phantomsection\label{supp:interaction-tools}\emph{Variance of the retraining interaction.}\enspace%
The limiting covariance determines whether the retraining interaction
survives. For the Gaussian vectors in \eqref{eq:TK}, define
\[
 \mathcal Q_K=\frac1{K-1}\sum_{j\ne\ell}G_j^\top H_\ell,
 \qquad \kappa^2=\Var(\mathcal Q_K),
\]
where the covariance blocks of $\Omega$ are indexed by $L$, $G$ and $H$.
When the covariance is induced by the fixed functions in
Assumption~\ref{ass:local-object-convergence}, we also write
$\mathcal Q_K(c_d,\Psi)$ and $\kappa^2(c_d,\Psi)$.
Then $\Omega_{LL}=Pq^2$,
$\Omega_{GG}=P\{(\mathsf C c_d)(\mathsf C c_d)^\top\}$,
$\Omega_{HH}=P(\Psi\Psi^\top)$ and
$\Omega_{GH}=P\{(\mathsf C c_d)\Psi^\top\}$.
In either representation, $\Omega_{GH}^2$ denotes the matrix product
$\Omega_{GH}\Omega_{GH}$.

\begin{sproposition}[Closed-form interaction variance]
\label{prop:interaction-variance}
For every finite nonnegative definite $\Omega$, the interaction scale satisfies
\begin{equation}\label{eq:interaction-variance}
 \kappa^2=\frac{K}{K-1}
 \left\{\tr(\Omega_{GG}\Omega_{HH})+\tr(\Omega_{GH}^2)\right\}.
\end{equation}
Moreover, $\mathcal Q_K$ is uncorrelated with the linear component
$K^{-1/2}\sum_{j=1}^KL_j$. Consequently,
\begin{equation}\label{eq:TK-variance}
 \Var\{T_K(\Omega)\}
 =\Omega_{LL}+\frac{K}{K-1}
 \left\{\tr(\Omega_{GG}\Omega_{HH})+\tr(\Omega_{GH}^2)\right\}.
\end{equation}
\end{sproposition}

Under Assumptions~\ref{ass:validation-linearization},
\ref{ass:second-order-one-step} and~\ref{ass:affine-covariance}, if
$\Omega_{LL}>0$, then
\[
 \frac{\sqrt N(\That-\Ttar)}{\sigma_N}
 \rightsquigarrow T_K(\Omega)/\sqrt{\Omega_{LL}}.
\]
This limit is non-Gaussian when $\kappa^2>0$ and reduces to $N(0,1)$ when
$\kappa^2=0$. If $\Omega_{LL}=0$, then
\[
 N(\That-\Ttar)\rightsquigarrow
 \begin{cases}
  \mathcal Q_K, & \kappa^2>0,\\
  0, & \kappa^2=0.
 \end{cases}
\]
Thus the variance of the reference loss difference may vanish while the retraining
interaction retains the $N^{-1}$ error scale. Double degeneracy occurs
when $\Omega_{LL}=\kappa^2=0$ and requires a model-specific refinement.

In a specified smooth model, Proposition~\ref{prop:interaction-variance}
also suggests an estimator of the interaction scale. Let $\widehat\Omega_N$
be a joint nonnegative definite covariance estimator whose $GG$, $HH$ and
$GH$ blocks consistently estimate those of $\Omega$. These blocks can be
formed from observable estimates of $c_{d,N}$ and $\Psi_N$.
The trace expression uses these blocks to estimate $\kappa^2$. Define
\begin{equation}\label{eq:kappa-plugin}
 \widehat\kappa_N^2=\frac{K}{K-1}
 \left\{
  \tr\{(\widehat\Omega_N)_{GG}(\widehat\Omega_N)_{HH}\}
  +\tr\{(\widehat\Omega_N)_{GH}^2\}
 \right\}.
\end{equation}
The Gaussian covariance calculation above gives
$\widehat\kappa_N^2\ge0$, and continuity of the trace expression gives
$\widehat\kappa_N^2\to_p\kappa^2$. To verify consistency of the covariance
blocks in a specified smooth model, one can use observable estimates
of $c_{d,N}$ and $\Psi_N$ together with the empirical $L_2$ criterion
in Proposition~\ref{prop:plugin-cov-criterion}.

\phantomsection
\label{app:proof-interaction-variance}
\begin{proof}[Proof of Proposition~\ref{prop:interaction-variance}]
For $j\ne\ell$, put $X_{j\ell}=G_j^\top H_\ell$. Because the foldwise
Gaussian vectors are centered and independent across folds,
$E X_{j\ell}=0$. For two ordered pairs $(j,\ell)$ and $(r,s)$, the
covariance of $X_{j\ell}$ and $X_{rs}$ is zero unless the pairs coincide or
are reverses of one another. Indeed, in every other case at least one fold
index occurs exactly once in the product. Expanding the two inner products
coordinatewise and conditioning on all other blocks leaves the mean of a
single centered Gaussian coordinate, which is zero.
For a coincident pair, independence across the
two folds gives
\[
  E(X_{j\ell}^2)
  =E\{G_j^\top H_\ell H_\ell^\top G_j\}
  =\tr(\Omega_{GG}\Omega_{HH}).
\]
For a reverse pair, writing $(\Omega_{GH})_{ab}=E(G_{j,a}H_{j,b})$ gives
\[
\begin{aligned}
  E(X_{j\ell}X_{\ell j})
  &=\sum_{a,b}
    E(G_{j,a}H_{j,b})E(H_{\ell,a}G_{\ell,b})\\
  &=\sum_{a,b}(\Omega_{GH})_{ab}(\Omega_{GH})_{ba}
    =\tr(\Omega_{GH}^2).
\end{aligned}
\]
There are $K(K-1)$ terms with identical ordered pairs and the same number of
terms with reversed pairs in the variance of $\sum_{j\ne\ell}X_{j\ell}$. Division
by $(K-1)^2$ proves \eqref{eq:interaction-variance}.

Let $\mathcal L_K=K^{-1/2}\sum_{r=1}^KL_r$. If $r\notin\{j,\ell\}$, independence
and centering give $E((L_r)X_{j\ell})=0$. If $r=j$, then
$E((L_j)X_{j\ell})=E((L_j)G_j)^\top EH_\ell=0$. If $r=\ell$, the analogous
factorization contains $EG_j=0$. Hence
$\Cov(\mathcal L_K,\mathcal Q_K)=0$. Finally,
$\Var(\mathcal L_K)=\Var(L_1)=\Omega_{LL}$. Combining these identities with
\eqref{eq:interaction-variance} proves \eqref{eq:TK-variance}.

We also justify the non-Gaussian and nonnegativity assertions following
the proposition, including singular covariance matrices. Stack all Gaussian
blocks into $W=V\xi$, where $\xi\sim N(0,I_d)$ and $VV^\top$ is the
covariance matrix of $W$. This representation also applies when $V$ is singular.
For deterministic $a$ and symmetric $A$, the linear and quadratic terms
then have the form
\[
 \mathcal L_K=a^\top\xi,\qquad
 \mathcal Q_K=\xi^\top A\xi,\qquad \tr(A)=E\mathcal Q_K=0.
\]
Diagonalizing $A$ and using independence of the resulting standard normal
coordinates gives
\[
 \kappa^2=\Var(\xi^\top A\xi)
          =2\sum_v\lambda_v(A)^2=2\|A\|_{\mathrm F}^2.
\]
Thus $\kappa^2=0$ implies $\mathcal Q_K=0$ almost surely, while
$\kappa^2>0$ implies $A\ne0$. Lemma~\ref{lem:nonlinear-gaussian} then
shows that $\mathcal L_K+\mathcal Q_K$ is non-Gaussian in the latter
case, regardless of dependence between its two components.
The same argument applied to Gaussian blocks with any given joint
nonnegative definite covariance matrix shows that the trace expression
in \eqref{eq:interaction-variance} is nonnegative. Applying this fact
pointwise to a joint covariance estimate proves the asserted
nonnegativity of \eqref{eq:kappa-plugin}.
\end{proof}

\medskip\noindent\phantomsection\emph{Sufficient conditions for smooth losses.}\enspace%
Proposition~\ref{prop:mest} verifies Assumptions~\ref{ass:validation-linearization}
and~\ref{ass:second-order-one-step} from a one-step estimator
expansion and moment bounds on the loss derivatives. The estimator
expansion must be established for the model under study.

\begin{sproposition}[Asymptotically linear estimation with smooth loss]\label{prop:mest}
\statementbody
Suppose there exist a measurable $\Psi_N:\mathcal Z\to\R^p$ and random
vectors $\eta_{j,N}\in\R^p$ such that, uniformly over $j$,
\[
  \widehat\vartheta_{j,N}-\vartheta_N^\star=\Ptr{j}\Psi_N+\eta_{j,N},
  \qquad
  P\Psi_N=0,
  \quad P\norm{\Psi_N}^2=O(1),
  \quad \max_j\norm{\eta_{j,N}}=o_p(N^{-1/2}).
\]
Suppose $d_N$ is differentiable at $\vartheta_N^\star$ and set
$c_{d,N}(z)=\nabla_\vartheta d_N(z;\vartheta_N^\star)$.
Assume $P\norm{c_{d,N}}^2=O(1)$ and that, with probability tending to one,
Taylor's formula with integral remainder holds along the line segment
joining $\vartheta_N^\star$ and $\widehat\vartheta_{j,N}$, for every $j$,
$P$-almost surely and at the validation observations in $\Iva{j}$:
\[
\begin{aligned}
  d_N(z;\widehat\vartheta_{j,N})-d_N(z;\vartheta_N^\star)
  &=c_{d,N}(z)^\top(\widehat\vartheta_{j,N}-\vartheta_N^\star)
    +\frac12(\widehat\vartheta_{j,N}-\vartheta_N^\star)^\top\overline H_{j,N}(z)(\widehat\vartheta_{j,N}-\vartheta_N^\star),\\
  \overline H_{j,N}(z)
  &=2\int_0^1(1-t)\nabla_\vartheta^2d_N
    \{z;\vartheta_N^\star+t(\widehat\vartheta_{j,N}-\vartheta_N^\star)\}\,dt .
\end{aligned}
\]
Assume that $\overline H_{j,N}$ has a jointly measurable version that is
measurable with respect to the fold-$j$ training sample and, with $P$
integrating over $z$ only, satisfies
\[
  \max_j P\norm{\overline H_{j,N}}_{\mathrm F}^2=O_p(1).
\]
Then Assumptions~\ref{ass:validation-linearization} and~\ref{ass:second-order-one-step} hold.
\end{sproposition}

The Hessian bound is imposed along the random segments joining
$\vartheta_N^\star$ to the foldwise estimates. Conditional on the training
sample, each segment is fixed, so the bound controls its validation
average directly. The squared-loss proofs in Section~\ref{supp:lasso}
use the exact loss identity to obtain the centered approximation under
weaker moment conditions.

\begin{proof}[Proof of Proposition~\ref{prop:mest}]
Because $P\Psi_N=0$,
$P\|\Psi_N\|^2=O(1)$, and $K$ is fixed,
Chebyshev's inequality gives
\[
  \max_j\|\Ptr{j}\Psi_N\|=O_p(N^{-1/2}),
  \qquad
  \max_j\|\widehat\vartheta_{j,N}-\vartheta_N^\star\|=O_p(N^{-1/2}).
\]
Take $\rho_{j,N}=\eta_{j,N}$ in \eqref{eq:D-onestep}. To verify
\eqref{eq:D-prod}, use the gradient moment bound. Since $P\norm{c_{d,N}}^2=O(1)$ and $K$ is fixed,
Chebyshev's inequality gives
\[
  \max_j\norm{(\Pva{j}-P)c_{d,N}}=O_p(N^{-1/2}).
\]
Therefore
\[
  \frac1K\sum_{j=1}^K
  \abs{\{(\Pva{j}-P)c_{d,N}\}^\top\rho_{j,N}}
  \le
  \max_j\norm{(\Pva{j}-P)c_{d,N}}\max_j\norm{\rho_{j,N}}
  =o_p(N^{-1}),
\]
which is \eqref{eq:D-prod}.

On the event where these fold-specific Taylor formulas hold,
\eqref{eq:B-expansion} holds with
\[
  r_{j,N}(z)
  =
  \frac12(\widehat\vartheta_{j,N}-\vartheta_N^\star)^\top
  \overline H_{j,N}(z)(\widehat\vartheta_{j,N}-\vartheta_N^\star).
\]
The linear product condition in \assref{validation-linearization} follows from
\[
\begin{aligned}
  &\frac1K\sum_{j=1}^K
  \abs{\{(\Pva{j}-P)c_{d,N}\}^\top(\widehat\vartheta_{j,N}-\vartheta_N^\star)}\\
  &\quad\le
  \max_j\norm{(\Pva{j}-P)c_{d,N}}\max_j\norm{\widehat\vartheta_{j,N}-\vartheta_N^\star}
  =O_p(N^{-1}).
\end{aligned}
\]

Conditional on $\mathcal F_{j,N}^{\mathrm{tr}}$, $\overline H_{j,N}$ is a fixed
matrix-valued function of $z$, and the validation observations are
independent with law $P$. Therefore
\[
\begin{aligned}
  \E\left[
    \norm{(\Pva{j}-P)\overline H_{j,N}}_{\mathrm F}^2
    \,\middle|\,\mathcal F_{j,N}^{\mathrm{tr}}
  \right]=
  \frac1{n_N}
  P\norm{\overline H_{j,N}-P\overline H_{j,N}}_{\mathrm F}^2
  \le
  \frac1{n_N}P\norm{\overline H_{j,N}}_{\mathrm F}^2 .
\end{aligned}
\]
Set
\[
  A_N=\max_j P\norm{\overline H_{j,N}}_{\mathrm F}^2=O_p(1).
\]
For any $\epsilon>0$, choose $C<\infty$ so that
$\Pr(A_N>C)<\epsilon/2$ for all sufficiently large $N$. Because
$P\norm{\overline H_{j,N}}_{\mathrm F}^2$ is
$\mathcal F_{j,N}^{\mathrm{tr}}$-measurable, conditional Markov's inequality,
$\norm{B}_{\mathrm{op}}\le\norm{B}_{\mathrm F}$, and a union bound give,
for any $M>0$,
\begin{align*}
  &\Pr\left\{
    \max_j\norm{(\Pva{j}-P)\overline H_{j,N}}_{\mathrm{op}}
    >M n_N^{-1/2}
  \right\}\\
  &\qquad\le
  \Pr(A_N>C)
  +\sum_{j=1}^K
  \Pr\left\{
    \norm{(\Pva{j}-P)\overline H_{j,N}}_{\mathrm F}
      >M n_N^{-1/2},\ P\norm{\overline H_{j,N}}_{\mathrm F}^2\le C
  \right\}\\
  &\qquad\le \Pr(A_N>C)+\frac{KC}{M^2}.
\end{align*}
Choosing $C$ and then $M$, and using $n_N=N/K$ with fixed $K$, yields
\[
  \max_j
  \norm{(\Pva{j}-P)\overline H_{j,N}}_{\mathrm{op}}
  =O_p(N^{-1/2}).
\]
Consequently,
\begin{align*}
  \frac1K\sum_{j=1}^K\abs{(\Pva{j}-P)r_{j,N}}
  &\le
  \frac12\max_j\norm{\widehat\vartheta_{j,N}-\vartheta_N^\star}^2
  \max_j\norm{(\Pva{j}-P)\overline H_{j,N}}_{\mathrm{op}}\\
  &=O_p(N^{-1})O_p(N^{-1/2})
  =O_p(N^{-3/2})
  =o_p(N^{-1}).
\end{align*}
This proves both the $O_p(N^{-1})$ first-order remainder condition
\eqref{eq:B-rem} and the strengthened second-order condition
\eqref{eq:D-rem}. Hence Assumptions~\ref{ass:validation-linearization} and~\ref{ass:second-order-one-step} are
satisfied.
\end{proof}

\medskip\noindent\phantomsection\label{app:auxiliary-results}\label{app:aux-gaussian}\emph{Gaussian quadratic forms and covariance convergence.}\enspace%
Standard central limit, continuous mapping, Cram\'er--Wold and Slutsky
results are invoked directly from \citet{vdV1998}.

\begin{slemma}[Nonlinear Gaussian polynomial]\label{lem:nonlinear-gaussian}
Let $\xi\sim N(0,I_d)$, $b\in\R$, $a\in\R^d$, and let $A$ be a symmetric
$d\times d$ matrix. If $A\ne0$, then
\[
  b+a^\top\xi+\xi^\top A\xi
\]
is not Gaussian.
\end{slemma}

\begin{proof}[Proof of Lemma~\ref{lem:nonlinear-gaussian}]
Diagonalize $A=U^\top\Lambda U$ and replace $\xi$ by $U\xi$. Then the
variable has the same form
\[
  b+\sum_{r=1}^d a_r\xi_r+\sum_{r=1}^d\lambda_r\xi_r^2
\]
with at least one $\lambda_r\ne0$ (rename the rotated linear coefficients
as $a_r$). For $|t|<(2\max_r|\lambda_r|)^{-1}$, completing the square gives
\[
\begin{split}
E\exp\{t(a_r\xi_r+\lambda_r\xi_r^2)\}
&=\frac1{\sqrt{2\pi}}\int_{\R}
 \exp\{-\tfrac12(1-2t\lambda_r)x^2+ta_rx\}\,dx\\
&=(1-2t\lambda_r)^{-1/2}
 \exp\left\{\frac{t^2a_r^2}{2(1-2t\lambda_r)}\right\}.
\end{split}
\]
Independence of the coordinates gives the cumulant generating function
\[
  bt-\frac12\sum_{r=1}^d\log(1-2t\lambda_r)
  +\frac12\sum_{r=1}^d\frac{t^2a_r^2}{1-2t\lambda_r}.
\]
The coefficient of $t^4$ is
$2\sum_r\lambda_r^4+2\sum_ra_r^2\lambda_r^2$ by the power-series
expansions of $-\log(1-x)$ and $(1-x)^{-1}$. Its fourth derivative at zero,
the fourth cumulant, is therefore
\[
  48\sum_{r=1}^d\lambda_r^4
  +48\sum_{r=1}^d a_r^2\lambda_r^2>0 .
\]
A Gaussian random variable has fourth cumulant equal to zero, so the
displayed polynomial cannot be Gaussian.
\end{proof}

\begin{slemma}[Uniform integrability from $L_2$ convergence]\label{lem:ui}
If $\phi_N\to\phi$ in $L_2(P;\R^d)$, then both
$\{\norm{\phi_N}^2:N\ge1\}$ and
$\{\norm{\phi_N-P\phi_N}^2:N\ge1\}$ are uniformly integrable, and
\[
  \Var\{\phi_N(Z)\}\to\Var\{\phi(Z)\}.
\]
\end{slemma}

\begin{proof}[Proof of Lemma~\ref{lem:ui}]
The $L_2$ convergence gives $\sup_N P\norm{\phi_N}^2<\infty$. Moreover,
\[
  P\abs{\norm{\phi_N}^2-\norm{\phi}^2}
  \le
  \norm{\phi_N-\phi}_{L_2(P)}
  \{\norm{\phi_N}_{L_2(P)}+\norm{\phi}_{L_2(P)}\}
  \to0.
\]
Thus $\norm{\phi_N}^2\to\norm{\phi}^2$ in $L_1(P)$. An $L_1$-convergent
sequence is uniformly integrable, so $\{\norm{\phi_N}^2:N\ge1\}$ is
uniformly integrable.

The centered sequence is controlled by
\[
  \norm{\phi_N-P\phi_N}^2
  \le 2\norm{\phi_N}^2+2\norm{P\phi_N}^2.
\]
The constants $\norm{P\phi_N}^2$ are bounded because
\[
  \norm{P\phi_N}\le\norm{\phi_N}_{L_2(P)},
  \qquad
  \sup_N\norm{\phi_N}_{L_2(P)}<\infty .
\]
Hence
$\{\norm{\phi_N-P\phi_N}^2:N\ge1\}$ is uniformly integrable as well.

Finally, Cauchy--Schwarz and $\|uv^\top\|_{\mathrm F}=\|u\|\|v\|$
give the explicit moment bounds
\[
\begin{split}
 \|P\phi_N-P\phi\|&\le\|\phi_N-\phi\|_{L_2(P)}\to0,\\
 \|P(\phi_N\phi_N^\top-\phi\phi^\top)\|_{\mathrm F}
 &\le\|\phi_N-\phi\|_{L_2(P)}
       \{\|\phi_N\|_{L_2(P)}+\|\phi\|_{L_2(P)}\}\to0.
\end{split}
\]
Therefore
\[
  \Var\{\phi_N(Z)\}
  =P(\phi_N\phi_N^\top)-(P\phi_N)(P\phi_N)^\top
  \to P(\phi\phi^\top)-(P\phi)(P\phi)^\top
  =\Var\{\phi(Z)\}.
\]
\end{proof}

\section{CV limits for OLS and ridge comparisons}\label{supp:examples}

\subsection{Nested OLS models}\label{subsec-nested-null}\label{app:proofs-nested}

We prove the nested OLS limit of Section~4.1 of the main paper under
second moments of the regressors. Centering the quadratic loss remainder
on each validation fold makes its contribution negligible at order $N^{-1}$.

\begin{sproposition}[Nondegenerate nested-null interaction]
\label{prop:nested-null}
Under the nested null with $E(X\varepsilon)=0$ and $E(WV^\top)=0$, suppose that
\begin{equation}\label{eq:nested-null-primitives}
  \begin{gathered}
    \Sigma_W=E(WW^\top)\succ0,
    \qquad
    \Sigma_V=E(VV^\top)\succ0,\\
    E\norm{X}^2<\infty,
    \qquad
    E\bigl[\varepsilon^2\{1+\norm{X}^2\}\bigr]<\infty.
  \end{gathered}
\end{equation}
Define $\Omega_V=E(\varepsilon^2VV^\top)$. Then
Assumptions~\ref{ass:validation-linearization}, \ref{ass:second-order-one-step}, and~\ref{ass:local-object-convergence} hold with
\[
  \beta_N^\star=\beta^\star=(\gamma_0^\top,0^\top)^\top,
  \qquad
  \gamma_N^\star=\gamma^\star=\gamma_0,
  \qquad
  d_{0,N}=\mathsf C d_{0,N}=q=0.
\]
Let $U_1,\ldots,U_K$ be independent centered Gaussian vectors with
covariance $\Omega_V$. Then
\begin{equation}\label{eq:nested-null-limit}
  N(\That-\Ttar)
  \rightsquigarrow
  \mathcal Q_K^{\rm nest}
  :=-\frac{2}{K-1}\sum_{j\ne\ell}
  U_j^\top\Sigma_V^{-1}U_\ell .
\end{equation}
Moreover,
\[
 \Var(\mathcal Q_K^{\rm nest})
 =\frac{8K}{K-1}\operatorname{tr}\{(\Sigma_V^{-1}\Omega_V)^2\}.
\]
Consequently, if $\Omega_V\ne0$, or equivalently
$E(\varepsilon^2\|V\|^2)>0$, the limit in
\eqref{eq:nested-null-limit} is a nondegenerate, non-Gaussian pure
quadratic law.
\end{sproposition}

The local loss profile in Section~\ref{supp:local-map} is obtained with
$a_N=N^{-1/2}$, $\Xi_{j,N}=\sqrt N\Ptr{j}\Psi_N$,
$\gamma_K=\sqrt K/(K-1)$ and
$\mathcal M(u)=(\mathsf C c_d)^\top u$, with $q=0$.

\begin{proof}[Proof of Proposition~\ref{prop:nested-null}]\phantomsection\label{proof:nested}
Write
$\Sigma_X=E(XX^\top)=\operatorname{diag}(\Sigma_W,\Sigma_V)$, where the
block-diagonal form follows from $E(WV^\top)=0$. By
$E(X\varepsilon)=0$, the population coefficients
of the full and reduced regressions are, respectively,
$\beta^\star=(\gamma_0^\top,0^\top)^\top$ and
$\gamma^\star=\gamma_0$. Both population residuals equal $\varepsilon$.
Consequently, $d_{0,N}=0$ pointwise and hence $\mathsf C d_{0,N}=q=0$.

At the population coefficients, the gradient of the loss difference and
the joint influence function of the two OLS estimators are
\begin{align}
  c_d(Z)
  &=\{-2W\varepsilon,-2V\varepsilon,2W\varepsilon\}^\top,
  \label{eq:nested-null-gradient}\\
  \Psi(Z)
  &=\{(\Sigma_W^{-1}W\varepsilon)^\top,
       (\Sigma_V^{-1}V\varepsilon)^\top,
       (\Sigma_W^{-1}W\varepsilon)^\top\}^\top.
  \label{eq:nested-null-influence}
\end{align}
For each fold, let
$\widehat\Sigma_{X,j}=\Ptr{j}(XX^\top)$ and
$\widehat\Sigma_{W,j}=\Ptr{j}(WW^\top)$. On the event that these matrices
are nonsingular, the exact normal equations give
\begin{align*}
  \widehat\beta_{j,N}-\beta^\star
  &=\widehat\Sigma_{X,j}^{-1}\Ptr{j}(X\varepsilon),\\
  \widehat\gamma_{j,N}-\gamma_0
  &=\widehat\Sigma_{W,j}^{-1}\Ptr{j}(W\varepsilon).
\end{align*}
By the weak law of large numbers, and because the dimension and $K$ are
fixed,
\[
  \max_j\|\widehat\Sigma_{X,j}-\Sigma_X\|
  +\max_j\|\widehat\Sigma_{W,j}-\Sigma_W\|=o_p(1).
\]
The weighted second-moment condition and Chebyshev's inequality give
\[
  \max_j\|\Ptr{j}(X\varepsilon)\|
  +\max_j\|\Ptr{j}(W\varepsilon)\|=O_p(N^{-1/2}).
\]
Put
$\eta=\frac12\min\{\lambda_{\min}(\Sigma_X),\lambda_{\min}(\Sigma_W)\}>0$.
The convergence of the Gram matrices implies
\[
 P\left[
  \min_j\min\{\lambda_{\min}(\widehat\Sigma_{X,j}),
              \lambda_{\min}(\widehat\Sigma_{W,j})\}\ge\eta
 \right]\to1.
\]
On this event their inverses are bounded by $\eta^{-1}$. The identity
\[
  \widehat\Sigma^{-1}-\Sigma^{-1}
  =\widehat\Sigma^{-1}(\Sigma-\widehat\Sigma)\Sigma^{-1}
\]
and the two preceding rates yield
\begin{equation}\label{eq:nested-null-onestep}
  \max_{1\le j\le K}
  \left\|\widehat\vartheta_{j,N}-\vartheta^\star
  -\Ptr{j}\Psi\right\|=o_p(N^{-1/2}).
\end{equation}
Moreover, $P\Psi=0$, and the moment condition gives
$P\|\Psi\|^2+P\|c_d\|^2<\infty$.

Let
\[
  \rho_{j,N}
  =\widehat\vartheta_{j,N}-\vartheta^\star-\Ptr{j}\Psi.
\]
Since $K$ is fixed, Chebyshev's inequality and
\eqref{eq:nested-null-onestep} give
\[
  \max_j\norm{\widehat\vartheta_{j,N}-\vartheta^\star}=O_p(N^{-1/2}),
  \qquad
  \max_j\norm{(\Pva{j}-P)c_d}=O_p(N^{-1/2}).
\]
Consequently,
\begin{align*}
  \frac1K\sum_{j=1}^K
  \abs{\{(\Pva{j}-P)c_d\}^\top(\widehat\vartheta_{j,N}-\vartheta^\star)}
  &\le
  \max_j\norm{(\Pva{j}-P)c_d}
  \max_j\norm{\widehat\vartheta_{j,N}-\vartheta^\star}
  =O_p(N^{-1}),\\
  \frac1K\sum_{j=1}^K
  \abs{\{(\Pva{j}-P)c_d\}^\top\rho_{j,N}}
  &\le
  \max_j\norm{(\Pva{j}-P)c_d}
  \max_j\norm{\rho_{j,N}}
  =o_p(N^{-1}).
\end{align*}
These bounds verify the linear product conditions in
Assumptions~\ref{ass:validation-linearization} and~\ref{ass:second-order-one-step}.

The loss is twice differentiable on $\R^{2p_0+p_1}$, with Hessian
\[
  \mathcal H(Z):=\nabla_\vartheta^2d(Z;\vartheta)
  =2\operatorname{diag}(XX^\top,-WW^\top),
\]
independently of $\vartheta$. The moment condition implies
$P\norm{\mathcal H}_{\mathrm F}<\infty$, so the weak law of large numbers
and fixed $K$ give
\[
  \max_j\norm{(\Pva{j}-P)\mathcal H}_{\mathrm{op}}=o_p(1).
\]
The exact quadratic expansion holds globally with
\[
  r_{j,N}(z)=\frac12(\widehat\vartheta_{j,N}-\vartheta^\star)^\top
  \mathcal H(z)(\widehat\vartheta_{j,N}-\vartheta^\star).
\]
Therefore
\[
  \frac1K\sum_{j=1}^K\abs{(\Pva{j}-P)r_{j,N}}
  \le
  \frac12\max_j\norm{\widehat\vartheta_{j,N}-\vartheta^\star}^2
  \max_j\norm{(\Pva{j}-P)\mathcal H}_{\mathrm{op}}
  =o_p(N^{-1}).
\]
Thus the centered remainder satisfies both
Assumptions~\ref{ass:validation-linearization} and~\ref{ass:second-order-one-step}.
The functions in
\eqref{eq:nested-null-gradient}--\eqref{eq:nested-null-influence} are fixed
and square integrable, and $\mathsf C d_{0,N}=0$. Hence
\assref{local-object-convergence} holds with $(q,c_d,\Psi)=(0,c_d,\Psi)$.

To evaluate the limit, let
$(C_j,U_j)$, $j=1,\ldots,K$, be independent across $j$, with each pair
centered Gaussian and having the covariance of
$(W\varepsilon,V\varepsilon)$. The corresponding gradient and influence
blocks in Corollary~\ref{thm:unified} are
\[
  G_j=\begin{pmatrix}-2C_j\\-2U_j\\2C_j\end{pmatrix},
  \qquad
  H_j=\begin{pmatrix}
    \Sigma_W^{-1}C_j\\
    \Sigma_V^{-1}U_j\\
    \Sigma_W^{-1}C_j
  \end{pmatrix}.
\]
For $j\ne\ell$, the terms involving the common regressors cancel,
\[
  G_j^\top H_\ell
  =-2C_j^\top\Sigma_W^{-1}C_\ell
   -2U_j^\top\Sigma_V^{-1}U_\ell
   +2C_j^\top\Sigma_W^{-1}C_\ell
  =-2U_j^\top\Sigma_V^{-1}U_\ell.
\]
Because the linear block is zero, Corollary~\ref{thm:unified} gives
\eqref{eq:nested-null-limit}.

For its variance, put $A=\Sigma_V^{-1}$. Symmetry of $A$ gives
\[
  \mathcal Q_K^{\rm nest}
  =-\frac{4}{K-1}\sum_{j<\ell}
    U_j^\top A U_\ell .
\]
For $j\ne\ell$, independence and centering yield
\[
  E(U_j^\top A U_\ell)=0,
  \qquad
  E\{(U_j^\top A U_\ell)^2\}
  =\operatorname{tr}(A\Omega_VA\Omega_V).
\]
Write $B_{j\ell}=U_j^\top A U_\ell$. Products for disjoint unordered
pairs have mean zero by independence. If the pairs share one index,
relabeling gives distinct $j,\ell,r$, and
\[
 E(B_{j\ell}B_{jr}\mid U_j)
 =U_j^\top A\,E(U_\ell)E(U_r)^\top A U_j=0.
\]
Thus all distinct unordered-pair terms are uncorrelated, and
\[
 \Var(\mathcal Q_K^{\rm nest})
 =\frac{16}{(K-1)^2}\frac{K(K-1)}2
       \operatorname{tr}(A\Omega_VA\Omega_V)
 =\frac{8K}{K-1}\operatorname{tr}\{(\Sigma_V^{-1}\Omega_V)^2\}.
\]

Finally, $\Omega_V$ is nonnegative definite and
$\operatorname{tr}(\Omega_V)=E(\varepsilon^2\|V\|^2)$, proving the stated
equivalence. If $\Omega_V\ne0$, then
\[
  \operatorname{tr}\{(\Sigma_V^{-1}\Omega_V)^2\}
  =\operatorname{tr}
   \{(\Sigma_V^{-1/2}\Omega_V\Sigma_V^{-1/2})^2\}>0,
\]
so the limit is nondegenerate. Representing the independent fold vectors
as $U_j=\Omega_V^{1/2}\xi_j$, with independent standard Gaussian
$\xi_j$, writes $\mathcal Q_K^{\rm nest}$ as a quadratic form in the
stacked standard Gaussian vector. Its positive variance implies that the
quadratic-form matrix is nonzero. Lemma~\ref{lem:nonlinear-gaussian}
therefore proves that the limit is non-Gaussian.
\end{proof}

\begin{sremark}[Fourth-moment shortcut]
If $E\norm{X}^4<\infty$ is added to \eqref{eq:nested-null-primitives},
the Hessian of the squared loss belongs to $L_2(P)$.
Proposition~\ref{prop:mest} then verifies
Assumptions~\ref{ass:validation-linearization} and
\ref{ass:second-order-one-step} directly from
\eqref{eq:nested-null-onestep} and the moment bounds.
\end{sremark}

\subsection{Ridge models with nearby penalties}\label{subsec-ridge-cancellation}\label{app:proofs-ridge}

Use the ridge fits and unpenalized squared loss of Section~4.2 of the main
paper, with a common tie-breaking rule for nonunique fits. Both penalties
$\lambda_{a,N}\in[0,\bar\lambda]$ converge to $\lambda^\star$.
We allow the gap $\Delta\lambda_N=\lambda_{2,N}-\lambda_{1,N}$ to shrink
at any rate. The remainder bound below retains its dependence on this gap,
which determines the Gaussian scale after the quadratic interaction cancels.

\begin{sproposition}[Ridge cancellation and gap-relative remainder]
\label{prop:ridge-cancellation}
Under the ridge setting above, suppose that
\[
  E\{Y^2+\|X\|^4+\|X\|^2Y^2\}<\infty,
  \qquad
  \Sigma=E(XX^\top),
  \qquad
  \lambda_{\min}(\Sigma)+\lambda^\star>0.
\]
Then Assumptions~\ref{ass:validation-linearization} and~\ref{ass:second-order-one-step} hold, and the limiting quadratic
interaction satisfies
\begin{equation}\label{eq:ridge-Q-zero}
  \mathcal Q_K(c_d,\Psi)=0\quad\text{almost surely}.
\end{equation}
Consequently,
\(
  \kappa^2(c_d,\Psi)
  =\Var\{\mathcal Q_K(c_d,\Psi)\}=0.
\)
Moreover,
\begin{equation}\label{eq:ridge-relative-expansion}
  \That-\Ttar
  =
  (\Pn-P)d_{0,N}
  +O_p\left(\frac{|\Delta\lambda_N|}{N}\right).
\end{equation}
\end{sproposition}

To determine the fluctuation scale of the reference loss difference, let
$\lambda\mapsto\beta_\lambda^\star
=(\Sigma+\lambda I_p)^{-1}E(XY)$ denote the population ridge solution path
on a sufficiently small neighborhood of $\lambda^\star$ relative to
$[0,\bar\lambda]$.  For a validation observation $z=(x,y)$, define the
validation loss at the population fit
\(
  L_\lambda(z)=\ell(z;\beta_\lambda^\star)
  =\{y-x^\top\beta_\lambda^\star\}^2.
\)
For the loss at the first penalty minus that at the second, define
\[
 r_{\lambda^\star}(z)
 =-\left.\frac{\partial L_\lambda(z)}{\partial\lambda}
       \right|_{\lambda=\lambda^\star}
 =-2x^\top(\Sigma+\lambda^\star I_p)^{-1}
     \beta_{\lambda^\star}^\star
     \{y-x^\top\beta_{\lambda^\star}^\star\}.
\]
Write $r_{\lambda^\star}^{\circ}=r_{\lambda^\star}-Pr_{\lambda^\star}$
and $\tau^2=P(r_{\lambda^\star}^{\circ})^2$.

\begin{scorollary}[Gap-relative Gaussian limit for ridge]
\label{cor:ridge-gap}
\statementbody
Under the conditions of Proposition~\ref{prop:ridge-cancellation}, suppose
$\tau>0$ and $\Delta\lambda_N\ne0$ eventually. Then
$\mathsf C d_{0,N}/\Delta\lambda_N\to r_{\lambda^\star}^{\circ}$ in $L_2(P)$ and
$\sigma_N/|\Delta\lambda_N|\to\tau$.
For every such shrinking-gap sequence,
\(
  \frac{\sqrt N(\That-\Ttar)}{|\Delta\lambda_N|\tau}
  \rightsquigarrow N(0,1).
\)
\begin{samepage}
On multiplying the CV error by $N$, this gives the following three cases.
\begin{enumerate}[label=(\roman*),leftmargin=*,itemsep=2pt,topsep=2pt]
\item If $\sqrt N|\Delta\lambda_N|\to\infty$, then
  $N(\That-\Ttar)$ is not tight.
\item If $\sqrt N\Delta\lambda_N\to a\ne0$, then
  $N(\That-\Ttar)\rightsquigarrow N(0,a^2\tau^2)$, with
  $q=a r_{\lambda^\star}^{\circ}$ and $\kappa^2=0$.
\item If $\sqrt N|\Delta\lambda_N|\to0$, then
  $N(\That-\Ttar)\to_p0$, with $q=0$ and $\kappa^2=0$.
\end{enumerate}
\end{samepage}
\end{scorollary}

Thus a degenerate limit under the $N$ normalization can coexist with
a nondegenerate Gaussian limit on the finer scale
$|\Delta\lambda_N|/\sqrt N$.
Proposition~\ref{prop:ridge-plugin} gives the corresponding feasible interval.
For the transfer theorem in Section~\ref{supp:local-map}, the loss profile
is constant in the training coordinate. Take $a_N=|\Delta\lambda_N|$ and
$\mathcal M(u)=r_{\lambda^\star}^{\circ}$ or
$-r_{\lambda^\star}^{\circ}$ on positive or negative gap subsequences,
respectively, with $\Xi_{j,N}=0$ and $h=\gamma_K=0$.
Both signs yield the same symmetric Gaussian limit, so eventual
nonzero gaps suffice even when their signs alternate.
The remainder bound in \eqref{eq:ridge-relative-expansion} verifies the
loss approximation for this application of the transfer theorem.

\begin{proof}[Proof of Proposition~\ref{prop:ridge-cancellation}]\phantomsection\label{proof:ridge}
We first obtain a uniform expansion of the ridge estimates near
$\lambda^\star$, then evaluate the quadratic interaction.
For the remainder, we integrate the validation fluctuation of the
difference between the empirical and population loss derivatives.
Let
\[
  m_\star=\lambda_{\min}(\Sigma)+\lambda^\star>0,
\]
choose $0<\delta_\star<m_\star/2$, and define the compact interval
\[
  \Lambda_\star=[\underline\lambda_\star,\overline\lambda_\star]
  =[0,\bar\lambda]\cap
    [\lambda^\star-\delta_\star,\lambda^\star+\delta_\star].
\]
This is a neighborhood of $\lambda^\star$ relative to
$[0,\bar\lambda]$, and
\[
  \inf_{\lambda\in\Lambda_\star}
  \lambda_{\min}(\Sigma+\lambda I_p)
  \ge m_\star-\delta_\star>0.
\]
Since $\lambda_{a,N}\to\lambda^\star$ for $a=1,2$, both penalties and
their connecting segment lie in $\Lambda_\star$ for all sufficiently large $N$.

For $\lambda\in\Lambda_\star$, set
\[
  A(\lambda)=\Sigma+\lambda I_p,
  \qquad
  \widehat A_j(\lambda)=\Ptr{j}(XX^\top)+\lambda I_p,
  \qquad
  \beta(\lambda)=A(\lambda)^{-1}E(XY),
\]
and define
\[
  \psi_\lambda(Z)
  =A(\lambda)^{-1}
    [X\{Y-X^\top\beta(\lambda)\}-\lambda\beta(\lambda)].
\]
The population normal equation is
$P[X\{Y-X^\top\beta(\lambda)\}]=\lambda\beta(\lambda)$, and hence
$P\psi_\lambda=0$. Subtracting it from the training normal equation
gives the exact identity
\begin{equation}\label{eq:ridge-proof-normal}
  \widehat A_j(\lambda_{a,N})
  \{\widehat\beta_{a,j,N}-\beta(\lambda_{a,N})\}
  =(\Ptr{j}-P)[X\{Y-X^\top\beta(\lambda_{a,N})\}].
\end{equation}

For fixed dimension and $K$, Chebyshev's inequality and the moment
condition give
\[
  \max_j\|\Ptr{j}(XX^\top)-\Sigma\|_{\mathrm{op}}
  =O_p(N^{-1/2}),
  \qquad
  \max_j\|(\Ptr{j}-P)(XY)\|=O_p(N^{-1/2}).
\]
The population ridge solution path $\lambda\mapsto\beta(\lambda)$ is
bounded on $\Lambda_\star$, and
\[
  (\Ptr{j}-P)[X\{Y-X^\top\beta(\lambda)\}]
  =(\Ptr{j}-P)(XY)
   -\{\Ptr{j}(XX^\top)-\Sigma\}\beta(\lambda).
\]
Consequently,
\begin{equation}\label{eq:ridge-proof-score-rate}
  \max_j\sup_{\lambda\in\Lambda_\star}
  \|(\Ptr{j}-P)[X\{Y-X^\top\beta(\lambda)\}]\|
  =O_p(N^{-1/2}).
\end{equation}
Let
\[
  c_\star
  =\frac12\inf_{\lambda\in\Lambda_\star}
    \lambda_{\min}\{A(\lambda)\}>0.
\]
The first rate display and Weyl's inequality imply that,
with probability tending to one,
\begin{equation}\label{eq:ridge-proof-inverse-event}
  \min_j\inf_{\lambda\in\Lambda_\star}
  \lambda_{\min}\{\widehat A_j(\lambda)\}\ge c_\star.
\end{equation}
Thus both $A(\lambda)^{-1}$ and $\widehat A_j(\lambda)^{-1}$ are
uniformly bounded in operator norm on $\Lambda_\star$. On this event, the inverse identity
gives
\[
  \widehat A_j(\lambda)^{-1}-A(\lambda)^{-1}
  =\widehat A_j(\lambda)^{-1}
    \{\Sigma-\Ptr{j}(XX^\top)\}A(\lambda)^{-1},
\]
uniformly in $j$ and $\lambda\in\Lambda_\star$. Moreover, the population
normal equation
implies
\[
  \Ptr{j}\psi_\lambda
  =A(\lambda)^{-1}
    (\Ptr{j}-P)[X\{Y-X^\top\beta(\lambda)\}].
\]
On the event \eqref{eq:ridge-proof-inverse-event}, multiply
\eqref{eq:ridge-proof-normal} by
$\widehat A_j(\lambda_{a,N})^{-1}$ and subtract the last display. The
inverse identity and \eqref{eq:ridge-proof-score-rate} then yield
\begin{equation}\label{eq:ridge-proof-onestep}
  \max_{a,j}
  \|\widehat\beta_{a,j,N}-\beta(\lambda_{a,N})
       -\Ptr{j}\psi_{\lambda_{a,N}}\|
  =O_p(N^{-1}).
\end{equation}
The moment condition and the uniform bounds on $A(\lambda)^{-1}$ and
$\beta(\lambda)$ also give
\begin{equation}\label{eq:ridge-proof-influence-moment}
  \sup_{\lambda\in\Lambda_\star}P\|\psi_\lambda\|^2<\infty.
\end{equation}

We now verify the remaining conditions of Proposition~\ref{prop:mest}.
For $\vartheta=(\beta_1^\top,\beta_2^\top)^\top$,
\[
  \nabla_\vartheta^2d(Z;\vartheta)
  =2\operatorname{diag}(XX^\top,-XX^\top),
\]
which is independent of $\vartheta$. Hence Taylor's formula with integral
remainder in Proposition~\ref{prop:mest} holds globally, and, for every
fold $j$,
\[
  \overline H_{j,N}(Z)
  =2\operatorname{diag}(XX^\top,-XX^\top).
\]
This Hessian is jointly measurable and independent of the training data.
Its moment bound is
\[
  \max_jP\norm{\overline H_{j,N}}_{\mathrm F}^2
  =8P\norm{X}^4<\infty.
\]
Also,
\[
  P\|c_{d,N}\|^2
  \le C P\{\|X\|^2Y^2+\|X\|^4\}<\infty
\]
for all sufficiently large $N$ and a finite constant $C$, because the
population ridge solution path is
bounded. Finally, the remainder in \eqref{eq:ridge-proof-onestep} is $O_p(N^{-1})
=o_p(N^{-1/2})$. Proposition~\ref{prop:mest} therefore gives
Assumptions~\ref{ass:validation-linearization} and~\ref{ass:second-order-one-step}.

For the limiting interaction, the resolvent identity gives
\[
 \beta(\lambda)-\beta(\widetilde\lambda)
 =(\widetilde\lambda-\lambda)A(\lambda)^{-1}
       A(\widetilde\lambda)^{-1}E(XY).
\]
Using the uniformly bounded inverses and the moment condition, we obtain,
for a finite constant $C$ and all $\lambda,\widetilde\lambda\in\Lambda_\star$,
\[
\begin{aligned}
  &\|\beta(\lambda)-\beta(\widetilde\lambda)\|
  +\|\nabla_\beta\ell\{\cdot;\beta(\lambda)\}
       -\nabla_\beta\ell\{\cdot;\beta(\widetilde\lambda)\}\|_{L_2(P)}\\
  &\qquad
  +\|\psi_\lambda-\psi_{\widetilde\lambda}\|_{L_2(P)}
  \le C|\lambda-\widetilde\lambda|.
\end{aligned}
\]
Thus, with
$s_\star=\nabla_\beta\ell\{\cdot;\beta(\lambda^\star)\}$ and
$\psi_\star=\psi_{\lambda^\star}$,
\[
  c_{d,N}\longrightarrow
  \begin{pmatrix}s_\star\\-s_\star\end{pmatrix},
  \qquad
  \Psi_N\longrightarrow
  \begin{pmatrix}\psi_\star\\\psi_\star\end{pmatrix}
  \quad\text{in }L_2(P).
\]
The Gaussian blocks in the quadratic component of
\eqref{eq:TK} therefore have the form
$G_j=(S_j^\top,-S_j^\top)^\top$ and
$H_\ell=(R_\ell^\top,R_\ell^\top)^\top$. For every $j\ne\ell$,
\[
  G_j^\top H_\ell
  =S_j^\top R_\ell-S_j^\top R_\ell=0.
\]
Every quadratic summand in \eqref{eq:TK} is zero, proving
\eqref{eq:ridge-Q-zero}.

We finally prove the gap-relative remainder. Let
\[
  \widehat\beta_j(\lambda)
  =\widehat A_j(\lambda)^{-1}\Ptr{j}(XY),
  \qquad
  \delta_j(\lambda)=\widehat\beta_j(\lambda)-\beta(\lambda),
  \qquad \lambda\in\Lambda_\star.
\]
On the event \eqref{eq:ridge-proof-inverse-event}, the empirical and
population ridge solution paths are twice differentiable and, for
$r=0,1,2$,
\[
  \widehat\beta_j^{(r)}(\lambda)
  =(-1)^r r!\widehat A_j(\lambda)^{-(r+1)}\Ptr{j}(XY),
  \qquad
  \beta^{(r)}(\lambda)
  =(-1)^r r!A(\lambda)^{-(r+1)}E(XY).
\]
The complement of this event has probability tending to zero, so it
suffices to establish the remaining stochastic bounds on the event.
The rates above give
$\max_j\|\Ptr{j}(XY)-E(XY)\|=O_p(N^{-1/2})$. Repeated use of the inverse
identity gives, for every fixed positive integer $m$,
\[
  \widehat A_j(\lambda)^{-m}-A(\lambda)^{-m}
  =\sum_{k=0}^{m-1}
    \widehat A_j(\lambda)^{-(k+1)}
    \{A(\lambda)-\widehat A_j(\lambda)\}
    A(\lambda)^{-(m-k)}.
\]
The uniform inverse bounds in \eqref{eq:ridge-proof-inverse-event} now
show that, with
\[
  M_N^{\rm ridge}
  =\max_j\sup_{\lambda\in\Lambda_\star}
    \sum_{r=0}^2\|\delta_j^{(r)}(\lambda)\|,
\]
\begin{equation}\label{eq:ridge-proof-path-rate}
  M_N^{\rm ridge}=O_p(N^{-1/2}).
\end{equation}

To transfer these path bounds to the validation loss, define
\[
  F_{j,N}(\lambda,z)
  =\ell\{z;\widehat\beta_j(\lambda)\}
   -\ell\{z;\beta(\lambda)\}.
\]
Writing $e_\lambda=y-x^\top\beta(\lambda)$, direct differentiation gives
\begin{align*}
  \partial_\lambda F_{j,N}(\lambda,z)
  ={}&2\{x^\top\beta'(\lambda)\}
       \{x^\top\delta_j(\lambda)\}
      -2e_\lambda\{x^\top\delta_j'(\lambda)\}\\
    &+2\{x^\top\delta_j(\lambda)\}
       \{x^\top\delta_j'(\lambda)\},\\
  \partial_\lambda^2 F_{j,N}(\lambda,z)
  ={}&2\{x^\top\beta''(\lambda)\}
       \{x^\top\delta_j(\lambda)\}
      +4\{x^\top\beta'(\lambda)\}
       \{x^\top\delta_j'(\lambda)\}\\
    &-2e_\lambda\{x^\top\delta_j''(\lambda)\}
      +2\{x^\top\delta_j'(\lambda)\}^2
      +2\{x^\top\delta_j(\lambda)\}
       \{x^\top\delta_j''(\lambda)\}.
\end{align*}
The derivatives of $\beta(\lambda)$ are uniformly bounded on
$\Lambda_\star$. On the event
$M_N^{\rm ridge}\le1$, the two derivative formulas therefore imply, for
a deterministic finite constant $C$,
\[
  \max_j\sup_{\lambda\in\Lambda_\star}
  \left\{
    |\partial_\lambda F_{j,N}(\lambda,z)|
    +|\partial_\lambda^2F_{j,N}(\lambda,z)|
  \right\}
  \le C M_N^{\rm ridge}
       \{\|x\||y|+\|x\|^2\}.
\]
The envelope on the right belongs to $L_2(P)$ by the moment condition.
Together with \eqref{eq:ridge-proof-path-rate}, this proves
\begin{equation}\label{eq:ridge-proof-F-rate}
  \max_j\sup_{\lambda\in\Lambda_\star}
  \left\{
    \|\partial_\lambda F_{j,N}(\lambda,\cdot)\|_{L_2(P)}
    +\|\partial_\lambda^2F_{j,N}(\lambda,\cdot)\|_{L_2(P)}
  \right\}
  =O_p(N^{-1/2}).
\end{equation}

For fixed $j$, let the inverse event be the fold-$j$ inequality in
\eqref{eq:ridge-proof-inverse-event}. This event is
$\mathcal F_{j,N}^{\mathrm{tr}}$-measurable and has probability tending to one.
On it, condition on $\mathcal F_{j,N}^{\mathrm{tr}}$ and set
\[
  h_{j,N}(\lambda)
  =(\Pva{j}-P)\partial_\lambda F_{j,N}(\lambda,\cdot).
\]
Conditional on $\mathcal F_{j,N}^{\mathrm{tr}}$, the validation observations
are i.i.d. from $P$ and $F_{j,N}$ is fixed. Its derivatives have an
integrable envelope given by a finite training-dependent multiple of
$\|x\||y|+\|x\|^2$. Differentiation under $P$ is therefore valid, and
$h_{j,N}'(\lambda)=(\Pva{j}-P)\partial_\lambda^2F_{j,N}(\lambda,\cdot)$.
For every continuously differentiable scalar function on
$\Lambda_\star$,
\[
  \sup_{\lambda\in\Lambda_\star}|h_{j,N}(\lambda)|
  \le |h_{j,N}(\underline\lambda_\star)|+
      \int_{\underline\lambda_\star}^{\overline\lambda_\star}
      |h_{j,N}'(t)|\,dt.
\]
Taking conditional expectations, using the conditional variance of an
empirical average and then Cauchy--Schwarz, gives
\begin{align*}
  E\left\{\sup_\lambda|h_{j,N}(\lambda)|
    \mid\mathcal F_{j,N}^{\mathrm{tr}}\right\}
  &\le \frac1{\sqrt{n_N}}
    \left\{
      \|\partial_\lambda
        F_{j,N}(\underline\lambda_\star,\cdot)\|_{L_2(P)}
      +\int_{\underline\lambda_\star}^{\overline\lambda_\star}
       \|\partial_\lambda^2F_{j,N}(t,\cdot)\|_{L_2(P)}\,dt
    \right\}\\
  &=O_p(N^{-1}),
\end{align*}
where the last equality uses $n_N=N/K$ and
\eqref{eq:ridge-proof-F-rate}. More explicitly, call the conditional
expectation in this display $L_{j,N}$ and put
$Z_{j,N}=\sup_\lambda|h_{j,N}(\lambda)|$. Set both to zero off the
fold-specific inverse event. For $C,M>0$, conditional Markov gives
\[
\begin{split}
P\{\max_j Z_{j,N}>M/N\}
&\le\sum_jP(L_{j,N}>C/N)\\
&\quad+\sum_jE\left[\ind\{L_{j,N}\le C/N\}
          P(Z_{j,N}>M/N\mid\mathcal F_{j,N}^{\mathrm{tr}})\right]\\
&\le\sum_jP(NL_{j,N}>C)+KC/M.
\end{split}
\]
Since $NL_{j,N}=O_p(1)$, first choosing $C$ and then $M$ proves the
rate. Restoring the inverse events costs $o(1)$ in probability. Thus
\begin{equation}\label{eq:ridge-proof-uniform-empirical}
  \max_j\sup_{\lambda\in\Lambda_\star}
  |(\Pva{j}-P)\partial_\lambda F_{j,N}(\lambda,\cdot)|
  =O_p(N^{-1}).
\end{equation}

Finally,
\[
  d_{j,N}-d_{0,N}
  =F_{j,N}(\lambda_{1,N},\cdot)
   -F_{j,N}(\lambda_{2,N},\cdot).
\]
The fundamental theorem of calculus and
\eqref{eq:ridge-proof-uniform-empirical} give
\[
  \max_j|(\Pva{j}-P)(d_{j,N}-d_{0,N})|
  \le |\Delta\lambda_N|
      \max_j\sup_{\lambda\in\Lambda_\star}|h_{j,N}(\lambda)|
  =O_p\left(\frac{|\Delta\lambda_N|}{N}\right).
\]
Substituting this bound into the exact decomposition
\eqref{eq:first-decomp-proof} proves
\eqref{eq:ridge-relative-expansion}.
\end{proof}

\begin{proof}[Proof of Corollary~\ref{cor:ridge-gap}]
Use the compact penalty neighborhood $\Lambda_\star$ from the proof of
Proposition~\ref{prop:ridge-cancellation}, on which
$(\Sigma+\lambda I_p)^{-1}$ is uniformly bounded and which contains both
penalties for all sufficiently large $N$.

Write
$L_\lambda(z)=\ell(z;\beta_\lambda^\star)$ and
$e_\lambda(z)=y-x^\top\beta_\lambda^\star$. Direct differentiation gives
\[
  \beta_\lambda^\star{}'
  =-(\Sigma+\lambda I_p)^{-1}\beta_\lambda^\star,
  \qquad
  \beta_\lambda^\star{}''
  =2(\Sigma+\lambda I_p)^{-2}\beta_\lambda^\star,
\]
and hence
\begin{align*}
  L_\lambda'(z)
  &=2x^\top(\Sigma+\lambda I_p)^{-1}
    \beta_\lambda^\star e_\lambda(z),\\
  L_\lambda''(z)
  &=-4x^\top(\Sigma+\lambda I_p)^{-2}
    \beta_\lambda^\star e_\lambda(z)
    +2\{x^\top(\Sigma+\lambda I_p)^{-1}
    \beta_\lambda^\star\}^2.
\end{align*}
Because the inverse matrices and the population ridge solution path are
uniformly bounded on $\Lambda_\star$, for
a finite deterministic constant $C$,
\begin{equation}\label{eq:ridge-cor-envelope}
  \sup_{\lambda\in\Lambda_\star}
  \{|L_\lambda'(z)|+|L_\lambda''(z)|\}
  \le C H(z),
  \qquad
  H(z)=\|x\||y|+\|x\|^2.
\end{equation}
Indeed,
\[
  PH^2
  \le 2P\{\|X\|^2Y^2+\|X\|^4\}<\infty
\]
by the moment condition in Proposition~\ref{prop:ridge-cancellation}.

Since $\Delta\lambda_N\ne0$ eventually, the fundamental theorem of
calculus gives the exact representation
\begin{equation}\label{eq:ridge-cor-relative-loss}
  \frac{d_{0,N}(z)}{\Delta\lambda_N}
  =-\int_0^1
    L_{\lambda_{1,N}+t\Delta\lambda_N}'(z)\,dt.
\end{equation}
The second-derivative bound in \eqref{eq:ridge-cor-envelope} implies
\[
  \|L_\lambda'-L_{\widetilde\lambda}'\|_{L_2(P)}
  \le |\lambda-\widetilde\lambda|
      \sup_{u\in\Lambda_\star}\|L_u''\|_{L_2(P)}.
\]
Both penalty sequences converge to $\lambda^\star$ and
$r_{\lambda^\star}=-L_{\lambda^\star}'$, so
\begin{equation}\label{eq:ridge-cor-L2-leading}
\begin{aligned}
  \left\|\frac{d_{0,N}}{\Delta\lambda_N}
        -r_{\lambda^\star}\right\|_{L_2(P)}
  &\le \int_0^1
    \|L_{\lambda_{1,N}+t\Delta\lambda_N}'
      -L_{\lambda^\star}'\|_{L_2(P)}\,dt\\
  &\le C\max_{a=1,2}|\lambda_{a,N}-\lambda^\star|\to0.
\end{aligned}
\end{equation}
Centering is a contraction on $L_2(P)$, since
$\|f-Pf\|_2^2=Pf^2-(Pf)^2\le Pf^2$.
Applying it to \eqref{eq:ridge-cor-L2-leading} yields
\begin{equation}\label{eq:ridge-cor-centered-leading}
  \left\|\frac{\mathsf C d_{0,N}}{\Delta\lambda_N}
        -r_{\lambda^\star}^{\circ}\right\|_{L_2(P)}\to0.
\end{equation}
Since $\sigma_N=\|\mathsf C d_{0,N}\|_{L_2(P)}$, the reverse triangle inequality now
gives
\begin{equation}\label{eq:ridge-cor-sigma-rate}
  \frac{\sigma_N}{|\Delta\lambda_N|}
  =\left\|\frac{\mathsf C d_{0,N}}{\Delta\lambda_N}\right\|_{L_2(P)}
  \longrightarrow
  \|r_{\lambda^\star}^{\circ}\|_{L_2(P)}=\tau.
\end{equation}

Choose $N_0<\infty$ such that $\Delta\lambda_N\ne0$ for every $N\ge N_0$.
By
\eqref{eq:ridge-cor-centered-leading} and Lemma~\ref{lem:ui},
$\{(\mathsf C d_{0,N}/\Delta\lambda_N)^2:N\ge N_0\}$ is uniformly integrable. Since
$\tau>0$, it follows that
\begin{equation}\label{eq:ridge-cor-ui}
  \left\{
    \left(\frac{\mathsf C d_{0,N}}{|\Delta\lambda_N|\tau}\right)^2:
    N\ge N_0
  \right\}
  \quad\text{is uniformly integrable}.
\end{equation}

For the Gaussian limit, \eqref{eq:ridge-relative-expansion} gives
\begin{equation}\label{eq:ridge-cor-normalized-expansion}
  \frac{\sqrt N(\That-\Ttar)}
       {|\Delta\lambda_N|\tau}
  =\frac1{\sqrt N}\sum_{i=1}^N X_{N,i}+O_p(N^{-1/2}),
  \qquad
  X_{N,i}=\frac{(\mathsf C d_{0,N})(Z_i)}{|\Delta\lambda_N|\tau}.
\end{equation}
For each $N$, the variables $X_{N,1},\ldots,X_{N,N}$ are i.i.d. and
centered, and \eqref{eq:ridge-cor-sigma-rate} gives
\[
  PX_{N,1}^2
  =\frac{\sigma_N^2}{(\Delta\lambda_N)^2\tau^2}\to1.
\]
For every $\epsilon>0$, the uniform integrability in
\eqref{eq:ridge-cor-ui} and the fact that $\epsilon^2N\to\infty$ yield
\[
  P\left[X_{N,1}^2
    \ind\{|X_{N,1}|>\epsilon\sqrt N\}\right]
  \to0.
\]
This is the Lindeberg condition for the triangular array
$\{X_{N,i}/\sqrt N:1\le i\le N\}$. The Lindeberg--Feller theorem gives
$N^{-1/2}\sum_iX_{N,i}\rightsquigarrow N(0,1)$, and
\eqref{eq:ridge-cor-normalized-expansion} and Slutsky's theorem prove the
claimed gap-relative limit.

We obtain the three rates on the $N$ scale by rescaling this limit.
If
$\sqrt N|\Delta\lambda_N|\to\infty$, then
$\sigma_N\sqrt N\to\infty$ by \eqref{eq:ridge-cor-sigma-rate}, and
Slutsky's theorem gives
$\sqrt N(\That-\Ttar)/\sigma_N\rightsquigarrow N(0,1)$. To verify non-tightness, put
$Z_N=\sqrt N(\That-\Ttar)/\sigma_N$. For every $M,\epsilon>0$, eventually
$M/(\sigma_N\sqrt N)<\epsilon$, and hence
\[
  \limsup_N P\{|N(\That-\Ttar)|\le M\}
  \le \limsup_N P(|Z_N|\le\epsilon)
  =P\{|Z|\le\epsilon\},
  \qquad Z\sim N(0,1).
\]
Here $[-\epsilon,\epsilon]$ is a continuity set of the standard normal law.
Letting $\epsilon\downarrow0$ shows that the probability on the left
converges to zero for every $M$, so $N(\That-\Ttar)$ is not tight.

If $\sqrt N\Delta\lambda_N\to a\ne0$, multiplication of the
gap-relative pivot by $\sqrt N|\Delta\lambda_N|\tau\to|a|\tau$
gives $N(\That-\Ttar)\rightsquigarrow N(0,a^2\tau^2)$. If
$\sqrt N|\Delta\lambda_N|\to0$, the same identity and tightness of the
pivot give $N(\That-\Ttar)\to_p0$.

To identify the local objects in these two branches, we use
\eqref{eq:ridge-cor-centered-leading} to obtain
$\sqrt N \mathsf C d_{0,N}\to a r_{\lambda^\star}^{\circ}$ in $L_2(P)$ when
$\sqrt N\Delta\lambda_N\to a$, including $a=0$.
The proof of Proposition~\ref{prop:ridge-cancellation} already establishes
the required $L_2(P)$ limits of $c_{d,N}$ and $\Psi_N$ and the identity
$\kappa^2=0$. Thus Assumption~\ref{ass:local-object-convergence} holds
with $q=a r_{\lambda^\star}^{\circ}$ at the critical rate and $q=0$
below it, as asserted.
\end{proof}

\subsection{Full ridge versus reduced OLS}\label{subsec-mixed-ridge-ols}\label{app:proofs-mixed-ridge-ols}

Use the full ridge and reduced OLS fits of Section~4.3 of the main paper,
denoted by $\widehat\beta_{j,N}$ and $\widehat\gamma_{j,N}$. The full fit
uses the known penalty $\lambda_N=a/\sqrt N$ with $a>0$.
For the mean-zero design $X=(W,V)^\top$, the moment conditions are
\begin{equation}\label{eq:mixed-ridge-ols-dgp}
\begin{gathered}
  E(XX^\top)=\Sigma=\left(\begin{smallmatrix}1&\rho\\\rho&1\end{smallmatrix}\right),
  \qquad E\|X\|^4<\infty,\qquad Y=\gamma W+\varepsilon,\\
  E(X\varepsilon)=0,\qquad E\varepsilon^2=\sigma^2>0,\qquad
  E(\varepsilon^2XX^\top)=\sigma^2\Sigma,
\end{gathered}
\end{equation}
where $|\rho|<1$ and $\gamma\ne0$. The parameters $\rho$, $\sigma$ and $\gamma$ are allowed to be unknown.

\begin{sproposition}[Mixed ridge--OLS limit]\label{prop:mixed-ridge-ols}
Under \eqref{eq:mixed-ridge-ols-dgp}, let
$\beta_0=(\gamma,0)^\top$ and $s=1-\rho^2$. The population centers are
\[
  \beta_N^\star=(\Sigma+\lambda_N I_2)^{-1}\Sigma\beta_0,
  \qquad \gamma_N^\star=\gamma.
\]
Assumptions~\ref{ass:validation-linearization},
\ref{ass:second-order-one-step}, and~\ref{ass:local-object-convergence}
hold with
\(q(Z)=\frac{2a\gamma}{s}\varepsilon(W-\rho V)\), where
\(Pq^2=\frac{4a^2\gamma^2\sigma^2}{s}>0\).
The quadratic interaction satisfies
\(\kappa^2=\frac{8K}{K-1}\sigma^4>0\).
If $Z_0,Z_1$ are independent standard normal variables and
$H\sim\chi^2_{K-1}$ is independent of both, then
\begin{equation}\label{eq:mixed-ridge-ols-law}
\begin{aligned}
  N(\That-\Ttar)&\rightsquigarrow T_K^{\mathrm{mix}},\\
  T_K^{\mathrm{mix}}
  &=2a\gamma\sigma\left(Z_0-\frac{\rho}{\sqrt{s}}Z_1\right)
    +\frac{2\sigma^2}{K-1}H-2\sigma^2 Z_1^2.
\end{aligned}
\end{equation}
This limit is non-Gaussian, with mean zero and variance
$4a^2\gamma^2\sigma^2/s+8K\sigma^4/(K-1)$.
\end{sproposition}
The corresponding training coordinate is
$\Xi_{j,N}=\sqrt N\Ptr{j}\Psi_N$, with
$\gamma_K=\sqrt K/(K-1)$, and the loss profile is
$q+(\mathsf C c_d)^\top u$.

With the penalty constant $a$ known, estimating the population parameters
also estimates $q$. Proposition~\ref{prop:mixed-ridge-ols-plugin}
uses these estimates to obtain pointwise asymptotic coverage within the
nested null in \eqref{eq:mixed-ridge-ols-dgp}. A coefficient of order
$N^{-1/2}$ on $V$ would add a local drift to this limit and would require
that drift to be included in the interval construction.

\begin{proof}[Proof of Proposition~\ref{prop:mixed-ridge-ols}]\phantomsection\label{proof:mixed}
Write $A_N=\Sigma+\lambda_NI_2$ and
$e_N=Y-X^\top\beta_N^\star$. The population normal equations give
$P(Xe_N)=\lambda_N\beta_N^\star$. Define
\[
  \psi_{1,N}(Z)
  =A_N^{-1}\{Xe_N-\lambda_N\beta_N^\star\},
  \qquad \psi_2(Z)=W\varepsilon,
  \qquad \Psi_N=(\psi_{1,N}^\top,\psi_2)^\top.
\]
These functions are centered. Since $\Sigma\succ0$ and $\lambda_N\to0$,
$A_N^{-1}$ is uniformly bounded. The moment assumptions give
$P\|X\|^4<\infty$ and
$P(\varepsilon^2\|X\|^2)=\sigma^2\tr(\Sigma)<\infty$.
Let $\widehat\Sigma_j=\Ptr{j}(XX^\top)$. The normal equations on each training fold give
\[
  \widehat\beta_{j,N}-\beta_N^\star
  =(\widehat\Sigma_j+\lambda_NI_2)^{-1}
    \Ptr{j}\{Xe_N-\lambda_N\beta_N^\star\}.
\]
This identity yields a quantitative one-step bound. Put
$\widehat A_{j,N}=\widehat\Sigma_j+\lambda_NI_2$ and
$S_{j,N}=\Ptr{j}\{Xe_N-\lambda_N\beta_N^\star\}$. The bounded
population coefficients and these moment bounds imply
\[
  \max_j\|\widehat\Sigma_j-\Sigma\|_{\rm op}=O_p(N^{-1/2}),
  \qquad \max_j\|S_{j,N}\|=O_p(N^{-1/2}),
  \qquad \max_j\|\widehat A_{j,N}^{-1}\|_{\rm op}=O_p(1).
\]
Using $\Ptr{j}\psi_{1,N}=A_N^{-1}S_{j,N}$ and the inverse identity,
\[
\begin{split}
 \max_j\|\widehat\beta_{j,N}-\beta_N^\star-\Ptr{j}\psi_{1,N}\|
 &\le \max_j\|\widehat A_{j,N}^{-1}\|_{\rm op}
       \max_j\|\widehat\Sigma_j-\Sigma\|_{\rm op}
       \|A_N^{-1}\|_{\rm op}\max_j\|S_{j,N}\|\\
 &=O_p(N^{-1}).
\end{split}
\]
All inverses in this calculation exist with probability tending to one.
For the reduced model, $EW^2=1$, so
\[
 \widehat\gamma_{j,N}-\gamma-\Ptr{j}\psi_2
 =\{(\Ptr{j}W^2)^{-1}-1\}\Ptr{j}(W\varepsilon)
 =O_p(N^{-1}).
\]
These rates hold uniformly over the fixed number of folds.

To verify convergence of the observation functions, put
$\delta_{\beta,N}=\beta_0-\beta_N^\star=\lambda_NA_N^{-1}\beta_0=O(\lambda_N)$.
Since $Xe_N=X\varepsilon+XX^\top \delta_{\beta,N}$,
\[
 \psi_{1,N}-\Sigma^{-1}X\varepsilon
 =(A_N^{-1}-\Sigma^{-1})X\varepsilon
   +A_N^{-1}XX^\top \delta_{\beta,N}-\lambda_NA_N^{-1}\beta_N^\star .
\]
The inverse identity gives $\|A_N^{-1}-\Sigma^{-1}\|=O(\lambda_N)$, and hence
\[
\begin{split}
 \|\psi_{1,N}-\Sigma^{-1}X\varepsilon\|_2
 &\le\|A_N^{-1}-\Sigma^{-1}\|(P\varepsilon^2\|X\|^2)^{1/2}\\
 &\quad+\|A_N^{-1}\|\|\delta_{\beta,N}\|(P\|X\|^4)^{1/2}
        +\lambda_N\|A_N^{-1}\beta_N^\star\|
 =O(\lambda_N).
\end{split}
\]
Thus
\[
 \Psi_N\longrightarrow
 \Psi=\{(\Sigma^{-1}X\varepsilon)^\top,W\varepsilon\}^\top
 \quad\text{in }L_2(P).
\]
For $c_d=(-2W\varepsilon,-2V\varepsilon,2W\varepsilon)^\top$, the gradient
satisfies
\[
 \|c_{d,N}-c_d\|_2
 =2\|XX^\top \delta_{\beta,N}\|_2
 \le2\|\delta_{\beta,N}\|(P\|X\|^4)^{1/2}=O(\lambda_N).
\]
The Hessian is $\mathcal H(Z)=2\operatorname{diag}(XX^\top,-W^2)$ and
\[
 P\|\mathcal H\|_{\mathrm F}^2
 =4P(\|X\|^4+W^4)<\infty.
\]
Together with the one-step bounds, Proposition~\ref{prop:mest} gives
Assumptions~\ref{ass:validation-linearization} and~\ref{ass:second-order-one-step}.

For the centered reference loss difference, use the identity
$\beta_N^\star=\beta_0-\lambda_NA_N^{-1}\beta_0$ and set
$h_N(X)=\lambda_NX^\top A_N^{-1}\beta_0$. Then
\[
  d_{0,N}=2\varepsilon h_N+h_N^2,
  \qquad P(\varepsilon h_N)=0.
\]
Since $A_N^{-1}\to\Sigma^{-1}$,
$\sqrt N\,h_N(X)\to aX^\top\Sigma^{-1}\beta_0$ in $L_4(P)$.
Its centered square satisfies
\[
 \|\sqrt N\,\mathsf C(h_N^2)\|_2
 \le\sqrt N\,\|h_N^2\|_2
 =\sqrt N\,\|h_N\|_4^2=O(N^{-1/2}).
\]
For any deterministic $t_N\to0$, the weighted covariance assumption gives
$\|\varepsilon X^\top t_N\|_2^2=\sigma^2t_N^\top\Sigma t_N\to0$.
Taking $t_N=a(A_N^{-1}-\Sigma^{-1})\beta_0$ therefore yields
\[
  \sqrt N \mathsf C d_{0,N}\longrightarrow
  2a\varepsilon X^\top\Sigma^{-1}\beta_0
  =\frac{2a\gamma}{s}\varepsilon(W-\rho V)
  \quad\text{in }L_2(P).
\]
Together with the limits of $c_{d,N}$ and $\Psi_N$, this proves
Assumption~\ref{ass:local-object-convergence}.
The weighted covariance condition gives
$E\{\varepsilon^2(W-\rho V)^2\}=\sigma^2s$, and hence
$Pq^2=4a^2\gamma^2\sigma^2/s$.

The multivariate CLT for $X\varepsilon$ gives independent Gaussian
vectors $(A_j,B_j)$, $j=1,\ldots,K$, with
covariance $\sigma^2\Sigma$, representing the foldwise limits of
$(\Gva{j}(W\varepsilon),\Gva{j}(V\varepsilon))$.
Put $C_j=B_j-\rho A_j$. Then
\[
 \Cov(A_j,C_j)=\rho\sigma^2-\rho\sigma^2=0,
 \qquad
 \Var(C_j)=\sigma^2(1-2\rho^2+\rho^2)=\sigma^2s.
\]
Thus $A_j$ and $C_j$ are independent centered Gaussian variables, with
variances $\sigma^2$ and $\sigma^2s$. The pairs remain independent across folds.
The gradient--influence product for distinct folds simplifies to
\[
\begin{aligned}
  G_j^\top H_\ell
  &=-2(A_j,B_j)\Sigma^{-1}(A_\ell,B_\ell)^\top
    +2A_jA_\ell\\
  &=-\frac{2}{s}C_jC_\ell.
\end{aligned}
\]
The linear block is
$L_j=2a\gamma(A_j-\rho C_j/s)$.
Corollary~\ref{thm:unified} therefore gives the limit
\begin{equation}\label{eq:mixed-ridge-ols-fold-law}
  \frac{2a\gamma}{\sqrt K}\sum_j
      \left(A_j-\frac{\rho}{s}C_j\right)
  -\frac{2}{(K-1)s}\sum_{j\ne\ell}C_jC_\ell.
\end{equation}
Here $C_j$ residualizes the Gaussian score in the limit. The ridge fits
use the original coordinates $(W,V)$, as specified above.

Define
\[
  Z_0=\frac{\sum_j A_j}{\sigma\sqrt K},\qquad
  Z_1=\frac{\sum_j C_j}{\sigma\sqrt{Ks}},\qquad
  H=\frac1{\sigma^2s}\sum_j(C_j-\overline C)^2,
  \qquad \overline C=K^{-1}\sum_j C_j.
\]
To see their distributions and independence, set
\[
 D=(C_1,\ldots,C_K)^\top/(\sigma\sqrt s),\qquad
 e=K^{-1/2}(1,\ldots,1)^\top.
\]
Then
\[
 D\sim N(0,I_K),\qquad Z_1=e^\top D,\qquad
 H=D^\top(I_K-ee^\top)D.
\]
The projections $ee^\top D$ and $(I_K-ee^\top)D$ are independent, and
$I_K-ee^\top$ has rank $K-1$. Hence $Z_1\sim N(0,1)$,
$H\sim\chi^2_{K-1}$, and $Z_1$ is independent of $H$.
The vector $(A_1,\ldots,A_K)$ is independent of $D$, so $Z_0$ is an
independent standard normal variable. Since
\[
  \sum_{j\ne\ell}C_jC_\ell
  =\sigma^2s\{(K-1)Z_1^2-H\},
\]
\eqref{eq:mixed-ridge-ols-fold-law} becomes
\eqref{eq:mixed-ridge-ols-law}. The quadratic part has mean zero and variance
\[
  \frac{4\sigma^4}{(K-1)^2}\,2(K-1)+4\sigma^4\,2
  =\frac{8K}{K-1}\sigma^4.
\]
For the remaining moments, write $L=bZ_0+cZ_1$ and
\[
 Q=\frac{2\sigma^2}{K-1}\{H-(K-1)\}-2\sigma^2(Z_1^2-1),
\]
where $b=2a\gamma\sigma$ and $c=-2a\gamma\sigma\rho/\sqrt s$.
Independence and the vanishing odd moments of a centered Gaussian give
\[
\begin{aligned}
 \Var(L)&=b^2+c^2=\frac{4a^2\gamma^2\sigma^2}{s},
 \qquad E(LQ)=0,\\
 E(L^2Q)&=-2\sigma^2c^2E\{Z_1^2(Z_1^2-1)\}
              =-\frac{16a^2\gamma^2\sigma^4\rho^2}{s}.
\end{aligned}
\]
Since $EL=EQ=0$, these identities give the stated mean and variance.
When $\rho\ne0$, $E(L^2Q)\ne0=E(L^2)E(Q)$ proves dependence.
When $\rho=0$, $c=0$ and $L=bZ_0$ is independent of $Q$.
Writing $H$ as a sum of $K-1$ independent squared standard normals shows
that the quadratic coefficient matrix is nonzero, so
Lemma~\ref{lem:nonlinear-gaussian} implies non-Gaussianity. Finally, put
$R=cZ_1+Q$. Since $b\ne0$ and $Z_0$ is independent of $R$, the limit has
density
\[
 f_{T_K^{\mathrm{mix}}}(t)
 =E\left[\frac1{|b|\sqrt{2\pi}}
       \exp\left\{-\frac{(t-R)^2}{2b^2}\right\}\right]>0,
 \qquad t\in\R.
\]
The integrand is bounded by $(|b|\sqrt{2\pi})^{-1}$, so dominated
convergence proves continuity of this density. Thus its distribution
function is continuous and strictly increasing, proving regularity of
every quantile at a probability in $(0,1)$.
\end{proof}

\section{CV limits for Lasso and soft-thresholded OLS}\label{supp:lasso}

\subsection{Lasso with nearby penalties (Corollary 2)}\label{subsec-lasso-path}\label{app:proofs-lasso-close}

For the Lasso comparison, we derive the coefficient difference along the
penalty path and then expand the validation loss at that difference's
scale. Three lemmas give the local representation of each fit, stability
of its Karush--Kuhn--Tucker (KKT) cell and the centered loss remainder
used in the proof of \hyperref[proof:lasso]{Corollary~2 of the main paper}.

Throughout Section~\ref{supp:lasso}, superscripts $\mathrm{las}$,
$\mathrm{las,fd}$ and $\mathrm{ST}$ identify the comparison.
The CV estimate and random target follow Section~2.1 of the main paper,
with the first fit's squared loss minus the second fit's squared loss.
Write $\ell(z;\beta)=(y-x^\top\beta)^2$ for the validation loss.
We use the fixed-dimensional model of Section~5.1,
\begin{equation}\label{eq:linear-model-lasso}
  Y=X^\top\beta_0+\varepsilon,
  \qquad
  \E(X\varepsilon)=0,
  \qquad
  \Sigma=\E(XX^\top)\succ0,
\end{equation}
with fixed $p$ and $\beta_0$. Let $S=\{r:\beta_{0r}\ne0\}$ and
$s_S=\sign(\beta_{0,S})$.
Write $\widehat\beta_j(\lambda)$ for the Lasso fit on training fold $j$,
using half squared error and penalty $(\lambda/m_N)\|\beta\|_1$.
The deterministic penalties satisfy $\lambda_N\ge0$ and
\begin{equation}\label{eq:close-tuning-scaling}
  \lambda_N/\sqrt{m_N}\to c\in[0,\infty),
  \qquad
  \lambda_N'=\lambda_N+\delta_N,
  \qquad
  \delta_N>0,\quad \delta_N/\sqrt{m_N}\to0.
\end{equation}
Let $\Xi_{j,N}=\sqrt{m_N}\Ptr{j}(X\varepsilon)$ be the training score.
For a positive definite Gram matrix $\Gamma$, the local map for the
scaled coefficient error is
\begin{equation}\label{eq:lmap}
  T_c^\Gamma(w)=
  \argmin_{u\in\R^p}
  \left\{
  \frac12u^\top\Gamma u-w^\top u
  +c\sum_{r\in S}s_ru_r
  +c\sum_{r\in S^c}\abs{u_r}
  \right\}.
\end{equation}
Write $T_c=T_c^\Sigma$. Positive definiteness makes the minimizer unique.
The KKT conditions partition $(w,c)$-space into finitely many polyhedral
cells, on each of which the solution is affine. The objective has the
form studied by \citet{KnightFu2000}. Lemma~\ref{lem:lasso-local-representation}
relates its minimizer to the foldwise coefficient estimates.
The coefficient map is continuous, while its penalty derivative can
jump at cell boundaries. This distinction matters for inference with
nondifferentiable maps \citep{FangSantos2019}. Here we verify that the
limiting training scores avoid the boundaries where the derivative jumps.
Define the observation-level loss gradient and training score by
\begin{equation}\label{eq:lasso-UH-defs}
  \dotell_0(Z)=-2X(Y-X^\top\beta_0),
  \qquad
  \psi_0(Z)=X(Y-X^\top\beta_0).
\end{equation}
Let $(U_j,H_j)_{j=1}^K$ be independent centered Gaussian pairs with
covariance equal to that of $(\dotell_0(Z),\psi_0(Z))$, and put
\begin{equation}\label{eq:Wj-lasso}
  \Xi_j=\frac1{\sqrt{K-1}}\sum_{\ell\ne j}H_\ell .
\end{equation}

The next lemma represents the foldwise estimators through this map,
simultaneously over both penalties and all $K$ folds.

\begin{slemma}[Local representation of the foldwise Lasso fit]
\label{lem:lasso-local-representation}
\statementbody
Suppose the linear model \eqref{eq:linear-model-lasso} holds with fixed
$p$ and $\beta_0$, and
$\E[\varepsilon^2\{1+\norm{X}^2\}]<\infty$. For $a=1,2$, let
$\lambda_{a,N}\ge0$ satisfy
$\kappa_{a,N}:=\lambda_{a,N}/\sqrt{m_N}=O(1)$. Set
$\Xi_{j,N}=\sqrt{m_N}\Ptr{j}\psi_0$ and
$\Gamma_{j,N}=\Ptr{j}(XX^\top)$. Then
\[
  \max_{a=1,2}\max_{1\le j\le K}
  \left\|\sqrt{m_N}\{\widehat\beta_j(\lambda_{a,N})-\beta_0\}\right\|
  =O_p(1),
\]
and, simultaneously over $a=1,2$ and $j=1,\ldots,K$,
\[
  \sqrt{m_N}\{\widehat\beta_j(\lambda_{a,N})-\beta_0\}
  =T_{\kappa_{a,N}}^{\Gamma_{j,N}}(\Xi_{j,N})
\]
with probability tending to one.
\end{slemma}

To resolve the coefficient contrast at scale
$\delta_N/m_N=o(m_N^{-1/2})$, we use the exact local representation in
Lemma~\ref{lem:lasso-local-representation}, which holds with probability
tending to one and uses the same empirical Gram matrix and score at
both penalties. The coefficient contrast is then a finite difference of
the local Lasso map. Write
$c_N=\lambda_N/\sqrt{m_N}$ and
$u_N=\delta_N/\sqrt{m_N}$. Then $c_N\to c$, $u_N>0$,
$u_N\to0$, and the
relevant difference quotient is
$\{T_{c_N}^{\Gamma}(w)-T_{c_N+u_N}^{\Gamma}(w)\}/u_N$.
If $w$ lies in the interior of a KKT cell at $c$, the piecewise-linear
Lasso path stays in that cell under sufficiently small increases in the
penalty \citep{RossetZhu2007}. Its right derivative is
\(
  \dot T_c(w)=\lim_{t\downarrow0}\{T_{c+t}(w)-T_c(w)\}/t
\),
and, on a cell with local active set $A\supseteq S$ and sign vector $s_A$
extending $s_S$,
\begin{equation}\label{eq:Tdot-cell}
  \{\dot T_c(w)\}_A=-\Sigma_{AA}^{-1}s_A,
  \qquad
  \{\dot T_c(w)\}_{A^c}=0.
\end{equation}
On the KKT boundaries, define $\dot T_c(w)=0$ to obtain a measurable
extension of the cellwise formula. The boundary-avoidance conditions
below make this extension immaterial to the limiting laws.
At the endpoint $c=0$, $T_0(w)=\Sigma^{-1}w$. Away from the
hyperplanes $\{w:(\Sigma^{-1}w)_r=0\}$, $r\in S^c$, all coordinates in
$S^c$ are locally active under a small rightward change in the penalty, so
the same cellwise derivative formula applies.
The next lemma shows that the cell persists when the Gram matrix,
penalty and score are perturbed by their sample errors. It provides the
difference-quotient approximation used in
\hyperref[proof:lasso]{Corollary~2 of the main paper}.

\begin{slemma}[Stability of a local Lasso KKT cell]\label{lem:lasso-kkt-stability}
Let $\Gamma_N$ be random symmetric matrices and let $c_N\ge0$ and
$u_N>0$ be deterministic sequences satisfying
\[
  \Gamma_N\to_p\Sigma\succ0,\qquad c_N\to c\ge0,\qquad u_N\to0.
\]
Suppose $W_N\rightsquigarrow W$ and the law of $W$ assigns probability
zero to the KKT boundaries of
$T_c^\Sigma$.
When $c=0$, this condition is
$P\{(\Sigma^{-1}W)_r=0\text{ for some }r\in S^c\}=0$.
Then the following conclusions hold.
\begin{enumerate}[label=(\roman*),leftmargin=2.5em]
\item With probability tending to one, every
$T_{c'}^{\Gamma_N}(W_N)$, $c'\in[c_N,c_N+u_N]$, has the same local
KKT pattern $(A,s_A)$ as $T_c^\Sigma(W_N)$.
\item The finite difference satisfies
\(
  \left\|
  \frac{
  T_{c_N}^{\Gamma_N}(W_N)
  -T_{c_N+u_N}^{\Gamma_N}(W_N)}
  {u_N}
  +\dot T_c^\Sigma(W_N)
  \right\|
  \to_p0.
\)
\end{enumerate}
\end{slemma}

The third lemma controls the centered remainder in squared loss using
the design second moment. It also applies to the finite difference in
Section~\ref{app:lasso-finite-difference}.

\begin{slemma}[Validation-centered squared-loss remainder]
\label{lem:quadratic-validation-remainder}
Suppose \eqref{eq:linear-model-lasso} holds and
$\E[\norm{X}^2+\varepsilon^2\{1+\norm{X}^2\}]<\infty$.
For fixed $K$, let $q_{a,j,N}\in\R^p$, $a=1,2$, and $B_{j,N}\in\R^p$
be measurable with respect to the training sample for fold $j$.
For deterministic $a_N>0$, put
$D_{j,N}=a_N^{-1}(q_{1,j,N}-q_{2,j,N})$ and suppose
\[
 \max_{a,j}\|q_{a,j,N}\|=O_p(m_N^{-1/2}),\qquad
 \max_j\|D_{j,N}\|=O_p(1),\qquad
 \max_j\|D_{j,N}-B_{j,N}\|=o_p(1).
\]
For $d_{j,N}(z)=\ell(z;\beta_0+q_{1,j,N})
-\ell(z;\beta_0+q_{2,j,N})$, we then have
\[
 \max_j\left|\Gva{j}\{a_N^{-1}\mathsf C d_{j,N}
 -\dotell_0^\top B_{j,N}\}\right|=o_p(1).
\]
\end{slemma}

\begin{restatement}{Corollary~2}{Restated from the main paper}
Suppose the fixed-dimensional linear model \eqref{eq:linear-model-lasso}
and tuning regime \eqref{eq:close-tuning-scaling} hold, and assume
$E[\|X\|^2+\varepsilon^2(1+\|X\|^2)]<\infty$.
Let $\mathcal B_c$ denote the KKT boundary points of $T_c$, where the
active set or its signs can change. Suppose that
$P(\Xi_j\in\mathcal B_c)=0$ for each $j$. With $(U_j,H_j)$ and $\Xi_j$
as in \eqref{eq:lasso-UH-defs}--\eqref{eq:Wj-lasso},
\[
 \frac{m_N\sqrt N}{\delta_N}(\That^{\mathrm{las}}-\Ttar^{\mathrm{las}})
 \rightsquigarrow T_K^{\mathrm{las}}(c)
 =\frac1{\sqrt K}\sum_j U_j^\top\{-\dot T_c(\Xi_j)\}.
\]
\end{restatement}

\begin{proof}[Proof of Corollary~2 of the main paper]\phantomsection\label{proof:lasso}
Let
\[
  a_N=\frac{\delta_N}{m_N},
  \qquad
  u_N=\frac{\delta_N}{\sqrt{m_N}},
  \qquad
  c_N=\frac{\lambda_N}{\sqrt{m_N}}.
\]
Then $c_N\to c$, $u_N>0$ eventually, $u_N\to0$, and the two local penalty
levels are $c_N$ and $c_N+u_N$. Define
\[
  V(w)=-\dot T_c(w),
\]
so that, on a KKT cell with active set $A\supseteq S$ and sign vector
$s_A$,
\[
  V_A(w)=\Sigma_{AA}^{-1}s_A,
  \qquad
  V_{A^c}(w)=0.
\]

Apply Lemma~\ref{lem:lasso-local-representation} to
$\lambda_{1,N}=\lambda_N$ and $\lambda_{2,N}=\lambda_N'$. With
$\Gamma_{j,N}=\Ptr{j}(XX^\top)$,
\begin{equation}\label{eq:close-lasso-exact-local-map}
\begin{split}
  \sqrt{m_N}\{\widehat\beta_j(\lambda_N)-\beta_0\}
  &=T_{c_N}^{\Gamma_{j,N}}(\Xi_{j,N}),\\
  \sqrt{m_N}\{\widehat\beta_j(\lambda_N')-\beta_0\}
  &=T_{c_N+u_N}^{\Gamma_{j,N}}(\Xi_{j,N})
\end{split}
\end{equation}
on an event with probability tending to one, simultaneously over the
fixed folds. The law of large numbers gives
$\max_j\|\Gamma_{j,N}-\Sigma\|_{\mathrm{op}}=o_p(1)$. The joint CLT for
the $K$ validation-fold scores gives
$(\Xi_{1,N},\ldots,\Xi_{K,N})\rightsquigarrow(\Xi_1,\ldots,\Xi_K)$.
Applying Lemma~\ref{lem:lasso-kkt-stability} to each of the fixed $K$
folds yields
\begin{equation}\label{eq:close-lasso-coef-contrast}
\begin{split}
  &\max_{1\le j\le K}
  \left\|
  a_N^{-1}
  \{\widehat\beta_j(\lambda_N)-\widehat\beta_j(\lambda_N')\}
  -V(\Xi_{j,N})
  \right\|\\
  &\quad=
  \max_{1\le j\le K}
  \left\|
  \frac{T_{c_N}^{\Gamma_{j,N}}(\Xi_{j,N})
        -T_{c_N+u_N}^{\Gamma_{j,N}}(\Xi_{j,N})}{u_N}
  -V(\Xi_{j,N})
  \right\|=o_p(1).
\end{split}
\end{equation}
The first equality uses $a_N=u_N/\sqrt{m_N}$. The tightness conclusion of
Lemma~\ref{lem:lasso-local-representation} also gives
\begin{equation}\label{eq:close-lasso-rootm-local}
  \max_j\max_{\lambda\in\{\lambda_N,\lambda_N'\}}
  \|\widehat\beta_j(\lambda)-\beta_0\|=O_p(m_N^{-1/2}).
\end{equation}

The identity
\[
  \Xi_{j,N}
  =
  \frac1{\sqrt{K-1}}\sum_{\ell\ne j}\Gva{\ell}\psi_0
\]
gives the training-coordinate representation with
$h_N=0$, $\gamma_K=(K-1)^{-1/2}$, and $\Psi=\psi_0$.

The local loss profile is
\[
  M_{\mathrm{ct}}(z,w)
  =
  \dotell_0(z)^\top\{-\dot T_c(w)\}.
\]
On every KKT cell, $V(w)$ is constant by \eqref{eq:Tdot-cell}.
Since $\dotell_0\in L_2(P)$ and the limiting coordinates avoid KKT
boundaries, $M_{\mathrm{ct}}$ is $L_2(P)$-continuous at each $\Xi_j$
almost surely. To control the validation-centered remainder, put
\[
  q_{1,j,N}=\widehat\beta_j(\lambda_N)-\beta_0,
  \qquad
  q_{2,j,N}=\widehat\beta_j(\lambda_N')-\beta_0.
\]
The vector $V(\Xi_{j,N})$ is tight because $V$ is constant on finitely
many cells and the limiting coordinates avoid their boundaries.
Thus \eqref{eq:close-lasso-coef-contrast} and
\eqref{eq:close-lasso-rootm-local} allow us to apply
Lemma~\ref{lem:quadratic-validation-remainder} with $B_{j,N}=V(\Xi_{j,N})$,
giving
\begin{equation}\label{eq:lasso-loss-exp}
  \max_j\left|\Gva{j}\{a_N^{-1}\mathsf C d^{\mathrm{las}}_{j,N}
  -M_{\mathrm{ct}}(\cdot,\Xi_{j,N})\}\right|
  =o_p(1).
\end{equation}
Because $P\dotell_0=0$, the profile is centered. Summing
\eqref{eq:lasso-loss-exp} over the fixed number of folds verifies the
loss-profile approximation. \hyperref[proof:transfer]{Theorem~1 of the main paper}, applied with
$v=\dotell_0$ and $b_\eta=V$, now gives
\begin{equation}\label{eq:lasso-path-law}
  \frac{m_N\sqrt N}{\delta_N}
  \{\That^{\mathrm{las}}-\Ttar^{\mathrm{las}}\}
  \rightsquigarrow
  T_K^{\mathrm{las}}(c)
  :=
  \frac1{\sqrt K}\sum_{j=1}^K
  U_j^\top\{-\dot T_c(\Xi_j)\}.
\end{equation}
\end{proof}

The KKT boundaries lie in finitely many proper affine hyperplanes,
so a Gaussian score with a density avoids them almost surely.
For a singular score law, boundary avoidance must be checked on its
support. At $c=0$, it is equivalent to
$P\{(\Sigma^{-1}\Xi_j)_r=0\text{ for some }r\in S^c\}=0$.
This endpoint covers baseline penalties
$\lambda_N=o(\sqrt{m_N})$, including an unpenalized baseline. When
$S^c\ne\varnothing$, the signs of the corresponding local coordinates are
selected by $\Xi_j$, so the derivative path can remain random even though the
limiting baseline penalty is zero. If $S=\{1,\ldots,p\}$, the derivative is
fixed and the limit in \eqref{eq:lasso-path-law} reduces to a Gaussian law.
In the present notation, the soft-thresholding and Lasso comparisons of
\citet{BayleJansonMackey2025} have $\lambda_N=O(\sqrt{m_N})$,
$\lambda_N\to\infty$, and $\delta_N=\Theta(1)$. The scaling in
\eqref{eq:close-tuning-scaling} selects convergent local sequences within this
close-penalty regime and includes the endpoint
$\lambda_N/\sqrt{m_N}\to0$.

\medskip\noindent\phantomsection\emph{Proofs of the three lemmas.}\enspace%
\begin{proof}[Proof of Lemma~\ref{lem:lasso-local-representation}]
Write
\[
  \widehat v_{a,j,N}
  =\sqrt{m_N}\{\widehat\beta_j(\lambda_{a,N})-\beta_0\},
\]
and define the convex function
\[
  J(u)=\sum_{r\in S}s_ru_r+\sum_{r\in S^c}|u_r|.
\]
After subtracting the objective at $\beta_0$ and multiplying by $m_N$,
the squared-error part of the local objective is exactly
\[
  \frac12u^\top\Gamma_{j,N}u-\Xi_{j,N}^\top u.
\]
The penalty contribution is
\[
  \kappa_{a,N}\sqrt{m_N}
  \{\|\beta_0+u/\sqrt{m_N}\|_1-\|\beta_0\|_1\}.
\]
Uniformly over the fixed folds and $a=1,2$, the smallest eigenvalue of
$\Gamma_{j,N}$ is bounded away from zero with probability tending to one,
$\Xi_{j,N}=O_p(1)$, and $\kappa_{a,N}=O(1)$. The reverse triangle inequality
gives
\[
  \sqrt{m_N}
  \{\|\beta_0+u/\sqrt{m_N}\|_1-\|\beta_0\|_1\}
  \ge-\|u_S\|_1+\|u_{S^c}\|_1\ge-\sqrt p\|u\|.
\]
Consequently, on an event whose probability tends to one, there is a
constant $\underline\sigma>0$ such that the complete local objective is
bounded below by
\[
  \frac{\underline\sigma}{2}\|u\|^2
  -\{\|\Xi_{j,N}\|+\kappa_{a,N}\sqrt p\}\|u\|
\]
uniformly over $a$ and $j$.
Let $F_{a,j,N}$ denote the complete local objective.
Since $F_{a,j,N}(\widehat v_{a,j,N})\le F_{a,j,N}(0)=0$,
\[
 \|\widehat v_{a,j,N}\|
 \le \frac{2}{\underline\sigma}
       \{\|\Xi_{j,N}\|+\kappa_{a,N}\sqrt p\}
\]
on this event. Hence
\begin{equation}\label{eq:lasso-local-tight}
  \max_{a=1,2}\max_{1\le j\le K}\|\widehat v_{a,j,N}\|=O_p(1).
\end{equation}
Since $p$ and $\beta_0$ are fixed, the nonzero coordinates of $\beta_0$
are bounded away from zero. Thus, on every fixed compact $u$-set and for
all large $N$,
\[
  \sqrt{m_N}
  \{\|\beta_0+u/\sqrt{m_N}\|_1-\|\beta_0\|_1\}=J(u).
\]
Let $\widetilde v_{a,j,N}$ be the unique minimizer of
\begin{equation}\label{eq:lasso-sample-local-objective}
  Q_{a,j,N}(u)
  =\frac12u^\top\Gamma_{j,N}u-\Xi_{j,N}^\top u
   +\kappa_{a,N}J(u).
\end{equation}
If $\widetilde g_{a,j,N}\in\partial J(\widetilde v_{a,j,N})$ satisfies its
KKT equation, then
\[
  \lambda_{\min}(\Gamma_{j,N})\|\widetilde v_{a,j,N}\|
  \le \|\Xi_{j,N}\|+\kappa_{a,N}\|\widetilde g_{a,j,N}\|
  \le \|\Xi_{j,N}\|+\kappa_{a,N}\sqrt p.
\]
Thus $\max_{a,j}\|\widetilde v_{a,j,N}\|=O_p(1)$. For any $\eta>0$,
choose a fixed compact ball that contains both $\widehat v_{a,j,N}$ and
$\widetilde v_{a,j,N}$ with probability at least $1-\eta-o(1)$. On that
ball $F_{a,j,N}=Q_{a,j,N}$. Minimality of $\widehat v_{a,j,N}$ for
$F_{a,j,N}$ and strong convexity of $Q_{a,j,N}$ give
\[
\begin{split}
 0
 &\ge F_{a,j,N}(\widehat v_{a,j,N})
       -F_{a,j,N}(\widetilde v_{a,j,N})\\
 &=Q_{a,j,N}(\widehat v_{a,j,N})
       -Q_{a,j,N}(\widetilde v_{a,j,N})\\
 &\ge \tfrac12\lambda_{\min}(\Gamma_{j,N})
       \|\widehat v_{a,j,N}-\widetilde v_{a,j,N}\|^2.
\end{split}
\]
Thus the two minimizers agree simultaneously over $a$ and $j$ on an
event with probability at least $1-\eta-o(1)$. Letting $\eta\downarrow0$
shows that this equality holds with probability tending to one.
The minimizer of \eqref{eq:lasso-sample-local-objective} is, by definition,
$T_{\kappa_{a,N}}^{\Gamma_{j,N}}(\Xi_{j,N})$, proving the second assertion.
\end{proof}

\begin{proof}[Proof of Lemma~\ref{lem:lasso-kkt-stability}]
With probability tending to one, $\Gamma_N$ is positive definite, so all
the minimizers in the statement are unique. On the complementary event,
quantities involving $\Gamma_N$ are defined arbitrarily.
There are finitely many candidate patterns $\iota=(A,s_A)$, with
$A\supseteq S$ and $s_A$ extending $s_S$. If $S=\varnothing$, the empty active set is
allowed, with its active-coordinate vector and inverse-matrix product
interpreted as empty, and its embedded solution equal to zero.
For a fixed candidate, the KKT solution is
\[
  \{t_\iota(\Gamma,w,c)\}_A
  =
  \Gamma_{AA}^{-1}\{w_A-cs_A\},
  \qquad
  \{t_\iota(\Gamma,w,c)\}_{A^c}=0.
\]
The strict KKT cell for this candidate is characterized explicitly by
\[
\begin{aligned}
  s_r\{t_\iota(\Gamma,w,c)\}_r&>0,
  &&r\in A\setminus S,\\
  c-\{w_r-\Gamma_{rA}t_{\iota,A}(\Gamma,w,c)\}&>0,
  &&r\in A^c,\\
  c+\{w_r-\Gamma_{rA}t_{\iota,A}(\Gamma,w,c)\}&>0,
  &&r\in A^c.
\end{aligned}
\]
Denote these finitely many left-hand sides by
\[
  q_{\iota q}(\Gamma,w,c)>0,
  \qquad q=1,\ldots,q_\iota.
\]
If $S=\{1,\ldots,p\}$, the only structural cell has no such inequalities
and the lemma follows directly from the affine formula. We therefore
continue with the nontrivial case in which the realized strict cell has at
least one defining inequality.
When $c=0$, the minimizer is
$T_0^\Sigma(w)=\Sigma^{-1}w$. Outside the boundary set specified in the
lemma, every coordinate in $S^c$ is nonzero, and hence the realized local
pattern has $A=\{1,\ldots,p\}$. Its sign inequalities are strict, and
continuity implies that this full active-set pattern persists for all
$\Gamma$ sufficiently close to $\Sigma$, all $w'$ sufficiently close to
$w$, and all sufficiently small $c'\ge0$. This gives the required cell stability at $c=0$ for the nonnegative
penalty interval $[c_N,c_N+u_N]$.
Each $q_{\iota q}$ is continuous in $(\Gamma,w,c)$ whenever $\Gamma$ is in
a sufficiently small neighborhood of $\Sigma$, because every principal
submatrix of $\Sigma$ is positive definite. At $(\Sigma,c)$, boundaries
of realized cells are contained in zero sets of these inequalities.
We use the inequalities of the realized patterns. Their actual cell
boundaries form the closed set $\mathcal B_c^\Sigma$.
Zero sets from infeasible candidates can pass through other cells'
interiors and are excluded from this set.

Fix $\eta>0$. Tightness, the hypothesis
$P(W\in\mathcal B_c^\Sigma)=0$, and finiteness of the boundary collection
allow $R<\infty$ and $\zeta>0$ to be chosen, at continuity points, so that
\[
  P\{\|W\|<R,\ \operatorname{dist}(W,\mathcal B_c^\Sigma)>3\zeta\}
  >1-\eta.
\]
Weak convergence of $W_N$ and the portmanteau theorem imply that
\[
  P\{\|W_N\|\le R,\
       \operatorname{dist}(W_N,\mathcal B_c^\Sigma)\ge2\zeta\}
  \ge1-\eta-o(1).
\]
Let
\[
  C_{\eta}
  =\{w:\|w\|\le R,\
    \operatorname{dist}(w,\mathcal B_c^\Sigma)\ge2\zeta\}.
\]
For $w\in C_\eta$, let $\iota(w)$ denote its unique strict pattern. The
sets on which $\iota(w)$ is constant are compact after intersection with
$C_\eta$, and every defining inequality is strictly positive there.
Finiteness of the patterns therefore gives the uniform KKT margin
\[
  \rho_\eta
  :=
  \min_{\iota}
  \inf_{\substack{w\in C_\eta:\\ \iota(w)=\iota}}
  \min_{1\le q\le q_\iota}q_{\iota q}(\Sigma,w,c)>0,
\]
where empty pattern-specific sets are omitted. Uniform continuity gives
$\delta>0$ such that
\[
 \inf_{w\in C_\eta}\min_{1\le q\le q_{\iota(w)}}
 q_{\iota(w)q}(\Gamma,w,c')\ge\rho_\eta/2
 \quad\text{if}\quad
 \|\Gamma-\Sigma\|_{\mathrm{op}}+|c'-c|<\delta.
\]
Moreover,
\[
 \sup_{c'\in[c_N,c_N+u_N]}
 \{\|\Gamma_N-\Sigma\|_{\mathrm{op}}+|c'-c|\}
 \le\|\Gamma_N-\Sigma\|_{\mathrm{op}}+|c_N-c|+u_N=o_p(1).
\]
Together with the probability bound for $W_N\in C_\eta$, these two
inequalities show that all
$(\Gamma_N,W_N,c')$, $c'\in[c_N,c_N+u_N]$, have the pattern of
$(\Sigma,W_N,c)$ with probability at least $1-\eta-o(1)$.

On this event, if the common pattern is $(A,s_A)$, the active-set formula
gives
\[
  \left[
  \frac{T_{c_N}^{\Gamma_N}(W_N)
  -T_{c_N+u_N}^{\Gamma_N}(W_N)}
  {u_N}
  \right]_A
  =
  \Gamma_{N,AA}^{-1}s_A,
  \qquad
  [\,\cdot\,]_{A^c}=0.
\]
The derivative formula on the corresponding limiting cell gives
\[
  \{-\dot T_c^\Sigma(W_N)\}_A=\Sigma_{AA}^{-1}s_A,
  \qquad
  \{-\dot T_c^\Sigma(W_N)\}_{A^c}=0.
\]
Because the number of possible active sets is finite and
$\Gamma_N\to_p\Sigma$,
\[
  \max_A\|\Gamma_{N,AA}^{-1}-\Sigma_{AA}^{-1}\|_{\mathrm{op}}
  \to_p0.
\]
Indeed, on $\lambda_{\min}(\Gamma_N)\ge
\lambda_{\min}(\Sigma)/2$, the inverse identity bounds this maximum by
\[
 2\lambda_{\min}(\Sigma)^{-2}\|\Gamma_N-\Sigma\|_{\rm op}.
\]
The empty active set contributes zero.
Write $E_{N,\eta}$ for the event that these KKT patterns agree. Its complement has
probability at most $\eta+o(1)$. On $E_{N,\eta}$ the norm of the
derivative error is bounded by
$\sqrt p\max_A\|\Gamma_{N,AA}^{-1}-\Sigma_{AA}^{-1}\|_{\rm op}$.
Thus for every $t>0$,
\[
\begin{split}
&P\left\{\left\|
 \frac{T_{c_N}^{\Gamma_N}(W_N)-T_{c_N+u_N}^{\Gamma_N}(W_N)}{u_N}
 +\dot T_c^\Sigma(W_N)\right\|>t\right\}\\
&\quad\le P(E_{N,\eta}^c)
 +P\left\{\sqrt p\max_A
 \|\Gamma_{N,AA}^{-1}-\Sigma_{AA}^{-1}\|_{\rm op}>t\right\}.
\end{split}
\]
The $\limsup_N$ is at most $\eta$. Letting $\eta\downarrow0$ proves
(ii), and the same event bound proves (i). A union bound gives the joint
conclusion for any fixed number of sequences.
\end{proof}

\begin{proof}[Proof of Lemma~\ref{lem:quadratic-validation-remainder}]
Squared loss gives the exact identity
\[
 a_N^{-1}d_{j,N}
 =\dotell_0^\top D_{j,N}
  +D_{j,N}^\top XX^\top(q_{1,j,N}+q_{2,j,N}).
\]
Consequently,
\[
\begin{split}
 &\Gva{j}\{a_N^{-1}\mathsf C d_{j,N}
          -\dotell_0^\top B_{j,N}\}\\
 &\quad=(\Gva{j}\dotell_0)^\top(D_{j,N}-B_{j,N})\\
 &\qquad\quad+\sqrt{n_N}\,D_{j,N}^\top
 (\Pva{j}-P)(XX^\top)(q_{1,j,N}+q_{2,j,N}).
\end{split}
\]
The finite second moment of $\dotell_0=-2X\varepsilon$ gives
\[
 \max_j|(\Gva{j}\dotell_0)^\top(D_{j,N}-B_{j,N})|
 \le \max_j\|\Gva{j}\dotell_0\|
      \max_j\|D_{j,N}-B_{j,N}\|
 =O_p(1)o_p(1)=o_p(1).
\]
The absolute value of the second term is bounded by
\[
 \sqrt{\frac{n_N}{m_N}}\,\|D_{j,N}\|
 \|(\Pva{j}-P)(XX^\top)\|_{\mathrm{op}}
 \|\sqrt{m_N}(q_{1,j,N}+q_{2,j,N})\|.
\]
Here $n_N/m_N=1/(K-1)$, the two coefficient factors are tight, and
the matrix factor is $o_p(1)$ by the law of large numbers under
$P\|X\|^2<\infty$. A union bound over the fixed folds proves the claim.
\end{proof}

\subsection{Lasso with penalties separated on the local scale}\label{app:lasso-finite-difference}

\begin{restatement}{Result in Section~5.2}{Restated from the main paper}
Retain the linear model \eqref{eq:linear-model-lasso} with fixed $p$ and
$\beta_0$, and assume $E[\|X\|^2+\varepsilon^2(1+\|X\|^2)]<\infty$.
For $a=1,2$, let the deterministic penalties $\lambda_{a,N}\ge0$ satisfy
$\lambda_{a,N}/\sqrt{m_N}\to c_a\in[0,\infty)$, with $c_1\ne c_2$.
Then
\[
 \sqrt{Nm_N}(\That^{\mathrm{las,fd}}-\Ttar^{\mathrm{las,fd}})
 \rightsquigarrow\frac1{\sqrt K}\sum_j
 U_j^\top\{T_{c_1}(\Xi_j)-T_{c_2}(\Xi_j)\},
\]
where $(U_j,H_j)$ and $\Xi_j$ are defined in
\eqref{eq:lasso-UH-defs}--\eqref{eq:Wj-lasso}.
\end{restatement}

\begin{proof}[Proof of the finite-difference limit in Section~5.2 of the main paper]\phantomsection\label{proof:finite-lasso}
The penalties $\lambda_{1,N}$ and $\lambda_{2,N}$ are taken in that order,
with $\kappa_{a,N}=\lambda_{a,N}/\sqrt{m_N}\to c_a$ and $c_1\ne c_2$.
Set $a_N=m_N^{-1/2}$ and
\[
  \Xi_{j,N}=\sqrt{m_N}\Ptr{j}\psi_0
  =\frac1{\sqrt{K-1}}
    \sum_{\ell\ne j}\Gva{\ell}\psi_0.
\]
The equality follows from $P\psi_0=0$, $m_N=(K-1)n_N$, and the fact that
the training sample is the union of the other $K-1$ validation folds.
Thus the training-coordinate approximation holds exactly with
$h_N=0$,
$\gamma_K=(K-1)^{-1/2}$, and $\Psi=\psi_0$.

Write
\[
  \widehat v_{a,j,N}
  =\sqrt{m_N}\{\widehat\beta_j(\lambda_{a,N})-\beta_0\},
  \qquad
  \Gamma_{j,N}=\Ptr{j}(XX^\top).
\]
Lemma~\ref{lem:lasso-local-representation} gives
\begin{equation}\label{eq:app-lasso-exact-map}
  \widehat v_{a,j,N}
  =T_{\kappa_{a,N}}^{\Gamma_{j,N}}(\Xi_{j,N})
\end{equation}
simultaneously over $a$ and $j$ with probability tending to one, as well as
$\max_{a,j}\|\widehat v_{a,j,N}\|=O_p(1)$.

We next replace the sample local map by its population limit. Let
$v_{a,j,N}=T_{c_a}(\Xi_{j,N})$ and
\[
  J(u)=\sum_{r\in S}s_ru_r+\sum_{r\in S^c}|u_r|.
\]
On the event in \eqref{eq:app-lasso-exact-map}, choose
$g_{a,j,N}\in\partial J(\widehat v_{a,j,N})$ and
$g^0_{a,j,N}\in\partial J(v_{a,j,N})$ satisfying
\[
\begin{split}
  \Gamma_{j,N}\widehat v_{a,j,N}-\Xi_{j,N}
  +\kappa_{a,N}g_{a,j,N}&=0,\\
  \Sigma v_{a,j,N}-\Xi_{j,N}+c_ag^0_{a,j,N}&=0.
\end{split}
\]
Put
\[
 \Delta_{a,j,N}=\widehat v_{a,j,N}-v_{a,j,N}.
\]
Subtracting the KKT equations, adding and subtracting
$\kappa_{a,N}g^0_{a,j,N}$, and taking the inner product with
$\Delta_{a,j,N}$ gives
\[
\begin{split}
  \Delta_{a,j,N}^\top\Gamma_{j,N}\Delta_{a,j,N}
  ={}&-\Delta_{a,j,N}^\top
       (\Gamma_{j,N}-\Sigma)v_{a,j,N}\\
    &-\kappa_{a,N}\Delta_{a,j,N}^\top
       (g_{a,j,N}-g^0_{a,j,N})\\
    &-(\kappa_{a,N}-c_a)
       \Delta_{a,j,N}^\top g^0_{a,j,N}.
\end{split}
\]
The monotonicity of $\partial J$ makes the middle term on the right
nonpositive. Since every subgradient of $J$ has norm at most $\sqrt p$,
\[
\begin{split}
  \lambda_{\min}(\Gamma_{j,N})\|\Delta_{a,j,N}\|
  \le{}&
  \|\Gamma_{j,N}-\Sigma\|_{\mathrm{op}}\|v_{a,j,N}\|\\
  &+|\kappa_{a,N}-c_a|\sqrt p
\end{split}
\]
whenever $\Delta_{a,j,N}\ne0$, and the inequality is trivial otherwise.
Strong convexity of the limiting criterion also gives
\[
  \|v_{a,j,N}\|
  \le\lambda_{\min}(\Sigma)^{-1}
  \{\|\Xi_{j,N}\|+c_a\sqrt p\}.
\]
The foldwise law of large numbers gives
$\max_j\|\Gamma_{j,N}-\Sigma\|_{\mathrm{op}}=o_p(1)$ and
$\min_j\lambda_{\min}(\Gamma_{j,N})$ bounded away from zero with
probability tending to one. The score vectors are jointly tight because
$K$ is fixed and $P\|\psi_0\|^2<\infty$. Hence
\begin{equation}\label{eq:app-lasso-coef-local-map}
  \max_{a=1,2}\max_{1\le j\le K}
  \|\widehat v_{a,j,N}-T_{c_a}(\Xi_{j,N})\|=o_p(1).
\end{equation}
The exceptional event in \eqref{eq:app-lasso-exact-map} has probability
$o(1)$, so the same convergence holds unconditionally.

Define
\[
  M_{\mathrm{fd}}(z,w)
  =\dotell_0(z)^\top\{T_{c_1}(w)-T_{c_2}(w)\}.
\]
For $t=T_c^\Gamma(w)$ and $t'=T_d^\Sigma(w')$, choose
$g\in\partial J(t)$ and $g'\in\partial J(t')$ from their KKT equations.
With $\Delta=t-t'$, subtraction gives
\[
 \Delta^\top\Gamma\Delta+c\Delta^\top(g-g')
 =\Delta^\top(w-w')
  -\Delta^\top(\Gamma-\Sigma)t'
  -(c-d)\Delta^\top g'.
\]
Since $\Delta^\top(g-g')\ge0$ and $\|g'\|\le\sqrt p$,
\begin{equation}\label{eq:lasso-global-continuity}
\lambda_{\min}(\Gamma)\|t-t'\|
\le\|w-w'\|+\|\Gamma-\Sigma\|_{\rm op}\|t'\|+\sqrt p\,|c-d|.
\end{equation}
Taking $\Gamma=\Sigma$ and $c=d$ proves global Lipschitz continuity
of $T_c$ in $w$, with constant $\lambda_{\min}(\Sigma)^{-1}$. Thus
\[
 \|M_{\rm fd}(\cdot,w)-M_{\rm fd}(\cdot,w')\|_2
 \le 2\|\dotell_0\|_2\lambda_{\min}(\Sigma)^{-1}\|w-w'\|.
\]
The profile is centered because $P\dotell_0=0$ and is continuous at
every score value, including KKT boundary points.

Put $q_{a,j,N}=m_N^{-1/2}\widehat v_{a,j,N}$ and
$B_{j,N}=T_{c_1}(\Xi_{j,N})-T_{c_2}(\Xi_{j,N})$.
The score vectors are tight, and the local maps have at most linear
growth, so \eqref{eq:app-lasso-coef-local-map} gives
$\max_{a,j}\|q_{a,j,N}\|=O_p(m_N^{-1/2})$ and
\[
 \max_j\|a_N^{-1}(q_{1,j,N}-q_{2,j,N})-B_{j,N}\|=o_p(1),
 \qquad \max_j\|B_{j,N}\|=O_p(1).
\]
Lemma~\ref{lem:quadratic-validation-remainder}, with $a_N=m_N^{-1/2}$,
therefore gives
\[
 \max_j\left|\Gva{j}\{a_N^{-1}\mathsf C d^{\mathrm{las,fd}}_{j,N}
 -M_{\mathrm{fd}}(\cdot,\Xi_{j,N})\}\right|=o_p(1).
\]
This verifies the validation-centered loss-profile approximation.
With $(U_j,H_j)$ and $\Xi_j$ as in
\eqref{eq:lasso-UH-defs}--\eqref{eq:Wj-lasso}, \hyperref[proof:transfer]{Theorem~1 of the main paper} gives
\[
  \sqrt{Nm_N}\{\That^{\mathrm{las,fd}}-\Ttar^{\mathrm{las,fd}}\}
  \rightsquigarrow
  \frac1{\sqrt K}\sum_{j=1}^K U_j^\top\{T_{c_1}(\Xi_j)-T_{c_2}(\Xi_j)\}.
\]
\end{proof}

The finite difference is continuous at KKT boundaries, including for a
singular score law. The limit can be degenerate, so quantile inference
requires a separate regularity check.

\subsection{Soft-thresholded OLS}\label{app:proofs-st-close}

Under an identity design covariance, thresholding the OLS coefficients
gives the same local penalty derivative as Lasso. The following argument
derives the CV limit directly from the thresholded OLS fit.

Let $\mathcal S_t(x)=\sign(x)(|x|-t)_+$, applied coordinatewise, and
set $\widehat\beta_j^{\mathrm{ST}}(\lambda)
=\mathcal S_{\lambda/m_N}(\widehat\beta_j^{\mathrm{OLS}})$.
Define the OLS fit arbitrarily when its training Gram matrix is singular.
Under the assumptions below, all training Gram matrices are invertible
with probability tending to one. We compare the fits at $\lambda_N$ and
$\lambda_N'$ from \eqref{eq:close-tuning-scaling}, in that order.

The local derivative vector is
\begin{equation}\label{eq:st-derivative}
  D_c(w)_r=
  \begin{cases}
  s_r, & r\in S,\\
  \sign(w_r)\ind\{\abs{w_r}>c\}, & r\in S^c,
  \end{cases}
\end{equation}
which equals $-\dot T_c(w)$ for $\Sigma=I_p$ away from the threshold
boundaries.

\begin{sproposition}[Close-tuning thresholded-OLS law]\label{prop:st-path}
Suppose \eqref{eq:linear-model-lasso} holds with fixed $p$ and $\beta_0$,
$\Sigma=I_p$, and
$\E[\norm{X}^2+\varepsilon^2\{1+\norm{X}^2\}]<\infty$. Let the
nonnegative penalties satisfy \eqref{eq:close-tuning-scaling}, and suppose
\[
  P\{|\Xi_{j,r}|=c\text{ for some }j\text{ and }r\in S^c\}=0,
\]
where $\Xi_j$ and the Gaussian pairs $(U_j,H_j)$ are defined in
\eqref{eq:lasso-UH-defs}--\eqref{eq:Wj-lasso}. Set
$\Xi_{j,N}=\sqrt{m_N}\Ptr{j}(X\varepsilon)$ and let $D_c$ be given by
\eqref{eq:st-derivative}. Then
\begin{equation}\label{eq:st-coef-contrast}
  \max_{1\le j\le K}
  \left\|
  \frac{m_N}{\delta_N}
  \{\widehat\beta_j^{\mathrm{ST}}(\lambda_N)
     -\widehat\beta_j^{\mathrm{ST}}(\lambda_N')\}
  -D_c(\Xi_{j,N})
  \right\|=o_p(1),
\end{equation}
and
\begin{equation}\label{eq:st-path-law}
  \frac{m_N\sqrt N}{\delta_N}
  \{\That^{\mathrm{ST}}-\Ttar^{\mathrm{ST}}\}
  \rightsquigarrow
  T_K^{\mathrm{ST}}(c)
  :=\frac1{\sqrt K}\sum_{j=1}^K U_j^\top D_c(\Xi_j).
\end{equation}
For $\Sigma=I_p$, this limit equals $T_K^{\mathrm{las}}(c)$.
\end{sproposition}

\begin{proof}[Proof of Proposition~\ref{prop:st-path}]
Write $a_N=\delta_N/m_N$, $c_N=\lambda_N/\sqrt{m_N}$, and
$u_N=\delta_N/\sqrt{m_N}$. With
$\Gamma_{j,N}=\Ptr{j}(XX^\top)$, the OLS normal equations give
\[
  V_{j,N}:=\sqrt{m_N}(\widehat\beta_j^{\mathrm{OLS}}-\beta_0)
  =\Gamma_{j,N}^{-1}\Xi_{j,N}.
\]
The law of large numbers and the joint foldwise CLT imply
$\max_j\|\Gamma_{j,N}-I_p\|_{\mathrm{op}}=o_p(1)$ and
$\max_j\|\Xi_{j,N}\|=O_p(1)$. Hence
\[
 \max_j\|V_{j,N}-\Xi_{j,N}\|
 \le\max_j\|\Gamma_{j,N}^{-1}-I_p\|_{\mathrm{op}}
       \max_j\|\Xi_{j,N}\|=o_p(1).
\]
Thresholding a vector coordinatewise at $\lambda/m_N$ changes it by
at most $\sqrt p\lambda/m_N$ in Euclidean norm. Therefore
\[
\begin{split}
 &\max_j\max_{\lambda\in\{\lambda_N,\lambda_N'\}}
       \|\widehat\beta_j^{\mathrm{ST}}(\lambda)-\beta_0\|\\
 &\qquad\le m_N^{-1/2}\max_j\|V_{j,N}\|
             +\sqrt p\,\lambda_N'/m_N
       =O_p(m_N^{-1/2}).
\end{split}
\]
Since $p$ and $\beta_0$ are fixed, all coordinates in $S$ therefore
retain their true signs and remain nonzero at both penalties with
probability tending to one. On this event, simultaneously over the fixed
folds and both local penalty levels $d\in\{c_N,c_N+u_N\}$,
\begin{equation}\label{eq:st-exact-local-map}
  \sqrt{m_N}\{\widehat\beta_j^{\mathrm{ST}}(d\sqrt{m_N})-\beta_0\}
  =R_d(V_{j,N}),
  \qquad
  R_d(v)_r=
  \begin{cases}
    v_r-ds_r,&r\in S,\\
    \mathcal S_d(v_r),&r\in S^c.
  \end{cases}
\end{equation}
The local map for the thresholded OLS fit is
$R_d(\Gamma_{j,N}^{-1}w)$. Its dependence on the sample Gram matrix
enters through the OLS coefficient error.

For $r\in S$, the contrast
$\{R_{c_N}(V_{j,N})-R_{c_N+u_N}(V_{j,N})\}_r/u_N$
is exactly $s_r$. For $r\in S^c$, it is
\[
  \frac{\mathcal S_{c_N}(V_{j,N,r})
             -\mathcal S_{c_N+u_N}(V_{j,N,r})}{u_N}.
\]
For a scalar $v$ and $u>0$, the soft-threshold formula gives
\[
\frac{\mathcal S_d(v)-\mathcal S_{d+u}(v)}u
=\frac{\sign(v)}u\int_d^{d+u}\ind\{|v|>t\}\,dt.
\]
For $S^c\ne\varnothing$ and $\eta>0$, consider the event
\[
\begin{split}
E_{N,\eta}=\bigl\{&\min_{j,r\in S^c}
          \bigl||\Xi_{j,N,r}|-c\bigr|>3\eta,\\
&\max_j\|V_{j,N}-\Xi_{j,N}\|+|c_N-c|+u_N<\eta\bigr\}.
\end{split}
\]
On this event, $|\Xi_{j,N,r}|>c$ gives
$|V_{j,N,r}|>c_N+u_N$ with the same sign, whereas
$|\Xi_{j,N,r}|<c$ gives $|V_{j,N,r}|<c_N$.
The difference quotient therefore equals $D_c(\Xi_{j,N})_r$.
The $S$ coordinates already agree identically.
For fixed $\eta$, the probability of the second restriction failing tends
to zero. The first restriction has the bound
\[
\limsup_NP(E_{N,\eta}^c)
\le P\left\{\min_{j,r\in S^c}
                     \bigl||\Xi_{j,r}|-c\bigr|\le3\eta\right\},
\]
by the closed-set Portmanteau inequality. As $\eta\downarrow0$ the
right side tends to zero by boundary avoidance, including at $c=0$.
If $S^c$ is empty the contrast identity is exact without this event.
Consequently
\[
  \max_j\left\|
  \frac{R_{c_N}(V_{j,N})-R_{c_N+u_N}(V_{j,N})}{u_N}
  -D_c(\Xi_{j,N})\right\|=o_p(1).
\]
Together with $a_N=u_N/\sqrt{m_N}$ and
\eqref{eq:st-exact-local-map}, this proves
\eqref{eq:st-coef-contrast}.

To transfer the coefficient contrast to the loss, put
$q_{1,j,N}=\widehat\beta_j^{\mathrm{ST}}(\lambda_N)-\beta_0$ and
$q_{2,j,N}=\widehat\beta_j^{\mathrm{ST}}(\lambda_N')-\beta_0$.
The root-$m_N$ error bound and \eqref{eq:st-coef-contrast}, together
with the boundedness of $D_c$, allow us to apply
Lemma~\ref{lem:quadratic-validation-remainder} with
$B_{j,N}=D_c(\Xi_{j,N})$. Thus
\[
 \max_j\left|\Gva{j}\{a_N^{-1}\mathsf C d_{j,N}^{\mathrm{ST}}
 -\dotell_0^\top D_c(\Xi_{j,N})\}\right|=o_p(1).
\]
The training-coordinate representation
$\Xi_{j,N}=(K-1)^{-1/2}\sum_{\ell\ne j}\Gva{\ell}\psi_0$
is exact. The map $D_c$ is constant on each threshold cell, and the
limiting coordinates avoid its boundaries. Hence
$w\mapsto\dotell_0^\top D_c(w)$ is $L_2(P)$-continuous at each $\Xi_j$
almost surely and is centered because $P\dotell_0=0$.
\hyperref[proof:transfer]{Theorem~1 of the main paper}, with $v=\dotell_0$,
$\Psi=\psi_0$ and $b_\eta=D_c$, proves \eqref{eq:st-path-law}.
Finally, $D_c=-\dot T_c$ off the threshold
boundaries when $\Sigma=I_p$, giving the asserted equality of limits.
\end{proof}

\section{Confidence intervals and their coverage}\label{supp:inference}

\subsection{Simulated quantiles and pointwise coverage}\label{supp:local-plugin}

A confidence interval based on a simulated limit law requires consistent
estimation of the law and its two critical values.
Theorem~\ref{thm:local-plugin} gives conditions for both steps and the
resulting sampling coverage. We measure convergence of laws by the
bounded-Lipschitz metric $d_{\BL}$, defined on p.~\pageref{app:aux-plugin}.

Use the fixed finite-dimensional loss profile of
Section~\ref{supp:local-map}, written as
\begin{equation}\label{eq:local-finite-rank}
\mathcal M_\eta(u)(z)=v(z)^\top b_\eta(u),\qquad
v\in L_2^0(P;\R^s),
\end{equation}
and put $\Omega=\Var\{(v^\top,\Psi^\top)^\top\}$. For independent
centered Gaussian pairs $(U_j,H_j)$ with this covariance, define
\begin{equation}\label{eq:local-phi}
\Phi_\eta((U_j,H_j)_j)
=K^{-1/2}\sum_j U_j^\top b_\eta
\left(h+\gamma_K\sum_{\ell\ne j}H_\ell\right).
\end{equation}
Include the unknown estimable components of $h$ among the parameters $\eta$. Discrete support and sign parameters
are given their discrete topology. The parameter space for $\eta$ is a separable metric space.
The family $(\eta,y)\mapsto\Phi_\eta(y)$ is jointly Borel measurable,
and all parameter estimates are measurable.
Let $\mathcal D_N$ be the sigma-field generated by the observations and
the partition. The auxiliary simulation randomness is independent of
$\mathcal D_N$, so the conditional simulated laws are probability
kernels. The limiting law is that of
$\mathcal T_K=\Phi_\eta((U_j,H_j)_j)$.

\begin{stheorem}[Plug-in interval for a finite-dimensional loss profile]\label{thm:local-plugin}
\statementbody
Suppose the conditions of Theorem~1 of the main paper
hold for \eqref{eq:local-finite-rank}. Let
$\widehat\Omega_N\to_p\Omega$ be symmetric nonnegative definite and
$\widehat\eta_N\to_p\eta$. For almost every centered Gaussian input $y$ with
covariance $\operatorname{diag}(\Omega,\ldots,\Omega)$, suppose
\begin{equation}\label{eq:local-extended-continuity}
\eta_n\to\eta,\ y_n\to y
\quad\Longrightarrow\quad\Phi_{\eta_n}(y_n)\to\Phi_\eta(y).
\end{equation}
Conditionally on $\mathcal D_N$, generate independent centered Gaussian pairs with
covariance $\widehat\Omega_N$, and apply $\Phi_{\widehat\eta_N}$.
The resulting conditional law converges weakly in probability to that
of $\mathcal T_K$. If its limiting $\alpha/2$ and
$1-\alpha/2$ quantiles are regular, the interval
\begin{equation}\label{eq:local-plugin-ci}
I_N(\alpha)=\left[\That-\frac{\widehat a_N}{\sqrt N}
c_{1-\alpha/2,N}^{\sharp},\quad
\That-\frac{\widehat a_N}{\sqrt N}c_{\alpha/2,N}^{\sharp}\right]
\end{equation}
has limiting sampling coverage $1-\alpha$, provided
$\widehat a_N/a_N\to_p1$. Known scales use $\widehat a_N=a_N$.
Here $F$ is the CDF of $\mathcal T_K$ and
$c_\beta=\inf\{t:F(t)\ge\beta\}$. Regularity means continuity of $F$
at $c_\beta$ and
$F(c_\beta-\epsilon)<\beta<F(c_\beta+\epsilon)$ for every
$\epsilon>0$, for both target probabilities. Empirical conditional
quantiles are also valid when the number of independent simulation draws
tends to infinity.
\end{stheorem}
\begin{proof}
Let $\mu_N$ be the conditional simulated law and $\mu$ the law of
$\mathcal T_K$. From any subsequence select a further
subsequence on which $(\widehat\Omega_N,\widehat\eta_N)\to(\Omega,\eta)$
almost surely. Fix a data outcome in this set of probability one. Using
independent standard normal vectors $E_1,\ldots,E_K$ on an auxiliary
space, define
\[
Y_N^\sharp=(\widehat\Omega_N^{1/2}E_j)_{j=1}^K,\qquad
Y=(\Omega^{1/2}E_j)_{j=1}^K.
\]
The symmetric nonnegative square-root map is continuous even at singular
matrices. Hence
\[
\|Y_N^\sharp-Y\|^2
\le\|\widehat\Omega_N^{1/2}-\Omega^{1/2}\|_{\rm op}^2
       \sum_j\|E_j\|^2\longrightarrow0
\]
for almost every auxiliary outcome. Assumption
\eqref{eq:local-extended-continuity} therefore gives
$\Phi_{\widehat\eta_N}(Y_N^\sharp)\to\Phi_\eta(Y)$
almost surely on that space. The bound, uniform over all test functions
with $\|f\|_\infty\le1$ and $\operatorname{Lip}(f)\le1$, is
\[
\begin{split}
d_{\BL}(\mu_N,\mu)
&\le E_E\left[2\wedge
 |\Phi_{\widehat\eta_N}(Y_N^\sharp)-\Phi_\eta(Y)|\right]
\longrightarrow0.
\end{split}
\]
Bounded convergence justifies the last step. Every subsequence admits
this almost-sure further subsequence, so
$d_{\BL}(\mu_N,\mu)\to_p0$ along the original sequence.

Write $F_N^\sharp$ and $F$ for the corresponding distribution functions.
Lemma~\ref{lem:quantile} yields
$c_{\beta,N}^\sharp\to_p c_\beta$ for the two stated probabilities.
Put $A_N=\{\widehat a_N>0\}$, so $P(A_N^c)\to0$ by ratio
consistency. On $A_N$, define
\[
X_N=\frac{\sqrt N(\That-\Ttar)}{\widehat a_N}
=\frac{a_N}{\widehat a_N}
  \frac{\sqrt N(\That-\Ttar)}{a_N}
\rightsquigarrow\mathcal T_K.
\]
Define $X_N=0$ on $A_N^c$. On $A_N$, the interval event equals
$\{c_{\alpha/2,N}^\sharp\le X_N\le c_{1-\alpha/2,N}^\sharp\}$, and hence
\[
\begin{split}
\bigl|P\{\Ttar\in I_N(\alpha)\}
 -P\{c_{\alpha/2,N}^\sharp\le X_N
                         \le c_{1-\alpha/2,N}^\sharp\}\bigr|
 \le P(A_N^c)=o(1).
\end{split}
\]
Continuity at a regular quantile implies $F(c_\beta)=\beta$.
The two-sided cutoff assertion of Lemma~\ref{lem:quantile} thus gives
coverage $F(c_{1-\alpha/2})-F(c_{\alpha/2})=1-\alpha$.

Suppose $B_N\to\infty$ independent conditional draws
are used and write $\widehat F_N^\sharp$ for their empirical distribution.
At any fixed $t$, conditional Bernoulli variance and Chebyshev give
\[
P\{|\widehat F_N^\sharp(t)-F_N^\sharp(t)|>\epsilon
 \mid\mathcal D_N\}\le(4B_N\epsilon^2)^{-1}.
\]
For a regular quantile choose continuity points
$s\in(c_\beta-\delta,c_\beta)$ and
$t\in(c_\beta,c_\beta+\delta)$ with $F(s)<\beta<F(t)$.
The preceding bound at these two points and
$F_N^\sharp(s)\to_p F(s)$, $F_N^\sharp(t)\to_p F(t)$ imply
\[
P\{\widehat F_N^\sharp(s)<\beta<\widehat F_N^\sharp(t)\}\to1.
\]
On this event the empirical quantile lies in $[s,t]$. Letting
$\delta\downarrow0$ proves its consistency and the same coverage result.
\end{proof}
The coverage probability averages over repeated data sets and partitions
for the random retraining target, at each fixed data-generating law.
The Gaussian covariance may be singular, and the output of the map may
have atoms even when its discontinuity set has probability zero.
Quantile regularity therefore requires a separate check. Unknown local
drifts $q$ or $h$ also require a model-specific estimation argument.
The constructions below provide these checks for each comparison.

\medskip\noindent\phantomsection\emph{Affine profiles and covariance estimation.}\enspace%
The limit in \eqref{eq:affine-covariance-law} is a polynomial of
centered Gaussian vectors. Its distribution depends on their joint
covariance $\Omega$, including the cross-covariances among the three
components of $F_N$. We therefore estimate $\Omega$, simulate independent
foldwise Gaussian vectors with that covariance, and apply the map in
\eqref{eq:TK}. The following corollary justifies this construction when
the limiting quantiles are regular. We then give a covariance estimation
criterion for applications to nested OLS and mixed ridge--OLS. Section~\ref{sec-plugin}
also gives intervals for ridge models whose penalty gap shrinks.

Given observable vectors
$\widehat\phi_{i,N}=(\widehat q_{i,N},
\widehat c_{d,i,N}^\top,\widehat\Psi_{i,N}^\top)^\top$, write
$\overline{\widehat\phi}_N=N^{-1}\sum_{i=1}^N\widehat\phi_{i,N}$ and form
\begin{equation}\label{eq:plugin-covariance}
  \widehat\Omega_N
  =N^{-1}\sum_{i=1}^N
    (\widehat\phi_{i,N}-\overline{\widehat\phi}_N)
    (\widehat\phi_{i,N}-\overline{\widehat\phi}_N)^\top.
\end{equation}
The same simulation applies to any symmetric nonnegative definite
estimator that is consistent for $\Omega$.

Conditionally on $\mathcal D_N$, generate independent centered Gaussian pairs
$(U_j^\sharp,H_j^\sharp)$, $j=1,\ldots,K$, with stacked covariance
$\widehat\Omega_N$, where $U_j^\sharp\in\R^{p+1}$ and
$H_j^\sharp\in\R^p$. The first coordinate of $U_j^\sharp$ represents the fluctuation of the reference loss difference, and its remaining coordinates represent the validation
fluctuation of $c_{d,N}$.
Writing $(u)_{2:p+1}$ for the vector of coordinates $2,\ldots,p+1$,
apply the polynomial map
\begin{equation}\label{eq:Tsharp}
\begin{aligned}
  T_{K,N}^\sharp
  &=\frac1{\sqrt K}\sum_{j=1}^K (U_j^\sharp)_1\\
  &\quad+\frac1{K-1}\sum_{j\ne\ell}
       \{(U_j^\sharp)_{2:p+1}\}^\top H_\ell^\sharp.
\end{aligned}
\end{equation}
Let $c_{\beta,N}^\sharp$ denote the conditional $\beta$-quantile of
$T_{K,N}^\sharp$ and define
\begin{equation}\label{eq:ho-ci}
  I_{\mathrm{ho},N}(\alpha)
  =\left[\That-\frac{c_{1-\alpha/2,N}^\sharp}{N},
  \That-\frac{c_{\alpha/2,N}^\sharp}{N}\right].
\end{equation}
Here the conditional quantiles refer to the exact conditional distribution of $T_{K,N}^\sharp$.
They may be replaced by empirical Monte Carlo quantiles when the number of
draws tends to infinity.

\begin{scorollary}[Validity of the Gaussian-polynomial plug-in interval]
\label{thm:plugin}
Suppose Assumptions~\ref{ass:validation-linearization},
\ref{ass:second-order-one-step} and~\ref{ass:affine-covariance} hold. Suppose
also that $\widehat\Omega_N\to_p\Omega$ and that
$\widehat\Omega_N$ is symmetric nonnegative definite with probability
tending to one. Suppose further that the $\alpha/2$ and $1-\alpha/2$
quantiles of $T_K(\Omega)$ are regular. Specifically, writing $F_T$
for its distribution function and
$c_\beta=\inf\{x:F_T(x)\ge\beta\}$, regularity
means that $F_T$ is continuous at $c_\beta$ and
$F_T(c_\beta-\epsilon)<\beta<F_T(c_\beta+\epsilon)$ for every
$\epsilon>0$ and $\beta\in\{\alpha/2,1-\alpha/2\}$. Then the interval
in \eqref{eq:ho-ci} satisfies
\[
  P\{\Ttar\in I_{\mathrm{ho},N}(\alpha)\}\to1-\alpha.
\]
\end{scorollary}

Covariance consistency gives convergence of the conditional simulated law.
Quantile regularity then gives convergence of the critical values. It
excludes a jump or a flat segment at either target probability. A point-mass
limit in the doubly degenerate regime therefore requires a finer
model-specific approximation.

\begin{proof}[Proof of Corollary~\ref{thm:plugin}]
First define the simulation on the exceptional samples on which the
estimated matrix is not symmetric nonnegative definite. Put
\[
 \mathcal A_N=\{\widehat\Omega_N=\widehat\Omega_N^\top,
                        \ \widehat\Omega_N\succeq0\},
 \qquad
 \widetilde\Omega_N=
 \begin{cases}
   \widehat\Omega_N,&\mathcal A_N,\\
   0,&\mathcal A_N^c.
 \end{cases}
\]
Then $P(\mathcal A_N^c)\to0$ and
$\widetilde\Omega_N\to_p\Omega$. Use $\widetilde\Omega_N$ for simulation
on every sample. It agrees with the specified construction on
$\mathcal A_N$, and changing the interval on its complement changes any
coverage probability by at most $P(\mathcal A_N^c)=o(1)$.

The conditional simulation in \eqref{eq:Tsharp} applies a fixed continuous
polynomial to independent Gaussian fold vectors with covariance
$\widetilde\Omega_N$. Since $\widetilde\Omega_N\to_p\Omega$,
Lemma~\ref{lem:gaussian-plugin}, applied to the stacked covariance
$I_K\otimes\widetilde\Omega_N$ and this polynomial, gives
\[
 d_{\BL}\left[
 \mathcal L\{T_{K,N}^\sharp\mid\mathcal D_N\},
 \mathcal L\{T_K(\Omega)\}\right]\to_p0.
\]
The polynomial is continuous everywhere, including on the support of a
singular Gaussian law. Quantile regularity and Lemma~\ref{lem:quantile}
therefore imply
$c_{\beta,N}^\sharp\to_p c_\beta$ for
$\beta\in\{\alpha/2,1-\alpha/2\}$.
By \eqref{eq:affine-covariance-law},
$N(\That-\Ttar)\rightsquigarrow T_K(\Omega)$, and the interval event is
\[
 \{\Ttar\in I_{\mathrm{ho},N}(\alpha)\}
 =\{c_{\alpha/2,N}^\sharp\le N(\That-\Ttar)
                       \le c_{1-\alpha/2,N}^\sharp\}.
\]
The two-sided cutoff conclusion of Lemma~\ref{lem:quantile} gives
coverage $1-\alpha$. Independent conditional Monte Carlo quantiles have
the same limits when the number of draws tends to infinity, by the
bracketing argument in the proof of Theorem~\ref{thm:local-plugin}.
\end{proof}

Covariance consistency must be verified from observable quantities.
For comparisons admitting fixed $L_2$ limits, the next proposition gives
a sufficient criterion through two $L_2$ approximations. The
deterministic shift $b_N$ permits an uncentered population surrogate because
sample covariance is invariant to such shifts.

\begin{sproposition}[Empirical covariance plug-in criterion]
\label{prop:plugin-cov-criterion}
\statementbody
Let $\phi=(q,c_d^\top,\Psi^\top)^\top\in
L_2(P;\R^{1+2p})$. Suppose there exist deterministic measurable maps
$\phi_N^\circ:\mathcal Z\to\R^{1+2p}$ and vectors
$b_N\in\R^{1+2p}$ such that, for observable vectors
$\widehat\phi_{i,N}$,
\begin{align}
  \|\phi_N^\circ-b_N-\phi\|_{L_2(P)}&\to0,
  \label{eq:plugin-population-L2}\\
  \frac1N\sum_{i=1}^N
  \|\widehat\phi_{i,N}-\phi_N^\circ(Z_i)\|^2&=o_p(1).
  \label{eq:plugin-empirical-L2}
\end{align}
Then the sample covariance \eqref{eq:plugin-covariance} is symmetric
nonnegative definite and satisfies $\widehat\Omega_N\to_p\Var\{\phi(Z)\}$. Hence it meets
the covariance condition in Corollary~\ref{thm:plugin} whenever $\Var\{\phi(Z)\}=\Omega$,
as is the case under Assumption~\ref{ass:local-object-convergence} with the corresponding limiting functions.
\end{sproposition}

Condition~\eqref{eq:plugin-population-L2} gives covariance convergence
for a deterministic population surrogate. Condition~\eqref{eq:plugin-empirical-L2}
controls the error from replacing that surrogate by observable estimates.
In smooth fixed-dimensional models, a consistent parameter estimate
and a common $L_2(P)$ envelope can verify the latter condition.
For example, suppose
$\phi_N^\circ(z)=\Phi_N(z;\eta_N)$ and
$\widehat\phi_{i,N}=\Phi_N(Z_i;\widehat\eta_N)$, where
$\|\widehat\eta_N-\eta_N\|=o_p(1)$. If, with probability tending to one,
the following bound holds for all $z$,
\[
  \|\Phi_N(z;\widehat\eta_N)-\Phi_N(z;\eta_N)\|
  \le C\|\widehat\eta_N-\eta_N\|H(z),
  \qquad PH^2<\infty,
\]
then \eqref{eq:plugin-empirical-L2} follows from $\Pn H^2=O_p(1)$. This route
applies to consistently estimated score, derivative, and influence-function
blocks under a common $L_2(P)$ envelope, including those from regular
finite-dimensional $M$-estimators and smooth penalized $M$-estimators.

Estimating the normalized centered loss difference $q_N$ requires separate
care. Neither Assumption~\ref{ass:affine-covariance} nor the sufficient
fixed-function limits in Assumption~\ref{ass:local-object-convergence}
make this block observable. If a root-$N$ consistent estimate of the population center
is substituted directly, a putative estimate of $\sqrt N \mathsf C d_{0,N}$ typically retains
\(
  c_{d,N}(Z)^\top
  \sqrt N(\widehat\vartheta_N^\star-\vartheta_N^\star)
  .
\)
This random term can persist in empirical $L_2$. Its dependence on
$Z$ also prevents its removal by the deterministic shift $b_N$.
Inference with an unknown root-$N$ local drift therefore requires
additional identifying structure or a construction that accounts for its
uncertainty.

\begin{proof}[Proof of Proposition~\ref{prop:plugin-cov-criterion}]
Set
\[
  V_{i,N}=\phi_N^\circ(Z_i)-b_N,
  \qquad
  \widehat V_{i,N}=\widehat\phi_{i,N}-b_N,
  \qquad
  \phi_i=\phi(Z_i).
\]
By \eqref{eq:plugin-population-L2}, for every $\epsilon>0$,
\[
 P\left\{\frac1N\sum_{i=1}^N\|V_{i,N}-\phi_i\|^2>\epsilon\right\}
 \le\epsilon^{-1}P\|\phi_N^\circ-b_N-\phi\|^2\longrightarrow0.
\]
Also, the weak law gives
$N^{-1}\sum_i\|\phi_i\|^2=O_p(1)$. Hence the empirical second
moments of $V_{i,N}$ are $O_p(1)$, and
\eqref{eq:plugin-empirical-L2} gives the same conclusion for
$\widehat V_{i,N}$.

For vectors $u_1,\ldots,u_N$, write
\[
  S_N(u)=\frac1N\sum_{i=1}^N
  (u_i-\overline u)(u_i-\overline u)^\top.
\]
For $D_i=u_i-v_i$,
$u_iu_i^\top-v_iv_i^\top=D_iu_i^\top+v_iD_i^\top$.
The operator norm of a rank-one matrix is the product of its vector norms.
Consequently, with $\|u\|_N=(N^{-1}\sum_i\|u_i\|^2)^{1/2}$,
\[
\begin{split}
\left\|N^{-1}\sum_i(u_iu_i^\top-v_iv_i^\top)\right\|_{\rm op}
&\le\|u-v\|_N(\|u\|_N+\|v\|_N),\\
\|\overline u\overline u^\top-\overline v\overline v^\top\|_{\rm op}
&\le\|\overline u-\overline v\|(\|\overline u\|+\|\overline v\|)\\
&\le\|u-v\|_N(\|u\|_N+\|v\|_N).
\end{split}
\]
Subtracting the mean outer products proves
\begin{equation}\label{eq:sample-covariance-stability}
\begin{aligned}
  \|S_N(u)-S_N(v)\|_{\mathrm{op}}
  &\le
  2\left\{\frac1N\sum_{i=1}^N\|u_i-v_i\|^2\right\}^{1/2}\\
  &\quad\times
  \left[
    \left\{\frac1N\sum_{i=1}^N\|u_i\|^2\right\}^{1/2}
    +
    \left\{\frac1N\sum_{i=1}^N\|v_i\|^2\right\}^{1/2}
  \right].
\end{aligned}
\end{equation}
Applying this bound first to $(\widehat V_{i,N},V_{i,N})$ and then to
$(V_{i,N},\phi_i)$ yields
\[
  \|S_N(\widehat V)-S_N(\phi)\|_{\mathrm{op}}=o_p(1).
\]
The weak law applied entrywise to $\phi_i$ and
$\phi_i\phi_i^\top$ gives
$S_N(\phi)\to_p\Var\{\phi(Z)\}$. Finally,
$S_N(\widehat V)=S_N(\widehat\phi)=\widehat\Omega_N$ because sample
covariance is invariant to the shift $b_N$. Symmetry follows from the
definition, and, for every deterministic vector $w$,
\[
 w^\top\widehat\Omega_N w
 =\frac1N\sum_{i=1}^N
   \{w^\top(\widehat\phi_{i,N}-\overline{\widehat\phi}_N)\}^2\ge0.
\]
Thus the estimated covariance is nonnegative definite on every sample.
\end{proof}

\medskip\noindent\phantomsection\label{app:aux-plugin}\emph{Conditional Gaussian laws and quantile convergence.}\enspace%
The next two lemmas justify the steps from an estimated Gaussian covariance
to a simulated law and from its quantiles to coverage.

For probability measures $\mu$ and $\nu$ on a Euclidean space, define the
bounded-Lipschitz metric by
\[
  d_{\BL}(\mu,\nu)
  =
  \sup_{\substack{\|f\|_\infty\le1\\
                  \operatorname{Lip}(f)\le1}}
  \left|\int f\,d\mu-\int f\,d\nu\right|,
  \qquad
  \operatorname{Lip}(f)
  =\sup_{x\ne y}\frac{|f(x)-f(y)|}{\|x-y\|}.
\]
By a slight abuse of notation, $d_{\BL}(F_1,F_2)$ denotes the same metric
between the probability measures induced by distribution functions
$F_1$ and $F_2$.

\begin{slemma}[Conditional Gaussian plug-in transfer]\label{lem:gaussian-plugin}
Fix a symmetric nonnegative
definite matrix $\Omega\in\R^{d\times d}$ and let
$Y\sim N_d(0,\Omega)$. Let $\widehat\Omega_N$ be a
$\mathcal D_N$-measurable symmetric matrix such that
$\widehat\Omega_N\to_p\Omega$ and
$P(\widehat\Omega_N\succeq0)\to1$. On the exceptional event where
$\widehat\Omega_N$ is not nonnegative definite, redefine it to be the
zero matrix, an asymptotically immaterial modification. Conditional
on $\mathcal D_N$, let
$Y_N^\sharp\sim N_d(0,\widehat\Omega_N)$.

Let $\Phi:\R^d\to\R$ be Borel measurable and continuous outside a
closed set $D_\Phi$ satisfying $P(Y\in D_\Phi)=0$. Let
$\Phi_N$ be a possibly data-dependent map from $\R^d$ to $\R$, jointly
measurable in the data and its argument. Suppose that, for every compact
$C\subset\R^d$ and every $\epsilon>0$,
\[
  \sup_{y\in C:\,\operatorname{dist}(y,D_\Phi)\ge\epsilon}
  |\Phi_N(y)-\Phi(y)|\to_p0.
\]
Then
\[
  d_{\BL}\{\mathcal L(\Phi_N(Y_N^\sharp)\mid\mathcal D_N),
             \mathcal L(\Phi(Y))\}\to_p0 .
\]
\end{slemma}

\begin{proof}[Proof of Lemma~\ref{lem:gaussian-plugin}]
Let $R_N=\widehat\Omega_N^{1/2}$ and $R=\Omega^{1/2}$ be symmetric
nonnegative square roots after the stated replacement on exceptional events.
Continuity of the square-root map gives
$\|R_N-R\|_{\mathrm{op}}\to_p0$. If $\xi$ is standard normal and
independent of $\mathcal D_N$, then $R_N\xi$ has the conditional law of
$Y_N^\sharp$, while $R\xi$ has the law of $Y$. We prove the result using
this coupling.

Fix $L<\infty$ and $\epsilon>0$, and define
\[
  C_{L,\epsilon}
  =
  \{y:\|y\|\le L+1,\
       \operatorname{dist}(y,D_\Phi)\ge\epsilon\}.
\]
This set is compact because $D_\Phi$ is closed. Since $\Phi$ is continuous
on $D_\Phi^c$, it is uniformly continuous on $C_{L,\epsilon}$. Let
\[
  \omega_{L,\epsilon}(t)
  =
  \sup_{\substack{x,y\in C_{L,\epsilon}:\\ \|x-y\|\le t}}
  |\Phi(x)-\Phi(y)|;
\]
then $\omega_{L,\epsilon}(t)\downarrow0$ as $t\downarrow0$. Also put
\[
  A_{N,L,\epsilon}
  =
  \sup_{y\in C_{L,\epsilon}}
  |\Phi_N(y)-\Phi(y)|=o_p(1).
\]

For $0<t<\min(\epsilon,1)$, consider the event
\[
  B_{N,L,\epsilon,t}
  =
  \{\|R\xi\|\le L,\
    \operatorname{dist}(R\xi,D_\Phi)>2\epsilon,\
    \|(R_N-R)\xi\|\le t\}.
\]
On this event,
\[
  \|R_N\xi\|
  \le \|R\xi\|+\|(R_N-R)\xi\|
  \le L+t\le L+1,
\]
and, since distance to a set is $1$-Lipschitz,
\[
  \operatorname{dist}(R_N\xi,D_\Phi)
  \ge \operatorname{dist}(R\xi,D_\Phi)-\|(R_N-R)\xi\|
  >2\epsilon-t\ge\epsilon.
\]
Together with the defining restrictions on $R\xi$, this shows that both
$R\xi$ and $R_N\xi$ belong to $C_{L,\epsilon}$. Adding and subtracting
$\Phi(R_N\xi)$ therefore gives
\[
\begin{split}
  |\Phi_N(R_N\xi)-\Phi(R\xi)|
  &\le |\Phi_N(R_N\xi)-\Phi(R_N\xi)|+|\Phi(R_N\xi)-\Phi(R\xi)|\\
  &\le A_{N,L,\epsilon}+\omega_{L,\epsilon}(t).
\end{split}
\]
Furthermore, conditionally on $\mathcal D_N$,
\[
  P_\xi\{\|(R_N-R)\xi\|>t\}
  \le t^{-1}\|R_N-R\|_{\mathrm{op}}E\|\xi\|=o_p(1).
\]
It follows that
\[
\begin{split}
  &E_\xi\!\left[
    1\wedge|\Phi_N(R_N\xi)-\Phi(R\xi)|
  \right]\\
  \le \; &
  A_{N,L,\epsilon}+\omega_{L,\epsilon}(t)
  +P\{\|R\xi\|>L\}
  +P\{\operatorname{dist}(R\xi,D_\Phi)\le2\epsilon\}+
  P_\xi\{\|(R_N-R)\xi\|>t\}.
\end{split}
\]
First let $N\to\infty$, then $t\downarrow0$, $L\uparrow\infty$, and
$\epsilon\downarrow0$. The two deterministic probabilities vanish in
these limits because $R\xi$ is tight, $D_\Phi$ is closed, and
$P(R\xi\in D_\Phi)=0$. Thus the conditional expectation on the left is
$o_p(1)$.

For every $f$ with $\|f\|_\infty\le1$ and
$\operatorname{Lip}(f)\le1$, the coupling gives
\[
\begin{split}
  &\left|
  E_\xi f\{\Phi_N(R_N\xi)\}
  -E_\xi f\{\Phi(R\xi)\}
  \right|\le
  E_\xi\!\left[
  2\wedge|\Phi_N(R_N\xi)-\Phi(R\xi)|
  \right]\\
  \le \; &
  2E_\xi\!\left[
  1\wedge|\Phi_N(R_N\xi)-\Phi(R\xi)|
  \right]=o_p(1).
\end{split}
\]
The bound does not depend on $f$, so taking the supremum over the
bounded-Lipschitz class proves the asserted convergence.
\end{proof}

\begin{slemma}[Quantile and cutoff transfer]\label{lem:quantile}
Let $F_N$ be random distribution functions and let $F$ be the distribution
function of $X$. If the corresponding laws satisfy
$d_{\BL}(F_N,F)\to_p0$, then $F_N(t)\to_p F(t)$ at every continuity point
$t$ of $F$. Consequently, for $0<\beta<1$, if
\[
  c_{\beta,N}=\inf\{x:F_N(x)\ge\beta\},
  \qquad
  c_\beta=\inf\{x:F(x)\ge\beta\},
\]
and $F(c_\beta-\epsilon)<\beta<F(c_\beta+\epsilon)$ for every
$\epsilon>0$, then $c_{\beta,N}\to_p c_\beta$.

In addition, let $X_N\rightsquigarrow X$ and let $c_N$ be random variables
with $c_N\to_p c$. If $F$ is continuous at $c$, then
\[
  P\{X_N\le c_N\}\to P\{X\le c\}.
\]
If $a_N\to_p a$ and $b_N\to_p b$, where $a\le b$ and $F$ is
continuous at both endpoints, then
\[
 P\{a_N\le X_N\le b_N\}\to F(b)-F(a).
\]
\end{slemma}

\begin{proof}[Proof of Lemma~\ref{lem:quantile}]
We first prove the claim about the distribution function. Fix a continuity point $t$
of $F$ and $\eta>0$. Choose $\delta>0$ such that
$F(t+\delta)-F(t-\delta)<\eta$. Let $f_-$ and $f_+$ be bounded Lipschitz
functions satisfying
\[
  \ind\{x\le t-\delta\}\le f_-(x)\le \ind\{x\le t\}
  \le f_+(x)\le \ind\{x\le t+\delta\}.
\]
Their bounded-Lipschitz norms depend only on $\delta$. Hence, because
$d_{\BL}(F_N,F)\to_p0$,
\[
  \int f_-\,dF_N-\int f_-\,dF\to_p0,
  \qquad
  \int f_+\,dF_N-\int f_+\,dF\to_p0.
\]
Together with the bracketing display, this gives
\[
  F(t-\delta)+o_p(1)\le F_N(t)\le F(t+\delta)+o_p(1).
\]
Letting $\delta\downarrow0$ along continuity points gives
$F_N(t)\to_pF(t)$.

For quantiles, fix $\epsilon>0$. Since
$F(c_\beta-\epsilon/2)<\beta<F(c_\beta+\epsilon/2)$, choose continuity
points
$s_\epsilon\in(c_\beta-\epsilon,c_\beta-\epsilon/2)$ and
$t_\epsilon\in(c_\beta+\epsilon/2,c_\beta+\epsilon)$ such that
$F(s_\epsilon)<\beta<F(t_\epsilon)$. The preceding paragraph gives
\[
  P\{F_N(s_\epsilon)\ge\beta\}\to0,
  \qquad
  P\{F_N(t_\epsilon)<\beta\}\to0.
\]
The first event contains $\{c_{\beta,N}\le c_\beta-\epsilon\}$, while the
second contains $\{c_{\beta,N}>c_\beta+\epsilon\}$. Hence
$c_{\beta,N}\to_p c_\beta$.

It remains to prove the cutoff transfer. Fix $\epsilon>0$ such that
$c-\epsilon$ and $c+\epsilon$ are continuity points of $F$. Then
\[
  P\{X_N\le c_N\}
  \le P\{X_N\le c+\epsilon\}+P\{|c_N-c|>\epsilon\},
\]
and
\[
  P\{X_N\le c_N\}
  \ge P\{X_N\le c-\epsilon\}-P\{|c_N-c|>\epsilon\}.
\]
Taking upper and lower limits and using weak convergence at
$c-\epsilon$ and $c+\epsilon$, then letting $\epsilon\downarrow0$ through
continuity points, gives $P\{X_N\le c_N\}\to F(c)$.

For the two-sided assertion, let
$E_{N,\epsilon}=\{|a_N-a|\le\epsilon,\ |b_N-b|\le\epsilon\}$.
Its probability tends to one. If $a<b$, choose
$0<\epsilon<(b-a)/2$ with all four shifted endpoints continuity
points of $F$. On $E_{N,\epsilon}$,
\[
 \{a+\epsilon\le X_N\le b-\epsilon\}
 \subset\{a_N\le X_N\le b_N\}
 \subset\{a-\epsilon\le X_N\le b+\epsilon\}.
\]
Weak convergence gives the resulting bounds
\[
\begin{split}
 F(b-\epsilon)-F(a+\epsilon)
 &\le\liminf_NP\{a_N\le X_N\le b_N\}\\
 &\le\limsup_NP\{a_N\le X_N\le b_N\}
 \le F(b+\epsilon)-F(a-\epsilon).
\end{split}
\]
Let $\epsilon\downarrow0$ through the chosen continuity points.
If $a=b$, the upper inclusion suffices because its bound tends
to $F(a)-F(a)=0$. This proves the assertion even if the random
endpoints are occasionally reversed, without subtracting probabilities
of events that need not be nested.
\end{proof}

\subsection{Wald and plug-in intervals for OLS and ridge}\label{sec-plugin}\label{app:proofs-plugin}

For the first-order Gaussian limit, the unknown scale is the standard
deviation of the reference loss difference. The other intervals use the
\hyperref[prop:nested-plugin]{estimated quadratic law at the nested OLS null},
the \hyperref[prop:mixed-ridge-ols-plugin]{mixed law for full ridge versus reduced OLS}
or the \hyperref[prop:ridge-plugin]{estimated loss derivative for nearby ridge penalties}.

\medskip\noindent\phantomsection\emph{First-order Wald interval.}\enspace%
For a nonnegative estimator $\widehat\sigma_{\mathrm{fo},N}$ of $\sigma_N$,
let $I_{\mathrm{fo},N}(\alpha)$ be the Wald interval centered at $\That$
with half-width $z_{1-\alpha/2}\widehat\sigma_{\mathrm{fo},N}/\sqrt N$,
where $z_\beta$ is the standard normal $\beta$-quantile and $0<\alpha<1$.

\begin{scorollary}[First-order Wald interval]\label{cor:wald}
Under the assumptions of Corollary~\ref{cor:first-clt}, suppose in addition that
$\widehat\sigma_{\mathrm{fo},N}/\sigma_N\to_p1$ and that
$\widehat\sigma_{\mathrm{fo},N}>0$ with probability tending to one. Then
\[
  P\{\Ttar\in I_{\mathrm{fo},N}(\alpha)\}\to1-\alpha.
\]
\end{scorollary}

\begin{sremark}[First-order variance estimation]\label{rem:within-fold}
For the within-fold estimator of \citet{BayleBayleJansonMackey2020},
$\widehat\sigma_{\mathrm{fo},N}^2=K^{-1}\sum_j\widehat V_{j,N}$, where
$\widehat V_{j,N}$ is the sample variance of the loss differences on
validation fold $j$ with divisor $n_N-1$. Let
$V_{j,N}=P\{d_{j,N}-P d_{j,N}\}^2$, with $P$ integrating over a new
test observation conditional on the fit. Since $K$ is fixed, ratio
consistency follows if
\[
  \max_{1\le j\le K}\left|\frac{V_{j,N}}{\sigma_N^2}-1\right|\to_p0,
  \qquad
  \max_{1\le j\le K}
  \frac{|\widehat V_{j,N}-V_{j,N}|}{\sigma_N^2}\to_p0.
\]
Indeed,
\[
 \left|\frac{\widehat\sigma_{\mathrm{fo},N}^2}{\sigma_N^2}-1\right|
 \le\max_j\left|\frac{V_{j,N}}{\sigma_N^2}-1\right|
   +\max_j\frac{|\widehat V_{j,N}-V_{j,N}|}{\sigma_N^2}
 \to_p0.
\]
The first condition requires retraining to preserve the leading variance
of the loss difference. The second controls the conditional sample-variance
error relative to $\sigma_N^2$. When $\sigma_N$ is bounded away from zero,
an ordinary conditional law of large numbers can suffice. A shrinking
$\sigma_N$ requires error control at that shrinking scale. If either
condition fails, foldwise retraining can change the leading variance, so
the appropriate variance estimator must be derived from the relevant
limit law \citep{BengioGrandvalet2004}.
\end{sremark}

\begin{proof}[Proof of Corollary~\ref{cor:wald}]\label{app:proof-wald}
Put $E_N=\{\widehat\sigma_{\mathrm{fo},N}>0\}$ and define $S_N=0$
on $E_N^c$. On $E_N$, set
\[
  S_N=\frac{\sqrt N(\That-\Ttar)}{\widehat\sigma_{\mathrm{fo},N}}
  =\frac{\sqrt N(\That-\Ttar)}{\sigma_N}
   \frac{\sigma_N}{\widehat\sigma_{\mathrm{fo},N}}.
\]
Ratio consistency, Corollary~\ref{cor:first-clt}, and $P(E_N^c)\to0$
give $S_N\rightsquigarrow N(0,1)$ by Slutsky's theorem.
On the event $E_N$, the inclusion
$\Ttar\in I_{\mathrm{fo},N}(\alpha)$ is equivalent to
\[
  z_{\alpha/2}\le S_N\le z_{1-\alpha/2},
\]
where $z_\beta$ denotes the $\beta$-quantile of the standard normal distribution.
Consequently,
\[
 \left|P\{\Ttar\in I_{\mathrm{fo},N}(\alpha)\}
       -P\{z_{\alpha/2}\le S_N\le z_{1-\alpha/2}\}\right|
 \le P(E_N^c)\to0.
\]
The standard normal distribution is continuous at both endpoints, so
\[
  P\{\Ttar\in I_{\mathrm{fo},N}(\alpha)\}\to
  \Phi(z_{1-\alpha/2})-\Phi(z_{\alpha/2})=1-\alpha .
\]
\end{proof}

\medskip\noindent\phantomsection\emph{Nested OLS.}\enspace%
At the nested OLS null, $q$ is known to be zero,
so only the gradient and influence functions must be estimated. Set
$\widehat\Sigma_X=\Pn(XX^\top)$ and
$\widehat\Sigma_W=\Pn(WW^\top)$. To keep the empirical fits defined on
every sample, use the asymptotically negligible stabilizers
$\widehat A_X=\widehat\Sigma_X+N^{-1}I_{p_0+p_1}$ and
$\widehat A_W=\widehat\Sigma_W+N^{-1}I_{p_0}$, and let
$\widehat\beta=\widehat A_X^{-1}\Pn(XY)$ and
$\widehat\gamma=\widehat A_W^{-1}\Pn(WY)$. With residuals
$\widehat\varepsilon_{1i}=Y_i-X_i^\top\widehat\beta$ and
$\widehat\varepsilon_{2i}=Y_i-W_i^\top\widehat\gamma$, define
\begin{equation}\label{eq:nested-plugin-blocks}
\begin{aligned}
  \widehat q_{i,N}&=0,\\
  \widehat c_{d,i,N}
  &=\{-2X_i\widehat\varepsilon_{1i},
       2W_i\widehat\varepsilon_{2i}\}^\top,\\
  \widehat\Psi_{i,N}
  &=\{(\widehat A_X^{-1}X_i\widehat\varepsilon_{1i})^\top,
       (\widehat A_W^{-1}W_i\widehat\varepsilon_{2i})^\top\}^\top.
\end{aligned}
\end{equation}
Use these blocks in \eqref{eq:plugin-covariance}, generate the Gaussian
vectors in \eqref{eq:Tsharp}, and take their polynomial quantiles in
\eqref{eq:ho-ci}.

\begin{sproposition}[Feasible plug-in interval at the nested OLS null]
\label{prop:nested-plugin}
Under the conditions of Proposition~\ref{prop:nested-null}, the sample
covariance \eqref{eq:plugin-covariance} formed from
\eqref{eq:nested-plugin-blocks} satisfies the covariance condition in
Corollary~\ref{thm:plugin}. If
$\Omega_V\ne0$, every quantile of $\mathcal Q_K^{\rm nest}$ at a
probability in $(0,1)$ is regular, and
$P\{\Ttar\in I_{\mathrm{ho},N}(\alpha)\}\to1-\alpha$.
\end{sproposition}

\begin{proof}[Proof of Proposition~\ref{prop:nested-plugin}]
The weak law and positive definiteness of $\Sigma_X$ and $\Sigma_W$ give
\[
  \widehat A_X^{-1}\to_p\Sigma_X^{-1},
  \qquad
  \widehat A_W^{-1}\to_p\Sigma_W^{-1}.
\]
The normal equations and the nested-null model imply
\begin{align*}
  \widehat\beta-\beta^\star
  &=\widehat A_X^{-1}
    \{\Pn(X\varepsilon)-N^{-1}\beta^\star\},\\
  \widehat\gamma-\gamma_0
  &=\widehat A_W^{-1}
    \{\Pn(W\varepsilon)-N^{-1}\gamma_0\}.
\end{align*}
The weighted second-moment condition and Chebyshev's inequality therefore
give
\begin{equation}\label{eq:nested-plugin-coefficient-rate}
  \|\widehat\beta-\beta^\star\|
  +\|\widehat\gamma-\gamma_0\|=O_p(N^{-1/2}).
\end{equation}

We will use one consequence of the finite design second moment. Put
$R_i=\|X_i\|^2$. For every $\epsilon>0$, the union bound and the
integrability of $R_i$ give
\[
P\{\max_{i\le N}R_i>\epsilon N\}
\le NP(R_1>\epsilon N)
\le\epsilon^{-1}E[R_1\ind\{R_1>\epsilon N\}]\longrightarrow0.
\]
Thus $N^{-1}\max_iR_i\to_p0$, while $\Pn R=O_p(1)$. Hence
\begin{equation}\label{eq:nested-plugin-fourth-sample}
  \Pn\|X\|^4
  \le \max_i\|X_i\|^2\Pn\|X\|^2=o_p(N).
\end{equation}
Let $\delta_\beta=\widehat\beta-\beta^\star$ and
$\delta_\gamma=\widehat\gamma-\gamma_0$. From
\eqref{eq:nested-plugin-blocks} and
\eqref{eq:nested-null-gradient},
\[
  \Pn\|\widehat c_{d,N}-c_d\|^2
  \le C(\|\delta_\beta\|^2+\|\delta_\gamma\|^2)
       \Pn\|X\|^4=o_p(1).
\]

For the full-model influence block,
\[
\begin{aligned}
  \widehat A_X^{-1}X\widehat\varepsilon_1
  -\Sigma_X^{-1}X\varepsilon
  ={}&(\widehat A_X^{-1}-\Sigma_X^{-1})X\varepsilon
      -\widehat A_X^{-1}XX^\top\delta_\beta,
\end{aligned}
\]
and the reduced block has the same form with $X$ replaced by $W$.
Consequently,
\begin{align*}
  \Pn\|\widehat\Psi_N-\Psi\|^2
  &\le o_p(1)\Pn\{\varepsilon^2\|X\|^2\}
      +O_p(1)(\|\delta_\beta\|^2+\|\delta_\gamma\|^2)
       \Pn\|X\|^4\\
  &=o_p(1).
\end{align*}
Together with $\widehat q_{i,N}=q=0$, this proves
\eqref{eq:plugin-empirical-L2} with
$\phi_N^\circ=\phi=(0,c_d^\top,\Psi^\top)^\top$ and $b_N=0$.
Proposition~\ref{prop:plugin-cov-criterion} now verifies the covariance
condition in Corollary~\ref{thm:plugin}.

It remains to check the regular quantiles. Let
$B=\Omega_V^{1/2}\Sigma_V^{-1}\Omega_V^{1/2}$. If
$\Omega_V\ne0$, then $B$ has at least one positive eigenvalue. Diagonalize
$B$ and, independently for each nonzero eigenvalue $b_r$, apply an
orthogonal transformation to the $K$ fold coordinates. The representation
in \eqref{eq:nested-null-limit} becomes
\[
  \mathcal Q_K^{\rm nest}
  \overset d=
  \sum_{r:b_r>0}
  \left\{
    \frac{2b_r}{K-1}\chi^2_{K-1,r}
    -2b_r\chi^2_{1,r}
  \right\},
\]
where all chi-square variables in the display are independent. For a
single $b_r>0$, write its term as $A-B$, where $A,B$ are independent
positive scaled chi-square variables with densities $f_A,f_B$ positive
on $(0,\infty)$. Tonelli's theorem gives the density
\[
f_{A-B}(x)=\int_{\max(0,-x)}^\infty f_A(x+y)f_B(y)\,dy>0.
\]
This expression integrates to one even if it is infinite at an isolated
point. It establishes absolute continuity and positive probability for every
nonempty open interval. Adding the remaining independent terms preserves
both properties. Conditioning on those terms gives positivity for each
translated interval, and convolution gives absolute continuity. Thus the
distribution function is continuous and strictly increasing, so all its
quantiles at probabilities in $(0,1)$ are regular. The asserted coverage
now follows from Corollary~\ref{thm:plugin}.
\end{proof}

\medskip\noindent\phantomsection\emph{Full ridge versus reduced OLS.}\enspace%
The law in \eqref{eq:mixed-ridge-ols-law} depends only on $(\gamma,\rho,\sigma)$
and the known penalty constant $a$. Define the full-sample estimates
\begin{equation}\label{eq:mixed-ridge-ols-estimates}
\begin{aligned}
  \widehat\gamma_N&=\frac{\Pn(WY)}{\Pn W^2},
  &\widehat\varepsilon_i&=Y_i-\widehat\gamma_N W_i,\\
  (\widehat\sigma_N^{\mathrm{err}})^2
    &=N^{-1}\sum_{i=1}^N\widehat\varepsilon_i^2,
  &\widetilde\rho_N&=\frac{\Pn(WV)}{\sqrt{\Pn W^2\,\Pn V^2}}.
\end{aligned}
\end{equation}
Here $\widehat\sigma_N^{\mathrm{err}}$ estimates the error standard
deviation $\sigma=(E\varepsilon^2)^{1/2}$. The notation distinguishes it
from the standard deviation $\sigma_N$ of the reference loss difference.
If $\Pn W^2\,\Pn V^2=0$, set $\widehat\gamma_N=\widetilde\rho_N=0$
and compute the residuals and their second moment using this value of
$\widehat\gamma_N$. The probability of this event tends to zero because
both empirical second moments converge to one.
Let $\widehat\rho_N$ be the projection of $\widetilde\rho_N$ onto
$[-1+N^{-1},1-N^{-1}]$. Conditionally on $\mathcal D_N$, generate independent
$Z_0^\sharp,Z_1^\sharp\sim N(0,1)$ and $H^\sharp\sim\chi^2_{K-1}$ and set
\begin{equation}\label{eq:mixed-ridge-ols-plugin}
\begin{aligned}
  T_{K,N}^{\mathrm{mix},\sharp}
  ={}&2a\widehat\gamma_N\widehat\sigma_N^{\mathrm{err}}
     \left(Z_0^\sharp-
       \frac{\widehat\rho_N}{\sqrt{1-\widehat\rho_N^2}}Z_1^\sharp\right)\\
    &+\frac{2(\widehat\sigma_N^{\mathrm{err}})^2}{K-1}H^\sharp
     -2(\widehat\sigma_N^{\mathrm{err}})^2(Z_1^\sharp)^2.
\end{aligned}
\end{equation}
Let $c_{\beta,N}^{\mathrm{mix},\sharp}$ denote its conditional
$\beta$-quantile and define
\begin{equation}\label{eq:mixed-ridge-ols-ci}
  I_{\mathrm{mix},N}(\alpha)
  =\left[
    \That-\frac{c_{1-\alpha/2,N}^{\mathrm{mix},\sharp}}{N},
    \quad
    \That-\frac{c_{\alpha/2,N}^{\mathrm{mix},\sharp}}{N}
  \right].
\end{equation}

\begin{sproposition}[Feasible plug-in interval for the mixed ridge--OLS comparison]
\label{prop:mixed-ridge-ols-plugin}
\statementbody
Under the conditions of Proposition~\ref{prop:mixed-ridge-ols}, the
estimators in \eqref{eq:mixed-ridge-ols-estimates} satisfy
$\widehat\gamma_N\to_p\gamma$,
$\widehat\sigma_N^{\mathrm{err}}\to_p\sigma$, and
$\widehat\rho_N\to_p\rho$. Every quantile of $T_K^{\mathrm{mix}}$ at a
probability in $(0,1)$ is regular, and
$P\{\Ttar\in I_{\mathrm{mix},N}(\alpha)\}\to1-\alpha$ for every fixed
$\alpha\in(0,1)$.
\end{sproposition}

This construction is an application of Corollary~\ref{thm:plugin} with a
model-based covariance estimator. Write $\theta=(\gamma,\rho,\sigma)$ and
let $\Omega(\theta)$ denote the joint covariance of
$(q,c_d^\top,\Psi^\top)^\top$ in this model. Substitution gives
\(
  \widehat\Omega_N^{\mathrm{mix}}
  =\Omega(\widehat\gamma_N,\widehat\rho_N,
          \widehat\sigma_N^{\mathrm{err}}).
\)
This matrix is nonnegative definite and consistent for $\Omega(\theta)$.
Moreover, the Gaussian-polynomial construction \eqref{eq:Tsharp} using
$\widehat\Omega_N^{\mathrm{mix}}$ has exactly the conditional law in
\eqref{eq:mixed-ridge-ols-plugin}. Thus the explicit simulation above
implements the general plug-in construction without forming the full
covariance matrix. The proof of Proposition~\ref{prop:mixed-ridge-ols-plugin}
gives the factorization and the distributional identity.
The function $q$ can also be estimated directly by
\(
  \widehat q_{i,N}
  =\frac{2a\widehat\gamma_N}{1-\widehat\rho_N^2}
    \widehat\varepsilon_i(W_i-\widehat\rho_N V_i).
\)
Its empirical $L_2$ error relative to $q(Z_i)$ tends to zero. The local
drift is generated by the known penalty. In this expression for $q$,
errors in estimating $\gamma$ and $\rho$ enter at their original
scale.

\begin{proof}[Proof of Proposition~\ref{prop:mixed-ridge-ols-plugin}]
The laws of large numbers give
$\Pn W^2\to_p1$, $\Pn V^2\to_p1$,
$\Pn(WV)\to_p\rho$, and $\Pn(WY)\to_p\gamma$.
Consequently, $\widehat\gamma_N\to_p\gamma$ and
$\widetilde\rho_N\to_p\rho$. Since $|\rho|<1$, the projection defining
$\widehat\rho_N$ preserves consistency. Expanding the residual second moment,
\[
  (\widehat\sigma_N^{\mathrm{err}})^2
  =\Pn\varepsilon^2
   -2(\widehat\gamma_N-\gamma)\Pn(W\varepsilon)
   +(\widehat\gamma_N-\gamma)^2\Pn W^2
  \to_p\sigma^2.
\]
In particular, the scale is strictly positive with probability tending to one.
For the empirical $L_2$ claim put
$A=2a\gamma/(1-\rho^2)$,
$\widehat A=2a\widehat\gamma_N/(1-\widehat\rho_N^2)$, and
$\Delta_\gamma=\widehat\gamma_N-\gamma$. Since
$\widehat\varepsilon=\varepsilon-\Delta_\gamma W$, subtraction gives
\[
\begin{split}
\widehat q_N-q
={}&(\widehat A-A)\varepsilon(W-\rho V)
 -\widehat A(\widehat\rho_N-\rho)\varepsilon V\\
&-\widehat A\Delta_\gamma W(W-\widehat\rho_N V).
\end{split}
\]
On a fixed compact neighborhood of $(\gamma,\rho)$ with correlation
bounded away from $\pm1$, the rational coefficient map is Lipschitz.
For a constant $C$ this implies
\[
|\widehat q_N-q|
\le C(|\Delta_\gamma|+|\widehat\rho_N-\rho|)
 \{ |\varepsilon|(|W|+|V|)+|W|(|W|+|V|)\}.
\]
The square of the displayed envelope is bounded by a constant times
$\varepsilon^2\|X\|^2+\|X\|^4$, which is integrable by
\eqref{eq:mixed-ridge-ols-dgp}.
The empirical mean of its square is $O_p(1)$, so
\[
 \Pn|\widehat q_N-q|^2
 \le C\{|\Delta_\gamma|+|\widehat\rho_N-\rho|\}^2
       \Pn\{\varepsilon^2\|X\|^2+\|X\|^4\}=o_p(1).
\]

To apply Corollary~\ref{thm:plugin}, write $\theta=(\gamma,\rho,\sigma)$,
$s=1-\rho^2$, and $\xi=(W\varepsilon,V\varepsilon)^\top$. The limiting
blocks in the proof of Proposition~\ref{prop:mixed-ridge-ols} satisfy
\begin{equation}\label{eq:mixed-ridge-ols-cov-factor}
  \phi=(q,c_d^\top,\Psi^\top)^\top=M(\theta)\xi,
  \qquad
  M(\theta)=
  \begin{pmatrix}
    2a\gamma/s & -2a\gamma\rho/s\\
    -2 & 0\\
    0 & -2\\
    2 & 0\\
    1/s & -\rho/s\\
    -\rho/s & 1/s\\
    1 & 0
  \end{pmatrix}.
\end{equation}
Since $E\xi=0$ and $\Var(\xi)=\sigma^2\Sigma(\rho)$, where
$\Sigma(r)=\left(\begin{smallmatrix}1&r\\r&1\end{smallmatrix}\right)$,
\[
  \Omega(\theta)
  =M(\theta)\{\sigma^2\Sigma(\rho)\}M(\theta)^\top.
\]
Let $\widehat\theta_N=(\widehat\gamma_N,\widehat\rho_N,
\widehat\sigma_N^{\mathrm{err}})$. The matrix
$\widehat\Omega_N^{\mathrm{mix}}=\Omega(\widehat\theta_N)$ is
nonnegative definite because $|\widehat\rho_N|<1$ and
$(\widehat\sigma_N^{\mathrm{err}})^2\ge0$.
The map $\theta\mapsto\Omega(\theta)$ is continuous at the true parameter,
as $|\rho|<1$. The consistency proved above therefore yields
$\widehat\Omega_N^{\mathrm{mix}}\to_p\Omega(\theta)$.
This verifies the covariance condition in Corollary~\ref{thm:plugin}
for the model-based estimator.

It remains to identify the simulated law. Conditionally on $\mathcal D_N$, let
$(A_j^\sharp,B_j^\sharp)$, $j=1,\ldots,K$, be independent centered
Gaussian vectors with covariance
$(\widehat\sigma_N^{\mathrm{err}})^2\Sigma(\widehat\rho_N)$, and form
\[
  ((U_j^\sharp)^\top,(H_j^\sharp)^\top)^\top
  =M(\widehat\theta_N)(A_j^\sharp,B_j^\sharp)^\top.
\]
These are exactly stacked Gaussian pairs with covariance
$\widehat\Omega_N^{\mathrm{mix}}$, as required by \eqref{eq:Tsharp}.
Put $\widehat s_N=1-\widehat\rho_N^2$ and
$C_j^\sharp=B_j^\sharp-\widehat\rho_N A_j^\sharp$.
Substitution into the polynomial map gives
\[
  T_{K,N}^\sharp
  =\frac{2a\widehat\gamma_N}{\sqrt K}
     \sum_j\left(A_j^\sharp-
       \frac{\widehat\rho_N}{\widehat s_N}C_j^\sharp\right)
   -\frac{2}{(K-1)\widehat s_N}
     \sum_{j\ne\ell}C_j^\sharp C_\ell^\sharp.
\]
For each $j$, $A_j^\sharp$ and $C_j^\sharp$ are conditionally independent,
with variances $(\widehat\sigma_N^{\mathrm{err}})^2$ and
$(\widehat\sigma_N^{\mathrm{err}})^2\widehat s_N$. On the event
$\widehat\sigma_N^{\mathrm{err}}>0$, put
\[
\begin{aligned}
 Z_0^\sharp&=\frac{\sum_jA_j^\sharp}
                  {\sqrt K\,\widehat\sigma_N^{\mathrm{err}}},
 &Z_1^\sharp&=\frac{\sum_jC_j^\sharp}
                  {\sqrt K\,\widehat\sigma_N^{\mathrm{err}}\sqrt{\widehat s_N}},\\
 H^\sharp&=\frac{\sum_j(C_j^\sharp-\overline C^\sharp)^2}
                  {(\widehat\sigma_N^{\mathrm{err}})^2\widehat s_N}.
\end{aligned}
\]
The Gaussian mean and orthogonal residual decomposition gives independent
$Z_0^\sharp,Z_1^\sharp\sim N(0,1)$ and
$H^\sharp\sim\chi^2_{K-1}$. Moreover,
\[
 \sum_{j\ne\ell}C_j^\sharp C_\ell^\sharp
 =(\widehat\sigma_N^{\mathrm{err}})^2\widehat s_N
   \{(K-1)(Z_1^\sharp)^2-H^\sharp\}.
\]
Substitution gives
\[
  \mathcal L(T_{K,N}^\sharp\mid\mathcal D_N)
  =\mathcal L(T_{K,N}^{\mathrm{mix},\sharp}\mid\mathcal D_N),
\]
with the right-hand side defined by \eqref{eq:mixed-ridge-ols-plugin}.
If $\widehat\sigma_N^{\mathrm{err}}=0$, both laws are the point mass at
zero, so the identity holds in that case as well.
Proposition~\ref{prop:mixed-ridge-ols} verifies the assumptions of the
general limit theorem and regularity of the limiting quantiles.
Corollary~\ref{thm:plugin}, applied with
$\widehat\Omega_N^{\mathrm{mix}}$, therefore proves the asserted coverage.
Empirical conditional quantiles have the same limit when the number
of draws tends to infinity, by the bracketing argument in the proof
of Theorem~\ref{thm:local-plugin}.
\end{proof}

\medskip\noindent\phantomsection\emph{Ridge models with nearby penalties.}\enspace%
For this comparison, we use the gap-relative limit in
Corollary~\ref{cor:ridge-gap}. Its Gaussian scale can be estimated from
the scalar derivative of the loss along the penalty path. Set
$\widehat A_{1,N}=\Pn(XX^\top)+\lambda_{1,N}I_p+N^{-1}I_p$,
$\widehat\beta_1=\widehat A_{1,N}^{-1}\Pn(XY)$, and
$\widehat e_{1,i}=Y_i-X_i^\top\widehat\beta_1$. Define
\[
  \widehat r_{i,N}
  =-2\widehat e_{1,i}X_i^\top\widehat A_{1,N}^{-1}\widehat\beta_1.
\]
Let $\widehat\tau_N^2$ be the sample variance of
$\widehat r_{1,N},\ldots,\widehat r_{N,N}$. The resulting gap-relative
interval is
\begin{equation}\label{eq:ridge-relative-ci}
  I_{\mathrm{ridge},N}(\alpha)
  =\left[
    \That-z_{1-\alpha/2}
      \frac{|\Delta\lambda_N|\widehat\tau_N}{\sqrt N},
    \That-z_{\alpha/2}
      \frac{|\Delta\lambda_N|\widehat\tau_N}{\sqrt N}
  \right].
\end{equation}
\begin{sproposition}[Feasible shrinking-gap ridge inference]
\label{prop:ridge-plugin}
Under the conditions of Proposition~\ref{prop:ridge-cancellation}, suppose
$\tau>0$ and $\Delta\lambda_N\ne0$ eventually.
The estimator $\widehat\tau_N$ is consistent for $\tau$, and
$P\{\Ttar\in I_{\mathrm{ridge},N}(\alpha)\}\to1-\alpha$ at every
eventually nonzero shrinking-gap rate.
\end{sproposition}

The Wald benchmark interval is asymptotically equivalent to
$I_{\mathrm{ridge},N}(\alpha)$ and therefore has the same coverage limit
at every eventually nonzero shrinking-gap rate, as shown in
Corollary~\ref{cor:ridge-within-fold},
which establishes ratio consistency of the fitted-loss variance at the
gap-dependent scale. At the critical rate
$\sqrt N\Delta\lambda_N\to a\ne0$, the nondegenerate $N$-scale limit
also permits inference through Corollary~\ref{thm:plugin}, with the
covariance estimator constructed from \eqref{eq:ridge-plugin-blocks}.

For the ridge construction, set
$\widehat\Sigma=\Pn(XX^\top)$, $\widehat\mu=\Pn(XY)$, and, for
$a=1,2$, let
$\widehat A_{a,N}=\widehat\Sigma+\lambda_{a,N}I_p+N^{-1}I_p$,
$\widehat\beta_a=\widehat A_{a,N}^{-1}\widehat\mu$, and
$\widehat e_{a,i}=Y_i-X_i^\top\widehat\beta_a$. Also define
$\widehat\beta'_1=-\widehat A_{1,N}^{-1}\widehat\beta_1$ and
$c_N=\sqrt N\Delta\lambda_N$. The observable blocks are
\begin{equation}\label{eq:ridge-plugin-blocks}
\begin{aligned}
  \widehat r_{i,N}
  &=2\widehat e_{1,i}X_i^\top\widehat\beta'_1,
  &\widehat q_{i,N}&=c_N\widehat r_{i,N},\\
  \widehat c_{d,i,N}
  &=\{-2X_i\widehat e_{1,i},2X_i\widehat e_{2,i}\}^\top,\\
  \widehat\psi_{a,i,N}
  &=\widehat A_{a,N}^{-1}
    \{X_i\widehat e_{a,i}-\lambda_{a,N}\widehat\beta_a\},
  &\widehat\Psi_{i,N}
  &=\{\widehat\psi_{1,i,N}^\top,
       \widehat\psi_{2,i,N}^\top\}^\top.
\end{aligned}
\end{equation}
At the critical rate $c_N\to a\ne0$, the sample covariance
\eqref{eq:plugin-covariance} formed from \eqref{eq:ridge-plugin-blocks}
is consistent for $\Omega$. Corollary~\ref{thm:plugin} then also gives
$P\{\Ttar\in I_{\mathrm{ho},N}(\alpha)\}\to1-\alpha$.
The proof below verifies this additional assertion after the scalar
scale consistency required by Proposition~\ref{prop:ridge-plugin}.

\begin{proof}[Proof of Proposition~\ref{prop:ridge-plugin}]
Write
\[
  A_{a,N}=\Sigma+\lambda_{a,N}I_p,
  \qquad
  \beta_{a,N}^\star=A_{a,N}^{-1}E(XY),
  \qquad
  \beta'_{1,N}=-A_{1,N}^{-1}\beta_{1,N}^\star.
\]
The moment condition gives
\[
  \|\widehat\Sigma-\Sigma\|_{\mathrm{op}}
  +\|\widehat\mu-E(XY)\|=O_p(N^{-1/2}).
\]
The local invertibility established in the proof of
Proposition~\ref{prop:ridge-cancellation}, together with the inverse
identity, therefore yields
\begin{equation}\label{eq:ridge-plugin-coefficient-rate}
  \max_{a=1,2}\|\widehat\beta_a-\beta_{a,N}^\star\|
  +\|\widehat\beta'_1-\beta'_{1,N}\|=O_p(N^{-1/2}).
\end{equation}

Define the deterministic function
\[
  r_{1,N}(z)
  =2\{y-x^\top\beta_{1,N}^\star\}x^\top\beta'_{1,N}.
\]
To make the plug-in bound explicit, put
$\Delta_a=\widehat\beta_a-\beta_{a,N}^\star$,
$\Delta'_1=\widehat\beta'_1-\beta'_{1,N}$,
$B_a=A_{a,N}^{-1}$, $\widehat B_a=\widehat A_{a,N}^{-1}$,
and $e_a=y-x^\top\beta_{a,N}^\star$. Then
\[
\begin{split}
\widehat r_N-r_{1,N}
&=2e_1x^\top\Delta'_1
 -2(x^\top\Delta_1)(x^\top\widehat\beta'_1),\\
\widehat\psi_{a,N}-\psi_{a,N}
&=(\widehat B_a-B_a)\{xe_a-\lambda_{a,N}\beta_{a,N}^\star\}
 -\widehat B_a(xx^\top+\lambda_{a,N}I_p)\Delta_a,\\
\widehat c_{d,N}-c_{d,N}
&=\{2xx^\top\Delta_1,-2xx^\top\Delta_2\}^\top.
\end{split}
\]
The inverse identity gives
$\max_a\|\widehat B_a-B_a\|_{\rm op}=O_p(N^{-1/2})$.
On an event with probability tending to one, the population coefficients,
estimated coefficients and inverse matrices lie in a fixed bounded set.
Thus the three displays are bounded by $R_NH(z)$, where
\[
R_N=C\left\{\sum_a\bigl(\|\Delta_a\|
                 +\|\widehat B_a-B_a\|_{\rm op}\bigr)
                         +\|\Delta'_1\|\right\}=O_p(N^{-1/2}),
\]
for a sufficiently large deterministic $C$ and
\[
  H(z)=1+\|x\||y|+\|x\|^2,
\]
\begin{equation}\label{eq:ridge-plugin-envelope}
\begin{aligned}
  |\widehat r_N(z)-r_{1,N}(z)|
  &+\|\widehat c_{d,N}(z)-c_{d,N}(z)\|\\
  &+\|\widehat\Psi_N(z)-\Psi_N(z)\|
  \le R_N H(z).
\end{aligned}
\end{equation}
The assumed moments imply $PH^2<\infty$, so
$\Pn H^2=O_p(1)$. It follows first that
\[
  \Pn|\widehat r_N-r_{1,N}|^2=o_p(1).
\]
Because $r_{1,N}\to r_{\lambda^\star}$ in $L_2(P)$, the scalar version of
Proposition~\ref{prop:plugin-cov-criterion} gives
$\widehat\tau_N^2\to_p\Var\{r_{\lambda^\star}(Z)\}=\tau^2$.
Because $\tau>0$, this also gives
$\widehat\tau_N/\tau\to_p1$ and $P(\widehat\tau_N>0)\to1$.
Define the studentized statistic to be zero when $\widehat\tau_N=0$.
On its complement, Corollary~\ref{cor:ridge-gap} and Slutsky's theorem give
\[
 \frac{\sqrt N(\That-\Ttar)}
      {|\Delta\lambda_N|\widehat\tau_N}
 =\frac{\tau}{\widehat\tau_N}
   \frac{\sqrt N(\That-\Ttar)}{|\Delta\lambda_N|\tau}
 \rightsquigarrow N(0,1).
\]
On the event $\widehat\tau_N>0$, inclusion of $\Ttar$ in
\eqref{eq:ridge-relative-ci} is equivalent to this pivot lying between
$z_{\alpha/2}$ and $z_{1-\alpha/2}$. The normal distribution is continuous
at both cutoffs, so the inclusion probability tends to $1-\alpha$.

This proves Proposition~\ref{prop:ridge-plugin}. To verify the additional
critical-rate assertion above, suppose that $c_N\to a\ne0$ and put
\[
  \widetilde q_N=c_Nr_{1,N},
  \qquad
  \phi_N^\circ
  =(\widetilde q_N,c_{d,N}^\top,\Psi_N^\top)^\top,
  \qquad
  b_N=(P\widetilde q_N,0,\ldots,0)^\top.
\]
Taylor's formula along the ridge solution curve gives
\[
  \|\sqrt N d_{0,N}-\widetilde q_N\|_{L_2(P)}
  \le C\sqrt N(\Delta\lambda_N)^2=o(1).
\]
Equivalently, using the centered leading loss,
\[
  \|\widetilde q_N-P\widetilde q_N
    -a r_{\lambda^\star}^\circ\|_{L_2(P)}\to0.
\]
The $L_2(P)$ limits for $c_{d,N}$ and $\Psi_N$ in the proof of
Proposition~\ref{prop:ridge-cancellation} now verify
\eqref{eq:plugin-population-L2} with
$\phi=(a r_{\lambda^\star}^\circ,c_d^\top,\Psi^\top)^\top$.
Since $c_N=O(1)$, \eqref{eq:ridge-plugin-envelope} also gives
\[
  \frac1N\sum_{i=1}^N
  \|\widehat\phi_{i,N}-\phi_N^\circ(Z_i)\|^2=o_p(1).
\]
Proposition~\ref{prop:plugin-cov-criterion} verifies the covariance condition
in Corollary~\ref{thm:plugin}. Finally,
Corollary~\ref{cor:ridge-gap} shows that the limiting law is
$N(0,a^2\tau^2)$, whose quantiles are regular because $a\tau\ne0$.
Corollary~\ref{thm:plugin} therefore proves validity of
$I_{\mathrm{ho},N}(\alpha)$.
\end{proof}

\medskip\noindent\phantomsection\label{app:ridge-within-fold}\emph{Within-fold variance for nearby ridge penalties.}\enspace%
\begin{scorollary}[Wald inference for shrinking-gap ridge]
\label{cor:ridge-within-fold}
Under the conditions of Proposition~\ref{prop:ridge-cancellation}, suppose
$\tau>0$ and $\Delta\lambda_N\ne0$ eventually. Let
$\widehat\sigma_{\mathrm{fo},N}^2$ be the within-fold fitted-loss variance
in Remark~\ref{rem:within-fold}. Then, at every eventually nonzero
shrinking-gap rate,
\begin{equation}\label{eq:ridge-within-fold-variance}
  \frac{\widehat\sigma_{\mathrm{fo},N}^2}
       {(\Delta\lambda_N)^2\tau^2}\to_p1,
  \qquad
  \frac{\widehat\sigma_{\mathrm{fo},N}}{\sigma_N}\to_p1.
\end{equation}
Consequently,
\[
  \frac{\sqrt N(\That-\Ttar)}{\widehat\sigma_{\mathrm{fo},N}}
  \rightsquigarrow N(0,1),
  \qquad
  P\{\Ttar\in I_{\mathrm{fo},N}(\alpha)\}\to1-\alpha.
\]
Moreover, $\widehat\sigma_{\mathrm{fo},N}/
(|\Delta\lambda_N|\widehat\tau_N)\to_p1$, so the corresponding endpoints
of $I_{\mathrm{fo},N}(\alpha)$ and $I_{\mathrm{ridge},N}(\alpha)$ differ
by $o_p(|\Delta\lambda_N|/\sqrt N)$.
\end{scorollary}

\begin{proof}
Write $r=r_{\lambda^\star}$ and
$f_{j,N}=d_{j,N}/\Delta\lambda_N$. On the event of uniformly bounded
training-fold inverses used in the proof of
Proposition~\ref{prop:ridge-cancellation}, the fitted ridge path
$\widehat\beta_j(\lambda)$ is differentiable. The fundamental theorem of
calculus gives the exact representation
\[
  f_{j,N}(z)
  =-\int_0^1\left.
    \frac{\partial}{\partial\lambda}
    \ell\{z;\widehat\beta_j(\lambda)\}
    \right|_{\lambda=\lambda_{1,N}+t\Delta\lambda_N}\,dt .
\]
Write $b_\star=\beta(\lambda^\star)$,
$b'_\star=\beta'(\lambda^\star)$ and
$J_N=[\min_a\lambda_{a,N},\max_a\lambda_{a,N}]$.
The uniform path bound \eqref{eq:ridge-proof-path-rate} and the bounded
population derivatives give
\[
\begin{split}
D_N&:=\max_j\sup_{\lambda\in J_N}
 \{\|\widehat\beta_j(\lambda)-b_\star\|
      +\|\widehat\beta'_j(\lambda)-b'_\star\|\}\\
&=O_p(N^{-1/2})+O(\max_a|\lambda_{a,N}-\lambda^\star|)=o_p(1).
\end{split}
\]
The negative fitted-loss derivative is
$2(y-x^\top\widehat\beta_j)x^\top\widehat\beta'_j$ and
$r=2(y-x^\top b_\star)x^\top b'_\star$. Their difference is exactly
\[
2(y-x^\top b_\star)x^\top(\widehat\beta'_j-b'_\star)
-2x^\top(\widehat\beta_j-b_\star)x^\top\widehat\beta'_j.
\]
On an event with bounded fitted derivatives, its absolute value is at
most $CD_NH(z)$ uniformly over $j$ and $\lambda\in J_N$, where
$H(z)=\|x\||y|+\|x\|^2$ and $PH^2<\infty$.
Integrating over $t$ therefore gives
$\max_j\|f_{j,N}-r\|_2\le CD_N\|H\|_2=o_p(1)$, namely
\begin{equation}\label{eq:ridge-within-fold-L2}
  \max_j\|f_{j,N}-r\|_{L_2(P)}\to_p0.
\end{equation}
The inverse event has probability tending to one and may be defined
separately for each training fold. Modifications on its complement do not
affect these probability limits.

For each $j$, $f_{j,N}$ is measurable with respect to its training sample,
which is independent of the validation observations. Conditional Markov's
inequality and \eqref{eq:ridge-within-fold-L2} yield
\[
  \Pva{j}(f_{j,N}-r)^2=o_p(1).
\]
Indeed, the conditional probability that this empirical average exceeds
$\epsilon>0$ is bounded by
$\min\{1,P(f_{j,N}-r)^2/\epsilon\}$, whose expectation tends to zero.
Since $r\in L_2(P)$, the validation-fold laws of large numbers give
$\Pva{j}r\to_p Pr$ and $\Pva{j}r^2\to_p Pr^2$.
Put $e_{j,N}=f_{j,N}-r$. Cauchy--Schwarz gives explicitly
\[
\begin{split}
|\Pva{j}f_{j,N}-\Pva{j}r|
&\le(\Pva{j}e_{j,N}^2)^{1/2}=o_p(1),\\
|\Pva{j}f_{j,N}^2-\Pva{j}r^2|
&\le\Pva{j}e_{j,N}^2
 +2(\Pva{j}e_{j,N}^2)^{1/2}(\Pva{j}r^2)^{1/2}=o_p(1).
\end{split}
\]
It follows that
\[
\frac{\widehat\sigma_{\mathrm{fo},N}^2}{(\Delta\lambda_N)^2}
=\frac1K\sum_j\frac{n_N}{n_N-1}
 \{\Pva{j}f_{j,N}^2-(\Pva{j}f_{j,N})^2\}
\to_p Pr^2-(Pr)^2=\tau^2,
\]
proving the first assertion in \eqref{eq:ridge-within-fold-variance}.
The second follows from $\sigma_N/|\Delta\lambda_N|\to\tau$ in
Corollary~\ref{cor:ridge-gap}.

Combining this variance consistency with the gap-relative CLT in
Corollary~\ref{cor:ridge-gap} proves the studentized limit and coverage.
Finally, $\widehat\tau_N\to_p\tau>0$ by
Proposition~\ref{prop:ridge-plugin}, so
$\widehat\sigma_{\mathrm{fo},N}/|\Delta\lambda_N|-\widehat\tau_N=o_p(1)$.
For either endpoint, with its normal critical value $z_\beta$,
\[
\frac{|z_\beta|}{\sqrt N}
 |\widehat\sigma_{\mathrm{fo},N}-|\Delta\lambda_N|\widehat\tau_N|
=\frac{|\Delta\lambda_N|}{\sqrt N}|z_\beta|
 \left|\frac{\widehat\sigma_{\mathrm{fo},N}}{|\Delta\lambda_N|}
                      -\widehat\tau_N\right|
=o_p(|\Delta\lambda_N|/\sqrt N).
\]
\end{proof}

\subsection{Path intervals and the Bonferroni comparison}\label{supp:path-intervals}

The path intervals for \hyperref[cor:lasso-feasible]{Lasso}
and \hyperref[cor:st-feasible]{soft-thresholded OLS} estimate the
population support, signs and score covariance. The
\hyperref[app:sim-bonferroni]{Bonferroni comparison} uses two
single-model risk intervals, whose coverage we verify for the Gaussian designs.

\medskip\noindent\phantomsection\emph{Lasso with nearby penalties.}\enspace%
To estimate the inputs of the close-tuning limit, first fit an estimator
$\widehat\beta$ of $\beta_0$ using all $N$ observations, with
$\sqrt N(\widehat\beta-\beta_0)=O_p(1)$. Full-sample OLS is one such choice
under the conditions of \hyperref[proof:lasso]{Corollary~2 of the main paper}. This preliminary
estimator is used to identify the population support and signs and to form
residuals for covariance estimation.
Let $\widehat\tau_r>0$ be coordinate scaling factors with
$\widehat\tau_r\to_p\tau_r\in(0,\infty)$ for $r=1,\ldots,p$.
Choose a deterministic threshold $v_N\to\infty$ with $v_N/\sqrt N\to0$
and define
\begin{equation}\label{eq:plugin-support}
  \widehat S=\{r:\sqrt N\abs{\widehat\beta_r}/\widehat\tau_r>v_N\},
  \qquad
  \widehat s_{\widehat S}=\sign(\widehat\beta_{\widehat S}).
\end{equation}
One may take $\widehat\tau_r\equiv1$, or use consistent estimates of the
positive limiting standard deviations of
$\sqrt N(\widehat\beta_r-\beta_{0r})$ to standardize the coordinates. Let
$\widehat\Sigma=\Pn(XX^\top)$, and set
\begin{equation}\label{eq:plug-lasso-vectors}
  \widehat{\dotell}_i=-2X_i(Y_i-X_i^\top\widehat\beta),
  \qquad
  \widehat\psi_i=X_i(Y_i-X_i^\top\widehat\beta).
\end{equation}
Let $\widehat\Omega_{\mathrm{las},N}$ be the sample covariance of
$(\widehat{\dotell}_i^\top,\widehat\psi_i^\top)^\top$. With
$\widehat c=\lambda_N/\sqrt{m_N}$, construct the plug-in local Lasso map
using $(\widehat\Sigma,\widehat S,\widehat s_{\widehat S})$.
If $\widehat\Sigma$ is singular, set the simulated statistic to zero.
This event has probability tending to zero because
$\widehat\Sigma\to_p\Sigma\succ0$.
On the event that $\widehat\Sigma$ is positive definite, conditionally
on $\mathcal D_N$ generate independent centered Gaussian pairs
$(U_j^\sharp,H_j^\sharp)_{j=1}^K$ with covariance
$\widehat\Omega_{\mathrm{las},N}$, set
\(
  \Xi_j^\sharp=(K-1)^{-1/2}\sum_{\ell\ne j}H_\ell^\sharp,
\)
and compute
\begin{equation}\label{eq:Tsharp-lasso}
  T_{K,N}^{\mathrm{las},\sharp}
  =
  \frac1{\sqrt K}\sum_{j=1}^K
  (U_j^\sharp)^\top\{-\dot{\widehat T}_{\widehat c}(\Xi_j^\sharp)\}.
\end{equation}
For this construction, the derivative is computed from the exact KKT-cell
formula \eqref{eq:Tdot-cell}.  A numerical one-sided finite difference is
equivalent only if its step tends to zero and its boundary-crossing error
is controlled by the same argument excluding boundary hits.
Write $I_{\mathrm{las},N}(\alpha)$ for \eqref{eq:local-plugin-ci}
with center $\That^{\mathrm{las}}$, loss scale $a_N=\delta_N/m_N$
and conditional quantiles of \eqref{eq:Tsharp-lasso}.

\begin{scorollary}[Feasible close-tuning Lasso path interval]
\label{cor:lasso-feasible}
Suppose the conditions of \hyperref[proof:lasso]{Corollary~2 of the main paper} hold. Let
$\widehat\beta$ be any root-$N$ consistent estimator of $\beta_0$. Let
$\widehat\tau_r>0$ be data-measurable with
$\widehat\tau_r\to_p\tau_r\in(0,\infty)$ for $r=1,\ldots,p$, and let
$v_N\to\infty$ be deterministic with $v_N/\sqrt N\to0$. Define
$\widehat S$ and $\widehat s_{\widehat S}$ by
\eqref{eq:plugin-support}, and construct
$\widehat\Sigma$, $\widehat\Omega_{\mathrm{las},N}$, and
$T_{K,N}^{\mathrm{las},\sharp}$ as in
\eqref{eq:plug-lasso-vectors}--\eqref{eq:Tsharp-lasso}.
If the $\alpha/2$ and $1-\alpha/2$ quantiles of
$T_K^{\mathrm{las}}(c)$ are regular continuity points of its distribution,
then
\(
  P\{\Ttar^{\mathrm{las}}\in I_{\mathrm{las},N}(\alpha)\}
  \to1-\alpha .
\)
\end{scorollary}
Coverage is pointwise for fixed $\beta_0$ and the deterministic tuning
sequences in \eqref{eq:close-tuning-scaling}. Support recovery identifies
the fixed population support, while the foldwise local KKT cell can
remain random. Uniform coverage as nonzero coefficients approach zero
would require an additional argument.

\begin{proof}[Proof of Corollary~\ref{cor:lasso-feasible}]
We first prove support and sign recovery for \eqref{eq:plugin-support}.
For $r\in S^c$, root-$N$ consistency and
$\widehat\tau_r\to_p\tau_r>0$ imply
\[
  \frac{\sqrt N|\widehat\beta_r|}{\widehat\tau_r}=O_p(1).
\]
Since $v_N\to\infty$, the probability of including such a coordinate
tends to zero. For $r\in S$, the effective threshold on the coefficient
scale satisfies $\widehat\tau_r v_N/\sqrt N\to_p0$, whereas
$|\widehat\beta_r|\to_p|\beta_{0r}|>0$. Thus the coordinate is retained
with probability tending to one, and consistency also gives
$P\{\sign(\widehat\beta_r)=s_r\}\to1$. This argument does not require
independence between the pilot and the coordinate scales.
A union bound over the fixed number $p$ of coordinates proves
\[
  P\{\widehat S=S,\ \widehat s_{\widehat S}=s_S\}\to1.
\]
The ordinary law of large numbers and $P\|X\|^2<\infty$ give
$\widehat\Sigma\to_p\Sigma$.

We next prove covariance consistency. Define
\[
  Q_i=(\dotell_0(Z_i)^\top,\psi_0(Z_i)^\top)^\top,
  \qquad
  \widehat Q_i=(\widehat{\dotell}_i^\top,
                 \widehat\psi_i^\top)^\top.
\]
The definitions in \eqref{eq:plug-lasso-vectors} imply the pointwise bound
$\|\widehat Q_i-Q_i\|\le C\|X_i\|^2
\|\widehat\beta-\beta_0\|$. By
\eqref{eq:nested-plugin-fourth-sample}, the finite design second moment
gives $\Pn\|X\|^4=o_p(N)$. Together with the root-$N$ pilot rate, this yields
\[
  \Pn\left[
  \|\widehat Q-Q\|^2
  \right]
  \le
  C\|\widehat\beta-\beta_0\|^2\Pn\|X\|^4=o_p(1).
\]
The stated moment condition implies
$\Pn\|Q\|^2=O_p(1)$ and, by the preceding display,
$\Pn\|\widehat Q\|^2=O_p(1)$. Cauchy--Schwarz therefore yields
\[
  \left\|\Pn(\widehat Q\widehat Q^\top)-\Pn(QQ^\top)\right\|_{\mathrm{op}}
  \le
  \{\Pn\|\widehat Q-Q\|^2\}^{1/2}
  \{\Pn(\|\widehat Q\|+\|Q\|)^2\}^{1/2}
  =o_p(1),
\]
while
\[
  \|\Pn\widehat Q-\Pn Q\|
  \le\{\Pn\|\widehat Q-Q\|^2\}^{1/2}=o_p(1).
\]
Since
$P Q=0$ by $E(X\varepsilon)=0$, the law of large numbers applied to $Q$
and $QQ^\top$ gives
\[
  \Pn Q\to_p0,
  \qquad
  \Pn(QQ^\top)\to_pP(QQ^\top).
\]
Writing the sample covariance, up to the immaterial factor
$N/(N-1)$, as
\[
  \widehat\Omega_{\mathrm{las},N}
  =\Pn(\widehat Q\widehat Q^\top)
   -(\Pn\widehat Q)(\Pn\widehat Q)^\top,
\]
the preceding displays prove
\[
  \widehat\Omega_{\mathrm{las},N}
  \to_p\Var(Q).
\]

It remains to prove convergence of the simulated map. Stack the Gaussian
pairs into $\mathbf Y=\{(U_j,H_j):1\le j\le K\}$, and let
$\mathbf Y_N^\sharp$ denote the corresponding stack of conditional
draws in \eqref{eq:Tsharp-lasso}. Define
\[
  \Phi_{\Gamma,d,A,s}(\mathbf y)
  =\frac1{\sqrt K}\sum_{j=1}^K
    u_j^\top\{-\dot T_d^{\Gamma,A,s}(w_j)\},
  \qquad
  w_j=(K-1)^{-1/2}\sum_{\ell\ne j}h_\ell,
\]
where $T_d^{\Gamma,A,s}$ denotes the local Lasso map constructed with
Gram matrix $\Gamma$, local penalty $d$, support $A$, and sign vector
$s$. The limiting statistic is
$\Phi_{\Sigma,c,S,s_S}(\mathbf Y)$, while
\eqref{eq:Tsharp-lasso} is
$\Phi_{\widehat\Sigma,\widehat c,\widehat S,
\widehat s_{\widehat S}}
(\mathbf Y_N^\sharp)$.

Let $D$ be the set on which at least one $w_j$ lies on a KKT boundary of
$T_c^\Sigma$. The assumption that the limiting coordinate avoids KKT boundaries gives $P(\mathbf Y\in D)=0$.
At $c=0$, this is the union of the events
$\{(\Sigma^{-1}w_j)_r=0\}$ over $j$ and $r\in S^c$.
Outside this set, the full active-set pattern is stable for nonnegative
penalty levels near zero.
Fix a compact $C$ and $\epsilon>0$, and put
\[
 C_\epsilon=\{\mathbf y\in C:
       \operatorname{dist}(\mathbf y,D)\ge\epsilon\}.
\]
If this set is empty, the required supremum is zero. If $S$ is the full
coordinate set, $-\dot T_d^\Gamma=\Gamma^{-1}s_S$, and inverse-matrix
continuity gives the result directly. Otherwise, a candidate KKT pattern
$\pi=(A,t_A)$, with $S\subseteq A$ and $t_S=s_S$, has
\[
 u_A^\pi(\Gamma,d,w)=\Gamma_{AA}^{-1}(w_A-dt_A),
 \qquad u_{A^c}^\pi(\Gamma,d,w)=0.
\]
Its strict inequalities are
\[
 t_ru_r^\pi>0\quad(r\in A\setminus S),
 \qquad d-|w_r-\Gamma_{rA}u_A^\pi|>0\quad(r\notin A).
\]
Write $m_\pi(\Gamma,d,w)$ for the minimum of the quantities on the
left, interpreting an empty minimum as $+\infty$.
For the realized pattern $\pi_j(\mathbf y)$ at $(\Sigma,c,w_j)$,
compactness and exclusion of the boundary set give
\[
 m_*=\inf_{\mathbf y\in C_\epsilon,\,j}
 m_{\pi_j(\mathbf y)}(\Sigma,c,w_j)>0.
\]
The finite collection of candidate solutions and KKT inequalities is
uniformly continuous for bounded $w$ and $\Gamma$ near $\Sigma$.
Thus consistency of $(\widehat\Sigma,\widehat c)$ and recovery of the
support and signs imply
\[
 P\left\{\inf_{\mathbf y\in C_\epsilon,\,j}
 m_{\pi_j(\mathbf y)}(\widehat\Sigma,\widehat c,w_j)>m_*/2\right\}\to1.
\]
On this event the plug-in and limiting maps select the same pattern
uniformly on $C_\epsilon$. For its active set $A_j$ and signs $s_{A_j}$,
the derivative vectors differ by
$\{\widehat\Sigma_{A_jA_j}^{-1}-\Sigma_{A_jA_j}^{-1}\}s_{A_j}$.
Let $\lambda_*=\lambda_{\min}(\Sigma)>0$. On
$\|\widehat\Sigma-\Sigma\|_{\rm op}<\lambda_*/2$, the inverse identity gives
\[
 \max_A\|\widehat\Sigma_{AA}^{-1}-\Sigma_{AA}^{-1}\|_{\rm op}
 \le\frac{2}{\lambda_*^2}\|\widehat\Sigma-\Sigma\|_{\rm op}=o_p(1).
\]
The $u_j$ coordinates are bounded on $C$ and $\|s_{A_j}\|\le\sqrt p$.
The finite sum defining $\Phi$ therefore gives
\[
  \sup_{\mathbf y\in C:\operatorname{dist}(\mathbf y,D)\ge\epsilon}
  \left|
  \Phi_{\widehat\Sigma,\widehat c,\widehat S,
       \widehat s_{\widehat S}}(\mathbf y)
  -\Phi_{\Sigma,c,S,s_S}(\mathbf y)
  \right|\to_p0.
\]
The same argument with deterministic convergent sequences of matrices,
penalties and Gaussian inputs proves the extended continuity condition
\eqref{eq:local-extended-continuity}. These are the conditions of
Theorem~\ref{thm:local-plugin}, with $v=\dotell_0$,
$\Psi=\psi_0$, $b_\eta=-\dot T_c$, $h=0$,
$\gamma_K=(K-1)^{-1/2}$ and $a_N=\delta_N/m_N$.

\hyperref[proof:lasso]{Corollary~2 of the main paper} supplies the required sampling limit.
The scale $a_N=\delta_N/m_N$ is known, and the two quantiles are
regular by assumption. Theorem~\ref{thm:local-plugin} therefore gives
conditional distribution convergence and coverage $1-\alpha$ for
$I_{\mathrm{las},N}(\alpha)$. The singular-Gram event has probability
$o(1)$, so the convention on that event does not affect these limits.
\end{proof}

\medskip\noindent\phantomsection\emph{Soft-thresholded OLS.}\enspace%
For feasible inference, use the preliminary estimator, positive coordinate scales, and
deterministic cutoff sequence specified in
Corollary~\ref{cor:lasso-feasible}, and define
$\widehat S$ and $\widehat s_{\widehat S}$ by
\eqref{eq:plugin-support}. Let $\widehat\Sigma=\Pn(XX^\top)$,
$\widehat c=\lambda_N/\sqrt{m_N}$, and construct the estimated Gaussian
pairs and complementary-fold coordinates $\Xi_j^\sharp$ using
\eqref{eq:plug-lasso-vectors}, as in the Lasso plug-in construction.
For soft thresholding, replace the KKT derivative by
\begin{equation}\label{eq:st-plugin-derivative}
  \widehat D_{\widehat c}^{\mathrm{ST}}(w)_r=
  \begin{cases}
    \widehat s_r,&r\in\widehat S,\\
    \sign\{(\widehat\Sigma^{-1}w)_r\}
    \ind\{|(\widehat\Sigma^{-1}w)_r|>\widehat c\},
      &r\notin\widehat S,
  \end{cases}
\end{equation}
and define
\begin{equation}\label{eq:Tsharp-st}
  T_{K,N}^{\mathrm{ST},\sharp}
  =\frac1{\sqrt K}\sum_{j=1}^K
    (U_j^\sharp)^\top\widehat D_{\widehat c}^{\mathrm{ST}}(\Xi_j^\sharp).
\end{equation}
Define the construction arbitrarily if $\widehat\Sigma$ is singular.
This event has probability tending to zero.
Write $q_{\beta,N}^{\mathrm{ST},\sharp}$ for the conditional $\beta$-quantile
of \eqref{eq:Tsharp-st}. The interval $I_{\mathrm{ST},N}(\alpha)$ uses
these quantiles in \eqref{eq:local-plugin-ci}, with center $\That^{\mathrm{ST}}$
and loss scale $a_N=\delta_N/m_N$.

\begin{scorollary}[Feasible thresholded-OLS path interval]
\label{cor:st-feasible}
Under the conditions of Proposition~\ref{prop:st-path}, let the pilot,
coordinate scales, and support cutoff satisfy the corresponding
conditions in Corollary~\ref{cor:lasso-feasible}, and construct
$T_{K,N}^{\mathrm{ST},\sharp}$ as above. Then
\[
  d_{\BL}\!\left[
    \mathcal L\{T_{K,N}^{\mathrm{ST},\sharp}\mid\mathcal D_N\},
    \mathcal L\{T_K^{\mathrm{ST}}(c)\}
  \right]\to_p0.
\]
If the $\alpha/2$ and $1-\alpha/2$ quantiles of $T_K^{\mathrm{ST}}(c)$
are regular continuity points of its distribution, then
\[
  P\{\Ttar^{\mathrm{ST}}\in I_{\mathrm{ST},N}(\alpha)\}\to1-\alpha.
\]
\end{scorollary}

\begin{proof}[Proof of Corollary~\ref{cor:st-feasible}]
The arguments for support and sign recovery and covariance consistency in the
proof of Corollary~\ref{cor:lasso-feasible} apply to the same support rule
and residual score vectors. They give
$P\{\widehat S=S,\widehat s_{\widehat S}=s_S\}\to1$,
$\widehat\Sigma\to_p I_p$, and
$\widehat\Omega_{\mathrm{las},N}\to_p
\Var\{(\dotell_0^\top,\psi_0^\top)^\top\}$.

Stack the Gaussian pairs into $\mathbf Y=\{(U_j,H_j):1\le j\le K\}$,
and let $D$ be the closed set of stacked arguments for which
$|w_{j,r}|=c$ for some $j$ and $r\in S^c$, where
$w_j=(K-1)^{-1/2}\sum_{\ell\ne j}h_\ell$. The boundary hypothesis gives
$P(\mathbf Y\in D)=0$. For a compact $C$, put
$C_\epsilon=\{\mathbf y\in C:\operatorname{dist}(\mathbf y,D)
\ge\epsilon\}$. If $S^c\ne\varnothing$ and $C_\epsilon$ is nonempty,
continuity and compactness give
\[
\rho=\min_{\mathbf y\in C_\epsilon,j,r\in S^c}
       \bigl||w_{j,r}|-c\bigr|>0,\qquad
L=\max_{\mathbf y\in C_\epsilon,j}\|w_j\|<\infty.
\]
On the support and sign recovery event, if
$L\|\widehat\Sigma^{-1}-I_p\|_{\rm op}+|\widehat c-c|<\rho/2$,
then for every such input
\[
|\{(\widehat\Sigma^{-1}w_j)_r-w_{j,r}\}|+|\widehat c-c|<\rho/2.
\]
This preserves each active threshold decision and the sign of each
active coordinate. The derivative is zero on inactive coordinates.
Thus $\widehat D_{\widehat c}^{\mathrm{ST}}(w_j)=D_c(w_j)$
uniformly on $C_\epsilon$, with probability tending to one. If $S^c$
is empty, equality follows from sign recovery alone. The required
supremum is zero on an empty compact set. Writing $\Phi_N,\Phi$ for the corresponding stacked
maps, it follows that
\[
\sup_{\mathbf y\in C_\epsilon}|\Phi_N(\mathbf y)-\Phi(\mathbf y)|
\le K^{-1/2}\sup_{\mathbf y\in C_\epsilon}\sum_j
 \|u_j\|\|\widehat D_{\widehat c}^{\mathrm{ST}}(w_j)-D_c(w_j)\|
=o_p(1).
\]
Lemma~\ref{lem:gaussian-plugin} and covariance consistency now give the
asserted conditional weak convergence.

Lemma~\ref{lem:quantile} gives convergence of the two conditional
quantiles. The interval event is
\[
  \left\{
  q_{\alpha/2,N}^{\mathrm{ST},\sharp}
  \le\frac{m_N\sqrt N}{\delta_N}
      (\That^{\mathrm{ST}}-\Ttar^{\mathrm{ST}})
  \le q_{1-\alpha/2,N}^{\mathrm{ST},\sharp}
  \right\}.
\]
Proposition~\ref{prop:st-path} and the conclusion of
Lemma~\ref{lem:quantile} yield coverage $1-\alpha$.
\end{proof}

In the Gaussian design of Supplementary Section~\ref{app:sim-lasso}, $c=1$,
$\delta_N=1$, and the inactive limiting scores have continuous Gaussian
distributions, so the boundary condition holds. Full-sample OLS is
used with studentized support inputs satisfying the common pilot
conditions, as verified in that appendix. Moreover, the
Gaussian blocks satisfy $U_j=-2H_j$ and
$H_j\sim N(0,100I_{10})$. Writing $T_K^{\mathrm{ST}}(1)=T_S+T_{S^c}$,
\[
 T_S=-\frac2{\sqrt K}\sum_{j=1}^K\sum_{r\in S}s_rH_{j,r},
 \qquad
 \Var(T_S)=\frac4K(K\cdot100\cdot|S|)=1600.
\]
The Gaussian coordinate blocks indexed by $S$ and $S^c$ are independent,
and $T_{S^c}$ uses only the latter block. Hence $T_S\sim N(0,1600)$
is independent of $T_{S^c}$. If $\phi_{1600}$ denotes that normal
density, the limit has density
\[
 f_T(t)=E\{\phi_{1600}(t-T_{S^c})\}>0,\qquad t\in\R.
\]
Bounded convergence makes $f_T$ continuous, so every interior quantile
is regular, verifying the condition in Corollary~\ref{cor:st-feasible}.
The conditional quantiles above refer to the exact conditional distribution of $T_{K,N}^{\mathrm{ST},\sharp}$.
Empirical quantiles have the same asymptotic validity when the number of
conditional draws tends to infinity. Finite draw budgets and numerical
cell tolerances approximate this construction in the simulations.

\medskip\noindent\phantomsection\label{proof:lasso-design-quantiles}\emph{Quantile regularity for the Gaussian Lasso designs.}\enspace%
Consider the independent and Toeplitz Lasso designs of
Section~\ref{app:sim-lasso}, with fixed nonempty support $S$ and
independent $N(0,\sigma^2)$ errors. In these designs
$\operatorname{Cov}(H_j)=\sigma^2\Sigma$ and $U_j=-2H_j$.

Both designs satisfy the score moment and positive-definite
Gram conditions in \hyperref[proof:lasso]{Corollary~2 of the main paper}. The Gaussian complementary
score has a density, so it avoids the finite KKT boundary hyperplanes.
Quantile regularity also holds in the correlated design. To verify it, let
$I=S^c$ and $\widetilde H_I=H_I-\Sigma_{IS}\Sigma_{SS}^{-1}H_S$.
For each fold, the latter is independent of $H_S$ because
$\operatorname{Cov}(H)=\sigma^2\Sigma$. To identify the variables
that determine selection, write $u=T_c(w)$ and use the $S$ equations
to eliminate
$u_S=\Sigma_{SS}^{-1}(w_S-cs_S-\Sigma_{SI}u_I)$.
The remaining KKT equations are
\[
\begin{aligned}
 \Gamma_Iu_I-z_I+c\zeta_I&=0,\\
 \Gamma_I&=\Sigma_{II}-\Sigma_{IS}\Sigma_{SS}^{-1}\Sigma_{SI},\\
 z_I&=w_I-\Sigma_{IS}\Sigma_{SS}^{-1}w_S
             +c\Sigma_{IS}\Sigma_{SS}^{-1}s_S,
\end{aligned}
\]
where $\zeta_I\in\partial\|u_I\|_1$.
Thus selection on $I$ is determined by the residualized complementary
score and the fixed penalty shift. Writing $D=-\dot T_c$,
differentiation of the $S$ equations gives
$D_S=\Sigma_{SS}^{-1}(s_S-\Sigma_{SI}D_I)$, and hence
\[
 H^\top D=H_S^\top\Sigma_{SS}^{-1}s_S+
                  \widetilde H_I^\top D_I.
\]
The fold vectors are independent, so the collection $(H_{j,S})_j$ is
independent of all residualized vectors $(\widetilde H_{j,I})_j$.
Since $U_j=-2H_j$, the path statistic therefore contains the term
$-2K^{-1/2}\sum_jH_{j,S}^\top\Sigma_{SS}^{-1}s_S$, independent of
its remainder. Its variance is
$4\sigma^2s_S^\top\Sigma_{SS}^{-1}s_S>0$ because $S$ is nonempty
in these designs. Convolution with this nondegenerate Gaussian term
gives a positive continuous density.
This verifies quantile regularity in the specified Gaussian scenarios.
Weak signals, growing dimension and data-selected penalties require
further analysis beyond the fixed-signal pointwise argument.

\begin{proof}[Proof of single-model coverage for the Bonferroni comparison]\phantomsection\label{app:sim-bonferroni}
For the Gaussian designs of Section~\ref{app:sim-lasso}, we verify
the two single-model coverage limits required for the conservative
comparison interval of \citet{BayleJansonMackey2025}. Let $R_{a,N}$ and
$\widehat R_{a,N}$ be the fold-averaged prediction risk and its CV
estimate for model $a$. Write
$q_{a,j}=\widehat\beta_{a,j}-\beta_0$ and
$\widehat\Sigma_j=\Ptr{j}(XX^\top)$. The KKT equation gives
\[
 \widehat\Sigma_jq_{a,j}
 =\Ptr{j}(X\varepsilon)-\frac{\lambda_{a,N}}{m_N}\zeta_{a,j},
 \qquad \|\zeta_{a,j}\|\le\sqrt p.
\]
Both designs have $\Sigma\succ0$, so the training Gram matrices are
invertible with probability tending to one. On this event,
$\max_j\|\widehat\Sigma_j^{-1}\|_{\rm op}=O_p(1)$.
Since $\lambda_{a,N}/m_N=O(m_N^{-1/2})$,
\[
 \max_{a,j}\|q_{a,j}\|
 \le\max_j\|\widehat\Sigma_j^{-1}\|_{\rm op}
 \left\{\max_j\|\Ptr{j}(X\varepsilon)\|
                  +\sqrt p\max_a\lambda_{a,N}/m_N\right\}
 =O_p(N^{-1/2}).
\]
Exact expansion of the squared prediction loss yields
\[
\begin{split}
 \widehat R_{a,N}-R_{a,N}
 ={}&(\Pn-P)\varepsilon^2
 -\frac2K\sum_jq_{a,j}^\top(\Pva{j}-P)(X\varepsilon)\\
 &+\frac1K\sum_jq_{a,j}^\top(\Pva{j}-P)(XX^\top)q_{a,j}.
\end{split}
\]
Under the Gaussian moments, the two validation fluctuations in this
display are $O_p(N^{-1/2})$. The second and third terms are therefore
$O_p(N^{-1})$ and $O_p(N^{-3/2})$. As
$\Var(\varepsilon^2)=2\sigma^4>0$, the central limit theorem gives
\[
 \sqrt N(\widehat R_{a,N}-R_{a,N})
 \rightsquigarrow N(0,2\sigma^4).
\]

To verify the variance estimator, write
$\ell_{a,j}(z)=(y-x^\top\widehat\beta_{a,j})^2$ and
$e_{a,j}=\ell_{a,j}-\varepsilon^2$. Conditional on the training fit,
\[
\begin{split}
 e_{a,j}(z)&=-2\varepsilon x^\top q_{a,j}+(x^\top q_{a,j})^2,\\
 P e_{a,j}^2
 &\le8\|q_{a,j}\|^2P(\varepsilon^2\|X\|^2)
       +2\|q_{a,j}\|^4P\|X\|^4=O_p(N^{-1}).
\end{split}
\]
Training--validation independence and conditional Markov's inequality give
\[
 \Pva{j}e_{a,j}^2=O_p(N^{-1}).
\]
Consequently,
\[
\begin{aligned}
 |\Pva{j}\ell_{a,j}-\Pva{j}\varepsilon^2|
 &\le(\Pva{j}e_{a,j}^2)^{1/2}=o_p(1),\\
 |\Pva{j}\ell_{a,j}^2-\Pva{j}\varepsilon^4|
 &\le\Pva{j}e_{a,j}^2+
  2(\Pva{j}e_{a,j}^2)^{1/2}(\Pva{j}\varepsilon^4)^{1/2}=o_p(1).
\end{aligned}
\]
The laws of large numbers for $\varepsilon^2$ and $\varepsilon^4$
then give, for the sample variance $\widehat V_{a,j}$ with divisor
$n_N-1$,
\[
 \widehat V_{a,j}
 =\frac{n_N}{n_N-1}
 \{\Pva{j}\ell_{a,j}^2-(\Pva{j}\ell_{a,j})^2\}
 \to_p2\sigma^4.
\]
Thus the squared standard error
$\widehat s_{a,N}^2=(KN)^{-1}\sum_j\widehat V_{a,j}$ satisfies
$N\widehat s_{a,N}^2\to_p2\sigma^4$ and is positive with probability
tending to one. Define the studentized statistic as zero on the
complementary event. Slutsky's theorem gives
\[
 \frac{\widehat R_{a,N}-R_{a,N}}{\widehat s_{a,N}}
 \rightsquigarrow N(0,1),
 \qquad
 P\{R_{a,N}\in[L_a,U_a]\}\to .975,
\]
where $[L_a,U_a]=[\widehat R_{a,N}\pm z_{.9875}\widehat s_{a,N}]$
and $z_{.9875}\approx2.241403$.
If both single-model intervals cover, then
$R_{1,N}-R_{2,N}\in[L_1-U_2,U_1-L_2]$. Hence
\[
 \limsup_NP\{\Ttar\notin[L_1-U_2,U_1-L_2]\}
 \le\sum_{a=1}^2\limsup_NP\{R_{a,N}\notin[L_a,U_a]\}
 =.05.
\]
This proves asymptotic coverage of at least $.95$ for the stated
Gaussian designs.
\end{proof}

\clearpage

\section{Additional simulation results}\label{supp:simulations}

\subsection{Simulation designs and Monte Carlo accuracy}\label{sec-simulations}\label{app:simulation-details}\label{app:sim-common}\label{app:sim-reproducibility}\label{app:sim-full-results}

Section~7 of the main paper compares confidence intervals for the
average conditional risk difference $\Ttar$ across folds. Here we
examine how well the limiting distributions approximate the distribution
of the CV error $E_N=\That-\Ttar$, and how the choice of standard error
and critical values affects coverage.

In each experiment $Y=X^\top\beta_0+\varepsilon$, where $X\sim N(0,\Sigma)$
and $\varepsilon\sim N(0,\sigma^2)$ are independent. We assign observations
to folds by index, omit the intercept and use the original predictor
scales in every fold. Given a fitted coefficient vector $b$,
the conditional prediction risk is
\begin{equation}\label{eq:app-sim-risk}
 R(b)=\sigma^2+(b-\beta_0)^\top\Sigma(b-\beta_0),
\end{equation}
where we set the coefficients of omitted predictors to zero. We compute
the difference in risk between the two fits in each fold and average
these differences to obtain $\Ttar$.

\begin{table}[!htbp]\centering\small
\caption[Simulation sizes]{Numbers of data sets and simulation draws for each design
and sample size. Conditional draws are per data set used for coverage.
Reference draws approximate the limiting law at the population parameters.}
\label{tab:app-sim-budget}
\renewcommand{\arraystretch}{1.12}
\begin{tabular*}{\textwidth}{@{\extracolsep{\fill}}lrrrr@{}}\toprule
Comparison & Data sets & For coverage & Conditional draws & Reference draws\\\midrule
Nested OLS & 10000 & 3000 & 10000 & 5000000\\
Mixed ridge--OLS & 10000 & 3000 & 10000 & 5000000\\
Ridge with nearby penalties & 10000 & 3000 & --- & ---\\
Lasso, $N\le 10^4$ & 5000 & 2000 & 5000 & 2000000\\
Lasso, $N=10^5$ & 1500 & 1500 & 5000 & 2000000\\
Soft-thresholded OLS, $N\le 10^4$ & 20000 & 3000 & 5000 & 2000000\\
Soft-thresholded OLS, $N=10^5$ & 5000 & 2000 & 5000 & 2000000\\\bottomrule
\end{tabular*}
\end{table}

Within each design and sample size we use the same prespecified
data sets, folds and fits for all intervals (Table~\ref{tab:app-sim-budget}).
Coverage is the proportion of scheduled intervals containing $\Ttar$,
with failed constructions counted as noncoverage. All constructions
succeeded.
We estimate the Monte Carlo standard error of a coverage difference
from the paired differences of the coverage indicators.
For nearby ridge penalties the two Wald intervals use normal quantiles.

\phantomsection\label{supp:map-checks}\label{app:sim-precision-results}%
To assess the precision of the simulated quantiles, we repeated each
conditional simulation at the smallest and largest $N$ on the first
50 data sets used for coverage, with four times as many independent
draws. For each interval we recorded the larger absolute change in its
two endpoints as a fraction of its original length. Across these
checks the largest median change was
$\simaudit{max_median_endpoint_shift_percent}\%$ and the largest
individual change was $\simaudit{maximum_endpoint_shift_percent}\%$.
The coverage estimates use the original intervals.

In five designs we also estimated the risk differences on independent
test samples of size $10^6$. Each estimate was within $1.30$ Monte
Carlo standard errors of the value obtained from \eqref{eq:app-sim-risk}.
The arXiv source archive for this paper includes the replication code,
configurations and random seeds. See \texttt{anc/README.txt} for instructions
and \texttt{anc/numerical\_results.csv} for interval summaries by design,
sample size and method.

\FloatBarrier

\subsection{Non-Gaussian limits and tail noncoverage}\label{subsec-sim-nested}\label{app:sim-nested}

For the two comparisons below, $K=5$, $\sigma=1$ and
$N\in\{100,200,500,1000,2000,5000\}$. We write $X=(W^\top,V^\top)^\top$
and compare a full fit on $(W,V)$ with OLS on $W$. The coefficients of
$V$ are zero in both designs.

\begin{samepage}
For nested OLS, $W\sim N(0,I_3)$ and $V\sim N(0,I_2)$ are independent
and $Y=W^\top(1,.5,-.5)^\top+\varepsilon$. The full fit also uses OLS.
The quadratic limit reduces to
\begin{equation}\label{eq:sim-nested-oracle-law}
 N E_N\rightsquigarrow \tfrac12\chi^2_8-2\chi^2_2,
\end{equation}
where the two chi-squared variables are independent. The negative
term gives the limit its longer left tail. For Plug-in quadratic we
estimate the joint covariance of the residual gradients and training
contributions in \eqref{eq:nested-plugin-blocks}, retaining their
cross-covariances. The $N^{-1}I$ adjustment to the Gram matrices
enters only this covariance estimate.
\par
\end{samepage}

\phantomsection\label{subsec-sim-mixed}\label{app:sim-mixed}%
For mixed ridge--OLS, $W$ and $V$ are standard normal variables with
correlation $\rho\in\{0,.6\}$ and $Y=W+\varepsilon$. The full fit
minimizes the training mean squared error plus $N^{-1/2}\|b\|^2$.
The penalty introduces a linear term $L$ in addition to the quadratic
term $Q$ in the limit of $NE_N$. Plug-in mixed uses
\eqref{eq:mixed-ridge-ols-estimates} in \eqref{eq:mixed-ridge-ols-plugin}
and generates both terms from the same Gaussian vector.

\begin{figure}[!htbp]\centering
\begin{minipage}[t]{.49\textwidth}\centering
\small (a) Nested OLS, $N=100$\par\smallskip
\includegraphics[width=\linewidth]{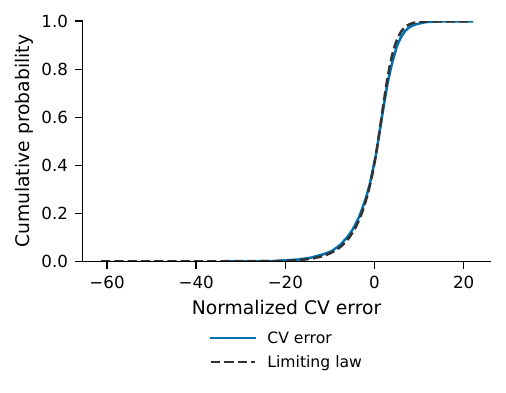}
\end{minipage}\hfill
\begin{minipage}[t]{.49\textwidth}\centering
\small (b) Nested OLS, $N=5000$\par\smallskip
\includegraphics[width=\linewidth]{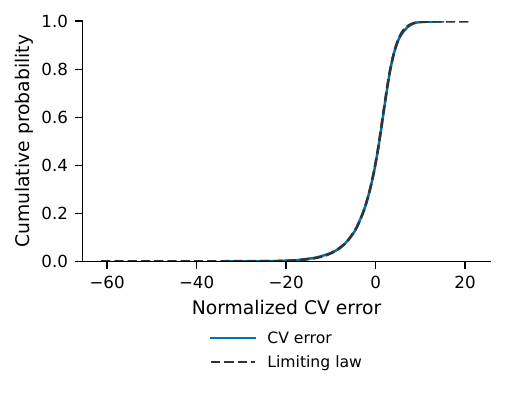}
\end{minipage}
\par\medskip
\begin{minipage}[t]{.49\textwidth}\centering
\small (c) Mixed ridge--OLS, $N=100$\par\smallskip
\includegraphics[width=\linewidth]{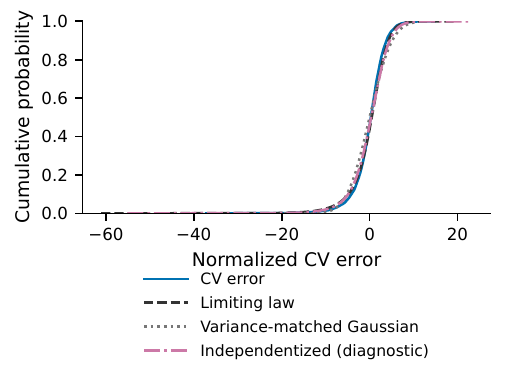}
\end{minipage}\hfill
\begin{minipage}[t]{.49\textwidth}\centering
\small (d) Mixed ridge--OLS, $N=5000$\par\smallskip
\includegraphics[width=\linewidth]{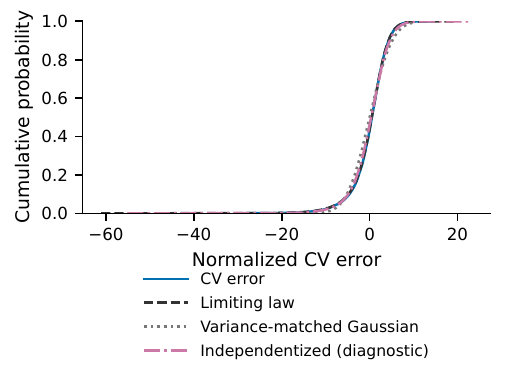}
\end{minipage}
\caption[Distribution of the CV error for nested OLS and mixed ridge--OLS]{Empirical distribution functions of $NE_N$ from 10000 data
sets and their limits for nested OLS (top) and mixed ridge--OLS with
$\rho=.6$ (bottom). The lower panels also show the Gaussian distribution
with the same limiting variance and the distribution obtained by drawing
$L$ and $Q$ independently.}
\label{fig:sim-laws}
\end{figure}

At $\rho=0$, $L$ and $Q$ are independent, with variances 4 and 10.
At $\rho=.6$, their variances are $6.25$ and 10. They are uncorrelated
but dependent, since $E(L^2Q)=-9$ and $E(Q)=0$.
To isolate the effect of this dependence, we also generate $L$ and $Q$
independently at $\rho=.6$. This preserves their marginal distributions
and the variance of their sum. Figure~\ref{fig:sim-laws} compares the
resulting distribution with the mixed limit and the empirical
distribution of $NE_N$.

\phantomsection\label{app:sim-nested-results}\label{app:sim-mixed-results}%
For both comparisons, the empirical distribution of $NE_N$ is closer
to its limit at $N=5000$ than at $N=100$ (Figure~\ref{fig:sim-laws}):
the maximum absolute difference between the empirical and simulated
limiting distribution functions decreases from
$\simaudit{e1_nested_ols_100_ks_to_quadratic}$ to
$\simaudit{e1_nested_ols_5000_ks_to_quadratic}$ for nested OLS and from
$\simaudit{e4_rho06_100_ks}$ to $\simaudit{e4_rho06_5000_ks}$ for mixed
ridge--OLS with $\rho=.6$.
For nested OLS the $.025$ quantile of the limit is larger in absolute
value than the $.975$ quantile. Inverting these quantiles therefore
extends the interval further above $\That$ than below it. At $N=5000$,
Within-fold Wald gives shorter intervals on average than Plug-in
quadratic and misses $\Ttar$ much more often below the lower endpoint
(Table~\ref{tab:results-mixed}). At $N=100$, even Plug-in
quadratic misses $\Ttar$ in about $4\%$ of the data sets in each tail,
compared with the nominal $2.5\%$.

\begin{figure}[!htbp]\centering
\includegraphics[width=\textwidth]{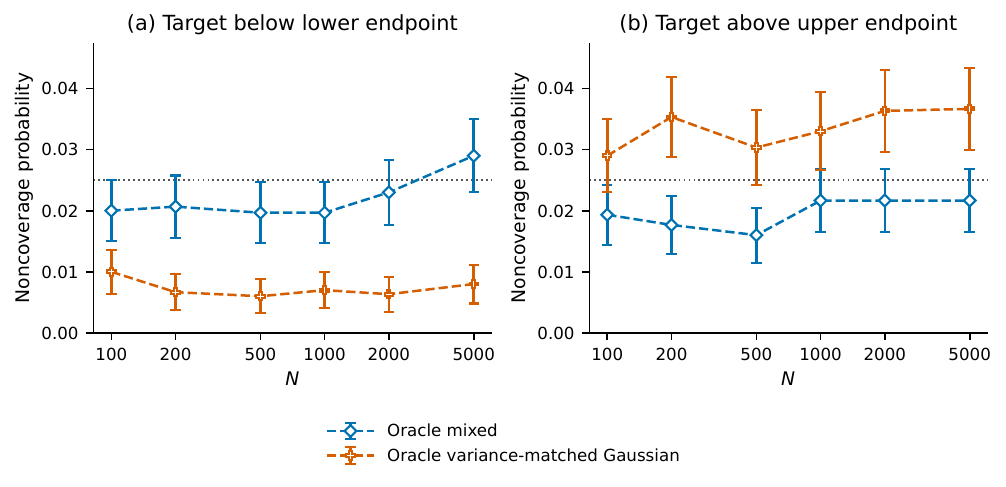}
\caption[Tail noncoverage for mixed ridge--OLS]{Probabilities that $\Ttar$ lies below the lower endpoint
(left) or above the upper endpoint (right) for mixed ridge--OLS
with $\rho=.6$. The two oracle intervals use the same limiting
variance $16.25$ of $NE_N$. Horizontal lines mark $.025$. Bars show
$\pm1.96$ Monte Carlo standard errors.}
\label{fig:sim-mixed-tails}
\end{figure}

For mixed ridge--OLS we compare two oracle intervals that use the
same limiting variance. Oracle mixed uses quantiles of $L+Q$ and
Oracle variance-matched Gaussian uses normal critical values.
At $\rho=.6$ and $N=5000$, the difference in coverage, mixed minus
Gaussian, is
$\simaudit{e4_rho06_5000_oracle-minus-gaussian_reference_covered_difference}$
with paired Monte Carlo standard error
$\simaudit{e4_rho06_5000_oracle-minus-gaussian_reference_covered_paired_mcse}$.
The two intervals differ more in how they allocate noncoverage
between the tails. At every sample size in Figure~\ref{fig:sim-mixed-tails},
the proportion of targets above the Gaussian interval exceeds $.025$,
whereas the proportion below it falls short of $.025$.
The mixed quantiles reduce the difference between the two tail
probabilities at all six sample sizes. At $N=5000$ they also bring
both probabilities closer to $.025$.

The Gaussian interval also gives unequal tail probabilities when
$\rho=0$. At $N=5000$ the probabilities of falling below and above
the interval are
$\simnum{e4_rho0_5000_gaussian_reference_lower_tail_miss}$ and
$\simnum{e4_rho0_5000_gaussian_reference_upper_tail_miss}$,
respectively. Thus independence of $L$ and $Q$ does not suffice to
justify normal critical values. The quadratic term still contributes
to the asymmetry of their sum.

\begin{table}[!htbp]\centering\small
\caption[Coverage and length for nested OLS and mixed ridge--OLS]{Coverage, tail noncoverage and mean length of nominal $95\%$
intervals. Below and Above denote $\Pr(\Ttar<L_N)$ and $\Pr(\Ttar>U_N)$
for an interval $[L_N,U_N]$. Parentheses give Monte Carlo standard
errors. Oracle lengths are fixed.}
\label{tab:results-mixed}\label{tab:results-nested}
\setlength{\tabcolsep}{1.5pt}
\renewcommand{\arraystretch}{1.1}
\begin{tabular*}{\textwidth}{@{\extracolsep{\fill}}rlrrrr@{}}
\toprule
$N$ & Interval & Coverage & Below & Above & Mean length\\\midrule
\SimNestedRows
\SimMixedRows
\bottomrule
\end{tabular*}
\end{table}

\FloatBarrier

\subsection{Gaussian limits for nearby ridge penalties}\label{subsec-sim-ridge}\label{app:sim-ridge}

We now penalize both fits and vary the rate at which the penalties
approach one another. We retain $K=5$, $\sigma=1$ and the six sample
sizes of Section~\ref{app:sim-nested}, with
$\Sigma_{rs}=.35^{|r-s|}$ and $\beta_0=(1,.75,.5,.25,0,0)^\top$.
The two fits minimize the training mean squared error plus
$\lambda\|b\|^2$ at $\lambda_1=1$ and $\lambda_2=1+cN^{-\alpha}$.
We use $c=1$ for $\alpha=1/4,1/2,3/4,1$ and also take $c=.5,2$
at $\alpha=1/2$. To reduce numerical cancellation we factor the
differences of squared losses and risks before evaluating them.

\begin{figure}[!htbp]\centering
\includegraphics[width=.95\textwidth]{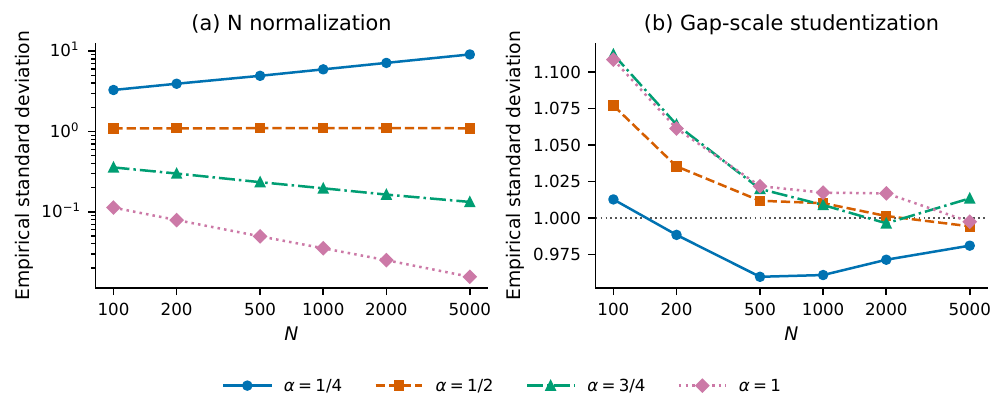}
\caption[Empirical standard deviations for nearby ridge penalties]{Empirical standard deviations over 10000 data sets for
$\lambda_2-\lambda_1=N^{-\alpha}$. The left panel shows $NE_N$
on a logarithmic scale. The right panel shows
$\sqrt N E_N/(|\Delta\lambda_N|\widehat\tau_N)$ on a linear scale
with a reference line at one.}
\label{fig:sim-ridge-scale}
\end{figure}

\phantomsection\label{app:sim-ridge-results}%
The Gaussian limit in Corollary~\ref{cor:ridge-gap} places $E_N$ on
the scale $|\Delta\lambda_N|/\sqrt N$. Multiplication by $N$ gives
the scale $cN^{1/2-\alpha}$.
As Figure~\ref{fig:sim-ridge-scale} shows, the empirical standard
deviation of $NE_N$ increases for $\alpha=1/4$, changes little for
$\alpha=1/2$ and decreases for $\alpha=3/4$ and $1$. After we divide $E_N$ by the standard error in \eqref{eq:ridge-relative-ci},
the standard deviations at $N=5000$ range from
$\simaudit{e2_alpha025_c1_5000_sd_z_gap_feasible}$ to
$\simaudit{e2_alpha075_c1_5000_sd_z_gap_feasible}$ across all six
sequences, and the maximum absolute difference between the empirical
and standard normal distribution functions ranges from
$\simaudit{e2_alpha050_c2_5000_ks_z_gap_feasible_to_normal}$ to
$\simaudit{e2_alpha100_c1_5000_ks_z_gap_feasible_to_normal}$.

The ratio of the standard errors used by Within-fold Wald and
Gap-based Wald converges in probability to one
(Corollary~\ref{cor:ridge-within-fold}). Table~\ref{tab:results-ridge} shows similar
coverage for the two intervals at the larger sample sizes, including
when $c$ varies at $\alpha=1/2$.

\begin{table}[!htbp]\centering\small
\caption[Coverage for nearby ridge penalties]{Coverage of nominal $95\%$ Wald intervals for ridge penalties
with gap $cN^{-\alpha}$. Within and Gap denote Within-fold Wald and
Gap-based Wald. Parentheses give Monte Carlo standard errors.}
\label{tab:results-ridge}
\setlength{\tabcolsep}{1pt}
\renewcommand{\arraystretch}{1.13}
\begin{tabular*}{\textwidth}{@{\extracolsep{\fill}}ccrrrrrr@{}}\toprule
& & \multicolumn{2}{c}{$N=100$} & \multicolumn{2}{c}{$N=1000$}
& \multicolumn{2}{c}{$N=5000$}\\
\cmidrule(lr){3-4}\cmidrule(lr){5-6}\cmidrule(lr){7-8}
$\alpha$ & $c$ & Within & Gap & Within & Gap & Within & Gap\\\midrule
\SimRidgeRows
\bottomrule
\end{tabular*}
\end{table}

\FloatBarrier

\subsection{Variance estimation and critical values for Lasso and soft-thresholded OLS}\label{subsec-sim-lasso}\label{app:sim-lasso}

For Lasso and soft-thresholded OLS (ST) we use ten folds,
$N\in\{100,1000,10^4,10^5\}$ and errors with standard deviation ten.
The regression coefficients are $\beta_0=(3,1,-5,3,0,0,0,0,0,0)^\top$.
The penalties are $\sqrt{m_N}$ and $\sqrt{m_N}+1$, so the scale of
$E_N$ is $h_N=1/(m_N\sqrt N)$. When $\Sigma=I_{10}$, Lasso and ST
have the same limiting distribution for $E_N/h_N$. We also consider
Lasso with Toeplitz covariance $\Sigma_{rs}=.5^{|r-s|}$.

We use full-sample OLS in \eqref{eq:plugin-support} with
$v_N=\sqrt{\log N}$ and $\widehat\tau_r^2$ equal to the $r$th diagonal
entry of the HC1 covariance estimate for $\sqrt N\widehat\beta$.
This estimate converges in probability to $100\Sigma^{-1}$, which has
positive diagonal entries. Since $\beta_0$ is fixed, the resulting
estimates of the support and signs are consistent.

In the conditional simulation we generate independent centered Gaussian
vectors $H_j^\sharp$ with covariance equal to the sample covariance
of $X_i\widehat\varepsilon_i$ in \eqref{eq:plug-lasso-vectors}. We set
$U_j^\sharp=-2H_j^\sharp$ and form each training score from the draws
for the other nine folds. For Lasso we solve the estimated local
problem in \eqref{eq:lmap} and for ST we use \eqref{eq:st-plugin-derivative}.
All Lasso fits converged. We retained all draws, including those
close to a change in the active set.

\begin{figure}[H]\centering
\begin{minipage}[t]{.47\textwidth}\centering
\small (a) Independent Lasso, $N=100$\par\smallskip
\includegraphics[width=\linewidth]{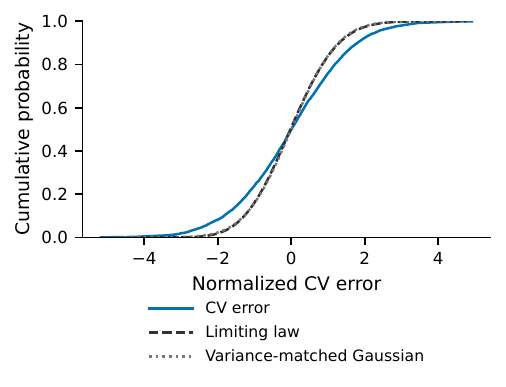}
\end{minipage}\hspace{.025\textwidth}
\begin{minipage}[t]{.47\textwidth}\centering
\small (b) Independent Lasso, $N=10^5$\par\smallskip
\includegraphics[width=\linewidth]{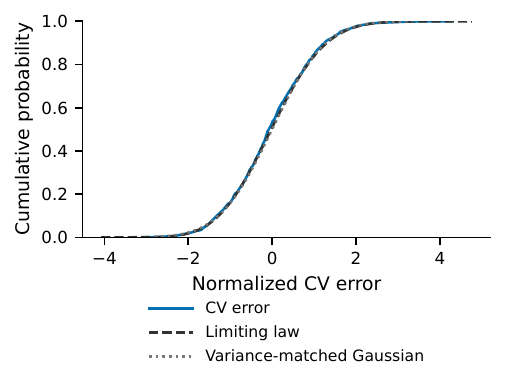}
\end{minipage}
\par\smallskip
\begin{minipage}[t]{.47\textwidth}\centering
\small (c) Toeplitz Lasso, $N=100$\par\smallskip
\includegraphics[width=\linewidth]{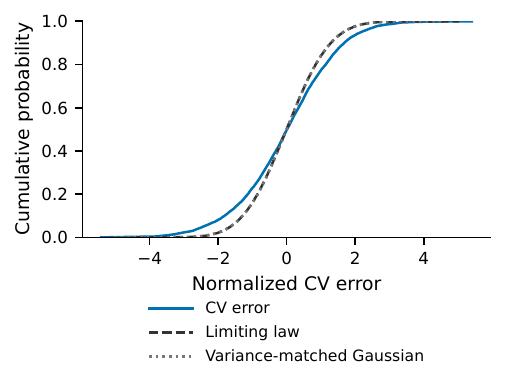}
\end{minipage}\hspace{.025\textwidth}
\begin{minipage}[t]{.47\textwidth}\centering
\small (d) Toeplitz Lasso, $N=10^5$\par\smallskip
\includegraphics[width=\linewidth]{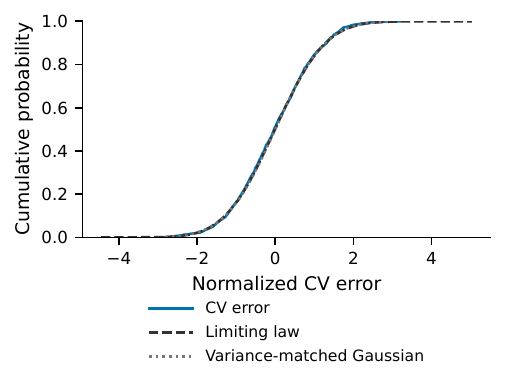}
\end{minipage}
\par\smallskip
\begin{minipage}[t]{.47\textwidth}\centering
\small (e) Soft-thresholded OLS, $N=100$\par\smallskip
\includegraphics[width=\linewidth]{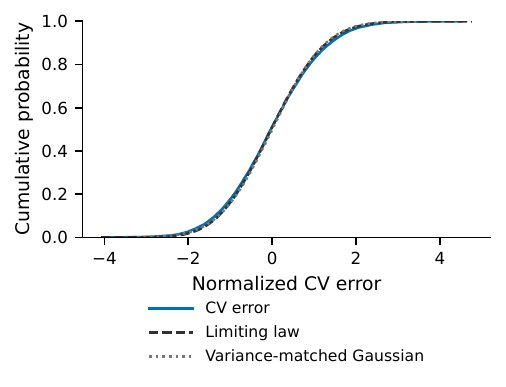}
\end{minipage}\hspace{.025\textwidth}
\begin{minipage}[t]{.47\textwidth}\centering
\small (f) Soft-thresholded OLS, $N=10^5$\par\smallskip
\includegraphics[width=\linewidth]{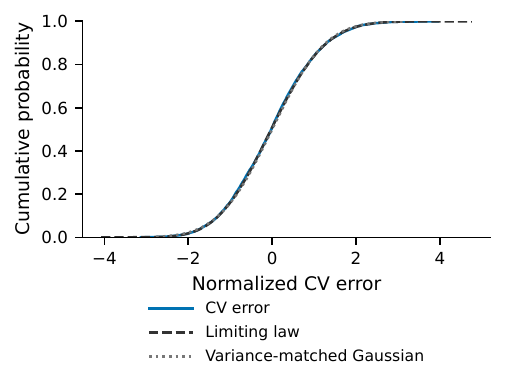}
\end{minipage}
\caption[Distribution of the CV error for Lasso and soft-thresholded OLS]{Empirical distribution functions of $E_N/(h_Ns_\infty)$,
the corresponding limiting distributions and the standard normal
distribution. For each design $s_\infty$ is the standard deviation
of the limit of $E_N/h_N$, estimated from two million independent
reference draws. Soft-thresholded OLS uses independent predictors.}
\label{fig:sim-lasso-laws}
\end{figure}

\phantomsection\label{app:sim-lasso-results}\label{app:sim-st-results}%
\begin{samepage}
Despite their common limit under independent predictors, Lasso and ST
differ appreciably at $N=100$ (Figure~\ref{fig:sim-lasso-laws}).
The maximum absolute difference between the empirical and simulated
limiting distribution functions is
$\simaudit{e3_sparse_lasso_c1_100_ks_path_to_oracle}$ for Lasso and
$\simaudit{e3_sparse_st_c1_100_ks_path_to_oracle}$ for ST. For Lasso
with Toeplitz covariance it is
$\simaudit{e3_sparse_lasso_toeplitz_rho050_c1_100_ks_path_to_oracle}$.
At $N=10^5$ all three differences are below $.03$.
\par
\end{samepage}

\begin{samepage}
Oracle path uses the true design covariance, support, signs and error
variance. With independent predictors at $N=100$, its coverage is
lower for Lasso than for ST (Table~\ref{tab:results-path}).
In the Toeplitz design at the same sample size, the preliminary
support estimate $\widehat S$ equals $S$ in only
$\simaudit{e3_sparse_lasso_toeplitz_rho050_c1_100_support_recovery_rate}$
of the data sets. Even with the true support and signs, Oracle path
has coverage only $\simnum{e3_sparse_lasso_toeplitz_rho050_c1_100_oracle_path_coverage}$.
Errors in estimating these quantities therefore cannot fully explain
the small-sample undercoverage.
\par
\end{samepage}

\begin{table}[!htbp]\centering\small
\caption[Coverage for Lasso and soft-thresholded OLS]{Coverage of nominal $95\%$ intervals for Lasso and
soft-thresholded OLS. Parentheses give Monte Carlo standard errors.
The Toeplitz design has $\Sigma_{rs}=.5^{|r-s|}$.}
\label{tab:results-path}
\renewcommand{\arraystretch}{1.1}
\begin{tabular*}{\textwidth}{@{\extracolsep{\fill}}lrrrr@{}}\toprule
Interval & $N=100$ & $N=1000$ & $N=10^4$ & $N=10^5$\\\midrule
\SimPathRows
\bottomrule
\end{tabular*}
\end{table}

\begin{figure}[!tbp]\centering
\includegraphics[width=\textwidth]{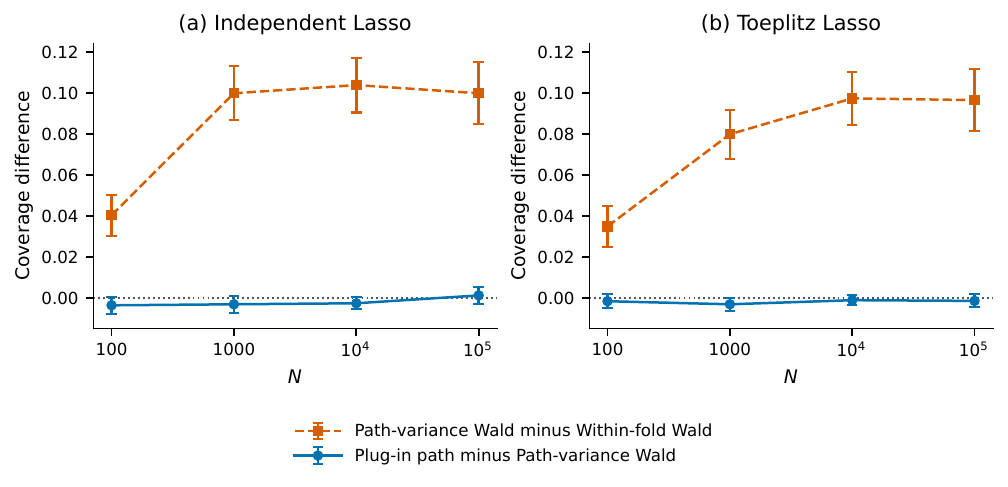}
\caption[Paired differences in Lasso coverage]{Paired differences in Lasso coverage for independent predictors
(left) and Toeplitz covariance (right). Path-variance Wald minus
Within-fold Wald measures the effect of changing the standard error.
Plug-in path minus Path-variance Wald measures the effect of changing
the critical values. Bars show $\pm1.96$ paired Monte Carlo standard
errors.}
\label{fig:sim-lasso-paired}
\end{figure}

For Lasso, the gain in coverage from Within-fold Wald to Plug-in path
can be separated into two parts. Replacing the within-fold standard
error by the standard error from the simulated path law gives
Path-variance Wald. Replacing the normal critical values in turn by
the corresponding quantiles of the same simulated law gives Plug-in
path. The first change accounts for most of the gain in both designs
(Figure~\ref{fig:sim-lasso-paired}). For the second change, every
error bar includes zero.

As a further check, we retained the within-fold standard error and
divided the simulated path quantiles by the sample standard deviation
of the same draws to obtain critical values. This choice still led to undercoverage.
At $N=10^5$ the resulting coverages were
$\simnum{e3_sparse_lasso_c1_100000_wf_pathshape_coverage}$ and
$\simnum{e3_sparse_lasso_toeplitz_rho050_c1_100000_wf_pathshape_coverage}$
in the independent and Toeplitz designs, respectively.

With population inputs, path quantiles can give lower coverage than
normal critical values. For Toeplitz Lasso at $N=1000$,
subtracting the coverage of Oracle variance-matched Gaussian from
that of Oracle path gives
$\simaudit{e3_sparse_lasso_toeplitz_rho050_c1_1000_oracle_path-minus-oracle_gaussian_covered_difference}$
with paired Monte Carlo standard error
$\simaudit{e3_sparse_lasso_toeplitz_rho050_c1_1000_oracle_path-minus-oracle_gaussian_covered_paired_mcse}$.
Both intervals use the variance of the same limiting law.

For Plug-in path and Path-variance Wald, simulation error can affect
small differences in coverage. Quadrupling the number of conditional
draws left all 200 Lasso coverage indicators for Plug-in path unchanged.
For Path-variance Wald the indicator changed on one data set in each
design at $N=100$ and on none at $N=10^5$.

The Bonferroni comparison covered $\Ttar$ in every Lasso replication
even though the two intervals for the individual risks fell short
of their nominal $97.5\%$ coverage at $N=100$. At this sample size
the four single-model coverages across the two designs ranged from
$\simnum{e3_sparse_lasso_toeplitz_rho050_c1_100_single2_coverage}$ to
$\simnum{e3_sparse_lasso_c1_100_single1_coverage}$.

\begin{samepage}
To compare lengths at $N=10^5$, we divided the length of Plug-in path
by that of each alternative on the same data set and averaged the
ratios. Relative to Path-variance Wald, the mean ratios were
$\simaudit{e3_sparse_lasso_c1_100000_feasible_path-over-pathvar_gaussian_length_ratio_difference}$
and
$\simaudit{e3_sparse_lasso_toeplitz_rho050_c1_100000_feasible_path-over-pathvar_gaussian_length_ratio_difference}$
for the independent and Toeplitz designs, respectively. Relative to
the Bonferroni comparison, the corresponding ratios were
$\simaudit{e3_sparse_lasso_c1_100000_feasible_path-over-bonferroni_length_ratio_difference}$
and
$\simaudit{e3_sparse_lasso_toeplitz_rho050_c1_100000_feasible_path-over-bonferroni_length_ratio_difference}$.
\par
\end{samepage}

\FloatBarrier

\clearpage

\end{document}